\documentclass[11pt,twoside,openright]{book}
\usepackage[T1]{fontenc}
\usepackage[utf8]{inputenc}
\usepackage[english]{babel}
\usepackage{amsmath,amssymb,amsthm,mathtools}
\usepackage{lmodern}
\usepackage[expansion=false]{microtype}
\usepackage{textcomp,anyfontsize,makeidx}
\makeindex
\usepackage{enumitem,xurl,etoolbox,cite,idxlayout,hyphenat}
\usepackage[paperwidth=184mm,paperheight=260mm,inner=22mm,outer=18mm,top=20mm,bottom=24mm,headheight=15pt,headsep=5.5mm,footskip=10mm]{geometry}
\usepackage{booktabs,array,longtable,tabularx,fancyhdr,mathrsfs,tikz-cd,float}
\usetikzlibrary{arrows.meta,positioning,calc,patterns}
\usepackage{emptypage,titlesec}
\usepackage[hidelinks,unicode]{hyperref}
\usepackage{bookmark}
\hypersetup{pdftitle={Geometric Presentations of Homology Nilpotency},
 pdfauthor={Paul-Eugène Parent},
 pdfsubject={Minimal Kan complexes, geometric homology nilpotency and rational presentations},
 pdfkeywords={rational homotopy theory, homology nilpotency, Sullivan models, Quillen models, coalgebras, open covers, homotopy descent},
 pdfpagelayout=TwoPageRight,bookmarksnumbered=true,bookmarksdepth=1,hypertexnames=true,plainpages=false}
\fancypagestyle{plain}{\fancyhf{}\fancyfoot[C]{\small\thepage}}

\AtBeginEnvironment{table}{%
  \setlength{\abovecaptionskip}{0pt}%
  \setlength{\belowcaptionskip}{10pt}}
\AtBeginDocument{%
 \setlength{\abovedisplayskip}{8pt plus 5pt minus 2pt}%
 \setlength{\belowdisplayskip}{8pt plus 5pt minus 2pt}%
 \setlength{\abovedisplayshortskip}{0pt plus 2pt}%
 \setlength{\belowdisplayshortskip}{6pt plus 3pt minus 2pt}}
\allowdisplaybreaks[2]
\numberwithin{equation}{chapter}
\newtheorem{theorem}[equation]{Theorem}
\newtheorem{proposition}[equation]{Proposition}
\newtheorem{lemma}[equation]{Lemma}
\newtheorem{corollary}[equation]{Corollary}

\theoremstyle{definition}
\newtheorem{definition}[equation]{Definition}
\newtheorem{example}[equation]{Example}

\theoremstyle{remark}
\newtheorem{remark}[equation]{Remark}

\newcommand{\Q}{\mathbb Q}
\newcommand{\Z}{\mathbb Z}

\newcommand{\APL}{A_{\mathrm{PL}}}
\newcommand{\LL}{\mathbb L}
\newcommand{\Hnil}{\operatorname{Hnil}}
\newcommand{\nilh}{\operatorname{nil}_{h}}
\newcommand{\nil}{\operatorname{nil}}
\newcommand{\catz}{\operatorname{cat}_{0}}
\newcommand{\Cl}{\operatorname{Cl}}
\newcommand{\Prim}{\operatorname{P}}
\newcommand{\im}{\operatorname{im}}

\newcommand{\rk}{\operatorname{rank}}
\newcommand{\id}{\operatorname{id}}
\newcommand{\Hom}{\operatorname{Hom}}
\newcommand{\Map}{\operatorname{Map}}
\newcommand{\ad}{\operatorname{ad}}
\newcommand{\m}{\mathfrak m}
\newcommand{\Lc}{\mathcal L}
\newcommand{\Cc}{\mathcal C}
\newcommand{\dbar}{\overline\Delta}
\newcommand{\plin}{\partial_0}
\newcommand{\pquad}{\partial_1}
\newcommand{\qis}{\xrightarrow{\simeq}}
\newcommand{\surqi}{\mathrel{\mathop{\twoheadrightarrow}\limits^{\simeq}}}
\newcommand{\hocolim}{\operatorname*{hocolim}}
\newcommand{\holim}{\operatorname*{holim}}
\newcommand{\Sing}{\operatorname{Sing}}

\newcommand{\sSet}{\mathbf{sSet}}
\newcommand{\doi}[1]{\href{https://doi.org/#1}{\nolinkurl{doi:#1}}}
\newcommand{\arxiv}[1]{\href{https://arxiv.org/abs/#1}{arXiv:\nolinkurl{#1}}}
\newcolumntype{L}[1]{>{\raggedright\arraybackslash}p{#1}}
\setlist{itemsep=2pt plus 1pt,topsep=5pt plus 2pt,parsep=0pt,leftmargin=*}
\setlist[enumerate]{widest=iii,label=\textup{(\roman*)}}
\titleformat{\chapter}[display]{\normalfont}{\raggedleft\large\scshape \chaptertitlename\ \thechapter}{10pt}{\Huge\bfseries\raggedright}
\titlespacing*{\chapter}{0pt}{4pt}{24pt}
\titleformat{\section}{\normalfont\Large\bfseries\raggedright\hyphenpenalty=10000\exhyphenpenalty=10000}{\thesection}{0.65em}{}
\titleformat{\subsection}{\normalfont\large\bfseries\raggedright\hyphenpenalty=10000\exhyphenpenalty=10000}{\thesubsection}{0.6em}{}
\NewDocumentCommand{\GPReserve}{s m}{%
  \par\penalty-100\relax
  \ifdim\pagegoal<\maxdimen
    \ifdim\dimexpr\pagegoal-\pagetotal\relax<#2\relax
      \IfBooleanF{#1}{\ifdim\pagetotal<\pagegoal\vfil\fi}%
      \penalty-10000\relax
    \fi
  \fi}
\makeatletter
\newcommand{\bookneedspace}[1]{\par\if@nobreak\else\GPReserve*{#1}\fi}
\makeatother
\pretocmd{\section}{\bookneedspace{6\baselineskip}}{}{}
\pretocmd{\subsection}{\bookneedspace{5\baselineskip}}{}{}
\BeforeBeginEnvironment{theorem}{\bookneedspace{4\baselineskip}}
\BeforeBeginEnvironment{lemma}{\bookneedspace{5\baselineskip}}
\BeforeBeginEnvironment{proposition}{\bookneedspace{5\baselineskip}}
\BeforeBeginEnvironment{corollary}{\bookneedspace{5\baselineskip}}
\BeforeBeginEnvironment{definition}{\bookneedspace{5\baselineskip}}
\BeforeBeginEnvironment{example}{\bookneedspace{5\baselineskip}}
\BeforeBeginEnvironment{remark}{\bookneedspace{5\baselineskip}}
\BeforeBeginEnvironment{warning}{\bookneedspace{5\baselineskip}}
\newcommand{\chapterfinish}{\par\vfill\cleardoublepage}
\makeatletter
\def\cleardoublepage{\clearpage\if@twoside\ifodd\c@page\else
 \hbox{}\thispagestyle{empty}\newpage\if@twocolumn\hbox{}\newpage\fi\fi\fi}
\renewcommand*\l@section{\@dottedtocline{1}{1.5em}{3.1em}}
\renewcommand*\@pnumwidth{2.6em}
\renewcommand*\@tocrmarg{3.8em}
\patchcmd{\l@chapter}{\penalty\@highpenalty}{\nobreak}{}{}
\makeatother
\definecolor{gpblue}{HTML}{173D57}
\definecolor{gpline}{HTML}{7CA2AD}
\definecolor{gpgreen}{HTML}{166154}
\newsavebox{\bookrunningbox}
\newcommand{\bookrunning}[1]{\sbox{\bookrunningbox}{\small\itshape\nouppercase{#1}}%
  \ifdim\wd\bookrunningbox>.91\textwidth
   \resizebox{.91\textwidth}{!}{\usebox{\bookrunningbox}}%
  \else\usebox{\bookrunningbox}\fi}
\newcommand{\R}{\mathbb R}
\newcommand{\F}{\mathbb F}
\newcommand{\hg}{\Hnil_{\mathrm g}}
\newcommand{\hr}{\Hnil_{0}}
\newcommand{\Ho}{\operatorname{Ho}}
\newcommand{\Top}{\mathbf{Top}}
\newcommand{\CP}{\mathbb{C}\mathrm{P}}
\newcommand{\cat}{\operatorname{cat}}
\newcommand{\chaptergoal}[2]{\par\medskip\begingroup
 \setlength{\parindent}{0pt}\setlength{\parskip}{4pt}%
 \noindent\begin{minipage}{\linewidth}
 {\color{gpline}\hrule height .65pt}\vspace{5pt}%
 \setlength{\parindent}{0pt}\setlength{\parskip}{3pt}%
 \textsf{\bfseries\color{gpblue}Aim}\enspace #1\par
 \textsf{\bfseries\color{gpblue}Main conclusion}\enspace #2\par
 \vspace{5pt}{\color{gpline}\hrule height .65pt}%
 \end{minipage}\par\endgroup\medskip}
\newcommand{\bibnote}[1]{\par\nobreak\smallskip{\small\color{gpblue}#1\par}}
\titleformat{\chapter}[display]{\normalfont}{\raggedleft\large\scshape\color{gpgreen}\chaptertitlename\ \thechapter}{8pt}{\huge\bfseries\color{gpblue}\raggedright}
\titlespacing*{\chapter}{0pt}{2pt}{18pt}
\idxlayout{totoc=true,unbalanced=true,columns=2,justific=raggedright,
 itemlayout=relhang,hangindent=10pt,subindent=18pt,subsubindent=26pt,
 initsep=7pt plus 5pt minus 3pt}
\newcommand{\gpPart}[2]{\cleardoublepage\refstepcounter{part}%
 \addcontentsline{toc}{part}{\thepart\space\space #1}\thispagestyle{empty}\null\vfill
 \begingroup\centering
 {\Large\scshape\color{gpgreen}Part \thepart\par}
 \vspace{8mm}{\huge\bfseries\color{gpblue}#1\par}\vspace{9mm}
 \begin{minipage}{.84\textwidth}\large #2\end{minipage}\par
 \endgroup\vfill\vfill\clearpage}

\newcommand{\gpDependencies}{%
\begin{tikzpicture}[every node/.style={font=\small,align=center},
 bx/.style={draw,rounded corners=2pt,inner sep=4pt,text width=46mm,draw=gpblue!78,fill=gpblue!3},>=Latex]
\node[bx,text width=56mm,fill=gpgreen!8,draw=gpgreen] (root) at (0,0) {Strict quotient\\\mbox{$\Hnil(X)\leq n$}};
\node[bx] (coal) at (-2.65,-1.55) {Primitive-faithful coalgebra\\\mbox{$\ell(C)\leq n$}};
\node[bx] (ganea) at (2.65,-1.55) {Marked Ganea section\\Theorem~\ref{gt:recognition}};
\node[bx] (cof) at (-2.65,-3.20) {Coordinated cofibrations\\level $n$};
\node[bx] (tate) at (2.65,-3.20) {Complete asymptotically\\Tate tower};
\node[bx] (open) at (-2.65,-4.85) {Coordinated open cover\\\mbox{$n+1$} members};
\node[bx] (forms) at (2.65,-4.85) {Local section descent\\with prescribed vertices};
\draw[<->] ([xshift=12mm]root.south west)--(coal.north);
\draw[<->] ([xshift=-12mm]root.south east)--(ganea.north);
\draw[<->] (coal)--(cof);
\draw[<->] (cof)--(open);
\draw[<->] (ganea)--(tate);
\draw[->] (ganea.east)--++(.32,0)|-(forms.east);
\draw[->] (open)--(forms);
\end{tikzpicture}%
}

\begin{document}
\frontmatter
\hypersetup{pageanchor=false}
\begin{titlepage}
\thispagestyle{empty}
\null\vspace*{12mm}
\begingroup\raggedright
{\color{gpgreen}\large\scshape Paul-Eug\`ene Parent\par}
\vspace{9mm}
{\color{gpblue}\fontsize{29}{35}\selectfont\bfseries
Geometric Presentations\\of Homology Nilpotency\par}
\vspace{5mm}
{\color{gpgreen}\rule{20mm}{1.2pt}\par}
\vfill
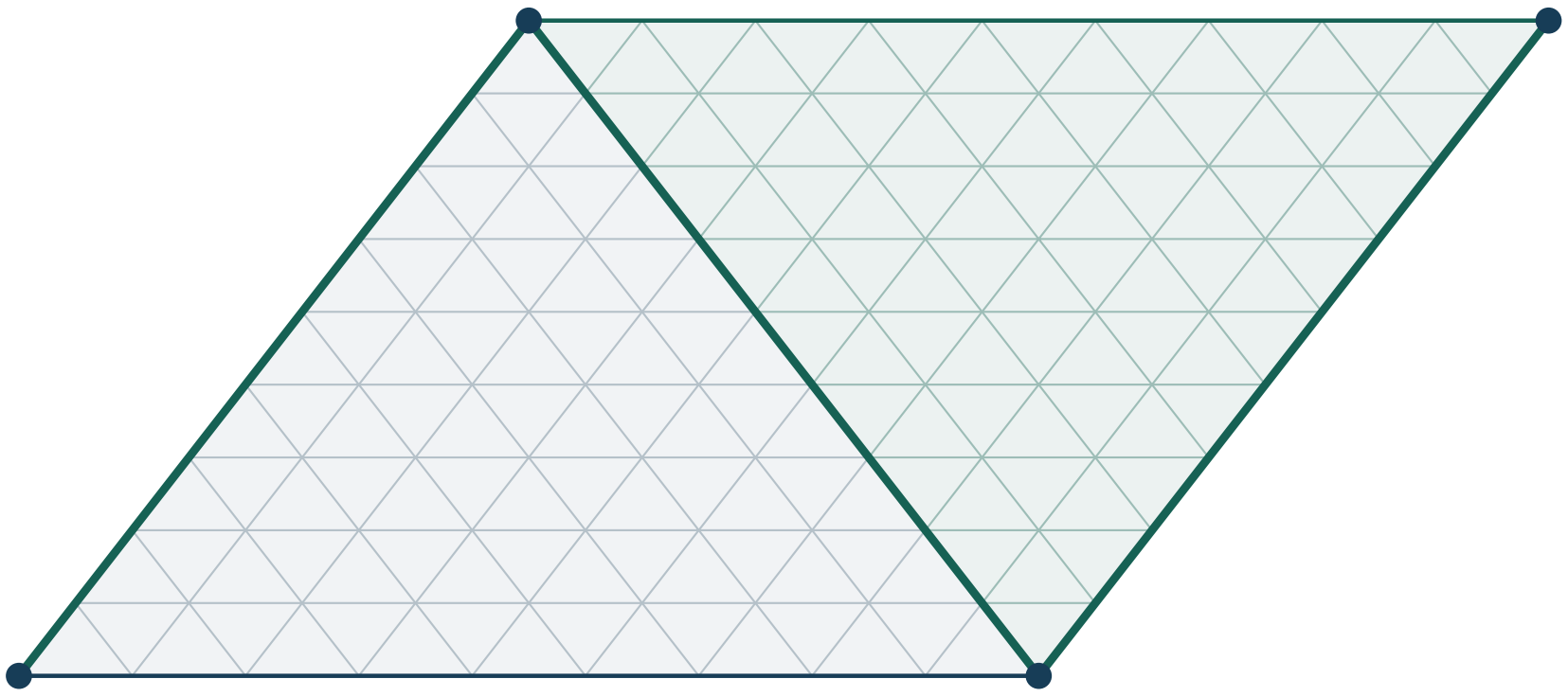
\begin{center}
\begin{tikzpicture}[x=1.13cm,y=1.13cm]
\coordinate (a) at (0,0);
\coordinate (b) at (3.15,4.05);
\coordinate (c) at (6.30,0);
\coordinate (d) at (9.45,4.05);
\fill[gpblue!6] (a)--(b)--(c)--cycle;
\fill[gpgreen!8] (b)--(c)--(d)--cycle;
\foreach \i in {1,2,...,8} {
 \pgfmathsetmacro{\x}{\i/9}
 \draw[gpblue!32,thin] ($(a)!\x!(b)$)--($(c)!\x!(b)$)
 ($(a)!\x!(c)$)--($(b)!\x!(c)$)
 ($(b)!\x!(a)$)--($(c)!\x!(a)$);
 \draw[gpgreen!42,thin] ($(b)!\x!(c)$)--($(d)!\x!(c)$)
 ($(b)!\x!(d)$)--($(c)!\x!(d)$)
 ($(c)!\x!(b)$)--($(d)!\x!(b)$);
}
\draw[line width=.85pt,gpgreen] (b)--(d)--(c);
\draw[line width=.85pt,gpblue] (a)--(b)--(c)--cycle;
\draw[line width=1.65pt,gpgreen] (a)--(b)--(c)--(d);
\foreach \i in {a,b,c,d} \fill[gpblue] (\i) circle (2.6pt);
\end{tikzpicture}
\end{center}
\vfill
{\color{gpblue}\large University of Ottawa\par}
\smallskip{\color{gpgreen}2026\par}
\endgroup
\end{titlepage}
\thispagestyle{empty}
\null\vfill
\begingroup\small
\setlength{\parindent}{0pt}\setlength{\parskip}{.85\baselineskip}
\textit{Geometric Presentations of Homology Nilpotency}

\label{edit:N96}\textcopyright\ 2026 Paul-Eug\`ene Parent

Department of Mathematics and Statistics\\
University of Ottawa\\
150 Louis-Pasteur Private\\
Ottawa, Ontario K1N 6N5, Canada\\
\href{mailto:pparent@uottawa.ca}{pparent@uottawa.ca}

We acknowledge the support of the Natural Sciences and Engineering
Research Council of Canada (NSERC), funding reference~149521.

2020 Mathematics Subject Classification: Primary 55P62;\\
Secondary 55M30, 55U35.

Typeset in \LaTeX.
\endgroup
\vspace*{8mm}\clearpage
\hypersetup{pageanchor=true}
\tableofcontents
\clearpage
\markboth{How to read this book}{How to read this book}
\pdfbookmark[0]{How to read this book}{reading-guide}
\section*{How to read this book}

A first course in algebraic topology suffices to begin Parts I and II.\label{rev:prereq} We use
cellular homology, the fundamental group, cup products and the
basic homotopy theory of CW complexes. The prologue and
Chapters~\ref{ch:01}--\ref{ch:03} develop the simplicial language
from the beginning. It is useful to keep the picture of two
overlapping hemispheres in mind when reading about realization.
The two open sets, their intersection, and both inclusion maps
all contribute to the answer. For a systematic account of
category the companion reference is \cite{CLOT2003}.

\paragraph{A first course.}\label{ed:routes}
Read the prologue and Chapters~\ref{ch:01}--\ref{ch:04}.
In Chapter~\ref{ch:05}, stop at Theorem~\ref{c05:gap} and compare
the rows of the table in Section~\ref{c05:summary}. Return to
Sections~\ref{c05:fourcells}--\ref{c05:all} with the cohomology
operations modulo three in hand. Read Theorem~\ref{c07:inequality} and the worked models of
Chapter~\ref{ch:08}. To follow the single-subset question directly,
go from Chapter~\ref{ch:05} to Theorem~\ref{c06:reading} with
Appendix~\ref{app:read} and Sections~\ref{appl:resolution} and~\ref{appl:concat}.
At each stop, ask where the two lifts must agree.

\paragraph{A comparison seminar.}
Begin by writing \eqref{c10:formula} on the board. For the inequality
use Chapter~\ref{ch:07} and the integral constructions of
Appendix~\ref{app:layerchapter}. For the equality start with
Theorems~\ref{q:thm:recognition} and~\ref{q:thm:coalgebra} of
Chapter~\ref{ch:09}. Take Proposition~\ref{c10:lower-prop} with
Appendix~\ref{app:layerchapter} and the pair $(g,\sigma)$ in
Section~\ref{c10:stage-map} with Appendix~\ref{app:coherentchapter}.
Now reread the relative rectification in
Proposition~\ref{c10:rectification}. Which choices does the
homotopy have to preserve?

\paragraph{The rational presentations.}
The main argument of Chapter~\ref{ch:11} can be read directly after Chapter~\ref{ch:08}. Its final wedge example also uses the formal case
(Example~\ref{q:ex:formal}) and Lemma~\ref{open:frame}.
Each strict witness ideal determines a class of Ganea sections.
Theorem~\ref{gt:recognition} identifies its image, and
Remark~\ref{gt:injectivity-question} asks when two ideals yield
the same class. Chapters~\ref{ch:12} and~\ref{ch:13} then develop
attachments, descent and open covers. Read the proof of
Theorem~\ref{geo:three-visions} in Chapter~\ref{ch:14} with
Table~\ref{tab:five-quantifiers} open. Chapters~\ref{ch:15} and
\ref{ch:16} use the presentations to calculate and to formulate
relative questions. Appendix~\ref{app:descent} treats coefficient
descent separately. Appendix~\ref{app:parameters} compares parameter
languages. The former uses faithfully flat descent and Reedy
frames, the latter relative mapping spaces and simplicial theories.

\paragraph{Finding a definition.}
The guide to \hyperref[book:notation]{notation and terminology}
begins on page~\pageref{book:notation}. The index leads back to the
definitions in the text. The annotated bibliography explains where each reference
enters the argument.
\chapterfinish
\chapter*{Introduction}
\addcontentsline{toc}{chapter}{Introduction}
\markboth{Introduction}{Introduction}
\label{book:introduction}\label{edit:N01}

Let $j:W\to X$ be a map. Suppose we have found a way of lifting
every integral homology class of $X$ to $W$, additively and in every
degree. Suppose also that $j$ has a homotopy section. Can we choose
a homotopy section which gives precisely the lifts we have found?

The question has an immediate answer when $j_*$ is an isomorphism.
Usually we are interested in a stage of a construction that is still
some distance from $X$. The kernel of $j_*$ can be large. An answer
then depends both on how the stage was built and on how the lifts
were chosen. The \hyperref[book:prologue]{prologue} on
page~\pageref{book:prologue} illustrates this problem using just
the fundamental class of a circle.

\label{edit:N02}A section always supplies a lift of each homology class. Our problem begins when
the lifts have already been chosen for a different reason. They come from
the chains of a particular family of disks in a short stage, and we ask whether a single section realizes
all of them there. We seek the least length at which the chains and the section
can be chosen together.

Length here counts the number of consecutive
pieces of a simplex that can contribute to a product. A simplex
of very high dimension can have length one. To obtain a homotopy
invariant we do the counting in a minimal Kan complex $K$ of $X$.
Every connected CW type has such a representative. We call the
union of its simplices of length at most $n$ the $n$th stage
$L_nK$.

\section*{The geometric question}

Let $W=L_nK$ and write $j_W:|W|\to |K|$ for the inclusion.
On this entire stage choose integral disks recovering the integral
homology of $K$. Inside their rational span choose a cocommutative
core that recovers rational homology. The core must satisfy a
persistence test at the first stage in which each of its chains
occurs. The integral disks determine a projector $P_{A,W}$ on
$H_*(|W|;\Z)$. We ask for one map $\sigma:|K|\to |W|$ with
\[
 j_W\circ\sigma\simeq\id,\qquad (\sigma\circ j_W)_*=P_{A,W}.
\]
The least possible $n$ is $\hg(X)$
(Definition~\ref{c04:def}). This is the formulation we use for
calculations and rational comparison.

Can the simplices specify the disks? The same levels admit a single ordinary subset
$Y\subseteq L_nK$ with no extra marking.
Chapter~\ref{ch:06} explains how to recover the disks from the
incidences of $Y$ in $K$.\label{rev:T01} A section into $|Y|$ must
still realize their projector on $H_*(|Y|;\Z)$. Only $K$ has to
be Kan. How much of a given solution can we retain?

The fundamental group can be arbitrary.
With the convention that a contractible space has category zero, one
has $\cat(X)\le\hg(X)$. For a circle and its rationalization the
values are
\[
              \hg(S^1)=1,\qquad \hg(K(\Q,1))=2.
\]
These values already warn us to state carefully the hypotheses of a
comparison with rationalization. More surprisingly, a finite simply
connected complex can have category two and require length three.
The proof in Chapter~\ref{ch:05} has to deal with \emph{every}
possible choice at length two.

\section*{A second way of measuring length}

Part~III uses an algebra of cochains in which products of
cocycles represent cup products. A minimal Sullivan model is such
an algebra retaining the rational homotopy type. How short can we
make its products by taking a quotient that preserves cohomology?

Let $M_X=(\Lambda V,d)$ be the minimal Sullivan model of a simply
connected rational space $X$ of finite type, and let
$\m=\Lambda^+V$. Its \emph{homology nilpotency} satisfies
$\Hnil(X)\le n$ precisely when a differential ideal $I\subset M_X$
has the two properties
\[
                 H^*(I)=0,\qquad \m^{n+1}\subseteq I.
\]
Thus $M_X\twoheadrightarrow M_X/I$ is a quasi\hyp{}isomorphism and
every product of $n+1$ positive-degree elements in the quotient
vanishes. The exponent counts factors, independently of their
cohomological degrees. We use the normalization in which a
contractible rational type has value zero. This is the specialization to $M_X^+$ of the homology nilpotency
of a differential ideal introduced by Carrasquel-Vera
\cite[Definition~20 and Proposition~21]{CV2015}.

The word \emph{quotient} is essential. For instance, the square-zero
algebra\label{edit:N30} $\Q\oplus(\Q a_2\oplus\Q z_2\oplus\Q b_3)$ with $dz=b$
models the rational two-sphere, but its minimal model
$(\Lambda(x_2,y_3),dy=x^2)$ has only one degree-two generator and
would have to cover two independent degree-two elements. The degree-two obstruction rules out a surjection onto this particular algebra. Minimizing over all
such algebras defines the weaker invariant $\nilh$.

\section*{Where the two questions meet}

For a simply connected CW type $X$ with finite-dimensional rational
homology in each degree, write $\hr(X)$ for the algebraic invariant
of its rational type. The central comparison of
Chapter~\ref{ch:10} is
\[
                 \boxed{\hr(X)=\hg(X_0)\le\hg(X)} .
\]
Here $X_0$ is the rationalization of $X$. The two signs in the
display have different proofs.\label{edit:N40} The inequality can be strict by
any prescribed positive integer. For each integer $a\ge1$, choose a prime $p$ and an integer
$d>a+1$.\label{rev:T02} Example~\ref{c10:gap} shows that the value for
$S^d\times(M_p^d)^a$, the product of a sphere with $a$ copies
of a Moore space, drops from $a+1$ to one under rationalization.

For the inequality we begin with an actual section and actual disks
at length $n$. Chapter~\ref{ch:07} shows that the corresponding
stage of the rational space is itself rational. The map to this
stage therefore factors through the rationalization of the source.
The resulting section realizes the required projector because we
can retain the image of the original rational core throughout the
construction of the new integral disks. This proves
Theorem~\ref{c07:inequality} without using a minimal Sullivan model.

For the equality there are two directions.\label{edit:N03}
Starting with the disks, we test a primitive at the first stage in
which it occurs. Persistence there implies that its Lie homology
class survives. Proposition~\ref{c10:lower-prop} then gives the
strict quotient bound. Going back from a quotient to the disks,
we must construct an actual subobject of chains. The dual of a strict quotient is a coalgebra in which the
primitive elements have a special property. A map comparing two
models need not preserve an embedded copy of that coalgebra.
Proposition~\ref{c10:rectification} constructs such a copy under
a length bound. Appendix~\ref{app:layerchapter} proves the facts
about the length filtration that this argument needs. Starting from a quotient, we have no section to transport.
Theorem~\ref{c10:agreement} constructs the section and chooses the
embedding of the disks together. Here the comparison with polynomial
forms in Appendix~\ref{app:coherentchapter} enters the proof.
The freedom to move the image of the rational core is essential to
this construction. Once chosen, the new projector is realized exactly
in the short stage.

Two ingredients deserve emphasis.\label{rev:introCPRW}
In Lemma~\ref{c10:model} and Section~\ref{app:choose} we apply
Theorem~A of Campos, Petersen, Robert-Nicoud and Wierstra
\cite{CPRW} to augmentation ideals. It gives a commutative
equivalence from an associative one for these nonunital
commutative algebras over $\Q$.

\label{rev:introB}Appendix~\ref{app:layerchapter} also gives two
results of independent interest. For any $1$-reduced Kan complex,
without minimality or finiteness assumptions, iterated cutting on
normalized rational chains gives a quasi-isomorphism
$C_r/C_{r-1}\to P_1^{\otimes r}$ for $r\ge1$, where $C_r$ denotes
chains on $L_rK$ and $P_1$ their positive part at length one
(Theorem~\ref{app:layers}). Concatenation identifies the underlying
graded coalgebra of chains with the tensor coalgebra on its
primitives (Proposition~\ref{app:cofree}). This last identification
does not assert compatibility with differentials.

\section*{The other presentations}

How can we use a given cell structure, open cover or fibration?
Parts~IV and~V identify the extra choices needed for each
description of the rational invariant. We call these choices
\emph{coordination}.\label{ed:lieintro} In particular, the coordinated
cofibrations and covers contain a filtered free Lie model in
their data. Proposition~\ref{geo:light-criterion} gives the cellular
criterion for existence before introducing the comparisons between
chosen representatives of the attaching maps. The independence of certain
homotopy classes has to be checked all the way to the final space.
The single-subset description and these presentations have equal
minima in the rational setting. They ask different questions about
a particular cover or a particular section.\label{ed:shared}
Figure~\ref{gt:fig-visions} shows how the choices are related.

Chapter~\ref{ch:foundations} compares cup-length, the Toomer
invariant, rational category and cone length. Cornea identifies the
least nilpotency of an augmented algebra model with rational cone
length. The comparison with strong category gives
\[
                   \nilh(X)=\Cl_0(X)=\operatorname{Cat}_0(X).
\]
The precise hypotheses are simply connected rational spaces of
finite type
\cite[Theorem~1.5, p.~98, and Proposition~3.6, pp.~107--108]{Cornea1994Topology}
\cite[Corollary~2, p.~837]{Cornea1994One}.
Strong~category minimizes the number of intrinsically contractible
open sets over representatives of the homotopy type, with one
subtracted from their number
\cite[Definitions~3.1 and~3.4, pp.~75 and~77]{CLOT2003}.

The distinction between $\nilh$ and $\Hnil$ is therefore geometric
as well as algebraic. The author's separating example
\cite[arXiv v1, Definition~11.3 and Proposition~11.4, p.~94;
Theorem~B.2, pp.~149--150]{Parent2026}, proved here in
Theorem~\ref{q:thm:gap-exact}, has
\[
                        \nilh(X)=3<4=\Hnil(X).
\]
Here we calculate the primitive that dies in the Lie model of the
displayed short algebra. We also interpret the gap in terms of open
sets. Four contractible members suffice on a suitable representative,
whereas a coordinated cover requires five
(Remark~\ref{open:four-versus-five}).

The low-level result of Corollary~\ref{q:cor:two-cones} gives
$\Hnil=\nilh=\catz$ whenever $\catz\le2$.
Thus three is the first possible value of $\nilh$ at which a gap can
occur. Corollaries~\ref{geo:level-two} and~\ref{geo:level-three}
give the corresponding geometric tests. At level three the terminal
test uses the second-layer classes and their relative Whitehead
products with primary spheres.

\label{edit:N04}The two gaps answer different questions. In Chapter~\ref{ch:05}
an ordinary section exists at level two but no pair of disk families
admits exact realization there, giving $\cat=2<3=\hg$, whereas
in Chapter~\ref{ch:15} a short algebra exists at level three but the
minimal source forces $\nilh=3<4=\Hnil$. Wedging the latter space
with a rational $17$-sphere removes the obstruction.

\section*{A running example}

The minimal Sullivan model of $\mathbb{CP}^{3}_{\Q}$ is
\[
 (\Lambda(x_2,y_7),d),\qquad dx=0,\quad dy=x^4.
\]
It maps surjectively and by a quasi\hyp{}isomorphism to
$\Q[x]/(x^4)$. The nonzero cohomology class $[x^3]$ gives the
opposite bound, so $\Hnil(\mathbb{CP}^{3}_{\Q})=3$.
\label{edit:N81}We can already see the coalgebra, the cell attachments and the open sets. The
charts will also lead us to a question. The intersection of two distinct standard
charts has the homotopy type of a circle. What happens when a new chart meets the
union of the preceding ones?

The dual of
$\Q[x]/(x^4)$ is a length-three coalgebra. A cellular description
starts with $S^2$, attaches a four-dimensional cell, and then a
six-dimensional cell. The four standard affine charts of
$\mathbb{CP}^{3}$ supply the principal open sets.
Section~\ref{open:CP3} constructs their spherical frames and the
comparison maps that make them a coordinated open cover.
Section~\ref{gt:examples} also constructs the marked Ganea
section and the corresponding complete Tate tower from the same
ideal $(y,x^4)$.

\label{rev:T03}Before comparing all these presentations, we can
isolate the question of a prescribed lift on a single circle.
In the prologue two loops give sections of the same map.
Which of them realizes the chosen projector, and where can we
see the difference?
\chapterfinish
\chapter*{Prologue. Two Loops and a Triangle}
\addcontentsline{toc}{chapter}{Prologue. Two Loops and a Triangle}
\label{book:prologue}\label{edit:N05}
\markboth{Prologue}{Two Loops and a Triangle}

Take a bouquet $W$ of circles, one circle $e_k$ for each nonzero
integer $k$. Give each circle an orientation. On the $k$th circle
let $j:W\to S^1$ have degree $k$. We will find two homotopy
sections of $j$ and decide which one realizes a given projection.

The first section $s$ goes once around $e_1$. The second section $t$
goes around $e_2$ and returns along $e_1$ in the opposite direction.
The composite $js$ has degree one. The degree of $jt$ is
$2-1=1$. Since degree classifies maps of the circle up to homotopy,
both composites are homotopic to the identity.

Let $u$ be the positive generator of $H_1(S^1;\Z)$. We use $e_k$
also for the corresponding homology class in the bouquet. Then
\[
     H_1(W;\Z)=\bigoplus_{k\ne0}\Z e_k,\qquad
          s_*u=e_1,\qquad t_*u=e_2-e_1.
\]
These are different answers. Their difference $2e_1-e_2$ is
nonzero because $e_1$ and $e_2$ are members of a basis. It maps
to zero because $j_*(e_k)=ku$.

Suppose we have already selected the first circle to carry the
homology of the target. The restriction of $j_*$ to $\Z e_1$ is an
isomorphism. Composing $j_*$ with the inverse of this restriction
defines an endomorphism
\[
              P\left(\sum_k a_ke_k\right)
                      =\left(\sum_k ka_k\right)e_1 .
\]
Every sum in this formula has finite support. The endomorphism fixes
$e_1$, has image $\Z e_1$, and satisfies $P^2=P$. In degree zero we
take the identity. Thus we have specified a projector on all of
homology. We can now test our two sections on the single element
$e_1$. We obtain
\[
       (s j)_*e_1=e_1=P(e_1),\qquad
       (t j)_*e_1=e_2-e_1\ne P(e_1).
\]
In fact $(s j)_*=P$ on the entire group, since both send $e_k$
to $ke_1$. To see exactly what the projector discards, write
\[
 z=\sum_{k\ne0}a_ke_k,\qquad
 z-Pz=\sum_{k\ne0,1}a_k(e_k-ke_1).
\]
The classes $e_k-ke_1$ for $k\ne0,1$ form a basis of $\ker j_*$.
The formula expresses every element of the kernel in
these classes, and the coefficient of $e_k$ recovers $a_k$
for each $k\ne0,1$.

For our two lifts only one of these relations matters.
The path going twice around $e_1$ and back along $e_2$ represents
$2e_1-e_2$. Its image in $S^1$ has degree zero. What would we
have to attach to $W$ to make this path contractible there?

\GPReserve*{17\baselineskip}
\section*{Where the difference goes}\label{edit:N86}

Attach an oriented triangle along the word $e_1e_1e_2^{-1}$. The
three vertices are all sent to the bouquet point. The arrows below
give the chosen orientations of the edges, before the vertices are
identified.
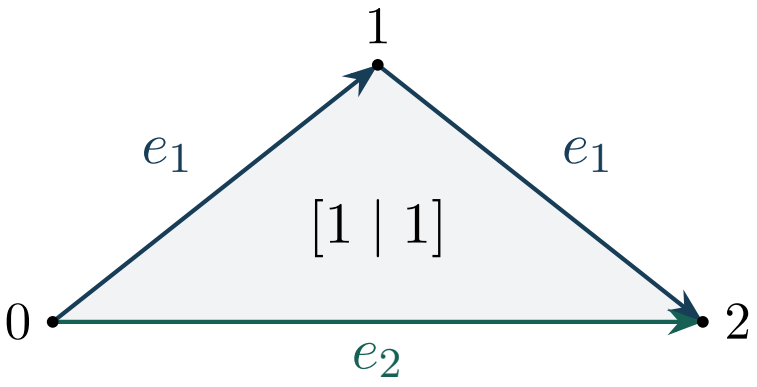
\begin{center}
\begin{tikzpicture}[>=Stealth,thick]
\coordinate (a) at (0,0);
\coordinate (b) at (2.15,1.7);
\coordinate (c) at (4.3,0);
\fill[gpblue!6] (a)--(b)--(c)--cycle;
\draw[gpblue,->] (a)--node[above left]{$e_1$}(b);
\draw[gpblue,->] (b)--node[above right]{$e_1$}(c);
\draw[gpgreen,->] (a)--node[below]{$e_2$}(c);
\node at (2.15,.62) {$[1\mid1]$};
\foreach \n/\pos/\val in {a/left/0,b/above/1,c/right/2}
 {\fill (\n) circle (1.1pt) node[\pos] {\small $\val$};}
\end{tikzpicture}
\end{center}
The boundary of the triangle is
\[
            \partial[1\mid1]=e_1-e_2+e_1=s_*u-t_*u .
\]
After attachment, the two classes agree. Moreover $j$ extends
across this triangle because its restriction to the boundary has
degree zero. In the enlarged space the two loops themselves are
homotopic, by moving across the disk from the two consecutive
edges to the direct edge and cancelling the return trip.

The other circles are still free. For example, $e_3-3e_1$
remains nonzero. A second triangle with consecutive edges $e_2,e_1$
and long edge $e_3$ has boundary $e_1-e_3+e_2$. Adding the two
boundaries gives $3e_1-e_3$. We can now read the general rule.
For each pair of nonzero integers $a,b$ attach a triangle
$[a\mid b]$ with oriented boundary
\[
  \partial[a\mid b]=e_b-e_{a+b}+e_a,
\]
where $e_0$ is the constant edge and represents zero in chains.
These relations imply $e_k=ke_1$ for every positive $k$ by induction.
Taking $b=-a$ gives $e_{-a}=-e_a$, so the relations account for
the whole kernel of $j_*$.

For a triple $a,b,c$, the sums $(a+b)+c$ and $a+(b+c)$ agree.
The four triangles used in the two additions fit together as
the faces of a tetrahedron. A zero entry repeats a position
and gives a degenerate simplex. We have begun to construct the
nerve of the group $\Z$.

The prescribed lift distinguishes $s$ and $t$ in the bouquet.
The first triangle alone makes their lifts agree in the enlarged
space. A length bound specifies where the comparison must be made.
To apply it we need to know exactly which faces a simplex has,
even when two of those faces trace the same loop.
\chapterfinish
\mainmatter
\gpPart{The Simplicial Language}{In the triangle of the prologue, two different sides trace the same loop. We begin by numbering the three positions so that we can tell those sides apart. We then ask which faces can contribute to a product and how much of this information survives geometric realization.\par\medskip\normalsize\textit{Prerequisites.} We use cellular homology, the fundamental group and cup products.}
\chapter{From Simplices to Spaces}\label{ch:01}

The triangle in the prologue has two sides which trace the same loop.
Its three vertices go to the basepoint. How can we keep track of all three
sides, their order, and the fact that two of them agree? We begin with
the three ways of including an edge in a triangle. We then allow the two
ends of an edge to come together and study what these operations do to
the space obtained by gluing the simplices. The last part of the chapter
returns to the two loops of the prologue.

\chaptergoal{Learn to pass from the faces of a simplicial set to a
cellular description of its realization.}{Every simplex is obtained in
a unique way by repeating positions in a nondegenerate simplex.
Consequently, the realization has one open cell for each nondegenerate
simplex, with attaching maps given by its faces.}

\section{The order of the vertices}\label{c01:order}

Give the vertices of a triangle the names $0,1,2$ and orient each
edge in the direction of increasing indices. For the moment the
vertices are distinct. There are three increasing inclusions of the
ordered pair $0,1$ into the ordered triple $0,1,2$. The most useful way
to number an inclusion is by the position it misses. If $x$ denotes the
triangle, we obtain
\[
 d_0x=x\langle1,2\rangle,\qquad d_1x=x\langle0,2\rangle,\qquad
 d_2x=x\langle0,1\rangle.
\]
Here $x\langle i,j\rangle$ denotes the edge from position $i$ to position $j$.
The oriented boundary traverses $d_2x$, then $d_0x$, and finally
$d_1x$ in the reverse direction. In the cellular chain group this gives
$d_0x-d_1x+d_2x$. In a space with a single vertex these three edges
will be loops. Retaining the positions is what allows us to say which
loop occurs twice.

There is a second operation. Starting with an edge $a$, repeat its
initial position to obtain a triangle $s_0a$. Alternatively, repeat
the final position to obtain $s_1a$. The ordered lists for the two
operations are $(0,0,1)$ and $(0,1,1)$. If $v$ is a vertex, write
$s_0v$ for the constant edge there. The faces of our two triangles
are obtained simply by deleting entries in the lists.
\[
\begin{array}{c|ccc}
 & d_0 & d_1 & d_2\\ \hline
 s_0a & a & a & s_0(d_1a)\\
 s_1a & s_0(d_0a) & a & a
\end{array}
\]
For example, $d_1a$ is the initial vertex of $a$ since deletion of
position $1$ leaves position $0$. This table will explain why the
two triangles contribute no cells of dimension two.

\subsection{The simplex category}\label{c01:delta}

A category consists of objects and, for each ordered pair of objects,
a collection of arrows from the first to the second. An arrow can be
followed by another when its target is the source of the second arrow.
Composition is associative, and each object has an identity arrow
acting as a unit on either side. We write $vu=v\circ u$ for $u$
followed by $v$. In the category of sets the arrows are functions. In
the category of spaces they are continuous maps. An ordered set itself
gives a category with one arrow $i\to j$ when $i\le j$ and none otherwise.
Composition in this last example expresses transitivity of the order.

\begin{definition}\label{c01:simplex-cat}
The \emph{simplex category}\index{simplex category} $\Delta$ has objects
\[
                       [m]=\{0<1<\cdots<m\},\qquad m\ge 0,
\]
and arrows all weakly increasing maps. The integer $m$ is the dimension
of the corresponding simplex, which has $m+1$ positions.
\end{definition}

We use two families of arrows. Their dimensions will usually be
understood from the source and target. The injection
$\delta^i\colon[m-1]\to[m]$ misses $i$, and the surjection
$\sigma^i\colon[m+1]\to[m]$ takes both $i$ and $i+1$ to $i$.
Explicitly,
\[
 \delta^i(j)=
 \begin{cases}j&j<i,\\j+1&j\ge i,\end{cases}
 \qquad
 \sigma^i(j)=
 \begin{cases}j&j\le i,\\j-1&j>i.\end{cases}
\]
In both cases $0\le i\le m$ and the first formula requires $m\ge1$.

\begin{lemma}\label{c01:epi-mono}
Every $\theta\colon[p]\to[m]$ factors uniquely as
\[
                  [p]\xrightarrow{\alpha}[r]
                       \xrightarrow{\beta}[m]
\]
with $\alpha$ surjective and $\beta$ injective. Every injection is a
composite of maps $\delta^i$, and every surjection is a composite
of maps $\sigma^i$, allowing empty composites.
\end{lemma}
\begin{proof}
List the values of $\theta$ as $b_0<\cdots<b_r$ without repetition.
There is only one possible choice for $\beta$, namely $\beta(i)=b_i$.
The equality $\theta(j)=b_{\alpha(j)}$ then determines $\alpha$.
For an injection omitting the value $i$, first regard it as a map
into the ordered complement of $i$, then include that complement by
$\delta^i$. For a surjection identifying $i,i+1$, first apply
$\sigma^i$ and then use the induced map on the shorter list. Iteration
terminates with an order-preserving bijection, which must be the
identity.
\end{proof}

A functor $F$ assigns to an object $A$ an object $F(A)$ and to an
arrow $u\colon A\to B$ an arrow $F(u)\colon F(A)\to F(B)$, respecting
identities and composition. This is the covariant convention.
A \emph{contravariant} functor reverses the arrows and satisfies
$F(vu)=F(u)F(v)$. The opposite category has the same objects with all
arrows reversed, so a contravariant functor on $\Delta$ is a covariant
functor on $\Delta^{\mathrm{op}}$. Our first use of contravariance
is very concrete. Restriction along an inclusion of an edge into a
triangle takes a triangle to an edge.

\begin{definition}\label{c01:sset}
A \emph{simplicial set}\index{simplicial set} is a functor
$T\colon\Delta^{\mathrm{op}}\to\mathrm{Set}$. We write $T_m=T([m])$
and call an element of $T_m$ an $m$-simplex. For an arrow
$\theta\colon[p]\to[m]$ put
\[
 \theta^*=T(\theta)\colon T_m\longrightarrow T_p,\qquad
 \theta^*x=x\langle\theta(0),\ldots,\theta(p)\rangle.
\]
The angle brackets record positions in $x$. Write
$d_i=(\delta^i)^*$ and $s_i=(\sigma^i)^*$ for the \emph{face}
and \emph{degeneracy} operators.\index{face operator}\index{degeneracy operator}
\end{definition}

For instance, the arrow with list $(0,0,2,2,2)$ selects the long edge
of a triangle and repeats its first position once and its last position
twice. Lemma~\ref{c01:epi-mono} says that every operation on a simplex
is a restriction to a face followed by repetitions. For an interval of
positions we use $x|_{[i,j]}$ or $x[i,j]$ as shorthand for
$x\langle i,i+1,\ldots,j\rangle$. For example, $x[0,2]$ is the
full triangle on the first three positions and $x\langle0,2\rangle$
is its long edge.

The functor law gives the following \emph{simplicial identities},
whenever all operators involved are defined.
\begin{equation}\label{c01:identities}
\begin{aligned}
 d_i d_j &= d_{j-1}d_i && (i<j),\\
 s_i s_j &= s_{j+1}s_i && (i\le j),\\
 d_i s_j &=
 \begin{cases}
 s_{j-1}d_i & i<j,\\
 \id & i=j\ \text{or}\ i=j+1,\\
 s_jd_{i-1} & i>j+1 .
 \end{cases}
\end{aligned}
\end{equation}
For the first identity, delete position $j$ and then position $i$.
If the smaller position is deleted first, the larger one has moved
down by one. For the second identity the larger index moves up by one
when the smaller position is repeated first. Equal indices give three
copies of a position on both sides. The last identity distinguishes
deletions before, within, and after the repeated pair. In particular,
each degeneracy operator is injective, with two specified left inverses.

A natural transformation between functors gives an arrow at each
object, making the squares associated with all arrows commute.
For simplicial sets $T,U$ this is a \emph{simplicial map}
$f\colon T\to U$, given by functions $f_m\colon T_m\to U_m$ satisfying
\[
 \begin{tikzcd}[column sep=large,row sep=large]
 T_m \arrow[r,"f_m"]\arrow[d,"\theta^*"'] & U_m\arrow[d,"\theta^*"]\\
 T_p \arrow[r,"f_p"'] & U_p .
 \end{tikzcd}
\]
It suffices to verify the squares for faces and degeneracies by
Lemma~\ref{c01:epi-mono}. We denote the resulting category by $\sSet$.
A simplicial subset $U\subseteq T$ consists of subsets $U_m\subseteq T_m$
closed under all faces and degeneracies. The subset generated by a
collection of simplices consists precisely of their restrictions with
arbitrary repetitions allowed.

\section{The standard simplex and its subobjects}\label{c01:standard}

To work with arbitrary simplicial sets it helps to have an object
that represents the choice of one simplex. Define the \emph{standard
simplicial $m$-simplex}\index{simplex@simplex!standard simplicial}
by
\[
             \Delta[m]_p=\operatorname{Hom}_{\Delta}([p],[m]).
\]
For $\theta\colon[q]\to[p]$, restriction takes $\alpha$ to
$\alpha\theta$. For example, $\Delta[1]_0$ consists of the two lists
$(0)$ and $(1)$, whereas $\Delta[1]_1$ has the three lists $(0,0)$,
$(0,1)$ and $(1,1)$. Thus the standard edge has three $1$-simplices.
Only one will give an open $1$-cell.

\begin{proposition}\label{c01:representable}
Evaluation at $\id_{[m]}$ gives a natural bijection
\[
            \operatorname{Hom}_{\sSet}(\Delta[m],T)
                        \ \cong\ T_m .
\]
\end{proposition}
\begin{proof}
Since $\alpha=\alpha^*\id_{[m]}$, a map with value $x$ on
$\id_{[m]}$ must send $\alpha$ to $\alpha^*x$. Conversely,
$\alpha\mapsto\alpha^*x$ commutes with every restriction by the functor
law. A map $T\to U$ carries this construction for $x$ to the same
construction for its image. Precomposing by the map of standard simplices
induced by $\theta\colon[p]\to[m]$ gives the construction for $\theta^*x$.
\end{proof}

This is the Yoneda lemma in the form used here. We denote the
corresponding map by $\widehat x\colon\Delta[m]\to T$. The image of
$\widehat x$ is the simplicial subset generated by $x$. Even for an
edge, the two endpoints of $\widehat x$ can agree. In general the map
$\widehat x$ can identify entire faces.

\subsection{Boundaries, horns, and fillings}

The injection $\delta^i$ induces a map
$\Delta[m-1]\to\Delta[m]$ by postcomposition. Its image $F_i$ consists
of those lists missing the value $i$. The boundary and the $i$th
horn are the simplicial subsets
\[
 \partial\Delta[m]=\bigcup_{j=0}^{m}F_j,\qquad
 \Lambda^i[m]=\bigcup_{j\ne i}F_j
 \quad(m\ge1).
\]
\index{horn}\index{simplex@simplex!boundary}
We set $\partial\Delta[0]=\varnothing$. A list is in the boundary exactly
when it omits some position in $[m]$. For $m=2$ the horn $\Lambda^1[2]$
consists of the edges $[0,1]$, $[1,2]$ and everything they generate.
Its map into $T$ amounts to a pair of edges $a,b$ such that
$d_0a=d_1b$. Extending this map across $\Delta[2]$ gives both the
third edge and a triangle with the prescribed two sides.

More generally, for $m\ge1$ a map $\partial\Delta[m]\to T$ amounts to a family
$x_j\in T_{m-1}$ satisfying
\[
                 d_i x_j=d_{j-1} x_i \qquad (m\ge2,\ i<j).
\]
For $m=1$ we choose the two endpoints freely. For $m\ge2$
the displayed equalities express agreement on pairwise intersections
of faces. Since simplicial subsets are defined degree by degree, this
agreement is sufficient to define the map on the whole union. For a
horn one keeps the same equations on the faces present. A filling
is an $m$-simplex having the indicated faces, by
Proposition~\ref{c01:representable}. Chapter~\ref{ch:02} will study the
effect of requiring all horns to have fillings.

\subsection{Constant and degenerate simplices}

The simplicial set $\Delta[0]$ has one simplex in each dimension.
A choice of a vertex $v$ of $T$ gives a map $\Delta[0]\to T$.
The image in dimension $m$ is the \emph{constant simplex} at $v$,
obtained by restriction along $[m]\to[0]$. A pointed simplicial set
has a specified vertex. A reduced simplicial set has exactly one
vertex, denoted by $*$. It is \emph{$1$-reduced} if in addition
its only edge is the constant edge. We use the same symbol $*$ for
the constant simplices at a basepoint.

A simplex $x\in T_m$ is \emph{degenerate}\index{simplex@simplex!degenerate}
if $x=s_i z$ for some $i$ and some $z\in T_{m-1}$. Otherwise it is
\emph{nondegenerate}. Every vertex is nondegenerate. In positive
dimension every constant simplex is degenerate. \label{old:N06-simplex}Repeating one position
of a nonconstant edge gives a degenerate triangle that is still
nonconstant. We will use both distinctions in measuring length.

If $V\subseteq T$ is a simplicial subset, form the quotient $T/V$
by collapsing $V$ to one point. More precisely, in each degree take
the pushout of sets $T_m\leftarrow V_m\to\{*\}$. The face and degeneracy
maps descend because they preserve $V$. Consider the simplicial sphere
\[
                    S^r_{\Delta}=\Delta[r]/\partial\Delta[r]
                    \qquad(r\ge1).
\]
It has a single vertex. In degree $r$ the class of $\id_{[r]}$ is
nondegenerate, since all lower-dimensional simplices are constant.
In degree $p>r$, every list surviving the collapse is a surjection
$[p]\to[r]$ and has a repeated entry. Its class is a degeneracy of
the top simplex. In particular, in $S^1_{\Delta}$ a nonconstant loop
has the same two endpoints, and in $S^2_{\Delta}$ a nonconstant
triangle has all three edges constant.

\begin{remark}\label{c01:ordered-vertices}
In an ordered simplicial complex a simplex is determined by its
vertices. To obtain a simplicial set from that complex, take all
weakly increasing lists whose distinct entries span a simplex of the
complex. The spheres above show what would go wrong with a description
by vertex lists for a general simplicial set. The notation
$x\langle i_0,\ldots,i_p\rangle$ selects positions in a specified simplex $x$.
Knowing the vertices of $T$ at those positions can lose the entire
simplex.
\end{remark}

\section{Removing repetitions and realizing a simplex}\label{c01:realization}

For the standard simplex it is easy to recognize which consecutive
positions are repetitions. In a reduced set $T$, all vertices coincide. To recognize
repetition there, we use the simplicial operators. Put
\[
       D(x)=\{i\in\{0,\ldots,m-1\}\mid x=s_i d_i x\},
                    \qquad x\in T_m.
\]
By \eqref{c01:identities}, $i\in D(x)$ is equivalent to $x$ being
in the image of $s_i$.

\begin{theorem}[Eilenberg--Zilber lemma]\label{c01:ez}
\index{Eilenberg--Zilber lemma}
For every $x\in T_m$ there is a unique surjection
$\alpha\colon[m]\to[r]$ and a unique nondegenerate $y\in T_r$ such that
$x=\alpha^*y$. The adjacent positions identified by $\alpha$ are
precisely those indexed by $D(x)$.
\end{theorem}
\begin{proof}
Repeatedly write a degenerate simplex as a degeneracy of a simplex
in one lower dimension. The process ends and the composite of the
surjections gives the required expression.

Suppose $x=\alpha^*y$ with $y$ nondegenerate. If $\alpha(i)=\alpha(i+1)$,
then $\alpha$ factors through $\sigma^i$, giving $i\in D(x)$.
For the converse let $x=s_i z$ and suppose that $\alpha(i)$ and
$\alpha(i+1)$ are distinct. These two values are consecutive by
surjectivity. There is an order-preserving section
$\beta\colon[r]\to[m]$ of $\alpha$ whose image contains both $i$ and
$i+1$. Choose these two representatives of their fibers and one
representative of each of the remaining fibers. Then
\[
              y=\beta^*x=(\sigma^i\beta)^*z .
\]
The map $\sigma^i\beta$ identifies two positions. Factoring it as in
Lemma~\ref{c01:epi-mono} makes $y$ degenerate, a contradiction.
Thus $D(x)$ determines $\alpha$. Starting at zero, $\alpha$ stays
constant at the steps in $D(x)$ and increases by one at the other
steps. Finally, for any section $\beta$ of this $\alpha$, one has
$y=\beta^*x$.
\end{proof}

One consequence will be useful for subsets. If $x\in U_m\subseteq T_m$,
then $d_i x$ also belongs to $U$. Hence $D(x)$ is the same whether
computed in $U$ or in $T$, and the nondegenerate simplex underlying
$x$ lies in $U$. Thus degeneracy in $U$ agrees with degeneracy in $T$.

\subsection{Barycentric coordinates}

The topological $m$-simplex is
\[
 \Delta^m_{\mathrm{top}}=
 \{(t_0,\ldots,t_m)\in\R^{m+1}\mid
           t_j\ge0,\ \textstyle\sum_jt_j=1\}.
\]
The entries are the barycentric coordinates. An arrow
$\theta\colon[p]\to[m]$ induces the affine map
$\theta_*\colon\Delta^p_{\mathrm{top}}\to\Delta^m_{\mathrm{top}}$
sending vertex $i$ to vertex $\theta(i)$. Its formula is
\[
                  (\theta_*t)_j=\sum_{\theta(i)=j} t_i .
\]
Thus $\delta^i_*$ inserts a zero and $\sigma^i_*$ adds two adjacent
coordinates. The equality $(\theta\eta)_*=\theta_*\eta_*$ follows
by summing first over the fibers of $\eta$ and then over those of
$\theta$.

\begin{definition}\label{c01:realization-def}
The \emph{geometric realization}\index{geometric realization}
of a simplicial set $T$ is the quotient space
\begin{equation}\label{c01:geom}
 |T|=\left(\coprod_{m\ge0} T_m\times\Delta^m_{\mathrm{top}}\right)
                  \big/\sim,\qquad
 (\theta^*x,t)\sim(x,\theta_*t).
\end{equation}
Each set $T_m$ is discrete. We write $[x,t]$ for a point of the
quotient and $\chi_x(t)=[x,t]$ for the map from the topological
simplex indexed by $x$.
\end{definition}

Every $x\in T_m$ initially has its own copy of the topological
$m$-simplex. The face relations glue the boundaries of the copies.
The degeneracy relations collapse a copy indexed by $s_i z$ onto the
copy indexed by $z$, adding the coordinates $t_i,t_{i+1}$. In particular
the two triangles on the edge $a$ at the start of the chapter both
collapse onto $a$. The collapse maps in their respective coordinates
are
\[
     (t_0,t_1,t_2)\longmapsto (t_0+t_1,t_2)
     \quad\text{and}\quad
     (t_0,t_1,t_2)\longmapsto (t_0,t_1+t_2).
\]
For a simplicial map $f\colon T\to U$, the formula
$|f|[x,t]=[f_m x,t]$ respects \eqref{c01:geom} by naturality and gives
a continuous map by the quotient topology. This makes realization a
functor to spaces.

\begin{example}[Realizing the standard simplex]\label{c01:real-standard}
The map $|\Delta[m]|\to\Delta^m_{\mathrm{top}}$ sending $[\theta,t]$
to $\theta_*t$ is continuous, with continuous inverse
$u\mapsto[\id_{[m]},u]$ by \eqref{c01:geom}. The boundary goes to
the locus where at least one coordinate is zero, and the $i$th horn
goes to the union of the faces $t_j=0$ for $j\ne i$. Under this
identification $|\widehat x|$ is precisely $\chi_x$.
\end{example}

\subsection{A point has a unique interior description}

Represent a point by $(x,t)$. First discard the zero coordinates and
restrict $x$ to the list of positions remaining. Then use
Theorem~\ref{c01:ez} to remove the degeneracies of this face, adding
the coordinates in each fiber of the surjection. The resulting pair
$(y,u)$ has $y$ nondegenerate and every coordinate of $u$ positive.
It is important to perform the second step even when $x$ was
nondegenerate. A face of a nondegenerate simplex can be degenerate,
as happens on the boundary of the top simplex of $S^2_{\Delta}$.

\begin{lemma}\label{c01:normal-point}
Each point of $|T|$ has exactly one representative $(y,u)$ with
$y$ nondegenerate and $u$ in the interior of its simplex.
\end{lemma}
\begin{proof}
The procedure just described uses the defining relations. We show
that it gives identical results on both sides of any one relation
$(\theta^*x,t)\sim(x,\theta_*t)$. Let $a$ include the ordered
support of $t$ into $[p]$, and let $b$ include its image under
$\theta$ into $[m]$. Since the entries of $t$ are nonnegative, this
image is exactly the support of $\theta_*t$. Write $\theta a=b c$
with $c$ surjective. After discarding zeros the two pairs become
\[
                 (c^*b^*x,v)\quad\text{and}\quad (b^*x,c_*v),
\]
where $v$ lists the positive entries of $t$. If $b^*x=\alpha^*y$
is its nondegenerate decomposition, then the corresponding decomposition
on the left is $(\alpha c)^*y$. Both procedures therefore give
$(y,\alpha_*c_*v)$. The result is unchanged along any chain of relations,
and a pair already in the indicated form is fixed by the procedure.
\end{proof}

\section{Cells, quotients, and cylinders}\label{c01:cells}

The preceding lemma describes $|T|$ as a set. To use the cellular
methods of algebraic topology we need to identify the topology as well.
For $r\ge0$, let $T^{(r)}$ denote the simplicial subset generated by
the simplices in dimensions at most $r$. We call it the \emph{$r$-skeleton}
and set $T^{(-1)}=\varnothing$.\index{skeleton!simplicial}
It usually has simplices in every positive dimension. By
Theorem~\ref{c01:ez} its membership test is that the underlying
nondegenerate simplex have dimension at most $r$.

\begin{theorem}[Cell structure of the realization]\label{c01:cw}
Let $N_r(T)$ be the set of nondegenerate $r$-simplices of $T$.
Then $|T|$ is a CW complex, with one open $r$-cell for each
$x\in N_r(T)$ and characteristic map $\chi_x$. Its $r$-skeleton
is $|T^{(r)}|$. A simplicial inclusion $U\subseteq T$ realizes as
the inclusion of a CW subcomplex.
\end{theorem}
\begin{proof}
For each $r$, glue a copy of $\Delta^r_{\mathrm{top}}$ for each
$x\in N_r(T)$ to the space constructed up to dimension $r-1$.
On the $i$th face use $\chi_{d_i x}$, where in the degenerate case
this means the map through its underlying nondegenerate simplex.
The face identities give agreement on intersections. Equivalently,
the gluing in dimension $r$ is described by the square
\[
\begin{tikzcd}[column sep=large,row sep=large]
 \displaystyle\coprod_{x\in N_r(T)}\partial\Delta^r_{\mathrm{top}}
     \arrow[r]\arrow[d,hook] &
             \lvert T^{(r-1)}\rvert\arrow[d]\\
 \displaystyle\coprod_{x\in N_r(T)}\Delta^r_{\mathrm{top}}
     \arrow[r] & \lvert T^{(r)}\rvert.
\end{tikzcd}
\]
This is a pushout square. In fact, Lemma~\ref{c01:normal-point}
shows that the gluing gives the stated set of points. For the
topology, a map out of the lower right space is continuous exactly
when it is continuous after composition with all $\chi_z$ for
$z$ in $T^{(r)}$, by the quotient definition. Each $\chi_z$ factors
through a characteristic map for a nondegenerate simplex by the
affine map of a surjection. Thus it suffices to test on the old space
and the indicated copies of $\Delta^r_{\mathrm{top}}$, as required.

Every characteristic map has image in a finite union of cells, since
a simplex has only finitely many faces and each degenerate face
factors through one of lower dimension. The topology of $|T|$ is the weak topology with respect
to all the characteristic maps by the same quotient argument. This
proves the CW assertion. The nondegenerate simplices of $U$ stay
nondegenerate in $T$ and their attaching maps take values in the
cells of $U$. They form a subcomplex with its CW topology, which is
the subspace topology by the subcomplex theorem for CW complexes.
\end{proof}

The maps $\chi_x$ can identify points on the boundary of their
domains. A one-cell can have both endpoints at the same vertex, and
the attaching map of a two-cell can traverse one edge twice. Both
features occur in the same example at the end of the chapter.

\begin{corollary}\label{c01:quotients}
For a nonempty simplicial subset $U\subseteq T$,
\[
                  |T/U|\cong |T|/|U|.
\]
For $r\ge1$, one has
\[
  |S^r_{\Delta}|\cong S^r,\qquad
  |T^{(r)}|/|T^{(r-1)}|\cong\bigvee_{x\in N_r(T)}S^r
\]
when $T$ has a vertex. An empty wedge here means a point.
\end{corollary}
\begin{proof}
A continuous map on $|T|$ constant on $|U|$ gives maps on the
topological simplices in $T/U$ by using its given values on all
uncollapsed simplices and the common constant on the collapsed ones.
These maps respect \eqref{c01:geom}. Conversely, a map on $|T/U|$
pulls back to a map constant on $|U|$. This proves the first assertion
by the quotient property in both directions. Collapsing the boundary
of the standard topological $r$-simplex gives $S^r$. In the pushout
of Theorem~\ref{c01:cw}, collapsing the previous skeleton makes
exactly this identification for every new cell, with a common
basepoint.
\end{proof}

\begin{example}[Two small spheres]\label{c01:spheres}
The realization of $S^1_{\Delta}$ is the interval with its endpoints
identified. An explicit homeomorphism to the unit circle sends
$(t_0,t_1)$ to $\exp(2\pi\sqrt{-1}\,t_1)$. Its one vertex and one
open edge give the familiar CW structure. For $S^2_{\Delta}$ the
closed triangle has its entire boundary collapsed. The interior
is an open disk and the collapsed boundary is the point at infinity
in its one-point compactification. This sphere has a vertex and a
single open two-cell. In particular its cellular boundary vanishes
although the space was built from an oriented triangle with three
face operators.
\end{example}

\subsection{A cylinder formed by simplices}

An ordinary homotopy of continuous maps uses the product with the
interval. The simplicial counterpart uses the product with $\Delta[1]$.
The product of simplicial sets is formed in every dimension by
$(T\times U)_m=T_m\times U_m$ with simultaneous restrictions. A pair
$(x,y)$ is degenerate exactly when $D(x)\cap D(y)$ is nonempty.
A common repetition at $i$ expresses the pair as
$s_i(d_i x,d_i y)$. The converse follows by projection.

\begin{proposition}\label{c01:prism}
The projections identify $|\Delta[m]\times\Delta[1]|$ with
$\Delta^m_{\mathrm{top}}\times[0,1]$. A triangulation of this prism
has one top simplex for each $0\le i\le m$, with vertices in order
\begin{equation}\label{c01:prism-vertices}
 (0,0),\ldots,(i,0),(i,1),\ldots,(m,1).
\end{equation}
\end{proposition}
\begin{proof}
A simplex in the product is a pair of weakly increasing lists, hence
a chain of pairs in the coordinatewise order. Nondegeneracy says that
successive pairs are distinct. Every strict chain extends to a maximal
one by inserting any missing unit steps and endpoints. A maximal
chain moves from the bottom to the top exactly once, which gives
\eqref{c01:prism-vertices}.

Let $t=(t_0,\ldots,t_m)$ and let $u$ be the height in the interval.
Divide $[0,1]$ consecutively into pieces of lengths $t_0,\ldots,t_m$
and cut once more at $1-u$. Give the vertex $(j,0)$ the length of
the part of the $j$th piece below the cut and $(j,1)$ the length
above it. These numbers have sum one and their positive support
lies on a chain of the displayed form. The projections have coordinates
$t$ and $(1-u,u)$. Conversely, on a chain the bottom weights must
come first and have sum $1-u$, so the lengths just found are forced.
Zero lengths disappear under the face relations, proving uniqueness
even when the cut is an endpoint. Thus the projection map is a continuous
bijection from a finite CW complex to a Hausdorff space and is a
homeomorphism.
\end{proof}

For $m=1$ this gives the two triangles in a square separated by
the diagonal from $(0,0)$ to $(1,1)$. The two coordinates each repeat
one position of the edge. The repeated positions are different, so
both triangles are nondegenerate in the product.

\begin{corollary}\label{c01:cylinder}
For every simplicial set $T$ there is a natural homeomorphism
\[
                    |T\times\Delta[1]|\ \cong\ |T|\times[0,1].
\]
\end{corollary}
\begin{proof}
The forward map is induced by the projections. For its inverse,
use the inverse from Proposition~\ref{c01:prism} on the prism of each
$x\in T_m$, followed by $|\widehat x\times\id|$. The prism
homeomorphisms commute with order maps on the first factor because
their forward maps are induced by the projections. Hence these
inverses agree on every identification defining $|T|$. They give
a continuous map on $|T|\times[0,1]$, since taking the product with a
locally compact Hausdorff space preserves quotient maps. The two
composites are identities on the individual prisms, and these cover
both spaces.
\end{proof}

The last topological fact can be seen directly from the compact-open
adjunction. A map $X\times[0,1]\to Z$ corresponds to the map taking
$x$ to the path $u\mapsto f(x,u)$ in $Z$. Continuity of either
description implies continuity of the other, by compactness on the
subbasic sets of the compact-open topology and continuity of evaluation.
Continuity in the path space description can be tested after a quotient
map onto $X$. This proves the quotient assertion used in the corollary.
Chapter~\ref{ch:03} will treat products more generally.

\section{One vertex and many loops}\label{c01:nerve}

In the \emph{nerve}\index{nerve!of a category} of a small category
$\mathcal C$, the $m$-simplices are strings of $m$ composable arrows
\[
            c_0\xrightarrow{g_1} c_1\xrightarrow{g_2}
                         \cdots\xrightarrow{g_m} c_m .
\]
The string determines a functor $[m]\to\mathcal C$. It sends a longer
interval $i\le j$ to the composite along that interval and the identity
at $i$ to the identity of $c_i$. Restricting the functor along an order
map gives the simplicial operators. This description explains why
deleting an intermediate object composes two successive arrows and
repeating an object inserts an identity. The nerve of the category
$[m]$ is $\Delta[m]$.

View a group $G$ as a category with one object and arrows labeled
by $g\in G$. We write the product in order of traversal, so the
composite of $g$ followed by $h$ carries the label $gh$. Write $BG$
for this nerve, reserving $|BG|$ for its realization when the distinction
matters.\index{nerve!of a group}\index{classifying space}
There is one vertex, and $(BG)_m=G^m$ in positive dimensions.
The face maps on a word $w=[g_1\mid\cdots\mid g_m]$ are
\begin{equation}\label{c01:groupfaces}
\begin{aligned}
 d_0 w &= [g_2\mid\cdots\mid g_m],\\
 d_i w &= [g_1\mid\cdots\mid g_i g_{i+1}\mid\cdots\mid g_m]
                  && (0<i<m),\\
 d_m w &= [g_1\mid\cdots\mid g_{m-1}].
\end{aligned}
\end{equation}
The degeneracy $s_i$ inserts the identity after the first $i$ letters.
Thus $w$ is nondegenerate precisely when all its entries are different
from the identity. Each word is uniquely determined by its consecutive
edges, and its restriction to positions $i<j$ is the edge with label
$g_{i+1}\cdots g_j$.

\begin{example}[The triangle of a product]\label{c01:product-triangle}
The simplex $[g\mid h]$ has the following restrictions, where the
numbers denote positions before gluing.
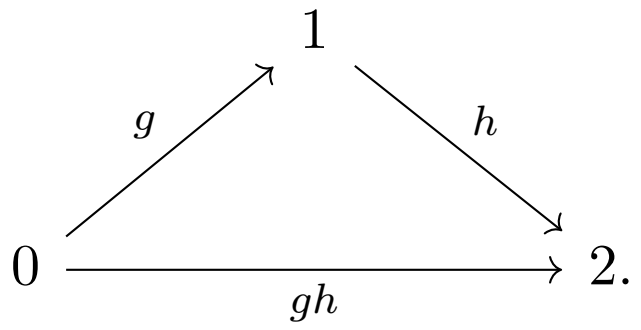
\[
\begin{tikzcd}[column sep=large,row sep=large]
 & 1 \arrow[dr,"h"] & \\
 0 \arrow[ur,"g"] \arrow[rr,"gh"'] && 2 .
\end{tikzcd}
\]
Suppose $g\ne1$ and $h=g^{-1}$. The edge $[gh]$ is then constant
while the triangle is nondegenerate. Its characteristic map gives a
nullhomotopy of the path $[g]$ followed by $[g^{-1}]$. This illustrates
the difference between the edge $[g^{-1}]$ and the reverse traversal
of $[g]$. They are paths with the same homotopy class in $|BG|$,
but when $g^{-1}\ne g$ their interiors are in distinct open cells.
\end{example}

\begin{proposition}\label{c01:bgtype}
The realization $|BG|$ is a $K(G,1)$. The loop $[g]$ represents the
element $g$ of its fundamental group.
\end{proposition}
\begin{proof}
Its $1$-skeleton is a bouquet with a loop $u_g$ for each $g\ne1$.
Put $u_1=1$. By \eqref{c01:groupfaces}, the attaching maps of the
two-cells give exactly the relations $u_g u_h=u_{gh}$ for $g,h\ne1$,
and the same relations with an identity entry hold automatically.
Van Kampen's theorem and cellular approximation therefore identify
$\pi_1(|BG|)$ with $G$. The assignments $u_g\mapsto g$ and
$g\mapsto u_g$ are inverse homomorphisms.

To compute higher homotopy, give $(EG)_m=G^{m+1}$ the operators which
delete and repeat entries. There is a simplicial map $EG\to BG$ with
formula
\[
 (v_0,\ldots,v_m)\longmapsto
      [v_0^{-1}v_1\mid v_1^{-1}v_2\mid\cdots\mid v_{m-1}^{-1}v_m].
\]
For example, deleting $v_i$ in the interior changes the adjacent
differences to their product, as required. A lift of a word is
determined by the value of $v_0$, since $v_i=v_{i-1}g_i$.
Adjacent entries in the lift agree exactly at the identity letters
of the word.

We identify $|EG|$ with the universal covering space of $|BG|$.
This covering exists by the CW structure. Label its vertices by
elements $v\in G$ using lifts of loops starting at a fixed vertex
over the basepoint. A lift of the edge $[g]$ starting at $v$ ends
at $vg$, with our convention on multiplication. A characteristic
simplex lifts uniquely once its first vertex is prescribed, since
its domain is contractible. The other vertices must be the successive
products above. Restricting or repeating positions in the lifted
simplex gives the lift indexed by the restricted or repeated list,
by uniqueness of lifting. We thus have a continuous map from $|EG|$
onto the universal cover which identifies each open cell with a
unique lifted open cell. It is a homeomorphism because the cover
has the lifted CW structure, and in both spaces the same lifted
characteristic maps test continuity by the weak topology.

Finally $|EG|$ contracts to the vertex $1$. With $0\le u\le1$ the
formula is
\[
 \big[(v_0,\ldots,v_m),t\big]\longmapsto
 \big[(1,v_0,\ldots,v_m),(u,(1-u)t_0,\ldots,(1-u)t_m)\big].
\]
Deleting a zero coordinate or adding coordinates corresponding to a
repetition in the original tuple commutes with the formula. It gives
a continuous homotopy by the quotient property for cylinders. At
$u=0$ it is the identity by the first face relation, and at $u=1$
it is constant. Higher homotopy groups are preserved under passage
to the cover, so they vanish.
\end{proof}

\subsection{The two circles of the prologue}

Write $\Z$ additively and put $e_k=[k]$ for $k\ne0$. The simplicial
subset $Y\subset B\Z$ generated by $[1]$ is isomorphic to
$S^1_{\Delta}$. Its nonconstant simplices are lists of zeros with
a single entry equal to $1$. In dimension $m\ge1$ the position of
this entry is precisely the step at which an order-preserving
surjection $[m]\to[1]$ changes value. This describes the isomorphism
in every degree. By Proposition~\ref{c01:bgtype} the inclusion
$|Y|\to|B\Z|$ induces the isomorphism $\Z\to\Z$ sending $1$ to $1$.
Both spaces have vanishing higher homotopy groups. Whitehead's theorem
makes the inclusion a homotopy equivalence.

Now compare $Y$ with the full $1$-skeleton. Its realization
$W=|(B\Z)^{(1)}|$ has a circle for every $k\ne0$. Composing the
inclusion of $W$ in $|B\Z|$ with a homotopy inverse of $|Y|\to|B\Z|$
gives a map $W\to S^1$ of degree $k$ on the $k$th circle, as in the
prologue. The attaching loop of $[1\mid1]$ is $e_1 e_1 e_2^{-1}$ in
path notation. Its homology class in $W$ is $2e_1-e_2$. In general,
with $e_0=0$ in homology, the corresponding class for $[a\mid b]$
is $e_a+e_b-e_{a+b}$. \label{r3:edges}In the quotient $H_1(|B\Z|)$ these
classes vanish. Write $\bar e_k$ for the image of $e_k$. Taking
$b=1$ gives $\bar e_{k+1}=\bar e_k+\bar e_1$. Thus $\bar e_k=k\bar e_1$
even for negative $k$. The map $\bar e_k\mapsto k$ shows that $\bar e_1$ has infinite order.

The edge $[1]$ already illustrates why ordered positions matter.
\label{edit:N06}Its endpoints coincide, yet it is nonconstant. In
Section~\ref{c04:length} we shall measure length by testing whether
the restriction to an interval is constant. Looking only at its
endpoints would give the wrong answer here.

The small circle and $B\Z$ realize the same homotopy type. Which
incidences survive in the small circle when the nerve supplies a
filling?\label{edit:N07} Both consecutive sides of $[1\mid1]$ belong
to $Y$. They form a horn. Every triangle in $Y$ is degenerate, so
our first table gives at least one constant consecutive side.
Thus the horn still exists in $Y$ but its filling is lost.
Chapter~\ref{ch:02} explains the role of such fillings. In
Chapter~\ref{ch:04} we shall use precisely the faces that remain
in a subset, even when the ambient complex supplies more.

For a systematic account of the
simplicial constructions in this chapter see \cite[Chapter~I]{GoerssJardine}.
\chapterfinish
\chapter{Kan Complexes and the Homotopy Category}\label{ch:02}

The inclusion of the one-edge circle into $B\Z$ induces a homotopy
equivalence on realization. Can we draw an arrow in the other direction
by assigning a simplex of the circle to each simplex of $B\Z$?
The answer is already contained in the triangle $[1\mid 1]$.
We shall start with that triangle, develop a way of computing maps up to
homotopy, and then determine how much freedom to choose simplices remains
in a minimal Kan complex.

\chaptergoal{Learn to make a geometric construction in a fixed simplicial
model while testing a section up to homotopy.}{Realization and the
singular functor identify the two homotopy categories. Within each weak
homotopy type, the minimal Kan complexes are all isomorphic as simplicial
sets.}

\section{Why arrows have to be inverted}\label{c02:localization}

Let $C=\Delta[1]/\partial\Delta[1]$, with its nondegenerate edge $e$.
Write $u:C\hookrightarrow B\Z$ for the map taking $e$ to $[1]$.
We know from Chapter~\ref{ch:01} that $|u|$ is a homotopy equivalence.
Suppose $f:B\Z\to C$ is a simplicial map. For every integer $a$,
the two consecutive edges of $[a\mid a]$ have the same image under $f$.
Each two-simplex of $C$ is degenerate, so at least one of its two
consecutive edges is constant. Hence $f([a])$ is constant for every
$a$. A nonconstant simplex of $C$ is a degeneracy of $e$, with $e$
occurring as one of its consecutive edges. It follows that $f$ is
constant. In particular, a homotopy inverse of $|u|$ cannot be obtained
by realizing a simplicial map from $B\Z$ to $C$.

This example separates three questions. Is there an inverse to $u$
as a simplicial map? Is there a simplicial map back whose composites
are homotopic to the respective identities? Does the realization have
a homotopy inverse? In this example only the third question has a
positive answer. We want to calculate such inverses while continuing
to work with simplicial objects.

\subsection{The equivalences we use}

For spaces we use compactly generated spaces, with products and mapping
spaces taken in that category. A continuous map $h:X\to X'$ is a
\emph{weak homotopy equivalence}\index{weak homotopy equivalence}
if it induces a bijection on path components and isomorphisms
\[
       h_*:\pi_m(X,x)\longrightarrow\pi_m(X',h(x))
       \qquad (m\geq 1)
\]
at every basepoint. For spaces of CW type, Whitehead's theorem identifies
these maps with homotopy equivalences. We call a simplicial map $v$ a
\emph{weak equivalence} if $|v|$ is a weak homotopy equivalence.
Realizations are CW complexes, so $|v|$ then admits a continuous
homotopy inverse. An isomorphism in ordinary integral homology alone
need not give a weak equivalence. For example, on the bouquet of
two circles the map of loops $a\mapsto a$, $b\mapsto b^2ab^{-1}a^{-1}$
induces the identity in homology. To see that its image on $\pi_1$ is
proper, send $a$ to $(12)$ and $b$ to $(123)$ in the symmetric group
on three letters. These permutations generate the group, while
$b^2ab^{-1}a^{-1}$ goes to the identity.

A simplicial homotopy\index{homotopy@homotopy!simplicial} between
$f_0,f_1:T\to U$ is a map
\[
             H:T\times\Delta[1]\longrightarrow U
\]
restricting at the two endpoints to $f_0,f_1$, in that order.
For a simplicial subset $D\subseteq T$, the homotopy is \emph{relative
to $D$} if its restriction to $D\times\Delta[1]$ factors through the
projection to $D$. On realization this is an ordinary homotopy,
relative to $|D|$ in the second case. Here we use the prism
homeomorphism $|T\times\Delta[1]|\cong |T|\times[0,1]$ of
Chapter~\ref{ch:01}.

An oriented simplicial interval has only one direction. For example,
there is a homotopy from vertex $0$ to vertex $1$ in $\Delta[1]$,
and there is no edge from $1$ to $0$. In a general target a single
simplicial homotopy therefore need not define a symmetric relation.
Filling triangles will remedy this difficulty.

\subsection{Localization}

A category $\mathcal C$ equipped with a class of arrows $W$ has a
\emph{localization}\index{localization!of a category}
$\mathcal C[W^{-1}]$. Its defining property is the following.
The functor $\gamma:\mathcal C\to\mathcal C[W^{-1}]$ makes every
member of $W$ invertible. Any functor out of $\mathcal C$ with this
property factors uniquely through $\gamma$, with the usual allowance
for a natural isomorphism if a different model of the localization is
used. One can think of adjoining an inverse symbol for every $w\in W$,
forming finite strings of composable arrows, and imposing the
composition laws and the two inverse identities. Below we obtain
ordinary sets of morphisms for the categories used here.

We write $\Ho(\sSet)$ and $\Ho(\Top)$ for the localizations at the weak
equivalences.\index{homotopy category}
For example, a diagram
\[
                  T\xleftarrow{\ w\ }T'\xrightarrow{\ f\ } U,
                  \qquad w\in W,
\]
gives the morphism $\gamma(f)\gamma(w)^{-1}$ from $T$ to $U$.
The inverse of $\gamma(w)$ is taken in the localized category.

Homotopic maps give equal arrows in the localization. The
projection $p:T\times\Delta[1]\to T$ is a weak equivalence, and
both end inclusions become $\gamma(p)^{-1}$. Composing with $H$
proves the assertion. The proof for spaces uses the ordinary
cylinder. It follows in particular that homology, in any fixed
coefficients, can be applied to the arrows of either homotopy category.
For a map represented by the preceding diagram the answer is
$f_*w_*^{-1}$.

\section{Horns and the Kan condition}\label{c02:kan}

\begin{definition}\label{c02:kan-def}
A map $p:E\to B$ of simplicial sets is a \emph{Kan fibration}
\index{Kan fibration} if, for $m\geq1$ and $0\leq i\leq m$, every
commutative square of the form
\[
 \begin{tikzcd}
   \Lambda^i[m]\arrow[d,hook]\arrow[r] & E\arrow[d,"p"]\\
   \Delta[m]\arrow[r]\arrow[ur,dashed] & B
 \end{tikzcd}
\]
has a diagonal filling both triangles. A \emph{Kan complex}
\index{Kan complex} is a simplicial set $K$ for which $K\to *$ is
a Kan fibration. We call such an object \emph{fibrant}.
\end{definition}

The horn $\Lambda^i[m]$ contains the faces with indices different
from $i$. A filling supplies both the missing face and a simplex
with the completed boundary. Prescribing the missing face as well
would be a much stronger demand. For instance, a map from the
boundary of a triangle to a Kan complex may represent a nontrivial
loop and then admits no filling.

\subsection{Composing edges}

In a Kan complex take edges $a:x\to y$ and $b:y\to z$. They specify
a horn $\Lambda^1[2]$. The remaining edge of a filling is an edge
from $x$ to $z$ homotopic in the realization to the path that first
traverses $a$ and then $b$. We write the product in this order.
For a horn $\Lambda^0[2]$ we know the edges $01$ and $02$.
With $01=a$ and $02$ constant at $x$, the missing edge goes from
$y$ back to $x$. The triangle contracts the path formed by the
two edges. These two operations replace a finite zigzag of edges by
a single edge with the same endpoints in the same path class.

The circle $C$ fails the Kan condition because the horn made of
$e$ followed by $e$ cannot be filled. The nerve of a group behaves
quite differently.

\begin{example}[The nerve of a group]\label{c02:nerve}
For a group $G$ written multiplicatively, the three edges of a
triangle in $BG$ satisfy
\[
                         g_{02}=g_{01}g_{12}.
\]
Any two determine the third and the triangle itself. In higher
dimensions a simplex is determined by its consecutive edges.
For $m\geq 3$ the horn contains all edges. When $m\geq4$ it contains
every triangle as well, so the relations on the edges are already
satisfied. When $m=3$, write $a=g_{01}$, $b=g_{12}$, $c=g_{23}$,
$u=g_{02}$, $v=g_{13}$, and $w=g_{03}$. The four relations are
\[
                 u=ab,\quad v=bc,\quad w=av,\quad w=uc.
\]
Associativity and cancellation give any one from the other three.
Thus every horn in dimension at least two in $BG$ has a unique
filling. A horn in dimension one is a vertex and admits any edge
as a filling. This proves that $BG$ is Kan.
\end{example}

The same proof explains the role of inverses. In the nerve of a
monoid the two outside horns of a triangle ask for solutions of
equations involving left and right division. The nerve of the additive
monoid of nonnegative integers, for instance, has no triangle with
$g_{01}=1$ and $g_{02}=0$.

\subsection{The singular simplicial set}

A space $X$ supplies a large and useful example. Define
\[
   (\Sing X)_m=\Top(\Delta_{\mathrm{top}}^m,X),
\]
with structure maps given by precomposition by the affine maps of
topological simplices. A simplicial map $T\to\Sing X$ assigns to
each simplex of $T$ a continuous map into $X$ compatible with the
identifications used to form $|T|$. The universal property of the
quotient gives a natural bijection
\begin{equation}\label{c02:adjunction}
                 \Top(|T|,X)\cong\sSet(T,\Sing X).
\end{equation}
This is the realization--singular adjunction.
\index{singular simplicial set}\index{realization@realization!singular adjunction}
For instance, the identity of $|T|$ corresponds to
\[
 \eta_T:T\longrightarrow\Sing |T|,\qquad
       \sigma\longmapsto \bigl(t\longmapsto[\sigma,t]\bigr).
\]
It is called the unit. The identity of $\Sing X$ corresponds to
the counit $\epsilon_X:|\Sing X|\to X$, with
$\epsilon_X[\tau,t]=\tau(t)$. Evaluation gives the identities
\[
       \epsilon_{|T|}\,|\eta_T|=\id_{|T|},\qquad
       (\Sing\epsilon_X)\eta_{\Sing X}=\id_{\Sing X}.
\]

\begin{proposition}\label{c02:sing-kan}
The simplicial set $\Sing X$ is Kan for every space $X$.
\end{proposition}
\begin{proof}
A horn to be filled corresponds under \eqref{c02:adjunction} to
a continuous map from the union of all but one facet of
$\Delta_{\mathrm{top}}^m$. This union is a retract of the simplex.
In barycentric coordinates put $a=\min_{j\ne i}t_j$. Replace
$t_j$ by $t_j-a$ for $j\ne i$ and $t_i$ by $t_i+ma$.
The sum remains one, one of the new coordinates with $j\ne i$
vanishes, and the points on the horn stay fixed. Composing the
map on the horn with this retraction provides the extension.
\end{proof}

The linear interpolation from the identity to this formula exhibits
the horn as a strong deformation retract. This fact also explains
why we may add a simplex along a horn without changing the weak
homotopy type. As a check, take $m=2$ and $i=1$. The midpoint
with barycentric coordinates $(1/2,0,1/2)$ on the missing edge
is sent to $(0,1,0)$. The two halves of the missing edge traverse
the given edges in succession. In $\Sing X$ this filling realizes
ordinary path concatenation with the two paths each occupying half
the time interval.

\section{Replacing an object and lifting a family}\label{c02:replacement}

\subsection{Filling all horns}

Starting from $T_0=T$, form $T_{r+1}$ by adjoining a simplex along
every horn in $T_r$. More precisely, use the pushout
\[
\begin{tikzcd}
 \displaystyle\coprod_{\alpha}\Lambda^{i_\alpha}[m_\alpha]
   \arrow[r]\arrow[d,hook]& T_r\arrow[d,hook]\\
 \displaystyle\coprod_{\alpha}\Delta[m_\alpha]\arrow[r]& T_{r+1},
\end{tikzcd}
\]
where the index runs over maps $\alpha:\Lambda^{i_\alpha}[m_\alpha]
\to T_r$ in all positive dimensions. The coproduct is a disjoint
union and the top arrow evaluates each of the maps $\alpha$. Define
$RT=\bigcup_{r\ge0}T_r$.
\index{fibrant replacement}
Every horn in $RT$ is already present at some finite stage since
it has only finitely many nondegenerate simplices. The next stage
contains a filling. Thus $RT$ is Kan.

At each stage the realization retracts by deformation onto the
previous realization, using the interpolation of the preceding
proof simultaneously on all attached simplices. Realization
commutes with pushouts by \eqref{c02:adjunction}. A map from a
sphere to $|RT|$, and likewise a homotopy from a compact cylinder,
has image in a finite subcomplex of this CW complex. It therefore
uses only finitely many stages. It follows that
\[
                      i_T:T\hookrightarrow RT
\]
is a weak equivalence. Taking all horns at each step makes $R$ a
functor. In particular $i$ is natural. The weak equivalences have
the two-out-of-three property for composable maps, so $R$ preserves
weak equivalences.

One can do the same construction for a map $f:T\to B$. At each
step attach a simplex for each lifting problem over $B$ in
Definition~\ref{c02:kan-def}, using the given map of the simplex
to $B$ to define the new structure map. The resulting factorization
$T\hookrightarrow E\to B$ consists of an inclusion that is a weak
equivalence followed by a Kan fibration. This version lets us keep a
specified map to the base throughout a construction.

\subsection{The lifting results we shall use}

The horn argument has a useful converse. We state the precise
classical results that enter here. By the Kan--Quillen theorem
\cite[Chapter~I, Theorems 11.2 and 11.3]{GoerssJardine}, the following lifting
rules hold for simplicial sets.
\begin{itemize}
\item An inclusion that is a weak equivalence has the left lifting
property against every Kan fibration. In the square of
Definition~\ref{c02:kan-def} we may replace the horn inclusion
by any such inclusion.
\item A Kan fibration that is a weak equivalence has the right
lifting property against every inclusion.
\end{itemize}
Inclusions mean degreewise injections. These are the cofibrations
in this model structure. The term \emph{trivial} applied to a
cofibration or fibration means it is also a weak equivalence.
In particular, to extend a map to a Kan complex from a nonempty
contractible simplicial subset of a simplex, it suffices to use
the first rule with base $*$. The inclusion of the consecutive
edges of $\Delta[m]$ together with their vertices is an example.
The realization of this subset is an interval for $m>0$, so any
string of composable edges in a Kan complex extends to an
$m$-simplex. We shall often use this observation when prescribing
the edges of a simplex.

To use the same rules for homotopies and higher parameters, put
\[
       \mathrm{Map}(V,E)_q=\sSet(V\times\Delta[q],E).
\]
Its vertices are maps, and its edges are exactly simplicial
homotopies. This is the \emph{function complex}.
\index{function complex}
A simplicial map $A\to\mathrm{Map}(V,E)$ amounts to a map
$V\times A\to E$. For each simplex of $A$, the first map gives
a family on $V$ indexed by that simplex, and compatibility
with all operators gives the second map.

For $i:U\hookrightarrow V$ an inclusion and $p:E\to B$ a Kan
fibration, the parameterized lifting rule
\cite[Chapter~I, Proposition 11.5]{GoerssJardine} says that
\begin{equation}\label{c02:parameter-lifting}
 \mathrm{Map}(V,E)\longrightarrow
 \mathrm{Map}(U,E)
       \mathop{\times}_{\mathrm{Map}(U,B)}
       \mathrm{Map}(V,B)
\end{equation}
is a Kan fibration. It is trivial if $i$ or $p$ is a weak
equivalence. The fiber at a specified pair of maps consists
of the solutions of the corresponding lifting problem, together
with their homotopies over the given data.

Three applications will help fix the meaning of the rule.
First, take $U=\varnothing$ and $B=*$. If $E$ is Kan, then
$\mathrm{Map}(V,E)$ is Kan for every $V$. Its edge relation is
reflexive by degeneracy, symmetric by the outside horn of a
triangle, and transitive by the middle horn. Consequently
\[
          [V,E]_{\mathrm{s}}=\pi_0\mathrm{Map}(V,E)
\]
is the set of simplicial homotopy classes. In a Kan function
complex a path component can be traversed between any two
of its vertices by a single edge.

Second, keeping $B=*$ but allowing $U$ to vary shows that
\[
                 \mathrm{Map}(V,E)\to\mathrm{Map}(U,E)
\]
lifts paths with specified initial point. Thus a homotopy of a
map on $U$ can be extended to a homotopy of an existing extension
on $V$. The fiber at a map $a:U\to E$ is Kan. Its components are
precisely the homotopy classes relative to $U$ of extensions of
$a$. When $i$ is also a weak equivalence, the fiber is nonempty
and contractible. The restriction map then lifts against all
inclusions. The inclusion $\varnothing\to\Delta[0]$ supplies a vertex
in the fiber $F$, and $F\times\partial\Delta[1]\to F\times\Delta[1]$
allows us to join the identity of $F$ to the constant map at that
vertex.

Third, take $U=\Lambda^i[m]$ and $V=\Delta[m]$. Two fillings in $E$
over the same simplex of $B$ and agreeing on this horn are
homotopic over $B$ relative to the horn. During this homotopy the
missing face may move, even when it has the same value at the
two endpoints. This distinction between a fixed horn and a fixed
boundary will be important in Chapter~\ref{ch:06}.

\subsection{Computing a morphism in the homotopy category}

\begin{lemma}\label{c02:weakkan}
A weak equivalence between Kan complexes has a simplicial homotopy
inverse.
\end{lemma}
\begin{proof}
Factor the equivalence as $K\xrightarrow{i}E\xrightarrow{p}L$ by
the construction above. The map $p$ is a Kan fibration, and $E$
is Kan because $L$ is. Both $i$ and $p$ are weak equivalences.

Apply the first lifting rule to extend $\id_K$ along $i$ to
$r:E\to K$. The maps $ir$ and $\id_E$ are two extensions of $i$,
hence they are homotopic relative to $K$ by
\eqref{c02:parameter-lifting}. The second rule supplies a section
$s:L\to E$ of $p$ by lifting against $\varnothing\to L$. A lift
against $E\times\partial\Delta[1]\hookrightarrow E\times\Delta[1]$
joins $sp$ to $\id_E$ over $L$, since postcomposing either endpoint
map with $p$ gives $p$. Thus $rs$ is a homotopy inverse of $pi$.
\end{proof}

\begin{proposition}\label{c02:mapstoKan}
For any simplicial set $T$ and Kan complex $K$ there is a natural
bijection
\[
             [T,K]_{\mathrm{s}}\ \cong\ \Ho(\sSet)(T,K).
\]
For an arbitrary target $U$, the right side with $U$ replacing $K$
is computed by $[T,RU]_{\mathrm{s}}$.
\end{proposition}
\begin{proof}
Let $\mathcal K$ have Kan complexes as objects and homotopy classes
of simplicial maps as morphisms. Homotopies can be composed on
either side with maps, so this is a category. The functor
$T\mapsto RT$ with maps taken up to homotopy sends weak equivalences
to isomorphisms by Lemma~\ref{c02:weakkan}. It therefore gives a
functor from $\Ho(\sSet)$ to $\mathcal K$. Conversely, mapping a
homotopy class into the localization is well defined by the cylinder
argument. The two functors are inverse up to natural isomorphism.
The map $i_T:T\to RT$ gives a natural isomorphism in the localization,
and for $T$ Kan it gives one in $\mathcal K$ as well.

We have obtained $\Ho(\sSet)(T,U)\cong[RT,RU]_{\mathrm{s}}$.
Restriction along $i_T$ gives a bijection from these classes to
$[T,RU]_{\mathrm{s}}$ because the restriction of function complexes
is a trivial fibration. For $U=K$ Kan we may remove the replacement
of the target by Lemma~\ref{c02:weakkan}.
\end{proof}

In this description a representative $f:T\to RU$ stands for the
composite $\gamma(i_U)^{-1}\gamma(f)$. Thus computing the induced
morphism in homology uses the unique inverse of the isomorphism
$(i_U)_*$.

\section{Realization and homotopy groups}\label{c02:groups}

For a Kan complex $K$ with vertex $x$, let $x_m$ denote the constant
$m$-simplex at $x$. For $m\geq1$, consider the set
\[
       Z_m(K,x)=\{\sigma\in K_m\mid d_i\sigma=x_{m-1}
                                      \text{ for every }i\}.
\]
Every such $\sigma$ defines a pointed map
$\Delta[m]/\partial\Delta[m]\to K$. Two of them are equivalent
if their simplicial maps on $\Delta[m]$ are homotopic relative
to $\partial\Delta[m]$. This is an equivalence relation by the
function complex construction. Write $\pi_m(K,x)$ for the resulting
set of classes.\index{homotopy groups!of a Kan complex}
It has a distinguished element represented by $x_m$.

Realization gives a natural map
\begin{equation}\label{c02:pi-realization}
        \pi_m(K,x)\longrightarrow \pi_m(|K|,x),
                  \qquad [\sigma]\longmapsto[|\sigma|].
\end{equation}
On the right, $|\sigma|$ is regarded as a map of a disk with
constant boundary. We choose the orientation given by the
ordered vertices. For $K=\Sing X$ the adjunction identifies
simplicial classes in $\pi_m(\Sing X,x)$ directly with continuous
classes of disks in $(X,x)$. The identification of homotopies uses
the prism homeomorphism and preserves the prescribed boundary.
In particular
\[
        \pi_m(\Sing X,x)\cong\pi_m(X,x)
\]
and the composite of \eqref{c02:pi-realization} for $\Sing X$
with $(\epsilon_X)_*$ is this identification.

\begin{theorem}[Realization and singular comparison]\label{c02:compare}
For every Kan complex the map \eqref{c02:pi-realization} is a
bijection, as is the corresponding map of path components.
The functors $|-|$ and $\Sing$ induce mutually inverse equivalences
\[
                   \Ho(\sSet)\ \simeq\ \Ho(\Top).
\]
For every $T$ and every Kan complex $K$ the realization map gives
a natural bijection
\[
                     [T,K]_{\mathrm{s}}
                   \ \longrightarrow\ [|T|,|K|].
\]
Here the last brackets denote ordinary homotopy classes of maps.
\end{theorem}
\begin{proof}
We use the classical comparison for a Kan complex
\cite[Chapter~I, Proposition 11.1 and Theorem 11.4]{GoerssJardine}.
Its homotopy group assertion says that the unit $K\to\Sing|K|$
is bijective on the simplicial homotopy classes of spheres at
every vertex and on components. Under the disk description for
$\Sing|K|$ just given, this is exactly the first assertion.

Apply this first assertion to $\Sing X$. The preceding calculation
of the composite with $\epsilon_X$ shows that $\epsilon_X$ is a
weak equivalence. This argument works for each component and
each basepoint in $X$, which also gives a vertex of $\Sing X$.
Naturality of $\epsilon$ now implies that $\Sing$ preserves weak
equivalences. The first triangle identity shows that $|\eta_T|$
is a weak equivalence for every simplicial set $T$. Thus the
adjunction passes to the homotopy categories with invertible unit
and counit.

Finally $\eta_K$ is a weak equivalence between Kan complexes.
Postcomposition with it is bijective on simplicial homotopy
classes by Lemma~\ref{c02:weakkan}. Apply the adjunction to
$[T,\Sing|K|]_{\mathrm{s}}$, again using the prism homeomorphism.
The composite takes a map to its realization, as asserted.
\end{proof}

\subsection{How the group operation appears}

We may transport the topological group law along
\eqref{c02:pi-realization}. There is a useful description using a single
horn. Given $\sigma,\tau\in Z_m(K,x)$, take an $(m+1)$-simplex $w$
whose faces satisfy
\[
 d_{m+1}w=\sigma,\qquad d_{m-1}w=\tau,\qquad
 d_iw=x_m\quad(0\leq i<m-1).
\]
These data agree on their intersections because the two given
simplices have constant boundaries. The missing face $d_mw$ is
a spherical simplex. Its boundary faces are constant since each
also belongs to a prescribed face.
For $m=1$ the triangle gives the product of the two loops, in the
order first $\sigma$ and then $\tau$. For $m\geq2$ the class of
$d_mw$ is $[\sigma]+[\tau]$. To see the sign, collapse the $(m-1)$-skeleton
of the boundary of the $(m+1)$-simplex. The boundary sphere maps
to a wedge of $m$-spheres with degrees $(-1)^i$ on the corresponding
faces. These degrees determine its homotopy class by the Hurewicz
theorem, since the wedge is $(m-1)$-connected. Its composite with
the maps of the faces extends over the disk, and hence
\[
       (-1)^{m+1}[\sigma]+(-1)^m[d_mw]+(-1)^{m-1}[\tau]=0.
\]
This proves the claimed formula and its independence of the
choice of $w$.

For $m=1$ the two extreme faces may encode quite different paths in
a complex with several vertices. The same filling procedure then
gives the composition law of the fundamental groupoid. Passing to
a reduced Kan complex leaves one vertex and gives a group.

\subsection{Relative maps and a fixed boundary}

In geometric constructions a homotopy that moves the boundary can
lose the very class being measured. The comparison theorem also
works for prescribed restrictions, as follows.

\begin{lemma}\label{c02:relative}
Let $U\subseteq V$ be a simplicial subset and $a:U\to K$ a map
into a Kan complex. Realization gives a bijection between extensions
to $V$ up to simplicial homotopy relative to $U$ and continuous
extensions of $|a|$ to $|V|$ up to homotopy relative to $|U|$.
\end{lemma}
\begin{proof}
Factor the weak equivalence $\eta_K$ into a trivial inclusion
$i:K\to E$ and a trivial fibration $p:E\to\Sing|K|$ as above.
For the inclusion, take a retraction $r$ and a homotopy
$ir\simeq\id_E$ fixed on $K$ as in Lemma~\ref{c02:weakkan}.
They give inverse bijections on relative classes for boundary
values $a$ and $ia$. For the fibration, any extension of $pia$
lifts with its restriction $ia$ prescribed, by lifting against
$U\hookrightarrow V$. A homotopy lifts with both end maps and
the constant homotopy on $U$ prescribed, by lifting against
\[
  (V\times\partial\Delta[1])\cup(U\times\Delta[1])
                 \hookrightarrow V\times\Delta[1].
\]
This gives both surjectivity and injectivity on the relative
classes. The adjunction identifies the classes for $\Sing|K|$
with the continuous relative classes.
\end{proof}

\section{Minimal Kan complexes}\label{c02:minkans}

In a Kan complex, two simplices with the same boundary may differ
by a homotopy relative to that boundary. For a geometric construction
built out of actual faces, it is useful to remove this redundancy.
\index{minimal Kan complex}

\begin{definition}\label{c02:defminimal}
A Kan complex $K$ is \emph{minimal} if two maps $\Delta[m]\to K$
which agree on $\partial\Delta[m]$ and are homotopic relative to
$\partial\Delta[m]$ are equal, for every $m\geq0$.
\end{definition}

In degree zero the boundary is empty. Minimality therefore selects
one vertex per path component. In degree one it selects one edge
for each path class relative to the endpoints. For higher-dimensional
simplices the requirement is equally literal. It does allow different
simplices with identical boundary, provided they represent distinct
relative classes.

We shall prove the two assertions of the minimal complex theorem.
They are the special cases over a point of the minimal fibration
results in \cite[Chapter~I, Proposition 10.3 and Lemma 10.4]{GoerssJardine}.
First we isolate a path-lifting observation used in both proofs.

\begin{lemma}[Transport of components]\label{c02:transport}
If $p:E\to B$ is a Kan fibration, an edge $\alpha:b_0\to b_1$
of $B$ determines a bijection
\[
                 \pi_0(E_{b_0})\longrightarrow\pi_0(E_{b_1})
\]
between the components of its two fibers. It takes the component
of the initial point of any lift to that of its terminal point.
\end{lemma}
\begin{proof}
Every vertex over $b_0$ occurs as the initial point of a lift, by
the dimension-one lifting rule. Take lifts $x\to y$ and $x'\to y'$
whose initial vertices are joined by an edge $x\to x'$ over $b_0$.
Such an edge exists whenever the initial vertices are in the same
component, since the fiber is Kan. In the triangle over $s_0\alpha$
with edges $x\to x'$ and $x'\to y'$, fill the middle horn to obtain
an edge $x\to y'$ over $\alpha$. Now the edges $x\to y$ and
$x\to y'$ fill to a triangle over $s_1\alpha$, giving an edge
$y\to y'$ over $b_1$. Thus the terminal component is determined
by the initial one. Starting with prescribed terminal points gives
the reverse rule, using the same argument with the vertex order
reversed. The two assignments are inverse because the same lift
can be used in both directions.
\end{proof}

For a Kan complex $E$ use this result with
\[
       \mathrm{Map}(\Delta[m],E)
          \longrightarrow\mathrm{Map}(\partial\Delta[m],E).
\]
A homotopy of a boundary map induces a bijection of the sets of
relative classes of fillings, including the possibility that both
sets are empty. If an initial lift of the boundary homotopy ends
at $v$ and $v'$ represents the same relative class as $v$, it can
be made to end at $v'$. In the function complex, fill the triangle
on the lift followed by the vertical edge $v\to v'$ over the
degeneracy of the boundary homotopy which repeats its last vertex.
The long edge has the required endpoints and covers the original
boundary homotopy.

\begin{theorem}[Minimal representatives]\label{c02:minimal}
Every Kan complex has a minimal Kan subcomplex which is a strong
deformation retract. Every weak equivalence between minimal Kan
complexes is a simplicial isomorphism. Consequently every weak
homotopy type has a minimal Kan representative, unique up to
simplicial isomorphism.
\end{theorem}
\begin{proof}
Let $E$ be Kan. We shall construct a simplicial subset $M\subseteq E$
by keeping one representative of every relative class of fillings
whose boundary has already been chosen.

We need to know that the prescription is consistent with degeneracy
maps. If two degenerate $m$-simplices $x=s_i u$ and $y=s_j v$ have
the same boundary, assume by symmetry that $i\leq j$. If $i=j$,
the face $d_i$ gives $u=v$. If $i<j$, the faces $d_i$ and $d_{j+1}$
give
\[
                 u=s_{j-1}d_i v,\qquad v=s_i d_j u .
\]
It follows that $d_i v=d_j u$, and
$x=s_i s_{j-1}d_i v=s_j s_i d_j u=y$.
Thus at most one degenerate representative is forced by a given
boundary.

In degree zero choose one vertex of $E$ in each component.
Suppose that the choices through degree $m-1$ have been made.
For each map $\partial\Delta[m]\to E$ with image in the chosen
skeleton, choose one representative of each relative class of
extensions, choosing the degenerate one whenever that class has
one. If a degenerate simplex has boundary in the chosen skeleton,
its lower-dimensional source is one of its faces. The prescription
therefore includes all degeneracies of the existing simplices.
Taking all degrees gives $M$.

We construct a homotopy $H:E\times\Delta[1]\to E$ from the identity
to a map into $M$, fixed on $M$. On vertices use paths to the selected
vertices. A single edge suffices in $E$. Suppose the homotopy has
been defined on the $(m-1)$-skeleton and on $M$. On a nondegenerate
$m$-simplex outside $M$ we know the initial map and the homotopy of
its boundary. Lift that boundary homotopy from the given simplex.
Its terminal simplex has boundary in $M$. Replace this endpoint by
the chosen representative in its relative class, using the triangle
construction preceding the theorem. This gives the desired homotopy
on the entire simplex. All choices agree on the prescribed faces.
The skeletal pushout for $E$ allows the extensions to be made
simultaneously, since product with $\Delta[1]$ preserves colimits
by the function complex adjunction.

The endpoint of $H$ defines a retraction $r:E\to M$. Any horn in
$M$ can now be filled in $E$ and the filling mapped back by $r$.
Thus $M$ is Kan. A relative homotopy in $M$ is also one in $E$,
where we selected a single representative of its class. This proves
minimality and the deformation retraction assertion.

For uniqueness, let $f:M\to M$ be a map of a minimal Kan complex
which is homotopic to the identity. It fixes the vertices. Suppose
it is bijective through dimension $m-1$. It then permutes the
boundary maps $\partial\Delta[m]\to M$, since its inverse through
that dimension commutes with the relevant face and degeneracy maps.
For any boundary $a$, the chosen homotopy from the identity to $f$
gives a path from $a$ to $fa$ in the boundary function complex.
Each filling $v$ follows a lift of this path from $v$ to $fv$.
Lemma~\ref{c02:transport} gives a bijection on relative classes,
and each class is a single simplex by minimality. Thus $f$ is
bijective also in dimension $m$. Induction proves that $f$ is an
isomorphism.

If $g:M\to M'$ is a weak equivalence between minimal Kan complexes,
choose a simplicial homotopy inverse $h$ by Lemma~\ref{c02:weakkan}.
Both $hg$ and $gh$ are isomorphisms by the preceding paragraph,
so $g$ is an isomorphism. Finally take a fibrant replacement before
forming a minimal subcomplex. Two minimal representatives of the
same weak type are isomorphic in $\Ho(\sSet)$, and the isomorphism
and its inverse are represented by simplicial maps inverse up to
homotopy by Proposition~\ref{c02:mapstoKan}. This gives the last
assertion, using Theorem~\ref{c02:compare} for a type specified
by a space.
\end{proof}

We chose representatives separately for each object. The proof
shows that a self-map homotopic to the identity is invertible,
although it may permute simplices. For an invariant obtained by
minimizing over simplicial subsets of $M$, invariance under
simplicial isomorphisms suffices. An isomorphism carries every
subset, every face relation and every choice of a section in the
homotopy category to corresponding data on the other representative.

\subsection{Counting and comparing fillings}

A set on which a group acts freely and transitively is called a
\emph{torsor} for that group. Once the action is fixed, we can subtract two elements without choosing an origin.

\begin{lemma}\label{c02:torsor}
Let $K$ be minimal Kan and let $a:\partial\Delta[m]\to K$,
$m\ge2$, be a boundary map which extends to the simplex. Put
$x=a(0)$. After choosing one extension $v$, the correspondence
\[
        w\longmapsto [\,|w|\cup_{\partial}(-|v|)\,]
                 \quad\text{in }\pi_m(|K|,x)
\]
is a bijection from the set of fillings onto $\pi_m(|K|,x)$,
taking $v$ to zero. Here the two disks are glued along their common
boundary, with the second orientation reversed, and the basepoint
is the first vertex on the seam.
\end{lemma}
\begin{proof}
By Lemma~\ref{c02:relative} and minimality we may compute using
continuous extensions of $|a|$ modulo homotopies fixed on the
boundary. Identify the topological simplex with a closed disk $D$.
Contract $D$ linearly to the vertex $0$ and compose the contraction
with $|v|$. On the boundary this gives a homotopy from $|a|$ to
the constant map at $x$, fixed at the first vertex. It identifies
the relative classes of extensions with the corresponding classes
for a constant boundary.

For precision, on a smaller concentric disk use the given extension
$|w|$, and on the annulus use this boundary homotopy, ending at
the constant map on the outer sphere. Using the reversed homotopy
on an additional annulus gives the inverse operation on classes.
The homotopy followed by its reverse deforms to the
constant homotopy with endpoints fixed, and the smaller disk can
then be expanded back to $D$. The classes for constant boundary
are $\pi_m(|K|,x)$. On collapsing the outer sphere, the annulus
becomes a second disk attached to the first. Its map is $|v|$
precomposed with the map from the cone on $\partial D$ into $D$
defined by the contraction. This map is homotopic relative to its
boundary to the usual identification of that cone with $D$, by
convexity. The path from the first vertex to the cone vertex
maps to $x$ throughout. This proves the stated description,
including the choice of basepoint.
\end{proof}

Reversing the two disks changes the sign of the difference.
For three fillings $u,v,w$ one has
\[
         [u\cup(-v)]+[v\cup(-w)]=[u\cup(-w)].
\]
To see this, use the boundary homotopy from the proof simultaneously
on all three disks. Inserting its annulus on both sides of a seam
adds a homotopy followed by its reverse, fixed at the first vertex.
After this insertion the common seam has constant image and each
difference is the difference of two ordinary sphere classes.
This proves the identity and describes the torsor structure.
Transporting the basepoint around a loop can act nontrivially on
these classes. The argument accommodates that action.

\begin{corollary}\label{c02:reduced}
A connected minimal Kan complex $K$ has a single vertex. Its edges
are in bijection with $\pi_1(|K|)$, and the identity corresponds
to the degenerate edge. If $K$ is $(d-1)$-connected for $d\ge2$,
all simplices in dimensions less than $d$ are constant.
\end{corollary}
\begin{proof}
We have already observed the vertex assertion. Every edge is now
a loop, so the edge assertion follows from minimality and
\eqref{c02:pi-realization}. Suppose all simplices in dimensions
less than $j$ are constant, with $2\leq j<d$. The constant
$j$-simplex fills the only boundary and Lemma~\ref{c02:torsor}
makes it the unique filling.
\end{proof}

A simplicial set with one vertex is called \emph{reduced}.
If all its edges are also constant it is called \emph{$1$-reduced}.
\index{reduced simplicial set}\index{one-reduced simplicial set}
In particular, the minimal Kan complex of a simply connected
space is $1$-reduced. For a type with nontrivial fundamental group
the edges of its minimal Kan complex record the full group, including
any torsion and any failure of commutativity.

\section{The map to the nerve of the fundamental group}\label{c02:pi-one}

Let $K$ be connected and minimal Kan and put $G=\pi_1(|K|)$.
For a simplex $\sigma$ use the ordered sequence of its consecutive
edges to define
\[
 p(\sigma)=[g_1\mid\cdots\mid g_m],\qquad
             g_i=[\sigma|_{\{i-1,i\}}]\in G.
\]
A triangle says that deleting a vertex between two edges replaces
them by their product. An end face drops the corresponding end
entry, and repeating a vertex inserts the identity. Thus $p$ is a
simplicial map $K\to BG$.\index{classifying map!of the fundamental group}

\begin{proposition}\label{c02:classifying}
The map $p:K\to BG$ is a Kan fibration. Its fiber over the vertex
is a simply connected minimal Kan complex with the same higher
homotopy groups as $K$. If $K$ is aspherical then $p$ is a
simplicial isomorphism.
\end{proposition}
\begin{proof}
In dimension one the prescribed edge in $BG$ has a representative
in $K$ by Corollary~\ref{c02:reduced}. In higher dimensions fill the
horn in $K$. Its image must be the prescribed simplex by uniqueness
of horn fillings in $BG$. This gives the fibration.

The fiber $F$ consists of the simplices with constant edges.
It is Kan by the lifting property and minimal since any relative
homotopy in $F$ is one in $K$. It is $1$-reduced, so that it is
simply connected by the disk description of $\pi_1$. For $m\ge2$
a simplex with constant boundary already lies in $F$. In both
minimal complexes each relative class is a single simplex.
Consequently $F\hookrightarrow K$ gives isomorphisms of the higher
homotopy groups by \eqref{c02:pi-realization}.

For an aspherical $K$, every word of edges extends to a simplex by
the consecutive-edge lifting property. The extension is unique.
Every edge between two vertices is determined by the
subword between them and the triangle identities. Induct over
the dimensions of all remaining faces and apply
Lemma~\ref{c02:torsor} at each step, since $\pi_j(|K|)=0$
for $j\ge2$. Thus $p$ is bijective in all degrees.
\end{proof}

More generally, if $\pi_j(|K|)=0$ for $2\le j<d$, the same
argument gives a unique simplex of each dimension $m<d$ with
specified consecutive edges. At dimension $d$ distinct simplices
with the prescribed edges first become possible, with differences
measured by $\pi_d(|K|)$. This observation allows the study of
higher faces even when there are many nonconstant edges.

\section{Where a section takes its values}\label{c02:return}

Let $K$ be a connected minimal Kan complex and $Y\subseteq K$
a simplicial subset containing its vertex. Only $K$ is assumed Kan.
A simplicial section taking values directly in $Y$, even up to
homotopy, would force $Y=K$.\label{edit:N08} Here is how a proper
subset can still admit a section in the homotopy category.
\index{section!up to homotopy}

\begin{proposition}\label{c02:sections}
For $j:Y\hookrightarrow K$ the following conditions are equivalent.
\begin{enumerate}
\item There is a continuous map $s:|K|\to|Y|$ with $|j|s\simeq\id$.
\item The arrow $\gamma(j)$ admits a right inverse in $\Ho(\sSet)$.
\item Extend $j$ along the fibrant replacement $i_Y:Y\hookrightarrow RY$
to a map $\bar j:RY\to K$. There is a simplicial map $a:K\to RY$
with $\bar j a$ simplicially homotopic to the identity of $K$.
\end{enumerate}
For corresponding choices of $s$ and $a$, the effect in integral
homology is
\[
                         s_*=(i_Y)_*^{-1}a_* .
\]
\end{proposition}
\begin{proof}
The first two conditions agree by Theorem~\ref{c02:compare}.
Here both realizations are CW complexes. Equivalently, one
can compute the morphisms in the topological homotopy category
using $K\to\Sing |Y|$ and the adjunction, which gives ordinary
homotopy classes $[|K|,|Y|]$.

The extension $\bar j$ exists by lifting into $K$ and is unique
up to homotopy relative to $Y$ by \eqref{c02:parameter-lifting}.
Every morphism from $K$ to $Y$ in the localization has the form
$\gamma(i_Y)^{-1}\gamma(a)$ by Proposition~\ref{c02:mapstoKan}.
Its composite with $\gamma(j)$ is $\gamma(\bar j a)$. Since $K$
is Kan, equality of this composite with the identity is precisely
the homotopy in the last condition. Applying homology to the
representative gives the formula.
\end{proof}

To see why the distinction matters, suppose there were a simplicial map $b:K\to Y$ with $jb$ homotopic
to the identity. Then $jb$ would be an automorphism by the proof of
Theorem~\ref{c02:minimal}. Its image would be all of $K$, forcing
$Y=K$. Even equality with the identity only in the homotopy
category would have the same effect, by
Proposition~\ref{c02:mapstoKan} applied to $jb$.

\begin{example}[Two edges and an integral splitting]\label{c02:bezout}
In $B\Z$ take $Y$ generated by the two edges $[2]$ and $[3]$.
The realization is a bouquet of two circles, and the inclusion
$j$ induces
\[
         (j_*)_1:\Z^2\longrightarrow\Z,\qquad (u,v)\longmapsto 2u+3v.
\]
The formula is on first homology, with the indicated order of the
two circles. Neither circle individually generates the target.
Nevertheless the loop which traverses $[2]$ backwards and then
$[3]$ forwards maps to a loop of degree one. Composing this loop
with a homotopy inverse of $|C|\to|B\Z|$ gives a homotopy section.
Its associated projection on first homology is
\[
       \begin{pmatrix}-1\\1\end{pmatrix}
       \begin{pmatrix}2&3\end{pmatrix}
             =\begin{pmatrix}-2&-3\\2&3\end{pmatrix}.
\]
The image is generated by $(-1,1)$ and the kernel by $(3,-2)$.
In fact every pair $(-1+3k,1-2k)$, $k\in\Z$, is the column of
a splitting. Traversing the first and second circles with these
signed multiplicities gives a loop realizing that splitting, since
$2(-1+3k)+3(1-2k)=1$. The projections have the same kernel and
different images. Choosing one image singles out the induced
homology map. This calculation uses only the inclusion of the
bouquet.\label{r3:bezout}
\end{example}

For the circle at the beginning of this chapter, the arrow
$\gamma(u)^{-1}$ thus has exactly the status we need. It induces
the inverse of the integral homology isomorphism $u_*$. It exists
while $C$ remains a proper subset of $B\Z$ with a single
nondegenerate edge. In Chapter~\ref{ch:04} we choose disks on
the actual length stage. In Chapter~\ref{ch:06} we recover disks
from the incidences of the chosen subset in $K$. The homotopy category is used
to decide whether a section with a specified effect on those
homology groups exists.

We shall soon return to subsets of a fixed simplicial set.
\label{edit:N09}First we need to know what happens when the pieces
themselves are spaces. The overlap of two open disks covering a
sphere will reappear when we glue cochains in
Section~\ref{found:homotopy-gluing} and again when we reconstruct
a space from its cover in Sections~\ref{sheaf:language}--\ref{sheaf:three-visions}.
Earlier, in Section~\ref{c07:stages}, the same method of realizing
a diagram will let us vary the blocks of a simplex independently.
\chapterfinish
\chapter{Simplicial Spaces and Geometric Realization}\label{ch:03}

Two open disks cover the two-sphere if we let each disk extend a little
beyond the equator. Draw a vertex for each disk and connect the vertices
when the disks meet. The resulting picture is an interval. Where did the
two-dimensional homology of the sphere go? The drawing assigned one edge
to an entire annulus. We shall put the annulus back in the construction,
first by allowing the edges to vary continuously, then by keeping track
of the two maps from the annulus to the disks. A second simplicial
direction will give a way to do the same calculation with sets.

\chaptergoal{Learn to realize a diagram in which the simplices of each
dimension form a space.}{We prove that the realization of the
\v{C}ech space of a numerable open cover recovers the space being
covered. We also identify the realization of a bisimplicial set with
the realization of its diagonal and deduce a test for weak
equivalences.}

\section{A topology on the set of simplices}\label{c03:spaces}

A simplex in a simplicial set has a finite ordered list of vertices.
We can move a point inside that simplex by varying its barycentric
coordinates. There is another possible motion. We can hold the
coordinates fixed and vary the simplex itself. For instance, for
each point $a$ of an annulus we can draw an interval from the copy of
$a$ in one disk to its copy in the other. These intervals together
should form the product of the annulus with an interval.

\begin{definition}\label{c03:sspace}
A \emph{simplicial space}\index{simplicial space} is a functor
$Z\colon\Delta^{\mathrm{op}}\to\Top$. Thus $Z_q$ is a topological
space, and all faces $d_i\colon Z_q\to Z_{q-1}$ and degeneracies
$s_i\colon Z_q\to Z_{q+1}$ are continuous. A map of simplicial
spaces is a family of continuous maps in each degree commuting with
these operators.
\end{definition}

For the constructions with spaces we use compactly generated spaces,
with products and mapping spaces taken in that category. The spaces
in our geometric examples are Hausdorff. The convention allows us
to use the exponential law. A map $T\to\operatorname{Map}(A,B)$ is
continuous precisely when its adjoint $T\times A\to B$ is continuous.
In particular, taking the product with a fixed space preserves the
colimits used below. For the products of disks, spheres and intervals
in the examples, the usual product topology suffices.

Write $\Delta^q_{\mathrm{top}}=|\Delta[q]|$. An order preserving map
$\theta\colon[p]\to[q]$ acts on coordinates by
\[
 (\theta_*t)_j=\sum_{\theta(i)=j}t_i
 \qquad (0\le j\le q).
\]
For $z\in Z_q$ we write $\theta^*z\in Z_p$ for the image in the other
direction. The \emph{geometric realization}\index{realization@realization!of a simplicial space}
of $Z$ is the quotient
\begin{equation}\label{c03:eqreal}
 |Z|=\left(\coprod_{q\ge0} Z_q\times\Delta^q_{\mathrm{top}}\right)
                 \big/\!\sim,
 \qquad (\theta^*z,t)\sim(z,\theta_*t).
\end{equation}
Write $[z,t]$ for a point in the quotient. A continuous map from
$|Z|$ to $T$ is the same as a family of continuous maps
$Z_q\times\Delta^q_{\mathrm{top}}\to T$ that agree under these
identifications. We shall use this description to construct maps and
homotopies. For homotopies one adds an interval factor to every term.

\begin{example}[Discrete and constant directions]\label{c03:constant}
Given a simplicial set $E$, put the discrete topology on each $E_q$.
Each summand of \eqref{c03:eqreal} is a disjoint union of ordinary
simplices, and we recover the realization of Chapter~\ref{ch:01}.
Now fix a space $A$ and put $Z_q=A$ for all $q$, with every simplicial
operator the identity. Any $(a,t)$ is identified with the vertex $a$
by the unique map $[q]\to[0]$. Projection onto $A$ and inclusion in
degree zero give inverse homeomorphisms $|Z|\cong A$.

More generally let $Z_q=A\times E_q$, using the first convention
for $E_q$. Then
\[
             |Z|\longrightarrow A\times|E|,\qquad
              [(a,e),t]\longmapsto (a,[e,t])
\]
is a homeomorphism because product with $A$ commutes with the
quotient and the disjoint union. Taking $E=\Delta[1]$ produces
the family of intervals over $A$ discussed above.
\end{example}

\begin{example}[The nerve of a topological group]\label{c03:topgroup}
For a topological group $G$, the nerve has $G^q$ in degree $q$ and
one point in degree zero. Internal faces multiply two neighbors.
The outer faces forget the first or the last entry. A degeneracy
inserts the identity. These maps are continuous, so the same formulas
as for a discrete group define a simplicial space. In degree one, for
a fixed $0<t<1$, the map
\[
 G\longrightarrow |B_\bullet G|,\qquad
 g\longmapsto [g,(1-t,t)]
\]
is continuous. If $g$ moves along a path, the corresponding loops at
the unique vertex are homotopic through loops by allowing $t$ to vary
from zero to one. This information depends on the topology of $G$.
\end{example}

\section{Gluing along a map}\label{c03:gluing}

Let $I=[0,1]$. Suppose we have maps
\[
                  B\xleftarrow{f} A\xrightarrow{g} C .
\]
The ordinary pushout is the quotient of $B\amalg C$ that identifies
$f(a)$ and $g(a)$ for every $a\in A$. In the construction with the
two disks we proposed keeping the entire interval over $a$. Its
endpoints are attached by $f$ and $g$.

\begin{definition}\label{c03:hpush}
The \emph{double mapping cylinder}\index{double mapping cylinder} is
\[
 P(f,g)=\bigl(B\amalg(A\times I)\amalg C\bigr)
               \big/\bigl((a,0)\sim f(a),\ (a,1)\sim g(a)\bigr).
\]
It is a model for the \emph{homotopy pushout}\index{homotopy pushout}
of the span. We also write $B\cup^h_A C$ when both maps are understood.
\end{definition}

To give a map $P(f,g)\to T$ is to give maps $u\colon B\to T$ and
$v\colon C\to T$ together with a homotopy from $uf$ to $vg$.
The value of this homotopy at $(a,t)$ is the image of $[a,t]$.
For an ordinary pushout the condition is the equality $uf=vg$.
The choice of the homotopy can matter even when that equality holds.
For $B=C=*$, the ordinary pushout is a point if $A$ is nonempty,
whereas the double mapping cylinder is the unreduced suspension
of $A$. For $A=S^1$ the latter is $S^2$.

\subsection{When the ordinary quotient suffices}\label{c03:cofibration}

Recall that an inclusion $A\subseteq B$ is a \emph{cofibration}
in the sense of Hurewicz if it has the homotopy extension property.
Given a map on $B$ and a homotopy on $A$ starting at the restriction,
the homotopy extends to $B$ with the given initial map. The inclusion
of a CW subcomplex is a closed cofibration. At a cell the extension
uses the retraction of $D^m\times I$ onto
\[
 (D^m\times\{0\})\cup(\partial D^m\times I).
\]
Induction over the cells and the weak topology of the CW-complex
give the general extension.

\begin{lemma}\label{c03:collapse}
If $f$ is a closed cofibration, collapsing the intervals gives a
homotopy equivalence $q\colon P(f,g)\to B\cup_A C$.
The same holds when $g$ is a closed cofibration.
\end{lemma}
\begin{proof}
Identify $A$ with its image in $B$. The initial map $B\to P(f,g)$
is the inclusion. On $A$ take the homotopy $a\mapsto [a,t]$ and
extend it to $H\colon B\times I\to P(f,g)$. At time one the map
$H_1$ agrees on $A$ with $g$ followed by inclusion of $C$. These
two maps define $r\colon B\cup_A C\to P(f,g)$. The map $qH_t$
on $B$ and the inclusion on $C$ together form a homotopy from the
identity to $qr$.

For a homotopy from the identity on $P(f,g)$ to $rq$, use $H_t$
on $B$, keep $C$ fixed, and send $[a,s]$ to
$[a,t+(1-t)s]$. At $s=0$ this is $H_t(a)$, and at $s=1$ it represents
$g(a)$. The three formulas therefore agree on the quotient.
Interchanging the ends proves the second assertion.
\end{proof}

A particular case explains the relation with cell attachments.
For a map $f\colon A\to B$, take the other map to be $A\to *$.
The double mapping cylinder is the mapping cone of $f$. Taking
instead the inclusion of $A$ in its cone gives an ordinary pushout
with the same space. Thus attaching one cone to $B$ can be
described using either a homotopy pushout with a point or an
ordinary pushout with a cone. Both descriptions retain the map $f$.

\subsection{Paths and homotopy pullbacks}\label{c03:hpb}

For maps in the other direction
$B\xrightarrow{u}T\xleftarrow{v} C$, define the
\emph{homotopy pullback}\index{homotopy pullback} by
\[
 B\times_T^h C=
 \{(b,\gamma,c)\in B\times T^I\times C\mid
       \gamma(0)=u(b),\ \gamma(1)=v(c)\},
\]
where $T^I=\operatorname{Map}(I,T)$. Its points contain paths
joining the images. In particular, for two inclusions of the basepoint
the result is the loop space $\Omega T$. The ordinary pullback of
those same maps is a point.

If $u$ is a Hurewicz fibration, the inclusion of $B\times_T C$ by
constant paths is a homotopy equivalence. To construct an inverse, lift $\gamma$
starting at $b$, continuously as a function of $(b,\gamma,c)$ by
the homotopy lifting property. Write $\widetilde\gamma$ for the lift.
The map sending the triple to $(\widetilde\gamma(1),c)$ takes values
in the ordinary pullback. On the homotopy pullback, a homotopy to
the resulting constant-path map is given at time $s$ by
\[
  \bigl(\widetilde\gamma(s),\,
       [t\mapsto \gamma(s+(1-s)t)],\,c\bigr).
\]
For an initially constant path this homotopy lies in the ordinary
pullback. It therefore gives both homotopies needed for an inverse.

The two constructions are related by the homeomorphism
\begin{equation}\label{c03:mapping}
 \operatorname{Map}(P(f,g),T)
 \cong
 \operatorname{Map}(B,T)\times^h_{\operatorname{Map}(A,T)}
                         \operatorname{Map}(C,T).
\end{equation}
The maps into the middle mapping space are precomposition with $f$
and $g$. Formula~\eqref{c03:mapping} follows by adjunction from the
description of a map out of the double cylinder.

\begin{lemma}[Homotopy invariance of the double cylinder]\label{c03:invariance}
A commuting map of spans which is a homotopy equivalence at each of the
three spaces induces a homotopy equivalence of double mapping cylinders.
\end{lemma}
\begin{proof}
First observe how to compute path components of a homotopy pullback
$B\times^h_T C$. A path between $(b,\gamma,c)$ and
$(b',\gamma',c')$ gives paths $\beta$ from $b$ to $b'$ and $\eta$
from $c$ to $c'$. The middle coordinate fills a square in $T$. Thus,
with paths composed in order from left to right,
\[
                  [\gamma\cdot v\eta]=[u\beta\cdot\gamma']
\]
in the set of path classes relative to the two endpoints. Conversely,
this equality fills the square and supplies the required path of triples.

A homotopy equivalence gives a bijection of components and induces a
bijection of path classes between any two specified points and their
images. The latter follows by choosing one connecting path when
possible and using the isomorphism on fundamental groups. Consequently
a commuting map of cospans that is a homotopy equivalence at every
object gives a bijection of components of the homotopy pullbacks.
For surjectivity, move the two outer points along paths to image
points, adjust the middle path by concatenation, and lift its class.
For injectivity, lift the two outer path classes and use injectivity
on the middle path classes in the square relation.

Apply this calculation to \eqref{c03:mapping}. Precomposition with a
homotopy equivalence is a homotopy equivalence of mapping spaces.
The induced map $F\colon P\to P'$ of double cylinders therefore
gives bijections $[P',T]\to[P,T]$ of unbased homotopy classes for
every $T$. Taking $T=P$ gives a left homotopy inverse, and injectivity
for $T=P'$ makes this a right homotopy inverse as well.
\end{proof}

The commuting maps of spans are important in this argument. For
instance, the mapping cones of the identity and of the constant map
$S^1\to S^1$ have the same spaces in the original spans. The first cone
is contractible. In the second cone the entire attaching circle goes
to a single point, so the result is $S^1\vee S^2$.

\section{Two realizations and their filtrations}\label{c03:fat}

In the quotient \eqref{c03:eqreal}, injective operators put a simplex
on the boundary of another one. Surjective operators collapse repeated
vertices. The first operation can be performed in isolation.

\begin{definition}\label{c03:def-fat}
The \emph{fat realization}\index{realization@realization!fat} $\|Z\|$ is the
quotient in \eqref{c03:eqreal} with the relations restricted to
injective $\theta$. The remaining identifications define a natural
map $\epsilon_Z\colon\|Z\|\to |Z|$. We call $|Z|$ the ordinary or
thin realization when the distinction matters.
\end{definition}

\begin{example}\label{c03:fatpoint}
Let every $Z_q$ be a point. The ordinary realization consists of one
point. The fat realization has one open simplex of every dimension.
Its first skeleton is a circle, since its one edge has both ends at
the same vertex. Nevertheless the whole fat realization contracts.
In a simplex with coordinates $(t_0,\ldots,t_q)$ use the new
coordinates
\[
                 (s,(1-s)t_0,\ldots,(1-s)t_q)
\]
in dimension $q+1$. Inserting or deleting a zero among the old
coordinates respects the face relations. At $s=0$ we recover the
given point and at $s=1$ we arrive at the unique vertex.
Thus the comparison map is a homotopy equivalence in this example,
although it changes the first skeleton.
\end{example}

Let $F_q$ be the part of $\|Z\|$ obtained from simplicial degrees at
most $q$. Starting with $F_0=Z_0$, the attachment for $q>0$ is the
pushout
\[
\begin{tikzcd}
 Z_q\times\partial\Delta^q_{\mathrm{top}}
       \arrow[r] \arrow[d,hook] & F_{q-1}\arrow[d]\\
 Z_q\times\Delta^q_{\mathrm{top}}\arrow[r] & F_q .
\end{tikzcd}
\]
The top arrow restricts on the $i$th face to the map given by $d_i$.
The simplicial identities guarantee agreement on the intersections
of faces. The left side is a closed cofibration, as is seen by taking
the product with $Z_q$ of the retraction used for the cell
extension property. Consequently the attaching square is also a
homotopy pushout by Lemma~\ref{c03:collapse}.

For the ordinary realization the attaching domain has an extra piece.
Set
\[
 D_q Z=\bigcup_{i=0}^{q-1}s_i(Z_{q-1})\subseteq Z_q,\qquad D_0 Z=\varnothing.
\]
A point of $D_q Z$ is already represented in a lower degree even if
all its barycentric coordinates are positive. The domain mapped to
the preceding stage is therefore
\begin{equation}\label{c03:attaching}
 (Z_q\times\partial\Delta^q_{\mathrm{top}})
       \cup(D_q Z\times\Delta^q_{\mathrm{top}}).
\end{equation}
On $s_i(Z_{q-1})$ the map adds the $i$th and $(i+1)$st coordinates.
Each degeneracy is an embedding since $d_i s_i=\id$. For Hausdorff
levels its image is closed, being the fixed point set of $s_i d_i$.
The coincidence of the maps on intersections follows from the
simplicial identities, and the finite closed cover of the degenerate
part gives continuity. In the case of discrete levels this attachment
is exactly the one by nondegenerate simplices of Chapter~\ref{ch:01}.

A simplicial space is called \emph{good}\index{simplicial space!good}
when every degeneracy is a closed Hurewicz cofibration. The term
\emph{proper}\index{simplicial space!proper} refers to the analogous
condition on the inclusions $D_q Z\hookrightarrow Z_q$. The latter
makes the inclusion of \eqref{c03:attaching} into
$Z_q\times\Delta^q_{\mathrm{top}}$ a cofibration by the product
property for cofibration pairs. In our two main applications the
degeneracies and their unions are either inclusions of whole summands
of disjoint unions or inclusions of CW subcomplexes. Both conditions
then hold directly.

\begin{proposition}[Realization comparison]\label{c03:segal}
Let $Z\to Z'$ be a simplicial map that is a homotopy equivalence in
each degree. Then $\|Z\|\to\|Z'\|$ is a homotopy equivalence. For a
good simplicial space $Z$, the comparison $\epsilon_Z$ is a homotopy
equivalence. In particular, for good $Z$ and $Z'$ whose levels have
CW type, a levelwise weak homotopy equivalence induces a homotopy
equivalence of ordinary realizations.
\end{proposition}
\begin{proof}
The first two statements are the realization theorem of Segal
\cite[Appendix~A, Proposition~A.1(ii),(iv)]{SegalReal}.
The finite-stage argument for the first shows the role of the fat
realization. In each square above, the map on the attaching domain
and that on the space attached are products of a homotopy equivalence
with a fixed space. Induction using Lemmas~\ref{c03:collapse} and
\ref{c03:invariance} gives a homotopy equivalence at every finite
stage. Segal's theorem includes the passage to the union and the
comparison that collapses the degeneracies. For the last statement,
Whitehead's theorem gives homotopy equivalences in each degree.
Use the commuting square with the two comparison maps $\epsilon$ to
pass from fat to ordinary realizations.
\end{proof}

In applying this proposition we are free to verify a homotopy
equivalence separately in each degree of an already specified
simplicial map. The homotopy inverses can be chosen separately
in each degree.\label{rev:T04} These choices need not commute with
faces and degeneracies, so they need not assemble into a simplicial map. We use this freedom when
refining a diagram of intersections.

\section{Open covers and their intersections}\label{c03:cech}

Let $\mathcal U=(U_i)_{i\in J}$ be an indexed open cover of a space
$X$. Write
\[
                 U_{i_0\ldots i_q}=\bigcap_{k=0}^{q} U_{i_k}.
\]
We can attach a space of edges to the disjoint union of the open
sets by using their intersections. Three open sets containing the
same point then give a triangle at that point, and this prescription
continues in every dimension.

\begin{definition}\label{c03:cechspace}
The \emph{\v{C}ech simplicial space}\index{Cech space@\v{C}ech space}
of $\mathcal U$ has
\[
       \mathcal U_q=\coprod_{(i_0,\ldots,i_q)\in J^{q+1}}
                               U_{i_0\ldots i_q}.
\]
The face $d_k$ deletes the $k$th index and includes the intersection
in the larger one. The degeneracy $s_k$ repeats that index and
keeps the same point. Sending any such point to its value in $X$
gives a map to the constant simplicial space on $X$. The induced map
$\epsilon\colon|\mathcal U_\bullet|\to X$ is the \emph{augmentation}.
\end{definition}

The full construction uses all tuples. If $J$ is totally ordered, we
can also restrict to nondecreasing tuples. Write
$\mathcal U_\bullet^{\mathrm{ord}}$ for this simplicial subspace.
For instance with two open sets indexed by $0<1$ the ordered version
has only $(0)$, $(1)$ and $(0,1)$ as nondegenerate index lists. The
full version also has $(1,0)$, $(0,1,0)$ and alternating lists of
arbitrary length. A repeated index makes a simplex degenerate here
only when some two consecutive indices coincide. In both versions
each degeneracy includes a collection of summands, so these spaces
are good.

\subsection{A section produced by barycentric coordinates}\label{c03:partition}

A cover is \emph{numerable}\index{open cover@open cover!numerable} in the convention
used here if it admits a locally finite family of continuous functions
$\lambda_i\colon X\to[0,1]$ with
$\sum_i\lambda_i(x)=1$ and $\operatorname{supp}(\lambda_i)\subseteq U_i$.
The support is the closure of the set on which the function is nonzero.
This condition is automatic for open covers of paracompact Hausdorff
spaces by the partition of unity theorem. We shall use it for an
explicit construction. Chapter~\ref{ch:13} treats the weak equivalence
needed for general open covers.

\begin{theorem}[Realizing a numerable cover]\label{c03:recover}
For a numerable open cover, both augmentations
\[
       |\mathcal U_\bullet^{\mathrm{ord}}|\longrightarrow X,\qquad
       |\mathcal U_\bullet|\longrightarrow X
\]
are homotopy equivalences. The inclusion of the ordered version into
the full one induces a homotopy equivalence.
\end{theorem}
\begin{proof}
Choose a total order on $J$. A point of the ordered realization
over $x$ can be recorded by a finite family of nonnegative weights
$(w_i)$ summing to one, with $x\in U_i$ whenever $w_i>0$.
Zero weights can be removed, and repetitions of the same index
are consecutive and can be combined. A section $s$ is given by
assigning the weights $\lambda_i(x)$. To prove continuity, choose
a neighborhood of $x$ meeting only finitely many supports. Shrink the neighborhood to avoid the supports in this finite list that miss $x$, then shrink it again into every $U_i$ whose support contains $x$.
On this neighborhood the formula uses just one ordered simplex of
indices, allowing zero weights. It gives a continuous map into the
corresponding summand times a simplex, followed by the quotient map.

On the ordered realization a homotopy over $X$ from the identity
to $s\epsilon$ is given by the weights
\[
                        (1-u)w_i+u\lambda_i(x)
                   \qquad (0\le u\le1).
\]
Over each simplex in the domain we can use the ordered union of
its indices with the finite list from the neighborhood argument.
The formula then makes sense continuously on that piece, and
commutes with faces and degeneracies.

For the full version use the same section followed by inclusion.
A point is now represented by a word of indices
$(i_0,\ldots,i_q)$ with weights $t_0,\ldots,t_q$. A given index
can occur in several separated positions. Keep this word in its
original order, then append the ordered list $(j_0,\ldots,j_r)$
used for the section near $x$. Give the longer word weights
\[
 \bigl((1-u)t_0,\ldots,(1-u)t_q,
              u\lambda_{j_0}(x),\ldots,u\lambda_{j_r}(x)\bigr).
\]
Every index used contains $x$. The formula respects deletion of
zero weights and addition of successive weights at repeated indices.
Different local choices for the appended list give the same point
since the extra weights vanish. This defines the required homotopy
over $X$ in the full realization. Finally the two augmentations
commute with the inclusion, proving the last assertion.
\end{proof}

The proof supplies actual maps and homotopies. Knowing that each point
of $X$ belongs to at least one member of the cover would only give a
choice of a vertex over that point. The functions $\lambda_i$ allow
the chosen vertex to change continuously using higher simplices.

\subsection{The calculation for the two-sphere}\label{c03:sphere}

Let $X=U\cup V$ with $U,V$ open and $A=U\cap V$. The ordered
\v{C}ech space realizes to the double mapping cylinder
\begin{equation}\label{c03:openpush}
       U\amalg (A\times I)\amalg V
                  \big/ \bigl((a,0)\sim a\in U,\ (a,1)\sim a\in V\bigr),
\end{equation}
where the quotient is taken on the entire disjoint union. This
description follows by discarding degenerate index lists. Equivalently,
a map out of the realization consists of a map on $U$, a map on $V$,
and a homotopy between the two restrictions to $A$.
If the cover is numerable, the augmentation of
\eqref{c03:openpush} is a homotopy equivalence.

\begin{example}[Two enlarged hemispheres]\label{c03:s2}
Let $z$ be the height on the unit sphere $S^2$ and choose $0<b<a<1$.
Take $U=\{z<a\}$ and $V=\{z>-a\}$. A subordinate partition of
unity is given by $\lambda_U=1-\lambda_V$ and
\[
 \lambda_V(x)=
 \begin{cases}
  0 & z(x)\le -b,\\
  (z(x)+b)/(2b) & -b\le z(x)\le b,\\
  1 & b\le z(x).
 \end{cases}
\]
In particular the section over an equatorial point is the midpoint
of its interval. The open sets are contractible, and the intersection
$A$ is homeomorphic to $S^1\times(-a,a)$ by the angular and height
coordinates. The map of spans
\[
\begin{tikzcd}
 U\arrow[d] & A\arrow[l,hook]\arrow[r,hook]\arrow[d] & V\arrow[d]\\
 * & S^1\arrow[l]\arrow[r] & *
\end{tikzcd}
\]
uses the angular projection in the middle. Each vertical arrow is
a homotopy equivalence. Hence the top double mapping cylinder is
homotopy equivalent to the suspension of $S^1$ by
Lemma~\ref{c03:invariance}. This recovers $S^2$ from the two disks
and their intersection.

There is a direct calculation in homology. Cover the double cylinder
by $U$ with the part of the cylinder at heights less than $2/3$,
and $V$ with the part at heights greater than $1/3$. The two pieces
retract to $U$ and $V$ and their overlap retracts to $A$. The
Mayer--Vietoris connecting map gives an isomorphism
\[
                 H_2(S^2;\Z)\ \xrightarrow{\ \cong\ }\ H_1(A;\Z).
\]
The generator is detected by the equatorial circle. Replacing each
nonempty intersection by a single point makes the ordered
realization a segment, the ordinary abstract nerve of this cover.
In that construction the group on the right has disappeared.
\end{example}

More generally, if every nonempty finite intersection of a numerable
open cover is contractible, we can replace each such space by a
point. In each degree of the ordered \v{C}ech space this map is a
homotopy equivalence of disjoint unions. The target is the ordered
simplicial set of the abstract nerve, viewed degreewise as a
discrete space. Proposition~\ref{c03:segal} and
Theorem~\ref{c03:recover} give the nerve theorem for these covers.
The hypothesis on intersections is exactly what fails in the
hemisphere example.

\section{The diagram of all intersections}\label{c03:hocolim}

For the two-open cover the double mapping cylinder joins three spaces.
With three open sets there are also triple intersections. Keeping only
the three double mapping cylinders leaves a triangle of intervals over
each point of a triple intersection. We need to fill the triangle.
With more open sets the same consideration leads to simplices of higher
dimension.

\subsection{Chains of maps}\label{c03:simp-replacement}

Let $\mathcal I$ be a small category and
$D\colon\mathcal I\to\Top$ a covariant functor. The ordinary colimit
glues the spaces $D(i)$ by identifying $x\in D(i)$ with $D(a)x\in D(j)$
for each arrow $a\colon i\to j$. A model for the
\emph{homotopy colimit}\index{homotopy colimit} uses the simplicial
replacement
\begin{equation}\label{c03:replacement}
  B_q(D)=
   \coprod_{i_0\xrightarrow{a_1}i_1\longrightarrow\cdots
                       \xrightarrow{a_q}i_q}D(i_0),
  \qquad
  \operatorname{hocolim}_{\mathcal I}D=|B_\bullet(D)|.
\end{equation}
The coproduct runs over all strings of $q$ composable arrows. The
face $d_0$ acts on the point by $D(a_1)$ and drops the first arrow.
The last face drops the last arrow without changing the point.
The remaining faces compose adjacent arrows. A degeneracy inserts
an identity morphism. Functoriality gives the simplicial identities,
including $d_0d_1=d_0d_0$ since
$D(a_2a_1)=D(a_2)D(a_1)$.

In degree one an arrow gives an interval from $x$ to $D(a_1)x$.
In degree two the path associated to a composite is compared with
the path obtained by traversing two intervals. The triangle indexed
by the pair of arrows gives this comparison. The quotient that
contracts every parameter simplex to its image in the colimit
defines a natural map
\[
          \operatorname{hocolim}_{\mathcal I}D
                            \longrightarrow\operatorname{colim}_{\mathcal I}D.
\]
For the category with the two nonidentity arrows of a span, all
strings of length at least two contain an identity. The homotopy
colimit consists of the three spaces joined by two cylinders with
a common end $A$. Reversing one cylinder and rescaling the two
intervals identifies it with $P(f,g)$.

A natural transformation $D\to D'$ that is an objectwise homotopy
equivalence induces a homotopy equivalence on \eqref{c03:replacement}.
The simplicial replacements are good since the degeneracies
include summands, and in each degree we have a disjoint union of
homotopy equivalences. Apply Proposition~\ref{c03:segal}. In particular
we may use objectwise weak equivalences when all the objects have
CW type.

\subsection{Subdivision of the cover diagram}\label{c03:subdivision}

Let $\mathcal I$ be the partially ordered set of finite nonempty
subsets $F$ of $J$ for which $U_F=\bigcap_{i\in F}U_i$ is nonempty.
Put an arrow $F\to G$ when $G\subseteq F$. The reverse inclusion
ensures that the maps $U_F\to U_G$ are inclusions. For this diagram
we have a homeomorphism over $X$
\begin{equation}\label{c03:coverhocolim}
  \operatorname{hocolim}_{F\in\mathcal I} U_F
                        \cong |\mathcal U_\bullet^{\mathrm{ord}}|.
\end{equation}

To construct it, let $b_F$ be the barycenter of the simplex on $F$,
with weight $1/|F|$ at each of its vertices. On a string
$F_0\supseteq\cdots\supseteq F_q$ take
\[
       (x,t)\longmapsto
                   \left(x,\sum_{\nu=0}^q t_\nu b_{F_\nu}\right)
                      \qquad (x\in U_{F_0}).
\]
The resulting weights are supported on $F_0$. If $t_0=0$ they
are supported on $F_1$, and we use the inclusion $U_{F_0}\to U_{F_1}$.
This is exactly $d_0$ of the simplicial replacement. The other face
relations are immediate from deleting zero terms, and equal consecutive
subsets allow addition of their weights.

Conversely, over $U_F$ subdivide the simplex on $F$ barycentrically.
The vertices of each small simplex are barycenters of a chain of
faces, which we list in decreasing order. Each such simplex, together
with the point $x\in U_F$, gives a point of the homotopy colimit
by the inclusion into the space indexed by its largest face. On
the boundary common to two small simplices the two formulas agree
by the face relations. The subdivision is finite on each simplex
and restricts to the ordinary barycentric subdivision on every
face. The formulas therefore give a continuous inverse on the
quotient. This proves \eqref{c03:coverhocolim}.

Combining this identification with Theorem~\ref{c03:recover} shows
why keeping the inclusions among all the intersections recovers $X$
for a numerable open cover. It also explains how one can change the
number of simplices used in that recovery without changing the number
of open sets in the original cover. A chain of faces in a subdivision
measures a different feature from the number of principal open sets
in the presentations of Chapter~\ref{ch:13}.

\section{Two simplicial directions}\label{c03:double}

The index of an intersection and a simplex inside that intersection
can vary independently. Taking singular simplices in each level of
$\mathcal U_\bullet$ gives sets
\[
 E_{p,q}=\Sing_q(\mathcal U_p).
\]
The first operators change or repeat open-set indices, and the
second operators restrict or repeat coordinates in a singular simplex.
The two families commute.\label{edit:N10} For example, a path in
$U_i\cap U_j$ has two kinds of faces. One kind views the whole path
in $U_i$ or in $U_j$. The other selects an endpoint in the
intersection. In Section~\ref{c07:stages} each direction will
instead refer to positions in a separate block of a simplex.
Again, changing positions in one block commutes with changing
them in another.

\begin{definition}\label{c03:bisimplicial}
A \emph{bisimplicial set}\index{bisimplicial set} is a functor
$E\colon\Delta^{\mathrm{op}}\times\Delta^{\mathrm{op}}\to\mathrm{Set}$.
Its \emph{diagonal}\index{diagonal!of a bisimplicial set}
is the simplicial set with $(\operatorname{diag}E)_q=E_{q,q}$
and operator $\theta^*$ given by the simultaneous action of
$(\theta,\theta)$.
\end{definition}

We can realize one direction at a time, starting with the simplicial
set $E_{p,\bullet}$ for each $p$. The resulting spaces
$|E_{p,\bullet}|$ form a simplicial space in $p$. The second
realization is the quotient of
\begin{equation}\label{c03:doubleformula}
 \coprod_{p,q\ge0}E_{p,q}\times
               \Delta^p_{\mathrm{top}}\times\Delta^q_{\mathrm{top}}
\end{equation}
by the relations in both directions. Taking the quotients in the
opposite order gives the same space. We denote it by $|E|_{\mathrm{it}}$.
To compare it with the diagonal we need the geometry of a product
of two simplices.

\subsection{A common subdivision of the unit interval}\label{c03:productsec}

\begin{proposition}\label{c03:product}
For simplicial sets $T$ and $V$ the projections induce a natural
homeomorphism
\[
                   |T\times V|\longrightarrow |T|\times |V|
\]
in compactly generated spaces.
\end{proposition}
\begin{proof}
First take $T=\Delta[p]$, $V=\Delta[q]$. The vertices of the
product are pairs $(i,j)$ with $0\le i\le p$ and $0\le j\le q$.
A simplex is a sequence of pairs nondecreasing in each coordinate.
It is nondegenerate precisely when consecutive pairs are distinct.
Thus the nondegenerate simplices are the strictly increasing chains
in the product partial order.

Let $u=(u_0,\ldots,u_p)$ and $v=(v_0,\ldots,v_q)$ be two sets
of barycentric coordinates. Divide the unit interval into consecutive
intervals of lengths $u_i$ and also into consecutive intervals of
lengths $v_j$. Their common subdivision has an interval of length
$w_{ij}$ for every pair of intervals with intersection of positive
length. In the order in which they occur, these pairs form a strictly
increasing chain. The lengths are the coordinates of a point on
its simplex, and
\[
                  \sum_j w_{ij}=u_i,\qquad \sum_i w_{ij}=v_j .
\]
This gives an inverse on points. A chain with positive
weights necessarily places each row and each column in a single
consecutive run. Its run lengths prescribe the two subdivisions,
so its weights are exactly the lengths of their intersections.
The original map is continuous from a finite complex to a Hausdorff
space. Its bijectivity proves it is a homeomorphism.

For general $T,V$, a pair of representatives in degrees $p,q$
gives maps $\Delta[p]\to T$ and $\Delta[q]\to V$. Use the inverse
just constructed, followed by the realization of the product of
these two maps. The construction on the standard simplices is
natural because it inverts a natural homeomorphism. It therefore
respects all changes of representatives. It descends continuously
to the product of the two realizations since products preserve
the defining quotients in each variable. This gives the required
inverse.
\end{proof}

\begin{example}\label{c03:square}
For $p=q=1$ put $u=(1-s,s)$ and $v=(1-t,t)$. For $t\le s$ the
successive vertices and weights are
\[
 \begin{array}{c|ccc}
       & (0,0)&(1,0)&(1,1)\\ \hline
       & 1-s & s-t & t .
 \end{array}
\]
For $s\le t$ the middle vertex is $(0,1)$ and the weights are
$1-t,t-s,s$. On $s=t$ the middle weight vanishes in both formulas.
The two triangles have a common diagonal. Projecting the first
triangle onto either interval repeats a vertex, but the triangle
itself is nondegenerate in the product. A simplex in a product
is degenerate only if the factors repeat a position simultaneously.
\end{example}

\subsection{The diagonal comparison}\label{c03:diagsec}

\begin{theorem}\label{c03:diagonal}
There is a natural homeomorphism
\[
            |\operatorname{diag}E|\ \longrightarrow\ |E|_{\mathrm{it}},
           \qquad [x,t]\longmapsto [x,t,t].
\]
If a map $E\to E'$ is a weak equivalence of simplicial sets in one
direction for every fixed degree in the other, it induces a weak
equivalence on diagonals.
\end{theorem}
\begin{proof}
For the first statement take the bisimplicial set of pairs of
maps into $[p]$ and $[q]$, respectively. Its bidegree $(a,b)$ is
$\Delta[p]_a\times\Delta[q]_b$. Its diagonal is
$\Delta[p]\times\Delta[q]$, and its iterated realization is the
product of the two topological simplices. The displayed map is then
Proposition~\ref{c03:product} for standard simplices.

An arbitrary $x\in E_{p,q}$ defines a map from this bisimplicial
set into $E$. It assigns to $(\alpha,\beta)$ the element
$(\alpha,\beta)^*x$. Apply the inverse product homeomorphism and
then the realization of this map on diagonals. This gives a map
from the summand of \eqref{c03:doubleformula} indexed by $x$ into
$|\operatorname{diag}E|$. The maps agree with all identifications by
naturality in each variable. Hence they define a continuous inverse
to the specified diagonal map.

For the second assertion assume the maps
$E_{p,\bullet}\to E'_{p,\bullet}$ are weak equivalences for all $p$.
Their realizations are weak homotopy equivalences of CW-complexes.
The simplicial spaces in the remaining variable are good. In fact
each degeneracy is induced by a monomorphism of simplicial sets
since it admits a face as a left inverse. Its realization is an
inclusion onto a subcomplex, up to the canonical identification
with its image. Proposition~\ref{c03:segal} now applies. The first
assertion transports the comparison of iterated realizations to a
weak equivalence of diagonals. The symmetric argument handles the
other direction.
\end{proof}

For the example $E_{p,q}=\Sing_q(\mathcal U_p)$, assume that all
finite intersections have CW type and the cover is numerable.
Evaluation gives maps
\[
              |\Sing(\mathcal U_p)|\longrightarrow\mathcal U_p
\]
which are natural weak equivalences and hence homotopy equivalences
in this case. Both simplicial spaces are good. We obtain
\[
    |\operatorname{diag}E|\ \cong\ |E|_{\mathrm{it}}
             \ \xrightarrow{\ \simeq\ }\ |\mathcal U_\bullet|
             \ \xrightarrow{\ \simeq\ }\ X .
\]
This makes the two roles of a simplex explicit. Its singular
coordinates describe an actual map into an intersection. The other
coordinates tell us how the intersection is included in the members
of the cover. The diagonal theorem allows us to use a single
simplicial set for the resulting homotopy type.

In Chapter~\ref{ch:04} we shall ask a question that requires a fixed
simplicial set. Given a simplex and an ordered interval of its
vertices, is its restriction constant? A weak equivalence can
preserve the entire homotopy type while changing the answer on
particular cells. For this reason we shall use the minimal Kan
complex of Chapter~\ref{ch:02} when defining length, and return to
realized diagrams of spaces when comparing presentations.
\chapterfinish
\gpPart{Geometric Homology Nilpotency}{We now work inside a minimal Kan complex. We seek disks in a length stage and a section realizing their integral projector. We test this requirement on spaces with very different fundamental groups.\par\medskip\normalsize\textit{Prerequisites.} We use Part I and elementary CW theory. The last example uses reduced powers modulo three.}
\chapter{Geometric Homology Nilpotency}\label{ch:04}

The two sections of the prologue differed by a class that bounded a
triangle. Where was the triangle? It was present in the nerve and absent
from its first skeleton. This distinction suggests a way of measuring the
length of a construction. We first specify the simplices on which it
may take place. We then examine the disks carried by those simplices,
including the boundaries they can fill. Finally we ask for a homotopy
section and compute its effect \emph{before} returning to the original
space.

\chaptergoal{Define geometric homology nilpotency for a connected
homotopy type, using the length stages of its minimal Kan complex.}{The image of the disks determines the entire integral projector
that a section must realize. The resulting homotopy invariant is bounded
below by normalized Lusternik--Schnirelmann category.}

\section{The disk of a cell}\label{c04:disks}

The characteristic disk of a cell comes with a map into the space.
\label{edit:N11}The map can identify points on its boundary. We
shall pass to a group in which the class of one such disk can be
added to another, counted several times or given the opposite sign.
The pair of triangles in Example~\ref{c04:toruscut} will show why
the set of cells alone loses essential information.

Let $U$ be a reduced simplicial set. It has just one vertex, denoted by
$*$. A simplex is \emph{constant} if it factors through this vertex. In
positive dimension a constant simplex is degenerate. A degenerate simplex
can still contain nonconstant faces.

For each $m$, form the free abelian group on the symbols $[\sigma]$ for
$\sigma\in U_m$, subject to the relation $[\sigma]=0$ whenever $\sigma$
is degenerate. The resulting group $C_m(U)$ has the nondegenerate
$m$-simplices as a basis. Every chain is a finite linear combination,
even when there are infinitely many cells of dimension $m$. Set
\[
          \partial[\sigma]=\sum_{i=0}^{m}(-1)^i[d_i\sigma]
                    \quad (m>0),\qquad \partial[*]=0 .
\]
If $\sigma=s_j\tau$, the terms with indices $j$ and $j+1$ cancel.
Every other term is degenerate. In the second boundary each pair of
deleted vertices occurs twice with opposite signs. We obtain the
\emph{normalized chain complex}\index{normalized chains}
$C(U)=C_*(U;\Z)$. We use $C_\Q(U)=C(U)\otimes\Q$ for its rational
version. These chains compute the integral and rational homology of
$|U|$. By the skeletal construction of Chapter~\ref{ch:01},
the cellular incidence numbers are exactly the signed sums of the
nondegenerate faces, with repetitions counted.

\begin{example}\label{c04:triangle}
For a group $G$ written multiplicatively, the first nontrivial boundary
in its nerve is
\[
                  \partial[g\mid h]=[h]-[gh]+[g].
\]
The symbol $[1]$ on the right denotes a degenerate edge and vanishes.
The quotient of $C_1(BG)$ by the boundaries therefore imposes
$[gh]=[g]+[h]$. It is the abelianization of $G$. In $B\Z$ we use
additive notation, so $[0]=0$ and $\partial[1\mid1]=2[1]-[2]$.
Induction on the positive integer $k$ gives $[k]=k[1]$ in homology,
and the face relation for $[k\mid-k]$ gives $[-k]=-[k]$.
The homomorphism sending $[k]$ to $k$ shows that $[1]$ has infinite
order.
\end{example}

There is a geometric interpretation of the symbols, the coefficients
and the relations used in this calculation. Write $U^{(t)}$ for the
$t$-skeleton. For $m\geq 1$ and $t=m,m+1$ put
\[
 D_{m,t}(U)=\pi_{m+1}\!\left(
       \Sigma\bigl(|U^{(t)}|/|U^{(m-1)}|\bigr)\right),
\]
where $\Sigma$ denotes reduced suspension. The quotient with $t=m$
is a wedge of $m$-spheres. The characteristic map of a cell becomes
a sphere map upon collapsing its boundary. We call the class of its
suspension the \emph{disk} of the cell.\index{disk of a cell}
Sums of disks are represented by a pinch of the source sphere. Reversing
its orientation changes the sign.

\begin{proposition}\label{c04:diskgroups}
The map $D_{m,m}(U)\to D_{m,m+1}(U)$ induced by inclusion identifies
naturally with the quotient
\[
               C_m(U)\longrightarrow
               C_m(U)/\partial C_{m+1}(U).
\]
\end{proposition}
\begin{proof}
Both suspended quotients have no positive cells in dimensions at most
$m$. The Hurewicz homomorphism in degree $m+1$ is consequently an
isomorphism. Desuspension in reduced homology identifies the resulting
homology group with the homology in degree $m$ of the cellular pair
$(|U^{(t)}|,|U^{(m-1)}|)$. Its degree $m$ group of cycles is the entire
cell group. The degree $m$ boundaries are zero for $t=m$, and are
$\partial C_{m+1}(U)$ for $t=m+1$. Naturality gives the assertion.
\end{proof}

Thus a chain may be tested for being a boundary even before requiring
that its cellular boundary vanish. The latter requirement follows if
the disk becomes null. For instance the disk $2[1]-[2]$ of the first
skeleton of $B\Z$ becomes null as soon as the triangle in
Example~\ref{c04:triangle} is available. The disk $[1]$ never becomes
null in this way.

The suspension is important in degree one. Before suspension the
fundamental group of a wedge of circles is free, and multiplication
depends on the order of the loops. Suspension supplies the abelian group
needed to measure integral coefficients. In the section problem later
in this chapter the entire space $|U|$ occurs, with its fundamental
group and all its higher homotopy information.

\GPReserve*{12\baselineskip}
\section{Cutting a simplex}\label{c04:cuts}

For an ordered list of positions $i_0<\cdots<i_t$ in a simplex
$\sigma$, let $\sigma[i_0,\ldots,i_t]$ be the corresponding face. We
write $\sigma|_{[a,b]}$ for restriction to the \emph{whole interval} of
positions from $a$ to $b$. The Alexander--Whitney diagonal is
\index{Alexander--Whitney diagonal}
\[
 \Delta[\sigma]=\sum_{p=0}^m
       [\sigma|_{[0,p]}]\otimes [\sigma|_{[p,m]}],\qquad \sigma\in U_m .
\]
At the cutting position $p$ the two faces share a vertex. A repeated
pair of adjacent positions belongs to one of the two intervals. The
formula therefore sends a degenerate simplex to zero after normalization.
Denote the generator of $C_0(U)$ by $1$. On positive degrees we use the
\emph{reduced diagonal}
\[
           \bar\Delta x=\Delta x-1\otimes x-x\otimes 1.
\]
Its terms have both factors of positive degree.

\begin{lemma}\label{c04:aw}
The Alexander--Whitney diagonal is a coassociative chain map. In
particular, applying the reduced diagonal until there are $t$ factors
amounts to summing over all cuts
$0=i_0<i_1<\cdots<i_t=m$ into $t$ intervals of positive dimension.
\end{lemma}
\begin{proof}
In either threefold diagonal, the indices are
$0\leq i\leq j\leq m$ and the factors are the restrictions to
$[0,i],[i,j],[j,m]$. This gives coassociativity. For the chain map
identity use
\[
 \partial(u\otimes v)=\partial u\otimes v+
                     (-1)^{|u|}u\otimes\partial v .
\]
At a cut $p$, deleting a vertex strictly to the left or strictly to
the right of $p$ gives the corresponding term in $\Delta\partial$.
In the right factor the sign is $(-1)^p(-1)^{i-p}=(-1)^i$ for
deletion of the original vertex $i$. The remaining terms delete the
shared vertex from one factor. Deleting the last vertex of the left
factor at cut $p$ gives the same tensor as deleting the first vertex
of the right factor at cut $p-1$, with signs $(-1)^p$ and $(-1)^{p-1}$.
This accounts for all end terms. Iteration on positive factors now
gives the assertion about cuts.
\end{proof}

For a disk of degree $m=p+q$, $p,q>0$, the component of this operation
in bidegree $(p,q)$ has a description on the two skeletal quotients.
The sphere of a cell is sent with degree one to the smash of the
spheres of its first $p$-face and last $q$-face. A degenerate factor
gives zero. The usual ordered orientation of the smash specifies the
sign. Suspending the resulting sphere maps gives the operation on
disks. Interchanging the two factors in the original degrees acts by
$(-1)^{pq}$.

\begin{example}\label{c04:toruscut}
For $[g\mid h]$ in $BG$ the reduced diagonal is $[g]\otimes[h]$.
If $g$ and $h$ commute, the chain
\[
     z=[g\mid h]-[h\mid g]
\]
is a cycle, and its reduced diagonal is
$[g]\otimes[h]-[h]\otimes[g]$. This tensor is fixed by the
\emph{graded} interchange, since both factors have degree one. For
the two coordinate generators of $\Z^2$, these are precisely the
two triangles obtained by dividing the square of the torus along
its diagonal. The disk $z$ is their signed difference. Their sum
would have the same support, as would $2z$. The integral fundamental class also depends on the relative sign and the multiplicity, which the support forgets.
\end{example}

A graded subgroup containing $1$, closed under $\partial$ and with
diagonal in its own tensor square, is a coaugmented differential
graded subcoalgebra. The coaugmentation sends the coefficient $1$ to
the vertex, and the counit projects onto degree zero. We use the
corresponding terminology over $\Q$. The inclusion of such a
subcoalgebra is \emph{strict}\index{strict subcoalgebra} when the
differential and diagonal agree with the given operations by equality
on chains. All our subcoalgebras have this meaning. In particular, a
tensor in the integral test must be a sum of tensors of integral disks
from the specified groups. The coefficients in this decomposition must themselves be integers.

A positive chain $x$ is called \emph{primitive} if
$\bar\Delta x=0$. The primitives form a subcomplex by
Lemma~\ref{c04:aw}. A subcoalgebra is graded cocommutative if
$\Delta=\tau\Delta$ on that subcoalgebra, where
$\tau(u\otimes v)=(-1)^{|u||v|}v\otimes u$. The two triangles of
Example~\ref{c04:toruscut} show that this condition can hold on a
subcoalgebra while failing on the individual cells supporting it.

\section{A length measured on simplices}\label{c04:length}

Let $K$ be a reduced minimal Kan complex representing a connected
homotopy type $X$. For a general space we work with its weak homotopy
type and make statements about domination and category on a CW
representative. The group $\pi_1K$ may be arbitrary. Only $K$ is
required to be Kan.

\begin{definition}\label{c04:ell}
Call an interval $[a,b]$ of a simplex $\sigma$ \emph{active} if
$\sigma|_{[a,b]}$ is nonconstant. The length $\ell_\Delta(\sigma)$
is the largest number of active intervals among the pieces of a
subdivision of its list of vertices, with common endpoints between
successive intervals. A vertex has length zero. Put
\[
                L_nK=\{\sigma\mid\ell_\Delta(\sigma)\le n\}.
\]
\end{definition}
\index{simplicial length}\index{length filtration}

There is a second description with a different convention at the
endpoints. It is the one used for building simplices of bounded
length. A block is a nonempty list of consecutive positions.
It is constant if the restriction of $\sigma$ to that block is
constant.

\begin{proposition}\label{c04:blocks}
A simplex is in $L_nK$ if and only if its vertices can be partitioned
into at most $n+1$ \emph{disjoint} constant blocks. The $L_nK$ form
an increasing sequence of simplicial subsets, with $L_0K=*$ and
union $K$.
\end{proposition}
\begin{proof}
An active interval crosses a separation between blocks. Two intervals
whose interiors are disjoint cannot cross the same separation. This
proves one bound. Conversely take the longest initial constant block
and start again at the next vertex. Each block other than the last,
together with the first vertex of the next block, is an active
interval by maximality. These intervals meet only at their endpoints.
Extending to the final vertex gives a subdivision with at least as
many active intervals as there are separations. Finally the inverse
images of the blocks under a monotone map are consecutive, possibly
empty, and still constant. This proves stability under every simplicial
operator. Singletons are constant, which gives the union assertion.
\end{proof}

\begin{example}\label{c04:nerve}
In $BG$ a nondegenerate $m$-simplex has $m$ nonidentity consecutive
edges. Thus $L_nBG=(BG)^{(n)}$. In a simply connected minimal Kan
complex every edge is constant. Two constant blocks of two vertices
each suffice for every $3$-simplex, including a nondegenerate one.
More generally, if every simplex of dimension $<d$ is constant,
$n+1$ active intervals require at least $(n+1)d$ edges. Consequently
\begin{equation}\label{c04:sk}
              K^{((n+1)d-1)}\subseteq L_nK .
\end{equation}
For a $(d-1)$-connected minimal Kan complex the hypothesis follows by
induction. Below degree $d$ every boundary is constant once all the
lower simplices are constant. The relative class of a filling of that
boundary lies in the zero group, so minimality identifies it with
the constant filling.
\end{example}

Write $C(r)=C(L_rK)$, and use a bar over a coaugmented complex for
its positive part. An interval cut of a simplex gives
\[
   \sum_{j=1}^t\ell_\Delta(\sigma|_{[i_{j-1},i_j]})
                         \leq\ell_\Delta(\sigma),
\]
since subdivisions of the pieces can be concatenated. Denote the
iterated reduced diagonal with $t$ factors by $\bar\Delta^{(t)}$.
A nonzero factor in normalized positive chains comes from an active
interval. Hence
\begin{equation}\label{c04:budget}
 \bar\Delta^{(t)}\overline{C(r)}
       \subseteq
       \sum_{\substack{a_j\ge1\\ \sum a_j\le r}}
       \overline{C(a_1)}\otimes\cdots\otimes\overline{C(a_t)} .
\end{equation}
In particular $\bar\Delta^{(r+1)}$ vanishes on $\overline{C(r)}$,
and both factors of every reduced cut at level $r$ are in $C(r-1)$.

The converse to the vanishing assertion would confuse a condition on
a simplex with cancellation in a chain. In any degree, two simplices
with identical proper interval faces have the same reduced diagonal.
Their difference is primitive even if some of those faces have
nonzero cuts. In using \eqref{c04:budget} we always control where the
individual terms of a chain are supported.

\begin{example}\label{c04:cancellation}
Here is a small illustration inside a minimal Kan complex. Take the
usual $K(\Z,2)$ whose $m$-simplices are normalized integral
$2$-cocycles on $\Delta[m]$. This simplicial abelian group is Kan.
Its minimality follows since simplices above degree two are determined
by their $2$-faces, and in degree two the cocycle value on the unique
triangle gives its relative homotopy class. On $\Delta[4]$ put
$z_t=\delta f_t$, where the $1$-cochain $f_t$ has the three entries
\[
 f_t(0,2)=-1,\qquad f_t(2,4)=-1,\qquad f_t(0,4)=t
\]
and is zero elsewhere. The faces $012$ and $234$ both have value
one. Every degeneracy would repeat two consecutive vertices in one
of these faces, so $z_t$ is nondegenerate. Its length is two. Its
only possible reduced cut is at vertex two, giving the tensor of the
two triangles of value one, independent of $t$. Since the face $024$
varies with $t$, $[z_1]-[z_0]$ is a nonzero primitive chain outside
$C(1)$. The two terms in the coproduct cancel while both simplices
remain in the support.\label{edit:N12} Section~\ref{c10:chains}
returns to this example to distinguish coradical length from the
length of the supporting simplices.

Here are the two ways of seeing length two on $z_t$. The upper
intervals share position $2$. Below, the greedy partition gives
three disjoint constant blocks.
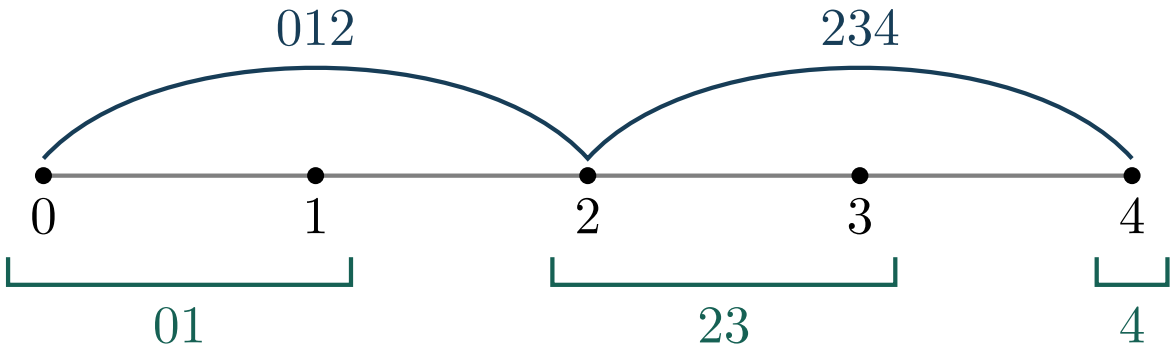
\begin{center}
\begin{tikzpicture}[x=1.8cm,y=0.87cm,thick]
\draw[black!50] (0,0)--(4,0);
\foreach \i in {0,...,4}{
  \fill (\i,0) circle (1.6pt);
  \node[below,font=\small] at (\i,-.02) {$\i$};
}
\draw[gpblue] (0,.13).. controls (.4,1.05) and (1.6,1.05)..(2,.13)
                   .. controls (2.4,1.05) and (3.6,1.05)..(4,.13);
\node[gpblue,above,font=\small] at (1,.83) {$012$};
\node[gpblue,above,font=\small] at (3,.83) {$234$};
\draw[gpgreen] (-.13,-.62)--(-.13,-.83)--(1.13,-.83)--(1.13,-.62)
             (1.87,-.62)--(1.87,-.83)--(3.13,-.83)--(3.13,-.62)
             (3.87,-.62)--(3.87,-.83)--(4.13,-.83)--(4.13,-.62);
\node[gpgreen,below,font=\small] at (.5,-.85) {$01$};
\node[gpgreen,below,font=\small] at (2.5,-.85) {$23$};
\node[gpgreen,below,font=\small] at (4,-.85) {$4$};
\end{tikzpicture}
\end{center}
\end{example}

\section{Choosing disks}\label{c04:direct}

Fix $n$ and write $W=L_nK$. The integral disks $A$ will form a
subcomplex of $C(W)$. Inside $A\otimes\Q$ we shall seek a smaller
complex $S$ of rational disks. We can do the work on any pointed
subset $Y\subseteq W$ and then include its chains in $C(W)$.
For example, the square of Example~\ref{c04:toruscut} calls for
all its edges over $\Z$, but its diagonal is redundant in rational
homology. Here is a recipe we will use for circles and tori.
The definition of the invariant will allow arbitrary choices
satisfying the tests in Section~\ref{c04:tests}.

\subsection{A direct choice on low-dimensional subsets}
\label{c04:low}
Take $A(Y)=C(Y)$. Include the unit and define the positive part of $S(Y)$ by the following operations on faces
of $Y$.
\begin{enumerate}
\item Start with all the nondegenerate edges. Remove an edge $x$
if it is the middle face $d_1$ of two triangles with respective
ordered outer edges $(a,b)$ and $(b,a)$, where $a$ and $b$ are
distinct nondegenerate edges. Here the ordered outer edges of a
triangle are $(d_2,d_0)$. Call the remaining set $E$.
\item Retain the elements of $E$ that never occur as an outer
edge of a nondegenerate triangle all three of whose faces belong
to $E$. This is one simultaneous test on $E$.
\item For $k\ge1$ take $k$ distinct retained edges $a_1,\ldots,a_k$.
If each permutation of this list determines a unique simplex of
$Y$ with those consecutive edges, take the alternating sum
\[
       \sum_{\rho\in\mathfrak S_k}
          \operatorname{sgn}(\rho)
          [a_{\rho(1)}\mid\cdots\mid a_{\rho(k)}].
\]
The bracket here denotes the simplex required by the test.
Use all these sums to generate the positive part of $S(Y)$ over
$\Q$.
\end{enumerate}
Changing the initial order of the edges changes at most the global
sign. The procedure works directly on simplices, before passing to homology. The first operation removes
diagonals such as the edge $gh=hg$ of the square in
Example~\ref{c04:toruscut}. The second operation detects edges which
have been subdivided in a different sense, as the following example
shows.

\begin{example}\label{c04:division}
In $B\Q$ take a positive number $b$ and consider the two triangles
$[b\mid b]$ and $[2b\mid b]$ and all their faces. The nondegenerate
edges are $[b],[2b],[3b]$. The first step retains all three.
The second step leaves $[3b]$ alone. The first two edges
occur as outer edges and $[3b]$ is a middle face only. The boundaries
are
\[
                2[b]-[2b],\qquad [b]+[2b]-[3b].
\]
The integral first homology of this small complex is generated by
$[b]$, while $[3b]$ spans it over $\Q$. Thus the integral disks
can be enlarged to express a division by three while the rational
choice remembers the original edge. This finite complex alone could
not compute the integral homology of $B\Q$. The complete construction
in Chapter~\ref{ch:05} uses infinitely many such steps.
\end{example}

\section{Disks and sections}\label{c04:tests}

We can state the algebraic tests for any pair of groups $A,S$
of disks supported on a pointed subset $U\subseteq W$. This will also
give a useful way of calculating at the entire stage $W$.
Throughout, we require strict inclusions of coaugmented differential
graded subcoalgebras
\begin{equation}\label{c04:strict}
                  A\subseteq C(U),\qquad
                  S\subseteq A\otimes\Q.
\end{equation}
In particular, a failure of closure under the integral boundary
or an integral cut disqualifies the proposed integral disks.
These inclusions are a prerequisite for all four tests.
\label{edit:N13}The first three tests concern the disks. The fourth,
(R), will ask for a homotopy section inducing exactly the lifts
singled out by the integral disks. Once we have stated the first
three tests, we shall construct the homomorphism this section must
induce.
\GPReserve{12\baselineskip}
\label{rev:F01}\begin{description}[leftmargin=2.8em,labelwidth=2.1em]
\item[\textup{(I)}] The inclusion $A\to C(K)$ induces an isomorphism
in integral homology in every degree.
\item[\textup{(Q)}] The subcoalgebra $S$ is graded cocommutative and
finite dimensional in each degree. Its inclusion into $A\otimes\Q$
induces an isomorphism in homology.
\item[\textup{(P)}] For every $r$ with $1\le r\le n$ one has
\begin{equation}\label{c04:persistence}
     \overline S\cap\partial C_\Q(L_rK)
                        \ \subseteq\ C_\Q(L_{r-1}K).
\end{equation}
\end{description}
We call $S$ the \emph{rational core}\index{rational core} of the pair.
Only the core is required to have finite type. For instance $S_1$
can have dimension one even when $A_1$ has infinite rank. Condition
(I) requires a specific isomorphism, the one induced by inclusion in
the chains of $K$. It allows extra homology in $U$.

Condition (P), called \emph{persistence},\index{persistence}
is tested in the ambient length filtration. Suppose $x\ne0$ is
a positive element of $S$ and $r$ is the smallest index with
$x\in C_\Q(L_rK)$. Then $x$ cannot be a boundary at that index.
Conversely, this assertion for every $x$ proves (P). If
$x$ bounds at some index $t$ and does not lie in the preceding
stage, then $t$ is its first index. In terms of disks, denominators
of $x$ and of a proposed filling may be cleared together. The
boundary test then uses Proposition~\ref{c04:diskgroups} in $L_rK$.
When $K=BG$, a boundary in the $r$-skeleton is carried by its
$(r-1)$-skeleton, so (P) holds automatically. In a general minimal
Kan complex a stage can contain simplices of arbitrarily high
dimension.

\subsection{The integral projector}\label{c04:projector}
For $U$ containing the disks, write $j_U:|U|\hookrightarrow|K|$.
All homology in the following calculation is integral. By (I) we can
define
\begin{equation}\label{c04:lambda}
\begin{aligned}
 \lambda_{A,U}&=H(A\longrightarrow C(U))\,
                    H(A\longrightarrow C(K))^{-1},\\
 P_{A,U}&=\lambda_{A,U}(j_U)_*,\qquad
 \mathcal D_U=\im\bigl(H(A)\to H_*(U;\Z)\bigr).
\end{aligned}
\end{equation}
Thus $(j_U)_*\lambda_{A,U}=\id$. Every $z\in H_*(U;\Z)$ has the
decomposition
\[
             z=P_{A,U}z+(z-P_{A,U}z)
             \quad\text{in}\quad
             \mathcal D_U\oplus\ker(j_U)_* .
\]
Both summands are forced. In fact $(j_U)_*$ restricted to
$\mathcal D_U$ is an isomorphism, so the intersection of these groups
is zero. This is the \emph{disk projector}.\index{disk projector}
The same inverse determines the lifts of torsion classes.

The fourth condition asks for an actual map of spaces.
\begin{description}[leftmargin=2.8em,labelwidth=2.1em]
\item[\textup{(R)}] There exists $s:|K|\to|U|$ such that
\[
                 j_Us\simeq\id_{|K|},
                  \qquad \im s_*\subseteq\mathcal D_U .
\]
\end{description}
The map $s$ is a homotopy section. Its existence can be expressed
in the homotopy category of Chapter~\ref{ch:02}, even when $U$
lacks horn fillers.

\GPReserve{13\baselineskip}
\begin{theorem}[Exact realization]\label{c04:exact}\index{exact realization}
For a homotopy section of $j_U$, the following conditions are
equivalent.
\begin{enumerate}
\item $\im s_*\subseteq\mathcal D_U$.
\item $\im s_*=\mathcal D_U$.
\item $s_*=\lambda_{A,U}$.
\item $(s j_U)_*=P_{A,U}$.
\end{enumerate}
Under these conditions $s j_U$ is homotopy idempotent.
\end{theorem}
\begin{proof}
The first condition makes $s_*$ an inverse to the restriction of
$(j_U)_*$ to $\mathcal D_U$. This inverse is unique and is
$\lambda_{A,U}$, with image exactly $\mathcal D_U$. Right
composition with $(j_U)_*$ now gives the fourth condition. Conversely,
right composition of the fourth equality with $s_*$ gives the third.
Finally $s j_U s j_U\simeq s j_U$.
\end{proof}

For the direct rule $A=C(U)$, condition (I) makes $P_{A,U}$ the
identity. A homotopy section, if one exists, then automatically
has the correct effect. For general $A$ a section may miss the
prescribed image, as the prologue illustrated on the whole bouquet.
In either case (R) requires a map of spaces realizing the prescribed
effect on homology.

\subsection{The invariant on the whole stage}\label{c04:full}
\begin{definition}[Geometric homology nilpotency]\label{c04:def}\label{rev:P1}
Let $X$ be a connected CW type with minimal Kan complex $K$.
At level $n\ge0$ put $W=L_nK$. Call $n$ \emph{admissible} if
there are strict subcoalgebras
$A\subseteq C(W)$ and $S\subseteq A\otimes\Q$ as in
\eqref{c04:strict}, satisfying (I), (Q) and (P), and a map
$\sigma:|K|\to|W|$ such that
\[
              j_W\circ\sigma\simeq\id_{|K|},\qquad
              \sigma_*=\lambda_{A,W}.
\]
Set $\hg(X)=\min\{n\ge0\mid n\text{ is admissible}\}$,
with $\min\varnothing=+\infty$.
\end{definition}
\index{geometric homology nilpotency}

By Theorem~\ref{c04:exact}, the last requirement is precisely (R)
on $W$. An isomorphism of minimal Kan complexes carries constant
blocks to constant blocks and preserves the diagonal and boundary.
It transports the pair, its lifts and the section to the corresponding
stage. Applying the inverse proves invariance of the minimum by the
uniqueness result of Chapter~\ref{ch:02}.

Since $L_0K=*$, condition (R) shows that $\hg(X)=0$ precisely
when $X$ has the type of a point. If $H_m(X;\Q)$ is infinite
dimensional for any single $m$, then $\hg(X)=+\infty$ by (I),
flatness of $\Q$ over $\Z$, and (Q). The domain of definition
therefore includes spaces where finiteness is already precluded by
ordinary homology.

\GPReserve{16\baselineskip}
\begin{proposition}[Extension of support]\label{c04:monotone}\label{edit:N15}
Suppose a pair on $Y\subseteq W$ satisfies \eqref{c04:strict} and
(I), (Q), (P), (R) at level $n$. Then every $m\ge n$ is admissible.
In particular, $\hg(X)\le n$ if and only if $n$ is admissible.
\end{proposition}
\begin{proof}
Inclusions preserve the strict subcoalgebras, and the maps to
$C(K)$ are unchanged. Condition (P) uses the ambient stages all
along. At each new index $r>n$ the entire core already lies in
$C_\Q(L_{r-1}K)$. If $i:|Y|\hookrightarrow |W|$ is the inclusion,
functoriality in \eqref{c04:lambda} gives
\begin{equation}\label{c04:natural}
               i_*\lambda_{A,Y}=\lambda_{A,W}.
\end{equation}
Take $\sigma=i\circ s$ for the section $s$ in (R). Composing once
more with $|W|\to|L_mK|$ gives the same conclusion at level $m$.
If $\hg(X)\le n$, take $Y$ to be the whole least admissible stage.
The reverse implication is the definition of the minimum.
\end{proof}

For an upper bound we may build disks anywhere in $W$. For a
lower bound we must exclude every admissible choice on $W$
(Section~\ref{c05:summary}). Can one ordinary subset $Y$ determine
both families of disks by its incidences and still allow exact
realization there? Theorem~\ref{c06:reading} answers this question
at the same level. We first derive a lower bound that uses only
the existence of a section.

\section{A category bound from barycentric coordinates}\label{c04:category}

The normalized Lusternik--Schnirelmann category $\cat(Z)$ of a
path-connected CW complex is the least $n$ for which $Z$ is covered
by $n+1$ open sets whose inclusions into $Z$ are nullhomotopic.
The contraction takes place in $Z$ and may leave the open set.
\index{Lusternik--Schnirelmann category}

To obtain a cover from the length of a simplex, we use the fat
wedge formulation \cite{CLOT2003}. For a chosen basepoint $*$ put
\[
 T^{n+1}Z=\{(z_0,\ldots,z_n)\in Z^{n+1}\mid
                            z_i=*\text{ for some }i\}.
\]
A deformation of the diagonal into this fat wedge gives the category
bound $\cat(Z)\le n$. To see the direction we need, take an open
neighborhood of the basepoint contractible in $Z$, available for a
vertex of a CW complex. Its inverse images under the final coordinate
maps form a cover. Each inclusion is homotopic to the corresponding
coordinate map on that set and can then be contracted.

\begin{theorem}\label{c04:cat}\label{edit:N87}
If $U$ is any pointed simplicial subset of $L_nK$, then
$\cat(|U|)\le n$. Consequently
\[
                         \cat(X)\le\hg(X).
\]
\end{theorem}
\begin{proof}
View barycentric coordinates $t_0,\ldots,t_m$ of a point in a simplex
as lengths of successive subintervals $J_0,\ldots,J_m$ of $[0,1]$.
For $0\le i\le n$ put $I_i=[i/(n+1),(i+1)/(n+1)]$. On this simplex
define $r_i$ by sending the old coordinates to
\[
                   t'_a=(n+1)\operatorname{length}(J_a\cap I_i).
\]
The new coordinates are nonnegative and sum to one. Inserting a zero
coordinate inserts another zero. Combining two adjacent coordinates
combines their images, since lengths add. Thus the maps descend
continuously to the realization, and linear interpolation of coordinates
gives $r_i\simeq\id_{|U|}$.

A partition into at most $n+1$ constant blocks places at most $n$
separations on the interval, according to the cumulative masses of the
blocks. At least one $I_i$ has no separation in its interior. All
positive coordinates of $r_i$ then belong to a single constant block,
so $r_i$ sends the given point to the vertex. The product of the
$r_i$ therefore takes values in $T^{n+1}|U|$. This proves the first
bound. For the second, a section as in (R) exhibits $|K|$ as dominated
by $|L_nK|$. Pull back a categorical cover by the section and compose
its contractions with $j_W$ for $W=L_nK$, using $j_W\sigma\simeq\id$. This gives a
categorical cover of $|K|$ of the same size.
\end{proof}

The category bound for $|U|$ uses only the lengths of the simplices.
The disks first matter when we ask which section can be used. We shall now
calculate several minima and then examine a space on which all the
sections at the category level fail the prescribed homology condition.
\chapterfinish
\chapter{Bounds, Computations, and Obstructions}\label{ch:05}

The triangle in the prologue gave a relation between two loops. What
would happen if we used a sequence of such triangles to divide a loop
by every positive integer? The result will be a two-dimensional
subspace of a rather large classifying space. We shall see the section,
the integral disks and their rational core in this subspace. In our
last example the disks and a section will be available separately,
and the obstruction will concern their agreement. To detect it we
shall need a map that records both sides of a cut.

\chaptergoal{Determine what it costs to realize a prescribed splitting
at the length stage that carries the disks.}
{For an abelian group $G$ we compute $\hg(BG)$ and show that it
equals $\cat(BG)$. \label{r3:witness}We then construct a finite simply connected
space of category two. At length two the disks satisfy (I), (Q) and
(P), and a homotopy section exists. Exact realization first occurs
at length three.}

\section{How to obtain a lower bound}\label{c05:bounds}

Write $K$ for a reduced minimal Kan complex and $B=|K|$. For a
simplicial subset $U\subseteq K$ write $j_U:|U|\to B$ for its
inclusion. Homology has integral coefficients unless another
coefficient group is indicated. A construction at length $n$ gives
an upper bound. To prove that the answer is $n$, one must rule out
\emph{all} the shorter choices. There are three places to look.

First, condition (R) gives a homotopy section of $j_{L_nK}$.
Consequently $(j_{L_nK})_*$ is split surjective and
$(j_{L_nK})^*$ is split injective.
The category bound of Chapter~\ref{ch:04} therefore has a familiar
numerical consequence. If $u_1,\ldots,u_k$ have positive degrees
and nonzero cup product over some field, then
\[
                        k\leq\cat(B)\leq\hg(B).
\]
A cover by $k$ categorical open sets would lift the $k$ classes
to relative classes, one relative to each member. Their product would
lift to the group relative to the whole space and would be zero.
The same argument works for a commutative coefficient ring.

Second, the rational core must represent \emph{every} rational
homology class by a cycle with graded cocommutative diagonal on
chains. That condition will exclude every finite length for a closed
orientable surface of genus at least two.

Third, given a strict pair $(A,S)$ in the full stage, we may consider
the particular splitting
\[
 \lambda_{A,L_nK}
    =H(A\longrightarrow C(L_nK))\,H(A\longrightarrow C(K))^{-1}.
\]
If a map induces this splitting, the images of integral classes after
reduction modulo a prime must obey the naturality of homology
operations. This gives an obstruction that remains available even
when ordinary sections exist and the strict conditions on the two
coalgebras have been met.

For an upper bound we work in $W=L_nK$ as in
Definition~\ref{c04:def}.\phantomsection\label{rev:five-stage}
Often the disks lie in a smaller subset $Y\subseteq W$ whose
inclusion $j_Y$ into $B$ is a homotopy equivalence. Take $A=C(Y)$
inside $C(W)$. This gives (I), since homology is computed by
normalized chains. If $i:|Y|\to|W|$ is inclusion and $h$ is a
homotopy inverse of $j_Y$, then
\[
       j_W i h\simeq\id_B,\qquad
       (i h)_*=i_*(j_Y)_*^{-1}=\lambda_{A,W}.
\]
Thus (R) holds on the whole stage. The projector $P_{A,Y}$ is
the identity, and $P_{A,W}$ has image $i_*H_*(Y)$.
We still have to exhibit $S$ and check (Q) and (P).

\section{Making division visible in a nerve}\label{c05:division}
\index{circle!rationalization of}
\index{classifying space!simplicial length}

The point has value zero. For a group $G$ the nerve $BG$ has one
vertex, and its nondegenerate $m$-simplices are the words
$[g_1\mid\cdots\mid g_m]$ with no identity entry. Each of the
$m$ consecutive edges is active, so the length of this simplex
is $m$. We will use the equality of Example~\ref{c04:nerve},
\begin{equation}\label{c05:nerve}
                       L_nBG=(BG)^{(n)} .
\end{equation}
We write $BG$ also for its realization when referring to its homotopy
type. One useful feature of \eqref{c05:nerve} is that condition
(P) is automatic. Every boundary in the $r$-skeleton has degree
at most $r-1$, hence is already supported by the $(r-1)$-skeleton.

\noindent\textbf{The circle and finite bouquets.}\phantomsection\label{rev:five-wedge}%
\index{bouquet of circles}
Let $F_m$ be free on $g_1,\ldots,g_m$, with $1\le m<\infty$.
The subcomplex $Y\subseteq L_1BF_m$ generated by the edges
$[g_i]$ realizes to a bouquet of $m$ circles. Its universal cover
is a tree. Thus $|Y|$ and $BF_m$ are aspherical, and the inclusion
is a homotopy equivalence since it takes a free basis of the
fundamental group to a free basis. Take $A=C(Y)$ and
$S=A\otimes\Q$. Each edge is a primitive cycle, so (Q) holds,
and the preceding argument gives the exact section.
Since $H_1(BF_m)=\Z^m$ and the stage of length zero is a point,
even (I) requires length one. The nonzero first cohomology also
gives the lower bound one for category. We have proved
\[
       \cat\Bigl(\bigvee_{i=1}^m S^1\Bigr)
       =\hg\Bigl(\bigvee_{i=1}^m S^1\Bigr)=1 .
\]
For $m=1$ we use additive notation and write $[1]$ for the edge.
For $m\ge2$ the fundamental group is nonabelian.

\subsection{A finite block of triangles}

Use additive notation in $B\Q$. For $a>0$ let $C_a$ be the simplicial
circle generated by $[a]$. Given $a=mb$, with $m\geq 2$, form the
subset $D(a,b)$ generated by
\[
                     [kb\mid b],\qquad 1\leq k<m .
\]
The three faces of the $k$th triangle, in order, are $[b]$,
$[(k+1)b]$ and $[kb]$. The triangle makes the concatenation of
$[kb]$ and $[b]$ homotopic to $[(k+1)b]$.

\begin{example}\label{c05:thirds}
For $m=3$ we obtain the two triangles of Example~\ref{c04:division}.
In the drawing the vertices are all identified. So are the three
directed edges labeled $b$, with their indicated orientations.
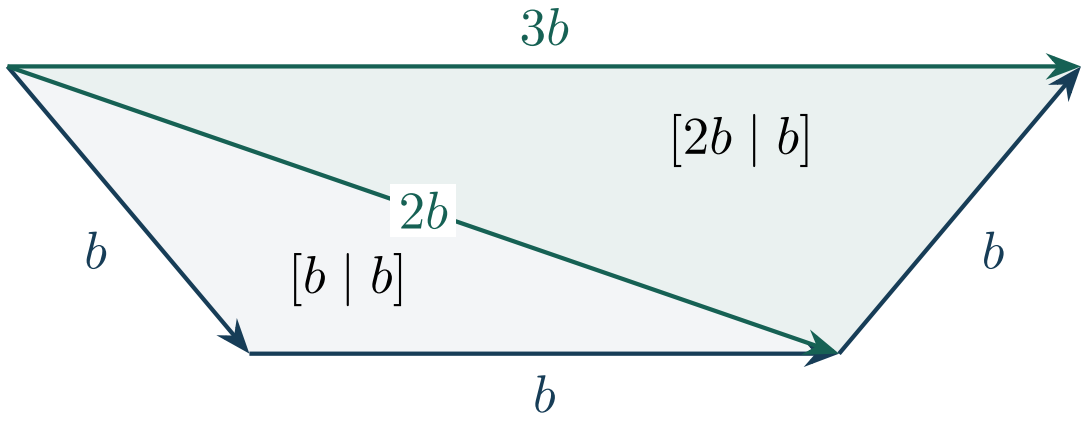
\begin{center}
\begin{tikzpicture}[font=\small,>=Stealth]
 \coordinate (a) at (0,1.9);
 \coordinate (b) at (1.6,0);
 \coordinate (c) at (5.5,0);
 \coordinate (d) at (7.1,1.9);
 \fill[gpblue!5] (a)--(b)--(c)--cycle;
 \fill[gpgreen!9] (a)--(c)--(d)--cycle;
 \draw[->,gpblue,thick] (a)--node[below left]{$b$}(b);
 \draw[->,gpblue,thick] (b)--node[below]{$b$}(c);
 \draw[->,gpblue,thick] (c)--node[below right]{$b$}(d);
 \draw[->,thick,gpgreen] (a)--node[above]{$3b$}(d);
 \draw[->,thick,gpgreen] (a)--node[fill=white,inner sep=1.5pt]{$2b$}(c);
 \node at (2.25,.49) {$[b\mid b]$};
 \node at (4.85,1.41) {$[2b\mid b]$};
\end{tikzpicture}
\end{center}
With $\gamma_c$ denoting the loop of the edge $[c]$, their
relations give
\[
   \gamma_{2b}=\gamma_b^2,\qquad
   \gamma_{3b}=\gamma_{2b}\gamma_b=\gamma_b^3
                           \quad\text{in }\pi_1|D(3b,b)|.
\]
Collapse the triangle $[2b\mid b]$ across its middle face $[3b]$,
then collapse $[b\mid b]$ across $[2b]$. The final circle is
$C_b$. The two outside edges of the last triangle have been
identified, so one must check that the collapse descends to the
quotient. A deformation retraction of the ordinary triangle onto
its two outside edges fixes those edges pointwise. It therefore
respects their identification at every time.
\end{example}

The same proof works for any $m$. Process the triangles in descending
order of $k$. At each step $[(k+1)b]$ occurs only once in the
remaining triangles. We obtain a strong deformation retraction onto
$|C_b|$. Under this retraction the inclusion of $|C_a|$ has degree
$m$. The entire block lies in $L_2B\Q$.

\subsection{The infinite union}

Set $a_j=1/j!$ for $j\geq 1$, and put
\[
 Y_N=C_1\cup\bigcup_{1\leq j<N}D(a_j,a_{j+1}),
 \qquad Y=\bigcup_{N\geq1}Y_N .
\]
The positive edge labels of a block lie in $[a_{j+1},a_j]$.
Consecutive blocks meet in the circle at their common endpoint,
and blocks farther apart share only the vertex and its degeneracies.
It follows by induction that $|Y_N|$ retracts by deformation onto
$|C_{a_N}|$. The map to the next circle has degree $N+1$.

Every sphere and every homotopy between two sphere maps into $|Y|$
has image in a finite subcomplex, hence in some $|Y_N|$. We thus
obtain
\[
  \pi_1|Y|=\varinjlim\bigl(
     \Z\xrightarrow{\,2\,}\Z\xrightarrow{\,3\,}\Z
                      \xrightarrow{\,4\,}\cdots\bigr)=\Q,
      \qquad \pi_i|Y|=0\quad(i>1).
\]
The identification with $\Q$ sends the generator at stage $N$ to
$a_N$. These are exactly the homomorphisms induced by inclusion
in $B\Q$. Whitehead's theorem makes $j_Y$ a homotopy equivalence.

The edge $[1]$ can be recognized from the triangles. It is the
unique nondegenerate edge that never occurs as an outside face of
a nondegenerate triangle. All other edges occur as $[kb]$ or $[b]$
in some block. Take
\[
                  A=C(Y),\qquad S=\Q 1\oplus\Q[1].
\]
The edge is primitive, and every transition between circles is
an isomorphism on rational homology. Thus $S\to C_{\Q}(Y)$ is a
quasi-isomorphism. The homotopy inverse of $j_Y$, followed by
inclusion in the second stage, realizes the required splitting.

\begin{proposition}\label{c05:circle}
For the circle and its rationalization,
\[
                 \hg(S^1)=1<2=\hg(K(\Q,1)).
\]
\end{proposition}
\begin{proof}
The construction gives the upper bound two. A section at length one
would embed $\Q=H_1(B\Q)$ into the first integral homology of a
graph. Every subgroup of a free abelian group is free abelian.
The group $\Q$ is nonzero and divisible, which excludes this
possibility.
\end{proof}

The telescope with these degrees gives the classical calculation
of LS-category for $K(\Q,1)$ in \cite[Examples 1.9 and 4.10]{CLOT2003}.
The triangles above place the calculation inside the prescribed
minimal nerve. In particular, the obstruction to a general
rationalization inequality already occurs for a nilpotent space.
We return to it in Chapter~\ref{ch:07}.

\section{Tori and groups of finite rank}\label{c05:tori}
\index{torus!alternating chains}
\index{abelian group!geometric homology nilpotency}

Here is the general answer for abelian groups. The rank of $G$ is
$\dim_{\Q}(G\otimes\Q)$. The group $\Q$ in the preceding section
has rank one and requires infinitely many generators.

\begin{theorem}\label{c05:abelian}
For an abelian group $G$ one has
\[
\hg(BG)=\cat(BG)=
\begin{cases}
 r & G\cong\Z^r,\quad r<\infty,\\
 r+1 & G\text{ torsion-free of finite rank } r
                                    \text{ and nonfree},\\
 \infty & G\text{ has torsion or infinite rank}.
\end{cases}
\]
\end{theorem}

The proof proceeds in three steps. We first obtain a lower bound
from the top homology of a complex dominating $BG$. Then we construct
explicit subsets in a product of nerves. Finally we remove the
hypothesis that the group splits into rank-one summands.

\subsection{A restriction on top homology}

\begin{lemma}\label{c05:domination}
If $\cat(BG)\leq n$ for a discrete group $G$, then $BG$ is dominated
by a CW complex of dimension at most $n$. In particular
$H_i(BG)=0$ for $i>n$ and $H_n(BG)$ is free abelian.
\end{lemma}
\begin{proof}
Let $\widetilde B\to B=|BG|$ be the universal covering with left
deck action of $G$. Each member $U_i$ of a categorical open cover
$U_0,\ldots,U_n$ admits a section $\sigma_i$ of the covering, by
lifting a homotopy from a constant map to the inclusion. Choose
a partition of unity $\phi_i$ subordinate to this cover.

For a lift $\tilde b$ of $b$ and each $i$ with $\phi_i(b)>0$,
there is a unique $g_i$ such that
$\tilde b=g_i\sigma_i(b)$. Send $\tilde b$ to the point of the join
of $n+1$ copies of the discrete set $G$ having weights $\phi_i(b)$
and vertices $g_i$ in the indicated factors. This is continuous.
The labels are locally constant where the corresponding sections are
defined, and outside the support of a weight the label is immaterial.
The map is equivariant for the diagonal $G$-action.

The quotient $D=G^{*(n+1)}/G$ has dimension $n$. The pullback along
$B\to D$ of the principal $G$-bundle over $D$ is the original
covering, as the equivariant map gives an isomorphism on each
fiber. The classifying map $D\to B$ therefore makes the composite
$B\to D\to B$ homotopic to the identity. In dimension $n$ the
homology of $D$ is a subgroup of the free group of cellular chains.
This proves both assertions.
\end{proof}

\subsection{The integral torus}

Take $G=\Z^r$, $r\geq1$, with basis $e_1,\ldots,e_r$. In the product
of the $r$ nerves take the product $Y$ of the circles generated by
the basis edges. A nondegenerate simplex of the product has an
active edge in some coordinate at each consecutive position.
Each coordinate can be active only once, so $\dim Y\leq r$.
The inclusion realizes the usual homotopy equivalence of this
torus with $B\Z^r$.

Take $A=C(Y)$. For an index set $I$ in increasing order, put
\[
 z_I=\sum_{\rho\in\mathfrak S_k}\operatorname{sgn}(\rho)
       [e_{i_{\rho(1)}}\mid\cdots\mid e_{i_{\rho(k)}}],
       \qquad I=\{i_1<\cdots<i_k\},
\]
and put $z_{\varnothing}=1$. For $k=2$ the calculation reads
\[
 \begin{aligned}
 z_{\{1,2\}}&=[e_1\mid e_2]-[e_2\mid e_1],\\
 \overline\Delta z_{\{1,2\}}
      &=[e_1]\otimes[e_2]-[e_2]\otimes[e_1].
 \end{aligned}
\]
The terms of the boundary cancel because the two orders have the
same sum. This is the fundamental square of the torus triangulated
along its diagonal.

In general the internal faces of $z_I$ cancel in pairs by exchanging
neighbors. The outside faces cancel by moving the first letter to
the end. The Alexander--Whitney formula gives
\[
       \Delta z_I=\sum_{J\amalg L=I}
                   \epsilon(J,L)z_J\otimes z_L ,
\]
where $\epsilon(J,L)$ is the sign of placing the ordered list $J$
before the ordered list $L$. Exchanging the lists gives the Koszul
sign $(-1)^{|J||L|}$. This is a strictly graded cocommutative
coalgebra of cycles. The shuffle formula for the cross product
shows that these cycles represent the exterior basis of the homology
of the torus. Their rational span $S$ therefore satisfies (Q).
The homotopy equivalence supplies (I) and (R). The nonzero
product of the $r$ degree-one cohomology generators gives the lower
bound $r$. The case $r=0$ is the point.

\subsection{Several independent divisions}

Suppose first that $G=\bigoplus_{i=1}^r G_i$ where $0\ne G_i\subseteq\Q$.
A noncyclic $G_i$ is the increasing union of infinite cyclic groups
$a_j\Z$ with $a_j=m_ja_{j+1}>0$ and $m_j\geq2$. To see this, enumerate
the elements and keep the distinct nonzero groups generated by
successive finite initial segments. Each is cyclic by clearing
denominators.

A product of $r$ two-dimensional telescopes can have dimension $2r$.
We can make all the required divisions in dimension $r+1$. Start
with the torus of the initial circles and change just one coordinate
at a time. In that coordinate adjoin the next block $D(a,b)$,
taking its product with the current circles of the other
coordinates. Cycle through the noncyclic factors indefinitely.
Every added piece has dimension at most $r+1$.

The new piece meets the preceding union exactly in its initial
torus. In each coordinate the old positive edge labels are at
least the current label and the new ones are at most that label.
In the changing coordinate a triangle of the new block cannot
have both outside edges equal to the old label. Thus the only
common simplices are in the product of the current circles.
Retraction first of the preceding finite union and then of the
new piece shows inductively that the enlarged union retracts onto
its last torus. Its limit $Y$ maps by inclusion to $BG$ by a
homotopy equivalence, as is seen on homotopy groups just as for
$B\Q$.

Again let $A=C(Y)$. For $S$ use the rational span of the
alternating chains $z_I$ of the initial torus, including the unit.
Every transition multiplies one degree-one generator by a nonzero
integer and fixes the others. It is an isomorphism on rational
homology in every degree by the exterior basis calculation.
Passing to the union proves (Q), and $j_Y$ gives (I) and (R)
at length $r+1$.

\subsection{Arbitrary abelian groups}

\begin{proof}[Completion of the proof of Theorem~\ref{c05:abelian}]
Suppose $G$ is torsion-free of finite rank $r$ and nonfree. It
embeds in $G\otimes\Q\cong\Q^r$ and is therefore countable.
Start with $r$ independent elements. Adjoin the members of an
enumeration one at a time and omit repetitions of the subgroup
generated so far. This gives
\[
 L_1\subsetneq L_2\subsetneq \cdots,\qquad
 L_j\cong\Z^r,\qquad G=\bigcup_jL_j .
\]
The inclusions have finite indices $m_j>1$. The sequence continues
indefinitely since a finitely generated torsion-free abelian group
is free.

Realize these inclusions by cellular maps of $r$-tori. The mapping
telescope is a CW complex of dimension $r+1$. Each finite
telescope retracts onto its last torus and the same compactness
argument as before shows that the infinite telescope is a
$K(G,1)$. Its homology vanishes above degree $r$, and orientations
can be chosen so that
\[
 H_r(BG)=\varinjlim\bigl(
   \Z\xrightarrow{\,m_1\,}\Z\xrightarrow{\,m_2\,}\Z
                                      \longrightarrow\cdots\bigr).
\]
The map of top homology is given by the determinant, whose
absolute value is the index. This limit is a rank-one subgroup
of $\Q$ with unbounded denominators, hence is noncyclic and
cannot be free. Lemma~\ref{c05:domination} implies
$\cat(BG)\geq r+1$.

For the upper bound we construct the pair on the entire stage.
Let
$W=(BG)^{(r+1)}$ and write $C_i=C_i(BG;\Z)$. Put $A_i=C_i$
through degree $r$. The group $\partial C_{r+1}$, as a subgroup of
$C_r$, is free. Lift a basis to $C_{r+1}$ and take its span as
$A_{r+1}$. Put $A_i=0$ above $r+1$. Then
$\partial:A_{r+1}\to\partial C_{r+1}$ is an isomorphism. This gives
(I), and both factors of every reduced cut have degrees at most
$r$, so the coalgebra inclusion is strict.

For $S$ take the alternating chains of a basis of $L_1$ and the
unit. The nerve inclusions $BL_j\subset BG$ give a nested union
with union $BG$, since any word involves only finitely many group
elements. The maps of tori induce rational homology isomorphisms
in every degree, as each is invertible over $\Q$ in degree one.
The alternating chains therefore compute $H_*(BG;\Q)$. They are
in $A\otimes\Q$ by degree, so (Q) follows, and (P) is automatic.

A homotopy equivalence from the telescope to $|BG|$ can be made
cellular. It then takes values in $|W|$. Precomposition with its
homotopy inverse gives a homotopy section of $j_W$. Since
$(j_W)_*$ is an isomorphism through degree $r$ and the homology
of $BG$ vanishes above $r$, this section necessarily induces
$\lambda_{A,W}$. This proves $\hg(BG)\le r+1$ by
Definition~\ref{c04:def}.

For the remaining cases we use the fact that a connected covering has category at most that of its base. Over the inverse
image of a categorical open set lift the homotopy to a point,
starting with the inclusion. The final map has image in a discrete
fiber. Paths from each point of that fiber to one common point
complete the contraction in the covering space. Every subgroup
$H$ of $G$ gives a covering of type $BH$. If $G$ has infinite rank,
it has subgroups $\Z^k$ for arbitrarily large $k$, and the lower
bound for tori applies.

If $G$ has torsion it has a subgroup of order $p$ for some prime
$p$. The classifying space of this subgroup has infinite category.
For instance, take the quotient of the infinite complex unit sphere
by the $p$th roots of unity. It is the total space of a circle
bundle over $\CP^\infty$ whose Euler class is $p$ times a
generator, up to sign. This follows by raising the transition
functions of the Hopf bundle to the $p$th power. The Gysin sequence
modulo $p$ shows that the pullback from the base is injective.
The powers of the degree-two generator give arbitrarily long
nonzero products. This completes the proof.
\end{proof}

\section{A test in degree two}\label{c05:torusclasses}
\index{surface!obstruction in degree two}
\index{diagonal!cocommutativity on chains}

\label{r3:tori}Which individual classes in degree two admit a cycle with graded
cocommutative Alexander--Whitney diagonal? For a group, the alternating
chain of the square gives a complete answer.

\begin{proposition}\label{c05:toruscriterion}
For a discrete group $G$, the classes in $H_2(BG;\Q)$ represented
by cycles whose Alexander--Whitney diagonal is graded cocommutative
are exactly the span of the images of the fundamental class of the
torus.
\end{proposition}
\begin{proof}
Write the group law multiplicatively. In normalized chains an
entry equal to $1$ makes the word zero. The reduced cut of
$[x\mid y]$ is $[x]\otimes[y]$. Since the sign for switching
two factors of degree one is $-1$, the coefficient matrix must
be skew-symmetric. Our chain is therefore a linear combination of
\[
 F(a,x)=[x\mid x^{-1}a]-[x^{-1}a\mid x],
 \qquad
 \partial F(a,x)=[x^{-1}ax]-[a].
\]
Here $a$ is the product of the two entries of the first word.
Regard $F(a,x)$ as an oriented edge from $a$ to $x^{-1}ax$ in a
graph with vertex set $G$. A cycle of chains gives a cycle in this
graph. We may omit the coordinate $[1]$ in normalized degree one because all edges incident with the identity are loops.

The chain has finite support. A spanning tree in each component of
the support writes the graph cycle as a linear combination of closed
walks, allowing edges to be traversed backwards. The following
identity explains what becomes of a walk in homology. Put
$b=x^{-1}ax$ and $c=z^{-1}x^{-1}a$. Expanding the three boundaries
gives
\begin{align*}
 &\partial\bigl([x\mid z\mid c]+[z\mid c\mid x]
                             +[c\mid x\mid z]\bigr)\\
 &\hspace{2em}= F(a,x)+F(b,z)-F(a,xz).
\end{align*}
Taking $z=x^{-1}$ shows how to reverse an edge modulo boundaries.
The general formula then composes two successive edges. A closed
walk whose successive labels have product $w$ reduces to $F(a,w)$
with $w^{-1}aw=a$. Consequently $w$ and $w^{-1}a$ commute, and
$F(a,w)$ is the image of the alternating fundamental cycle under
the homomorphism $\Z^2\to G$ determined by this commuting pair.
Conversely, maps of a torus to $BG$ are classified, up to free
homotopy, by such homomorphisms up to conjugation. The alternating
cycle has the required symmetry.
\end{proof}

\begin{corollary}\label{c05:surface}
If a connected space $X$ satisfies (I) and (Q) at some finite
length, then $H_2(B\pi_1X;\Q)$ is spanned by images of tori.
For the closed orientable surface $\Sigma_g$ of genus $g\geq2$,
\[
                \cat(\Sigma_g)=2,\qquad
                \hg(\Sigma_g)=\infty .
\]
\end{corollary}
\begin{proof}
The map $K\to B\pi_1X$ taking a simplex to its consecutive edge
classes induces a surjection in degree-two homology. Build a
classifying space of $\pi_1X$ from a CW model of $X$ by killing
its higher homotopy groups with cells of dimensions at
least three. No relative cells occur through dimension two, so the
inclusion induces a surjection on $H_2$. After identification of the
targets this inclusion is homotopic to the classifying map.
Conditions (I) and (Q) give a representative of each rational homology class of $X$
in $S$. Naturality of the diagonal and
Proposition~\ref{c05:toruscriterion} give the assertion.

The surface is aspherical, and a map $T^2\to\Sigma_g$ of nonzero
degree would induce an injection on $H^1(-;\Q)$ by Poincar\'e
duality. Given a nonzero class in degree one, choose a dual class
whose product with it evaluates to one on $[\Sigma_g]$. The
pullback of this product evaluates to the degree on $[T^2]$.
Since $2g>2$, such an injection is impossible.
No torus represents the fundamental class. The cup product and
the dimension of the surface give its category.
\end{proof}

Thus even a finite surface can have $\hg=\infty$.\label{edit:N16}
Every rational homology diagonal is graded symmetric, yet the
fundamental class of $\Sigma_g$ lacks a symmetric cycle representative
for $g\ge2$.

\label{r3:torusfactor}In $\Sigma_g\times T^2$ the torus factor does supply a nonzero
class with such a representative. A pair satisfying (I) and (Q)
would also supply one for the surface class after projection.
Corollary~\ref{c05:surface} rules this out.

The four-cell complex of Section~\ref{c05:fourcells} fails at a
later step. At length two its disks exist, and the obstruction lies
in realizing their prescribed lifts by a section.

\section{When a homology splitting can be realized}\label{c05:realization}
\index{section!prescribed homology splitting}
\index{cohomological dimension}

We next separate the topological problem from the construction
of the disks. Suppose a subcomplex $W$ of a CW complex $B$ contains
its $n$-skeleton. A homotopy section of $j:W\to B$ has only one
possible effect in degrees below $n$, by the long exact sequence
of the pair. In degree $n$ its value may be changed by spheres.
Here are two useful forms of this observation.

\begin{lemma}\label{c05:skeleton}
Let $B$ be connected and of the homotopy type of a CW complex of
dimension at most $n$, with $n\geq2$. If $B^{(n)}\subseteq W\subseteq B$
is a subcomplex, every graded section $\lambda$ of
$j_*:H_*(W)\to H_*(B)$ is induced by a homotopy section of $j$.
\end{lemma}
\begin{proof}
Take a cellular homotopy equivalence $h:E\to B$ from a complex
of dimension at most $n$ and write $h_0$ for the resulting map
to $W$. The difference $\lambda h_*-(h_0)_*$ in degree $n$ takes
values in
\[
                    N=\ker(H_n(W)\to H_n(B)).
\]
The relative cellular sequence shows that $N$ is generated by
the attaching spheres of the missing $(n+1)$-cells. Each generator
is represented by a sphere nullhomotopic in $B$. By moving
basepoints along paths and adding maps of spheres we can realize
every element of $N$ in this way.

Since $E$ has no $(n+1)$-cells, $H_n(E)$ is the subgroup of
cycles in $C_n^{\mathrm{cell}}(E)$. The quotient is a subgroup
of the free abelian group of $(n-1)$-chains and is free. Extend
the difference to a homomorphism on the $n$-chains by choosing
a splitting. In the interior of each $n$-cell pinch off a sphere
and map it to $W$ by the element just prescribed, preserving the
original map on the boundary. This changes the effect on cycles
by exactly the chosen difference. After inclusion into $B$ the
added spheres contract, so the modified map still composes to
$h$ up to homotopy. Precompose with a homotopy inverse to $h$.
\end{proof}

\begin{example}\label{c05:sklength}
Let $K$ be a $(d-1)$-connected minimal Kan complex, $d\geq1$.
Suppose $|K|$ has a CW model of dimension $m\geq2$.
If $n\geq\lfloor m/d\rfloor$, then $(n+1)d-1\geq m$. The
estimate \eqref{c04:sk} gives
\[
                  K^{(m)}\subseteq K^{((n+1)d-1)}\subseteq L_nK .
\]
Consequently every integral homology splitting on the full stage
is realized by Lemma~\ref{c05:skeleton}. For $d=4$ and $m=15$
this applies at length three. At length two the estimate only
supplies the $11$-skeleton, leaving the effect on the top cell
undecided.
\end{example}

\subsection{Local coefficients and the dimension of a group}

For a group $G$, the inequality $\operatorname{cd}_{\Z}G\leq n$
means that $H^q(BG;\mathcal M)=0$ for every $q>n$ and every
local system of abelian groups $\mathcal M$. Such a system assigns
an abelian group to each point and isomorphisms to paths, depending
only on the relative homotopy classes of paths and respecting
concatenation. Fixing a basepoint gives the equivalent description
by a $G$-module. Cellular cochains may be computed by assigning
values to chosen lifts of the cells in the universal cover and
extending equivariantly.

The next proof uses the elementary obstruction theory of sections
of a fibration \cite{c05ObsTheory}. We recall the steps to make clear
where local coefficients enter the argument.
For a fibration with simply connected fiber $F$, extending over a
$(k+1)$-cell asks whether the already chosen section on its boundary
defines zero in $\pi_kF$ after trivializing over the disk up to fiber
homotopy equivalence. The resulting classes constitute the obstruction
cocycle with values in the system $\pi_kF$. A change on the $k$-cells
by a cochain $u$ changes this cocycle by the coboundary of $u$.
The cellular incidences give the signs and the paths to the faces
give the transports. Thus vanishing of the cohomology class permits
an extension after correction on the $k$-cells.

\begin{proposition}\label{c05:local}
Let $B$ be a connected CW complex and $W$ a subcomplex containing
$B^{(n)}$, $n\geq2$. Suppose $H^q(B;\mathcal M)=0$ for every
local system of abelian groups and every $q>n$. Then each graded
integral homology splitting of $j:W\hookrightarrow B$ is realized
by a homotopy section.
\end{proposition}
\begin{proof}
Replace $j$ by its mapping path fibration $p:E\to B$, with
$E\simeq W$. Its fiber $F$ is $(n-1)$-connected by cellular
approximation. Obstruction theory gives a section $s_0$ of $p$,
since all obstruction groups in degrees $k+1$ for $k\geq n$
vanish. We identify $H_*(E)$ with $H_*(W)$. For $q>n$ the
hypothesis with constant coefficients $\Q/\Z$ implies
$H_q(B)=0$. The universal coefficient theorem gives
$\operatorname{Hom}(H_q(B),\Q/\Z)=0$. Any nonzero cyclic subgroup
would admit a nonzero map to $\Q/\Z$, extending over $H_q(B)$
by injectivity of $\Q/\Z$. Only
degree $n$ needs to be prescribed.

As in Lemma~\ref{c05:skeleton}, put $N=\ker j_*$ in degree $n$.
The Hurewicz homomorphism followed by inclusion of the fiber in
$E$ induces an epimorphism of local systems
\[
                       \varphi:\pi_nF\longrightarrow N,
\]
where $N$ is constant. To see constancy in the target, transport
the fiber along a path. In the total space the transported map is
homotopic to the original map. To see surjectivity, each attaching
sphere of a missing $(n+1)$-cell has a nullhomotopy in $B$ given
by its disk, and hence lifts to the homotopy fiber.

The two arrows
\[
 H^n(B;\pi_nF)\longrightarrow H^n(B;N)
              \longrightarrow \operatorname{Hom}(H_n(B),N)
\]
are surjective. The first assertion follows from the vanishing of
$H^{n+1}(B;\ker\varphi)$ and the second follows from the universal
coefficient theorem. Lift $\lambda_n-(s_0)_*$ to a cellular
cocycle $u$ in the first group. Modify $s_0$ on the $n$-cells by
the elements $u(e)$, orienting each difference sphere as new
minus old. The obstruction on the $(n+1)$-cells remains zero
since $u$ is a cocycle. Higher extensions exist by the same
vanishing hypothesis and preserve the modified $n$-skeleton.
These successive extensions define a section on the whole complex
by the weak topology. On a cellular $n$-cycle the difference in
homology is the sum of the images of the difference spheres, with
the coefficients of the cycle. This is precisely evaluation of
$\varphi_*[u]$. Composition with $E\simeq W$ gives the desired
homotopy section.
\end{proof}

\begin{corollary}\label{c05:cd}
Let $G$ be a discrete group and $n\geq2$. Then $\hg(BG)\leq n$
if and only if $\operatorname{cd}_{\Z}G\leq n$ and the full
$n$-skeleton admits a strict pair satisfying (I) and (Q).
Moreover $\hg(BG)$ is finite if and only if the following two
conditions hold.
\begin{enumerate}
\item The integral cohomological dimension of $G$ is finite.
\item $C_{\Q}(BG)$ has a finite-dimensional, coaugmented, graded
cocommutative differential subcoalgebra whose inclusion is a
quasi-isomorphism.
\end{enumerate}
\end{corollary}

\begin{proof}
A homotopy section into the $n$-skeleton makes restriction to
that skeleton injective on cohomology with every local system
from $BG$. This gives the dimension bound. Conversely (P) is
automatic and Proposition~\ref{c05:local} realizes the prescribed
splitting, proving (R). To pass from a shorter witness to the
$n$-skeleton, include both the chains and the section. Inclusion
carries the prescribed splitting to the new one by
\eqref{c04:lambda}, and (P) remains automatic.

For the finiteness assertion the core of a finite-length witness
is finite-dimensional, since it has finite type in each degree
and its degrees are bounded. Conversely choose $n\geq2$ at least
the cohomological dimension and at least the largest degree in a
finite-dimensional core $S$ as in the statement. Take all integral
chains through degree $n$ and lift a basis of the boundaries of
degree $n$ to chains of degree $n+1$. Their span gives the last
group of a strict integral coalgebra $A$, as in the proof for
torsion-free abelian groups. It satisfies (I) because the homology
above $n$ vanishes. We have $S\subseteq A\otimes\Q$, so (Q)
follows. The first assertion now gives $\hg(BG)\leq n+1$.
\end{proof}

\section{Four cells and a prescribed section}\label{c05:fourcells}
\index{disk projector!obstruction to realization}

In the prologue we could reject the section going around the
second circle and back along the first, then take the first circle
itself. Can one always remedy a failure of agreement by choosing
different disks or a different section? The next result answers
this question in a finite simply connected complex.

\begin{theorem}[Four cells and the failure of exact realization]
\label{c05:gap}\label{edit:N17}
There is a finite $3$-connected CW complex $X$ with one cell
in each positive dimension $4,8,11,15$ and no other positive cells
such that
\[
                        \cat(X)=2<3=\hg(X).
\]
At length two there exists a strict pair satisfying (I), (Q)
and (P), with zero differential and graded cocommutative integral
diagonal. For every strict pair satisfying (I) and (Q) at that
length, no map $|K|\to|L_2K|$ induces $\lambda_{A,L_2K}$.
\end{theorem}

In the statement, the existence at length two concerns the disks
alone. An ordinary section into that full stage also exists. We
will show this directly below. To prove the failure of exact
realization we will compare two different computations of the
same class. A boundary in a pair of spaces will prescribe its
coefficients over $\Z$. A cohomology operation will then give a
contradiction modulo three. For a first reading, the table in
Section~\ref{c05:summary} shows how this example differs from
the circle, the tori and the surfaces. The calculation below
explains the last row of that table.

\subsection{Two operations we will use}

The \emph{Pontryagin product}\index{Pontryagin product} in
$H_*(\Omega X)$ is induced by concatenation, with the left loop
traversed first. We denote the graded commutator by
\[
                       [u,v]=uv-(-1)^{|u||v|}vu .
\]
For the suspension of a connected pointed CW complex $P$ with
free integral homology the Bott--Samelson theorem gives
\[
                H_*(\Omega\Sigma P;\Z)
                    \cong T(\widetilde H_*(P;\Z)).
\]
Here $T$ is the tensor algebra and the inclusion of the letters
is induced by the adjunction map $P\to\Omega\Sigma P$.
See \cite{BottSamelson1953,c05James}. In particular the words in
a basis of reduced homology are an integral basis. The homology
suspension is obtained by suspending a class and applying the
evaluation $\Sigma\Omega X\to X$. It annihilates products of
positive-degree classes. Evaluation on a concatenated
loop factors up to homotopy by pinching the suspension interval
and evaluating the two projections separately. Both projections
annihilate a product of two positive-dimensional classes.

The second operation detects information lost on passing to
rational homology. At the prime three the first reduced power
$\mathcal P^1$ raises cohomological degree by four. We use its
dual operation in homology
\[
       \mathcal P^1_*:H_j(-;\F_3)\longrightarrow H_{j-4}(-;\F_3).
\]
One can define it on finite CW complexes by transposition and
then take the direct limit over finite subcomplexes. We use four
properties \cite{c05Steenrod}. The operation is natural for maps
of spaces, commutes with suspension, sends a cohomology class
$t$ of degree two to $t^3$ in cohomology, and satisfies
the Cartan formula. For an external product the homology formula is
\[
 \mathcal P^1_*(u\times v)
     =(\mathcal P^1_*u)\times v+u\times(\mathcal P^1_*v).
\]
The sign is positive because the degree change is even. Naturality
with respect to loop multiplication gives the corresponding
formula for the Pontryagin product.

\subsection{A pair of cells detected modulo three}

Let $\eta:S^4\to S^3$ be the suspension of the Hopf map. Since
$\eta$ is a suspension and $\pi_4(S^3)=\Z/2$, its composite with
a degree-two map of $S^3$ is nullhomotopic. Thus the degree-two
map extends to
\[
               g:\Sigma\CP^2=S^3\cup_{\eta}e^5\to S^3 .
\]
Let $\zeta:S^6\to\Sigma\CP^2$ attach the top cell of
$\Sigma\CP^3$. Let $[4]$ denote a map of degree four on $S^6$ and
put
\[
 \alpha'=g\zeta,\qquad \alpha=\alpha'[4],\qquad
             U=S^3\cup_{\alpha}e^7,\qquad
             W=\Sigma U\vee S^{11}.
\]
The group $\pi_6(S^3)=\Z/12$ gives $3\alpha=0$
\cite{c05Toda}. The comparison of mapping cones gives maps
\[
        \Sigma\CP^3\longrightarrow S^3\cup_{\alpha'}e^7
                               \longleftarrow U .
\]
Their degrees on homology in dimensions three and seven, in that
order, are $(2,1)$ and $(1,4)$. They are all invertible modulo
three. Since $\mathcal P^1t=t^3\ne0$ for the degree-two generator
of $\CP^3$, stability and naturality show that the top homology
class of $U$ goes to its bottom class under $\mathcal P^1_*$,
with suitable orientations. This also shows that $\alpha$ is
nonzero, since the same operation would vanish on a wedge of the
two spheres.

The suspension description of $W$ gives
\begin{equation}\label{c05:letters}
 H_*(\Omega W)=T(x,z,a),\qquad |x|=3,\quad |z|=7,\quad |a|=10 .
\end{equation}
The generators come from $U\vee S^{10}$. They are primitive for
the ordinary homology diagonal on the loop space. The
diagonal of $U$ is primitive in positive homology by degree,
and the last class comes from a sphere. These Hopf algebra
primitives are being used for the following computation of a
Whitehead product.

\subsection{A spherical representative of a cubic word}

\begin{lemma}\label{c05:cubic}
There is a map $f_3:S^{14}\to\Sigma U$ whose adjoint has integral
Hurewicz image
\[
                          [x,[x,z]]=x^2z-zx^2 .
\]
\end{lemma}
\begin{proof}
Write $i:S^4\to\Sigma U$ for the bottom inclusion. We use the
generalized Whitehead product of two maps from suspensions, with
the orientation for which its adjoint is the Samelson product
in the indicated order. Recall that if the two adjoints have
sources $P$ and $Q$, their commutator in the loop space is
canonically nullhomotopic on $P\vee Q$. \label{r3:smash}Extend this nullhomotopy
over $P\times Q$ by the cofibration of the wedge, using based CW
models. The resulting map factors through $P\wedge Q$ and represents
the Samelson product. On primitive homology classes of the sources
it gives the graded commutator. This follows by expanding the two
diagonals in the product $uvu^{-1}v^{-1}$ of maps, using that
inversion induces the negative on primitives. The commutator of
primitive elements is again primitive, so we can apply this formula
twice.

Consider
\[
 b=[i,[i,\id_{\Sigma U}]]:
              \Sigma(S^3\wedge S^3\wedge U)=\Sigma^7 U
                                                \longrightarrow\Sigma U .
\]
The adjoint sends the top class to $[x,[x,z]]$. The domain still
has two cells. On the bottom $S^{10}$, naturality gives the
composite of $i$ with
$b_0=[\iota_4,[\iota_4,\iota_4]]:S^{10}\to S^4$, where $\iota_4$
is the identity of $S^4$. Use homotopy extension to make these
representatives agree on the bottom sphere. Form the pushout of
$\Sigma^7U\leftarrow S^{10}\xrightarrow{b_0}S^4$. It is
\[
                 D=S^4\cup_{b_0\circ\Sigma^7\alpha}e^{14}.
\]
The attaching class is annihilated by three. Toda's computation
$\pi_{13}(S^4)=(\Z/2)^3$ \cite{c05Toda} therefore makes it zero.
Choose an equivalence $D\simeq S^4\vee S^{14}$ relative to $S^4$
and a map $k:S^{14}\to D$ of degree one on the top quotient.

We must check that this choice gives the desired integral
coefficient. The homology suspension
$H_{13}(\Omega D)\to H_{14}(D)$ is an isomorphism. The tensor
algebra on letters of degrees three and thirteen has just the
second letter in degree thirteen. The adjoint of $k$ and the
adjoint of the map $\Sigma^7U\to D$ consequently give the same
class on their top generators, as their suspensions agree.
The maps $b$ and $i$ induce a map $D\to\Sigma U$. Its composite
with $k$ is the required $f_3$.
\end{proof}

\subsection{The attaching map and its consequences}

View $i$ and $f_3$ as maps to $W$, and denote the inclusion of the
other summand by $i_{11}$. Attach the last cell by
\[
 f=[i,i_{11}]+f_3:S^{14}\longrightarrow W,\qquad
                         X=W\cup_f e^{15}.
\]
The adjoint of $f$ has integral Hurewicz image
\begin{equation}\label{c05:relation}
            r=[x,a]+[x,[x,z]]=xa-ax+x^2z-zx^2 .
\end{equation}
Let $e_4,e_8,e_{11},e_{15}$ denote the generators of the
reduced cellular homology of $X$. They are all free. Orient the
top generator so that
\begin{equation}\label{c05:delta15}
    \overline\Delta e_{15}
          =e_4\otimes e_{11}+e_{11}\otimes e_4 .
\end{equation}
To justify the coefficient, attach the two cells for $[i,i_{11}]$
and $f_3$ separately to $W$. The sum of their two characteristic
disk classes gives a map from $X$ to this enlarged space,
restricting to the inclusion on $W$ and having degrees $(1,1)$
on the top cells. The first attaching map gives a map from
$S^4\times S^{11}$ into the first cone of degree one up to sign
on the top cell. The second cone is a wedge with $S^{11}$.
The product of the two dual generators thus evaluates to a unit on
the first cell and to zero on the second. These are the only positive degrees available whose sum is fifteen. This proves \eqref{c05:delta15}.

A suspension has category at most one, and attaching a cone
raises category by at most one \cite{CLOT2003}. The nonzero product
therefore gives $\cat(X)=2$. The projection of $W$ onto $S^{11}$
extends over $X$, since both summands of the attaching map project
trivially. In particular the class dual to $e_{11}$ is pulled
back from the sphere. With a bar denoting reduction modulo three,
we have
\begin{equation}\label{c05:p15}
                         \mathcal P^1_* \bar e_{15}=0.
\end{equation}

Only the following low degrees in the loop homology of $X$ will
be needed.
\begin{equation}\label{c05:loopgroups}
 H_k(\Omega X)=
  \begin{cases}
     T(x,z,a)_k & k<13,\\
     T(x,z,a)_{13}/\Z r & k=13 .
  \end{cases}
\end{equation}
The pair $(X,W)$ is $14$-connected, and its first relative homotopy
group is $\Z$ in degree fifteen by relative Hurewicz, with the
characteristic disk as generator. Passing to loops shifts relative
homotopy groups down by one. Both loop spaces are simply connected,
so relative Hurewicz again applies. In degree fourteen the
boundary of the relative generator is the Hurewicz image of the
adjoint of $f$, up to orientation. The homology exact sequence
gives \eqref{c05:loopgroups}. The group in degree thirteen is
free, since one coefficient of $r$ is a unit. This completes
the calculation through degree thirteen.

Write $a'=a+[x,z]=a+xz+zx$. The relation becomes $[x,a']=0$.
The classes $a$ and $a'$ have the same homology suspension.
Their behavior modulo three differs. On reductions of the letters,
suppressing bars in the following formulas, we have
\begin{equation}\label{c05:loopop}
\begin{aligned}
  \mathcal P^1_*z&=x,&
  \mathcal P^1_*x&=\mathcal P^1_*a=0,\\
  \mathcal P^1_*(xz)&=\mathcal P^1_*(zx)=x^2,&
  \mathcal P^1_*(x^2)&=0 .
\end{aligned}
\end{equation}
The first line follows by naturality from $U\vee S^{10}$ and
the second by the Cartan formula. Thus $\mathcal P^1_*a'=2x^2$
is nonzero. The distinction between $a$ and $a'$ suggests an
obstruction, but it leaves open the possibility of choosing
different lifts. We need to control all their possible cuts.

\section{An ordinary section and a cut map}\label{c05:geo}
\index{section!of a length stage}
\index{Alexander--Whitney diagonal!geometric cut}

Two facts will be used when we return to the four cells.
\label{edit:N18}Proposition~\ref{c05:ordinary} gives an ordinary
section at length two. Proposition~\ref{c05:cut} realizes the cut
by a map of spaces. We need this map to apply naturality of the
homology operation modulo three to every possible lift of the top
class in Section~\ref{c05:all}.

Both proofs will use an auxiliary simplicial
set. It is useful to recall a gluing argument for this purpose.

\begin{lemma}\label{c05:glue}
Suppose $p:E\to H$ is a map of simplicial sets whose pullback
over every simplex $\Delta[k]\to H$ has contractible realization.
Then $p$ is a weak equivalence.
\end{lemma}
\begin{proof}
More generally consider the projection after change of base by
$D\to H$. Filter $D$ by skeleta. The assertion is true over the
vertices. At the next step, attach a coproduct of simplices along
their boundaries. Pullback preserves the pushout since it is
computed degreewise in sets over a fixed set. The inclusions of
boundaries, and their pullbacks, realize to cofibrations. By
induction the comparison is a weak equivalence on the boundaries
and the previous skeleton, and by hypothesis it is one over the
simplices. The gluing lemma gives the result on the new skeleton.
Pass to the union using compactness of spheres and of their
homotopies. Apply this with $D=H$.
\end{proof}

\subsection{From a compression of the diagonal to a section}

\begin{proposition}\label{c05:ordinary}
For a reduced Kan complex $K$ one has $\cat(B)\leq n$ if and only
if $j_{L_nK}:|L_nK|\to B$ has a homotopy section.
\end{proposition}
\begin{proof}
A section gives the category bound by the argument of
Section~\ref{c04:category}. For the other direction
let $D\subset K^{n+1}$ be the fat wedge and form the simplicial set
\[
 H=\{(x,\gamma)\in K\times(K^{n+1})^{\Delta[1]}\mid
              \gamma(0)=(x,\ldots,x),\ \gamma(1)\in D\}.
\]
Write $p:H\to K$ for projection. Its realization describes the
homotopy pullback of the diagonal and the inclusion of $|D|$.
The endpoint map of the simplicial path object is a Kan
fibration, and constant paths give a weak equivalence into that
object. Realization preserves finite limits in compactly generated
spaces and sends Kan fibrations to Serre fibrations \cite{GoerssJardine}.
Thus we may use this realized path object to compute the pullback
up to homotopy. A compression of the diagonal into $|D|$, given by
the Whitehead criterion for category \cite{CLOT2003}, supplies a
homotopy section of $|p|$.

Write $H_i$ for the subobject where $\gamma_i(1)=*$. These
subobjects cover $H$. Form $R\subset H\times\Delta[n]$ by taking
in degree $k$ the pairs
\[
          (u,c),\qquad c:[k]\to[n],\qquad
          u\in H_i\ \text{for each }i\in\im c .
\]
The projection $\rho:R\to H$ is a weak equivalence. Over a simplex
of $H$ choose an index $i$ valid for the whole simplex. It remains
valid on every restriction. A variable $c$ and the constant
choice $i$ are each related to their pointwise maximum by a
simplicial homotopy. For two ordered choices, use the smaller
on the initial part of $[k]$ sent to $0$ by a simplex of
$\Delta[1]$ and the larger on the rest. Every index used is
allowed. This contracts the pullback onto a copy of the simplex,
so Lemma~\ref{c05:glue} applies.

The subsets $H_i\times\{i\}$ of $R$ are disjoint. On each of them
$\gamma_i$ gives a homotopy of $p\rho$ to the constant map. Extend
these homotopies simultaneously over $R$. This uses the homotopy
extension property for a simplicial inclusion with Kan target
$K$. The final map sends each block of vertices with constant
index to the constant simplex, since the restriction of the pair
to that block belongs to $H_i\times\{i\}$. The map therefore
factors through $L_nK$. Composing its realization with a homotopy
inverse of $|\rho|$ and the section of $|p|$ gives the result.
\end{proof}

In particular the four-cell complex has an ordinary section at
length two. Its effect in homology remains to be determined.

\subsection{The product of the two parts of a cut}

Assume now that $K$ is $1$-reduced. Put
\[
                      V=|L_1K|,\qquad T=|L_2K|.
\]
We write $s$ for homology suspension into a suspension space,
orienting the interval first. As before $uv$ is the Pontryagin
product, with the left loop traversed first. The sign in the
next formula will affect the calculation modulo three.

\begin{proposition}\label{c05:cut}
There is a continuous cellular map $d:T/V\to V\wedge V$
inducing the surjection of reduced cellular chains
\[
 D:C(L_2K)/C(L_1K)\longrightarrow
          \overline{C(L_1K)}^{\otimes 2},\qquad
                  D[c]=\overline\Delta c .
\]
Under a homotopy equivalence $\Sigma\Omega B\simeq V$ the map
$V\to B$ corresponds to evaluation. If $m\geq3$ and
$H_i(\Omega B)$ is free for $i\leq m-2$, then $d_*$ is an
isomorphism in degree $m$. The boundary of the pair $(T,V)$
on positive-degree factors with $|u|+|v|=m-2$ is
\begin{equation}\label{c05:boundary}
          \partial d_*^{-1}(su\otimes sv)=-(-1)^{|u|}s(uv).
\end{equation}
\end{proposition}

We prove the proposition in several steps. There are two distinct
issues. The cellular formula will let us impose an equality of
chains. The identification of the boundary will tell us when a
proposed cut comes from an absolute cycle.

\subsection{The cellular map and its surjectivity}

Interpret the barycentric coordinates as the lengths of consecutive
intervals partitioning $[0,1]$. Cut at $1/2$ and double the lengths
in each half. The two lists define a point of $B\times B$.
Merging entries at a degeneracy and inserting zeros at a face
commute with this operation. If the cut falls in the mass of vertex
$j$ of an $m$-simplex, the lists use the faces $[0,j]$ and $[j,m]$.
If it falls on a dividing line, one may include a zero coordinate
at that end of a list. When both faces are active, the sum of
their lengths in the sense of Chapter~\ref{ch:04} is at most
two, so both belong to $L_1K$. If one is constant, the smash
product takes the basepoint value. On $V$ this always happens.
The map into $B\wedge B$ therefore descends to the claimed map
into its subcomplex $V\wedge V$.

On the open region where the cut is strictly inside the mass of
vertex $j$, the two lists run through the interiors of the two
faces. To invert, divide each list by two and add the two parts
of the mass of $j$. For $0<j<m$ the independent output coordinates
are $2t_i$ for $1\leq i\leq m$, $i\ne j$, and in position $j$
the last coordinate of the first list is
\[
                     1-2\sum_{i<j}t_i ,
                \qquad t_0=1-\sum_{i=1}^m t_i .
\]
The determinant is $2^m$. The walls and degenerate faces have
images in lower skeleta. Hence every contributing cut has local
degree $+1$. This proves cellularity and the formula for $D$.

For surjectivity, let $\sigma,\tau$ be nondegenerate simplices
of $L_1K$ of dimensions $p,q>0$. Let $a$ be the least index
with $\sigma[0,a]$ active and $b$ the greatest index with
$\tau[b,q]$ active. Then $\sigma[a,p]$ and $\tau[0,b]$ are
constant. Prescribe the following two faces of a $(p+q)$-simplex.
\[
 \begin{array}{ll}
 [0,p+b] & \sigma\text{ with }b\text{ repetitions of its last vertex},\\
 {[a,p+q]} & \tau\text{ with }p-a\text{ repetitions of its first vertex}.
 \end{array}
\]
They agree on the constant intersection $[a,p+b]$. Their union
is contractible, hence its inclusion in the simplex is a trivial
cofibration. Extend into $K$ using Kan. The three blocks
\[
             [0,a-1],\qquad [a,p+b],\qquad [p+b+1,p+q]
\]
are constant, so the extension belongs to $L_2K$. A cut at $j<p$
has constant left face if $j<a$ and degenerate right face if
$j\geq a$. For $j>p$ the left face is degenerate when $j\leq p+b$
and the right face is constant otherwise. Only $j=p$ contributes,
and its value is $[\sigma]\otimes[\tau]$. This also proves that
the extension is nondegenerate.

\subsection{Two blocks give a loop, three blocks give a pair}

We use the ordered blocks\label{rev:five-blocks} of
Section~\ref{appl:resolution}. For $r=1,2$ a $k$-simplex
of $\mathcal E_r=\mathcal E_r(K)$ is a pair $(\sigma,c)$
where $c:[k]\to[r]$ is nondecreasing and $\sigma$ is constant
on each block of $c$. Some colors may be absent. By
Lemma~\ref{appl:projection}, forgetting the colors gives a weak
equivalence to $L_rK$. Its proof uses the same idea as
Proposition~\ref{c05:ordinary}. Over a simplex choose one coloring
and compare it with any other by their pointwise maximum.
Write $\mathcal E_{ij}\subset\mathcal E_2$ for the copy of
$\mathcal E_1$ using colors $i,j$. The two projections give
isomorphisms on relative homology by the exact sequences of the pairs
\[
       (|\mathcal E_2|,|\mathcal E_{01}|)\longrightarrow(T,V).
\]

How do the colors help us compute the cut? We can add the barycentric masses
in each block. If all the masses $t_0,\ldots,t_r$ are positive,
normalizing within each block gives a point of $|Z_r(K)|$.
Here $\mathcal Z_r(K)$ has one simplicial direction for each
block, and $Z_r(K)$ is its diagonal. By
Theorem~\ref{c03:diagonal} we may realize the blocks separately.
For $r=1$ the mass parameter runs along an edge. For $r=2$ it
runs over a triangle, and setting $t_i=0$ forgets block $i$
and leaves the opposite edge. Multiplying the internal
coordinates by the corresponding mass recovers the original
point, as in Section~\ref{appl:blocks}. Write $Z=|Z_1(K)|$.
For the boundary calculation we also need to know which operation
on loops corresponds to the long edge of the triangle.

\begin{lemma}\label{c05:paths}
There is a homotopy equivalence $Z\simeq\Omega B$. The two
restrictions $01,12$ give a homotopy equivalence
$|Z_2(K)|\to Z\times Z$ under which the restriction $02$ corresponds
up to homotopy to multiplication of loops.
\end{lemma}
\begin{proof}
In degree $l$ of the diagonal the large simplex has vertices
$(i,k)$ ordered first by block $i$ and then by position $k$ in
$[l]$. Let $I_r$ be the union of the consecutive edges in
$\Delta[r]$. Restrict to the subcomplex
$\Pi=\Delta[l]\times I_r$ of the large simplex, with the usual
triangulation of the product. The result is a family of $r$
simplicial paths with both endpoints fixed at the vertex.

This restriction to the product of $r$ simplicial loop objects
is a trivial fibration. A lifting problem for
$\partial\Delta[l]\subset\Delta[l]$ specifies the prism $\Pi$
and the large faces $A_k$ obtained by deleting position $k$
simultaneously in all blocks. The data agree on intersections.
Each nonempty intersection of faces indexed by $J$ is a simplex
and meets $\Pi$ in $\Delta[l-|J|]\times I_r$. Thus adjoining the faces to $\Pi$
one at a time gives a contractible union. When adjoining
$A_k$, its intersection with the preceding union is the prism
on the remaining positions together with the corresponding
deleted faces of $A_k$. It is contractible by induction on the
number of positions, starting with just the prism. Gluing along
a contractible subcomplex preserves contractibility. The inclusion of this union is
therefore a trivial cofibration, and a Kan extension solves the
lifting problem. Constancy on each block was already imposed
on the prism.

Realization of the simplicial loop object models $\Omega B$ by
the path fibration of a Kan complex \cite{GoerssJardine}. When $r=2$, the
restrictions to $\Delta[l]\times\Delta[2]$ provide triangles
giving a homotopy, relative to endpoints, from the broken path
to the edge $02$. This proves the multiplication assertion.
\end{proof}

Now $|\mathcal E_{01}|$ is the unreduced suspension of $Z$. Collapsing
the interval of the constant loop is a homotopy equivalence to
the reduced suspension. To identify the map to $B$, let $p$ be
the coordinate list in a simplex of the diagonal and let $t$
be the mass of the second block. In the large simplex interpolate
linearly between $((1-t)p,tp)$ and the barycentric coordinates
of $(p,t)$ in the triangulated prism. The interpolation respects
all simplicial identifications and fixes the endpoints. It gives
the required homotopy to evaluation. In particular, the
identification by suspension commutes with stable operations.

\subsection{The boundary of the triangle}

Put $R=|\mathcal E_{01}\cup\mathcal E_{02}\cup\mathcal E_{12}|$. Forgetting the blocks
with mass zero gives a homeomorphism
\[
                       |\mathcal E_2|/R=S^2\wedge |Z_2(K)|_+ ,
\]
where $+$ adds a disjoint basepoint. Orient the triangle by
$(t_1,t_2)$ and each edge by the mass of its second vertex.
In degree $m-1\geq2$ the homology of $R$ is the direct sum of
the homologies of the three edge spaces, since their pairwise
intersections are vertices. Under the suspension identifications
the boundary from $H_m(|\mathcal E_2|,R)$ to the three summands in order
$12,02,01$ is
\begin{equation}\label{c05:faces}
        (\operatorname{pr}_{2*},-\mu_*,\operatorname{pr}_{1*})
        : H_{m-2}(Z\times Z)\longrightarrow
                        H_{m-2}(Z)^{\oplus3} ,
\end{equation}
where $\mu$ represents multiplication. This is the oriented
boundary of the triangle with the three restrictions of
Lemma~\ref{c05:paths}.

In the exact sequence of the triple
$|\mathcal E_{01}|\subset R\subset |\mathcal E_2|$ the boundary to
$H_{m-1}(R,|\mathcal E_{01}|)$ keeps the first two components. It is
surjective, as $1\otimes b$ gives $(b,-b)$ and $a\otimes1$
gives $(0,-a)$. The same argument applies one degree higher.
Consequently $H_m(|\mathcal E_2|,|\mathcal E_{01}|)$ injects into
$H_{m-2}(Z\times Z)$ as the kernel of those first two components.
By the freeness assumption and the K\"unneth theorem this kernel
consists of
\begin{equation}\label{c05:kernel}
      w-\mu_*(w)\otimes1,\qquad
      w\in\bigl(\widetilde H_*(Z)\otimes
                       \widetilde H_*(Z)\bigr)_{m-2}.
\end{equation}
The first component removes the term $1\otimes b$ and
the second determines $a\otimes1$. Since inclusion of the edge
$01$ into $R$ is injective on homology in degree $m-1$, the
last component of \eqref{c05:faces} gives the original boundary
in $V$. Its value on \eqref{c05:kernel} is $-s\mu_*(w)$.

\subsection{Identifying the actual cut}

It remains to identify how $d_*$ reads the parameter $w$ in
\eqref{c05:kernel}. After projection from $|\mathcal E_2|$ the map to
$V\wedge V$ is constant on $R$. It is also constant outside
the square $t_0,t_2\leq1/2$ of the triangle, since one of the
two halves lies entirely in one block. Within the square the
two halves use the edges $01,12$, with suspension coordinates
\[
                             (1-2t_0,2t_2).
\]
The first half takes an initial portion of the middle block and
the second takes its final portion. In each output list interpolate
linearly from the weights of that portion to the weights of the
whole middle block rescaled to the same output mass. Where a
portion disappears its mass tends to zero. Where $t_0$ or $t_2$
is zero, one output stays in a constant block. Hence the homotopy
in the smash extends over the boundary of the square with
constant value there. The interpolation commutes with merging
coordinates and inserting zeros.

To see the orientation, plot the triangle in coordinates
$h=1-t_0=t_1+t_2$ and $k=t_2$. The square on which the cut can
be nonconstant is shaded below. The three labels on the left
refer to the vertices of the triangle.
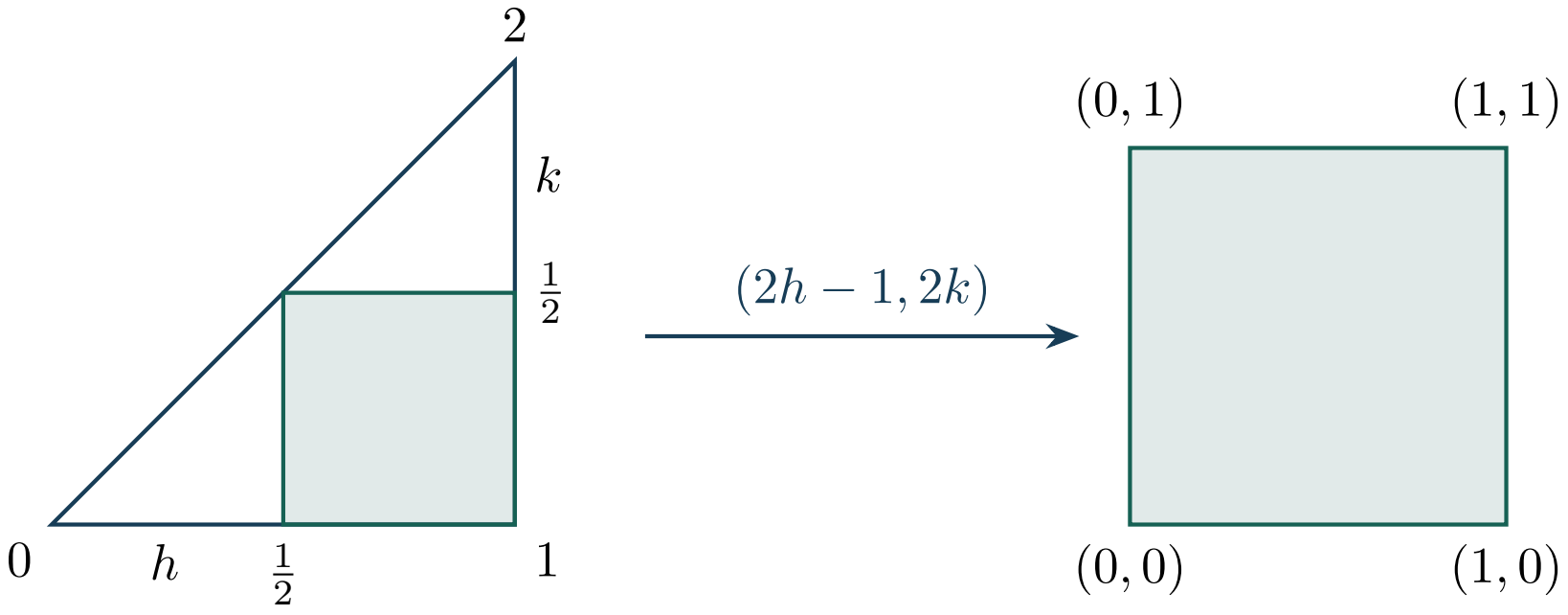
\begin{center}
\begin{tikzpicture}[font=\small,>=Stealth]
 \fill[gpgreen!13] (1.6,0) rectangle (3.2,1.6);
 \draw[thick,gpblue] (0,0)--(3.2,0)--(3.2,3.2)--cycle;
 \draw[gpgreen,thick] (1.6,0) rectangle (3.2,1.6);
 \node[below left] at (0,0) {$0$};
 \node[below right] at (3.2,0) {$1$};
 \node[above] at (3.2,3.2) {$2$};
 \node[below] at (1.6,0) {$\tfrac12$};
 \node[right] at (3.2,1.6) {$\tfrac12$};
 \node[below] at (.78,0) {$h$};
 \node[right] at (3.2,2.42) {$k$};
 \draw[->,gpblue,thick] (4.1,1.3)--node[above]{$(2h-1,2k)$}(7.1,1.3);
 \filldraw[thick,gpgreen,fill=gpgreen!13] (7.45,0) rectangle (10.05,2.6);
 \node[below] at (7.45,0) {$(0,0)$};
 \node[below] at (10.05,0) {$(1,0)$};
 \node[above] at (7.45,2.6) {$(0,1)$};
 \node[above] at (10.05,2.6) {$(1,1)$};
\end{tikzpicture}
\end{center}
The Jacobian of the suspension coordinates in $(t_1,t_2)$ is $4$,
so the square maps with degree $+1$ onto the square of suspension
parameters. On the other coordinates there remain the restrictions
$01,12$ followed by reduction in both factors. The correction
$-\mu_*(w)\otimes1$ disappears. For $w=u\otimes v$, the second
interval coordinate crosses $u$, giving
$(-1)^{|u|}su\otimes sv$. This is an isomorphism on the reduced
tensor product. The boundary just computed is $-s(uv)$ before
this sign change. We obtain \eqref{c05:boundary}, completing the
proof of Proposition~\ref{c05:cut}.

\noindent\textbf{Checking the relative sign.}\phantomsection\label{rev:five-sign}
Put $p=|u|$ and $q=|v|$. Interchanging $su$ and $sv$ contributes
$(-1)^{(p+1)(q+1)}$. Applying \eqref{c05:boundary} to each
summand gives
\[
\begin{aligned}
 &\partial d_*^{-1}
 \bigl(su\otimes sv+(-1)^{(p+1)(q+1)}sv\otimes su\bigr)\\
 &\qquad =-(-1)^p s(uv)-(-1)^{(p+1)(q+1)+q}s(vu)\\
 &\qquad =-(-1)^p s[u,v],
\end{aligned}
\]
since $(p+1)(q+1)+q\equiv p+pq+1\pmod 2$. Thus a graded
symmetric cut gives a graded commutator, with a sign determined
by the degree of the first \emph{unsuspended} class.

Write $d_2:T\to T/V\xrightarrow{d}V\wedge V$ for the composite.
The auxiliary block indices of the proof are absent from its
definition. Since $d_2$ is an actual map of spaces, we have, in
modulo three homology,
\begin{equation}\label{c05:cartan}
 (d_2)_*\mathcal P^1_*=
       (\mathcal P^1_*\otimes1+1\otimes\mathcal P^1_*)(d_2)_* .
\end{equation}
Here we used naturality and the Cartan formula for the reduced
cross product. This is why we needed a topological identification
of the cut.

\section{The first exact realization has length three}\label{c05:all}
\index{homology nilpotency@homology nilpotency!strict inequality with category}

Return to the space $X$ of Theorem~\ref{c05:gap}. Let $K$ be its
minimal Kan complex and identify $B=|K|$ with $X$ up to pointed
homotopy equivalence. Retain $V,T$ from the preceding section.
Formula \eqref{c05:loopgroups} gives all the freeness needed for
Proposition~\ref{c05:cut} in degree fifteen.

\subsection{A strict integral coalgebra at length two}

Choose integral cycles $X_4,Z_8,A_{11}$ in $\overline{C(L_1K)}$
representing respectively
\[
                        sx,\qquad sz,\qquad sa'=s(a+xz+zx).
\]
Their reduced diagonals are strictly zero. Under inclusion into
$K$ their classes go to $e_4,e_8,e_{11}$, since evaluation gives
homology suspension and kills products of positive-degree classes.
Consider the tensor cycle
\[
                   y=X_4\otimes A_{11}+A_{11}\otimes X_4 .
\]
By \eqref{c05:boundary} its class has
\[
                   \partial d_*^{-1}[y]=s(xa'-a'x)=0
\]
by the relation \eqref{c05:relation}. Exactness for $(T,V)$ gives
an absolute cycle $c\in C_{15}(L_2K)$ whose cut represents $[y]$.

We need the prescribed cut itself. Write
$\overline\Delta c-y=\partial b$. By surjectivity on chains in
Proposition~\ref{c05:cut}, take $h\in C_{16}(L_2K)$ with
$\overline\Delta h=b$. The corrected cycle satisfies
\[
        U_{15}=c-\partial h,\qquad
        \partial U_{15}=0,\qquad
        \overline\Delta U_{15}=y .
\]
The product of the dual classes of $e_4$ and $e_{11}$ evaluates
to one on $U_{15}$. By \eqref{c05:delta15} this cycle represents
$e_{15}$ in $K$. Thus
\[
         A=\Z\{1,X_4,Z_8,A_{11},U_{15}\},\qquad S=A\otimes\Q
\]
is a strict pair with zero differential satisfying (I) and (Q).
No nonzero element of $\overline S$ bounds even in $C_\Q(K)$,
so (P) holds at every level. We have now constructed the promised
disks at length two.

\subsection{The possible cuts for all choices of disks}

\noindent\textbf{Set aside the pair just constructed.}\label{edit:N19}
One example sufficed to prove existence. To obstruct realization
we must treat \emph{every} pair. Take any strict pair $(A,S)$
at length two satisfying (I) and (Q), allowing a nonzero
differential. Write
\[
 y_{15}=\lambda_{A,L_2K}(e_{15}),\qquad
 D_{15}=(d_2)_*y_{15}\in\widetilde H_{15}(V\wedge V).
\]
Over $\Q$ the class $y_{15}$ has a representative in $S$ by
(Q). Its reduced chain diagonal is graded symmetric. Both sides
of that symmetry belong to the tensor square of
$\overline{C_\Q(L_1K)}$, which injects into the tensor square of
the ambient chains. Thus symmetry holds in this smaller complex
and passes to rational homology of the smash. The corresponding
integral homology group is free by \eqref{c05:loopgroups} and
K\"unneth. Hence $D_{15}$ itself has graded symmetry over $\Z$.

In total degree fifteen the only possible pairs of degrees are
$(4,11)$, $(7,8)$ and their reversals. The loop words
before suspension must have degrees summing to thirteen, on
letters of degrees $3,7,10$. There are three words $a,xz,zx$
of degree ten, and only $x^2$ in degree six. Projecting both
factors to $B$ gives the reduced diagonal of $e_{15}$, by the
cellular formula for $d$. Since the projection kills suspended
products, the coefficient of $sx\otimes sa$ is one. We conclude
that for some integers $u,v,t$,
\begin{equation}\label{c05:general}
\begin{aligned}
 D_{15}={}&sx\otimes sA_0+sA_0\otimes sx\\
          &+t\bigl(s(x^2)\otimes sz+sz\otimes s(x^2)\bigr),\\
 A_0={}&a+u\,xz+v\,zx .
\end{aligned}
\end{equation}
The term with coefficient $t$ is important. Its projection is
zero, but in the smash this term will contribute to the
coefficient detected modulo three.

The boundary of an absolute class in the relative sequence is
zero. Apply the sign calculation following \eqref{c05:boundary}.
In bidegree $(4,11)$ and its reverse the two terms give
$+s[x,A_0]$ because $|x|=3$. For the pair $(7,8)$ and $(8,7)$
they give $-t\,s[x^2,z]$ because $|x^2|=6$. Removing the
suspension gives
\[
\begin{aligned}
 0&=[x,A_0]-t[x^2,z]\\
  &=[x,a]+(u-t)x^2z+(v-u)xzx+(t-v)zx^2
                                \quad\text{in }H_{13}(\Omega X).
\end{aligned}
\]
There is exactly one integral relation, given in
\eqref{c05:relation}. Comparing coefficients of $xa$ forces the
multiple of that relation to be one. Hence
\begin{equation}\label{c05:uv}
                              u=v,\qquad u-t=1 .
\end{equation}

\subsection{The obstruction modulo three}

Reduce \eqref{c05:general} modulo three. We keep the names of the
loop letters for their reductions. By \eqref{c05:loopop} the
operation sends $A_0$ to $(u+v)x^2$ and $z$ to $x$. Apply
\eqref{c05:cartan} and use \eqref{c05:uv} to obtain
\begin{equation}\label{c05:nonzero}
\begin{aligned}
 (d_2)_*\mathcal P^1_*\bar y_{15}
     &=\mathcal P^1_*\overline D_{15}\\
     &=(u+v+t)\bigl(sx\otimes s(x^2)+s(x^2)\otimes sx\bigr)\\
     &=-\bigl(sx\otimes s(x^2)+s(x^2)\otimes sx\bigr)\ne0 .
\end{aligned}
\end{equation}
Here $v=u$ and $t=u-1$ give $u+v+t=3u-1$, and the tensors
are nonzero in distinct bidegrees. Yet $\mathcal P^1_*\bar e_{15}=0$ by \eqref{c05:p15}.
No map $B\to T$ can send $e_{15}$ to $y_{15}$ by naturality.
Even the one required value in degree fifteen is impossible.
Thus every strict pair at length two satisfying (I) and (Q)
fails (R). A section on any smaller support realizing the same
disks would give the forbidden map by composition.

This proves the obstruction needed for Theorem~\ref{c05:gap}.
\label{edit:N20}The construction at length three begins in
Section~\ref{c05:gain}. The following strengthening can be read
after that construction.

\subsection{Could a self-map realize the projector?}\label{c05:self}

Let $Y\subseteq L_2K$ be any simplicial subset carrying the pair,
possibly $L_2K$ itself. One might ask only for a map
$e:|Y|\to|Y|$ inducing the integral projector $P_{A,Y}$. Even that is impossible here. Let
$i:|Y|\to T$ and $j:|Y|\to B$ be the inclusions, and set
$y=\lambda_{A,Y}(e_{15})$. We have $i_*y=y_{15}$. If such an $e$
existed, the class
\[
                  b=\mathcal P^1_*\bar y\in H_{11}(|Y|;\F_3)
\]
would be fixed by $e_*$ since $y$ is fixed integrally. Also
$j_*b=0$. To use the given integral information on $e$ we must
still lift $b$ through reduction of coefficients.

Let $\beta:H_{11}(|Y|;\F_3)\to H_{10}(|Y|;\Z)$ be the boundary
for multiplication by three. Then $\beta b=e_*\beta b=0$ since
$e_*$ on integral homology factors through $H_*(B)$ and
$H_{10}(B)=0$. Hence $b=\bar c$ for an integral class $c$.
As $j_*b=0$, the class $j_*c$ is divisible by three. We obtain
\[
                  b=e_*b=\overline{\lambda_{A,Y}(j_*c)}=0 .
\]
Applying $i_*$ and then the cut contradicts \eqref{c05:nonzero}.
This argument allows torsion in $H_*(Y)$ and works for an arbitrary
self-map $e$ with the specified action on integral homology.

\subsection{The gain of one in length}\label{c05:gain}

Include the strict pair constructed above into $C(L_3K)$. Its
persistence is unchanged. The space $X$ is $3$-connected and
has dimension fifteen. Example~\ref{c05:sklength} puts the
$15$-skeleton of $B$ in $|L_3K|$. Lemma~\ref{c05:skeleton} now
realizes $\lambda_{A,L_3K}$ by a homotopy section. This verifies
the last condition in Definition~\ref{c04:def} at length three.
Since category excludes length one and \eqref{c05:nonzero}
excludes length two, we have proved Theorem~\ref{c05:gap}.

\noindent\textbf{What survives rationalization?}\phantomsection\label{rev:five-max}
The product detected by \eqref{c05:delta15} evaluates to one,
so it remains nonzero over $\Q$. Rationalization $X\to X_0$
preserves the rational cohomology ring. Since $X$ is simply
connected, the category inequality following
Definition~\ref{found:def:category} and this product give
\[
                 2\le\catz(X)=\cat(X_0)\le\cat(X)=2 .
\]
We can now anticipate two results from the rational part of the
book. The space $X_0$ has finite rational type because $X$ is a
finite complex. Corollary~\ref{q:cor:two-cones} identifies rational
homology nilpotency $\hr(X)$ with $\catz(X)$ in this range.
Theorem~\ref{c10:comparison} then gives
$\hg(X_0)=\hr(X)=2$. Consequently
\[
                 \max\{\cat(X),\hg(X_0)\}=2<3=\hg(X).
\]
In Example~\ref{c10:gap} the decrease under rationalization can
be arbitrarily large, but the cup product there already forces
category to equal the integral value. Here the extra unit comes
from the requirement that a section realize the disk projector.

\GPReserve{20\baselineskip}
\subsection{Comparing the calculations}\label{c05:summary}

What did we pay for insisting on the prescribed effect in homology?
We can answer by recording the first length at which the disks
alone pass (I), (Q), (P) in the whole stage. In the following
table the group $G$ is a nonfree torsion-free abelian group of
finite rank $r$. The last two rows compare the rationalization
of the four-cell complex with the complex itself.

\begin{center}
\begin{tabular}{@{}lccc@{}}
\toprule
Space & First length for the disks & $\cat$ & $\hg$\\
\midrule
$S^1$                         & $1$      & $1$   & $1$ \\
$\bigvee_{i=1}^m S^1$, $m\ge2$ & $1$     & $1$   & $1$ \\
$K(\Q,1)$                     & $2$      & $2$   & $2$ \\
$(S^1)^r$                     & $r$      & $r$   & $r$ \\
$BG$                          & $r+1$    & $r+1$ & $r+1$ \\
$\Sigma_g$, $g\geq2$          & $\infty$ & $2$   & $\infty$ \\
$X_0$\label{rev:five-table-rational} & $2$ & $2$ & $2$ \\
$X$ of Theorem~\ref{c05:gap}  & $2$      & $2$   & $3$ \\
\bottomrule
\end{tabular}
\end{center}

The lower bounds in the first numerical column use only the disks.
For $K(\Q,1)$ and $BG$, the top nonzero
integral homology is nonfree and cannot be the top homology of
a subcomplex of free chains concentrated in that range. For the
circle, finite bouquets of circles and the tori, the degree of
the top class suffices by \eqref{c05:nerve}. For the surface, every pair fails the
degree-two test.

\GPReserve{10\baselineskip}
For both $X_0$ and $X$ the product detected by
\eqref{c05:delta15} is nonzero over $\Q$. At length one every
reduced cut is zero, so this product would vanish on all cycles
of $A\otimes\Q$, contradicting (I). For $X_0$ the comparison
above gives the matching upper bound two.

In the last row the integral cycles at length two are still
available at length three. What changes is the freedom to realize
their prescribed homology by a section. Now compare the first
and third rows. Rationalizing the circle raises
the length from one to two. Can rationalization ever raise the
length of a simply connected space? Chapter~\ref{ch:07} will
answer this question by transporting both the disks and their
exact section.
\chapterfinish
\gpPart{Rational Comparison and Simplicial Coding}{\label{r3:part}Two questions lead out of Part II. What happens to the length bound under rationalization? Can a single simplicial subset specify the disks? We answer the first question geometrically and then identify the rational invariant by strict quotients. The second question leads to a construction inside the minimal Kan complex.\par\medskip\normalsize\textit{Prerequisites.} The rational comparison uses chain homotopies, tensor products of complexes and basic spectral sequences. Chapter~\ref{ch:08} introduces Sullivan models.\par\medskip Chapter~\ref{ch:06} can be read directly after Part II, with Appendix~\ref{app:read} and Sections~\ref{appl:resolution} and~\ref{appl:concat} at hand.}
\chapter{Rationalization and Geometric Length}\label{ch:07}

\label{edit:N26}A single edge represented the generator of $\Z$ in our first
model of the circle. To realize the successive divisions of this
generator in $K(\Q,1)$ we used triangles. Chapter~\ref{ch:05}
showed that the increase in length from one to two was necessary.
Can the same phenomenon occur for a sphere of higher dimension?
We shall answer this for all simply connected spaces. We first
follow a single homology class through division by a prime and then perform
the same construction for all the disks at once. The final step
will be to follow the section through the same change of space.
Keep the Moore space of Example~\ref{c07:moore} in mind. Here we
see how its disks record the torsion lost on rationalization.
In Example~\ref{c10:moore} we shall calculate the effect of its
section at the very first stage.

\chaptergoal{Transport a geometric witness through rationalization
without increasing its length.}{The map induced by rationalization
on each length stage is again a rationalization. For every simply
connected $X$ this gives $\hg(X_0)\le\hg(X)$ with the full integral
projector condition.}

\section{What rationalization asks of a space}\label{c07:rationalization}

If $A$ is an abelian group, an element of $A\otimes\Q$ can be
written $a/m$ with $a\in A$ and $m$ a positive integer. Passing
from $A$ to this vector space does two things. Every torsion
element becomes zero and every element acquires a unique
$m$th part for each $m>0$. \label{r3:abelian}An abelian group in which multiplication by
every positive integer is bijective is called \emph{uniquely
divisible}\index{unique divisibility}. Such a group has a unique
rational vector space structure extending its addition.

\begin{definition}\label{c07:defrat}
A simply connected space $R$ is \emph{rational} if every
$\pi_i R$, $i\geq 2$, is uniquely divisible. A
\emph{rationalization}\index{rationalization} of a simply connected
space $X$ is a map $u:X\to R$ to a rational space for which
\[
                   \pi_iX\otimes\Q\longrightarrow\pi_i R
\]
is an isomorphism for each $i\geq2$. We write $X_0$ for the
resulting rational homotopy type.
\end{definition}

We work with spaces of CW type and their simplicial models. We
use the classical rationalization theorem for simply connected
spaces \cite{CLOT2003,FHT2001}. Such a map exists, is unique up to
homotopy equivalence under $X$, and is universal up to homotopy
for maps from $X$ into rational spaces. For maps between simply
connected spaces, an isomorphism on rational homotopy groups is
equivalent to an isomorphism on rational homology. Here and below
homotopy equivalences in the CW category may equivalently be
read as weak equivalences of simplicial models.

\subsection{Reading the homology of a fibration}

We recall the part of the Serre homology spectral sequence we
will need.\index{Serre spectral sequence} For a fibration with
fiber $F$, total space $E$ and connected CW base $B$, suppose
the action of $\pi_1B$ on the homology of the fiber over a
field $k$ is trivial. This holds in particular if $B$ is simply
connected. Then the second page and the differentials are
\[
 E^2_{a,b}=H_a(B;k)\otimes H_b(F;k),\qquad
 d_r:E^r_{a,b}\longrightarrow E^r_{a-r,b+r-1}.
\]
The index $a$ is horizontal and $b$ vertical. A page is an
array of vector spaces in the first quadrant, and each next
page is the homology of the preceding one under its indicated
differential.

Here is how the array arises. Filter the total space by the
inverse images of the skeleta of the base. Over a cell the
fibration is trivial up to fiber homotopy. In filtration degree
$a$, the relative homology in degree $a+b$ is therefore a copy
of $H_b(F;k)$ for each $a$-cell. The first differential is the
cellular boundary with transport of coefficients between fibers.
Our assumption on the action makes these coefficients constant.
Taking homology gives the displayed second page. If the leading
part of a boundary vanishes after this step, one can try to
correct the chain in lower filtration. The differential $d_r$
measures the boundary $r$ steps lower after the preceding
corrections. Its two indices add up to $a+b-1$.

The convergence assertion of the Serre theorem says that the
stable terms $E^\infty_{a,b}$ with $a+b=j$ are the successive
quotients of a finite filtration of $H_j(E;k)$. Two consequences
will suffice. If only the bottom row is present and $F$ is
connected, the projection induces an isomorphism on homology.
If only the leftmost column is present, the inclusion of the
fiber induces such an isomorphism. In either case the spectral sequence collapses at the second page. More generally
a map of fibrations inducing isomorphisms on the second pages
does so on every subsequent page by taking homology. It induces
isomorphisms on the total homology by induction up the finite
filtration in each degree.

\subsection{A construction by successive homotopy groups}

We recall how to make the map geometrically. In the Postnikov
tower\index{Postnikov tower} of $X$ the map $X\to X[i]$ retains
the homotopy groups through degree $i$ and kills the higher ones. Write $A_i=\pi_iX$. Since the fundamental group is trivial,
the extension of $X[i-1]$ by $K(A_i,i)$ is the homotopy fiber
of a map
\[
                  k_i:X[i-1]\longrightarrow K(A_i,i+1).
\]
An Eilenberg--Mac Lane space $K(A,j)$ represents ordinary cohomology
with coefficients in $A$ in degree $j$. Thus the class of $k_i$ lies
in $H^{i+1}(X[i-1];A_i)$. The case $i=2$ starts with a point as
base.

Suppose we have constructed a rational homology equivalence
$X[i-1]\to R[i-1]$. The vector space $A_i\otimes\Q$ is an
injective abelian group. By the universal coefficient theorem the
restriction
\[
 H^{i+1}(R[i-1];A_i\otimes\Q)
       \longrightarrow H^{i+1}(X[i-1];A_i\otimes\Q)
\]
is an isomorphism. The image of $k_i$ under change of coefficients
therefore comes from a unique class on $R[i-1]$. Choose a map
representing it and take its homotopy fiber as $R[i]$. A homotopy
representing the equality of classes gives a map from $X[i]$ to
$R[i]$ covering the preceding one. On the fiber it induces the
canonical map from $A_i$ to $A_i\otimes\Q$ on the only nonzero
homotopy group.

Here is the homology calculation behind the induction. The map
$K(A,i)\to K(A\otimes\Q,i)$ is a rational homology equivalence
for $i\geq2$. The homotopy groups of its fiber in degrees $i$
and $i-1$ are respectively the kernel and cokernel of
$A\to A\otimes\Q$, both torsion groups. A torsion abelian group
$B$ is the filtered union of its finite subgroups. The positive
rational homology of the classifying space of a finite group
vanishes by transfer. Filtered unions of group nerves commute with
homology, so $K(B,1)$ has the same vanishing. The path fibration
gives the vanishing for $K(B,j)$ by induction on $j$. At the
step from $j-1$ to $j$, the fiber $K(B,j-1)$ is rationally acyclic,
so only the bottom row can survive. Since the total path space
is contractible, the positive groups of the base vanish.
The two successive Postnikov fibers just described consequently
give a rationally acyclic homotopy fiber. This proves the
calculation. Comparing the fibrations that define $X[i]$ and $R[i]$
now proves the induction step by the Serre spectral sequence.

The homotopy inverse limit of the tower of the $R[i]$ is a
rationalization. One may replace the bonding maps by fibrations to
form this limit. In each fixed degree the homotopy groups, including
those one degree higher, eventually stabilize. Hence the derived inverse limit term vanishes. The projections to sufficiently
high stages induce isomorphisms in each fixed homology degree by
connectivity. In this construction rational division occurs in
the successive fibers. The cohomology classes specifying their
attachment have to be carried along as well.

\begin{example}[A Moore space]\label{c07:moore}
Let $d\geq2$ and let $M$ be obtained from $S^d$ by attaching a
$(d+1)$-cell by degree $p$, with $p$ prime. Its reduced cellular
chain complex is
\[
                      \Z\xrightarrow{\,p\,}\Z
\]
in degrees $d+1,d$. Its rationalization is contractible. In a
minimal Kan model $K$ the Hurewicz theorem gives a spherical
$d$-simplex $a$ representing the generator of $H_d(K;\Z)=\Z/p$.
Choose an integral chain $b$ with $\partial b=pa$. Both lie in
$L_1K$ since two active intervals require at least $2d$ edges and
$d+1<2d$. Their reduced diagonals vanish. They span, with the
unit, an integral subcoalgebra computing the homology of $M$,
whereas the rational core can be just the unit.

In particular the two disk families are doing different jobs.
Imposing the first-stage persistence condition on the entire
integral family would exclude the nonzero chain $pa$ which bounds
in that very stage. Tensoring the entire family with $\Q$ would
lose the information carried by the attachment. On the rationalized
space itself the unit suffices for both families.
\end{example}

\section{What must be transported}\label{c07:transport-problem}

Let $K$ and $R$ be reduced minimal Kan complexes of the simply
connected types $X$ and $X_0$, respectively. Both are $1$-reduced.
A simplicial map $u:K\to R$ representing rationalization exists
by Chapter~\ref{ch:02}. We use the same letter for maps induced by
$u$ when the source is clear. A constant interval remains constant
under a simplicial map. Thus $u$ restricts to
$L_ru:L_rK\to L_rR$ for every $r$.

For a $1$-reduced simplicial set $T$ write
$C(r)=C_*(L_rT;\Z)$ when the space is understood, as in
Chapter~\ref{ch:04}. We use normalized chains. The bar removes
the unit, so $\overline{C(r)}$ has as basis the positive
nondegenerate simplices of length at most $r$. Tensoring with a field will be indicated
explicitly. The homomorphism $D=\bar\Delta$ is the reduced
Alexander--Whitney diagonal. We call $D x$ the cuts of $x$. In
the language of Chapter~\ref{ch:04} the coefficients of these
chains are the degrees of projections of disks on the appropriate
skeletal spheres. In particular equality of chains means equality
in those groups of disks.

\begin{theorem}[Transport of the disks]\label{c07:transport}
Suppose that strict coaugmented differential graded subcoalgebras
\[
       A\subseteq C_*(L_nK;\Z),\qquad S\subseteq A\otimes\Q
\]
satisfy \textup{(I)}, \textup{(Q)} and \textup{(P)} of
Chapter~\ref{ch:04}. Then $u$ is injective on $S$ and there is a
strict integral subcoalgebra $A_R\subseteq C_*(L_nR;\Z)$ for which
\[
                         u(S)\subseteq A_R\otimes\Q
\]
and the same three conditions hold on $R$.
\end{theorem}

\label{edit:N27}We use persistence to prove injectivity on the rational disks
even when distinct simplices have the same image under $u$.
Here is the route through the argument. Compare the stages in
Section~\ref{c07:stages}, fill boundaries with prescribed cuts in
Section~\ref{c07:filling}, complete the disks integrally by
Proposition~\ref{c07:completion}, and transport the section in
Theorem~\ref{c07:inequality}. On a first reading one can take the
completion proposition as given and return to its construction in
Section~\ref{c07:prisms} after seeing the section.

\section{Homology of the length stages}\label{c07:stages}

The source of the desired integral disks is a large supply of
fillings modulo every prime. A rational space has this property
in positive degrees. We first establish it for the subspaces of
bounded length.

\begin{proposition}[Comparison at a fixed length]\label{c07:stage}
For every $r\geq0$ and every prime $p$,
\begin{align*}
 H_*(L_rK;\Q)&\xrightarrow[\cong]{\,L_ru\,}H_*(L_rR;\Q),\\
 \widetilde H_*(L_rR;\F_p)&=0 .
\end{align*}
The reduced integral homology of each $L_rR$ is uniquely
divisible.
\end{proposition}

\subsection{From a space to its loops}

For a rational vector space $V$, the nerve of its additive group
is the union of the nerves of finitely generated subgroups $L$,
each free abelian of finite rank. The inclusion
$L\subseteq p^{-1}L$ multiplies coordinates by $p$ in the bases
corresponding under division. On the homology of the associated
tori in degree $j$ it is multiplication by $p^j$. Every positive
degree class therefore dies with coefficients in $\F_p$ on passing
to the larger subgroup. It follows that $K(V,1)$ has zero reduced
homology over $\F_p$. As above, the path fibrations give the same
conclusion for $K(V,j)$, and the Postnikov tower then gives it for
$R$. A fixed homology degree uses only finitely many of its stages.

In the path fibration of $R$ the base is simply connected and
acyclic in positive degrees over $\F_p$. The second page of the
Serre spectral sequence is concentrated over the zero column.
The total space is contractible. Consequently
$\widetilde H_*(\Omega |R|;\F_p)=0$.

We also need the rational homology comparison on loops. Let $Z$
be the homotopy fiber of $|u|$. Compare the path fibration of
$|R|$ with its pullback over $|K|$. The common fiber is $\Omega|R|$,
the map of bases is a rational homology equivalence, and both
bases are simply connected. The spectral sequences give
$\widetilde H_*(Z;\Q)=0$. In the extended fiber sequence
\[
         \Omega|K|\longrightarrow\Omega|R|\longrightarrow Z
                   \longrightarrow |K|
\]
the fibration over $Z$ is induced up to homotopy from the path
fibration of $|K|$. Its local coefficients are constant since they
are pulled back from a simply connected space. Thus the inclusion
of its fiber is a rational homology equivalence. This inclusion
identifies with $\Omega|u|$ up to homotopy.

\subsection{From loops to blocks}

\label{rev:T07}A homology equivalence need not restrict to one on
the chosen subcomplexes. We filter the spaces of pairs below.
On successive relative groups, the comparison reduces to maps
on the homology of products of loop spaces.

\begin{proof}[Proof of Proposition~\ref{c07:stage}]
For $T=K,R,*$ use the pairs $(x,c)$ of a simplex and an
admissible coloring in Section~\ref{appl:resolution}.
Lemma~\ref{appl:projection} gives a natural weak equivalence
$\mathcal E_r(T)\to L_rT$. In the filtration by occupied colors
of $|\mathcal E_r(T)|$, the relative group at $q+1$ colors is
\[
 \bigoplus_{\substack{I\subseteq[r]\\|I|=q+1}}
     H_{m-q}\bigl((\Omega|T|)^q;k\bigr)
\]
in degree $m$, by \eqref{appl:attachments} and
Corollary~\ref{appl:loops}. For $q=0$ the product is a point.

Compare $K\to R$ over $k=\Q$ and $R\to *$ over $k=\F_p$.
The loop comparisons above and the K\"unneth theorem give
isomorphisms on these relative groups for every $q$. The long
exact sequences, starting with the empty subspace and ending
at $q=r$, give the required isomorphisms on the spaces of
pairs. Forgetting the colors transfers them to the length stages.
Finally the coefficient sequence for multiplication by $p$ on
the reduced integral chains of $L_rR$ shows that multiplication
by $p$ on their homology is bijective. This holds for every prime.
\end{proof}

\begin{example}[Extra homology at length one]\label{c07:extra}
When $r=1$ there are only two occupied values available to the
partition. The two constant choices give two points. The part
using both values is an interval times the realization of the
two-block object, with its two ends attached to the respective
points. Thus the space of pairs is an unreduced suspension.
Since $Z_1(T)$ models the loop space this gives
\[
                     |L_1T|\simeq \Sigma\Omega|T|
\]
for a $1$-reduced Kan complex $T$. Passing from unreduced to
reduced suspension collapses the contractible interval on the
basepoint.

For $|T|\simeq S^d$, $d\ge2$, the rational homology spectral
sequence of the path fibration has only columns $0$ and $d$.
The total space is contractible. Hence $d_d$ carries the copy
of $H_b(\Omega S^d;\Q)$ in column $d$ isomorphically onto
$H_{b+d-1}(\Omega S^d;\Q)$ in column zero for each $b\ge0$.
The groups in degrees $1$ through $d-2$ vanish since they
cannot receive a differential. Starting with $H_0=\Q$ gives
\[
    \widetilde H_j(L_1T;\Q)=
     \begin{cases}
       \Q& j=1+k(d-1),\quad k\ge1,\\
       0&\text{otherwise}.
     \end{cases}
\]
In particular a class in degree $2d-1$ is still present in the
first stage even though $H_{2d-1}(S^d;\Q)=0$. A section into
a stage and a homology equivalence with that stage are quite
different requirements.
\end{example}

\subsection{How persistence protects injectivity}

Let $S$ be as in Theorem~\ref{c07:transport}. If $x\in\bar S$ is a
nonzero cycle, let $r$ be the first stage in which $x$ lies. By
\textup{(P)} its class in $H_*(L_rK;\Q)$ is nonzero. By
Proposition~\ref{c07:stage} its image has nonzero class in
$H_*(L_rR;\Q)$. Thus the map on $S$ is injective on cycles. If $u(x)=0$, apply this observation first to $\partial x$
and then to $x$. This proves injectivity.

Suppose now that $u(x)$ bounds in $L_jR$. Again $x$ is a cycle.
If $x\ne0$ and $j\le r$, the same chain would bound in $L_rR$,
contradicting the preceding calculation. Hence $r<j$, so $u(x)$
belongs to $L_{j-1}R$ at the chain level. This proves persistence
for the image. The inclusion of $u(S)$ in the rational chains of
$R$ induces an isomorphism on homology by \textup{(I)},
\textup{(Q)} and rationalization. All the cuts are preserved by
naturality. It remains to supply integral chains whose rational
span contains this very image.

\section{Filling a boundary without changing its cuts}
\label{c07:filling}

The next argument takes place entirely in $R$. Thus
$C(r)=C_*(L_rR;\Z)$. Write
$P_r=\ker(D|_{\overline{C(r)}})$. Call an element of $P_r$ a
\emph{primitive chain}\index{primitive chain}. The cuts of
individual simplices in it can cancel. We have $\overline{C(1)}=P_1$.
At later stages we use the inclusion $P_r\subseteq \overline{C(r)}$. Concatenating
subdivisions of intervals gives
\begin{equation}\label{c07:weight}
                 D \overline{C(r)}\ \subseteq\
        \sum_{a+b\le r,\ a,b\ge1} \overline{C(a)}\otimes \overline{C(b)} .
\end{equation}
We assign to a basis simplex its actual length and to a tensor
of such simplices the sum of their lengths. The right side of
\eqref{c07:weight} thus has a basis consisting of tensors of
weight at most $r$.

\begin{lemma}[Filling with prescribed cuts]\label{c07:fill}
Let $r\ge1$ and let $w$ be an integral two-factor tensor of
positive chains of total weight at most $r$ satisfying
\[
                (D\otimes 1)w=(1\otimes D)w .
\]
There is a chain $z$ in $\overline{C(r)}$ with $Dz=w$. Moreover, if $a\in \overline{C(r)}$
satisfies $\partial a\equiv0$ and $Da\equiv0$ modulo a prime
$p$, there is an
integral $t\in P_r$ with $\partial t\equiv a\bmod p$.
\end{lemma}

\begin{proof}
By Corollary~\ref{appl:split} the sequence of cuts
\eqref{c07:cuts} is split exact over $\Z$ in every chain degree.
Its first two terms after $P_r$ are the reduced chains at stage
$r$ and the group $T_2(r)$ of two-factor tensors of weight at
most $r$. The maps out of those terms are $D$ and
$D\otimes 1-1\otimes D$, respectively. Exactness gives the
required $z$. For the second assertion we need the entire
sequence, with $T_k(r)$ denoting the analogous group of
$k$-factor tensors.

Now reduce modulo $p$. Proposition~\ref{c07:stage} makes each
$\overline{C(a)}\otimes\F_p$ acyclic. Each quotient
$\overline{C(a)}/\overline{C(a-1)}$ is free on simplices of
length exactly $a$. The sequence defining it stays exact modulo
$p$, so its reduction is acyclic by the long exact sequence. Filtering $T_k(r)$ by total weight gives at weight $s$
a direct sum of
\[
            \bigotimes_{i=1}^k \bigl(\overline{C(a_i)}/\overline{C(a_i-1)}\bigr),
                  \qquad \sum_i a_i=s,\quad a_i>0 .
\]
By K\"unneth and the finite filtration every $T_k(r)$ is acyclic
modulo $p$. The splitting of \eqref{c07:cuts} makes it exact
after reduction. Starting at the right and taking the short exact
sequences of successive kernels shows that $P_r\otimes\F_p$
is acyclic too. It is precisely the kernel of the cut modulo $p$.
Thus $a$ modulo $p$ is a cycle in this last complex. Fill it there
and lift the filling to $P_r$. The lifted chain has zero cut
over the integers, as required.
\end{proof}

\section{Dividing disks by an integer}\label{c07:prisms}

It will be useful later that the following statement concerns a
\emph{specified} rational subcoalgebra. We keep its image in the ambient chains fixed throughout.

\begin{proposition}[Integral completion]\label{c07:completion}
Suppose that $R$ is a rational simply connected minimal Kan complex.
Let $S\subseteq C_*(L_nR;\Q)$ be a coaugmented differential graded
subcoalgebra, graded cocommutative, finite dimensional in each
degree, whose inclusion into $C_*(R;\Q)$ is a quasi-isomorphism.
There is an integral differential graded subcoalgebra
$A_R\subseteq C_*(L_nR;\Z)$ satisfying \textup{(I)} and containing
$S$ after tensoring with $\Q$. Its inclusion of $S$ satisfies
\textup{(Q)}. If $S$ satisfies \textup{(P)}, it still does so with
this choice of $A_R$.
\end{proposition}

The case of the point is immediate. At length zero the homology
assumption forces the rational simply connected space to be
contractible. Assume henceforth $R\ne *$ and $n\ge1$. We divide
the construction into three steps. First choose integral
coordinates on the rational core. Next produce successive copies
related by division by a prime. Finally check that the homology
of the resulting subgroup of chains is exactly the required
integral homology.

\subsection{Choosing coordinates}

Set
\[
 \Lambda=\bar S\cap \overline{C(n)},\qquad \Lambda(r)=\Lambda\cap \overline{C(r)} .
\]
In each degree a finite basis of $\bar S$ uses only finitely
many cells, so $\Lambda$ is a lattice in $\bar S$ in each degree.
It is saturated, meaning that an integral chain whose nonzero
multiple is in $\Lambda$ already belongs to $\Lambda$. In the
free group on the finite support this gives a direct summand by
the elementary divisor theorem. Intersecting with the successive
stages also gives saturated subgroups. Choose a basis of $\Lambda$
adapted to this filtration. Give each basis element $x$ the first
length $r$ for which $x\in\Lambda(r)$.

The boundary preserves this filtration. We have, integrally,
\[
            D\Lambda(r)\subseteq
      \sum_{a+b\le r,\ a,b\ge1}\Lambda(a)\otimes\Lambda(b).
\]
The direct summand property and $D\bar S\subseteq
\bar S\otimes\bar S$ give integral coefficients in the tensor
basis. Over $\Q$ extend the adapted basis to one of the ambient
filtered vector space. Formula~\eqref{c07:weight} excludes each
tensor of total weight greater than $r$. The remaining coefficients
are still integers.

\subsection{The equations for a prism}

Let $p_0,p_1,\ldots$ be primes, with each prime occurring infinitely
often, and put $N_0=1$, $N_{i+1}=p_iN_i$. Define $V_0$ as the
inclusion of $\Lambda$ into $\overline{C(n)}$. We seek stage-preserving
homomorphisms $V_i$ of degree zero and $H_i$ of degree one from
$\Lambda$ into $\overline{C(n)}$ such that
\begin{align}
 \partial V_i &= V_i\partial, &
 D V_i &=N_i(V_i\otimes V_i)D,                 \label{c07:slice}\\
 \partial H_i+H_i\partial &=p_iV_{i+1}-V_i,   \label{c07:prism}\\
 D H_i &=N_i(V_i\otimes H_i+H_i\otimes p_iV_{i+1})D .
                                                 \label{c07:prismcut}
\end{align}
In \eqref{c07:prismcut} the tensor product of maps uses the graded
sign rule. On $x'\otimes x''$ the first term has sign
$(-1)^{|x'|}$. The two terms are the two ways to cut a prism using the
Alexander--Whitney diagonal on its interval. If $e$ denotes
the oriented edge from $v_0$ to $v_1$, then
$\Delta e=v_0\otimes e+e\otimes v_1$. We place the interval
before the disk. Moving $e$ past $x'$ in the first term accounts
for the sign.

The factor $N_i$ also has a simple explanation. On a cycle the
desired homological value of $V_i$ is $1/N_i$ times the initial
one. Dividing both factors of a cut would introduce $1/N_i^2$,
so one power of $N_i$ must be restored. The following calculation
makes the correction integral before passing to homology.

\begin{lemma}[One division]\label{c07:division}
The equations \eqref{c07:slice}--\eqref{c07:prismcut} can be
solved at the prescribed lengths, keeping $V_0$ fixed.
\end{lemma}
\begin{proof}
Perform one transition at a time, working in increasing chain
degree throughout that transition. Write $V=V_i$, $W=V_{i+1}$,
$H=H_i$, $p=p_i$, $N=N_i$, and $B=pW$. The required equations
for $V$ and $B$ on earlier elements have the same factor $N$,
since $D(pW)=N(pW\otimes pW)D$.

Let $x$ be a new basis element of degree $m$ and weight $r$.
All the factors of $Dx$ have smaller degree. Set
\[
         M=V\otimes H+H\otimes B,\qquad w=N M D x .
\]
The tensor $w$ has weight at most $r$ and satisfies the compatibility
condition of Lemma~\ref{c07:fill}. To check this, cutting either
side gives the same expression
\[
 N^2\bigl(V\otimes V\otimes H+V\otimes H\otimes B
              +H\otimes B\otimes B\bigr)(D\otimes1)D x
\]
by coassociativity and the equations already satisfied. Choose
$z\in \overline{C(r)}$ with $Dz=w$. Its degree is $m+1$.

Define $U=V(x)+H(\partial x)+\partial z$. The equations in smaller
degrees give the two divisibilities
\[
         \partial U=p W(\partial x),\qquad
         D U=Np^2(W\otimes W)D x .
\]
For the second one use
\[
 \partial M+M\partial
    =V\otimes(B-V)+(B-V)\otimes B=B\otimes B-V\otimes V.
\]
Consequently the cut of $V(x)$ cancels the last term of the
cut of $H(\partial x)+\partial z$. The first divisibility uses
$\partial^2=0$ and the prism equation for $\partial x$.

By Lemma~\ref{c07:fill}, there is an integral $t\in P_r$ with
$\partial t\equiv U\bmod p$. Put
\begin{equation}\label{c07:divide}
        H(x)=z-t,\qquad W(x)=\frac{U-\partial t}{p}.
\end{equation}
The numerator has every coefficient divisible by $p$. In the
skeletal bouquet this means that the degree on each sphere is
divisible by $p$. The divided degrees define an integral disk by
pinching inside the original length stage. The division takes
place entirely in the integer degrees of maps.

The boundary of $W(x)$ equals $W(\partial x)$, and its cut equals
$Np(W\otimes W)Dx$ since $Dt=0$. Cancellation of $p$ is valid
in these free groups. Equations \eqref{c07:prism}
and \eqref{c07:prismcut} follow from the definition and $Dz=w$.
The induction thus works also at $r=1$, where $w=0$.
\end{proof}

\subsection{Keeping the disks independent}

The equations alone would give a map from the group spanned by
formal symbols for all the slices and prisms. We need an actual
subgroup of the chains with the intended relations. For this
reason we arrange linear independence of their values on the
chosen bases.

Let $d$ be the first positive degree with $G_d=\pi_d R\ne0$.
Then $d\ge2$, and $G_d$ is a nonzero rational vector space.
Minimality implies that simplices below dimension $d$ are constant
and identifies the $d$-simplices with $G_d$. The values on all
$d$-faces of a simplex give a normalized $d$-cocycle. To check
this, take any $(d+1)$-simplex. Its oriented boundary represents
zero in $H_d(R;\Z)$. Hurewicz identifies this group with $G_d$,
so the alternating sum of the face values vanishes in $G_d$.

The resulting simplicial map $R\to K(G_d,d)$, in the cocycle
model of the Eilenberg--Mac Lane space, is a Kan fibration. In
dimension $d$ a prescribed value determines a possible filler.
In dimension $d+1$ a Kan filler necessarily has the required last
value by the cocycle identity. In larger dimensions every $d$-face
is already in the horn. Below $d$ the assertion is immediate.

\begin{lemma}\label{c07:fresh}
In every degree $m\geq d$, given a finite set of $m$-cells,
there is a chain $e\in \overline{C(1)}$ of degree $m+1$ whose boundary is
nonzero and avoids all those cells.
\end{lemma}
\begin{proof}
On the standard $(m+1)$-simplex take a $(d-1)$-cochain supported
on faces containing vertex zero. Give each such face an independent
value $t_J b$, with $t_J\in\Q$ and $b\ne0$ in $G_d$. Its coboundary
is zero on the facet opposite vertex zero. On a $d$-face containing
zero the coefficient of $b$ is a signed sum of distinct variables,
one for each deletion other than zero. The variable sets distinguish
these faces since $d\ge2$. There are finitely many proper affine
hyperplanes to exclude in order that the values be nonzero,
pairwise distinct, and different from the values on the $d$-faces
of the specified cells. A finite union of such hyperplanes cannot
cover a rational vector space over the infinite field $\Q$.

Lift the resulting cocycle to $R$ keeping the facet opposite zero
constant. This is possible since the inclusion of a facet is a
trivial cofibration. The lifted simplex has length one. Every other
facet is nondegenerate, for any two neighboring vertices in it
are contained in an active $d$-face containing zero. The other
facets are distinct. Two different vertex deletions give different
lists, and one can retain zero and a position of disagreement
and complete to $d+1$ positions to distinguish their $d$-faces.
Their alternating sum is therefore nonzero and its support avoids
all the specified cells.
\end{proof}

In \eqref{c07:divide} we may replace the resulting pair by
\[
    \bigl(W(x)+\partial e,\ H(x)+p e+\partial e'\bigr)
\]
for $e,e'$ in $\overline{C(1)}$ of degrees $m+1,m+2$. All their cuts, and
those of their boundaries, vanish. The extra terms in the boundary
of the prism and the new endpoint agree. First choose $\partial e$
to avoid $W(x)$ and all earlier values in degree $m$. Next choose
$\partial e'$ to avoid $H(x)+pe$ and all earlier values in degree
$m+1$. \label{r3:fixe}Fix both corrected values for $x$ before moving on.
The cuts and later values of $H\partial$ depend on these choices.

At each step the supports to avoid are finite because
$\Lambda$ has finite rank in each degree and only finitely many
preceding transitions have been made. Also $\Lambda$ vanishes in degrees $1$ through $d-1$. Thus Lemma~\ref{c07:fresh} applies
at every step. Each new value contains a cell absent from all
earlier values of its degree. Any finite relation would contradict
this property for its last new term. The initial values are
already independent since $V_0$ is an inclusion.

\subsection{Checking the integral homology}

\begin{proof}[Proof of Proposition~\ref{c07:completion}]
Take $A_R$ to be the unit together with the additive subgroup
generated by all the $V_i(x)$ and $H_i(x)$ on the chosen bases.
The equations of the prism make it a differential graded
subcoalgebra over $\Z$. The first slice spans the prescribed
$\bar S$ over $\Q$.

Every positive degree cycle in $A_R$ has a unique expression as
a finite sum $\sum_i V_i(x_i)+\sum_i H_i(y_i)$. Take $j$ at
least as large as the final slice and strictly beyond the last
prism occurring. At the least index $i<j$ still present, the
coefficient of $V_i$ in the boundary is
$\partial x_i-y_i$. It vanishes by independence. Adding
$\partial H_i(x_i)$ replaces the two terms at $i$ by
$p_iV_{i+1}(x_i)$. Repeating the procedure gives a homologous
cycle $V_j(x)$ with $\partial x=0$. For any such $x$ the prism
formula also gives
\begin{equation}\label{c07:ascending}
            [V_j(x)]=(N_k/N_j)[V_k(x)]
                   \quad\text{in }H_*(A_R),\qquad k\ge j .
\end{equation}

Given an integral reduced cycle $c$ in $R$, the hypothesis on $S$
provides $a>0$ and a cycle $x\in\Lambda$ with $a[c]=[V_0(x)]$
in rational homology. This holds integrally as the reduced
integral homology of $R$ is torsion free. Choose $j$ with
$a\mid N_j$. Formula~\eqref{c07:ascending} and torsion freeness
give $[c]=[V_j((N_j/a)x)]$ in the integral homology of $R$.

Conversely, suppose a cycle of $A_R$ bounds in $R$. Reduce it to
$V_j(x)$ as above. Then $V_0(x)$ also bounds in $R$, and the
quasi-isomorphism on $S$ provides $y\in\Lambda$ and $a>0$ with
$\partial y=ax$. Choose $k\ge j$ with $a\mid N_k/N_j$. In $A_R$
the cycle $V_j(x)$ is homologous to the integral boundary
\[
               \partial V_k\bigl((N_k/(aN_j))y\bigr).
\]
This proves injectivity on integral homology and finishes
\textup{(I)}. Condition \textup{(Q)} holds by composition with
$A_R\otimes\Q\to C_*(R;\Q)$. Persistence refers to the same
chains in the same stages throughout.
\end{proof}

\begin{proof}[Proof of Theorem~\ref{c07:transport}]
Apply Proposition~\ref{c07:completion} to the specific image
$u(S)$, whose injectivity and persistence were established after
Proposition~\ref{c07:stage}. All simplices used in the construction have length at most $n$.
\end{proof}

\begin{example}[The first rational sphere class]\label{c07:sphere}
For $X=S^d$ with $d\ge2$, the spherical disk of a generator has
zero boundary and zero reduced cut. Its image $x$ under
rationalization provides a basis for the initial lattice on
the image, taking the generator represented by the corresponding
single nondegenerate $d$-simplex. The equations for the subsequent
disks become
\[
       \partial H_i(x)=p_i V_{i+1}(x)-V_i(x).
\]
The classes of $V_i(x)$ represent $1/N_i$ in
$\widetilde H_d(S^d_0;\Z)=\Q$. Each prism still has length one.
For the circle the relation realizing addition required a triangle
of length two. Here we have the room to change a filling by a
boundary of length one, a consequence of the first nonconstant
dimension being at least two.
\end{example}

\section{Transporting the section}\label{c07:remaining}

So far we have worked with the first three conditions on the
disks. Suppose now we are given a section realizing their
splitting on the whole stage. If we rationalize its target,
will the resulting space still be the stage of the same length?
The answer follows from the integral part of
Proposition~\ref{c07:stage}.

\begin{lemma}\label{c07:rational-stage}
The realization of each $L_rR$ is simply connected and rational.
Moreover,
\[
              |L_ru|:|L_rK|\longrightarrow |L_rR|
\]
is a rationalization.
\end{lemma}

\begin{proof}
Both simplicial sets have one vertex and all their edges are
degenerate. Their realizations are simply connected. Put
$T=|L_rR|$ and take a rationalization $T\to T_0$.
Proposition~\ref{c07:stage} gives unique divisibility of the
reduced integral homology of $T$. The same holds for $T_0$ by
the calculation for rational spaces in
Section~\ref{c07:stages}. In positive degrees the two maps
from integral to rational homology are consequently isomorphisms.
Since $T\to T_0$ induces an isomorphism on rational homology,
it does so on integral homology. The homology form of
Whitehead's theorem for simply connected CW complexes gives
$T\simeq T_0$.

By Proposition~\ref{c07:stage}, $|L_ru|$ induces an isomorphism
in rational homology. The target is rational, so the rational
Whitehead theorem gives the desired assertion on homotopy groups.
\end{proof}

The map on stages is independent up to homotopy of the
representative of $u$. In fact if $H:K\times\Delta[1]\to R$
is a simplicial homotopy, its restriction to the unique vertex
times $\Delta[1]$ is constant because $R$ is $1$-reduced. For
any simplex of $L_rK$ and any simplex of $\Delta[1]$ of the
same dimension, a constant block of the first entry is
therefore still constant after applying $H$. Hence $H$ restricts
to a homotopy $L_rK\times\Delta[1]\to L_rR$. We only used the
hypothesis on edges in the target.

\begin{theorem}[Geometric inequality under rationalization]
\label{c07:inequality}\index{rationalization!geometric inequality}
For every simply connected space $X$ of CW type,
\[
                         \hg(X_0)\le\hg(X).
\]
More precisely, on the full stage the section can be rationalized
together with the disks of Theorem~\ref{c07:transport}. It then
realizes the integral splitting given by the new disks.
\end{theorem}

\begin{proof}
Write $W=L_nK$, $T=L_nR$ and $v=L_nu$. Suppose that $\hg(X)\le n$.
By Definition~\ref{c04:def} and Proposition~\ref{c04:monotone}
we have $A,S$ on $W$ satisfying \textup{(I)}, \textup{(Q)} and
\textup{(P)} and a homotopy section $\sigma_W:|K|\to|W|$ with
$(\sigma_W)_*=\lambda_{A,W}$. We shall retain this section in
the top row of the diagram
\[
\begin{tikzcd}[column sep=large]
 \lvert K\rvert \arrow[r,"\sigma_W"] \arrow[d,"\lvert u\rvert"'] &
 \lvert W\rvert \arrow[r,"j_W"] \arrow[d,"\lvert v\rvert"'] &
 \lvert K\rvert \arrow[d,"\lvert u\rvert"]\\
 \lvert R\rvert \arrow[r,dashed,"\sigma_T"'] & \lvert T\rvert\arrow[r,"j_T"'] & \lvert R\rvert .
\end{tikzcd}
\]
By Lemma~\ref{c07:rational-stage}, $|T|$ is rational. Thus the
universal property of rationalization gives a map $\sigma_T$,
unique up to homotopy, making the left square commute up to
homotopy. The right square commutes strictly. Consequently
\[
                  j_T\sigma_T|u|\simeq |u|j_W\sigma_W
                                    \simeq |u|.
\]
The target $|R|$ is rational, so precomposition with $|u|$
is injective on homotopy classes of maps to $|R|$. This proves
$j_T\sigma_T\simeq\id_{|R|}$.

It remains to compare the induced homology maps \emph{before}
applying $(j_T)_*$. Choose $A_R$ as in
Theorem~\ref{c07:transport}. The new rational core is exactly
$u(S)$ inside $A_R\otimes\Q$. To display the significance of
this equality, use the following four chain maps over $\Q$,
all with the same domain $S$. They are given by
\[
\begin{aligned}
 b_W &: S\lhook\joinrel\longrightarrow C_*(W;\Q),&
 b_K &: S\lhook\joinrel\longrightarrow C_*(K;\Q),\\
 b_T &= C_*(v;\Q)b_W,&
 b_R &= C_*(u;\Q)b_K .
\end{aligned}
\]
Here $b_K$ and $b_R$ are quasi-isomorphisms. In the formula for
the splitting \eqref{c04:lambda}, we can precompose both maps
on rational homology with the isomorphism from $H(S)$.
For $W$ this is induced by $S\subseteq A\otimes\Q$, and for
$T$ it is induced by $S\cong u(S)\subseteq A_R\otimes\Q$.
It follows that
\begin{align*}
 \lambda_{A,W}\otimes\Q &=H(b_W)H(b_K)^{-1},\\
 \lambda_{A_R,T}\otimes\Q &=H(b_T)H(b_R)^{-1}.
\end{align*}
The homotopy in the left square now gives
\begin{align*}
  (\sigma_T)_{*,\Q}u_{*,\Q}
   &= v_{*,\Q}(\lambda_{A,W}\otimes\Q)\\
   &= H(b_T)H(b_K)^{-1}\\
   &= (\lambda_{A_R,T}\otimes\Q)u_{*,\Q}.
\end{align*}
Since $u_{*,\Q}$ is an isomorphism, we can cancel it to obtain
\[
        (\sigma_T)_{*,\Q}=\lambda_{A_R,T}\otimes\Q
        \quad\text{in}\quad
        \operatorname{Hom}_{\Q}\bigl(H_*(R;\Q),H_*(T;\Q)\bigr).
\]
The target of this equality matters. Composing with $(j_T)_*$
would send both lifts to the same class for any section. Here
we have compared them in the homology of $T$ itself. Why does
the rational calculation also determine the integral lift?

\GPReserve*{12\baselineskip}
For $k>0$, the integral homology groups of $R$ and $T$ are
uniquely divisible. In particular, the change of coefficients
$c_T:H_k(T;\Z)\to H_k(T;\Q)$ is an isomorphism. If
$z\in H_k(R;\Z)$, naturality and the preceding equality give
\[
 c_T\bigl((\sigma_T)_*z\bigr)
     =(\sigma_T)_{*,\Q}(z\otimes 1)
     =c_T\bigl(\lambda_{A_R,T}(z)\bigr).
\]
Injectivity of $c_T$ gives equality over $\Z$. In degree zero
both maps preserve the canonical generator. We have proved
\[
             (\sigma_T)_*=\lambda_{A_R,T},
                 \qquad (\sigma_Tj_T)_*=P_{A_R,T}
                          \quad\text{integrally}.
\]
Thus $A_R$, $u(S)$ and $\sigma_T$ satisfy all four conditions
on $T=L_nR$ itself. Definition~\ref{c04:def} gives $\hg(X_0)\le n$
for every admissible finite $n$. The inequality is automatic if
$\hg(X)=\infty$.
\end{proof}

\label{edit:N28}This proof applies to every simply connected CW type, including those of infinite type. The witness itself supplies a rational
core of finite type. The whole stage rationalizes at the same length, and the
new section realizes the prescribed integral projector there.
The proof uses maps of spaces and chains, before any choice
of a Sullivan model.

\label{rev:next}Our argument started with a section into the original length stage. What if we
have only the first three disk conditions? There is then no section to transport.
Under the hypotheses of Theorem~\ref{c10:agreement} we shall construct one,
allowing the copy of the rational core to change. To see how the disks can help,
we first study strict quotients in Chapter~\ref{ch:08} and their dual coalgebras
in Chapter~\ref{ch:09}.
\chapterfinish
\chapter{Sullivan Models and Strict Quotients}\label{ch:08}\label{ch:foundations}

A subcoalgebra keeps track of how individual chains sit in an
ambient coalgebra. Dualizing the inclusion reverses the arrow.
What should we ask of a map from a commutative algebra? We start
with the strict quotient criterion
(Proposition~\ref{found:strict-quotient}), compare it with the
usual length bounds, and test the effect of adjoining one
contractible pair.

\chaptergoal{Identify the information about products retained by each
rational invariant.}{The chain of inequalities
\eqref{q:eq:comparisons} bounds homology nilpotency from below by
nil-length, rational category, the Toomer invariant and cup-length.}

\label{edit:N29}\emph{First reading.} Go from the algebra of the two-sphere in
Section~\ref{gp:byhand} to the ideal and quotient formulations
in Definitions~\ref{found:def:hnil} and~\ref{found:def:strict-quotient}. Then
try the same sphere with the extra pair in
Example~\ref{found:example:surjective-trick}. Return to the signed
duality formulas of Section~\ref{found:rational-spaces} when you
begin Section~\ref{found:coalgebras}.

\section{Rational spaces, grading, and finite type}
\label{found:rational-spaces}

We work over $\Q$ with simply connected rational
types\index{rational space}\index{rationalization} of finite type.
We abbreviate $\hr(X)$ to $\Hnil(X)$ in the rational chapters and
retain $\hg(X)$ for Definition~\ref{c04:def}. A representative
of the rational type can be a CW complex $X$ or its rationalization
$X_0$, also written $X_{\Q}$. When constructing open sets, we
specify which space we use.
For the algebraic description see
\cite[Theorem~I, p.~210, and Part~II, Theorem~5.3, p.~256]{Quillen1969}.

Finite type\index{finite type@finite type} means finite dimension in
each degree. It permits degreewise duality.
\label{rev:T08}If total cohomology is finite-dimensional and
$\Hnil(X)\le n$, Proposition~\ref{q:prop:finite-witness} gives a
finite-dimensional witness for that same bound.
We reserve \emph{finite rational space}\index{finite rational space}
for the rational type of a finite simply connected CW complex.

\label{found:grading-conventions}
We use the grading and sign conventions of F\'elix, Halperin, and
Thomas \cite[\S3(a), pp.~40--43]{FHT2001}. Algebras carry
cohomological grading: their differential $d$ raises degree by one.
Coalgebras and Lie algebras carry homological grading: their
differentials $d_C$ and $\partial$ lower degree by one. The algebraic
suspension $s$ raises homological degree by one, so $(sE)_j=E_{j-1}$;
$s^{-1}$ lowers it. The differential on a suspended chain complex is
$d(sx)=-s(dx)$. We reserve $\Sigma X$ for the topological suspension.
A subscript on a generator specifies its degree.

All tensor products use the Koszul sign rule.\index{Koszul signs@Koszul signs}
Interchanging homogeneous elements of degrees $r$ and $s$ contributes
$(-1)^{rs}$. Thus
\[
 \begin{aligned}
 d(a\otimes b)&=da\otimes b+(-1)^{|a|}a\otimes db,\\
 (f\otimes g)(x\otimes y)&=(-1)^{|g||x|}f(x)\otimes g(y).
 \end{aligned}
\]
\phantomsection\label{found:lambda-convention}
The notation $\Lambda V$ denotes the free graded commutative algebra:
it is polynomial on even-degree generators and exterior on odd-degree
generators \cite[\S3(b), Example~6, pp.~45--46]{FHT2001}. Its
decomposition
\[
 \Lambda V=\bigoplus_{r\ge0}\Lambda^rV,
 \qquad \Lambda^0V=\Q,
\]
is by word length. The superscript in $\Lambda^rV$ counts factors;
the superscript in $(\Lambda V)^j$ specifies cohomological degree.
We also write $\Lambda^{\le n}V=\bigoplus_{0\le r\le n}\Lambda^rV$
and $\Lambda^{>n}V=\bigoplus_{r>n}\Lambda^rV$.

When used as a coalgebra, $\Lambda W$ carries the coproduct determined
by
\[
 \Delta(w)=w\otimes1+1\otimes w\quad(w\in W),
 \qquad \Delta(xy)=\Delta(x)\Delta(y),
\]
where the tensor-product multiplication has Koszul signs. This is
the standard cofree conilpotent cocommutative coalgebra on $W$
\cite[\S22(a), Lemma~22.1, p.~300]{FHT2001}. In this use,
$\Lambda^{\le n}W$ is a subcoalgebra. The differential extends
by the coderivation rule on coalgebras and the derivation rule on
algebras.

\phantomsection\label{found:dual-conventions}
For a graded vector space $E$, $E^\#=\Hom(E,\Q)$ denotes the graded
dual.\index{degreewise duality} With our upper and lower indexing,
\[
 (A^\#)_j=\Hom(A^j,\Q),\qquad
 (C^\#)^j=\Hom(C_j,\Q).
\]
The dual of a homogeneous map and the evaluation of tensor products
are graded:
\[
 \begin{aligned}
 f^\#(\alpha)&=(-1)^{|f||\alpha|}\alpha\circ f,\\
 \langle\alpha\otimes\beta,x\otimes y\rangle
 &=(-1)^{|\beta||x|}\langle\alpha,x\rangle
                         \langle\beta,y\rangle.
 \end{aligned}
\]
The differential on a Hom complex is
$d_{\Hom}(f)=d_Nf-(-1)^{|f|}fd_M$. In particular the dual complex
has differential $-d^\#$; the explicit algebra-to-coalgebra formula
appears in Section~\ref{found:coalgebras}. These conventions include
the canonical graded evaluation in bidual identifications
\cite[\S3(a), pp.~41--43]{FHT2001}.
Explicitly, the bidual map is
\[
 j_E:E\longrightarrow E^{\#\#},\qquad
 j_E(x)(\alpha)=(-1)^{|x||\alpha|}\alpha(x).
\]

Over $\Q$, duality is exact. Positivity and finite type give the
tensor and bidual identifications needed here. In particular, for
positive $V$ of finite type we use the standard identification
\[
                   (\Lambda V)^\#\cong\Lambda(V^\#).
\]
When the left side is dual to a free algebra, the right side has the
coalgebra structure just described. Dually, the dual of that
coalgebra is a free graded commutative algebra. This is the
convention used for the Chevalley--Eilenberg construction in
\cite[\S23(a), Lemma~23.1, p.~314]{FHT2001}. The differential is
transported by graded duality. Positivity makes each homogeneous
sum finite. The local form algebras of Section~\ref{apl:forms}
require separate care because degree-zero functions can vary.

Fix an ordered homogeneous basis of $V$. For each basis monomial
$u$, write $u^\#$ for the functional that takes the value $1$ on
$u$ and $0$ on every other basis monomial. Which element of
$\Lambda(V^\#)$ represents this functional?

\noindent
For an even generator $x$, put $\xi=x^\#$. The binomial coproduct
gives $\langle\xi^m,x^m\rangle=m!$. For two distinct odd
generators $x,y$ in the chosen order, put $\xi=x^\#$ and
$\eta=y^\#$. The signed tensor pairing gives
$\langle\xi\eta,xy\rangle=(-1)^{|x||y|}=-1$.
\phantomsection\label{rev:F02}\index{degreewise duality!monomial normalization}Hence
\[
 (x^m)^\#\longleftrightarrow \frac{\xi^m}{m!}
 \quad (x\text{ even}),\qquad
 (xy)^\#\longleftrightarrow -\xi\eta
 \quad (x,y\text{ odd}).
\]
When we pass from cochains to chains the grading changes as well.
The following table records the degrees of the three differentials.

\begin{center}\small
\begin{tabularx}{\linewidth}{@{}lXl@{}}
\toprule
Symbol & Differential & Degree\\
\midrule
$d$ & Sullivan cochains & $+1$\\
$d_C$ & Coalgebra chains, signed dual & $-1$\\
$\partial$ & Quillen Lie chains & $-1$\\
\bottomrule
\end{tabularx}
\end{center}

\section{Sullivan algebras and minimal models}
\label{found:sullivan}

A \emph{commutative differential graded algebra}\index{commutative differential graded algebra}, abbreviated cdga, is
a unital graded commutative $\Q$-algebra $A=\bigoplus_{j\ge0}A^j$ with
$d^2=0$ and
\[
 d(ab)=d(a)b+(-1)^{|a|}a\,d(b).
\]
A morphism preserves the unit, degree, multiplication, and differential.
\index{quasi\hyp{}isomorphism@quasi\hyp{}isomorphism}It is a \emph{quasi\hyp{}isomorphism} if it induces an isomorphism on
cohomology. An augmentation is a cdga map $\varepsilon:A\to\Q$.
For an augmented algebra put
\[
 A^+=\ker\varepsilon,\qquad Q(A)=A^+/(A^+)^2.
\]
The induced differential on the \emph{indecomposables}
$Q(A)$\index{indecomposables@indecomposables} records the linear
part\index{differential@differential!linear part} of the differential.

We distinguish two uses of connectedness.\index{connectedness@connectedness!strict and cohomological} An algebra is \emph{strictly
1-connected} when $A^0=\Q$ and $A^1=0$. It is \emph{cohomologically
1-connected} when $H^0(A)=\Q$ and $H^1(A)=0$. For example, the algebra
$\Omega_1$ of polynomial forms on an interval is cohomologically
$1$-connected even though $\Omega_1^0=\Q[t]$.

\begin{definition}[Sullivan algebra]
\label{found:def:sullivan}\index{Sullivan algebra}
An algebra $(\Lambda V,d)$ with $V=V^{\ge1}$ is a Sullivan algebra
if $V$ admits an
exhaustive increasing filtration for which the differential of a new
generator belongs to the algebra generated at earlier stages. It is
minimal\index{minimal model@minimal model!Sullivan} if, in addition, the differential of each generator is
decomposable. For the simply connected minimal algebras used here,
\[
 V=V^{\ge2},\qquad dV\subseteq\Lambda^{\ge2}V.
\]
\label{r3:ordering}Each factor of a monomial in $dv$ has degree at most $|v|-1$,
since the other factors have degree at least two. Ordering by
degree therefore gives a Sullivan ordering.
\end{definition}

A relative Sullivan extension adjoins generators in such an order to
an existing algebra. Its purpose is constructive: at each stage one
adds a generator either to represent a missing cohomology class or to
make an unwanted class a boundary. Sullivan's minimal-model theorem
gives a minimal algebra modeling a cohomologically $1$-connected
cdga; its generators start in degree two. See
\cite[\S5, first case (ordinary coefficients), pp.~288--289]{Sullivan1977}
and \cite[Propositions~7.5 and~7.7, pp.~38--39]{BousfieldGugenheim1976}.

Minimality removes contractible linear pairs. For example,
$\Lambda(u_2,v_3)$ with $du=v$ and $dv=0$ is a Sullivan algebra
quasi\hyp{}isomorphic to $\Q$, with a nonzero linear differential.
In degree one the ordering condition has independent force.
In $\Lambda(x_1,y_1)$ with $dx=0$ and $dy=xy$, the first generator
must be a multiple of $x$, yet the differential of any independent
second generator involves $y$
\cite[Proposition~7.4 and the following example, p.~38]{BousfieldGugenheim1976}.

For a simply connected finite-type space $X$, the minimal model
$M_X=(\Lambda V,d)$ determines its rational homotopy type, and
\[
             (V^j)^\#\cong\pi_j(X)\otimes\Q.
\]
For realization and this identification, see
\cite[Corollary~1.26 and the discussion following Definition~1.27]{Hess2007}
and \cite[Theorem~4.1]{FHSurvey2017}.
To realize a rational attaching class on a CW representative, clear
denominators and rescale the new generator over $\Q$.

The differential carries information beyond these vector spaces.
For an augmented free algebra, decompose the differential on its
generators by word length:
\[
 d=d_0+d_1+d_2+\cdots,
 \qquad d_i(V)\subseteq\Lambda^{i+1}V\quad(i\ge0).
\]
Each $d_i$ extends as a derivation. Here $d_0$ is linear, $d_1$ is
quadratic, and $d_2$ is cubic. In a minimal Sullivan algebra $d_0=0$,
so $d=d_1+d_2+\cdots$. Higher terms must be retained whenever the
rational homotopy type depends on higher operations.

The augmentation ideal $\m=\Lambda^+V$\index{augmentation ideal} has a word-length filtration
\[
 \m\supseteq\m^2\supseteq\m^3\supseteq\cdots,
 \qquad \m^{n+1}=\Lambda^{>n}V.
\]
Word length counts factors\index{word length@word length}. For example,
$x_2^3$ has degree six and length three. Since the
differential of a minimal generator is decomposable,
$d(\m^r)\subseteq\m^{r+1}$. In particular, every $\m^r$ is a
differential ideal.
The quotient algebra $\Lambda V/\Lambda^{>n}V$ consequently has
underlying vector space $\Lambda^{\le n}V$, with products of length
greater than $n$ set to zero. This truncated multiplication is
essential.

\subsection{Building the first model by hand}
\label{gp:byhand}\index{sphere@sphere!minimal algebra}
Let us construct the minimal algebra of $S^2$ without a list of its
homotopy groups. Choose a closed polynomial form $\alpha$ representing
the generator of $H^2(S^2;\Q)$. Start with one generator $x$ of degree
two and send it to $\alpha$. Freeness forces the source to contain
$x^2$. But $H^4(S^2;\Q)=0$, so in the target we have
$\alpha^2=d\beta$ for some $\beta$ of degree three. Put
\[
 M=(\Lambda(x_2,y_3),d),\qquad dx=0,\quad dy=x^2,
 \qquad x\longmapsto\alpha,\quad y\longmapsto\beta .
\]
The differential now commutes with our map. Are more generators
needed? Every element of $M$ has a unique expression
$f(x)+yg(x)$. Its differential is $x^2g(x)$. Hence the cycles are
the polynomials in $x$ and the boundaries are the multiples of
$x^2$. The induced map takes the basis $1,[x]$ to a cohomology
basis. We have constructed the required minimal model.

There are two different operations one can perform on this
calculation. Setting all products of two positive elements equal
to zero makes $y$ a cycle. It now gives an unwanted class of degree
three. Killing $y$ at the same time removes the unwanted class.
The ideal $(y,x^2)$ is a direct sum of two-term complexes
\[
       \Q yx^j\xrightarrow{\ d\ }\Q x^{j+2}\qquad (j\ge0)
\]
with differential an isomorphism in each. In contrast, the ideal
$(M^+)^2$ contains $x^2$ but has no preimage of $x^2$ under $d$.
The difference between these ideals is the first instance of the
choice made in the next definition.

\section{Homology nilpotency and its comparison invariants}
\label{found:hnil}

For an ideal $J$ in a graded algebra, define
\[
 \nil J=\inf\{n\ge0:J^{n+1}=0\},
 \qquad\inf\varnothing=\infty.
\]
An augmented algebra is $n$-short if $\nil A^+\le n$.\index{short algebra}
A differential ideal $I\lhd_d M$ is acyclic when its cohomology,
as a cochain complex in its own right, vanishes.\index{acyclic ideal@acyclic ideal}
Every cycle in $I$ must have a cobounding element inside $I$. On
the two-sphere this distinguishes $(y,x^2)$ from $(M^+)^2$.

\begin{definition}[Homology nilpotency]
\label{found:def:hnil}\index{Hnil@$\Hnil$|see{homology nilpotency}}
\index{homology nilpotency@homology nilpotency!definition}
Following Carrasquel-Vera
\cite[Definition~20]{CV2015}, for a simply connected minimal
Sullivan model $M_X$ put
\begin{equation}\label{q:eq:hnil-definition}
 \Hnil(X)=\inf\{n\ge0:\ \exists I\lhd_d M_X,
              \ H^*(I)=0,\ (M_X^+)^{n+1}\subseteq I\}.
\end{equation}
We also write $\Hnil(M_X)$ for this invariant of the minimal algebra.
\end{definition}

Since minimal models are unique up to isomorphism, this definition
is independent of the chosen generators. The ideal version in the same
definition is
\[
 \Hnil(J)=\inf\{n\ge0:\ \exists I\lhd_d A,\ H^*(I)=0,
                                  \ J^{n+1}\subseteq I\},
 \qquad J\lhd_d A.
\]
The subject of this book is its value on $J=M_X^+$.

\begin{definition}[Strict quotient model]\label{found:def:strict-quotient}
\index{strict quotient@strict quotient!definition}
A \emph{strict quotient model} of a fixed cdga $M$ is a chosen
surjective quasi\hyp{}isomorphism $q:M\twoheadrightarrow A$. We shorten
this to \emph{strict quotient} when the model condition is understood.
In the augmented category, $q$ must preserve the augmentation.
Equivalently, $A$ is identified with $M/\ker q$ for an acyclic
differential ideal $\ker q$, and the quotient map is part of the data.

For $\Hnil(X)$ we keep $M_X$ as the source. Example~\ref{found:example:surjective-trick}
exhibits a short model requiring extra source generators for a
surjection.
\end{definition}

\begin{proposition}[The strict quotient criterion]
\label{found:strict-quotient}
The inequality $\Hnil(X)\le n$ holds if and only if there is a
surjective quasi\hyp{}isomorphism
$q:M_X\twoheadrightarrow A$ with $(A^+)^{n+1}=0$.
\end{proposition}
\begin{proof}
For a surjective cdga map, the short exact sequence of complexes
$0\to\ker q\to M_X\to A\to0$ shows that $q$ is a
quasi\hyp{}isomorphism exactly when $\ker q$ is acyclic. Surjectivity
also identifies the image of $(M_X^+)^{n+1}$ with $(A^+)^{n+1}$.
Thus this power is contained in the kernel exactly when the target
has the required bound. Conversely, quotienting by an ideal in
Definition~\ref{found:def:hnil} gives just such a map.
\end{proof}

\begin{definition}[A strict witness with a length bound]
\label{sheaf:def:strict-witness}
\index{strict witness}\index{witness@witness!length bound}
For a simply connected rational type $X$, a strict witness of length
at most $n$ is a strict quotient $M_X\twoheadrightarrow A$ in the
sense of Definition~\ref{found:def:strict-quotient} such that
$(A^+)^{n+1}=0$. At length zero the target is $\Q$, so such a
witness exists exactly when $X$ is rationally contractible.
\end{definition}

\begin{definition}[Nil-length]\label{found:def:nil-length}\index{nil-length}
Cornea's \emph{nil-length}, written $\nilh$ here, is
\[
 \nilh(X)=\inf\{n\ge0:M_X\simeq A,\ (A^+)^{n+1}=0\}.
\]
This is the homotopical nilpotency of the author's two preprints
\cite[arXiv v1, Chapter~3]{Parent2026}\cite[arXiv v1]{ParentDimension2026}.
Cornea defines nil-length and explains its interpretation as the
homotopic nilpotency of polynomial forms in
\cite[Definition~2 and following remarks, p.~837]{Cornea1994One}.
Here $M_X\simeq A$ means a zigzag of augmentation-preserving
quasi\hyp{}isomorphisms of nonnegatively graded rational cdgas.
\end{definition}

Cornea's definition uses a single quasi\hyp{}isomorphism $M_X\to A$.
To pass from the zigzag to such a map, use the augmented model
category of Section~\ref{found:model-categories}. The minimal
Sullivan algebra $M_X$ is cofibrant and $A$ is fibrant, since
$A\to\Q$ is surjective. The isomorphism in the homotopy category
represented by the zigzag therefore has a representative
$f:M_X\to A$. It induces an isomorphism in cohomology.

Suppose $n>0$ and $(A^+)^{n+1}=0$. For $X$ simply connected of
finite type, Cornea factors $f$ as
\[
 M_X\xrightarrow{g} A'\xrightarrow{h} A,\qquad
 ((A')^+)^{n+1}=0,
\]
where $A'$ is strictly $1$-connected of finite type and $g$ is a
quasi\hyp{}isomorphism
\cite[Proposition~3.6 and its proof, pp.~107--108]{Cornea1994Topology}.
Since $H(h)H(g)=H(f)$, the map $h$ is also a
quasi\hyp{}isomorphism. At $n=0$ we already have $A=\Q$. Thus
restricting the infimum to such $A'$ preserves $\nilh$. Surjectivity
of $g$ is an extra requirement.

Every strict quotient is one such model, hence
$\nilh(X)\le\Hnil(X)$. The notation separates nil-length from the
nilpotency of the augmentation ideal of one specified algebra.

\begin{definition}[Toomer invariant]\label{found:def:toomer}
\index{Toomer invariant}
For $M=M_X$ and $\m=M^+$, define the Toomer invariant by
\[
 e_0(X)=e_0(M_X)=\inf\{n\ge0:H(M)\to H(M/\m^{n+1})
                         \text{ is injective}\}.
\]
This is the Sullivan-model form of a filtration-length construction
\cite[Definition~II.5 and Theorem~II.7, p.~129]{Toomer1974};
\cite[Chapter~29, introduction, p.~381, and Proposition~29.4, p.~386]{FHT2001}.
\end{definition}
\begin{definition}[Category and cone length]\label{found:def:category}
\index{rational category@rational category}
The normalized rational Lusternik--Schnirelmann category
$\catz(X)$ is the least $n$ for which a rationalization $X_{\Q}$
has an open cover by $n+1$ sets whose inclusions in $X_{\Q}$ are
nullhomotopic. Rational cone length\index{cone length} $\Cl_0(X)$ is the least $n$
for which $X_{\Q}$ can be obtained, up to homotopy, from a point
by $n$ successive homotopy cofibers whose attaching domains are
wedges of rational spheres. In particular, the first nontrivial
stage is itself a wedge of rational spheres.
This is the invariant denoted $f(X)$ by Lemaire and Sigrist
\cite[Definition~(2.5) and Proposition~(2.7)(a), p.~108]{LemaireSigrist1981}.

The geometric category $\operatorname{gcat}(Y)$ is the least $n$
for which $Y$ has a cover by $n+1$ open sets contractible in
themselves. Rational strong category is\index{strong category}
\[
 \operatorname{Cat}_0(X)
  =\inf_{Y\simeq X_{\Q}}\operatorname{gcat}(Y).
\]
The representative $Y$ varies by homotopy equivalence in this
formula. These are the conventions of
\cite[Definitions~3.1 and~3.4, pp.~75 and~77]{CLOT2003}; the
cone-length convention is that of
\cite[\S1, description of rational cone length, p.~96]{Cornea1994Topology}.
\end{definition}

For a simply connected CW type $Y$, rationalization gives the bound $\catz(Y)=\operatorname{cat}(Y_{\Q})\le
\operatorname{cat}(Y)$. This is the comparison recalled in
\cite{Hess1991} and \cite[Proposition~28.1(i) and Lemma~28.2(ii)]{FHT2001}.

\begin{definition}[Module category]\label{found:def:module-category}
\index{module category}
Let $M=M_X$ and factor the word-length projection as a relative
Sullivan extension followed by a quasi\hyp{}isomorphism:
\[
 M\lhook\joinrel\longrightarrow
 (M\otimes\Lambda W,D)\xrightarrow{\simeq}M/\m^{n+1}.
\]
The normalized rational module category $\operatorname{Mcat}_0(X)$
is the least $n$ for which the inclusion admits a retraction as a
differential graded $M$-module. This requires an $M$-linear
cochain map and allows failure of multiplicativity.
This is the commutative module formulation of Halperin--Lemaire's
invariant
\cite{HalperinLemaire1988};
see also \cite[Definition~2.17]{Hess2007}.
\end{definition}

For simply connected spaces of finite rational type, Hess's theorem
\cite{Hess1991} (see also \cite[Theorem~2.18]{Hess2007}) gives
\[
 \operatorname{Mcat}_0(X)=\catz(X).
\]
\label{rev:T09}Thus a module retraction at level $n$ proves that
$\catz(X)\le n$. The strict
quotient criterion further requires a specific acyclic ideal in
$M$ containing all long words.

The chapter's main comparison is
\begin{equation}\label{q:eq:comparisons}
 \nil H^+(X)\le e_0(X)\le\catz(X)
       \le\nilh(X)\le\Hnil(X).
\end{equation}

\begin{center}\small
\begin{tabularx}{\linewidth}{@{}lX@{}}
\toprule
Invariant & Information retained\\
\midrule
$\catz$ & Homotopy retraction of a Sullivan truncation.\\
$\nilh$ & Short model of the same rational type.\\
$\Hnil$ & Short quotient of the original minimal algebra.\\
\bottomrule
\end{tabularx}
\end{center}
To see the differences, write $\rho_n:M_X\to M_X/\m^{n+1}$.
A product of $n+1$ positive classes maps to zero under $H(\rho_n)$.
Thus injectivity forces every such product to vanish. A homotopy
retraction of $\rho_n$ implies this injectivity and characterizes
$\catz\le n$ by the Sullivan criterion
\cite[Theorem~4.7(iii)--(iv), p.~16, and Remarks~9.3(1),(3), p.~29]{FH1982} and \cite[Propositions~29.3--29.4]{FHT2001}.
If $A$ is an $n$-short model, a quasi\hyp{}isomorphism
$f:M_X\to A$ factors as $\bar f\rho_n$. Then
$[f]^{-1}[\bar f]$ is the required retraction in the homotopy
category. For $\Hnil\le n$ we require a surjective $f$.
This proves \eqref{q:eq:comparisons}.

For simply connected rational spaces of finite type, Cornea proves
$\nilh=\Cl_0$ in
\cite[Theorem~1.5, p.~98]{Cornea1994Topology}. The cone length
here uses wedges of spheres, as in the description on p.~96
and Remark~c on pp.~96--97 of that paper.
In \cite[Examples~2--3 and the subsequent remark, p.~836]{Cornea1994One}
Cornea denotes this length by $\mathrm{Cl}_s$ and explains why
it equals $\mathrm{Cl}$ rationally. The remark after Definition~2
on p.~837 recalls $\mathrm{nil}=\mathrm{Cl}$. The additional
identification $\mathrm{Cl}_s=\operatorname{Cat}$ with strong
category follows from Theorem~1.1 and Corollary~2 on that page.
F\'elix and Thomas prove that a simply connected rational type of finite
 type with category two is a two-cone
\cite[Theorem~1, p.~578]{FelixThomas1986}. Together with the point and
wedge cases, this gives $\Cl_0=\catz$ when $\catz\le2$.
\label{edit:N82}In Chapter~\ref{ch:09}, Corollary~\ref{q:cor:two-cones} will give
a Lie-theoretic proof of the stronger equality
$\Hnil=\nilh=\catz$ in that range. Remark~\ref{q:rem:felix-thomas-quotient}
extracts the strict quotient from the original proof.

Lemaire and Sigrist conjectured $\catz=\Cl_0$
\cite[Conjecture~(2.11), p.~109]{LemaireSigrist1981}.
Dupont disproved that equality with an example having
$\catz=3<4=\Cl_0$
\cite[unnumbered theorem, p.~192]{Dupont1999}.
Families with $\catz=k$ and $\Cl_0=k+1$ for $k\ge3$ are given in
\cite[Main Theorem, arXiv v2, p.~3]{ParentTanre2026}.
These examples separate $\catz$ from $\nilh$. The separation of
$\nilh$ from $\Hnil$ is the subject of Chapter~\ref{ch:examples}.

The ideal version also bounds rational sectional category.\phantomsection\label{found:secat-bound} Let
$f:X\to Y$ be a map between simply connected spaces of finite rational
type, and let $\varphi:A\twoheadrightarrow B$ be a surjective cdga
model of $f$. If $f_{\Q}$ denotes its rationalization, then
\begin{equation}\label{found:sectional-category-bound}
 \operatorname{secat}(f_{\Q})\le\Hnil(\ker\varphi).
\end{equation}
Here sectional category belongs to the map of spaces: it is the least
$n$ for which the target has an open cover by $n+1$ sets admitting
local homotopy sections of $f_{\Q}$
\cite[Proposition~21]{CV2015}.
Powers of the multiplication kernel similarly enter rational
topological complexity
\cite[Definition~1.2, p.~1790, and Proposition~1.3, p.~1791]{JessupMurilloParent2012}.
For maps whose rationalizations admit homotopy retractions, a
relative Sullivan model gives the appropriate quotient criterion
\cite[Theorem~1.1, p.~806]{CV2017}.
Both applications retain the chosen ideal.

\section{The ambient model categories}
\label{found:model-categories}
\index{model category}

We use weak equivalences, fibrations and cofibrations in the
sense of model categories. The relevant lifting property is that
cofibrations lift against trivial fibrations; the corresponding
replacements compute homotopy limits and colimits. The two
factorizations of a map have the forms
\[
 X\ \lhook\joinrel\longrightarrow\ Z\ \xrightarrow{\sim}\ Y,
 \qquad
 X\ \xrightarrow{\sim}\ Z'\ \longrightarrow\ Y,
\]
where in the first factorization the second map is a trivial fibration,
and in the second the first map is a trivial cofibration. The symbols indicate categorical roles rather than underlying
set-theoretic inclusions.

For nonnegatively graded unital cdgas over $\Q$, we use the
Bousfield--Gugenheim model structure\index{Bousfield--Gugenheim model category}
\cite[Definition~4.2 and Theorem~4.3, p.~19]{BousfieldGugenheim1976}:
\begin{enumerate}[label=\textup{(\roman*)}]
\item weak equivalences are quasi\hyp{}isomorphisms;
\item fibrations are surjective in every degree, including degree zero;
\item cofibrations have the left lifting property against surjective
      quasi\hyp{}isomorphisms.
\end{enumerate}
The ambient category allows arbitrary terms in degrees zero and one,
with the zero algebra as terminal object
\cite[\S1, p.~1]{BousfieldGugenheim1976}.

An object is cofibrant when its map from the initial object is a
cofibration. Sullivan algebras are the cofibrant objects used in our
explicit constructions; a minimal Sullivan algebra is cofibrant
\cite[Proposition~7.5, p.~38]{BousfieldGugenheim1976}.
Cofibrancy allows extra contractible pairs. Moreover, relative
Sullivan extensions are injective, whereas the projection
$\Q[a_0]\to\Q$ in degree zero is also a cofibration
\cite[\S4.4, p.~20]{BousfieldGugenheim1976}.

For global based objects we also use augmented cdgas. Their model
structure is the corresponding category over $\Q$
\cite[\S4.11, p.~23]{BousfieldGugenheim1976}.
On open covers we first use unaugmented algebras, adding
augmentations when a basepoint has been chosen.

Chapter~\ref{ch:02} supplies the passage between simplicial sets
and spaces. For simply connected rational types we also use
Quillen's categories of positive differential graded Lie
algebras and reduced differential graded coalgebras
\cite[Part~II, Theorems~5.1--5.3 and Proposition~5.5, p.~256]{Quillen1969}.
The cobar construction and cell rule are given explicitly in
Section~\ref{found:lie}.

\begin{remark}[Where connectedness is used]
\label{found:connectivity}
The main theorems concern simply connected rational spaces of finite
type. Their auxiliary constructions take place in the larger ambient
categories. Tensoring a model with polynomial forms on a simplex can
introduce degree-zero functions and degree-one forms. Open subsets
and their intersections can be disconnected or have nontrivial
fundamental group. After homotopy gluing reconstructs a cdga with
$H^0=\Q$ and $H^1=0$, one can choose a minimal model with generators
in degrees at least two. Surjectivity onto a specified target is a separate test.
\end{remark}

Beyond the simply connected case, rationalization requires hypotheses
on the fundamental group and its action. A connected nilpotent space\index{nilpotent space}
has nilpotent fundamental group and a nilpotent action on every higher
homotopy group. Under the finite-type hypotheses, the
Bousfield--Gugenheim realization recovers rationalization in this
nilpotent setting
\cite[\S9.1, pp.~50--51, and Theorem~11.2, p.~64]{BousfieldGugenheim1976}.
Bousfield and Gugenheim's Theorem~12.2, p.~69, concerns rational completion\index{rational completion} for connected
spaces with finite-dimensional rational cohomology in each degree.
These statements have different hypotheses and conclusions. 

\section{Polynomial forms and simplicial parameters}
\label{apl:forms}

Recall that $(\Sing Y)_q=\operatorname{Top}(|\Delta^q|,Y)$.
We pull back forms along these simplices, including when $Y$ is
one of the open sets of a cover.\index{singular simplicial set}

The algebraic coordinates on the standard simplicial $q$-simplex\index{polynomial form@polynomial form}
$\Delta^q$ are
\begin{equation}\label{apl:barycentric}
 \Omega_q=\APL(\Delta^q)
 =\frac{\Lambda(t_0,\ldots,t_q,dt_0,\ldots,dt_q)}
 {(t_0+\cdots+t_q-1,\ dt_0+\cdots+dt_q)}.
\end{equation}
Here $|t_i|=0$, $|dt_i|=1$, $d(t_i)=dt_i$, and $d(dt_i)=0$.
For an order-preserving map $\theta:[r]\to[q]$, pullback
$\theta^*:\Omega_q\to\Omega_r$ is defined by
\begin{equation}\label{apl:operators}
 \theta^*(t_i)=\sum_{\theta(j)=i}t_j,
 \qquad \theta^*(dt_i)=\sum_{\theta(j)=i}dt_j.
\end{equation}
A face sets the omitted coordinate and its differential to zero.
A degeneracy adds coordinates. The barycentric relations and the
simplicial identities hold by these formulas
\cite[\S7, pp.~297--298]{Sullivan1977}. \label{r3:forms}We have $H^0(\Omega_q)=\Q$
and $H^{>0}(\Omega_q)=0$. For this calculation and the extension
property of $\Omega_\bullet$, see
\cite[\S3, Lemmas~3.1--3.2 and Remark~3.3]{BerglundExp}.

Eliminating $t_0$ and $dt_0$ gives a polynomial algebra in the other
coordinates with their exterior differentials. The barycentric
presentation remains preferable when faces and degeneracies matter,
because it treats all vertices uniformly.\index{simplex@simplex!barycentric coordinates} For $q=1$, one obtains
$\Omega_1=\Lambda(t,dt)$, with evaluations at $t=0$ and $t=1$.

For a simplicial set $K$, an element of $\APL(K)$ is a family
$\omega_\sigma\in\Omega_q$, one for every $\sigma\in K_q$, such that
\begin{equation}\label{apl:compatible-family}
 \omega_{\theta^*\sigma}=\theta^*\omega_\sigma
 \quad\text{for every }\theta:[r]\to[q].
\end{equation}
The differential and product are taken componentwise. For a space,
we set $\APL(Y)=\APL(\Sing Y)$. This is a contravariant functor:
a map of spaces pulls forms
back. Integration gives the de~Rham comparison with rational singular
cohomology
\cite[Theorem~2.2, p.~8]{BousfieldGugenheim1976}.

The representable simplex gives $\Omega_q$, whereas
$\APL(\Sing|\Delta^q|)$ uses \emph{all} singular simplices of
its realization. For a family of forms on $K$ with parameter
$\Delta^q$, the external product gives a natural map
\begin{equation}\label{found:external-product}
 \mu_{K,q}:\APL(K)\otimes\Omega_q
       \longrightarrow\APL(K\times\Delta^q),\qquad
 a\otimes\eta\longmapsto\operatorname{pr}_K^*a\,
                              \operatorname{pr}_{\Delta}^*\eta.
\end{equation}
To test this map, evaluate at a vertex of $\Delta^q$.
Evaluation on the source is a quasi\hyp{}isomorphism because
$\Omega_q$ contracts to $\Q$. Restriction on the target is a
quasi\hyp{}isomorphism because $K\times\Delta^q\simeq K$. These two maps
to $\APL(K)$ commute with $\mu_{K,q}$, so the de~Rham comparison
and two-out-of-three give the quasi\hyp{}isomorphism $\mu_{K,q}$.

We use $B\otimes\Omega_q$ for algebraic mapping spaces and
$\APL(K\times\Delta^q)$ for geometric families. Since
\eqref{found:external-product} compares the two by a
quasi\hyp{}isomorphism, conditions on specific representatives
must be checked in the algebra where they were chosen.

An edge describes a homotopy.\index{homotopy coherence} A two-simplex describes compatibility
between edge homotopies, and higher simplices describe the next
compatibilities. The parameter dimension $q$\index{level@level!and parameter dimension} is independent of the
level $n$ of a coordinated cofibration presentation. A bound on the latter counts
weighted stages. The comparisons among their data may still use
higher homotopies.

\begin{remark}[Extension and obstructions]
\label{found:boundary}
Restriction $\Omega_q\to\APL(\partial\Delta^q)$ is surjective
\cite[Lemma~2.7, p.~11]{BousfieldGugenheim1976}.
For $q>0$, the kernel computes the relative cohomology of
$(\Delta^q,\partial\Delta^q)$. A closed boundary form admits
a closed filling exactly when its relative connecting class
vanishes. The later filling arguments specify the trivial
fibrations or coefficient comparisons that supply such fillings.
\end{remark}

For a cofibrant cdga $M$ and a target $B$, the simplicial mapping
space\index{mapping space@mapping space!of cdgas} used here is
\begin{equation}\label{found:mapping-space}
 \Map(M,B)_q=\Hom_{\mathrm{cdga}}(M,B\otimes\Omega_q).
\end{equation}
Faces and degeneracies come from those of $\Omega_\bullet$. Its
vertices are algebra maps, and its edges are polynomial homotopies.
For cofibrant $M$ it is a Kan complex; quasi\hyp{}isomorphisms of targets
induce weak equivalences of these mapping spaces
\label{rev:F03}\cite[\S5.1, p.~24, Corollary~5.5 and Proposition~5.7, p.~28]{BousfieldGugenheim1976}.
The corresponding invariance under weak equivalences between
cofibrant sources is given in
\cite[Proposition~6.6, pp.~32--33]{BousfieldGugenheim1976}.

The derived realization of $B$ applies
$q\mapsto\Hom(-,\Omega_q)$ to a cofibrant replacement of $B$.
For $B=\APL(X)$ we take a Sullivan model
\cite[\S8.1, p.~43, and \S\S8.7--8.8, pp.~45--46]{BousfieldGugenheim1976}.

\section{Homotopy gluing and the two hemispheres}
\label{found:homotopy-gluing}

Recall from Chapter~\ref{ch:03} the cylinder in a homotopy
pushout\index{homotopy pushout}. Dually, a homotopy pullback
\index{homotopy pullback} remembers a path between two images.
Cofibration or fibration replacements allow us to use ordinary
pushouts or pullbacks in the calculation.

The contravariance of cochains reverses the direction of gluing.
A homotopy pushout of spaces gives a homotopy pullback of their
polynomial cochain algebras. In the simplicial formulation this is
the derived form of the Sullivan adjunction used in
Section~\ref{sheaf:homotopy-descent}; the necessary
homotopy invariance is supplied by the model-category comparison in
\cite[\S8.1, p.~43, and \S\S8.7--8.8, pp.~45--46]{BousfieldGugenheim1976}.
Chapter~\ref{ch:sheaves} applies the same principle to entire cover
diagrams.

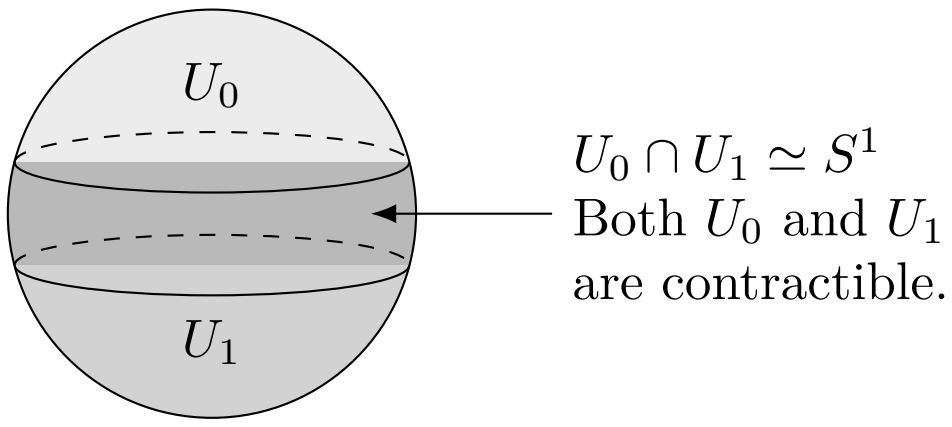
\begin{figure}[H]
\centering
\begin{tikzpicture}[scale=1.0,>=Latex,font=\small]
\begin{scope}
\clip (0,0) circle (1.35);
\fill[gray!15] (-1.5,-.34) rectangle (1.5,1.5);
\fill[gray!35] (-1.5,-1.5) rectangle (1.5,.34);
\fill[gray!55] (-1.5,-.34) rectangle (1.5,.34);
\end{scope}
\draw (0,0) circle (1.35);
\draw[dashed] (-1.305,.34) arc[start angle=180,end angle=0,x radius=1.305,y radius=.20];
\draw (-1.305,.34) arc[start angle=180,end angle=360,x radius=1.305,y radius=.20];
\draw[dashed] (-1.305,-.34) arc[start angle=180,end angle=0,x radius=1.305,y radius=.20];
\draw (-1.305,-.34) arc[start angle=180,end angle=360,x radius=1.305,y radius=.20];
\node at (0,.85) {$U_0$};
\node at (0,-.85) {$U_1$};
\draw[->] (2.25,0)--(1.05,0);
\node[anchor=west,align=left,text width=48mm] at (2.25,0) {$U_0\cap U_1\simeq S^1$\\Both $U_0$ and $U_1$\\are contractible.};
\end{tikzpicture}
\caption{Two contractible open sets covering $S^2$, with annular
overlap of homotopy type $S^1$.}
\label{fig:sphere-cover}
\end{figure}

\GPReserve*{8\baselineskip}
\begin{example}[A sphere assembled through a circle]
\label{found:example:sphere-pullback}
\index{sphere@sphere!homotopy pullback of forms}
The suspension description gives $S^2\simeq *\cup^h_{S^1}*$. Hence
\begin{equation}\label{found:sphere-pullback}
 \APL(S^2)\simeq\Q\mathbin{\times^h_{\APL(S^1)}}\Q,
\end{equation}
where both maps into $\APL(S^1)$ are unit maps. The ordinary
pullback would only be $\Q$. Its failure to recover the sphere is
exactly the missing path information.

Use $B=(\Lambda(a_1),0)$ as a model of the circle. A path object
for $B$ is $B\otimes\Lambda(t,dt)$ with the two endpoint evaluations.
The inclusion of constant paths is a quasi\hyp{}isomorphism and the
endpoint map to $B\times B$ is surjective. The homotopy pullback
is therefore represented by
\[
 \mathcal H=\{\omega\in B\otimes\Lambda(t,dt):
           \omega|_{t=0},\omega|_{t=1}\in\Q\}.
\]
The two endpoint scalars vary independently. As a graded vector space,
\begin{align*}
 \mathcal H^0&=\Q[t],\\
 \mathcal H^1&=\Q[t]\,dt\oplus a\,t(1-t)\Q[t],\\
 \mathcal H^2&=a\Q[t]\,dt,
 \qquad \mathcal H^j=0\quad(j>2).
\end{align*}
The differential is
$d f=f'(t)dt$ and $d(ah)=-a h'(t)dt$. Thus $H^0(\mathcal H)=\Q$.
For a degree-one cycle, $h'=0$ and the endpoint condition force
$h=0$. Every polynomial multiple of $dt$ is exact.
Hence $H^1(\mathcal H)=0$.

In degree two, the image consists of $a h'(t)dt$ with
$h(0)=h(1)=0$. Differentiation identifies these polynomials with
the kernel of the functional $g\mapsto\int_0^1g(t)dt$.
It follows that $H^2(\mathcal H)=\Q\cdot[a\,dt]$. The map
\[
 (\Lambda(x_2,y_3),dy=x^2)\longrightarrow \mathcal H,
 \qquad x\longmapsto a\,dt,\quad y\longmapsto0
\]
is therefore a quasi\hyp{}isomorphism. The calculation reconstructs the
minimal model of $S^2$ while passing through the circle algebra and
a path object with nonconstant degree-zero functions.
\end{example}

Figure~\ref{fig:sphere-cover} identifies the source of the class
$[a\,dt]$. Its factor $a$ comes from the circle in the overlap
and $dt$ from the path object. An abstract nerve with one edge
would forget the first factor.

\section{Why the surjective trick does not measure Hnil}
\label{found:surjective-trick}
\index{surjective trick@surjective trick}

Factoring a quasi\hyp{}isomorphism from a minimal\index{cofibrancy@cofibrancy!versus minimality}
algebra as a trivial cofibration followed by a trivial fibration can
give
\[
 M_X\ \qis\ \widetilde M\ \surqi\ A
\]
with $\widetilde M$ cofibrant but nonminimal. The surjective trick
adjoins contractible pairs to reach every element of $A$. See \cite[\S12(b), ``The surjective trick'', pp.~148--149]{FHT2001}
and \cite[Proposition~1.15 and the discussion following it]{Hess2007}.

An $n$-short $A$ gives $\nilh(X)\le n$. To reach the same
conclusion for $\Hnil$, we would like to intersect the acyclic
kernel in $\widetilde M$ with $M_X$. Watch what happens to the
preimage of $x^2$ in this operation.

\begin{example}[Acyclicity supplied by an added pair]
\label{found:example:surjective-trick}
Return to the square-zero algebra of the introduction. We keep
$z,b$ for the pair in the target and reserve $u,v$ for the pair
we shall add to the source. Let
\[
 M=(\Lambda(x_2,y_3),dy=x^2)
\]
and let $A=\Q\oplus\langle a_2,z_2,b_3\rangle$ have square-zero
augmentation ideal, with $dz=b$ and $da=db=0$. The map
\[
 q:M\to A,\qquad q(x)=a,\quad q(y)=b
\]
is a quasi\hyp{}isomorphism since it takes the basis $1,[x]$ to
$1,[a]$. Its image misses $z$. In fact, $\dim M^2=1<2=\dim A^2$
rules out every graded surjection from $M$. Dually, $dz=b$ makes
$b^\#$ a primitive with nonzero differential.

The kernel of $q$ is $\m^2$. Its degree-three part is zero,
so $[x^2]\ne0$ in $H^4(\ker q)$ even though $x^2=dy$ in $M$.

Now adjoin a contractible pair
\[
 \widetilde M=M\otimes\Lambda(u_2,v_3),
 \qquad du=v,\quad dv=0.
\]
Define $p:\widetilde M\to A$ by
\[
 p(x)=a,\quad p(y)=b,\quad p(u)=z,\quad p(v)=b.
\]
These images span $A$ together with the unit. The inclusion
$i:M\hookrightarrow\widetilde M$ is a quasi\hyp{}isomorphism
since the new factor has cohomology $\Q$. As $p\circ i=q$,
the map $p$ is also a quasi\hyp{}isomorphism. Its kernel is
therefore acyclic. We can see what happened to the earlier cycle,
since
\[
                    d(y-v)=x^2,
 \qquad p(y-v)=0.
\]
The intersection $\ker p\cap M=\ker q$ loses $y-v$ and recovers
the nonzero class $[x^2]$. This failure belongs to the chosen map.
The sphere itself has $\Hnil(S^2)=1$, witnessed by the surjection
\[
 M\twoheadrightarrow\Q[x]/(x^2),\qquad y\longmapsto0.
\]
\end{example}

\label{rev:T10}Can we recognize a strict quotient from its target?
Since the dual of an indecomposable is a primitive, the next
chapter asks which primitives survive in the homology of the
associated Lie algebra.
\chapterfinish
\chapter{Quillen Models and Primitive Faithfulness}\label{ch:09}\label{ch:coalgebras}

Suppose we are handed a short algebra and told that it has the right rational homotopy type. Can we decide whether it comes from a quotient of the minimal model? We dualize multiplication, construct the free Lie differential, and identify the map on indecomposables. A calculation for the two-sphere shows exactly how that map can fail.

\chaptergoal{Read strictness and length from a differential graded coalgebra.}{The primitive recognition theorem characterizes the image of a strict quotient by the survival of primitives in Lie homology. Minimizing the reduced coproduct length among such coalgebras recovers $\Hnil$ (Theorems~\ref{q:thm:recognition} and~\ref{q:thm:coalgebra}).}

\label{edit:N31}Both routes through this chapter start with the conventions of
Sections~\ref{found:coalgebras} and~\ref{found:lie}.
\begin{itemize}
\item For the comparison with simplicial sets, read the recognition
theorem (\ref{q:thm:recognition}), then the intrinsic characterization
(\ref{q:thm:coalgebra}). Section~\ref{q:app:obstruction} shows what
can go wrong in a proposed model.
\item For cell attachments, continue with reconstruction and weights
in Section~\ref{q:sec:lie}, then learn to represent an attaching class
by a primitive in Sections~\ref{q:sec:primitive-capture}
and~\ref{lie:terminal-section}. Sections~\ref{q:sec:fixed-models}
and~\ref{q:sec:minimal-target} ask what changes if we fix the model.
\end{itemize}
\label{edit:N34}One consequence of the second route is worth keeping in view.
By Corollary~\ref{q:cor:two-cones}, a strict inequality
$\nilh<\Hnil$ requires $\nilh\ge3$. We return to the first possible
level in Section~\ref{q:app:strict-gap}.

\section{Coalgebras, primitives, and length}
\label{found:coalgebras}
\index{coalgebra@coalgebra!reduced}

Our coalgebras are counital, coaugmented, coassociative, graded
cocommutative differential graded coalgebras of finite type. They
are $1$-reduced in the convention
\[
 C=\Q\,1\oplus\overline C,
 \qquad\overline C=C_{\ge2},
 \qquad d_C:C_j\to C_{j-1}.
\]
Quillen calls this condition $2$-reduced; see his definition of
$r$-reduced objects in
\cite[Part~I, \S1, p.~209]{Quillen1969}.
The differential is a coderivation. Define\index{primitive@primitive}
\[
 \dbar(c)=\Delta(c)-1\otimes c-c\otimes1
       \quad(c\in\overline C),
 \qquad
 \Prim(C)=\ker(\dbar:\overline C\to\overline C^{\otimes2}).
\]
Positivity implies conilpotence: a nonzero reduced tensor with $r$
factors has degree at least $2r$. Thus iterating the reduced coproduct
of a fixed-degree element eventually gives zero.

For a strictly $1$-connected finite-type cdga $(A,d_A)$, its graded
dual $C=A^\#$ has differential $d_C=-d_A^\#$ and coproduct dual to
multiplication. Explicitly,
\[
 \langle d_Cc,a\rangle=(-1)^{|c|+1}\langle c,d_Aa\rangle,
 \qquad
 \langle\Delta c,a\otimes b\rangle=\langle c,ab\rangle,
\]
where tensor evaluation uses the sign fixed in
Section~\ref{found:dual-conventions}. Conversely, a coalgebra of the
stated kind has a strictly $1$-connected dual algebra $C^\#$, also
with the Hom differential $-d_C^\#$. The canonical graded bidual
identification makes these constructions inverse. The signs ensure
that derivations dualize to coderivations and conversely
\cite[\S3(a), pp.~41--43, and \S23(a), p.~315]{FHT2001}.

Let $\dbar^{[r]}$ denote the iterated reduced coproduct\index{coradical filtration} with $r$
factors, with $\dbar^{[1]}=\id_{\overline C}$. Put
\begin{equation}\label{q:eq:coradical}
 F_nC=\Q\,1\oplus\ker\dbar^{[n+1]},
 \qquad\ell(C)=\inf\{n\ge0:F_nC=C\}.
\end{equation}
Set $F_{-1}C=0$.\index{length@length!coalgebra, $\ell(C)$} Thus $F_0C=\Q$ and
$F_1C=\Q\oplus\Prim(C)$. A uniform bound\index{coalgebra length}
$\ell(C)\le n$ is stronger than conilpotence, which gives a bound
separately for each element.

\begin{proposition}[Length and dual products]
\label{found:prop:length-duality}
\index{annihilator duality}
If $A=C^\#$, then
\begin{equation}\label{q:eq:length-duality}
 F_nC=\bigl((A^+)^{n+1}\bigr)^\perp,
 \qquad \ell(C)=\nil(A^+).
\end{equation}
Moreover $\Prim(C)\cong Q(A)^\#$ as complexes, using the canonical
graded bidual identification. In particular, the
primitives are cycles if and only if
$d_A(A^+)\subseteq(A^+)^2$.
\end{proposition}

\begin{proof}
For positive elements $a_1,\ldots,a_r$, the graded tensor pairing of
$\dbar^{[r]}c$ with $a_1\otimes\cdots\otimes a_r$ is
$\langle c,a_1\cdots a_r\rangle$. Vanishing against all such
tensors is exactly annihilation of $(A^+)^r$. Finite type makes
the pairing nondegenerate in each degree, proving both identities
in \eqref{q:eq:length-duality}. For $r=2$, the annihilator of
products is the dual of $A^+/(A^+)^2$, giving the primitive
identification and its differential statement.
\end{proof}

The coradical filtration is compatible with the reduced coproduct:
\begin{equation}\label{q:eq:coproduct-filtration}
 \dbar(F_rC\cap\overline C)\subseteq
 \sum_{\substack{i,j\ge1\\i+j\le r}}
 (F_iC\cap\overline C)\otimes(F_jC\cap\overline C).
\end{equation}
To verify this directly, split
$A^+=\bigoplus_{k\ge1}E_k$ degreewise so that
$(A^+)^i=\bigoplus_{k\ge i}E_k$. The right-hand side of
\eqref{q:eq:coproduct-filtration} is the annihilator of
$\bigoplus_{k+l\ge r+1}E_k\otimes E_l$. Products of those tensors
belong to $(A^+)^{r+1}$, so their pairing with $c\in F_rC$
vanishes. This proves the inclusion.

The differential preserves $F_rC$ because it preserves the dual
augmentation-ideal powers. If all primitives are cycles, it in fact
lowers the filtration:
\begin{equation}\label{q:eq:differential-lowers}
                  d_C(F_rC)\subseteq F_{r-1}C.
\end{equation}
On the dual side, the derivation rule takes
$d_A(A^+)\subseteq(A^+)^2$ to
$d_A((A^+)^r)\subseteq(A^+)^{r+1}$. Duality gives the stated
inclusion. This lowering property is what
will turn coalgebra length into weights on attaching data.

\section{Quillen models and rational attachments}
\label{found:lie}
\label{found:whitehead-convention}
\index{Quillen model}\index{Lie algebra@Lie algebra!differential graded}

Our Lie models are homologically graded in positive degrees, with
differential of degree $-1$. For homogeneous elements,
\[
 [u,v]=-(-1)^{|u||v|}[v,u],
 \qquad
 \partial[u,v]=[\partial u,v]+(-1)^{|u|}[u,\partial v].
\]
An odd-degree element can have a nonzero square bracket. This matters
for even-dimensional spheres, whose desuspended generators have odd
degree. The auxiliary convolution Lie algebra used for twisting
cochains in Section~\ref{q:sec:minimal-target} may have arbitrary degrees.

Write $\LL(W)$ for the free graded Lie algebra on $W$, and
$\LL^r(W)$ for its subspace of bracket length $r$, counting the
number of entries from $W$
\cite[\S21(c), pp.~289--290]{FHT2001}. Thus
$\LL^{\ge r}(W)=\bigoplus_{k\ge r}\LL^k(W)$.
The Quillen Lie cobar construction on $C$\index{cobar construction@cobar construction} is
\begin{equation}\label{q:eq:quillen-cobar}
 \Lc C=(\LL(s^{-1}\overline C),\plin+\pquad),
\end{equation}
where
\begin{align}
 \plin(s^{-1}c)&=-s^{-1}d_Cc,
 \label{q:eq:quillen-linear}\\
 \pquad(s^{-1}c)&=\frac12\sum(-1)^{|c'|}
                    [s^{-1}c',s^{-1}c''],
 \quad\dbar c=\sum c'\otimes c''.
 \label{q:eq:quillen-quadratic}
\end{align}
These are the cobar signs of F\'elix, Halperin, and Thomas
\cite[\S19, p.~271, and \S22(e), p.~307]{FHT2001}. The indices
$0$ and $1$ record the increase in Lie word length: the linear part
preserves it and the quadratic part increases it by one. The factor
$1/2$ converts the cocommutative tensor formula into a bracket
formula, including square brackets of odd-degree generators.
We verify the differential so that these signs can be used directly
in the later calculations.

\begin{proposition}[The cobar differential]\label{found:cobar-square}
The formulas \eqref{q:eq:quillen-linear}--\eqref{q:eq:quillen-quadratic}
extend to a Lie derivation of degree $-1$ with square zero.
\end{proposition}
\begin{proof}
Put $x_c=s^{-1}c$ and embed the free graded Lie algebra in its tensor
algebra, with $[u,v]=uv-(-1)^{|u||v|}vu$. This inclusion is injective
by the graded PBW theorem
\cite[Theorems~5.15--5.16, p.~243]{MilnorMoore1965}.
Graded cocommutativity turns the quadratic formula into
\[
 \plin(x_c)=-x_{d_Cc},\qquad
 \pquad(x_c)=\sum_{\dbar c=\sum a\otimes b}(-1)^{|a|}x_ax_b.
\]
Here the two derivations have been extended to the tensor algebra.
Clearly $\plin^2=0$. The coderivation identity gives
\[
 \begin{aligned}
 \plin\pquad(x_c)&=\sum\bigl((-1)^{|a|+1}x_{d_Ca}x_b+x_ax_{d_Cb}\bigr),\\
 \pquad\plin(x_c)&=\sum\bigl((-1)^{|a|}x_{d_Ca}x_b-x_ax_{d_Cb}\bigr),
 \end{aligned}
\]
so $\plin\pquad+\pquad\plin=0$. Finally coassociativity identifies
the two sums in
\[
 \begin{aligned}
 \pquad^2(x_c)&=
 \sum_{(\dbar\otimes1)\dbar c}(-1)^{|b|}x_ax_bx_e\\
 &\quad-\sum_{(1\otimes\dbar)\dbar c}(-1)^{|b|}x_ax_bx_e=0,
 \end{aligned}
\]
where each summand of the iterated coproduct is written
$a\otimes b\otimes e$. The derivation rules now give
$(\plin+\pquad)^2=0$ everywhere. Injectivity of the Lie inclusion proves the
claim. Expressing the same cancellation with brackets gives the
usual graded Jacobi calculation; cocommutativity is the step that
identifies its quadratic coefficients with the displayed tensor sum.
\end{proof}

Thus the linear term records the coalgebra differential and the
quadratic term its coproduct. We keep both terms in the free Lie
model to retain the filtration. Minimality in the definition of
$\Hnil$ concerns the Sullivan source.

Quillen's equivalence and the Sullivan--Quillen comparison identify
the rational homotopy types described by $C^\#$ and $\Lc C$
\cite[Theorem~I, p.~210, and Part~II, Theorem~5.3, p.~256]{Quillen1969}.
For further background on the comparison see Majewski's memoir
\cite{Majewski2000}.
Applying Quillen's topological Lie functor to the realization of
$\operatorname{MC}_\bullet(L)$ gives a natural zigzag of Lie
quasi\hyp{}isomorphisms to $L$
\cite[Theorem~8.1 and its proof]{BerglundExp}.
Thus, when $C^\#\simeq M_X$, the homology of $L=\Lc C$ computes
the rational homotopy of $X$ with a degree shift.

We fix the sign of the bracket before applying the degree shift.
Let $\delta_*$ denote the connecting isomorphism of the path
fibration, written $\partial_*$ by F\'elix, Halperin, and Thomas.
For $\alpha\in\pi_i(\Omega X)\otimes\Q$ and
$\beta\in\pi_j(\Omega X)\otimes\Q$ their convention is
\[
 \delta_*^{-1}[\alpha,\beta]
   =(-1)^{i+1}[\delta_*^{-1}\alpha,\delta_*^{-1}\beta]_W
\]
\cite[\S21(d), p.~293, and \S24(b), p.~325]{FHT2001}.
Here $i$ is the loop degree, so the first Whitehead input has
degree $i+1$. The graded Lie isomorphism
$\sigma_L:H(L)\to\pi_*(\Omega X)\otimes\Q$ of
\cite[\S24(b), (24.2), p.~325]{FHT2001} gives the signed comparison
\[
 \tau_L:sH(L)\xrightarrow{\cong}\pi_*(X)\otimes\Q,\qquad
 \tau_L(sa)=(-1)^{|a|+1}\delta_*^{-1}(\sigma_La).
\]
In particular $H_j(L)\cong\pi_{j+1}(X)\otimes\Q$. The formulas
following (24.2) give
\begin{equation}\label{found:eq:whitehead-sign}
 \tau_L\bigl(s[a,b]\bigr)
       =(-1)^{|a|}[\tau_L(sa),\tau_L(sb)]_W.
\end{equation}
To check the sign, put $\alpha=\sigma_La$ and $\beta=\sigma_Lb$.
The coefficient of $[\delta_*^{-1}\alpha,\delta_*^{-1}\beta]_W$
on the left is $(-1)^{i+j+1}(-1)^{i+1}=(-1)^j$.
On the right it is $(-1)^i(-1)^{i+1}(-1)^{j+1}=(-1)^j$.

To translate to a bracket rule with exponent $i$, set
$J=-\delta_*$. Then
\[
 J^{-1}[\alpha,\beta]=(-1)^i[J^{-1}\alpha,J^{-1}\beta]_W,
 \qquad \tau_L(sa)=(-1)^i J^{-1}(\sigma_La).
\]
Both signs change together, leaving
\eqref{found:eq:whitehead-sign} intact. Chapter~\ref{ch:equivalence}
specifies the orientations for its relative brackets.
\index{Whitehead product@Whitehead product}

\begin{definition}[Chevalley--Eilenberg coalgebra]\label{found:ce-coalgebra}
\index{Chevalley--Eilenberg coalgebra}\index{symmetric coalgebra}
For a positive differential graded Lie algebra $L$, let
\[
 \Cc_*(L)=(\Lambda(sL),d_0+d_1),\qquad
 \Lambda(sL)=\bigoplus_{r\ge0}\Lambda^r(sL).
\]
The coproduct is the one fixed in
Section~\ref{found:lambda-convention}. A coderivation is determined
by its projection to the cogenerators $sL$
\cite[\S22(a), Lemma~22.2, p.~301]{FHT2001}. With the cobar signs
used here, these
projections are
\[
 d_0(sx)=-s\partial x,\qquad
 d_1(sx\,sy)=(-1)^{|x|+1}s[x,y],
\]
and vanish on the other word lengths. The coderivations $d_0$ and
$d_1$ preserve length and lower it by one, respectively. The
compatibility of $\partial$ with the bracket and the graded Jacobi
identity give $(d_0+d_1)^2=0$
\cite[\S22(b), definition and verification, pp.~301--302]{FHT2001}.
\end{definition}

The sign of $d_1$ is chosen so that the counit
$\Lc\Cc_*(L)\to L$ sends $s^{-1}(sx)$ to $x$ and sends the other
cobar generators to zero. This makes the displayed formulas compatible
with \eqref{q:eq:quillen-quadratic}
\cite[Theorem~22.9 and its proof, pp.~307--308]{FHT2001}.
For $L$ of finite type, the associated cochain algebra is
\[
 \Cc^*(L)=\bigl(\Cc_*(L)\bigr)^\#
          \cong\Lambda\bigl((sL)^\#\bigr),
\]
with the differential induced by graded duality. Thus $\Cc_*$ is
covariant and coalgebra-valued, whereas $\Cc^*$ is contravariant and
algebra-valued.

The functor $\Cc_*$ preserves quasi\hyp{}isomorphisms of positive Lie
algebras. To see this, filter $\Lambda(sL)$ by word length. The
bracket part lowers length, so its associated graded differential is
induced by $\partial$. For a quasi\hyp{}isomorphism $g$, the map on its
$r$th piece is $\Lambda^r(sg)$, again a quasi\hyp{}isomorphism: tensor powers
preserve quasi\hyp{}isomorphisms over $\Q$, and taking invariants or
coinvariants of a finite symmetric group is exact over $\Q$.
The filtration is bounded in each total degree because $sL$ starts
in degree two. The filtered comparison therefore proves the assertion.

A coalgebra map $f:C\to C'$ is a quasi\hyp{}isomorphism if and only if
$\Lc f$ is a quasi\hyp{}isomorphism
\cite[Appendix~B, Theorem~7.5, pp.~293--294]{Quillen1969}.
For the reverse implication,\label{found:unit-counit} apply $\Cc_*$ to $\Lc f$ and use the
natural unit maps $C\to\Cc_*(\Lc C)$ and $C'\to\Cc_*(\Lc C')$.
Quillen's same theorem explicitly states that these units are
quasi\hyp{}isomorphisms in the reduced categories used here
\cite[Appendix~B, Theorem~7.5, conclusion on p.~294]{Quillen1969}.
Naturality and two-out-of-three then show that $f$ is a
quasi\hyp{}isomorphism. The comparison between
commutative and Lie models is also described in
\cite[Chapter~I, introduction, p.~23]{Tanre1983}.

The Milnor--Moore theorem\index{Milnor--Moore theorem} identifies
a graded Lie algebra with the
primitives of its universal enveloping algebra
\cite[Theorem~5.18, p.~244]{MilnorMoore1965}.

Its topological form gives the isomorphism
\[
 U\bigl(\pi_*(\Omega X)\otimes\Q\bigr)
       \cong H_*(\Omega X;\Q)
\]
as graded Hopf algebras
\cite[Appendix, unnumbered theorem, p.~263]{MilnorMoore1965}.
Our test compares the primitives in the chosen coalgebra $C$
with this Lie algebra. Its content lies in the map
$s^{-1}\Prim(C)\to H(\Lc C)$ when the primitives are cycles.

For $k\ge2$, a cycle\index{cell attachment@cell attachment!Lie model} $\beta\in L_{k-1}$ representing
$\alpha=\tau_L(s[\beta])\in\pi_k(X)\otimes\Q$ in a free Lie
model $L$ gives the extension
\begin{equation}\label{q:eq:cell-model}
              L*\LL(w_k),\qquad\partial w=\beta
\end{equation}
which models $X\cup_\alpha e^{k+1}$
\cite[Theorem~24.7, p.~329]{FHT2001}.
Here $*$ is the coproduct of Lie algebras. The rule is a pushout
calculation: map the free sphere model $\LL(a_{k-1})$ to $L$ by
$a\mapsto\beta$, and attach the free contractible disk model
$\LL(a_{k-1},w_k)$ with $\partial w=a$. The free-cofibration
criterion makes this an appropriate homotopy pushout
\cite[Part~II, Proposition~5.5, p.~256, and Corollary~6.2, p.~260]{Quillen1969}.
This explicit rule will translate the linear--quadratic operation expressions into
geometric attachments.

\begin{remark}[The associative cobar comparison]
\label{found:milgram}\index{cobar construction@cobar construction!associative}
For a coaugmented coassociative chain coalgebra $D$, write
$\Omega_{\mathrm{ass}}D$ for its tensor cobar construction. Its
differential has the linear part induced by $d_D$ and the quadratic
part induced by the reduced coproduct. For two such coalgebras,
the natural comparison map
\[
 \kappa_{\mathrm{Mil}}:\Omega_{\mathrm{ass}}(D\otimes E)
       \longrightarrow\Omega_{\mathrm{ass}}D\otimes\Omega_{\mathrm{ass}}E
\]
is a chain homotopy equivalence for arbitrary coaugmented $D,E$.
Hess, Parent, and Scott construct a natural section and
homotopy giving a strong deformation retract of chain complexes
\cite[Theorem~A.1, p.~225; construction and proof, pp.~226--229]{HessParentScott2007}.
This associative construction supplies the chain comparisons used
for suspensions in Chapter~\ref{ch:opens}. For $\Hnil$ the Lie cobar
model must arise from a cocommutative coalgebra with bounded
coproduct length and faithful primitives.
\end{remark}

\section{The primitive comparison}
\label{q:sec:primitive-comparison}
\index{coalgebra@coalgebra!primitive comparison}

The Quillen formulas
\eqref{q:eq:quillen-linear}--\nobreak\eqref{q:eq:quillen-quadratic}
turn a closed primitive into a Lie cycle. Which of these cycles
survive in homology?

\begin{definition}[Coalgebra and Lie models]\label{q:def:models}
\index{coalgebra model}\index{Lie model}
A \emph{coalgebra model of $X$} is a $1$-reduced coalgebra $C$ of
finite type with $C^\#\simeq M_X$. A \emph{Lie model of $X$} is a
positive differential graded Lie algebra quasi\hyp{}isomorphic to $\Lc C$
for such a $C$. The Sullivan--Quillen comparison of
Section~\ref{found:lie} identifies this with Quillen's Lie model of $X$.
\end{definition}
The constructions fit the diagram
\[
 \begin{tikzcd}[column sep=large]
 A \arrow[r,leftrightarrow,"(-)^\#"] & C
 \arrow[r,shift left=.65ex,"\Lc"] & L
 \arrow[l,shift left=.65ex,"\Cc_*"]
 \end{tikzcd}
\]
where the first arrow is degreewise contravariant duality and
$\Lc\dashv\Cc_*$ is the coalgebra--Lie adjunction.

\begin{definition}[Primitive comparison and faithfulness]
\label{q:def:primitive-faithful}
\index{primitive faithfulness@primitive faithfulness}
\index{primitive faithful@primitive-faithful|see{primitive faithfulness}}
If $d_C\Prim(C)=0$, inclusion defines the \emph{primitive comparison}
\[
 \alpha_C:s^{-1}\Prim(C)\longrightarrow H(\Lc C),
 \qquad s^{-1}p\longmapsto[s^{-1}p].
\]
Under this closedness hypothesis put $E_C=\im\alpha_C$\index{primitive image@primitive image} and let
$\operatorname{Lie}(E_C)$ be its generated graded Lie subalgebra.
The coalgebra is \emph{primitive-faithful} when all its primitives
are cycles and $\alpha_C$ is injective.
\end{definition}

\begin{definition}[Primitive defect]\label{q:def:primitive-defect}
\index{primitive defect@primitive defect}
For $C$ in the stated category, set
\begin{equation}\label{q:eq:primitive-defect}
 \begin{gathered}
 N_r(C)=\left\{p\in\Prim_r(C):
 \begin{array}{l}
 d_Cp=0,\\
 s^{-1}p\in\im\bigl(\partial:(\Lc C)_r\to(\Lc C)_{r-1}\bigr)
 \end{array}\right\},\\
 N(C)=\bigoplus_{r\ge2}N_r(C).
 \end{gathered}
\end{equation}
We call $N(C)$ the \emph{primitive defect of $C$}. Unlike $E_C$,
it is defined even when some primitives have nonzero differential.
\end{definition}

Faithfulness means that the primitive directions of this coalgebra
survive independently. Both $E_C$ and its Lie closure can be proper
subspaces of $H(\Lc C)$. This matters when we require an attaching
class to belong to $\operatorname{Lie}(E_C)$.

Two failures are possible.\index{Lie homology@Lie homology!primitive classes}
A primitive may have nonzero differential. A primitive cycle may
become a boundary through a Lie word involving nonprimitive generators.
The recognition theorem tests both using the full cobar differential.

\section{Recognizing strict quotients by primitive elements}
\label{q:sec:recognition}

The proof separates two elementary issues. Minimality makes the
primitive comparison an isomorphism for the dual of the source.
Surjectivity onto a strictly $1$-connected target is detected on indecomposables.
The naturality square then joins those facts and isolates precisely
the obstruction carried by the chosen coalgebra. The primitive--homotopy
comparison is classical \cite[Proposition~23.3, p.~318, and proof of
Theorem~24.7, pp.~329--330]{FHT2001}. We prove the
form needed here, including its canonical map.

\subsection{Primitives in the dual of a minimal algebra}\index{primitive homotopy comparison@primitive--homotopy comparison}\index{weight filtration}
\begin{lemma}\label{q:lem:minimal-primitives}
Let $M=(\Lambda V,d)$ be a simply connected minimal Sullivan algebra
of finite type.
The primitives of $M^\#$ are cycles, and the canonical map
\begin{equation}\label{q:eq:minimal-primitive-isomorphism}
 \alpha_{M^\#}:s^{-1}\Prim(M^\#)=s^{-1}V^\#
      \longrightarrow H(\Lc(M^\#)),
 \qquad s^{-1}v^\#\longmapsto[s^{-1}v^\#],
\end{equation}
is an isomorphism of graded vector spaces.
\end{lemma}
\begin{proof}
\emph{Step 1. The weight filtration.}
Minimality gives $d_{M^\#}\Prim(M^\#)=0$. Assign weight $r$ to a cobar
generator dual to a monomial of word length $r$ in $\Lambda V$, and add weights
in Lie words. Let $F_p$ be the span of words of weight at most $p$.
Then $F_0=0$, $F_1=s^{-1}V^\#$, the quadratic differential preserves
weight, and the linear differential lowers it. Consequently
$\operatorname{gr}_F\Lc(M^\#)=\Lc((\Lambda V,0)^\#)$.

\emph{Step 2. Homology of the associated graded complex.}
By the duality convention of Section~\ref{found:coalgebras},
$(\Lambda V,0)^\#\cong(\Lambda(V^\#),0)$ is the
Chevalley--Eilenberg coalgebra\index{Chevalley--Eilenberg coalgebra}
of the abelian Lie algebra $\mathfrak g=s^{-1}V^\#$.
Quillen's counit is a
quasi\hyp{}isomorphism
\cite[Appendix~B, Theorem~7.5, pp.~293--294]{Quillen1969}.
With $\mathfrak g$ placed in weight one, the counit preserves weight
and maps $F_1=s^{-1}V^\#$ bijectively to $\mathfrak g$. Since the
associated graded complex is a direct sum by weight, each quotient
$F_r/F_{r-1}$ for $r\ge2$ is acyclic.

\emph{Step 3. The canonical map.}\label{r3:convergence}
The long exact homology sequence of each successive quotient now
shows that $F_{r-1}\hookrightarrow F_r$ is a quasi\hyp{}isomorphism for
$r\ge2$. Every Lie polynomial has finite weight, so the union of
the $F_r$ is $\Lc(M^\#)$. Homology commutes with this filtered union.
Thus the inclusion of $F_1$, whose differential is zero, induces
precisely the isomorphism \eqref{q:eq:minimal-primitive-isomorphism}.
\end{proof}

Primitive inclusion therefore gives a natural comparison.

\begin{lemma}\label{q:lem:surjectivity}\index{indecomposables@indecomposables!surjectivity criterion}
Let $f:(\Lambda V,d)\to A$ be a morphism of strictly $1$-connected augmented
cdgas. Then $f$ is surjective if
and only if $Q(f):V\to Q(A)$ is surjective.
\end{lemma}
\begin{proof}
If $f$ is onto, passage to indecomposables is onto. Conversely,
assume that $Q(f)$ is onto and argue by cohomological degree. The unit
is already in the image. For a homogeneous $a\in A^k$, choose
$v\in V^k$ whose image has the same indecomposable class. Then
$a-f(v)$ is a sum of products of positive-degree elements of $A$.
Every factor has degree strictly less than $k$, so the induction
hypothesis lifts all factors to $\Lambda V$. Multiplying their lifts
and adding them to $v$ gives a preimage of $a$. The induction starts
because $A^0=\Q$ and $A^+$ is positively graded.
\end{proof}

\begin{samepage}
\subsection{The recognition theorem}
\begin{theorem}[Primitive recognition]\label{q:thm:recognition}\index{recognition theorem@recognition theorem!primitive criterion}
Let $C=\Q1\oplus C_{\ge2}$ be a finite-type counital, coaugmented,
coassociative, cocommutative differential graded coalgebra over $\Q$,
and set $A=C^\#$. A minimal Sullivan model means a
quasi\hyp{}isomorphism $f:M_A=(\Lambda V,d)\to A$ with $V=V^{\ge2}$
and decomposable differential. The following are equivalent:
\begin{enumerate}[label=\textup{(\roman*)}]
 \item $C$ is primitive-faithful;
 \item some minimal Sullivan quasi\hyp{}isomorphism $M_A\qis A$ is surjective;
 \item every minimal Sullivan quasi\hyp{}isomorphism $M_A\qis A$ is surjective;
 \item $A$ receives a surjection from a simply connected minimal
 Sullivan algebra of finite type.
\end{enumerate}
\end{theorem}
\end{samepage}
\begin{proof}
A surjection from a minimal Sullivan algebra forces $d_{Q(A)}=0$:
the differential of every generator has decomposable image. Thus each
of \textup{(ii)}, \textup{(iii)}, and \textup{(iv)} implies
$d_C\Prim(C)=0$, as does \textup{(i)} by definition.
Assume this condition and choose a minimal Sullivan quasi\hyp{}isomorphism
$f:M_A=(\Lambda V,d)\to A$. Identify $C$ with $A^\#$ by the
canonical graded bidual map of Section~\ref{found:dual-conventions}.
Naturality gives the commutative square
\begin{equation}\label{q:eq:recognition-square}
 \begin{tikzcd}[column sep=large,row sep=large]
 s^{-1}\Prim(C) \arrow[r,"s^{-1}Q(f)^\#"] \arrow[d,"\alpha_C"']
 &s^{-1}V^\# \arrow[d,"\alpha_{M_A^\#}"]\\
 H(\Lc C) \arrow[r,"H(\Lc(f^\#))"'] &H(\Lc(M_A^\#))
 \end{tikzcd}
\end{equation}
The bottom arrow is an isomorphism by Quillen comparison and the
right arrow by Lemma~\ref{q:lem:minimal-primitives}. Hence $\alpha_C$
is injective exactly when $Q(f)$ is surjective, equivalently when $f$
is surjective by Lemma~\ref{q:lem:surjectivity}. This proves the
equivalence of the first three conditions. For an arbitrary surjection
$g:M'\twoheadrightarrow A$ as in~\textup{(iv)}, use the same square.
In this case the diagram reads
\[
\begin{tikzcd}[column sep=large]
s^{-1}\Prim(A^\#)\arrow[r,hook]\arrow[d,"\alpha"'] &
s^{-1}\Prim((M')^\#)\arrow[d,"\cong"]\\
H(\Lc A^\#)\arrow[r]&H(\Lc (M')^\#)
\end{tikzcd}
\]
The composite across the top and down the right is injective.
Commutativity forces the left arrow to be injective, whatever the
bottom map. Thus even a surjection $g$ that fails to induce an
isomorphism on cohomology suffices for~\textup{(i)}. The remaining
implication is immediate.
\end{proof}

\begin{corollary}\label{q:cor:subcoalgebra-faithful}
Every coaugmented differential graded subcoalgebra of the dual of a
simply connected minimal Sullivan algebra of finite type is primitive-faithful.
\end{corollary}
\begin{proof}
If $C\subseteq M^\#$, duality gives a surjection $M\twoheadrightarrow C^\#$.
Apply condition~\textup{(iv)} of Theorem~\ref{q:thm:recognition}.
\end{proof}

\subsection{A single obstruction space}\index{primitive defect@primitive defect!vanishing criterion}
\begin{proposition}\label{q:prop:defect}
One has $d_C\Prim(C)\subseteq N(C)$. Consequently, $C$ is
primitive-faithful if and only if $N(C)=0$.
\end{proposition}
\begin{proof}
If $u$ is primitive, then $d_Cu$ is a primitive cycle, and
$\partial(s^{-1}u)=-s^{-1}d_Cu$. Thus every nonzero primitive
differential produces an element of $N(C)$. If $N(C)=0$, all
primitives are cycles, and \eqref{q:eq:primitive-defect} says that
$\alpha_C$ has zero kernel. The converse is immediate.
\end{proof}

\begin{example}[A differential detected by the primitive defect]
\label{q:ex:nonclosed-primitive}
Consider the coalgebra
\[
 C=\Q1\oplus\Q p_2\oplus\Q u_3,\qquad d_Cu=p.
\]
Both reduced generators are primitive. Its reduced chain complex is acyclic, and
$\ell(C)=1$. Its cobar construction is
\[
 \Lc C=\LL(a_1,b_2),\qquad \partial b=-a,
 \qquad a=s^{-1}p,\quad b=s^{-1}u.
\]
Hence $N_2(C)=\Q p$. The defect detects the nonclosed primitive $u$
through its differential $p$, even though $C$ models a point.
\label{edit:N32}Compare the next two tests. In
Example~\ref{q:ex:ordinary-boundary} an ordinary boundary survives
in Lie homology. In Section~\ref{q:ex:primitive-defect} a closed
primitive becomes a Lie boundary. We shall see that last obstruction
again in \eqref{q:eq:gap-lie-boundary}.
\end{example}

\begin{example}[An ordinary boundary with a nonzero Lie class]
\label{q:ex:ordinary-boundary}
Let
\[
 A_0=\Lambda(x_2,y_3)/(x^3,xy),\qquad dy=x^2.
\]
Using the graded dual of Section~\ref{found:dual-conventions}, its
cobar construction is $\LL(a_1,b_2,h_3)$, where
$a=s^{-1}x^\#$, $b=s^{-1}y^\#$, $h=s^{-1}(x^2)^\#$, and
\[
 \partial h=b+\tfrac12[a,a],\qquad\partial a=\partial b=0.
\]
Although $y^\#=-d_C(x^2)^\#$ is an ordinary coalgebra boundary,\index{coalgebra homology@coalgebra homology!comparison with Lie homology}
its Lie class is \mbox{$[b]=-\tfrac12[a,a]\ne0$}. Replacing $b$ by
$b+\tfrac12[a,a]$ splits off a free contractible pair and leaves
$\LL(a_1)$. The two primitives $x^\#$ and $y^\#$ are therefore
faithful. The nonzero square bracket of the odd letter $a$ explains
why passing to ordinary coalgebra homology would discard a required
primitive direction.
\end{example}

\section{Coalgebra characterizations and finite witnesses}
\label{q:sec:coalgebra}

A strict quotient can be viewed either inside the dual of one fixed
minimal model or intrinsically among all coalgebra models of the same
type. In the fixed dual we check an inclusion. In a newly constructed
model we check primitive faithfulness. We then ask how much of the
coalgebra must be computed to verify these conditions.

\subsection{The characterization in the dual of the minimal model}\index{fixed-dual characterization}
\begin{lemma}\label{q:lem:annihilators}\index{annihilator duality}
Let $M$ be a strictly $1$-connected cdga of finite type. The assignments
$J\mapsto J^\perp$ and $K\mapsto K^\perp$ give inverse
correspondences between differential ideals $J\subseteq M^+$
and coaugmented differential graded subcoalgebras $K\subseteq M^\#$.
The correspondence satisfies
\begin{align*}
 H(J)=0&\quad\Longleftrightarrow\quad K\hookrightarrow M^\#
                       \text{ is a quasi\hyp{}isomorphism},\\
 (M^+)^{n+1}\subseteq J&\quad\Longleftrightarrow\quad K\subseteq F_n(M^\#).
\end{align*}
\end{lemma}
\begin{proof}
Dualizing $M\twoheadrightarrow M/J$ identifies $(M/J)^\#$ with
$J^\perp$. Ideal and differential stability dualize to subcoalgebra
and subcomplex stability. Degreewise biduality gives the inverse
assignment, exact duality gives the first equivalence, and
\eqref{q:eq:length-duality} gives the second.
\end{proof}

\begin{corollary}[Fixed-dual characterization]\label{q:thm:fixed-dual}
Let $M=M_X$ and $n\ge0$. Then $\Hnil(X)\le n$ if and only if
there exists a coaugmented differential graded subcoalgebra
$K\subseteq F_n(M^\#)$ whose inclusion into $M^\#$ is a
quasi\hyp{}isomorphism.
\end{corollary}
\begin{proof}
Apply Lemma~\ref{q:lem:annihilators} to
\eqref{q:eq:hnil-definition}.
\end{proof}

The same duality yields the Toomer comparison
\begin{equation}\label{q:eq:toomer-dual}
 e_0(X)\le n\quad\Longleftrightarrow\quad
 H(F_n(M_X^\#))\longrightarrow H(M_X^\#)\text{ is surjective};
\end{equation}
the latter map is dual to $H(M_X\to M_X/\m^{n+1})$.

\subsection{The intrinsic characterization}
\begin{theorem}[Coalgebra characterization]\label{q:thm:coalgebra}
For a simply connected rational space $X$ of finite type,
\begin{equation}\label{q:eq:intrinsic-infimum}
 \Hnil(X)=\inf_{\substack{C^\#\simeq M_X\\C\text{ primitive-faithful}}}\ell(C).
\end{equation}
Equivalently, one may require $\Lc C\simeq L_X$ for a Lie model
$L_X$ of $X$ in the same infimum. If $H^*(X;\Q)$ is
finite-dimensional and $\Hnil(X)\le n<\infty$, this bound can be
realized by a finite-dimensional primitive-faithful coalgebra
of length at most $n$.
\end{theorem}
\begin{proof}
A strict $n$-short quotient of $M_X$ dualizes to a coalgebra of
length at most $n$, primitive-faithful by
Corollary~\ref{q:cor:subcoalgebra-faithful}. Conversely, first choose
a minimal model $M_A\to C^\#$. The zigzag $C^\#\simeq M_X$
identifies $M_A$ with $M_X$ by uniqueness of minimal Sullivan models.
Composing with this isomorphism supplies a minimal quasi\hyp{}isomorphism
$M_X\to C^\#$, which is surjective by
Theorem~\ref{q:thm:recognition}; its target is $n$-short when
$\ell(C)\le n$. The Lie formulation follows from Quillen comparison.
This proves the equality, including infinity.
Proposition~\ref{q:prop:finite-witness} proves the finite-dimensional
refinement by truncating the quotient at the same length bound.
\end{proof}

\begin{example}[The coalgebra of $S^2\times S^2$]
\label{q:ex:sphere-product-coalgebra}
The minimal model
\[
 M=\bigl(\Lambda(x_2,y_2,r_3,s_3),\ dr=x^2,\ ds=y^2\bigr)
\]
surjects quasi\hyp{}isomorphically onto
$A=\Q[x,y]/(x^2,y^2)$ with zero differential, by sending $r,s$ to
zero. This is the tensor product of two copies of the quotient model of $S^2$
in Example~\ref{found:example:surjective-trick}.
Its dual $C$ has basis $1,p_2,q_2,u_4$, zero differential, and
\[
 \dbar p=\dbar q=0,\qquad
 \dbar u=p\otimes q+q\otimes p.
\]
Thus $\Prim(C)=\Q p\oplus\Q q$ and $\ell(C)=2$. With
$a=s^{-1}p$, $b=s^{-1}q$, and $w=s^{-1}u$, its cobar construction is
\[
 \Lc C=\bigl(\LL(a_1,b_1,w_3),\ \partial w=[a,b]\bigr).
\]
The Lie boundary space in degree one is zero, so $a,b$ survive
independently. This verifies primitive faithfulness directly and gives
$\Hnil(S^2\times S^2)\le2$. The nonzero product $[x][y]$ gives
the reverse inequality by \eqref{q:eq:comparisons}. The single
nonprimitive vector $u$ records the Whitehead attaching map of the
four-cell; it will become the second layer of the coordinated cofibration presentation.
\end{example}

\begin{remark}\label{q:rem:invariants}
Omitting primitive faithfulness from \eqref{q:eq:intrinsic-infimum}
gives $\nilh$. Cornea's reduction permits strictly
$1$-connected short models of finite type in that infimum
\cite[Proposition~3.6 and its proof, pp.~107--108]{Cornea1994Topology}.
These are exactly the duals of the coalgebras under consideration.
The two invariants use the same length function but
different classes of models. In the fixed dual, $e_0$ requires only
surjectivity on homology in \eqref{q:eq:toomer-dual}, whereas $\Hnil$
requires a quasi\hyp{}isomorphic subcoalgebra of the truncation.
The nilpotency class of $H(\Lc C)$ is a separate invariant.
The comparisons with $\catz$ are those of \eqref{q:eq:comparisons}.
\end{remark}

\subsection{Finite-dimensional witnesses}\index{cohomological truncation}
\begin{proposition}\label{q:prop:finite-witness}\index{finite witness}
Suppose $H^*(X;\Q)$ is finite-dimensional and $\Hnil(X)\le n$.
Then the bound in Theorem~\ref{q:thm:coalgebra} can be realized by
a finite-dimensional primitive-faithful coalgebra of length at most $n$.
\end{proposition}
\begin{proof}
Choose an $n$-short quotient $M_X\surqi A$ and an integer $h$ at
least as large as the highest degree in which $H^*(X;\Q)$ is nonzero.
Then $H^{>h}(A)=0$. Choose a complement
$A^h=Z^h(A)\oplus E^h$. The subspace $T=E^h\oplus A^{>h}$ is a
differential ideal: multiplication by positive elements lands above
$h$. It is acyclic, since $d$ is injective on $E^h$, its image supplies
all boundaries in degree $h+1$, and higher cohomology agrees with that
of $A$. The quotient $\widehat A=A/T$ remains $n$-short, since $A$
is $n$-short, and is a strict quotient of $M_X$.
It is finite-dimensional since $A$ has finite type and $\widehat A$
vanishes above degree $h$,
although its choice depends on $E^h$. Dualizing gives the required
primitive-faithful witness.
\end{proof}

\subsection{Finite verification}\index{finite verification@finite verification!scope}

The next criterion uses a finite range of the primitive obstruction
even when the chosen coalgebra has nonzero chain groups in arbitrarily
large degrees.

\begin{theorem}[Finite-window recognition]\label{q:thm:finite-window}\index{finite-window recognition}
Let $C$ be a coalgebra of finite type, let $h\ge2$, and suppose
$H_j(C)=0$ for $j>h$. If $N_r(C)=0$ for $2\le r\le h$, then
$C$ contains a finite-dimensional primitive-faithful differential graded
subcoalgebra $K$ such that $K\hookrightarrow C$ is a
quasi\hyp{}isomorphism and $\ell(K)\le\ell(C)$.
\end{theorem}
\begin{proof}
Choose $C_{h+1}=Z_{h+1}(C)\oplus U_{h+1}$ and set
$K=C_{\le h}\oplus U_{h+1}$. It is a subcoalgebra: a reduced
coproduct in degree $h+1$ has both factors of degree at most $h-1$.
It is a subcomplex, and $d_CU_{h+1}=d_CC_{h+1}$ supplies exactly
the boundaries in degree $h$. As $d_C$ is injective on $U_{h+1}$ and
$H_{>h}(C)=0$, inclusion is a quasi\hyp{}isomorphism.

For a primitive $p\in K_r$, $r\le h$, Proposition~\ref{q:prop:defect}
gives $d_Cp\in N_{r-1}(C)=0$; the lowest degree uses $C_1=0$.
A primitive in $U_{h+1}$ has differential in $N_h(C)=0$ and is therefore
zero. Thus all primitives of $K$ are closed and lie in degrees at most
$h$. A primitive boundary in $\Lc K$ is one in $\Lc C$, where the
assumed vanishing of $N_r(C)$ makes it zero. Hence $K$ is
primitive-faithful. Reduced iterated coproducts restrict from $C$,
giving $\ell(K)\le\ell(C)$; finite type and bounded degrees give
finite dimension.
\end{proof}

Example~\ref{q:ex:boundary-complement} explains why the boundary
complement in degree $h+1$ is necessary: simply discarding it can
create an unwanted homology class in degree $h$.

\begin{proposition}[A rank test in tensor coordinates]
\label{q:prop:rank-test}\index{rank test@rank test!primitive defect}
Let $C$ be finite-dimensional, with $C_j=0$ for $j>h$, and put
$W=s^{-1}\overline C$. For $2\le r\le h$, let
\[
 Z_r(\Prim(C))=\ker(\dbar:C_r\to(\overline C\otimes\overline C)_r)
           \cap\ker(d_C:C_r\to C_{r-1}).
\]
Use the tensor-word basis of $T(W)_{r-1}$. Let $\mathsf S_r$ have as columns
the images of a basis of $s^{-1}Z_r(\Prim(C))$. Let $\mathsf B_r$ have as columns
the differentials of a finite spanning set of bracketed Lie words
in $(\Lc C)_r$, expanded in those tensor coordinates. Then
\begin{equation}\label{q:eq:rank-test}
 N_r(C)=0
 \quad\Longleftrightarrow\quad
 \rk[\,\mathsf B_r\ \mathsf S_r\,]=\rk\mathsf B_r+\dim Z_r(\Prim(C)).
\end{equation}
The coalgebra is primitive-faithful if and only if these equalities
hold in every degree $2\le r\le h$.
\end{proposition}
\begin{proof}
The graded PBW inclusion $j:\LL(W)\hookrightarrow T(W)$ is
injective. Expand brackets by
$j[u,v]=j(u)j(v)-(-1)^{|u||v|}j(v)j(u)$ and extend the cobar
differential as a tensor derivation. The column span of $\mathsf B_r$ is
then exactly $j(\partial(\Lc C)_r)$. Jacobi and antisymmetry
can give redundant columns, which preserve the span. The columns of $\mathsf S_r$ are linearly
independent because they are images of a basis of $Z_r(\Prim(C))$.
The displayed rank equality is therefore equivalent to the two
column spaces having zero intersection, which is the definition of
$N_r(C)=0$. Proposition~\ref{q:prop:defect} proves the final assertion.
\end{proof}

Bracketed words span the Lie algebra. Tensor words provide the
independent coordinates. Positivity makes both lists finite in each
degree, and iterated reduced coproducts determine the length.

For $r\le h$, a Lie word of degree $r$ uses desuspended coalgebra
letters of original degree at most $r+1$. Thus $C_{\le h+1}$ suffices
for every rank test in Theorem~\ref{q:thm:finite-window}.

\label{edit:N33}A failed test rules out that presentation. To prove
optimality one must exclude \emph{every} faithful model of smaller
length. Chapter~\ref{ch:examples} illustrates the distinction.
Section~\ref{perspectives:finite} asks when one can decide the minimum
over all rational models from finite data.

\section{Testing strictness and optimality}
\label{q:app:obstruction}

\subsection{Strict quotients of different lengths}
\label{q:ex:nonoptimal-sphere-quotients}
\index{sphere@sphere!nonoptimal strict quotients}
\index{primitive faithfulness@primitive faithfulness!optimality}

\label{rev:T11}A single minimal model can have strict quotients of
arbitrarily different lengths whose dual coalgebras are
primitive-faithful.

In the fixed minimal model
\[
 M=(\Q[x_2]\otimes\Lambda(y_3),d),\qquad dy=x^2,
\]
of $S^2_{\Q}$, let $J_r=(x^ry,x^{r+2})$ for $r\ge0$.
The complex $J_r$ is the direct sum of the pairs
$x^{r+k}y\xrightarrow{d}x^{r+k+2}$, $k\ge0$, so it is acyclic.
\label{r3:Br}The quotient $B_r=M/J_r$ has basis
\[
 1,x,\ldots,x^{r+1},\qquad y,xy,\ldots,x^{r-1}y,
\]
with the second list empty for $r=0$. Hence
$\nil(B_r^+)=r+1$. By primitive recognition
(Theorem~\ref{q:thm:recognition}), each $B_r^\#$ is a
primitive-faithful coalgebra model, although $\Hnil(S^2_{\Q})=1$.
For $r\ge1$, even $Q(M)\to Q(B_r)$ and the corresponding map
$\alpha_{B_r^\#}$ are isomorphisms. The latter assertion follows from
the naturality square in \eqref{q:eq:recognition-square}.
We recover the four-dimensional algebra $B_1\cong A_0$ of
Example~\ref{q:ex:ordinary-boundary} at length two.
Only $B_0=\Q[x]/(x^2)$ realizes the minimum in this family.

\subsection{A closed primitive that becomes a Lie boundary}
\label{q:ex:primitive-defect}\index{primitive defect@primitive defect!explicit calculation}

Consider the finite algebra
\[
 A=\Lambda(x_2,y_3,z_4)/(x^3,z^2,xz,yz,x^2y),
 \qquad dy=x^2,\quad dz=xy.
\]
The defining ideal is stable under the derivation: the differentials
of $x^3,z^2,xz,yz,x^2y$ are, respectively,
$0,2xyz,x^2y,x^2z,x^4$, all in that ideal. The only potentially
nonzero square on the generators is $d^2z=x^3$, which is zero
in the quotient. Thus $A$ is a cdga, and $(A^+)^3=0$.
We calculate its primitive defect directly; the model also occurs in
\cite[arXiv v1, equation~(189), pp.~137--138]{Parent2026}.
Its basis is $1,x,y,x^2,z,xy$, with only $dy=x^2$ and $dz=xy$
nonzero. Thus $H(A)=\Q\langle1,[x]\rangle$, and
$(\Lambda(X_2,Y_3),dY=X^2)\to A$, $X\mapsto x$, $Y\mapsto y$,
is a quasi\hyp{}isomorphism. It misses the degree-four indecomposable $z$,
as every minimal model map must.

For $C=A^\#$ write
\[
 a=s^{-1}x^\#,\quad b=s^{-1}y^\#,\quad c=s^{-1}z^\#,
 \quad h=s^{-1}(x^2)^\#,\quad t=s^{-1}(xy)^\#.
\]
The first three letters are desuspensions of closed primitives. Our conventions give
\[
 \partial h=b+\tfrac12[a,a],\qquad
 \partial t=-c+[a,b],\qquad
 \partial a=\partial b=\partial c=0.
\]
Since $|a|=1$, the graded Jacobi identity gives $[a,[a,a]]=0$.
The Leibniz rule then gives
\[
 \partial[a,h]=-[a,b],\qquad \partial(t+[a,h])=-c.
\]
Consequently $z^\#\in N_4(C)$ is the primitive missed by minimal
surjectivity.

Compare this failure with Example~\ref{q:ex:ordinary-boundary}.\index{coalgebra homology@coalgebra homology!comparison with Lie homology}
The quotient $A_0=A/(z,xy)$ has a primitive-faithful dual even
though one of its primitives is an ordinary coalgebra boundary.
Here a nonzero primitive cycle becomes a Lie boundary. The two examples separate the comparison into
$H(\Lc C)$ from the map into $H(C)$.

\subsection{The boundary complement in a finite witness}
\begin{example}\label{q:ex:boundary-complement}\index{boundary complement}
To see the role of $U_{h+1}$ in Theorem~\ref{q:thm:finite-window},
take
\[
 C=\Q1\oplus\Q p_2\oplus\Q q_3\oplus\Q v_4,
 \qquad d_Cv=q,\qquad \dbar v=p\otimes p,
\]
with $p,q$ closed and primitive. Its dual receives a surjection from
$(\Lambda(x_2,y_3),dy=x^2)$, so Theorem~\ref{q:thm:recognition}
makes $C$ primitive-faithful. For $h=3$ one has $H_j(C)=0$ for $j>h$ and all primitive
obstructions vanish, but
\[
 H_3(C_{\le3})=\Q[q],\qquad H_3(C)=0.
\]
The complement $U_4=\Q v$ supplies the missing preimage
of $q$ and removes this extra homology class. The dual algebra is
$A_0=\Lambda(x_2,y_3)/(x^3,xy)$, with $dy=x^2$, computed in
Example~\ref{q:ex:ordinary-boundary}.
\end{example}

\subsection{What an added linear pair repairs}
\label{q:ex:surjective-trick}
\index{surjective trick@surjective trick!explicit factorization}
\index{acyclic ideal@acyclic ideal!subalgebra intersection}

The factorization in Example~\ref{found:example:surjective-trick}
provides a complementary failure. There the square-zero algebra
$A=\Q\oplus\langle a_2,z_2,b_3\rangle$, with $dz=b$, models the
rational sphere. Its extra pair obstructs a quotient of the minimal model.
Its dual coalgebra has only primitive reduced elements, and
\[
                 d_C(b^\#)=z^\#\ne0.
\]
Here a primitive fails to be closed. In
Section~\ref{q:ex:primitive-defect} all primitives are closed, but a
nonzero primitive cycle becomes a Lie boundary.

\label{rev:T12}Let $i:M\hookrightarrow\widetilde M$ be the inclusion
adjoining the contractible pair. Since $p\circ i=q$ and both $i$
and $q$ are quasi\hyp{}isomorphisms, so is $p$. The identity
$d(y-v)=x^2$ in $\ker p$ shows how the earlier obstruction disappears.
The target $A$ remains unchanged, as does the defect of its dual.
The quotient $\Q[x]/(x^2)$ gives the rational sphere a faithful
model of length one.

\section{Reconstruction and filtered free Lie models}
\label{q:sec:lie}

We now express the criterion through free Lie models.
Proposition~\ref{q:prop:reconstruction} recovers a coalgebra from a
presentation with linear and quadratic differential, and
Theorem~\ref{q:thm:lie} formulates the bound as a filtration of its
generating space. The subsequent sections place the same
condition in fixed models and in minimal structures.

\subsection{Reconstructing a coalgebra from a quadratic presentation}\index{reconstruction@reconstruction!coalgebra from Lie model}\index{Poincare--Birkhoff--Witt theorem@Poincar\'e--Birkhoff--Witt theorem}
Consider the free Lie algebra
\[
 L=(\LL(W),\partial),\qquad W=W_{\ge1},
 \qquad \partial(W)\subseteq W\oplus\LL^2(W),
\]
where $\LL^2(W)$ denotes the span of brackets of two elements of $W$. Write
$\partial=\plin+\pquad$ for the induced derivations,\index{linear--quadratic differential} and suppose
$\partial^2=0$. The generating space $W$ is part of the presentation.

\begin{proposition}\label{q:prop:reconstruction}
There is a unique coaugmented cocommutative differential graded
coalgebra $C_L=\Q\oplus sW$ whose Quillen Lie cobar construction, with
the chosen generators, is $L$. It is $1$-reduced and conilpotent.
If $W$ has finite type, so does $C_L$.
\end{proposition}
\begin{proof}
The graded PBW theorem embeds $j:\LL(W)\hookrightarrow T(W)$
\cite[Theorems~5.15--5.16, p.~243]{MilnorMoore1965}.
In a homogeneous basis, the independent tensor words $uv$ give unique
coefficients $j\pquad(w)=\sum_{u,v}a^w_{uv}uv$. Set
\begin{equation}\label{q:eq:reconstruction}
 d_{C_L}(sw)=-s\plin(w),\qquad
 \dbar(sw)=\sum_{u,v}(-1)^{|u|+1}a^w_{uv}\,su\otimes sv.
\end{equation}
Equivalently, the coproduct is the basis-independent map
\[
 \dbar\circ s=-(s\otimes s)\circ j\circ\pquad,
\]
where $(s\otimes s)(u\otimes v)=(-1)^{|u|}su\otimes sv$ uses the
Koszul tensor rule. Each bracket maps to the $-1$ eigenspace of the graded tensor flip.
Consequently its coefficients satisfy
$a^w_{uv}=-(-1)^{|u||v|}a^w_{vu}$, including the square case.
This relation gives graded
cocommutativity after suspension. Substitution in
\eqref{q:eq:quillen-quadratic} recovers
\mbox{$\tfrac12\sum a^w_{uv}[u,v]=\pquad(w)$}, including square brackets.
The tensor coefficients are uniquely determined by $\pquad$, and
$\plin$ uniquely determines the differential. These inverse formulas
therefore establish uniqueness of the coalgebra structure.

Extend $\plin,\pquad$ to derivations of $T(W)$, using the same
notation. Separating word lengths in $\partial^2=0$ gives
$\plin^2=\plin\pquad+\pquad\plin=\pquad^2=0$. For a tensor polynomial $P$, denote by $\operatorname{coeff}_{xy}(P)$
its coefficient on the tensor word $x\otimes y$. The first identity gives $d_{C_L}^2=0$;
for the coderivation identity the coefficient of $sx\otimes sy$ is
\[
 \begin{aligned}
 &\operatorname{coeff}_{sx\otimes sy}\bigl(\dbar d_{C_L}
 -(d_{C_L}\otimes\id+\id\otimes d_{C_L})\dbar\bigr)(sw)\\
 &\hspace{12mm}=(-1)^{|x|}\operatorname{coeff}_{xy}\bigl((\plin\pquad+\pquad\plin)(w)\bigr)=0.
 \end{aligned}
\]
The tensor differential here includes the sign $(-1)^{|x|+1}$
when it acts on the second suspended factor.

For coassociativity, the derivation rule gives
\[
 \operatorname{coeff}_{xyz}(\pquad^2(w))=\sum_u a^w_{uz}a^u_{xy}
                 +(-1)^{|x|}\sum_v a^w_{xv}a^v_{yz}.
\]
The coefficients of the two iterated coproducts are respectively
\[
 (-1)^{|y|+1}\sum_u a^w_{uz}a^u_{xy},\qquad
 (-1)^{|x|+|y|}\sum_v a^w_{xv}a^v_{yz}.
\]
The first sign follows from $|u|=|x|+|y|+1$ when $a^u_{xy}\ne0$.
The second is $(-1)^{|x|+1}(-1)^{|y|+1}$. Thus
\[
 \begin{aligned}
 &\operatorname{coeff}_{sx\otimes sy\otimes sz}
 \bigl((\dbar\otimes\id)\dbar-(\id\otimes\dbar)\dbar\bigr)(sw)\\
 &\hspace{12mm}=(-1)^{|y|+1}\operatorname{coeff}_{xyz}(\pquad^2(w))=0.
 \end{aligned}
\]
This proves coassociativity. Adjoining $\Q1$ supplies the counit and
coaugmentation. Positivity of $sW$ proves conilpotence, and finite type
passes directly from $W$ to $\overline C_L=sW$.
\end{proof}

\subsection{Primitive directions and coradical weights}\index{coradical weights}
For a presentation as above, set\index{quadratic kernel@quadratic kernel!joint kernel}
\[
 P_W=\ker(\pquad:W\to\LL^2(W)).
\]
By reconstruction, $P_W=s^{-1}\Prim(C_L)$. Thus
\begin{equation}\label{q:eq:lie-faithfulness}
 C_L\text{ is primitive-faithful}
 \quad\Longleftrightarrow\quad
 \plin(P_W)=0\quad\text{and}\quad P_W\cap\partial L=0.
\end{equation}
The second condition refers to the image of the full differential
on $L$.

\begin{theorem}[Lie characterization]\label{q:thm:lie}\index{filtered Lie model}
Let $X$ be a simply connected rational space of finite type, and let $n\ge1$.
Then $\Hnil(X)\le n$ if and only if $X$ has a Lie model
\[
 L=(\LL(W),\plin+\pquad),\qquad W=W_{\ge1},
\]
of finite type, together with a filtration by graded subspaces
\[
 0=W_0\subseteq W_1\subseteq\cdots\subseteq W_n=W
\]
such that
\begin{align}
 W_1&=\ker(\pquad|_W),\qquad \plin(W_1)=0,
      \label{q:eq:lie-first-stage}\\
 \plin(W_r)&\subseteq W_{r-1}
      \qquad(2\le r\le n),\label{q:eq:lie-linear-filtration}\\
 \pquad(W_r)&\subseteq
      \sum_{\substack{i,j\ge1\\i+j\le r}}[W_i,W_j]
      \qquad(2\le r\le n),\label{q:eq:lie-quadratic-filtration}\\
 W_1\cap\partial L&=0.\label{q:eq:lie-no-primitive-boundary}
\end{align}
If $H^*(X;\Q)$ is finite-dimensional, $W$ can be chosen
finite-dimensional. For $n=0$, the condition is that $X$ be
rationally contractible, with the zero Lie model.
\end{theorem}
\begin{proof}
Suppose $\Hnil(X)\le n$. Choose a primitive-faithful coalgebra $C$ of
length at most $n$ from Theorem~\ref{q:thm:coalgebra}. Take
$L=\Lc C$, $W=s^{-1}\overline C$, and
\[
 W_r=s^{-1}(F_rC\cap\overline C).
\]
The identity $F_1C=\Q\oplus\Prim(C)$ and closedness of primitives
give \eqref{q:eq:lie-first-stage}. Equations
\eqref{q:eq:differential-lowers} and
\eqref{q:eq:coproduct-filtration} give the two filtration conditions
for $2\le r\le n$. Primitive faithfulness gives
\eqref{q:eq:lie-no-primitive-boundary}.

Conversely, reconstruct $C_L$ by
Proposition~\ref{q:prop:reconstruction}. Its reduced coproduct satisfies
\[
 \dbar(sW_r)\subseteq
 \sum_{\substack{i,j\ge1\\i+j\le r}}sW_i\otimes sW_j,
 \qquad \dbar(sW_1)=0.
\]
Each additional application of the reduced coproduct splits a factor
of weight $i$ into factors of positive weights whose sum is at most
$i$. Induction consequently gives
\[
 \dbar^{[m]}(sW_r)\subseteq
 \sum_{\substack{i_1,\ldots,i_m\ge1\\i_1+\cdots+i_m\le r}}
 sW_{i_1}\otimes\cdots\otimes sW_{i_m}.
\]
For $m=n+1$ the sum is empty for every $r\le n$, proving
$\ell(C_L)\le n$. The equality
$W_1=\ker(\pquad|_W)$ identifies the primitive space, the explicit
condition $\plin(W_1)=0$ makes it closed, and
\eqref{q:eq:lie-no-primitive-boundary} makes its desuspension injective
in Lie homology. Thus $C_L$ is primitive-faithful by
\eqref{q:eq:lie-faithfulness}. Theorem~\ref{q:thm:coalgebra} proves the
desired bound. The reverse implication uses only the quadratic weight bound for length and the kernel and boundary conditions for primitive faithfulness. We may therefore omit \eqref{q:eq:lie-linear-filtration} in this direction. The finite-dimensional statement follows
from Proposition~\ref{q:prop:finite-witness}.
\end{proof}

\begin{remark}\label{q:rem:lie-filtration}
The weights in Theorem~\ref{q:thm:lie} may be taken from the reconstructed
coradical filtration. Eliminating linear contractible pairs can introduce higher
bracket terms. Transferring the filtration to minimal free generators
then requires additional data. Sections~\ref{q:sec:minimal-linfinity}
and~\ref{q:sec:minimal-target} give exact minimal formulations, and
Example~\ref{q:ex:minimization} makes this distinction explicit.
\end{remark}

In practice one tests the entire kernel $W_1$, including linear
combinations across layers, against boundaries of all Lie words.
Under recognition this yields a surjection from the minimal
\emph{Sullivan} algebra even when the free Lie differential has
a linear term.\index{minimality@minimality!Lie and Sullivan models}
This is the step used on the return from geometry in
Theorem~\ref{geo:main}.

\subsection{Comparing the invariant criteria}
Set $C_X=M_X^\#$, $\rho_n:M_X\to M_X/\m^{n+1}$, and
$i_n:F_nC_X\hookrightarrow C_X$. Table~\ref{q:tab:criteria} summarizes the
criteria. The category row is the Sullivan homotopy-retraction
criterion \cite[Theorem~4.7(iv), p.~16]{FH1982} and \cite[Theorem~2.15]{Hess2007}.

\label{r3:duality}Why does duality exchange retractions and sections
in the ambient homotopy categories? Put $M=M_X$ and $B=M/\m^{n+1}$.
By \eqref{q:eq:length-duality}, $B^\#=F_nC_X$ and $\rho_n^\#=i_n$.
Choose a finite-type minimal Sullivan model $f:N\to B$.
Since $\rho_n$ is surjective, Theorem~\ref{q:thm:recognition} applied
to $B^\#$ makes $f$ surjective as well. Since $M$ is cofibrant,
$\rho_n$ lifts through this trivial fibration to $a:M\to N$
with $fa=\rho_n$.

If $r[\rho_n]=[\id_M]$, represent $r[f]$ by $g:N\to M$, using
cofibrancy of $N$ and fibrancy of $M$. Then $[ga]=[\id_M]$, so
$ga$ is a quasi\hyp{}isomorphism between minimal Sullivan algebras
and hence an isomorphism. Replace $g$ by $(ga)^{-1}g$ to obtain
$ga=\id_M$. All three algebras have finite type, so we can dualize.
Since $i_n=a^\#f^\#$, a section of $[i_n]$ is $[f^\#]^{-1}[g^\#]$.

Conversely, the degreewise dual of a coalgebra always gives an
algebra and takes quasi\hyp{}isomorphisms to quasi\hyp{}isomorphisms
by exactness over $\Q$. It therefore takes a section of $[i_n]$ to
a retraction of $[\rho_n]$. Only the two endpoints need bidual
identifications. Quillen's equivalence transports the coalgebra
section to Lie models. The $e_0$ entry uses the natural
quasi\hyp{}isomorphism $C\to\Cc_*(\Lc C)$.

\begin{table}[ht]
\caption{Three model descriptions of the bounds. The Lie entries for
$e_0$ and $\catz$ transport the coalgebra criteria through Quillen's
equivalence.}\label{q:tab:criteria}
\footnotesize
\begin{tabularx}{\linewidth}{@{}p{.09\linewidth}>{\raggedright\arraybackslash}X>{\raggedright\arraybackslash}X>{\raggedright\arraybackslash}X@{}}
\toprule
Bound & Sullivan algebras & Coalgebras & Lie models\\
\midrule
$e_0\le n$ & $H(\rho_n)$ is injective & $H(i_n)$ is surjective
 & $H(\Cc_*(\Lc i_n))$ is surjective\\[4pt]
$\catz\le n$ & $\rho_n$ has a homotopy retraction
 & $i_n$ has a homotopy section & $\Lc i_n$ has a homotopy section\\[4pt]
$\nilh\le n$ & An $n$-short model exists
 & A model $C$ with $\ell(C)\le n$ exists
 & A free model with linear and quadratic differential reconstructs
$C_L$ with $\ell(C_L)\le n$ (Proposition~\ref{q:prop:reconstruction})\\[4pt]
$\Hnil\le n$ & An $n$-short quasi\hyp{}isomorphic quotient of $M_X$ exists
 & A primitive-faithful model has $\ell(C)\le n$
 & The filtration in Theorem~\ref{q:thm:lie} exists\\
\bottomrule
\end{tabularx}
\end{table}

\section{Capturing a homotopy class by a new primitive}
\label{q:sec:primitive-capture}
\index{primitive capture@primitive capture}\index{acyclic extension@acyclic extension!coalgebras}

Suppose a bracket of primitive classes lies outside $E_C$.
Can we make it primitive while controlling the length? We add a
contractible pair of weights one and two, compute the entire new
primitive space and check that it still injects into Lie homology.

\begin{lemma}\label{q:lem:capture}
Let $C$ be primitive-faithful of finite type, put $P=s^{-1}\Prim(C)$,
and suppose $\beta\in\LL^2(P)_k$ with $[\beta]\notin E_C$.
There is a primitive-faithful quasi\hyp{}isomorphic coalgebra extension
$C\subset C'$ of finite type, finite-dimensional if $C$ is, with
\begin{gather*}
 \ell(C')\le\max\{\ell(C),2\},\qquad
 \Prim(C')=\Prim(C)\oplus\Q u_{k+1},\\
 [s^{-1}u]=[\beta].
\end{gather*}
\end{lemma}
\begin{proof}
The desuspended primitives are cycles, so $\beta$ is a cycle by
the Leibniz rule. Let
$\theta\in\Prim(C)\otimes\Prim(C)$ be the graded cocommutative
tensor corresponding to $\beta$ under the quadratic Quillen
formula, or equivalently its inverse \eqref{q:eq:reconstruction}.
Define
\[
 C'=C\oplus\Q u_{k+1}\oplus\Q v_{k+2},\qquad
 d_{C'}v=u,\quad d_{C'}u=0,\quad \dbar u=0,\quad \dbar v=\theta.
\]
Both factors of every term of $\theta$ are closed primitives.
Hence both iterated reduced coproducts of $v$ vanish, and the
coderivation identity holds on $v$ because its two sides are zero.
The remaining identities are inherited from $C$. The quotient
complex $C'/C$ is the two-dimensional acyclic complex
$v\mapsto u$, so $C\hookrightarrow C'$ is a quasi\hyp{}isomorphism.
Only two homogeneous vectors have been added, preserving finite
type and, when applicable, finite total dimension. Their coradical
lengths are at most one and two.

With $a=s^{-1}u$ and $b=s^{-1}v$, the new cobar differential is
\[
 \partial a=0,\qquad \partial b=-a+\beta.
\]
Since $\Lc$ preserves quasi\hyp{}isomorphisms, the old
Lie homology is identified with the new one, and this formula identifies
$[a]$ with $[\beta]$.

Suppose that a homogeneous primitive has nonzero $v$-coefficient.
After rescaling it has the form $v-c$, with $c\in C_{k+2}$,
and consequently $\dbar c=\theta$. The coderivation identity
implies that $d_Cc$ is a primitive of $C$. Moreover
\[
 \partial(s^{-1}c)=-s^{-1}d_Cc+\beta,
\]
so $[\beta]=[s^{-1}d_Cc]\in E_C$, a contradiction. Thus the
primitive space is exactly $\Prim(C)\oplus\Q u$. It is closed.
The old primitive classes remain independent under the
quasi\hyp{}isomorphism, and the new class is independent of their image
because $[\beta]\notin E_C$. This proves primitive faithfulness.
\end{proof}

If the bracket class is zero, choose a
bounding chain. If it already belongs to $E_C$, reuse its primitive
representative and choose a chain comparing the representatives.
The lemma treats the remaining case. Repeated applications
can therefore replace the proper subbrackets of a finite expression
by primitive representatives. The outermost bracket becomes quadratic,
and the individual comparisons remain available for its attaching
map. Proposition~\ref{lie:terminal-capture} uses injectivity in
final homology, whereas Theorem~\ref{q:thm:high-cell} uses a separation
of degrees to preserve the relevant primitives through the attachment.

\section{Terminal primitive capture}
\label{lie:terminal-section}

For an extension $L=L_0*\LL(T)$ by a graded space $T$ of terminal
generators, we use the following local terms. The
\emph{prefix} is the differential graded Lie subalgebra $L_0$;
its \emph{primary space} is the closed quadratic
kernel $P$. A \emph{pure} term belongs to $\LL(P)$. The
\emph{final homology} is $H(L_0*\LL(T))$, including the terminal
differentials, and a \emph{marked prefix} records its chosen inclusion
in that extension. In a bracket expression, the root is the outermost
bracket. Geometrically, the classes of $P$ represent the initial
spheres; the geometric definitions will be given in
Chapter~\ref{ch:cofibrations}.

The following proposition applies Lemma~\ref{q:lem:capture} to
terminal attaching cycles modulo $\LL(P)$. Its hypothesis requires
$P$ to inject into final homology and allows cell dimensions
to overlap. The conclusion permits pure corrections at the terminal
stage and keeps the same filtration bound.

\begin{proposition}[Terminal primitive capture]\label{lie:terminal-capture}\index{primitive capture@primitive capture!terminal attachment}
Fix $n\ge2$ and a positive free Lie algebra of finite type
\[
 L_0=(\LL(V),\plin+\pquad),
\]
with a filtration
\[
 0=F_0\subseteq F_1=P\subseteq F_2\subseteq\cdots\subseteq F_n=V
\]
satisfying
\[
 \ker(\pquad|_V)=P,\quad \partial P=0,\quad
 \plin(F_i)\subseteq F_{i-1},\quad
 \pquad(F_i)\subseteq\sum_{a+b\le i}[F_a,F_b].
\]
Adjoin terminal generators $T$ and equip $L=L_0*\LL(T)$ with
the differential
\begin{equation}\label{lie:terminal-differential}
 \partial t=z_t+\rho_t,\qquad
 \rho_t\in\LL(P),\qquad
 z_t\in F_{n-1}+\sum_{a+b\le n}[F_a,F_b].
\end{equation}
Assume $\partial^2=0$, that this presentation is of finite type,
and that $P\longrightarrow H(L)$ is injective. Then the space
modeled by $L$ satisfies $\Hnil\le n$.
\end{proposition}

\begin{proof}
We work throughout with homology in the final algebra $L$, or in its
successive quasi\hyp{}isomorphic extensions. A terminal attachment can kill a class of the prefix, so final
homology is the test used throughout.

\emph{Step 1: capture relative to final homology.}
Inductively the current lower algebra
$L'_0=(\LL(V'),\plin+\pquad)$ satisfies
$\ker(\pquad|_{V'})=P'$ and $\partial P'=0$.
These hold initially by hypothesis and are preserved by the capture
below. Since $P'$ injects into final homology, it also satisfies
$P'\cap\partial L'_0=0$: a boundary in the prefix is a boundary
in the final algebra. Thus the lower coalgebra is primitive-faithful.
Let $\beta\in\LL^2(P')$ be homogeneous. If $[\beta]=0$ in
final homology, choose $h_\beta$ with $\partial h_\beta=\beta$ and use
zero as its representative. If $[\beta]$ lies in the image of $P'$,
use its unique representative $p\in P'$ and choose
$\partial h_\beta=\beta-p$ in the final algebra.

Otherwise $[\beta]$ is also independent of the primary image in
lower-stage homology: any relation there would remain a relation in
final homology. Proposition~\ref{q:prop:reconstruction} and
\eqref{q:eq:lie-faithfulness} identify the lower linear--quadratic
model with a primitive-faithful coalgebra presentation.
Apply Lemma~\ref{q:lem:capture}, adjoining $p,v$ with
\[
 |p|=|\beta|,\qquad |v|=|\beta|+1,\qquad
 \partial p=0,\qquad \partial v=p-\beta.
\]
The capture lemma supplies a quasi\hyp{}isomorphic extension, assigns weights
one and two, and identifies its joint quadratic kernel with
$P'\oplus\Q p$. Use $p$ and $h_\beta=-v$.
The same free contractible extension of the final algebra preserves
its homology; $[p]=[\beta]$ is independent of the old primary classes
there by construction. Thus the enlarged primary space remains
faithful in final homology after each capture.

\emph{Step 2: quadratic replacement of pure terms.}
Treat $t\in T$ in increasing homological degree. Express $\rho_t$ as a
finite sum of bracketed words. Process the proper internal subtrees
of these words with children preceding parents. Once its children
have been processed, a subtree is represented by a quadratic bracket
$\beta$ of current primitives, to which Step~1 applies.

\label{old:3b-current}If a child has zero homology class, replace its representative by
zero; the parent bracket then has zero class. All bounding chains
$h_\beta$ are chosen in the current extension of the final Lie model,
which includes any earlier terminal changes. Substitution
of homologous closed representatives changes the whole word by a
boundary. After all proper subtrees have been treated, the roots give
\[
 \rho_t^{\mathrm{short}}\in P'+[P',P'],\qquad
 \rho_t-\rho_t^{\mathrm{short}}=\partial\xi_t.
\]
For example, if $x,x',y,y'$ are closed with
$x-x'=\partial h$ and $y-y'=\partial k$, then
\[
 [x,y]-[x',y']
  =\partial\bigl([h,y]+(-1)^{|x'|}[x',k]\bigr).
\]
Repeated use of this identity constructs $\xi_t$.

If $|t|=D$, every proper subtree of $\rho_t$ has degree at most
$D-2$, since all Lie generators have positive degree. Every chosen
chain $h_\beta$ has degree at most $D-1$. Such a chain may involve
terminal generators, but only of degree strictly smaller than $D$.
Although $\xi_t$ has degree $D$, all terminal generators in it still
have degree strictly smaller than $D$. Consequently the change
\[
 t\longmapsto t-\xi_t
\]
is triangular in degree. It turns
\eqref{lie:terminal-differential} into a linear--quadratic
differential and preserves the lower-stage differentials.
Each terminal differential, before and after processing, uses only
the enlarged lower-stage generators. Thus later corrections preserve
the earlier ones.

\emph{Step 3: the complete primitive kernel.}
Let $V'$ be the enlarged lower generating space, with filtration
$F_i'$: each new $p$ belongs to $F_i'$ for $i\ge1$, and each new
$v$ belongs to $F_i'$ for $i\ge2$. Let $W=V'\oplus T$ after the
triangular changes and put $K=\ker(\pquad|_W)$.
For $w\in K$, its differential is linear and belongs to $V'$.
The identity $\partial^2w=0$ gives $\pquad(\partial w)=0$. The lower
kernel computation implies $\partial w\in P'$. Since this is a
boundary and $P'$ is faithful in final homology, $\partial w=0$.

Suppose $w\in K$ is a boundary. The linear differential takes
values in $V'$, and the differential of a decomposable Lie word
remains decomposable. Thus $w$ has zero
terminal component and belongs to the lower quadratic kernel $P'$.
Final faithfulness gives $w=0$. We have proved
\[
 \partial K=0,\qquad K\cap\partial L=0.
\]
The argument applies to every element of $K$.

\emph{Step 4: the final filtration and finiteness.}
\label{r3:Wzero}Put $W_0=0$, $W_i=F_i'+K$ for $1\le i<n$,
and $W_n=W$. Since $F_1'=P'\subseteq K$, we have $W_1=K$.
The old differential satisfies the required weight bounds, each
capture has weights one and two, the terminal linear parts lie in
$F_{n-1}'$, and the quadratic parts have total weight at most $n$.
The extra pure terms now lie in $P'+[P',P']$, with weights at most
two. Thus the hypotheses of Theorem~\ref{q:thm:lie} hold.

For an infinite presentation the construction remains finite in each
degree. A capture in Lie degree $q$ enlarges an independent subspace
of $H_q(L)$, so there are at most $\dim H_q(L)$ such captures.
Each terminal differential is a finite polynomial, and there are
finitely many terminal generators in each degree. In each fixed homological degree, only finitely many generators are
added, so the construction remains of finite type. Homology commutes
with filtered unions over $\Q$, so the union is quasi\hyp{}isomorphic to $L$.
The filtered Lie criterion now proves the conclusion.
\end{proof}

\begin{remark}\label{lie:capture-scope}\index{quadratic kernel@quadratic kernel!final kernel}
\label{r3:capture}The triangular change $t\mapsto t-\xi_t$ fixes
every generator of the original prefix. The correction $\xi_t$ may
nevertheless involve earlier terminal generators, and the pairs
adjoined by Lemma~\ref{q:lem:capture} can enlarge the prefix.
The new presentation therefore retains the original prefix as a
subalgebra and has the same final rational homotopy type, although
its terminal attaching data may have changed.

The primitive space of the final linear--quadratic model is the
complete kernel $K=\ker(\pquad|_W)$ from Step~3. It may strictly
contain the enlarged lower primary space $P'$ and hence also $P$. Step~3 establishes its closedness and faithfulness.
\end{remark}

\begin{example}[A correction using an earlier terminal generator]
\label{lie:terminal-capture-example}
Consider generators of degrees
\[
 |a|=|b|=|c|=1,\qquad |t_1|=3,\qquad |t_2|=4,
\]
with differential
\[
 \partial a=\partial b=\partial c=0,\qquad
 \partial t_1=[a,b],\qquad
 \partial t_2=[[a,b],c].
\]
The bracket $[a,b]$ vanishes in final homology, and its chosen
bounding chain is the earlier terminal generator $t_1$. The Leibniz
rule gives $\partial[t_1,c]=[[a,b],c]$. Hence the triangular change
\[
 t'_2=t_2-[t_1,c]
\]
makes $t'_2$ a cycle. In the resulting linear--quadratic presentation,
\[
 K=\ker(\pquad|_W)=\langle a,b,c,t'_2\rangle,\qquad
 W=K\oplus\Q t_1.
\]
Every generator differential is decomposable, so every boundary has zero linear component. Thus $K$ is closed and injects into Lie
homology. The filtration $W_1=K$, $W_2=W$ has length two and gives
$\Hnil\le2$ by Theorem~\ref{q:thm:lie}. This example shows both why
a correcting chain may use an earlier terminal and why the final
primitive kernel must include the new direction $t'_2$.
\end{example}

\begin{corollary}[Rational category at most two]
\label{q:cor:two-cones}\index{rational category@rational category!level two}
For a simply connected rational space of finite type,
\[
 \Hnil(X)\le2\quad\Longleftrightarrow\quad
 \Cl_0(X)\le2\quad\Longleftrightarrow\quad\catz(X)\le2.
\]
In this range $\Hnil(X)=\nilh(X)=\catz(X)$. In particular, a strict
gap between nil-length and homology nilpotency requires nil-length
at least three.
\end{corollary}
\begin{proof}
A two-cone has a positive free Lie model $L=\LL(P\oplus T)$ with
$\partial P=0$ and $\partial T\subseteq\LL(P)$, by the free attachment
construction. Write $T=T_0\oplus T_1$ with $T_0=\ker\partial_0|_T$,
and $P=P_0\oplus\partial_0(T_1)$. For a homogeneous basis of $T_1$
replace its primary linear images by the cycles $\partial t$.
This is a triangular free change of generators: all nonlinear terms
of $\partial t$ use letters of strictly smaller positive degree than
$|\partial t|$. Quotient by the differential ideal on the pairs
$t,\partial t$ for $t\in T_1$. On indecomposables this removes precisely
contractible two-term complexes. Filtering by bracket length, the
associated graded is free Lie on the linear differential. Rational
coinvariants and tensor powers preserve quasi-isomorphisms.
Positivity bounds the bracket length in each degree, so the quotient
map is a quasi-isomorphism. The quotient $\LL(P_0\oplus T_0)$ has
$\partial T_0\subseteq\LL^{\ge2}(P_0)$ and is therefore minimal.
Its generating space $P_0\oplus T_0\cong s^{-1}\widetilde H_*(X;\Q)$
has finite type
\cite[description following Proposition~8.4, p.~456]{Neisendorfer1978}.
Every boundary is decomposable, so $P_0$ injects into the homology
of this model.

Apply Proposition~\ref{lie:terminal-capture} with $n=2$,
$V=P_0$, $F_1=F_2=P_0$, $z_t=0$ and $\rho_t=\partial t$. This
proves $\Hnil\le2$. \label{rev:T13}Conversely, the inequalities
$\catz(X)\le \nilh(X)\le \Hnil(X)$ show that $\Hnil(X)\le 2$
implies $\catz(X)\le 2$. The theorem of F\'elix--Thomas
\cite[Theorem~1, p.~578]{FelixThomas1986} supplies the two-cone
when $\catz=2$; category zero and one give a point and a rational
wedge respectively. Cornea's equality and the comparison chain
then give the stated equalities, with the zero and one values
as in Proposition~\ref{geo:low-levels}.
\end{proof}

\begin{remark}[The strict quotient in the original proof]
\label{q:rem:felix-thomas-quotient}
The two-cone theorem is
\cite[\S2.1, Theorem~1, p.~578]{FelixThomas1986}. Its proof already
contains the short quotient needed here. In the notation of
\cite[\S\S2.2--2.3, p.~579]{FelixThomas1986}, write the minimal
algebra as $M=\Lambda(W\oplus V)$. The hypothesis on $W$ in
their Lemma~2 is essential here. They choose $W$ maximal among
spaces of indecomposable generators with $dW\subseteq\Lambda^2W$.
Part~(a) makes the projection
$p:M\twoheadrightarrow B=\Lambda W/\Lambda^{\ge3}W$
a chain map. By part~(b), every cycle in its kernel bounds in $M$.
Thus $H(p)$ is injective. In fact, if $p(x)=\bar d b$ for a cycle
$x$, lift $b$ to $a$ in $M$ and apply part~(b) to $x-da$.

\label{rev:FT}Why can we represent a complement by quadratic words?
Every positive cycle of $B$ has the form $w+u$ with $w\in W$ and
$u\in\Lambda^2W$. The truncation kills $du$ and retains $dw$
in full, because the differential of $w$ is purely quadratic.
Thus $dw=0$ in $M$ itself, and $[w]_B=H(p)([w]_M)$.
Put $J=H(p)(H^+(M))$. Consequently the map
\[
 \Lambda^2W\longrightarrow H^+(B)/J,
 \qquad u\longmapsto [u]_B\bmod J
\]
is onto. Choose a graded complement $R$ to its kernel.
Then $R$ maps isomorphically onto this quotient. It consists
of cycles annihilated by $B^+$, so it is a differential ideal
of $B$. Since $H(R)\to H(B)$ is injective, the exact sequence
of $0\to R\to B\to B/R\to0$ identifies $H(B/R)$ with
$H(B)/[R]$. The composite projection is therefore a
quasi\hyp{}isomorphism
\[
 (\Lambda(W\oplus V),d)\twoheadrightarrow
 \bigl(\Lambda W/(\Lambda^{\ge3}W\oplus R),\bar d\bigr).
\]
The target has zero augmentation cube. This gives $\Hnil\le2$ directly from the
original minimal algebra. The Lie argument above explains why the
surviving primary generators are independent in homotopy.
\end{remark}

\label{old:N35-apps}At level two this argument dispenses with the cohomological
dimension bound of \cite[arXiv v1]{ParentDimension2026}.
Chapters~\ref{ch:cofibrations}--\ref{ch:equivalence} use the
attachment rules to construct coordinated cofibrations and open
covers. For applications see Chapter~\ref{ch:examples}, in
particular Section~\ref{q:app:strict-gap}.

\section{Fixed models and minimal structure}
\label{q:sec:fixed-models}
\subsection{A subspace of the fixed cobar generators}\index{fixed Lie model}
The fixed-dual statement also has an exact Lie formulation. Put
$C_X=M_X^\#$, so the generating space of $\Lc C_X$ is fixed
as $s^{-1}\overline C_X$.

\begin{corollary}\label{q:cor:fixed-lie}
For $n\ge0$, the bound $\Hnil(X)\le n$ is equivalent to the existence
of a graded~subspace
\[
 U\subseteq s^{-1}(F_nC_X\cap\overline C_X)
\]
such that $\partial U\subseteq U\oplus\LL^2(U)$ and the
inclusion $\LL(U)\hookrightarrow\Lc C_X$ is a quasi\hyp{}isomorphism.
\end{corollary}
\begin{proof}
Given $K$ in Corollary~\ref{q:thm:fixed-dual}, let
$U=s^{-1}\overline K$. The stated differential condition follows
from the Quillen formulas, and the inclusion of Lie models is a
quasi\hyp{}isomorphism by comparison.

Conversely, $U$ is a subspace of the generating space of
$\Lc C_X$. Lie word lengths are therefore separated, so
$\partial U\subseteq U\oplus\LL^2(U)$ implies both
$\plin U\subseteq U$ and $\pquad U\subseteq\LL^2(U)$.
The inverse formulas \eqref{q:eq:reconstruction} show that
$K=\Q\oplus sU$ is a differential graded subcoalgebra of $C_X$.
It lies in $F_nC_X$, and its inclusion is a quasi\hyp{}isomorphism
because the induced Lie inclusion is one. Apply
Corollary~\ref{q:thm:fixed-dual}.
\end{proof}

\subsection{The full minimal structure on rational homotopy}
\label{q:sec:minimal-linfinity}

Let $M_X=(\Lambda V,d)$ and put
$\mathfrak g_X=s^{-1}V^\#$. With the graded coalgebra and duality
conventions of Section~\ref{found:coalgebras},\index{symmetric coalgebra}
\[
 M_X^\#\cong\Lambda(V^\#)=\Lambda(s\mathfrak g_X)
       =\Q\oplus\bigoplus_{r\ge1}\Lambda^r(s\mathfrak g_X).
\]
The transported dual differential is a square-zero coderivation
$D=-d^\#$ on this coalgebra. It determines a minimal $L_\infty$ structure\index{minimal L-infinity structure@minimal $L_\infty$ structure} on
$\mathfrak g_X\cong\pi_*(\Omega X)\otimes\Q$: the arity-$k$
component gives a bracket $b_k$ of degree $k-2$ by dualizing
$d_{k-1}$ and desuspending,\index{higher brackets@higher brackets}
and $b_1=0$. This is the coderivation description in
\cite[Proposition~6.7 and Theorem~6.8 and its proof; Remark~6.9]{DoubekMarklZima2007}, with reversed
grading and a coaugmentation on which $D$ vanishes.
Let $\pi:\Lambda(s\mathfrak g_X)\to s\mathfrak g_X$ be projection
onto the cogenerators. The binary bracket is fixed by
\[
 \pi D(sx\,sy)=(-1)^{|x|+1}s\,b_2(x,y).
\]
Thus $b_2$ is the homotopy Lie bracket with the Chevalley--Eilenberg signs of
Section~\ref{found:lie}.
The coradical filtration is
$\Lambda^{\le n}(s\mathfrak g_X)=\bigoplus_{r=0}^n \Lambda^r(s\mathfrak g_X)$.

\begin{proposition}[Minimal $L_\infty$ characterization]
\label{q:prop:minimal-linfinity}
Let $X$ be a simply connected rational space of finite type and let $n\ge0$.
For its full minimal structure $(\mathfrak g_X,b_2,b_3,\ldots)$,
\begin{equation}\label{q:eq:linfinity-characterization}
 \begin{gathered}
 \Hnil(X)\le n\quad\Longleftrightarrow\quad
 \exists K\subseteq \Lambda^{\le n}(s\mathfrak g_X),\\
 K\text{ a coaugmented subcoalgebra},\quad D(K)\subseteq K,\\
 (K,D)\qis(\Lambda(s\mathfrak g_X),D)\text{ by inclusion}.
 \end{gathered}
\end{equation}
Every such $K$ is primitive-faithful. If $H^*(X;\Q)$ is
finite-dimensional, a witness $K$ can be chosen finite-dimensional.
\end{proposition}
\begin{proof}
This is Corollary~\ref{q:thm:fixed-dual} under the displayed identification
of $M_X^\#$ with the symmetric coalgebra. Explicitly, if
$J\lhd_d M_X$ is acyclic and contains $\m^{n+1}$, then
$K=J^\perp=(M_X/J)^\#$ is a differential graded subcoalgebra of
$M_X^\#$. Lemma~\ref{q:lem:annihilators} identifies the length bound
with $K\subseteq \Lambda^{\le n}(s\mathfrak g_X)$ and identifies acyclicity
of $J$ with the quasi\hyp{}isomorphism of the inclusion.

Conversely, compose the canonical graded bidual isomorphism
$M_X\to(M_X^\#)^\#$ with restriction to $K$. This gives a surjective
cdga map $M_X\to K^\#$ with kernel $J=K^\perp$. The subcoalgebra and
differential conditions make $J$ a differential ideal; exact duality
makes it acyclic, and the word-length bound gives
$\m^{n+1}\subseteq J$. This proves the equivalence.
Primitive faithfulness follows from
Corollary~\ref{q:cor:subcoalgebra-faithful}.
For the finite-dimensional assertion, apply the truncation in the
proof of Proposition~\ref{q:prop:finite-witness} to the strict quotient
$M_X\to K^\#$ and dualize the resulting finite-dimensional quotient.
\end{proof}

\index{coderivation@coderivation!total versus arity components}
Only the total coderivation $D$ is required to preserve $K$.
We grade the subcoalgebra by homological degree. The word-length components of an element of $K$ may lie outside $K$.
Stability under each arity component separately would strengthen the hypothesis of Proposition~\ref{q:prop:minimal-linfinity}.

\begin{proposition}[Independence of the minimal presentation]
\label{q:prop:minimal-independence}\index{minimal presentation@minimal presentation!independence}
Consider a quasi\hyp{}isomorphism of minimal $L_\infty$ algebras in the
positive finite-type setting above, represented by
\[
 F:(\Lambda(s\mathfrak g),D)\longrightarrow(\Lambda(s\mathfrak g'),D').
\]
Then $F$ is a differential graded
coalgebra isomorphism satisfying
\[
 F\bigl(\Lambda^{\le n}(s\mathfrak g)\bigr)
       =\Lambda^{\le n}(s\mathfrak g')\qquad(n\ge0).
\]
Consequently, $K\mapsto F(K)$ preserves the witnesses and their
length bounds in Proposition~\ref{q:prop:minimal-linfinity}.
\end{proposition}
\begin{proof}
We use the coalgebra definition of an $L_\infty$ morphism
\cite[Definition~6.13]{DoubekMarklZima2007}.
A quasi\hyp{}isomorphism, called a weak equivalence in
\cite[Definition~7.1]{DoubekMarklZima2007}, is defined by its
linear component $f_1$.
Since both unary brackets vanish, $f_1$ is an isomorphism.
The coaugmented coalgebra map $F$ preserves the coradical filtration,
and its map on the $r$th associated graded piece is $\Lambda^r(sf_1)$.
This is invertible. Induction on $r$ therefore makes every restriction
$F:\Lambda^{\le r}(s\mathfrak g)\to \Lambda^{\le r}(s\mathfrak g')$ invertible.
The inverses are compatible and define an inverse on the direct sum.
It is a coalgebra map and commutes with the coderivations because
$F$ does. The assertion about $K$ follows by restriction.
\end{proof}

In particular, two minimal Sullivan presentations of the same rational
type yield the same criterion: dualize a minimal-model isomorphism.
An arbitrary minimal $L_\infty$ model obtained from a Quillen model
gives the same description. Such minimal structures on homology are
provided by \cite[Theorem~7.4, Corollary~7.5 and the following
paragraph]{DoubekMarklZima2007}; the positive grading here
ensures that the coalgebra constructions are locally finite.

This invariance concerns the full coalgebra and its coderivation. A
change of minimal coordinates may mix several word lengths,
but it preserves the coradical filtration and hence its truncations.
That is enough to transport a witness. Requiring a witness to split
into word-length components, or requiring every individual
higher bracket to preserve it separately, would impose a new
restriction. The criterion uses the total differential and therefore
allows the cancellations already present in a strict acyclic ideal.

\section{Twisting cochains and a fixed minimal target}
\label{q:sec:minimal-target}

\index{minimal free Lie model@minimal free Lie model}
Fix a minimal free Lie model
\[
 L_{\min}(X)=(\LL(U),\partial),\qquad
 U=U_{\ge1},\qquad \partial U\subseteq\LL^{\ge2}(U).
\]
Choose this model as the minimal free Lie replacement of
$\Lc(M_X^\#)$. Existence, uniqueness, and this construction are
described in \cite[Definition~5.5, pp.~447--448; Proposition~5.6(c),
p.~448; and \S8, opening paragraph, p.~454]{Neisendorfer1978}.
Its identification with the rational homotopy type of $X$ uses the
Sullivan--Quillen comparison of Section~\ref{found:lie}.
\begin{definition}[Twisting cochain]\label{q:def:twisting-cochain}
\index{twisting cochain}
A \emph{twisting cochain} on $C$ is a degree-$-1$ map
$\tau:\overline C\to L_{\min}(X)$ satisfying
\begin{equation}\label{q:eq:minimal-twisting}
 \partial\tau(c)+\tau(d_Cc)
 =\frac12\sum(-1)^{|c'|}[\tau(c'),\tau(c'')],
 \qquad \dbar c=\sum c'\otimes c''.
\end{equation}
The signs are those of \eqref{q:eq:quillen-linear}--\nobreak\eqref{q:eq:quillen-quadratic}.
\end{definition}
\index{Maurer--Cartan equation}
The Maurer--Cartan interpretation makes the sign convention explicit.
\index{convolution Lie algebra}
The convolution differential graded Lie algebra
$\mathfrak h=\Hom(\overline C,L_{\min}(X))$ has graded pieces
\[
 \mathfrak h_q=\prod_{j\ge2}
 \Hom_{\Q}\bigl(C_j,L_{\min}(X)_{j+q}\bigr).
\]
Here $C$ is coaugmented and $1$-reduced. A degree-$d$ element
has at most $\lfloor d/2\rfloor$ positive factors in an iterated
reduced coproduct, hence conilpotence. Each coproduct is a finite
algebraic tensor, so the convolution formulas are finite on every
element. Set
\[
 \begin{aligned}
  \delta(f)&=\partial\circ f-(-1)^{|f|}f\circ d_C,\\
  {[f,g]}_{\mathrm{conv}}(c)
   &=\sum(-1)^{|g||c'|}[f(c'),g(c'')].
 \end{aligned}
\]
Since $|\tau|=-1$, equation~\eqref{q:eq:minimal-twisting} reads
$\delta\tau-\tfrac12[\tau,\tau]_{\mathrm{conv}}=0$.
Consequently, $\alpha=-\tau$ is a \emph{Maurer--Cartan element} of
$\mathfrak h$: it has degree $-1$ and satisfies
\[
 \delta\alpha+\tfrac12[\alpha,\alpha]_{\mathrm{conv}}=0.
\]
This is the convention of
\cite[Definition~5.12]{DoubekMarklZima2007}, with reversed
grading. The minus sign reflects our convention for Quillen's
differential in~\eqref{q:eq:quillen-quadratic}.

This identity says that the induced free Lie morphism
\[
 \Phi_\tau:\Lc C\longrightarrow L_{\min}(X),\qquad
 \Phi_\tau(s^{-1}c)=\tau(c),
\]
commutes with the differentials.

\GPReserve*{11\baselineskip}
\begin{corollary}[Characterization with a fixed minimal Lie target]
\label{q:cor:minimal-target}
For $n\ge0$, one has $\Hnil(X)\le n$ if and only if there exist
a $1$-reduced coalgebra $C$ of finite type and a twisting cochain
$\tau:\overline C\to L_{\min}(X)$ such that
\begin{enumerate}[label=\textup{(\roman*)}]
 \item $\ell(C)\le n$ and $d_C\Prim(C)=0$;
 \item $\Phi_\tau$ is a quasi\hyp{}isomorphism;
 \item the map
 \[
  s^{-1}\Prim(C)\longrightarrow H(L_{\min}(X)),\qquad
  s^{-1}p\longmapsto[\tau(p)],
 \]
 is injective.
\end{enumerate}
If $H^*(X;\Q)$ is finite-dimensional, $C$ can be chosen
finite-dimensional.
\end{corollary}
\begin{proof}
Choose a primitive-faithful witness $C$ from
Theorem~\ref{q:thm:coalgebra}. The free positive Lie model $\Lc C$
is cofibrant and $L_{\min}(X)$ is fibrant in Quillen's model
category. Hence an isomorphism between their homotopy types is
represented by an actual morphism $\Phi:\Lc C\to L_{\min}(X)$,
which is a quasi\hyp{}isomorphism. The model-category facts are recalled in
\cite[Part~II, Theorem~1.3(c)--(d), p.~235, and Theorem~5.1
and Proposition~5.5, p.~256]{Quillen1969}.
Restricting $\Phi$ to the generators gives $\tau$, and
$H(\Phi)\alpha_C$ is the map in~\textup{(iii)}. It is injective.

Conversely, the quasi\hyp{}isomorphism in~\textup{(ii)} makes $C$ a
coalgebra model of $X$ by Sullivan--Quillen comparison. The map
in~\textup{(iii)} is $H(\Phi_\tau)\alpha_C$; thus $\alpha_C$ is
injective, and~\textup{(i)} makes its domain consist of cycles.
Theorem~\ref{q:thm:coalgebra} gives the desired bound.
For finite-dimensional cohomology, choose the witness from
Proposition~\ref{q:prop:finite-witness} at the start of the argument.
\end{proof}

The free minimal generators satisfy
$U\cong s^{-1}\widetilde H_*(X;\Q)$, whereas
$\mathfrak g_X\cong\pi_*(\Omega X)\otimes\Q$
\cite[description following Proposition~8.4, p.~456]{Neisendorfer1978}.
The generators $(sL_{\min}(X))^\#$ of $\Cc^*(L_{\min}(X))$ inherit
a linear term from $\partial$.

Whenever this linear term is nonzero, the cochain algebra fails
to be Sullivan minimal. The minimal $L_\infty$ structure yields
the cofree coalgebra of Proposition~\ref{q:prop:minimal-linfinity}.

Corollary~\ref{q:cor:minimal-target} lets twisting cochains send
primitives to cycles in $L_{\min}(X)$, possibly brackets. Length
and weights still belong to $C$.

\label{edit:N35}We can now recognize the dual of a strict quotient. Can we place a copy of this
coalgebra in the chains of a short stage of a minimal Kan complex? We still need a
section whose effect on homology agrees with the lifts determined by this copy. As
in the example of the two loops, we must compare the lifts before they leave the
stage.
\chapterfinish
\chapter{The Rational Comparison Theorem}\label{ch:10}

By Theorem~\ref{q:thm:coalgebra} a strict quotient gives us a
primitive-faithful coalgebra of bounded length. Now suppose
that a class $z$ of $K$ has been lifted to $L_nK$ twice,
once by disks and once by a homotopy section. Their difference
vanishes on passage to $K$. It may still be visible in $L_nK$.
How can we make the two lifts agree? We shall keep track of a
map on the bar construction before and after imposing a length
bound. The shorter map will determine the lift. We shall then
realize its values by actual chains of the prescribed length.

\chaptergoal{Compare the geometric invariant with the rational
invariant at each length.}{On a simply connected rational space
of finite type the disks and the section can be chosen to realize
the same projector. For a simply connected space $X$ of rational
finite type we obtain $\hr(X)=\hg(X_0)\leq\hg(X)$.}

\section{The two comparisons}\label{c10:goals}

Assume throughout the chapter that $X$ is simply connected, of
CW type, and that $H_i(X;\Q)$ has finite dimension for each $i$.
The degrees $i$ may run arbitrarily high. We write $M_X$ for its minimal
Sullivan algebra. We use $\hr$ to distinguish the invariant of
Chapter~\ref{ch:08} from the geometric invariant defined on the
length stages in Definition~\ref{c04:def}. In particular
$\hr(X_0)=\hr(X)$.

For the first comparison let $K$ be a reduced minimal Kan complex
and denote the inclusion $L_nK\to K$ by $i_n$ and its realization
by $j_n$. We shall work throughout on the whole stage.
In the notation of \eqref{c04:lambda}, the required equality is
\[
                \sigma_*=\lambda_{A,L_nK}
                  \quad\text{on }H_*(K;\Z).
\]
Even in the rational case this is an assertion with integral
coefficients.

\begin{theorem}[Agreement on a rational space]\label{c10:agreement}\index{agreement on a rational space}
Let $K$ model a simply connected rational space of finite type.
If there are disks on $L_nK$ satisfying \textup{(I)}, \textup{(Q)}
and \textup{(P)}, then there are such disks $A',S'$ on $L_nK$
and a map $\sigma:|K|\to|L_nK|$ such that
\[
               j_n\sigma\simeq\id,\qquad
               \sigma_*=\lambda_{A',L_nK}.
\]
One may take $S'$ isomorphic as a differential graded coalgebra
to the original rational core. In particular $\hg(|K|)\le n$.
\end{theorem}

\label{edit:N36}The quantifier on the disks matters. In the prologue
we fixed the first circle before testing either section. Here the
isomorphism type of the rational core is fixed and its image in
$C_*(L_nK;\Q)$ may move. Realizing every projector prescribed in
advance would be a stronger statement. The obstruction of
Theorem~\ref{c05:gap} shows why the distinction deserves attention
even when a section exists.

\begin{theorem}[Rational comparison]\label{c10:comparison}\index{rational comparison theorem}
For $X$ as above, and every $n\geq0$, the following assertions
are equivalent.
\begin{enumerate}
\item $M_X$ admits a surjective quasi-isomorphism onto a
commutative differential graded algebra $D$ with
$(D^+)^{n+1}=0$.
\item On the $n$th stage of a minimal Kan complex of $X_0$
there are disks satisfying \textup{(I)}, \textup{(Q)} and
\textup{(P)}.
\item $\hg(X_0)\le n$.
\end{enumerate}
Moreover $\hg(X)\le n$ implies these assertions. Consequently
\begin{equation}\label{c10:formula}
                 \hr(X)=\hg(X_0)\leq\hg(X).
\end{equation}
\label{rev:CPRW}The proof of the equality uses the 2024 theorem of
Campos, Petersen, Robert-Nicoud and Wierstra
\cite[Theorem~A, \S\S3.2--3.3, p.~211]{CPRW} twice on augmentation ideals,
first to identify the commutative model in Lemma~\ref{c10:model}
and again to choose the commutative comparison
\eqref{app:roof} in Appendix~\ref{app:coherentchapter}.
\end{theorem}

\noindent The inequality in \eqref{c10:formula} was proved directly
in Theorem~\ref{c07:inequality}. It holds for every simply
connected space of CW type. For that inequality the section is
part of the input. \label{rev:T14}In passing from \textup{(ii)}
to \textup{(iii)}, we start without a section and retain the bound
$n$. We may move the copy of the rational core. Once the disks are
chosen, the section must realize their projector.
\begin{center}\small
\begin{tabularx}{\linewidth}{@{}l>{\raggedright\arraybackslash}X>{\raggedright\arraybackslash}X@{}}
\toprule
Goal & Starting data & Decisive step\\ \midrule
$\hg(X_0)\le\hg(X)$ &
Disks and a section on $L_nK$ for $X$ &
Rationalize the section and keep the image of the core
(Theorem~\ref{c07:inequality}).\\
$\hg(X_0)\le\hr(X)$ &
A strict quotient of $M_X$ &
Choose a section and embed the dual so that the two lifts
agree (Theorem~\ref{c10:agreement}).\\
$\hr(X)\le\hg(X_0)$ &
Disks on the rational space &
Use persistence to establish primitive faithfulness
(Proposition~\ref{c10:lower-prop}).\\ \bottomrule
\end{tabularx}
\end{center}

\subsection{Why the target of the section is rational}

A subspace of a rational space can have torsion in homology. We
need a special property of the stages $L_nK$.

\begin{lemma}\label{c10:stage-rational}
If $K$ is a minimal Kan model of a simply connected rational space
of finite type, then $|L_nK|$ is also simply connected, rational
and of finite rational type for every $n\ge0$.
\end{lemma}

\begin{proof}
The first two claims are Lemma~\ref{c07:rational-stage}.
To see finite type, first apply the Serre spectral sequence to
the path fibration of $|K|$ over $\Q$. In positive degree $j$
all of $E^2_{0,j}=H_j(\Omega|K|;\Q)$ must disappear since the
total space is contractible. There are no outgoing differentials
and the sources of the incoming ones are subquotients of
\[
             H_a(K;\Q)\otimes H_{j-a+1}(\Omega|K|;\Q),
                   \qquad 2\le a\le j+1.
\]
Starting with $H_0(\Omega|K|;\Q)=\Q$, induction on $j$ gives the
claim for the loop space. For the finite filtration used in
Proposition~\ref{c07:stage}, the relative homology groups are
given by \eqref{appl:attachments}. By Corollary~\ref{appl:loops}
only finitely many products with at most $n$ loop space factors
occur. Each relative group is finite dimensional in every degree
by the K\"unneth theorem. The long exact sequences give the claim
for $L_nK$.
\end{proof}

This also explains how rational homology can determine an
integral splitting here. In positive degrees every homomorphism
between uniquely divisible groups is automatically $\Q$-linear.
In degree zero all the spaces under consideration are connected
and the maps preserve the canonical generator.

\section{Three filtrations and a weight on tensors}\label{c10:chains}

Now take $K$ to model $X$ itself, before any rationalization. Put
\[
 C=C_*^{\mathrm{AW}}(K;\Q),\qquad C_r=C_*(L_rK;\Q),\qquad
 P=\Prim(C),\qquad P_r=P\cap C_r .
\]
The index on $C_r$ means length. We use parentheses when a
homological degree is also needed. Thus $(C_r)_m$ has basis the
nondegenerate $m$-simplices of length at most $r$. The coproduct
is the Alexander--Whitney coproduct. In general it is only
coassociative. The smaller coalgebras called cores will be graded
cocommutative.

Here are three ways of bounding a length that occur in the proof.
\begin{itemize}
\item The geometric condition $x\in C_r$ restricts every simplex
in the support of $x$.
\item The coradical condition $x\in F_rC$ tests the iterated
reduced coproduct $\dbar^{[r+1]}\bar x$, where $\bar x$ denotes the
positive part of $x$. It permits cancellation among different
simplices.
\item In the bar construction $B_{\le r}A$ of an augmented
associative algebra $A$ we bound the number of bar positions
in a tensor $[a_1|\cdots|a_j]$ by $r$. A single $a_i$ can itself
be a long word when $A$ is a tensor algebra.
\end{itemize}
The inclusion $C_r\subseteq F_rC$ follows from
\eqref{c04:budget}. The difference of simplices in
Example~\ref{c04:cancellation} shows that this inclusion can be strict.

Write $\Omega D$ for the associative cobar
$\Omega_{\mathrm{ass}}D$ of Remark~\ref{found:milgram} when $D$
is a coalgebra. The notation $\Omega |K|$ still denotes a loop
space. On $\Omega D=T(s^{-1}\bar D)$, with $s^{-1}$ lowering
degree by one, the differential $d_\Omega$ is determined by
\begin{equation}\label{c10:cobar}
 d_\Omega(s^{-1}x)=-s^{-1}\partial x+
         \sum_{(x)}(-1)^{|x'|}(s^{-1}x')(s^{-1}x''),
 \qquad \dbar x=\sum_{(x)}x'\otimes x''.
\end{equation}
In particular $s^{-1}\Prim(D)$ is a subcomplex. If $D$ is graded
cocommutative then $\Omega D=U(\Lc D)$ by the formula for the Lie
cobar in Chapter~\ref{ch:09}. Over $\Q$, symmetrization identifies
the underlying complex of this enveloping algebra with the graded
symmetric coalgebra on $\Lc D$ by the Poincar\'e--Birkhoff--Witt
theorem. The summand of symmetric degree one is $\Lc D$.
Consequently the inclusion $\Lc D\to\Omega D$ induces an
injection in homology.

For the bar construction of an augmented associative algebra $A$,
put $BA=T^c(s\bar A)$ where $\bar A$ is the augmentation ideal.
A bar word $[a_1|\cdots|a_k]$ denotes the tensor of the suspended
elements $sa_i$. The coproduct cuts the list at each bar. The
differential acts within positions by $[a]\mapsto-[d_Aa]$ and
combines neighboring positions by
$[a|b]\mapsto(-1)^{|a|+1}[ab]$. In both rules moving past earlier
positions contributes the sign of their total suspended degree.
Thus $B_{\le r}A$ is a subcomplex. For example, the two-position
word $[a|b]$ has differential
\[
     -[d_Aa|b]+(-1)^{|a|}[a|d_Ab]+(-1)^{|a|+1}[ab].
\]
We shall apply these rules to $A=\Omega D$. Splitting a generator
of $\Omega D$ in \eqref{c10:cobar} puts two letters into a single
position. Multiplication in the bar combines two neighboring
positions into one with the opposite contribution when we sum
over all cuts.

The unit $\eta_D:D\to B\Omega D$ of the bar--cobar adjunction
sends $1$ to the empty word. For $x\in\bar D$, its component with
$j$ positions is
\[
     \sum [s^{-1}x_1|\cdots|s^{-1}x_j],
      \qquad \dbar^{[j]}x=\sum x_1\otimes\cdots\otimes x_j .
\]
The sums are locally finite in our $1$-reduced setting. On
$F_rD$ the sum stops at $r$. In particular, there is an actual
restriction
\[
               \eta_{C,r}:C_r\longrightarrow B_{\le r}\Omega C .
\]
An isomorphism on the homology of the two full objects would be
insufficient for the argument. We need this specific restriction
to induce an isomorphism, as well as control of primitive
boundaries.

\subsection{The two facts about simplicial chains}

We record precisely which results of Appendix~\ref{app:layerchapter}
will be used. Their proofs there work for every $1$-reduced Kan
complex. For $r\ge1$, Theorem~\ref{app:layers} gives
quasi-isomorphisms
\begin{equation}\label{c10:primitive-input}
        s^{-1}P_r\lhook\joinrel\longrightarrow\overline{\Omega C},
       \qquad
        \eta_{C,r}:C_r\longrightarrow B_{\le r}\Omega C .
\end{equation}
The first map takes each primitive to a single generator. Its
injectivity on homology will supply fillings of primitive
boundaries, and its surjectivity on homology will let us adjust
the fillings to respect a chosen map. One reason that both
claims hold is the calculation of the successive quotients
$C_r/C_{r-1}$ by the iterated cut into $r$ first-stage factors.

The second fact is a statement about graded coalgebras.
Proposition~\ref{app:cofree} gives coordinates
\[
  \gamma:T^c(P)\xrightarrow{\ \cong\ } C,\qquad
  \pi:C\longrightarrow P
\]
in which the coproduct cuts a word in two. Here $T^c(P)$ is the
direct sum of tensor powers, $\gamma$ is the identity on $P$,
and $\pi$ is projection onto one letter after applying
$\gamma^{-1}$. A tensor of letters in $P_{a_1},\ldots,P_{a_j}$
is assigned weight at most $a_1+\cdots+a_j$. The span of the
tensors of weight at most $r$, including the unit, maps onto
$C_r$. We will use the resulting formula for a graded coalgebra
map in Section~\ref{c10:rectify}. These coordinates describe the underlying graded coalgebra.
Both assertions in \eqref{c10:primitive-input} require separate
proofs using the differential.

It is useful to put the four bounds side by side. Each row has a
different test for membership at level $r$.

\begin{center}\small
\begin{tabularx}{\linewidth}{@{}lX@{}}
\toprule
Object & What the bound measures\\ \midrule
$C_r$ & Each simplex in the support has at most $r$ active intervals
in any consecutive cut.\\
$F_rC$ & The $(r+1)$-fold reduced diagonal of the entire chain vanishes.\\
$B_{\le r}\Omega C$ & Each bar has at most $r$ entries. The words
inside an entry can have arbitrary length.\\
$W_rT^c(P)$ & The sum of the assigned stage indices of the primitive
letters is at most $r$, extended by linear span.\\ \bottomrule
\end{tabularx}
\end{center}
The primitive in $P_2\setminus P_1$ of Example~\ref{c04:cancellation} has coradical
length one. Its one-letter tensor has least weight two, and its
image under the unit is a bar with just one entry. These three
calculations are consistent because they test different properties
of the same chain.

\section{What persistence detects}\label{c10:lower}

We first go from the geometry to a strict quotient. There are
two separate points. An equivalence of commutative models has
to be obtained from the associative cochains of $K$. And the
target model has to be a quotient of the minimal algebra.

For clarity about signs, one may pass from the ordinary simplicial
cochain differential $\alpha\mapsto\alpha\partial$ and its cup
product to the graded dual of Section~\ref{found:dual-conventions}
by the natural isomorphism
\begin{equation}\label{c10:signs}
  \alpha\longmapsto\epsilon_k\alpha,\qquad
  \epsilon_k=(-1)^{k(k+1)/2},\qquad |\alpha|=k.
\end{equation}
The identities $\epsilon_{k+1}=(-1)^{k+1}\epsilon_k$ and
$\epsilon_{k+l}=(-1)^{kl}\epsilon_k\epsilon_l$ account for the
dual differential and tensor pairing, respectively. This
isomorphism preserves the augmentation, all its ideal powers and
all maps induced by degree-zero chain maps. Thus we may use the
ordinary simplicial convention on the two cochain algebras in
the next proof and in Appendix~\ref{app:coherentchapter}.

\begin{lemma}\label{c10:model}
Suppose $S$ is a $1$-reduced graded cocommutative differential
graded coalgebra of finite type. If $S^\#$ and $C^\#$ are
quasi-isomorphic as augmented associative differential graded
algebras, then $S^\#$ and $\APL(K)$ are quasi-isomorphic as
augmented commutative differential graded algebras.
\end{lemma}

\begin{proof}
A zigzag of quasi-isomorphisms is allowed in both assertions.
The multiplicative comparison of Lemma~\ref{app:mixed} relates
the associative algebra $C^\#$ of rational cochains to
$\APL(K)$ by such a zigzag. The intermediate algebra supplies the multiplicative
maps needed here. Ordinary integration compares the complexes
but generally fails to preserve products.

The end algebras $S^\#$ and $\APL(K)$ are both commutative.
Pass to the augmentation ideals, which preserves the
quasi-isomorphisms since the units split off as complexes.
The comparison theorem of Campos, Petersen, Robert-Nicoud and
Wierstra \cite[Theorem~A]{CPRW} applies over $\Q$ to these
nonunital commutative algebras. It gives a zigzag of commutative
quasi-isomorphisms between them. Reattaching the units gives the
assertion.
\end{proof}

\begin{proposition}\label{c10:lower-prop}
Let $K$ model $X$. Suppose that $S\subseteq C_n$ is a graded
cocommutative differential graded subcoalgebra of finite type,
that $S\to C$ is a quasi-isomorphism and that \textup{(P)} holds.
Then $S^\#$ is a strict quotient model of $M_X$ with
$((S^\#)^+)^{n+1}=0$. In particular
$\hr(X)\le n$ whenever the first three disk conditions hold.
\end{proposition}

\begin{proof}
Take a nonzero primitive cycle $p\in S$. Let $r$ be its first
geometric length, so $p\in P_r$ and $p\notin C_{r-1}$. If
$s^{-1}p$ were a boundary in $\Omega C$, the first map of
\eqref{c10:primitive-input} would make it a boundary in
$s^{-1}P_r$. Hence $p$ would bound in $C_r$. This is excluded
by \textup{(P)}. Thus the desuspension of every nonzero primitive
cycle survives in $H(\Omega C)$.

Now let $q$ be any primitive of $S$. Its boundary $\partial q$
is a primitive cycle. Equation~\eqref{c10:cobar} makes
$s^{-1}\partial q$ a cobar boundary, whence $\partial q=0$ by
the preceding paragraph. The entire space of primitives consists
of cycles. We have proved injectivity of the composite
\[
 s^{-1}\Prim(S)\ \longrightarrow H(\Lc S)
       \longrightarrow H(\Omega S)\longrightarrow H(\Omega C).
\]
In particular $S$ is primitive-faithful.

The dual of the inclusion $S\to C$ is an augmented associative
quasi-isomorphism because vector space duality is exact over a
field. Lemma~\ref{c10:model} identifies $S^\#$ as a commutative
model of $X$. A minimal model of this algebra may therefore be
identified with $M_X$ up to isomorphism. By
Theorem~\ref{q:thm:recognition} the minimal model map onto $S^\#$
is surjective. Finally $S\subseteq C_n$ implies
$\dbar^{[n+1]}\bar S=0$ by the geometric length estimate. Duality
\eqref{q:eq:length-duality} gives the product bound. Under
\textup{(I)} and \textup{(Q)} the inclusion $S\to C$ is a
quasi-isomorphism by tensoring with $\Q$ and composing. This
proves the last assertion.
\end{proof}

The argument tested boundaries at the first stage of each
primitive. A primitive may die as an ordinary homology class of
$K$ and still pass this test. The difference is already present
in Example~\ref{q:ex:ordinary-boundary}, where an ordinary
boundary gives a nonzero Lie class.

\label{edit:N38}Proposition~\ref{c10:lower-prop}, applied to the rational space,
proves \textup{(ii)}~$\Rightarrow$~\textup{(i)} of
Theorem~\ref{c10:comparison}. Sections~\ref{c10:maps}--\ref{c10:stage-map}
take us from \textup{(i)} back to geometry, including the section
required for \textup{(iii)}.

\section{Choosing a map of cobar algebras}\label{c10:maps}

For the converse, the coalgebra $S$ is initially abstract. We
have an equivalence of models, and we want an actual injection
of differential graded coalgebras into the simplicial chains.
Between these two steps we shall choose a map of free associative
algebras. We explain this passage also for $K$ before rationalization,
since this gives the dimension bound of
Proposition~\ref{c10:dimension}.

We develop the tools in a different order from the one in which we shall use them.
Proposition~\ref{c10:rectification} will allow us to rectify a cobar map. In the
proof of Theorem~\ref{c10:agreement} we shall first choose that map together with
a section, and only then rectify it. The integral disks will be chosen around the
resulting copy of the rational core.

\subsection{An elementary lifting argument}

An augmented associative differential graded algebra is called
\emph{semi-free}\index{semi-free algebra} here if its underlying
graded algebra is a tensor algebra on generators in the
augmentation ideal that can be ordered in successive families
so that the differential of each generator uses only earlier
families. For instance, $\Omega C$ is semi-free. Order the
generators $s^{-1}x$ by the degree of $x$. The terms of
$\partial x$ have smaller degree, and so do both factors of
every reduced cut of $x$. The same holds for $\Omega S$.

For an augmented algebra $E$ put
\[
 \mathcal P E=\Q\oplus\bigl(\bar E\otimes\Q[t,dt]\bigr),\qquad
 |t|=0,\quad d t=dt,\quad d(dt)=0 .
\]
Here $\bar E$ is the augmentation ideal, $dt$ has the degree of
the differential, and $(dt)^2=0$. Use degree $-1$ in chains and
$+1$ in cochains. The endpoints $\mathrm{ev}_0,\mathrm{ev}_1$
send $t$ to $0,1$ respectively and $dt$ to zero.
The operator taking $t^kdt$ to
$t^{k+1}/(k+1)$ and $t^k$ to zero contracts polynomial forms to
their value at zero. Tensoring with the identity of $\bar E$
uses the usual graded sign. Thus inclusion of constants is a
quasi-isomorphism with either evaluation as left inverse.
An augmented algebra map into
$\mathcal P E$ is a \emph{polynomial homotopy} between its
endpoints.

\begin{lemma}\label{c10:lifting}
Let $T$ be semi-free and let $a:E\to D$ be a quasi-isomorphism of
augmented associative differential graded algebras over $\Q$.
For every augmented algebra map $k:T\to D$ commuting with
the differential there is such a map $l:T\to E$ with $al$
polynomially homotopic to $k$. If $k$ is a quasi-isomorphism,
so is $l$.
\end{lemma}

\begin{proof}
Consider the algebra
\[
 U=\{(e,\omega)\in E\times\mathcal P D\mid
                          a(e)=\mathrm{ev}_0\omega\}.
\]
Projection to $E$ is a quasi-isomorphism, since its kernel is
the contractible kernel of evaluation at zero. Both evaluations
on $\mathcal P D$ invert the inclusion of constants in homology.
Thus evaluation at one gives a map $b:U\to D$ inducing the same
homology isomorphism as $a$ after projection.
It is surjective on the underlying graded spaces, since a lift
of $y\in\bar D$ is $(0,y\otimes t)$ and the unit also lifts.

Lift $k$ along $b$ in the given order of generators. If the
lift $k'$ is already defined on the earlier families and $x$
is new, lift $k(x)$ to a homogeneous $v$ in the augmentation
ideal of $U$. The difference $dv-k'(dx)$ is a cycle in
$\ker b$, which is acyclic. Subtract from $v$ an element of
$\ker b$ whose differential is that difference. The resulting
value has the required differential and image. Extend freely.
This defines the lift on all generators, without changing
previous choices. Its two components give $l$ and the homotopy.
The last assertion follows on passing to homology.
\end{proof}

\subsection{Transposing on the finite side}

Let $S$ be a $1$-reduced coaugmented differential graded
coalgebra of finite type. We continue to work over $\Q$.
The degreewise finiteness of $\Omega S$ follows from positivity
of its generators. In degree $m$, words have at most $m$ letters
and only finitely many degree patterns are possible. The same
argument applies to $B\Omega S$. For
\[
             F=(B\Omega S)^\#,\qquad h=\eta_S^\#:F\to S^\#,
\]
we may therefore identify $F^\#$ with $B\Omega S$.
The chain groups of $C$ may be infinite dimensional even when
$H(C)$ has finite type, so we use biduality only on the $F$ side.

\begin{lemma}\label{c10:transposition}
Given an augmented associative differential graded algebra
quasi-isomorphism $m:F\to C^\#$, there exists an augmented
associative differential graded algebra quasi-isomorphism
$f:\Omega C\to\Omega S$ such that
\[
                         ((Bf)\eta_C)^\#=m .
\]
\end{lemma}

\begin{proof}
For $c\in C$ define $p(c)\in B\Omega S$ by
\[
                 \langle\alpha,p(c)\rangle
                    =\langle m(\alpha),c\rangle,\qquad \alpha\in F.
\]
This determines a unique element by finite type on the $S$
side. The formula gives $p^\#=m$. The chain map identity follows
by testing against each $\alpha$ and using the dual differential.
Testing the diagonal against $\alpha\otimes\beta$ amounts to
testing against the product $\alpha\beta$. Multiplicativity of
$m$ gives $\Delta p=(p\otimes p)\Delta$ since these tensor
functionals separate points. Unit and augmentation give the
counit and coaugmentation conditions. Finally $p$ is a
quasi-isomorphism since the vector space dual is exact and
detects isomorphisms.

Take the adjoint $f=\varepsilon_{\Omega S}\Omega p$, where
$\varepsilon$ is the bar--cobar counit. The source and target
of $p$ are $1$-reduced. Proposition~\ref{app:barcobar} therefore
gives a quasi-isomorphism on applying $\Omega$, and the counit
is a quasi-isomorphism for the connected algebra $\Omega S$.
The adjunction gives $(Bf)\eta_C=p$.
\end{proof}

\begin{corollary}\label{c10:gexists}
If $S^\#$ and $C^\#$ are equivalent by a zigzag of augmented
associative quasi-isomorphisms, there exists an augmented algebra
quasi-isomorphism $g:\Omega S\to\Omega C$.
\end{corollary}

\begin{proof}
The algebra $F$ is semi-free by the generator filtration in
Lemma~\ref{app:free}. Its generators are dual to suspended
nonempty words in $\Omega S$. Order them by the number of
letters in the word. At a fixed number, put cycles of the dual
linear differential before a complement. Dualizing a split in
$\Omega S$ lowers the number of letters, and dualizing a product
gives two shorter words. This is the required order.

By Proposition~\ref{app:barcobar}, $h$ is a quasi-isomorphism.
Starting with $h$, compose along each forward arrow of the zigzag
and use Lemma~\ref{c10:lifting} at each backward arrow. The result
is a quasi-isomorphism $m:F\to C^\#$. Apply
Lemma~\ref{c10:transposition} to obtain $f$. Finally lift
$\id_{\Omega S}$ up to homotopy through $f$ using
Lemma~\ref{c10:lifting} with $T=\Omega S$. This gives $g$.
\end{proof}

There is a reason to retain the choice of $g$. Different maps
that give the same answer on the homology of the full bars
could give different answers on the truncated bars. The next
construction will work with the particular $g$ supplied to it.

\section{Rectifying a map while preserving length}\label{c10:rectify}
\index{rectification!of cobar maps}

For an abstract coalgebra $S$ as above, the only lengths
specified in advance are the coradical lengths. Our goal is
to put each element of $F_rS$ into $C_r$. For a nonzero
homogeneous $c\in\bar S$, call the least $r$ with $c\in F_rS$
its \emph{coradical length}. We use
\eqref{q:eq:coproduct-filtration} and its iterates in the form
\begin{equation}\label{c10:sumweight}
 \dbar^{[k]}(F_rS\cap\bar S)\subseteq
 \sum_{\substack{a_i\ge1\\\sum a_i\le r}}
       (F_{a_1}S\cap\bar S)\otimes\cdots\otimes(F_{a_k}S\cap\bar S).
\end{equation}
The sum is a sum of subspaces. One need only choose bases
adapted to the filtration to write the tensor as a combination
of terms of the stated weights.

\label{edit:N39}In this proposition $g$ is a variable input. For the agreement
theorem we will first obtain $(g,\sigma)$ from
Proposition~\ref{app:coherent}, then rectify \emph{that} $g$,
and only then apply Proposition~\ref{c07:completion} to its
resulting core.

\begin{proposition}[Relative rectification]\label{c10:rectification}
Let $K$ be $1$-reduced and Kan. Let $S$ be a $1$-reduced
coaugmented graded cocommutative differential graded coalgebra
of finite type over $\Q$. Given an augmented differential graded
algebra map $g:\Omega S\to\Omega C$, there exist a differential
graded coalgebra map $\Phi:S\to C$ and a polynomial homotopy
$\mathcal H$ from $g$ to $\Omega\Phi$ with
\[
                         \Phi(F_rS)\subseteq C_r
                            \qquad(r\ge0).
\]
More generally, suppose a coaugmented subcoalgebra $E\subseteq S$
closed under the differential already has such a filtered map
$\Phi_E$ and $g|_{\Omega E}=\Omega\Phi_E$. Then $\Phi$ may be
chosen to extend $\Phi_E$, with $\mathcal H$ constant on
$\Omega E$.

If $g$ is a quasi-isomorphism, then $\Phi$ is a quasi-isomorphism
to $C$. If in addition $S$ is primitive-faithful, then $\Phi$
is injective.
\end{proposition}

\begin{proof}
We can take $E=\Q1$ for the first assertion. Choose a homogeneous
basis for $\bar E$ compatible with the coradical filtration and
extend it to a compatible basis of $\bar S$. This is possible
because the inclusion of $E$ reflects the vanishing of every
iterated cut, by injectivity of its tensor powers. Thus its
filtration is the induced one.

Work in order of increasing degree of elements of $\bar S$,
leaving all of $E$ fixed. All the reduced factors of a new $c$,
and also its boundary, are already treated. Consequently at
every step the portion treated so far, together with the unit,
is a differential graded subcoalgebra. At that step $\Phi$ is
a coalgebra map on this subcoalgebra and the second endpoint
of $\mathcal H$ is \emph{equal} to $\Omega\Phi$ on the cobar
algebra already constructed.

\paragraph{Continuing the homotopy provisionally.}
Let $c$ have degree $m$ and coradical length $r$. Put $v=s^{-1}c$
and $A=\Omega C$. We need a value $x\in\mathcal P A$ satisfying
\[
       \mathrm{ev}_0 x=g(v),\qquad d x=\mathcal H(d_\Omega v).
\]
The right-hand side is already known by \eqref{c10:cobar}.
Its difference from the differential of the constant $g(v)$
is a cycle in the acyclic kernel of evaluation at zero. Add a
chain with this boundary in the kernel to the constant.
This gives $x$. Let $y=\mathrm{ev}_1 x$. We have the strict
identity
\begin{equation}\label{c10:y}
                     d_\Omega y=(\Omega\Phi)(d_\Omega v).
\end{equation}
The element $y$ can be an arbitrary sum of words.

\paragraph{Prescribing every cut of the new chain.}
Write $p=\pi\Phi$ on the old subcoalgebra and provisionally put
$p(c)=0$. The value of the corresponding graded coalgebra map
on $c$ is
\begin{equation}\label{c10:psi}
             \Psi(c)=\sum_{k=2}^{r}
                     \gamma\bigl(p^{\otimes k}\dbar^{[k]}c\bigr).
\end{equation}
For $r=1$ this is the zero chain. To verify the formula,
apply $\gamma^{-1}$. The $k$-letter component of a coalgebra
map to the tensor coalgebra is recovered by making $k-1$ cuts
and projecting each factor to one letter. Conversely the sum
of these components has the desired coproduct, since cutting
after letter $a$ and before the last $b$ letters gives exactly
the component of bidegree $(a,b)$ of the prescribed coproduct.
This uses coassociativity of $S$. We obtain
\[
              \dbar\Psi(c)=(\Phi\otimes\Phi)\dbar c .
\]
By \eqref{c10:sumweight} and the weight bound for $\gamma$ and
$\pi$, the chain $\Psi(c)$ belongs to $C_r$.

\paragraph{Correcting the differential and the endpoint.}
Put
\[
                       \delta=\partial\Psi(c)-\Phi(\partial c).
\]
It is a cycle, since $\Phi$ commutes with $\partial$ on $\partial c$.
Both factors of each reduced cut of $c$ belong to earlier stages.
On them $\Phi\otimes\Phi$ commutes with the tensor differential,
so both terms of $\delta$ have reduced diagonal
$(\Phi\otimes\Phi)\dbar(\partial c)$. Hence $\delta$ is primitive.
As the differential preserves the filtration on $S$, we get
$\delta\in P_r$.

Consider the difference $u=s^{-1}\Psi(c)-y$ in $\bar A$.
The quadratic terms of \eqref{c10:cobar} agree by the prescribed
diagonal and \eqref{c10:y}. The linear terms give
\begin{equation}\label{c10:delta}
                         d_\Omega u=-s^{-1}\delta .
\end{equation}
By injectivity on homology of $s^{-1}P_r\to\bar A$ there is
$h_0\in P_r$ with $\partial h_0=\delta$. Now $u-s^{-1}h_0$
is a cycle. By surjectivity on homology of the \emph{same map}
there is a cycle $z\in P_r$ with
\[
                     u-s^{-1}h_0-s^{-1}z=d_\Omega b
                            \quad\text{for some }b\in\bar A .
\]
Set
\begin{equation}\label{c10:adjust}
 \Phi(c)=\Psi(c)-h_0-z,\qquad
             \mathcal H(v)=x+d(b\otimes t).
\end{equation}
The corrections $h_0,z$ are primitive, so every prescribed cut
is unchanged. The boundary of $\Phi(c)$ is $\Phi(\partial c)$
and the new value lies in $C_r$. The added term in the homotopy
has zero differential, with values zero and $d_\Omega b$ at
the two endpoints. The second endpoint is therefore
$y+d_\Omega b=s^{-1}\Phi(c)$, as required. The correction by
the cycle $z$ is essential to this last equality.

\paragraph{Completing the construction.}
For the next step update the one-letter projection to
$p(c)=-h_0-z$. This leaves it unchanged on all earlier elements.
Extend by linearity and extend the homotopy multiplicatively
on the free algebra. The choices in one degree are independent
of each other. Their union in all degrees gives the required
map and homotopy. In particular the equality of the endpoint
on $\Omega E$ has been retained throughout.

If $g$ is a quasi-isomorphism, so is $\Omega\Phi$, since the
endpoint maps on $\mathcal P A$ induce the same homology map.
Naturality of the full units gives
\[
                       (B\Omega\Phi)\eta_S=\eta_C\Phi .
\]
The units and $B\Omega\Phi$ are quasi-isomorphisms by
Proposition~\ref{app:barcobar}. Hence so is $\Phi$ with target
$C$.

Finally assume primitive faithfulness. The composite
\[
 s^{-1}\Prim(S)\longrightarrow H(\Lc S)\longrightarrow
 H(\Omega S)\xrightarrow{H(g)}H(\Omega C)
\]
is injective by faithfulness and the enveloping algebra
splitting. The same holds with $g$ replaced by $\Omega\Phi$.
Thus $\Phi$ is injective on primitives. If its kernel
were nonzero, take a homogeneous element of least degree in
it. Both factors of its reduced coproduct have lower degrees
where $\Phi$ is injective. Applying $\Phi\otimes\Phi$ gives
zero, so the reduced coproduct itself vanishes. This would
be a nonzero primitive in the kernel, a contradiction.
\end{proof}

\subsection{The first stage of an element of the new core}

At this point we have an injection with a length bound. We
must still check \textup{(P)} for the resulting chains. This
time we shall use the most refined nonzero cut of an element.

\begin{lemma}\label{c10:persist}
Assume $F_nS=S$, $S$ is primitive-faithful and $g$ is a
quasi-isomorphism in Proposition~\ref{c10:rectification}. Then
$S'=\Phi(S)\subseteq C_n$ satisfies \textup{(P)}. More precisely,
\[
                     S'\cap C_r=\Phi(F_rS),\qquad 0\le r\le n .
\]
\end{lemma}

\begin{proof}
One inclusion is the filtration bound on $\Phi$. If $\Phi(x)$
lies in $C_r$, its $(r+1)$-fold reduced cut vanishes. The tensor
power of $\Phi$ is injective, so that cut vanishes already on
$x$, giving the reverse inclusion.

Let $x$ be a nonzero element of $\bar S$ of first length $r$.
The preceding equality makes $r$ also the first length of
$\Phi(x)$. The cut $\dbar^{[r]}x$ is nonzero and by
\eqref{c10:sumweight} belongs to $\Prim(S)^{\otimes r}$.
The composite
\[
              \Prim(S)\xrightarrow{\Phi}P_1=\bar C_1
                                   \longrightarrow H(\bar C_1)
\]
is well defined on these cycles and is injective.
If $\Phi(p)$ bounds in $\bar C_1$, a filling there is itself
primitive. Desuspension would make $s^{-1}\Phi(p)$ a boundary
in $\Omega C$, which was excluded at the end of the proof of
Proposition~\ref{c10:rectification} for $p\ne0$.

Tensor this injection $r$ times. The K\"unneth theorem shows that
$\dbar^{[r]}\Phi(x)$ has nonzero class in
$H((\bar C_1)^{\otimes r})$. On the other hand the length
estimate gives a chain map
\[
                   \dbar^{[r]}:\bar C_r\to(\bar C_1)^{\otimes r}.
\]
If $\Phi(x)$ bounded in $\bar C_r$, its image would bound in
the target of this map. This contradiction proves persistence.
\end{proof}

As a consequence, any strict quotient $M_X\twoheadrightarrow D$
with $(D^+)^{n+1}=0$ gives a literal rational core in $C_n$, even
if $K$ represents the space before rationalization. To see this,
put $S=D^\#$. It is primitive-faithful by
Theorem~\ref{q:thm:recognition}, and $F_nS=S$. Since $D$ is
a commutative model of $X$, the comparison of
Lemma~\ref{app:mixed} relates $S^\#$ to $C^\#$ as associative
algebras. Apply Corollary~\ref{c10:gexists},
Proposition~\ref{c10:rectification} and Lemma~\ref{c10:persist}.
The image in $C_n$ has the required homology on passage to $C$.
This last qualification is important. In general the homology
of the whole stage is larger.

\section{The map to the stage itself}\label{c10:stage-map}
\index{disk projector!rational realization}

Assume $n\ge1$ and $F_nS=S$. We have the factorization
$\eta_{S,n}:S\to B_{\le n}\Omega S$ of the unit for $S$. For
an augmented algebra quasi-isomorphism $g:\Omega S\to\Omega C$
put
\begin{equation}\label{c10:eg}
\begin{aligned}
 e_g&=H(\eta_{C,n})^{-1}H\big((B_{\le n}g)\eta_{S,n}\big)
                    :H(S)\longrightarrow H(C_n),\\
 u_g&=H(i_n)e_g:H(S)\longrightarrow H(C).
\end{aligned}
\end{equation}
We invert only $H(\eta_{C,n})$, using \eqref{c10:primitive-input}.
The map $H(\eta_{S,n})$ is used in the forward direction.
Passing to the full bar gives
\begin{equation}\label{c10:ug}
                  H(\eta_C)u_g=H(Bg)H(\eta_S).
\end{equation}
The three maps other than $u_g$ are isomorphisms by
Proposition~\ref{app:barcobar}. Thus $u_g$ is invertible
and $e_g u_g^{-1}$ is a section of $H(i_n)$.

We can now see why the rectification used a homotopy through
\emph{algebra} maps. The differential of the truncated bar uses
multiplication, so applying the bar functor requires precisely this
compatibility.

\begin{lemma}\label{c10:bar-homotopy}
In the situation of Lemma~\ref{c10:persist}, let
$\Phi_n:S\to C_n$ be the rectified map with target restricted
to the stage. Then
\[
                     H(\Phi_n)=e_g,\qquad H(\Phi)=u_g .
\]
\end{lemma}

\begin{proof}
The constant inclusion $\Omega C\to\mathcal P(\Omega C)$ is a
quasi-isomorphism of augmented algebras. To check that $B_{\le n}$
preserves it, filter by bar length. On each successive quotient
the map is a tensor power of the map of suspended augmentation
ideals, a quasi-isomorphism by K\"unneth. The filtration is
finite, so convergence holds even in the presence of $dt$. After
applying $H(B_{\le n}(-))$, both evaluations invert the same
isomorphism and hence agree.
Apply them to the bar of $\mathcal H$ to obtain
\[
                   H(B_{\le n}g)=H(B_{\le n}\Omega\Phi).
\]
By naturality of the unit the following square commutes already
on chains.
\[
 \begin{tikzcd}[column sep=large]
 S \arrow[r,"\eta_{S,n}"] \arrow[d,"\Phi_n"']
         & B_{\le n}\Omega S \arrow[d,"B_{\le n}\Omega\Phi"] \\
 C_n \arrow[r,"\eta_{C,n}"'] & B_{\le n}\Omega C
 \end{tikzcd}
\]
Both ways around it use the same list of successive cuts
and the same $\Phi$ on each factor. Inverting the bottom map on
homology proves $H(\Phi_n)=e_g$. Compose with $H(i_n)$ for the
second identity.
\end{proof}

\subsection{Choosing the section and the algebra map together}

For a simply connected rational $K$ of finite type there is one
more input. We state it here in the form needed for the proof.
If $S$ is a $1$-reduced graded cocommutative differential graded
coalgebra of finite type with $F_nS=S$ and $S^\#$ equivalent to
$C^\#$ as an augmented associative algebra, then
Proposition~\ref{app:coherent} constructs \emph{together}
\[
 \begin{gathered}
   g:\Omega S\longrightarrow\Omega C
        \quad\text{an augmented algebra quasi-isomorphism},\\
   \sigma:|K|\longrightarrow |L_nK|
       \quad\text{with}\quad
   j_n\sigma\simeq\id,\qquad \sigma_{*,\Q}=e_gu_g^{-1}.
 \end{gathered}
\]
The choice of $g$ is part of the conclusion. Here is the idea
of the calculation in Appendix~\ref{app:coherentchapter}.
A form can be evaluated at ordered times along a sequence of
paths through consecutive blocks of a simplex. Allowing several
times on each path gives a bar for each neighboring pair of
blocks. In the commutative model, multiplication of all $n+1$
vertex values vanishes if every value is in the augmentation
ideal of $S^\#$. This is where the bound on $S$ gives a map out
of the quotient used to construct the section. With cochains
instead of forms, the paths through the blocks can be compared
to the original simplex. The comparison stays in $L_nK$ on
the part used to compute the section. The mixed algebra of
Lemma~\ref{app:mixed} compares the two calculations. The result
is precisely \eqref{c10:eg} with values in $H(C_n)$. The
rationality and finite type needed to realize the maps of
models follow from Lemma~\ref{c10:stage-rational}.

We choose the pair~$(g,\sigma)$ \emph{before} constructing the integral disks.

\begin{proof}[Proof of Theorem~\ref{c10:agreement}]
If $n=0$ the integral condition forces reduced homology to
vanish. Simple connectivity then gives the type of a point,
for which all assertions are immediate. Suppose $n\ge1$.
Use the given $S$ as an abstract coalgebra for the moment.
Its original inclusion into $C$ is a quasi-isomorphism by
\textup{(I)} and \textup{(Q)}. Thus $S^\#$ and $C^\#$ are
equivalent as augmented associative algebras. We have $F_nS=S$
by the geometric length bound. The proof of
Proposition~\ref{c10:lower-prop} through the injection on
primitives gives primitive faithfulness by \textup{(P)}.

\label{old:N39-proof}Choose the pair $(g,\sigma)$ of Proposition~\ref{app:coherent}.
\label{rev:applyrect}Apply Proposition~\ref{c10:rectification} to this $g$ and take
\[
                         S'=\Phi_n(S)\subseteq C_n .
\]
The map onto $S'$ is an isomorphism of differential graded
coalgebras, its composite into $C$ is a quasi-isomorphism, and
$S'$ satisfies \textup{(P)} by Lemma~\ref{c10:persist}.
Proposition~\ref{c07:completion} applies to this specific
subcoalgebra. It gives integral disks $A'$ satisfying
\textup{(I)} with $S'\subseteq A'\otimes\Q$ satisfying
\textup{(Q)}. The completion has left the map $\Phi_n$
unchanged.

Write $b:S\to A'\otimes\Q$ for the resulting factor of
$\Phi_n$ and $a:A'\otimes\Q\to C_n$ for inclusion. Then
$H(b)$ is invertible and $\Phi_n=ab$. By
Lemma~\ref{c10:bar-homotopy},
\begin{align*}
 \lambda_{A',L_nK}\otimes\Q
     &=H(a)H(i_na)^{-1}\\
     &=H(a)H(b)\bigl(H(i_na)H(b)\bigr)^{-1}\\
     &=e_g u_g^{-1}=\sigma_{*,\Q}.
\end{align*}
The middle line shows that integral completion preserves the splitting. By
Lemma~\ref{c10:stage-rational} and the observation following it,
the equality is integral. It yields
$(\sigma j_n)_*=P_{A',L_nK}$ by Theorem~\ref{c04:exact}.
\label{rev:stage-agreement}Thus $A',S'$ and $\sigma$ satisfy
Definition~\ref{c04:def} at the original stage $L_nK$.
\end{proof}

\begin{proof}[Proof of Theorem~\ref{c10:comparison}]
Let $K$ be a minimal Kan complex for $X_0$. If the first assertion
holds, use the dual of the strict quotient as the abstract
coalgebra $S$. By the construction after Lemma~\ref{c10:persist}
we obtain an embedded rational core $S'\subseteq C_n$ satisfying
\textup{(P)} and computing the homology of $C$. Integral completion
by Proposition~\ref{c07:completion} gives the second assertion.
Conversely the second assertion gives the first by
Proposition~\ref{c10:lower-prop} applied to $X_0$.

For the passage from the second assertion to the third use
Theorem~\ref{c10:agreement}. Conversely, if $\hg(X_0)\le n$,
Proposition~\ref{c04:monotone} gives an admissible pair and
section at $n$ itself. Forgetting the section gives the second
assertion by Definition~\ref{c04:def}. At zero the
equivalent assertions all say that $X_0$ is contractible.

Finally, if $\hg(X)\le n$, Theorem~\ref{c07:inequality}
gives the third assertion immediately. Taking the least $n$ and
using Proposition~\ref{found:strict-quotient} proves
\eqref{c10:formula}. The same argument with empty sets of
admissible lengths includes infinity.
\end{proof}

The simple connectivity assumption in the inequality cannot be
omitted even for a space with cyclic fundamental group. By
Proposition~\ref{c05:circle}, the values for $S^1$ and
$K(\Q,1)$ are $1$ and $2$. In particular, the passage from a
class in degree one to its successive divisions has a different
geometric cost from the divisions of Chapter~\ref{ch:07}.

\begin{remark}\label{c10:scope}
The arguments use rationalization in different ways.
Transport of all four conditions in Chapter~\ref{ch:07} was
accomplished by maps of spaces and integral chains. Constructing
a section from the first three conditions uses the
comparison of forms and cochains and the rational realization
theorem in Appendix~\ref{app:coherentchapter}. The identification of the
resulting number with $\hr(X)$ uses the recognition
theorem about the minimal source. All three arguments take
place on the stages of Definition~\ref{c04:def}.
\end{remark}

\section{A dimension estimate and three computations}\label{c10:examples}

We can also use the embedding of the rational core in the
chains of the original space. For a finite-dimensional CW model
the skeleton supplies
the integral disks around the image and gives control over
the section.

\begin{proposition}\label{c10:dimension}
Suppose $X$ is $(d-1)$-connected, $d\ge2$, and has a CW model
of dimension $D\ge d$. Assume rational finite type as before.
Then
\[
                      \hg(X)\le
                      \left\lfloor\frac{D+1}{d}\right\rfloor .
\]
\end{proposition}

\begin{proof}
Let $K$ be minimal and let $n$ be the integer on the right.
Every simplex through degree $D+1$ belongs to $L_nK$ by
Example~\ref{c05:sklength}. Put $E=C_*(K;\Z)$. In degrees
through $D$ let $A_j=E_j$. In degree $D+1$ choose the image of
an additive section of
\[
                 \partial:E_{D+1}\twoheadrightarrow B_D(E)
\]
and take zero thereafter. Such a section exists since $B_D(E)$
is a subgroup of a free abelian group and is therefore free.
The boundary on this last group $A_{D+1}$ is injective, and
we have kept all boundaries and cycles needed through degree
$D$. Since the ambient homology above $D$ vanishes, we have
\textup{(I)}. In every reduced cut of an element through degree
$D+1$ both factors have degree at most $D-1$, by $1$-reduction.
This proves strict closure under the diagonal.

To obtain the core, write $M=M_X$ and choose a complement $U$
to the cycles in $M^D$. Then
\[
                     I=U\oplus M^{>D}
\]
is a differential ideal. Products of $U$ with positive-degree
elements land in $M^{>D}$. The only cycles in $U$ are zero,
and every cycle of degree $D+1$ is the differential of an
element of $U$ since
$H^{D+1}(M)=0$ and $dU=dM^D$. In higher degrees the same
acyclicity follows from the cohomology bound. Thus $M/I$ is a
strict quotient model. Its positive degrees start at least
at $d$, since any first generator below $d$ in a simply
connected minimal algebra would give a nonzero cohomology
class below $d$. As its degrees end at $D$, its positive ideal
has $(n+1)$st power zero.

Apply the construction following Lemma~\ref{c10:persist} to
$(M/I)^\#$. The embedded core in $C_n$ is concentrated in degrees at most $D$, so it lies in $A\otimes\Q$. It satisfies \textup{(P)}.
Its map into $C$ and that of $A\otimes\Q$ are quasi-isomorphisms,
giving \textup{(Q)}. Finally $|L_nK|$ contains the $D$-skeleton
of $|K|$. Lemma~\ref{c05:skeleton} in dimension $D$ realizes
the particular section $\lambda_{A,L_nK}$ by a homotopy section.
The pair and this section give the required bound by
Definition~\ref{c04:def}.
\end{proof}

The extra degree $D+1$ occurs in the construction of $A$.
It allows us to retain all integral $D$-boundaries. The CW
dimension in the hypothesis is also used to realize a section.
That step uses the actual dimension of a CW representative.

\label{rev:dim}The estimate need not be sharp. For the four-cell
complex of Theorem~\ref{c05:gap} we have $d=4$ and $D=15$.
Proposition~\ref{c10:dimension} gives
$\lfloor(15+1)/4\rfloor=4$, whereas $\hg(X)=3$.
The distinction is visible in Example~\ref{c05:sklength}.
Realizing a splitting already available on the stage requires
only the $D$-skeleton in that argument, so
$\lfloor D/d\rfloor=3$ suffices. Here the disks are available
even at length two and pass to length three by inclusion
(Section~\ref{c05:gain}).

\begin{example}[Complex projective spaces]\label{c10:cp}
For $X=\CP^m$, $m\ge1$, the cohomology ring over $\Q$ is
$\Q[x]/(x^{m+1})$ with $|x|=2$. The nonzero product $x^m$
gives the lower bound $m$ for $\hg(X)$ and for $\hg(X_0)$.
By Proposition~\ref{c10:dimension} with $D=2m$ and $d=2$
we get
\[
                 \hg(\CP^m)=\hg((\CP^m)_0)=\hr(\CP^m)=m .
\]

We can see the cuts responsible for this length in the strict
quotient. A minimal model is
\[
              (\Lambda(x,y),d),\qquad
              |y|=2m+1,\quad dx=0,\quad dy=x^{m+1}.
\]
To verify this, represent the cohomology generator by a closed form
$\omega$ and choose a form $\theta$ with
$d\theta=\omega^{m+1}$. The assignments $x\mapsto\omega$ and
$y\mapsto\theta$ define a map to $\APL(X)$. Every element of
the displayed algebra is $a(x)+b(x)y$, with differential
$b(x)x^{m+1}$. Thus the cohomology is precisely the required
truncated polynomial algebra and the map is a quasi-isomorphism.
Projecting $y$ to zero and $x$ to its residue class gives a
surjective quasi-isomorphism onto that algebra.

In the dual let $c_i$ be the functional on $x^i$,
$0\le i\le m$. The unit is $c_0$ and
\[
       \dbar c_i=\sum_{a=1}^{i-1}c_a\otimes c_{i-a},
       \qquad \dbar^{[i]}c_i=c_1^{\otimes i}.
\]
For instance, when $m=3$ the chain representing $c_3$ must have
two cuts $c_1\otimes c_2+c_2\otimes c_1$ after embedding the
three classes. The two ways of cutting once more give the same
tensor $c_1\otimes c_1\otimes c_1$. The rectification produces
chains $z_i=\Phi(c_i)$ with these identities holding on chains,
and Lemma~\ref{c10:persist} forces $z_3$ to occur for the first
time at stage three. Each $z_i$ is a linear combination of
simplices, so the cut identities hold after summing their contributions.
\end{example}

\begin{example}[The section for a Moore space]\label{c10:moore}
Return to $M=M_p^d$ of Example~\ref{c07:moore}. The disks there
are $A=\Z1\oplus\Z a\oplus\Z b$, with $\partial b=pa$, and
$S=\Q1$. These give the first three conditions at length one.
Since $d+1<2d$, the first stage contains the $(d+1)$-skeleton.
The space has a CW model of dimension $d+1$, so
Lemma~\ref{c05:skeleton} realizes $\lambda_{A,L_1K}$. The
nonzero group $H_d(M;\Z)$ excludes length zero. It follows that
\[
                        \hg(M)=1,\qquad \hg(M_0)=0.
\]
When $d=2$, Proposition~\ref{c10:dimension} gives the bound two. The explicit disks save one stage.
\end{example}

\begin{example}[An arbitrarily large decrease]\label{c10:gap}
Fix $a\ge1$, a prime $p$ and an integer $d>a+1$. Let
\[
                  X=S^d\times(M_p^d)^a .
\]
Use the degree $d$ generator on $S^d$ and a nonzero degree $d$
class with coefficients in $\F_p$ on each Moore factor.
Their external product is nonzero by K\"unneth over $\F_p$.
The cup-length bound gives $\hg(X)\ge a+1$. The space is
$(d-1)$-connected and has a CW model of dimension
$D=(a+1)d+a$, so
\[
          \hg(X)\le\left\lfloor\frac{(a+1)d+a+1}{d}\right\rfloor
                    =a+1 .
\]
The projection to the sphere is a rational homology equivalence.
Thus $X_0\simeq S^d_0$ and $\hg(X_0)=1$ by the dimension bound
on $S^d$, Theorem~\ref{c07:inequality} and nonzero rational
cohomology in degree $d$. The decrease is exactly $a$. The
same product over $\F_p$ forces $\cat(X)\ge a+1$, so here
$\cat(X)=\hg(X)$.
\end{example}

\label{rev:independent}We have completed both comparisons on the
whole stage. Can one recover the disks from a single ordinary
simplicial subset $Y\subseteq L_nK$ and realize their projector
in $|Y|$? Theorem~\ref{c06:reading} answers this separate question
at the same length. If the rational space in
Theorem~\ref{c10:agreement} is noncontractible, its simple
connectivity forces some higher homotopy group to be nonzero. Then
Proposition~\ref{c06:preservation}\textup{(i)} even gives a
section $s$ with $i\circ s\simeq\sigma$, where
$i:|Y|\hookrightarrow|L_nK|$ and $\sigma$ is the section
constructed above. Readers interested in the Ganea map
can proceed directly to Chapter~\ref{ch:11}.
\chapterfinish
\chapter{Coding by a Single Simplicial Subset}\label{ch:06}

A witness at the stage $W=L_nK$ consists of integral disks, a
rational core and a homotopy section. Could we specify all this
by choosing just one ordinary simplicial subset $Y$ of $W$?
A difficulty appears even for one disk. Its support tells us
which cells remain after cancellation, but forgets the signed
list that gave the disk. We shall recover that list from the
faces of other simplices of the same length. In one construction
those faces even record a cyclic order on its terms.

\chaptergoal{Encode a witness at a fixed stage by a single
ordinary subset and realize the resulting projector in that
subset.}{The two existence conditions agree at each length.
\label{rev:T05}The construction preserves the prescribed integral
splitting except possibly at length one for an aspherical type.
In that case the disks and the section may have to be chosen
together.}

\section{The coding theorem}\label{c06:comparison}

Let $K$ be a reduced minimal Kan complex of the connected type
$X$ and write $G=\pi_1K$. Keep the notation of
Chapter~\ref{ch:04}. In particular $j_U:|U|\to|K|$ is induced
by inclusion. The reading rules in this chapter assign two
graded groups $A(Y),S(Y)$ to a subset $Y$ or reject the subset.
The rules use the inclusion in $K$. No marking, basis or
ordering of the simplices is supplied with $Y$, and $Y$ need
not be Kan.

\begin{theorem}[Coding by a single subset]\label{c06:reading}\label{rev:P2}
\index{coding theorem}\index{single-subset theorem}
\label{edit:N21}For $n\ge0$ the following are equivalent.
\begin{enumerate}
\item There exists a pointed simplicial subset $Y\subseteq W$ whose
readings $A(Y),S(Y)$ satisfy the strict inclusions
\eqref{c04:strict} and (I), (Q), (P), with a homotopy section
$s:|K|\to|Y|$ of $j_Y$ satisfying $s_*=\lambda_{A(Y),Y}$.
\item There exist strict subcoalgebras $A\subseteq C(W)$,
$S\subseteq A\otimes\Q$ satisfying (I), (Q), (P), and a homotopy
section $\sigma:|K|\to|W|$ of $j_W$ satisfying
$\sigma_*=\lambda_{A,W}$.
\end{enumerate}
\end{theorem}

To pass from \textup{(i)} to \textup{(ii)}, let
$i:|Y|\hookrightarrow|W|$ be the inclusion. The same disks work in
$W$ by Proposition~\ref{c04:monotone}. Put $\sigma=i\circ s$.
Then $j_W\sigma=j_Ys\simeq\id$, and \eqref{c04:natural} gives
\[
 \sigma_*=i_*s_*=i_*\lambda_{A(Y),Y}=\lambda_{A(Y),W}.
\]
In the reverse direction we start with a particular $\sigma$.
Can we recover its homotopy class in $|W|$, or at least its
action on integral homology?

\GPReserve*{13\baselineskip}
\begin{proposition}[What the coding preserves]\label{c06:preservation}
Given the data of Theorem~\ref{c06:reading}\textup{(ii)}, write
$i:|Y|\hookrightarrow|W|$ for the inclusion to be constructed
in part \textup{(i)} of that theorem.
\begin{enumerate}
\item If some $\pi_dK$ with $d\ge2$ is nonzero, we can arrange
$i\circ s\simeq\sigma$. Consequently
$i_*\lambda_{A(Y),Y}=\sigma_*$ over $\Z$.
\item If $K$ is aspherical and $n\ge2$, we can arrange
$i_*\lambda_{A(Y),Y}=\sigma_*$ over $\Z$.
\item If $K$ is aspherical and $n=1$, we can choose the disks and
the section together so that $s_*=\lambda_{A(Y),Y}$. The given
splitting $\sigma_*$ need not be attainable by this reading.
\item At $n=0$ both assertions force the point, with its unique
splitting.
\end{enumerate}
\end{proposition}

These conclusions distinguish the projector in $Y$ from the
splitting in $W$. In every case Theorem~\ref{c04:exact} gives
$(s\circ j_Y)_*=P_{A(Y),Y}$ on integral homology. The extra
question is whether the inclusion carries this choice of lift
of each class to the originally prescribed lift.

\begin{corollary}[Independence of the coding conventions]
\label{c06:monotone}\label{c06:independence}
The inequality $\hg(X)\le n$ is equivalent to either assertion
of Theorem~\ref{c06:reading}. The value of $\hg$ is independent
of the numerical conventions of Table~\ref{c06:conventions}.
Any two choices for which the construction works give the same
set of admissible lengths, including when that set is empty.
\end{corollary}
\begin{proof}
Assertion (ii) is the condition of Definition~\ref{c04:def}
at $n$. By Proposition~\ref{c04:monotone} it holds exactly at
the lengths at least $\hg(X)$. Apply the coding theorem separately
for each choice of conventions. Both readings give precisely this
same set of lengths. A particular $Y$ can change with the choice.
\end{proof}

For instance, one may replace the enumeration of finite sequences
below by any fixed bijective enumeration. One can also replace the
one~hundred squares by $2^u-28$ squares with $u\ge7$, taking
$h=2^u s$ throughout, including in the decoding of $s$.
The two margins still have width $14s$ and more than $64$ squares
remain available before any exclusions. These changes preserve
the properties used in the proof. Arbitrary changes to the
reading rule need not do so.

\subsection{Words of cells}\label{c04:words}
In each reading we adjoin the unit to both groups. In the
rules using words, a finite cyclic list of signed nondegenerate
$m$-simplices, $m>0$, contributes the disk
\[
                     \sum_{j=1}^k\varepsilon_j[\sigma_j],
                \qquad \varepsilon_j\in\{+1,-1\}.
\]
Such a word is \emph{cyclically reduced} if there are no consecutive
occurrences of the same simplex with opposite signs, including
across the last and first positions. All words contribute to the
integral generators of $A(Y)$. The cyclically reduced words contribute
to the rational generators of $S(Y)$. For instance, for distinct
cells $x,y$ of the same dimension, the two words
\[
                 (+x,+x,-y),\qquad (+x,+x,+x,-x,-y)
\]
give the same integral disk. Only the first contributes a rational
generator. In Example~\ref{c06:example} we shall recover these
very words from two circuits of faces, before evaluating their sums
in a free abelian group.

\subsection{The order of the reading rules}\label{c04:order}
Read the rows in order.\label{edit:N14} The first row settles the
point case. In the remaining rows, dimension counts nondegenerate
simplices and may be infinite.

\begin{center}
\begingroup
\small
\renewcommand{\arraystretch}{1.15}
\begin{tabularx}{\linewidth}{@{}>{\raggedright\arraybackslash}p{.39\linewidth}
                              >{\raggedright\arraybackslash}X@{}}
\toprule
\textbf{Input at level $n$} & \textbf{Which rule to use}\\
\midrule
$n=0$ or $Y$ is a point &
Use the two units. At level zero only the point is available.\\
\addlinespace
(i) All edges of $K$ are degenerate &
Use the circuits of Section~\ref{c06:cycles}.\\
\addlinespace
(ii) Some edge of $K$ is nondegenerate and $\dim Y>n$ &
Read the maximal simplices as in Section~\ref{c06:edges}.\\
\addlinespace
(iii) Some edge of $K$ is nondegenerate and $\dim Y\leq n$ &
Try the direct rule of Section~\ref{c04:low}.
Check \eqref{c04:strict} and (I), (Q), (P).
If this fails and $n\geq2$, use the missing incidences
of Section~\ref{c06:graph}.\\
\bottomrule
\end{tabularx}
\endgroup
\end{center}
In case (ii) the index $d$ of the first nonzero higher homotopy group
exists. As we check in Section~\ref{c06:minimality}, an
aspherical minimal $K$ is a group nerve. Its $n$th stage has
dimension at most $n$ by \eqref{c04:sk}. In case (iii) the direct rule
has priority because (I) for $A=C(Y)$ already forces the effect of
any homotopy section on homology.

If the last applicable rule fails, discard $Y$. Once the
disks have been read, test (R) with the lifts they determine.
Failure of (R) rules out this $Y$ altogether. The only object to
choose at the prescribed length is the subset $Y$.

\subsection{The proof in outline}\label{c06:outline}
It remains to construct $Y$ and its section from the data in
\textup{(ii)}. We first dispose of the case of a point.
At length zero a section through a point forces a contractible
type, whose minimal complex is the point. Conversely the point
works at every length. For the rest of the proof take $n\ge1$
and $K\ne *$.

For an aspherical type we shall remove selected top simplices
and read the disks from the missing incidences
(Section~\ref{c06:graph}). In the presence of higher homotopy
we first learn to read maximal simplices
(Sections~\ref{c06:cycles} and \ref{c06:edges}). We then reserve
some faces, move the pair by integral primitive corrections, and
construct the maximal simplices around it. The two technical
constructions appear in Appendix~\ref{app:read}.
Table~\ref{c06:conventions} collects the conventions for use
alongside the proof.

\GPReserve*{12\baselineskip}
\subsection{Consequences of minimality}\label{c06:minimality}
There is exactly one edge in each class of $G$. The ordered list of
consecutive edges defines a map $p:K\to BG$, since a triangle identifies
the class of its long edge with the product of the other two.
It is a Kan fibration. In dimension one we choose the specified edge.
In higher dimensions a horn filler in $K$ has the prescribed image
since the nerve of a group has unique horn fillers in those dimensions.

Given a fillable boundary of a simplex of dimension $e\ge2$, choose
one filling. Classes of fillings relative to the boundary then
correspond to elements of $\pi_eK$, with the first vertex as basepoint.
The disk of the chosen filling contracts its boundary to that
vertex, and gluing another disk to the reversed reference disk
represents the difference class. The inverse operation pinches off
a sphere in the disk. Equivalently, transport along this contraction
in the restriction fibration of based mapping spaces takes the fiber
of the given boundary to the fiber of the constant boundary.
Minimality gives a unique simplex in each class. By induction on
the faces, in dimensions below the first nonzero higher group a
simplex is completely determined by its consecutive edges. Existence
follows by filling their path, using the anodyne inclusion of the
spine in the simplex \cite{GoerssJardine}. In particular an aspherical minimal
$K$ is isomorphic to $BG$.

\begin{lemma}\label{c06:first}
If Theorem~\ref{c06:reading}\textup{(ii)} holds at $n=1$, the group $G$ is free of
finite rank.
\end{lemma}
\begin{proof}
Each triangle of $L_1K$ has a constant consecutive edge. Its long
edge agrees with the other edge by minimality. Thus the relators from
the triangles are trivial, and $\pi_1|L_1K|$ is free on the nonconstant
edges. The section embeds $G$ in this free group. Such a subgroup
is free, since it is the fundamental group of a covering graph.
By (I) and (Q), $H_1(K;\Q)$ is finite dimensional, so a free basis
of $G$ is finite.
\end{proof}

\subsection{Preparing a list of words}\label{c06:prepare}
Start with the two words of Section~\ref{c04:words}.
\label{edit:N22}For distinct $x,y$,
\[
             (+x,+x,-y),\qquad (+x,+x,+x,-x,-y)
\]
both give $2[x]-[y]$. In the longer word the third and fourth
positions cancel. Only the shorter word is cyclically reduced.
Example~\ref{c06:example} will show these two words as circuits.

Suppose a strict pair $A,S$ is already supported on a subset $B$.
We describe once how to specify both graded groups by signed words
of cells in $B$. Every $A_m$ is a subgroup of a free abelian group
and is free. For each positive-degree basis element write its integral
coefficients as repetitions with signs. Insert two successive
occurrences of one of its cells with opposite signs. This insertion
leaves the integral disk unchanged and excludes this word from the
cyclically reduced words of Section~\ref{c04:words}.

In each positive degree choose a rational basis of $S_m$ and multiply
each vector by a nonzero integer so it belongs to $A_m$.
Group the occurrences of each cell with their common sign. This time
the word is cyclically reduced. The resulting words generate exactly
$A$ and $S$ by the two readings, with units adjoined.
When we need to include the whole of $B$, for every other positive
cell $x$ of $B$ include
\[
                         (+x,-x,+x,-x).
\]
This word represents zero in the integral group and is skipped in the reading of the core.
We may include these zero words for every cell. Their use will let
a section pass through a subset larger than the support of the disks.

These lists guide the construction of $Y$. The reading rule will
recover the words from the incidences in $Y$ itself.

\section{Missing incidences in a nerve}\label{c06:graph}
\index{nerve of a group!missing incidences}

We start the proof with case \textup{(iii)} of
Section~\ref{c04:order}.\label{edit:N23} In a group nerve the $n$th
stage has dimension at most $n$. The direct rule has priority.
Here is the second rule in this case, available only if the direct
test fails and $n\ge2$. Its purpose is to specify the words by
varying which top cells occur while keeping every lower cell.

Form a directed graph whose vertices are the nondegenerate edges
of $Y$. Include an arrow $g\to h$ exactly when $Y$ has no
$n$-simplex with consecutive edges
\[
                \underbrace{g,\ldots,g}_{n-1},h .
\]
This only uses the simplices of $Y$. Let $D$ be the vertices with
a loop. Impose the following requirements.
\begin{enumerate}
\item Vertices outside $D$ have no outgoing arrows. On $D$, ignore
the loops. The remaining graph induced on $D$ must be a disjoint
union of directed simple finite cycles, each of length at least three.
\item For each vertex of $D$ count its distinct successors outside
$D$. If there is one, read that successor as a letter. If there
are two, read a plus sign. If there are three, read a minus sign.
Reject all other counts.
\item Each cycle contains a sign. Between one sign and the next
there must be a positive even number $2m$ of letters, with the
same $m$ throughout the cycle. Pair successive letters starting
after the sign. For $(a,b)$ require a unique triangle in $Y$ with
consecutive edges $a,b$ and read its middle face. This must be a
nondegenerate edge. The $m$ resulting edges must be the consecutive
edges of a unique $m$-simplex of $Y$. Use that simplex as the cell
with the sign under consideration.
\end{enumerate}
This gives one cyclic word per cycle. The two groups are now those
of Section~\ref{c04:words}. For example, if the counts going around
a cycle are $2,1,1,3,1,1$ and the letters are $a,b,c,d$ in this
order, the word gives the difference of the edges $ab$ and $cd$ in
a nerve. At a sign position only the number of outside successors
matters.

\subsection{The cells that may be removed}\label{c06:removal}

Suppose the second assertion of Theorem~\ref{c06:reading} holds for
$K=BG$. If $n=1$, use Lemma~\ref{c06:first} and take the bouquet
of the edges of a free basis. Its inclusion is an equivalence,
since both spaces are aspherical with the same fundamental group.
The direct rule gives all edges of this bouquet as rational
generators. The inverse homotopy equivalence gives the required
section. This simultaneous choice explains the exception in
Proposition~\ref{c06:preservation}\textup{(iii)}.

\begin{example}[A splitting that cannot be retained]\label{c06:exception}
Take $G=\Z$ written additively and $n=1$. In the bouquet $W$
on all nonzero integers use the primitive cycle $x=[2]-[1]$.
With the unit it generates a strict integral subcoalgebra $A$.
Its image in $H_1(B\Z;\Z)$ is the positive generator, so (I)
holds. Its rationalization gives (Q) and (P), since there are no
positive boundaries in $W$. The loop that traverses $[2]$ and
then $[1]$ backwards gives, via $|B\Z|\simeq S^1$, a section
whose effect on the positive generator is $x$.
At this length only the direct rule applies to a nontrivial
subset. For (I) its graph must have exactly one edge, labeled
$1$ or $-1$. Its image in $H_1(W;\Z)$ cannot contain $x$, since
the nonzero integers label a free basis there. This proves the
necessity of the reservation for this rule.
\end{example}

For $n\ge2$ we can assume $G$ infinite. A nontrivial finite
group contains a subgroup of prime order $p$. Pulling the associated
covering back to $|W|$ gives a space of dimension at most $n$ which
dominates the classifying space of that subgroup. To see the
domination, lift the section and its homotopy to the pullback along
the covering. This contradicts the nonvanishing of the mod $p$
cohomology of the cyclic group in arbitrarily high degrees. For
example the periodic free resolution alternates multiplication by
$g-1$ and $1+g+\cdots+g^{p-1}$ for a generator $g$. The two kernels
are the respective images by inspection of the coefficients and both
maps on trivial mod $p$ cochains are zero.

Write $\kappa=|G|$. We will keep all the cells whose first letter
belongs to a set $O\subseteq G\setminus\{1\}$. We need both $O$ and
its complement $R_0$ in $G\setminus\{1\}$ to have cardinal $\kappa$.
Include in $O$ all the first letters of the support of $S_n$, a finite
set by (Q). We can also require that every finite system
\begin{equation}\label{c06:many}
                a_i u^{\varepsilon_i}b_i\in O,\qquad
                  a_i,b_i\in G,\quad\varepsilon_i=\pm1,
\end{equation}
have $\kappa$ solutions $u$. Enumerate these systems, each repeated
$\kappa$ times, in the initial ordinal of cardinality $\kappa$. At
each step fewer than $\kappa$ elements have been used. Each expression
in $u$ is a bijection, so we can choose a fresh $u$ whose images
avoid the identity and the elements already reserved for $R_0$. Put
the images in $O$, then reserve a new element for $R_0$. Complete
the partition after the recursion. The argument also applies when $\kappa$ is singular. In particular, by imposing $u,u^{-1}x\in O$ we
can write every $x$ as $ab$ with $a,b\in O$.

Temporarily remove all top cells of the form
$[g\mid\cdots\mid g\mid h]$ with $n-1$ copies of $g$, $g\in R_0$
and $h\ne1$. Call the resulting subset $Y_0$. Before choosing which
cells to put back, we must ensure that $Y_0$ carries strict disks.
This is the integral step of the argument.

\begin{proposition}\label{c06:nerve}
There is a strict pair $A',S$ in $C(Y_0)$ satisfying (I), (Q), (P)
with the same rational core and the same integral cycles of degree
$n$ as the original pair in $C(W)$.
\end{proposition}
\begin{proof}
In this proof write $C_i=C_i(BG;\Z)$, indexed by degree.
Let $F$ be the finite set consisting of the support of $S_{n-1}$
and all prefixes and suffixes of length $n-1$ in the support of
$S_n$. Put
\[
 \begin{aligned}
 T&=A_n\cap S_n,& B_0&=A_{n-1}\cap\Z F,\\
 U&=B_0\oplus \Z\{w\mid w\text{ an }(n-1)\text{-cell outside }F\}.
 \end{aligned}
\]
Intersections with rational groups are taken in rational chains.
Then $T\otimes\Q=S_n$, $S_{n-1}\subseteq B_0\otimes\Q$ and
$\partial T\subseteq B_0$. Put $A'_i=C_i$ below $n-1$ and
$A'_{n-1}=U$. These groups admit the cuts of $T$. In fact
$A_{n-1}/B_0$ embeds in $C_{n-1}/\Z F$, so it is free, and we
may split off $B_0$ in $A_{n-1}$. In the bidegrees $(1,n-1)$
and $(n-1,1)$ the factor of degree $n-1$ projects to zero
modulo $\Z F$. If $n=2$, both projections vanish separately,
and the splitting shows that the cut lies in $B_0\otimes B_0$.

\smallskip
\noindent\emph{Saturation over the integers.}
The subgroup of boundaries we must fill is $R=U\cap\partial C_n$.
We claim that
\begin{equation}\label{c06:saturation}
                         R\cap\partial S_n=\partial T .
\end{equation}
An element $b$ on the left is supported on $F$ since it
belongs to $S_{n-1}$. Thus $b\in B_0\subseteq A_{n-1}$.
By (I) it is $\partial a$ for $a\in A_n$. Write also
$b=\partial s$ for $s\in S_n$. By (Q) the cycle $a-s$ belongs
to $S_n$. Surjectivity on homology gives this assertion on
cycles because $A$ has no degree $n+1$ boundaries into degree $n$.
Hence $a\in T$, and the reverse inclusion is immediate.
The equality shows that $\partial T$ is saturated in $R$, meaning
that an element of $R$ with a nonzero multiple in $\partial T$
already belongs to $\partial T$. To see that it is a direct summand,
choose a basis of the free group $R$. The finitely generated group $\partial T$ lies
in a finite basis summand of $R$, where saturation suffices by
the elementary divisor theorem.

\smallskip
\noindent\emph{Lower degrees.}
Every $(n-1)$-word is congruent modulo $\partial C_n$ to a chain
outside $F$. Replace its first letter $g$ by $u,u^{-1}g$ and
expand the boundary. The face $d_1$ is the original word and
every other face begins with $u$ or $u^{-1}g$. Avoiding finitely
many values suffices. This includes $n=2$, with
$\partial[u\mid u^{-1}g]=[u^{-1}g]-[g]+[u]$.
Consequently $U+\partial C_n=C_{n-1}$, which also gives
$\partial U=\partial C_{n-1}$.

\smallskip
\noindent\emph{Filling elements of $R$ when $n\ge3$.}
We can replace each $n$-word by a chain with the same boundary,
supported in $Y_0$, all of whose prefixes and suffixes of length
$n-1$ avoid $F$. Expand the boundary of
\[
            [g_1\mid u\mid u^{-1}g_2\mid g_3\mid\cdots\mid g_n].
\]
The face $d_2$ is the original word. In each other face, each of
the prefix and suffix contains a letter varying bijectively with
$u$, so finitely many exclusions suffice for $F$. For $d_0,d_1$
require $u,g_1u\in O$. For $d_i$, $i\ge3$, the first two letters
are $g_1,u$ and we require them to differ. Thus among the surviving faces only $d_2$ could belong to the removed cells. These choices
are possible by \eqref{c06:many}. Since the square of the boundary
is zero, the remaining faces with appropriate signs give the required
replacement. Applied to any filling of $b\in R$, it gives a
filling with all cuts in the prescribed lower groups.

\smallskip
\noindent\emph{Filling elements of $R$ when $n=2$.}
First eliminate each occurrence of $[g]$ in $F$ from $b$ by adding
the boundary of $[u\mid u^{-1}g]$ times its coefficient. Choose
$u\in O$ with both letters outside $F$. The new chain $b'$ is a
boundary in $BG$ supported outside $F$.

Let $V\subseteq BG$ consist of the simplices whose nondegenerate
edges avoid $F$ and whose nondegenerate triangular faces belong
to $Y_0$. The inclusion $V\to BG$ is a weak equivalence. To see
this, consider the inverse image in the homogeneous nerve $EG$,
whose simplices are lists $(v_0,\ldots,v_l)$. Any finite simplicial
subcomplex of this inverse image can be coned by prefixing one common
vertex $v$. Require $v^{-1}v_i\in O$ for all the old vertices and
exclude the finitely many choices putting a new edge in $F$ or
making it the identity. Every new triangle has first letter in
$O$. Prefixing is compatible with all the old faces and repetitions.
The resulting cone contracts the inclusion after realization. Since
a compact sphere in a CW complex lies in a finite subcomplex, the
inverse image is weakly contractible. The comparison of the two
coverings with group $G$ proves the assertion.

Now $b'$ bounds already in $V$ by injectivity in first homology.
The triangles in that filling and the triangles used to eliminate
the edges of $F$ have consecutive edges outside $F$. Subtracting
the latter with their coefficients gives a filling in $Y_0$ with
cut in $U\otimes U$.

\smallskip
\noindent\emph{Assembly.}
Write $R=\partial T\oplus R'$ and lift a basis of $R'$ by the
fillings just obtained. The group $J$ they generate maps
isomorphically to $R'$ under $\partial$. Put $A'_n=T\oplus J$
and take zero above $n$. It follows that $\partial A'_n=R$, and
the cycles in $A'_n$ are the cycles of $T$. These are exactly
the cycles of $A_n$, again by (Q) and the absence of a degree
$n+1$ group in $A$. This proves (I) together with the calculation
in lower degrees. Now $S\subseteq A'\otimes\Q$ and both rational
inclusions into $C_\Q(BG)$ are quasi-isomorphisms, giving (Q).
The core is unchanged, so (P) remains true.
\end{proof}

\subsection{Restoring cells and realizing the section}\label{c06:restore}
The preparation in Section~\ref{c06:prepare} applied to $A',S$
requires at most $\kappa$ occurrences, since every chain has finite
support and each positive degree has at most $\kappa$ cells. For each
cell $[x_1\mid\cdots\mid x_m]$ write $x_j=a_jb_j$ with
$a_j,b_j\in O$. After its sign place the letters
$a_1,b_1,\ldots,a_m,b_m$. For each position of every word take a
fresh vertex in $R_0$, all distinct. Give these vertices loops and
join them cyclically by arrows in the required order. At a letter
position add one arrow to the specified letter in $O$. At a sign
position add arrows to two or three distinct elements of $O$
as prescribed by the sign. Each cycle has length at least three.

Restore every removed $n$-cell except those corresponding to these
arrows, including the loops. The new subset $Y$ contains all the
cells of $Y_0$. Every triangle multiplying a letter pair is available
since its first letter belongs to $O$, even when $n=2$. Uniqueness
of a simplex of given word in the nerve ensures that the incidence
rule recovers $A',S$. The order of construction is significant.
We formed the strict pair in $Y_0$ before specifying
which cells to restore.

For each missing top cell $[g_1\mid\cdots\mid g_n]$ choose $u$ with
$u,ug_1\in O$ and prefix $u$. In the resulting $(n+1)$-simplex
every face except $d_0$ lies in $Y$. A topological retraction onto
that horn, restricted to the face $d_0$, fills its boundary in
$|Y|$. The filling is homotopic to the original face relative to
its boundary in $|BG|$. These maps agree on the entire lower
skeleton. Thus they give
\[
        t:|W|\longrightarrow |Y|,\qquad ti=\id,\qquad
               j_Yt\simeq j_W\quad\text{relative to }|Y|.
\]
In degrees below $n$, $j_W$ induces an isomorphism, and so does
$j_Y$ since $i_*$ is split injective and $(j_Y)_*t_*=(j_W)_*$.
In degree $n$ the integral cycles of our original pair and of the
new pair coincide and already lie in $Y_0$. The retraction fixes
their classes. Above $n$ the homology of $BG$ vanishes by (I).
It follows that
\[
 t_*\lambda_{A,W}=\lambda_{A',Y},\qquad
 i_*\lambda_{A',Y}=\lambda_{A,W}.
\]
If the direct rule takes priority in $Y$, it gives the same
splitting by uniqueness since $j_Y$ then induces an isomorphism.
Taking $s=t\circ\sigma$ proves the theorem and the preservation
claim in the aspherical case.

\section{Circuits of maximal simplices}\label{c06:cycles}
\index{maximal simplex}\index{circuit of faces}

We now treat cases \textup{(i)} and \textup{(ii)} of
Section~\ref{c04:order}. Both use a nonzero higher homotopy group.
Put
\[
           d=\min\{j\ge2\mid\pi_jK\ne0\},\qquad M=\pi_dK .
\]
Here one can construct simplices of very large dimension at fixed
length. We specify the reading rules first, so that the properties
needed of the construction will be explicit.

What must the large indices accomplish?\label{edit:N24}
The faces must tell us which occurrence of a cell we are looking at,
which occurrences belong to the same word and what signs to give
them. The first rule uses a circuit to supply this information.
The second will use ordered lists of positions when the edges of
$K$ vary.

In each of the two rules for this case, require $Y$ to be generated
by its vertex and its positive-dimensional maximal simplices. A
\emph{maximal simplex} is a nondegenerate simplex which is a face
of no nondegenerate simplex of larger dimension in $Y$. Require
each such positive simplex $\tau$ of dimension $N$ to have length
$n$ and a unique partition into $n+1$ nonempty constant blocks.
Read from its dimension
\begin{equation}\label{c06:dimension}
  h=2^{\lfloor\log_2(N/(2n))\rfloor},\qquad s=h/128,\qquad
  m'=N-2nh .
\end{equation}
Require $s$ to be a positive integer. At separation $i$ take the
last $h$ positions on the left and the first $h$ on the right.
Call the lists $U_i,V_i$. They must all exist and be pairwise
disjoint. Removing them leaves a face of dimension $m'$, called
the \emph{center}. Each list is numbered from one.

\GPReserve*{12\baselineskip}
\subsection{The rule in the absence of nonconstant edges}
\label{c06:simple}
This is case \textup{(i)} of Section~\ref{c04:order}. All edges are
constant, so $G=1$. Require $m'=m\ge2$ and the center to be
nondegenerate.
We will use two further faces of $\tau$. Retain positions
$14s+1,\ldots,15s$ in each of $U_1,V_1$ and take the face on
their union. Denote it by $l(\tau)$. The next $s$ positions in each
list give $r(\tau)$. Thus even when $\tau$ is large the rule looks
at just three specified faces.

For each center dimension $m$, draw one edge per maximal simplex
from $l(\tau)$ to $r(\tau)$, identifying vertices by equality of
simplices. Require the underlying unoriented graph to be a disjoint
union of finite circles. Loops and two-edge circles are allowed, with
a loop contributing two incidences at its vertex. Traversing one
circle gives the centers in cyclic order, with a plus sign when
traversal agrees with the direction of the edge and a minus sign
otherwise. Reversing the traversal reverses all signs and the order.
The generated groups are unchanged. Apply the word rule of
Section~\ref{c04:words}.

\GPReserve{18\baselineskip}
\begin{example}\label{c06:example}
Each arrow represents one maximal simplex. Its letter is the center
obtained by restriction. Start at the top vertex and traverse each
circuit clockwise. An arrow along the traversal contributes a plus
sign, an arrow against it a minus sign.
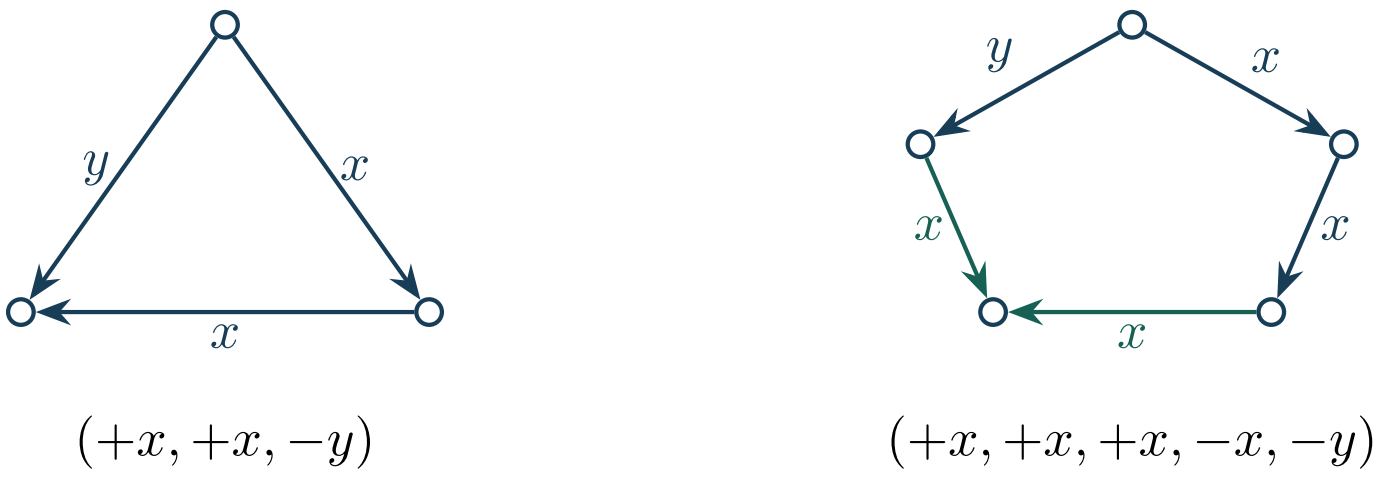
\begin{center}
\begin{tikzpicture}[x=1cm,y=1cm,thick,>=Stealth,
  face/.style={circle,draw=gpblue,fill=white,inner sep=1.7pt},
  lab/.style={font=\small,inner sep=2pt}]
\node[face] (a) at (-3,1.1) {};
\node[face] (b) at (-1.65,-.8) {};
\node[face] (c) at (-4.35,-.8) {};
\draw[->,gpblue] (a)--node[lab,right] {$x$}(b);
\draw[->,gpblue] (b)--node[lab,below] {$x$}(c);
\draw[->,gpblue] (a)--node[lab,left] {$y$}(c);
\node[face] (d) at (3,1.1) {};
\node[face] (e) at (4.4,.31) {};
\node[face] (f) at (3.92,-.8) {};
\node[face] (g) at (2.08,-.8) {};
\node[face] (h) at (1.6,.31) {};
\draw[->,gpblue] (d)--node[lab,above right] {$x$}(e);
\draw[->,gpblue] (e)--node[lab,right] {$x$}(f);
\draw[->,gpgreen] (f)--node[lab,below] {$x$}(g);
\draw[->,gpgreen] (h)--node[lab,left] {$x$}(g);
\draw[->,gpblue] (d)--node[lab,above left] {$y$}(h);
\node[font=\small] at (-3,-1.66) {$(+x,+x,-y)$};
\node[font=\small] at (3,-1.66) {$(+x,+x,+x,-x,-y)$};
\end{tikzpicture}
\end{center}
For $x\ne y$ the triangle gives $2[x]-[y]$ in both groups.
In the pentagon the third and fourth terms have opposite signs.
These two terms leave the integral disk unchanged but exclude the
word from the rational generators. We have recovered exactly the
two lists of Section~\ref{c04:words} from faces alone.
\end{example}

\section{Reading when the edges vary}\label{c06:edges}
This is case \textup{(ii)} of Section~\ref{c04:order}. Some edge is
nondegenerate and $\dim Y>n$. For $G\ne1$ the two side faces used in
the previous section may
be unsuitable. Each has an edge from the first block to the second.
Equality of side faces around a circle would force this edge to be
the same throughout the circle. The centers one wants to add need
not have this property.

Here is a rule that separates the order of the occurrences from the
edge classes. It applies for every cardinality of $G$. For a countable simplicial set the
first alternative in the rule is enough for the construction.

\subsection{The data of an occurrence}\label{c06:occurrence}
Retain the common requirements of Section~\ref{c06:cycles} preceding
Section~\ref{c06:simple}. Require $s=2^q$, $q\ge1$, and $0\le m'<s$.
The consecutive edges across the $n$ separations form a tuple
$(g_1,\ldots,g_n)$ of elements of $G$, including possible identities.
Call these the jumps. A maximal simplex with $m'=m\ge1$ has an
ordinary role, and its center must be nondegenerate. A maximal simplex
with $m'=0$ has an auxiliary role and contributes no positive cell.

In the preceding drawing the arrows already supplied positions,
grouping and signs. We now recover those same three pieces of
information using an integer read from each maximal simplex.

Fix the following enumeration of finite sequences of nonnegative
integers, starting with number zero. Order them by length plus sum,
then by length, then lexicographically. For the maximal simplex read
the sequence whose number is $\nu_2(q)$, the exponent of two in
$q$. Every sequence is available at arbitrarily large sizes, since
the integers with a prescribed exponent of two are unbounded. This
convention is the same for all spaces.

One of the alternatives below can also require the value of a face
in $\pi_eK$ for $e\ge d$. Use a face on one row of $U_1$ and
$e$ columns of $V_1$. Its boundary must agree with that of the
degeneracy of $g_1$ repeating the final vertex. Glue the face to
this reference simplex with reversed orientation, based at the
first vertex. The difference class is the required value. The
reference specifies the origin even when the edge varies. Using the first vertex throughout avoids choosing paths.
The positions are as follows.
\begin{itemize}
\item If $e=d$, take row $14s+1$ and columns $14s+1,\ldots,14s+d$,
with $s>d$.
\item If $e>d$, take row $4$ and columns $4,8,\ldots,4e$, with
$4e<14s$.
\end{itemize}

\subsection{Grouping the occurrences}\label{c06:grouping}
The sequence read from $q$ begins with
$(m,k,\varepsilon_1,\ldots,\varepsilon_k)$, where $m,k\ge1$ and
$0,1$ represent the signs $+,-$, respectively. Next comes an
integer from $\{0,1,2\}$ and the common parameters specified below.
All simplices with this same initial data form one family. The last
two entries are a position $r$ in the word, $1\le r\le k$, and a
role $j$. Role $j=0$ requires an ordinary simplex with $m'=m$.
A role $1\le j\le n$ requires an auxiliary simplex with $m'=0$.
The sequence must have exactly the entries prescribed by its rule.

\begin{description}[leftmargin=4em,labelwidth=3.4em]
\item[Rule 0.] The common parameter is a nonnegative integer.
Require precisely one ordinary simplex at each position and no
auxiliaries. Read one word per family.
\item[Rule 1.] The common parameter is $e\ge d$. No auxiliaries
are allowed. Group by the value in $\pi_eK$ read on the face above.
For each value present require exactly one ordinary simplex at each
position. Read one word for that value.
\item[Rule 2.] Require $n\ge2$. The parameter is either $e=0$
followed by $k$ nonnegative integers $a_1,\ldots,a_k$, or $e\ge d$.
In the first case the additional value at position $r$ is $a_r$.
In the second it is the value read in $\pi_eK$ on each simplex.

For each first jump $g$ occurring on an auxiliary simplex of this
family require exactly one auxiliary simplex with that first jump
for every pair $(r,j)$ with $1\le r\le k$ and $1\le j\le n$.
Its jumps must be
\[
                     (g,h_{rj},1,\ldots,1).
\]
At fixed $r$ these $n$ auxiliaries must agree on their additional
value. Look for exactly one ordinary simplex at position $r$ with
that value and with jumps $(h_{r1},\ldots,h_{rn})$. This gives
one word per $g$. Every ordinary simplex must be used at least
once. It may occur in more than one word.
\end{description}
As before, use the signs and the ordinary centers to obtain the
two groups. A failure of any requirement disqualifies this reading.
In the last rule, the auxiliary simplices allow arbitrarily many
words to use the same cell with the same tuple of jumps. All their
information is recovered by restrictions of the given simplices and
the dimension formula.

\subsection{Numerical conventions and their uses}\label{c06:constants}

The first part of the table specifies how a proposed subset is
read. The second records choices made only when proving existence.
In particular, the tests on $Y$ never ask for a cocycle on the
universal cover.

\begingroup
\small
\setlength{\tabcolsep}{4pt}
\renewcommand{\arraystretch}{1.07}
\setlength{\LTpost}{2pt plus 3pt minus 1pt}
\begin{longtable}{@{}L{.30\linewidth}L{.18\linewidth}L{.465\linewidth}@{}}
\caption{Conventions for coding at fixed length}\label{c06:conventions}\\
\toprule
\textbf{Convention} & \textbf{Used in} & \textbf{Required property}\\
\midrule
\endfirsthead
\multicolumn{3}{@{}l}{\textit{Table~\thetable\ continued}}\\[10pt]
\toprule
\textbf{Convention} & \textbf{Used in} & \textbf{Required property}\\
\midrule
\endhead
\bottomrule
\endfoot
\multicolumn{3}{@{}l}{\textbf{Reading from the subset}}\\*
\addlinespace[2pt]
$1,2,3$ successors,\newline $2m$ letters per sign &
\S\ref{c06:graph} &
Distinguish letters and both signs. Two letters give one
edge. Each cycle has at least three positions.\\
\addlinespace[2pt]
$h=2^{\lfloor\log_2(N/(2n))\rfloor}$,\newline
$s=h/128$,\newline $m'=N-2nh$ &
\S\ref{c06:cycles}, \S\ref{c06:finish} &
Removing $2n$ lists leaves the center.
Taking $0\le m'<s$ gives $h\le N/(2n)<2h$ and recovers $h$.\\
\addlinespace[2pt]
$14s+1$ to $15s$,\newline $15s+1$ to $16s$ &
\S\ref{c06:simple}, Lemma~\ref{ar:sides} &
Two disjoint, independently adjustable squares with the
same residues modulo four give the two ends of an arrow.\\
\addlinespace[2pt]
$s=2^q$, $q\ge1$,\newline index $\nu_2(q)$ starting at zero &
\S\ref{c06:occurrence}, \S\ref{c06:glueedges} &
One sequence per index. Each index $v$ occurs at unbounded
$q=2^v(2j+1)$, so the size can meet all other bounds.\\
\addlinespace[2pt]
$0,1$ for signs,\newline rules $0,1,2$,\newline roles $0$ and $1,\ldots,n$ &
\S\ref{c06:grouping} &
Ordinary centers have $m'\ge1$. Rule 2 needs $n\ge2$.
Each auxiliary ($m'=0$) records one of $n$ jumps.\\
\addlinespace[2pt]
$e=d$, row $14s+1$,\newline columns $14s+1$ to $14s+d$, $s>d$ &
\S\ref{c06:occurrence}, Prop.~\ref{ar:realization} &
One entry on this face of the first square varies with coefficient $\pm1$.\\
\addlinespace[2pt]
$e>d$, row $4$,\newline columns $4,8,\ldots,4e$,\newline $4e<14s$ &
\S\ref{c06:occurrence}, Prop.~\ref{ar:realization} &
All these indices are zero modulo four in a margin, so the
profile restricts to zero and the higher filling may vary.\\
\midrule
\multicolumn{3}{@{}l}{\textbf{Choices in the existence proof}}\\*
\addlinespace[2pt]
One size per $m$ or per complete sequence &
\S\ref{c06:gluecircuits}, \S\ref{c06:glueedges} &
At the same size all constructed simplices have the same
dimension. Distinct sizes give incomparable simplices.\\
\addlinespace[2pt]
One canceling pair,\newline four terms for a zero word &
\S\ref{c06:prepare}, \S\ref{c06:gluecircuits} &
Exclude a word from the core. A zero word must avoid two
opposite signs alone on the same center.\\
\addlinespace[2pt]
$0\ne b\in M$,\newline $a=4d+12$,\newline $s\ge s_0\ge12d+40$ &
\S\ref{c06:reserve}, \S\ref{ar:profiles} &
Trimming $a$ removes an overlap of one and preserves phase
modulo four. The margin $14s-a$ leaves room for $d+1$ indices
and all residues.\\
\addlinespace[2pt]
$H=h$ or $h-2a$,\newline rows $H-2,H$,\newline column $1$ &
Lemma~\ref{ar:tests} &
The entries are $b,0$. For the mixed difference use rows
$1,2$ and columns $H-1,H$. Both changes reverse parity.\\
\addlinespace[2pt]
$128s=14s+100s+14s$,\newline two ones per row and column in a square &
\S\ref{ar:profiles}, \S\ref{ar:antichain} &
Each square gives a $2s$-cycle. In the first two, permute
rows and allow one exception per square. Two arrays lose at
most four rows and columns each.\\
\addlinespace[2pt]
$3+3+1=7$,\newline $4\cdot7=28$,\newline $2(28+4)=64<100$ &
\S\ref{ar:antichain} &
The periodic terms and row constants bound the rank.
Sparsity bounds its support. At least one cycle remains
intact.\\
\addlinespace[2pt]
$d+1\le k\le s-2$,\newline or row $4$, columns
$8,12,\ldots,4(e+1)$ &
Lemma~\ref{ar:sides} &
In local square indices leave room for earlier and later
tests, or avoid the two ones in row $4$ and take
$s\ge4(e+1)$.\\
\addlinespace[2pt]
Last block $L=d$ or $2d+4$, threshold $m_0$ &
\S\ref{ar:edges}, \S\ref{ar:higher}, \S\ref{ar:finish} &
Take $d$ for $\pi_1$ and finite groups. Allow $2d+4$
if higher groups require disjoint active intervals.
Increase $s_0$ until $h-2a>\max(L,m_0+1)$.\\
\addlinespace[2pt]
$t$ larger than the finite comparison count &
\S\ref{ar:higher} &
Each forbidden equality excludes at most $1/t$ of a
finite product.\\
\addlinespace[2pt]
$c>0$ in \eqref{ar:growth} &
\S\ref{ar:finish} &
For large $m$ the increment for $|G_d|$ exceeds $cm$.
Then $2^{-cm}$ absorbs every polynomial.\\
\end{longtable}
\endgroup

\section{A relative cocycle and a subset for the disks}\label{c06:relative}

We now construct the simplices needed for these rules. There are two
problems. The extra maximal simplices must be distinguishable even
after taking all their faces. Also, if some cells are set aside
for this purpose, we must still have a place for the original disks
and the section. The same cocycle construction will deal with both.

Two results of Appendix~\ref{app:read} will be needed in reverse
order.\label{edit:N25} In Section~\ref{c06:displacement},
Lemma~\ref{ar:rank} supplies enough primitive boundaries to move the
integral disks while retaining their cuts. In
Section~\ref{c06:finish}, Proposition~\ref{ar:realization} produces
the maximal simplices with the prescribed faces. After these two
steps the argument of Section~\ref{c06:end} recovers the section
in the resulting subset.

\subsection{Working over the universal cover}\label{c06:cocycle}
The pullback $\widetilde K=K\times_{BG}EG$ is the universal cover,
and is $(d-1)$-connected. Write $\widetilde p$ for its projection
to $EG$. Identify $\pi_d\widetilde K$ with $M$ using the vertex
above the identity. Choose a normalized $M$-valued cocycle $z$
representing the Hurewicz identification $H_d(\widetilde K)\to M$
by the universal coefficient theorem. We regard it as a map to the
simplicial group $K(M,d)$ of normalized $d$-cocycles on simplices.
Recall that its only nonzero homotopy group is $M$ in degree $d$.
Its normalized Moore group is zero below $d$, equals $M$
in degree $d$, and vanishes above $d$ since a cocycle zero on all
but possibly one face is then zero by the cocycle identity or by
restriction to the $d$-faces. The Moore complex computes homotopy
groups for simplicial abelian groups \cite{GoerssJardine}.

\begin{lemma}\label{c06:fib}
The map
\[
      (\widetilde p,z):\widetilde K\longrightarrow EG\times K(M,d)
\]
is a Kan fibration with $d$-connected fiber.
\end{lemma}
\begin{proof}
First lift a horn over $EG$ using the fibration $\widetilde p$.
In dimension $d$ change the filling relative to its whole boundary
by the required element of $M$. The change in $z$ is its evaluation
on the difference sphere, hence precisely the prescribed element.
All edges are unchanged. In dimension $d+1$ the missing value is
determined by the cocycle equation. Above that dimension all
$d$-faces are already specified, and below $d$ there is no value to
adjust. The map induces an isomorphism on $\pi_d$ and the homotopy
sequence gives the asserted connectivity.
\end{proof}

For every word $w$ of edges choose a simplex $b(w)$ over $w$,
compatible with restrictions to intervals and with degeneracies.
First suppress the identity letters, restoring them afterwards by
repeating vertices. For a word without identity letters of length
at least two, prescribe the two extreme facets by induction. They
agree on their intersection and form a contractible union. Lift
along $p$ over the prescribed word, starting with the unique edges
in degree one. This gives the desired choice.
\label{rev:T06}No compatibility with arbitrary inner faces is asserted.

Lift a simplex $\sigma$ with word $w$ starting at the identity, and
put
\begin{equation}\label{c06:coordinate}
              c_\sigma=z(\widetilde\sigma)-z(\widetilde{b(w)}).
\end{equation}
This is an ordinary cocycle on the domain simplex. Although $z$
need not be equivariant for the deck action, the difference
\eqref{c06:coordinate} transforms exactly by the action on $M$.
The pullback of $z$ by a deck transformation and its transform
by the induced automorphism of $M$ represent the same cohomology
class. They differ by $\delta u$, with $u$ of degree $d-1$.
The two simplices in \eqref{c06:coordinate} have identical lifted
$(d-1)$-faces by minimality in the lower dimensions. Their evaluations
on $\delta u$ therefore cancel.

\label{rev:action}To make the change of basepoint explicit, use the homogeneous
nerve with left deck action. If a lift starts over $g$ instead
of $1$, its difference cochain is $g_*c_\sigma$. On an interval
starting after a prefix of product $g$ we thus obtain
\[
        c_{\sigma|_{\rm interval}}
              =(g^{-1})_*\,c_\sigma|_{\rm interval}.
\]
Here the restricted reference is the reference of the restricted
word. Repeating a vertex simply pulls the difference cochain back.
In particular $c_\sigma$ vanishes on each constant block.

There is one further restriction we will use. Select two nonempty
lists of vertices, each in a constant block, even if entire blocks
between them are omitted. Within each of those blocks all letters
are identities. In $b(w)$ they were inserted by repetition, so on
the selected lists $b(w)$ repeats the endpoints of a single edge.
That edge has the product of the intervening letters as its class.
Minimality makes it the actual joining edge of $\sigma$ as well.
Consequently the restricted reference is again the one required
on these two lists. If the first selected row lifts over $g$, then
all the rows lift over $g$, and restriction followed by
$(g^{-1})_*$ gives exactly the local difference on the pair.
Changing the first selected row inside this block keeps $g$
fixed. Hence all evaluations in a comparison, including the four
terms of a mixed difference, undergo the same automorphism. This
explains why the tests work for an arbitrary $G$-action. In
particular they do not require an invariant nonzero element of $M$.

\subsection{Reserving faces}\label{c06:reserve}
Here are the properties of the finite arrays proved in
Appendix~\ref{app:read}, Section~\ref{ar:profiles}. Fix $0\ne b\in M$,
let $a=4d+12$, and use all powers of two $s\ge s_0$, with
$s_0\ge12d+40$. The threshold may be increased. For each such $s$
there are specified cocycles called profiles on two ordered lists
of $h=128s$ vertices each. Their interior profiles omit $a$ positions
at either end of each list. The following tests hold for full and
interior profiles alike.
\begin{enumerate}
\item Each vertex has a nonzero evaluation against $d$ vertices of
the opposite list. Two neighbors in a list are distinguished by
evaluation against the same $d$ opposite vertices.
\item There exists a nonzero evaluation containing both the last row and the
first column.
\item One evaluation has nonzero mixed difference when one argument
ranges over the first two rows and another over the last two
columns. Here a mixed difference is the difference of the two
row differences at the two choices of column.
\end{enumerate}
In a simplex of $W$, consider lists
\[
           U_1<V_1\le U_2<V_2\le\cdots\le U_n<V_n
\]
of width $h-2a$ each, separately constant. The weak inequality
permits just the sharing of an endpoint. Require an interior profile
on each pair $(U_i,V_i)$ and, for $n>1$, on $(U_1,V_n)$. Read each
profile locally by comparing to the degeneracy of the joining edge
as above. Call such a collection a configuration. Let $B$ consist
of the simplices of $W$ having no such configuration at any of the
allowed sizes.

Each consecutive pair requires a separation, since its restriction
is nonconstant. The intervals containing those pairs have disjoint
interiors, so every partition into $n+1$ constant blocks has one
separation for each pair. It must separate the two lists. Otherwise
the first column lies with all the rows, or the last row lies with
all the columns, contradicting the first test. Here only the constancy
of each list and the local comparison to the joining edge are needed.
In particular the additional test on the outer pair is made in
blocks zero and $n$.

A degeneracy projection cannot identify two neighbors within one
of these lists by the first test, or the facing endpoints of a
pair by the second. All remaining possible identifications are
allowed by the weak inequalities. A configuration in a face is
already a configuration in the original simplex. Thus $B$ is a
simplicial subset. It contains $L_{n-1}K$ and, on increasing $s_0$,
any prescribed finite-dimensional skeleton of $W$. It also contains
every simplex with a partition into $n+1$ constant blocks whose
last block has at most a prescribed number of vertices, since
that block would have to contain $V_n$.

\section{Preserving the space and the strict cuts}\label{c06:preserve}

\begin{lemma}\label{c06:weak}
The inclusion $B\to W$ is a weak equivalence.
\end{lemma}
\begin{proof}
For $T=B,W$ use the resolution $\mathcal E_n(T)$ of
Lemma~\ref{appl:projection}. Its projection to $T$ is a weak
equivalence. In the filtration of Section~\ref{appl:blocks}, the
multisimplicial sets $\mathcal Z_q(T)$ for $q<n$ agree because
$L_{n-1}K\subseteq B$. The attachments along cofibrations therefore
reduce the problem to the comparison of the last diagonals
$Z_n(B)\to Z_n(W)$.

Fix the jumps $(g_1,\ldots,g_n)$ between successive blocks. These
are preserved by the operators internal to the blocks.
On this summand \eqref{c06:coordinate} is multisimplicial, since
the reference repeats the same simplex $b(g_1,\ldots,g_n)$ for
every choice of block sizes. Its values are the $d$-cocycles
zero on each block. On the diagonal, the map to this group of
cocycles is a Kan fibration. A horn of dimension $j\ge1$
omitting index $l$ prescribes the faces obtained by simultaneously
deleting position $k$ in every block, for each $k\ne l$, together
with the constant blocks. The union of the indicated large faces is
a cone with vertex $(0,l)$. Each block meets it in a nonempty cone
with vertex $(i,l)$, and the blocks are disjoint. The prescribed
union is contractible. Lift using Lemma~\ref{c06:fib} with the
specified lifted vertices and with the required cocycle added to
that of the reference. Descending to $K$ supplies the filler.

By the alignment of the separations, $\mathcal Z_n(B)$ is precisely
the inverse image of the cocycles avoiding the configurations in
the indicated blocks. The aligned sublists of an individual block
are automatically constant. Their joining edge is determined by
the jumps. The local comparison against its degeneracy is exactly
the restriction of $c_\sigma$ transported to the left list,
and this transport too is fixed by the jumps. We show that including this allowed locus in all the
cocycles is a weak equivalence.

For each domain simplex $\Delta$ and its blocks $B_i$ we have
$H^d(\Delta,\coprod_i\Delta[B_i];M)=0$, since $d\ge2$ and
each block is contractible. Thus the relative coboundary from
$(d-1)$-cochains zero on the blocks surjects onto these cocycles.
Compare the cochains with allowed coboundary to all cochains.
Insert a new vertex first in block zero and extend the cochain
by zero on every face using that vertex. A new configuration
would have to start with it. Its evaluation against $d$ columns
of the next block vanishes, including the term omitting the new
vertex, since the cochain is zero on that next block. This
contradicts the first test. Thus insertion works on both sets
of cochains. In the first simplicial direction it is an extra
degeneracy augmented toward forgetting the entire first block.
Write $u$ for insertion. Its identities are $d_0u=\id$,
$d_{i+1}u=u d_i$, $s_{i+1}u=u s_i$ and $s_0u=uu$, using indices
internal to block zero. At the augmented degree the exclusion is
vacuous, and insertion from that degree works because a configuration
needs more than one row. Thus for each fixed tuple of the other
degrees the inclusion of the two cochain spaces induces an
equivalence in the first direction. Both augmentations contract
to the same discrete set, and the inclusion commutes with them.

\label{rev:cochains}Take the diagonal of the remaining $n$ directions,
leaving block zero separate. At bidegree $(p,j)$ the resulting
bisimplicial sets have block indices $(p,j,\ldots,j)$. For every
fixed $j$ the preceding contraction applies in $p$. By
Theorem~\ref{c03:diagonal} the map on the diagonal is a weak
equivalence. Its degree $j$ is precisely the desired comparison
on all $n+1$ blocks at index $j$. This argument also identifies
the corresponding iterated realizations.

Finally on the diagonals the same simplicial group $J=\ker\delta$
acts freely by translation on the two cochain spaces. Its orbits
are exactly the respective cocycle spaces. To pass to orbits,
use the bisimplicial nerve of the action with terms $J_i^k\times T_i$
for a cochain space $T$. At fixed $i$ each orbit is a contractible
groupoid with one arrow between any two objects. At fixed $k$ the
comparison is a product of the cochain equivalence with copies of
$J$. The diagonal comparison proves the claim on orbits. Pulling
back along the Kan fibration above preserves this weak equivalence
\cite{GoerssJardine}. This completes the argument at each tuple of jumps and
hence on all of $B$.
\end{proof}

\subsection{Primitive representatives}\label{c06:reps}
Write $C(r)=C(L_rK)$ and $P_r=\Prim C(r)$ in positive degrees.
A primitive chain $x$ is one for which $\bar\Delta x=0$.
Put $P_B=P_n\cap C(B)$. In the following proof primitivity is
integral. This will matter when we split a map of free groups.

\begin{lemma}\label{c06:primitive}
The inclusion induces an isomorphism of integral complexes
\[
                 P_n/P_B \ \longrightarrow\ C(n)/C(B).
\]
\end{lemma}
\begin{proof}
Use the interval-compatible concatenation $\gamma$ of
Lemma~\ref{appl:choice}. We specify extra data for that lemma.
Prescribe the concatenated word of edges. Let $q_j$ be the order map onto
the interval of the $j$th simplex $\sigma_j$, collapsing earlier
vertices to its first vertex and later ones to its last vertex.
Let $T_j$ be transport from the coordinates at its first vertex
to the coordinates at the first vertex of the entire list. Prescribe
\[
       c_{\gamma(\sigma_1,\ldots,\sigma_t)}
                       =\sum_j T_j q_j^*c_{\sigma_j}.
\]
The formula respects restrictions to intervals by the composition
rule for transport. Letters missed by an interval have zero
contribution. It also respects vertex repetitions.

For one letter the formula returns its own cocycle. For several
letters add $z$ of the lifted reference to this formula, keeping
the prescribed vertices in $EG$. The resulting target for
Lemma~\ref{c06:fib} restricts to the targets for the first and
last facets. For the last facet the first vertex is unchanged.
For the first facet the shift to the new initial vertex multiplies
all difference terms by the same transport, as in
Section~\ref{c06:cocycle}. Thus the two already chosen facets,
lifted at the corresponding vertices, give exactly the required
restrictions. Their union includes by a trivial cofibration, so
the lifting clause of Lemma~\ref{appl:choice} applies. In particular
$\gamma$ is additive in length on simplices and gives a multilinear
operation on normalized chains.

Suppose there are at least two positive-length letters of total
length at most $n$. We claim that the result belongs to $B$.
Otherwise consider the outer lists $U_1,V_n$ of a configuration
and use the partition formed by merging the constant blocks at
the joints. The local comparisons in Section~\ref{c06:reserve}
are restrictions of \eqref{c06:coordinate} up to a common
automorphism on each pair. If a joint lies from the second row
to the penultimate column inclusive, every $q_j$ identifies the
first two rows or the last two columns. Every summand then has
zero mixed difference, contrary to the third test. Thus one letter
covers this entire interval. The other projections take at most
two values on the configuration and have zero contribution in
degree $d\ge2$. Each consecutive pair has a nonzero evaluation,
which must therefore come from that one letter. Its projected
interval is active since a constant interval has zero relative
cocycle. The $n$ projected intervals have disjoint interiors.
This one letter already has length at least $n$, a contradiction.

Now apply the integral graded primitive projection $\pi$ of
Proposition~\ref{app:cofree} with this $\gamma$. For $x$ a
positive simplex in $W$, formula~\eqref{appl:projectionformula} gives
\[
 x-\pi(x)=\sum_{t\ge2}\gamma\bigl(
                  \pi^{\otimes t}\bar\Delta^{(t)}x\bigr).
\]
Each summand expands into words of positive letters of total
length at most $n$ by \eqref{c04:budget} and the length bound
on $\pi$. The claim puts every one of them in $C(B)$. Thus
$C(n)=C(B)+P_n$, since the unit already belongs to $C(B)$.
The kernel of the map from $P_n$ to the quotient is $P_B$.
Both inclusions commute with the differential, which proves
the isomorphism of complexes even though $\pi$ is graded.
\end{proof}

\section{Moving the disks integrally}\label{c06:displacement}
\index{primitive chain!integral correction}

A chain homotopy equivalence of the two complexes in
Lemma~\ref{c06:weak} would give a map from $A$ into $C(B)$.
We need an injection preserving all reduced cuts. To see why
this is possible, notice that each cut of a chain of length $n$
already takes place at smaller length. We can therefore move that
chain by a primitive correction provided that we fix the earlier
stage and retain independence of the new chains.

\begin{proposition}\label{c06:move}
Assume the second assertion of Theorem~\ref{c06:reading} and
$\pi_dK\ne0$ as in Section~\ref{c06:cycles}. For large enough
$s_0$ there are strict disks $A_B,S_B$ satisfying (I), (Q), (P)
in $C(B)$, with
\begin{equation}\label{c06:splitting}
            b_*\lambda_{A_B,B}=\lambda_{A,W},\qquad b:B\to W .
\end{equation}
\end{proposition}
\begin{proof}
Put $E=A\cap C(n-1)$. The group $A/E$ embeds degreewise into
$C(n)/C(n-1)$ and is free. Moreover
\[
                        \bar\Delta\overline A\subseteq E\otimes E .
\]
Each nonzero reduced cut has both factors at the preceding
stage by \eqref{c04:budget}. Apply the quotient to the first factor
and then to the second in $A\otimes A$. The kernels intersect in
$E\otimes E$, as is seen by a graded splitting of $E\subseteq A$.
All ambient tensor inclusions used here are injective because
the groups are free. Every subcomplex of $A$ containing $E$ is
therefore a subcoalgebra.

\smallskip
\noindent\emph{Choosing the source.}
If any homotopy group is infinite, put $A'=A$. If all homotopy
groups are finite, $K$ is rationally acyclic in positive degrees.
Here is one justification. For a finite group the finite covering
of its classifying space by a contractible space gives this
assertion by transfer. For a finite abelian group $D$, the path
fibration of $K(D,j)$ now proves the same assertion by induction
on $j$ using the homology spectral sequence. Apply this calculation
successively to the Postnikov fibrations of the universal cover
of $K$. In each fixed degree a sufficiently high stage computes
its homology by connectivity. Transfer for the finite universal
cover finishes the argument. In this case the rational core can
be just $\Q1$.

In the finite case with $n=1$ the section forces $G=1$ by
Lemma~\ref{c06:first}. All positive chains of $B$ are primitive.
In its reduced cycles take the preimage of the image of
$b_*^{-1}\lambda_{A,W}$ on reduced homology and adjoin a graded
lift of all reduced boundaries by $\partial$. Such a lift exists
since the boundary groups are free. With the unit this gives
$A_B$. Its cycles modulo boundaries give exactly the desired
image. Inclusion in $K$ inverts the indicated splitting there,
so (I) and \eqref{c06:splitting} follow. The unit core works.

In the remaining finite case $n\ge2$ each $K_m$ is finite, by
counting fillings of boundaries inductively. Put
$e_m=\operatorname{rank} E_m$ and let $h_m$ be the least number
of generators of $H_m(K;\Z)$. Take a graded section
$\rho:\partial A\to A$ of the differential. In degree $m$ let
$Z'_m$ be generated by $h_m$ cycles representing generators and
by all $x-\rho\partial x$ for $x\in E_m$. Put
\[
     A'=Z'\oplus\rho(Z'\cap\partial A),\qquad
     \operatorname{rank} A'_m\le e_m+h_m+e_{m-1}+h_{m-1}.
\]
The groups in negative degrees are zero. For $x\in E$,
$\partial x$ belongs to $Z'\cap\partial A$, so $E\subseteq A'$.
The cycles and boundaries are respectively $Z'$ and
$Z'\cap\partial A$. Thus $A'\to A$ is a quasi-isomorphism.

\smallskip
\noindent\emph{Making the correction.}
The free quotient $C(n)/C(B)$ is acyclic by Lemma~\ref{c06:weak}.
Split the boundary onto the cycles to contract it. By
Lemma~\ref{c06:primitive} the contraction lifts degreewise to
$P_n$. Precompose with the quotient to obtain $H:C(n)\to P_n$
of degree one, zero on $C(B)$, such that
\[
                 R=\id-\partial H-H\partial
\]
takes values in $C(B)$. Seek a degree-one graded map
$h:A'\to P_B$ zero on $E$ so that
\begin{equation}\label{c06:phi}
             \Phi=R|_{A'}-\partial h-h\partial:A'\longrightarrow C(B)
\end{equation}
induces an injection $A'/E\to C(n)/C(n-1)$. The estimate that
makes the construction possible is proved in
Lemma~\ref{ar:rank}. For some $m_0$ and all $m>m_0$,
\begin{equation}\label{c06:need}
 \operatorname{rank}\im\left(\partial(P_B)_{m+1}
                   \to C(n)_m/C(n-1)_m\right)
                    \ \ge\ \operatorname{rank}(A'_m/E_m).
\end{equation}
The threshold $s_0$ can also be taken so that $B$ contains the
$m_0$-skeleton of $W$.

Take $h=0$ through degree $m_0$. In these degrees $\Phi$ is the
inclusion. In each succeeding degree choose representatives of a
basis of $A'_m/E_m$, ordered by the initial ordinal of its
cardinality. When a representative $x$ is reached, $h\partial x$
is already known. If $Rx-h\partial x$ modulo $C(n-1)$ is outside
the rational span of the preceding images, take $h(x)=0$.
Otherwise subtract a boundary $\partial h(x)$ outside that span.
This is possible by \eqref{c06:need}, since at each step the
number of preceding images is strictly less than the size of
the basis. The argument includes singular infinite cardinals.
All chosen corrections are integral. Rational independence here
proves injectivity on a free abelian group.

The resulting $\Phi$ is a chain map fixing $E$, hence an injection
by the quotient condition. Its difference from the original
inclusion is primitive. It preserves the reduced diagonal strictly
because it fixes both factors of every reduced cut. We take
$A_B=\Phi(A')$. The integral homotopy
$b_\#\Phi\simeq (A'\hookrightarrow C(n))$ proves (I) after
composition into $C(K)$ and proves \eqref{c06:splitting} before
that composition.

\smallskip
\noindent\emph{Checking the core.}
In the infinite case take $S_B=\Phi_\Q(S)$. This gives (Q).
If $x\in\overline S$ and $\Phi_\Q(x)$ bounds at stage $r<n$,
injectivity modulo the preceding stage of $W$ gives
$x\in E\otimes\Q$, so $\Phi_\Q(x)=x$. Apply (P) for $S$.
If $\Phi_\Q(x)$ bounds at stage $n$, then $x$ is a cycle by
injectivity and a boundary there by the chain homotopy. Condition
(P) for $S$ puts $x$ in $E\otimes\Q$ and once again $\Phi_\Q(x)=x$.
In the finite case the unit core already gives both conditions.
\end{proof}

\section{Realizing the words and the section}\label{c06:finish}

We can now use the geometric construction of
Proposition~\ref{ar:realization}. We state here precisely what
we need from it. For any nondegenerate center of $B$ of
dimension $m<s$, partitioned into at most $n+1$ constant
blocks, it supplies a nondegenerate simplex of length $n$ and
dimension $2nh+m$. Empty blocks can be added at the end.
Deleting the lists gives back the center, and the partition
into $n+1$ constant blocks is unique. For an auxiliary simplex
it supplies an analogous construction in dimension $2nh$ with
one central vertex and prescribed jumps. In each case a value
on the specified $e$-face of Section~\ref{c06:occurrence} can
be freely prescribed for large enough $s$. In the simply
connected case we will instead prescribe the two side faces
described in Section~\ref{c06:simple}. The essential additional
fact is that simplices constructed at different sizes cannot
occur as faces of one another.

Fix the disks $A_B,S_B$ given by Proposition~\ref{c06:move}.
Form words by Section~\ref{c06:prepare}, including zero words
for \emph{every} positive cell of $B$. Fix one block partition
for each center, with empty terminal blocks as necessary. We
verify that the data needed to realize all the words fit in the
available faces.

\subsection{Realizing the circuits}\label{c06:gluecircuits}
Suppose $G=1$. For a word of length $k$ take a polygon with $k$
edges, directed according to the $k$ signs relative to a traversal.
If $k=1$ this means a loop. We need a different side face for
each polygon vertex in the same center dimension $m$. The number
needed is finite when all $\pi_iK$, $i\le m$, are finite. Otherwise
it is at most the largest of their cardinalities. There
are at most this many $m$-simplices by successive choices of
fillings. Each word is finite, and the rank of the ambient group bounds the number of integral basis vectors.

Use a single sufficiently large size $s_m$ per dimension, strictly
increasing with $m$. By Lemma~\ref{ar:sides} the two positions
for the side faces have the same set of possibilities, in the
required number. Choose one simplex per polygon vertex once and
for all. For each oriented edge prescribe the simplex at its
source in the left position and the one at its target in the
right position, along with its ordinary center.

All the resulting simplices are distinct. Distinct ordered pairs
of vertices or distinct centers distinguish them. A loop has just
one edge. In a two-edge polygon with repeated center the two
signs must agree, since the word is then cyclically reduced.
Thus the ordered endpoints are reversed. The integral basis
words enlarged by a canceling pair have at least three edges,
and the zero words have four. At one size distinct simplices have
the same dimension, and at different sizes incomparability follows
from Proposition~\ref{ar:realization}. The positive maximal
simplices of the subset they generate are exactly the ones
constructed. The graph recovers the polygons, with only the
harmless ambiguity of traversal.

\subsection{Realizing the families with jumps}\label{c06:glueedges}
Suppose $G\ne1$. Put
\[
             \kappa_m=\max(\aleph_0,|\pi_2K|,\ldots,|\pi_mK|),
             \qquad \kappa_1=\aleph_0 .
\]
For fixed jumps the number of distinct centers of dimension $m$
is at most $\kappa_m$. There are finitely many block partitions,
and jumps together with a partition determine all edges. Count
possible fillings in dimensions $2$ through $m$ as before. Since
the number of tuples of jumps is at most $\max(\aleph_0,|G|)$,
there are at most $\max(|G|,\kappa_m)$ words for fixed dimension,
length and sequence of signs. We handle each such form separately.

If this bound is countable, use a distinct nonnegative integer per word in
Rule~0. \label{r3:higher}Whenever $\kappa_m$ is uncountable, its
definition gives $d\le e\le m$ with $|\pi_eK|=\kappa_m$. If also
$\kappa_m\ge|G|$, use Rule~1. Assign distinct values in $\pi_eK$
to the words, repeating each value throughout its word.

If $|G|>\kappa_m$, then $n\ge2$ by Lemma~\ref{c06:first}.
Use Rule~2 with a distinct $g\in G$ per word of the given form.
At fixed position and jumps, distinguish the centers by distinct
values in $\pi_eK$ as above if $\kappa_m$ is uncountable. Otherwise
use distinct nonnegative integers and include each word's list
in its common parameters with $e=0$.

In each family construct one ordinary simplex per distinct center
at each position. Suppose the $r$th center of the word indexed
by $g$ has jumps $(h_{r1},\ldots,h_{rn})$. Give its $n$ auxiliaries
jumps $(g,h_{rj},1,\ldots,1)$ and the additional value of the
center. These data single out the intended ordinary simplex even
when uncountably many words share it.

For each complete sequence, including position and role, choose
$s=2^q$ sufficiently large with $\nu_2(q)$ equal to its number.
Distinct sequences thus have different sizes. At one size the
dimensions agree and the centers, jumps or additional values
distinguish the required simplices. By Proposition~\ref{ar:realization}
these are exactly the positive maximal simplices of the generated
subset. Their dimensions exceed $n$. Since $0\le m'<s$ gives
$h\le (2nh+m')/(2n)<2h$, formula~\eqref{c06:dimension} recovers
$h$ and the reading recovers the prescribed families.

\subsection{The homotopy section}\label{c06:end}
In both constructions the chosen simplices and the vertex generate
$Y$. The zero words ensure that $Y$ contains $B$, so the inclusions
$B\xrightarrow{u}Y\xrightarrow{i}W$ satisfy $iu=b$.
The reading yields $A(Y)=u_\#A_B$ and $S(Y)=u_\#S_B$.
These equalities concern the actual groups of disks, including
their differential and diagonal. In particular (I), (Q), (P)
hold. Let $v$ be a homotopy inverse of $|b|$, which exists by
Lemma~\ref{c06:weak} and the CW property. Set $s=|u|\circ v\circ\sigma$.
Then $|i|\circ s\simeq\sigma$ and $j_Y\circ s\simeq\id$. More precisely,
\[
 s_*=u_* b_*^{-1}\sigma_*
    =u_* b_*^{-1}\lambda_{A,W}
    =u_*\lambda_{A_B,B}
    =\lambda_{A(Y),Y}.
\]
This proves (R) in $Y$ itself. Together with
Proposition~\ref{c06:nerve} and the point case it completes the
proof of Theorem~\ref{c06:reading} and
Proposition~\ref{c06:preservation}.

The choices of $z$, of $b\in M$ in the profiles and of $v$ enter only the construction.

\paragraph{Equivariance of the reading.}\label{r3:equivariance}
\index{coding theorem!equivariance}
Fix $n$ and the conventions. An isomorphism
$\theta:(K,Y)\to(K',Y')$ preserves acceptance and rejection.
For $\alpha=\theta|_Y$ the readings satisfy
$\alpha_\#A(Y)=A(Y')$ and $\alpha_\#S(Y)=S(Y')$ whenever defined.

Dimensions, constant blocks, degeneracies and incidences
determine the stages, successor counts, unique fillings and positions
on maximal simplices. All are preserved, as are the alternating
sums of the direct rule. Reversing a circuit reverses its order
and all signs, preserving cyclic reduction and negating the sum.
In Rules~0--2 the reference degeneracies and first vertices agree
under $\theta$, so jumps and difference classes correspond under
$\pi_*\theta$. Hence the grouping tests agree. The chain isomorphisms
preserve the diagonal and filtration, so the strict inclusions,
(I), (Q), (P) and the priority of the direct rule are preserved.
Under (I), \eqref{c04:lambda} gives
\[
 \alpha_*\lambda_{A(Y),Y}=\lambda_{A(Y'),Y'}\theta_*,
 \qquad \alpha_*P_{A(Y),Y}=P_{A(Y'),Y'}\alpha_* .
\]
Conjugating $s$ to $|\alpha|\circ s\circ|\theta|^{-1}$ therefore transports (R) in both directions.
\chapterfinish
\gpPart{Geometric Presentations}{A section, a sequence of attachments and a cover present different kinds of data. We work out what must agree among their stages for each presentation to determine a single strict quotient.\par\medskip\normalsize\textit{Prerequisites.} We use Sullivan and Lie models. Chapter~\ref{ch:12} also uses model categories and Rezk’s change of theory.}
\chapter{Ganea Fibrations and Tate Sections}\label{ch:11}\label{ch:ganea-tate}

A homotopy section answers the category question. Which section
classes come from strict quotients? We fix the comparison with the
word-length quotient, study an ordinary pushout and use contractible
disks to recover a given ideal. The main argument can be read directly
after Chapter~\ref{ch:08}. The final test on a wedge uses the calculation for formal spaces in
Example~\ref{q:ex:formal} and the suspension
calculation in Lemma~\ref{open:frame}. We return to local sections in
Section~\ref{gt:open-sections}.

\chaptergoal{Determine what a section of the Ganea map remembers about a strict quotient.}{Every strict quotient at level $n$ determines a section class. The image consists exactly of the coordinated classes (Theorem~\ref{gt:recognition}). In a complete strictly coordinated tower, the same existence condition amounts to the eventual death of each obstruction class (Theorem~\ref{gt:tower-bridge}).}

Throughout, $X$ is simply connected, rational and of finite type,
$M=M_X=(\Lambda V,d)$, and $\m=M^+$. We distinguish the fixed level $n$
from the stage $k$ of a retractive tower. Relative Sullivan extensions,
ordinary pushouts, and factorizations use the conventions of
Chapter~\ref{ch:foundations}. In diagrams of algebras the arrows are
contravariant with respect to spatial realization. We use the ambient
model category of cdgas for parameter forms and mapping spaces; when
returning to a strict witness, its source is always $M$.

\section{The classical Ganea map and the word-length quotient}
\label{gt:ganea-root}\index{Ganea fibration}

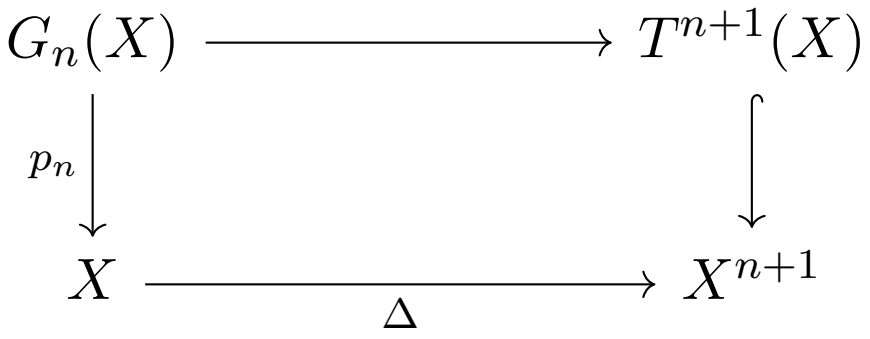
\begin{figure}[tbp]
\centering
\begin{tikzcd}[column sep=27mm,row sep=9mm]
G_n(X) \arrow[r] \arrow[d,"p_n"'] & T^{n+1}(X) \arrow[d,hook] \\
X \arrow[r,"\Delta"'] & X^{n+1}
\end{tikzcd}
\caption{The homotopy pullback defining the classical Ganea map. The vertical arrow on the right is replaced by a fibration before taking a strict pullback.}
\label{gt:fig-fat-wedge}
\end{figure}

\label{edit:N83}
For a pointed CW representative, the normalized $n$th Ganea map
$p_n:G_n(X)\to X$ is the fiberwise join of $n+1$ copies of the
based path fibration $PX\to X$. Its fiber is homotopy equivalent to
$(\Omega X)^{*(n+1)}$. A homotopy section exists if and only if
$\catz(X)\le n$. These statements are understood rationally, or on a
rational CW representative. Equivalently, one pulls the fat wedge
$T^{n+1}(X)\subset X^{n+1}$ back homotopically along the diagonal:
$T^{n+1}(X)$ consists of the tuples with at least one basepoint entry.
Figure~\ref{gt:fig-fat-wedge} recalls this construction. For this approach to rational category see \cite[Proposition~2.2, p.~9, and Theorem~4.7, pp.~15--17]{FH1982} and \cite[Propositions~29.3--29.4]{FHT2001}.

Set
\[
 R=M^{\otimes(n+1)},\qquad
 B_n=R/\m^{\otimes(n+1)},\qquad
 T_n=M/\m^{n+1}.
\]
The tensor ideal in $R$ and the ordinary product ideal in $M$ have
different meanings. The first records that every coordinate is
nonconstant, while the second records the number of factors in a
word. Multiplication carries the former to the latter.
Write $q_n:M\twoheadrightarrow T_n$ and let
$\mu:R\to M$ be multiplication. Then
$\mu(\m^{\otimes(n+1)})=\m^{n+1}$, so $\mu$ induces
$\overline\mu:B_n\to T_n$.

\begin{lemma}[Connected relative factorizations]\label{gt:factorization}
Let $f:A\to B$ be a map of connected augmented cdgas. Suppose $A$
is Sullivan and $H^1(f)$ is injective. Then $f$ admits a relative
Sullivan factorization followed by a surjective quasi-isomorphism,
with all new generators of positive degree. If $A^1=B^1=0$ and
$H^2(f)$ is injective, all new generators may have degree at least two.
\end{lemma}
\begin{proof}
First adjoin contractible disks with images $b,db$ for a homogeneous
basis of the missing positive-degree cochains of $B$. Order the
closed disk partner before its bounding partner. This gives a
surjection without changing cohomology. At each subsequent round
adjoin closed generators for a basis of the cokernel in cohomology,
then generators bounding representatives of a basis of the kernel,
with images chosen as primitives in $B$. Injectivity in $H^1$
excludes degree-zero killers. In the second case the initial disks
have degrees at least two. Closed degree-two generators map to
independent classes modulo the previous image, preserving
injectivity in $H^2$. A degree-two cycle involving degree-two
killers of degree-three classes would give, upon differentiation,
a relation among the chosen independent kernel classes. Thus
the generators used to kill cohomology preserve injectivity in
degree two. Higher generators leave this degree unchanged.
The same argument preserves injectivity in degree one in the first
case. Order by rounds and then by these operations. Every cycle
or missing class in the union is treated in a subsequent round,
so exactness of filtered unions proves the final quasi-isomorphism.
Surjectivity persists from the first round. This is also the
construction of \cite[arXiv v1, Proposition~7.1 and Lemma~7.2,
pp.~58--60]{Parent2026}.
\end{proof}

\begin{lemma}[A marked model of the Ganea map]\label{gt:model}
There is a relative Sullivan model $j_n:M\hookrightarrow\mathcal G_n$
of $p_n$, together with a surjective cdga map
$\nu_n:\mathcal G_n\to T_n$ such that $\nu_nj_n=q_n$.
For $n\ge1$ the model may be chosen strictly 1-connected.
\end{lemma}
\begin{proof}
The quotient $R\to B_n$ models the fat-wedge inclusion \cite[Proposition~2.2, p.~9]{FH1982}. We can see the quotient
from the coordinate subproducts: restriction to a coordinate
hyperplane applies the augmentation on the omitted factor. The
intersection of the kernels of these restrictions is precisely
$\m^{\otimes(n+1)}$. The compatible families on all coordinate
subproducts are the direct sum of the tensor components supported
on proper subsets of the set of coordinates. Restriction to the
matching family of proper faces is surjective at each step, by the
same direct-sum description. Thus the strict limit computes the
homotopy limit of the face diagram. Sullivan forms on the product
and its coordinate subproducts give the corresponding models by the derived cochain gluing construction of Chapter~\ref{ch:foundations}; their union is the fat wedge.

Factor $R\twoheadrightarrow B_n$ as a relative Sullivan inclusion
$R\hookrightarrow L_n=R\otimes\Lambda W_n$ followed by a
surjective quasi\hyp{}isomorphism $L_n\to B_n$. Base change along
$\mu$ gives
\[
 \mathcal G_n=M\otimes_R L_n=M\otimes\Lambda W_n.
\]
The induced differential is $D$. This is a homotopy pushout of
$M\leftarrow R\to B_n$: factor $R\to M$ as a relative Sullivan
extension followed by a quasi-isomorphism and use the filtration
of $L_n$ to compare the pushouts. This models the pullback in
Figure~\ref{gt:fig-fat-wedge}. The map
$L_n\to B_n\to T_n$ and $q_n$ agree on $R$. Their ordinary pushout
therefore gives $\nu_n$, which is surjective since its restriction
to $M$ is $q_n$. For $n\ge1$ the tensor ideal begins in degree
$2(n+1)\ge4$. The map to $B_n$ is an isomorphism on $H^2$, and its
relative Sullivan factorization can be taken without degree-one
generators (see Lemma~\ref{gt:factorization}). The pushout retains this
property.
\end{proof}

Denote the derived realization of $q_n$ by $\widehat p_n:\widehat G_n(X)\to X$, with a fibration replacement. The category criterion of
F\'elix--Halperin says that $\widehat p_n$ has a section exactly when
$p_n$ does (\cite[Theorem~4.7(iv), p.~16]{FH1982} and \cite[Theorem~2.15]{Hess2007}). For the general comparison with fibrations
\emph{\`a la Ganea}, see Scheerer--Tanr\'e
\cite{ScheererTanre1997}.

\paragraph{The two maps over the base.}\label{ed:twomaps}
We can see both maps here. Realizing $\nu_n$ gives a map from
$\widehat G_n(X)$ to $G_n(X)$ over $X$ in the rational homotopy
category. In the other direction, start with the Ganea construction.
Its initial total space is contractible. Each step takes the homotopy
cofiber of the inclusion of the preceding fiber. Thus the rational
cone length of $G_n(X)$ is at most $n$. In the description by
spheres, the first suspension is rationally a wedge of spheres
and the later attaching spaces are joins of connected loop spaces,
hence themselves suspensions. These spaces have finite rational type.
By the cone-length comparison of Chapter~\ref{ch:08}, take a model
$B$ of $G_n(X)$ with $(B^+)^{n+1}=0$. Cofibrancy of $M$ gives a
representative $M\to B$ of $p_n$. It kills $\m^{n+1}$ and hence
factors through $T_n$. Derived realization gives the other map over
$X$, up to homotopy. \label{rev:T15}At level zero both total spaces are contractible.
Already at level one, their rational cohomology can differ.

For $X=S^3_\Q$, $M=\Lambda(x_3)$ and $T_1=M$. But
$G_1(X)\simeq\Sigma\Omega S^3_\Q$ has reduced rational homology
in degrees $2k+1$ for every $k\ge1$, by the tensor algebra
calculation for the loop of a suspension. Thus its cohomology
has a degree-five class absent from $T_1$, so $\nu_1$ fails to
induce an isomorphism in that degree.

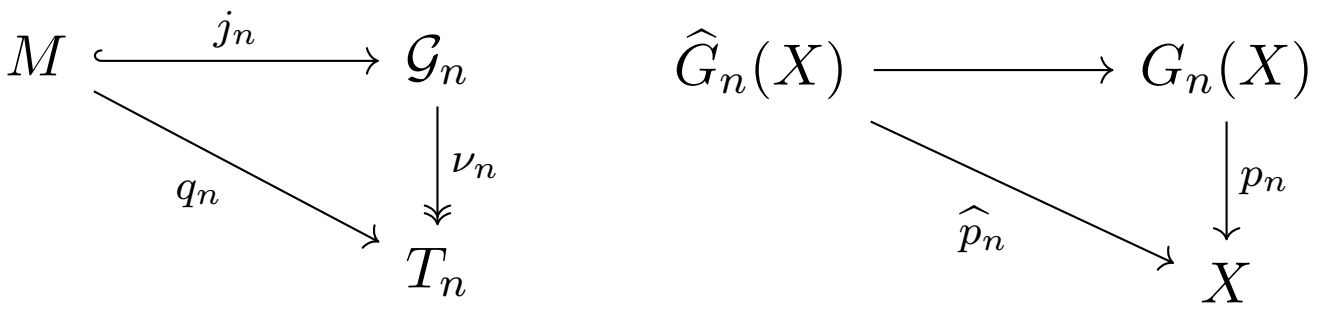
\begin{figure}[tbp]
\centering
\begin{tikzcd}[column sep=19mm,row sep=8mm]
 M \arrow[r,hook,"j_n"] \arrow[dr,"q_n"'] &
 \mathcal G_n \arrow[d,two heads,"\nu_n"] \\
 & T_n
\end{tikzcd}
\qquad
\begin{tikzcd}[column sep=16mm,row sep=8mm]
 \widehat G_n(X) \arrow[r] \arrow[dr,"\widehat p_n"'] &
 G_n(X) \arrow[d,"p_n"] \\
 & X
\end{tikzcd}
\caption{The fixed comparison to the truncation and its spatial counterpart. The two triangles have opposite variance.}
\label{gt:fig-comparison}
\end{figure}

\section{A fixed stabilization by Tate disks}\label{gt:stabilization}
\index{Tate disk}

To make a quotient visible in a relative model of the map of
spaces, we add contractible coordinates once and for all. The
extra coordinates will be used to record the image of a kernel in
$M$ itself.

For every element $a$ of a homogeneous basis $\mathcal B$ of $\m$,
introduce a contractible Sullivan disk
\[
 D_a=(\Lambda(e_a,u_a),D),\qquad
 |e_a|=|a|,\quad |u_a|=|a|+1,\quad De_a=u_a,\quad Du_a=0.
\]
A basis-free version uses two copies of $\m$, one shifted up by a
degree; the differential is the identity between the two copies.
Set
\begin{equation}\label{gt:stabilized}
 \mathcal G_n^T=\mathcal G_n\otimes\bigotimes_{a\in\mathcal B}D_a,
 \qquad \nu_n^T=\nu_n\otimes\varepsilon,
\end{equation}
where $\varepsilon$ is the augmentation of the disk factor. The
infinite tensor product is the union of finite tensor products.
Each disk has cohomology $\Q$ (integration of polynomials in its
even generator uses characteristic zero). Exactness of filtered
colimits and the K\"unneth theorem show that inclusion of
$\mathcal G_n$ is a quasi\hyp{}isomorphism. Thus $\mathcal G_n^T$
is still a relative Sullivan model of $p_n$ under $M$, and
$\nu_n^T$ is surjective. Write $j_n^T$ for the inclusion of $M$.
The construction is made without choosing a witness of $\Hnil$.
It depends on the marked model, and may use infinitely many
contractible coordinates; the positive finite-type hypothesis gives
only finitely many of these coordinates in any degree.

\begin{definition}[Coordinated Tate section]\label{gt:def-section}
\label{edit:N41}
\index{coordinated Tate section}\index{Ganea fibration!coordinated}
A section of $p_n$ is \emph{coordinated} for the marked model if its
homotopy class over $X$ has a representative given by a cdga
retraction $\rho:\mathcal G_n^T\to M$ of $j_n^T$ such that the
canonical map
\begin{equation}\label{gt:criterion}
 M\longrightarrow Q_\rho=M\otimes_{\mathcal G_n^T}T_n
\end{equation}
is a quasi\hyp{}isomorphism. The tensor product in
\eqref{gt:criterion} is the \emph{ordinary} pushout along $\rho$
and $\nu_n^T$. The marked comparison, the retraction and the
condition on this pushout together constitute the coordination.
At level zero the same definition is used in the ambient category,
where a relative model of the based path fibration can include
terms of degree one.
\end{definition}

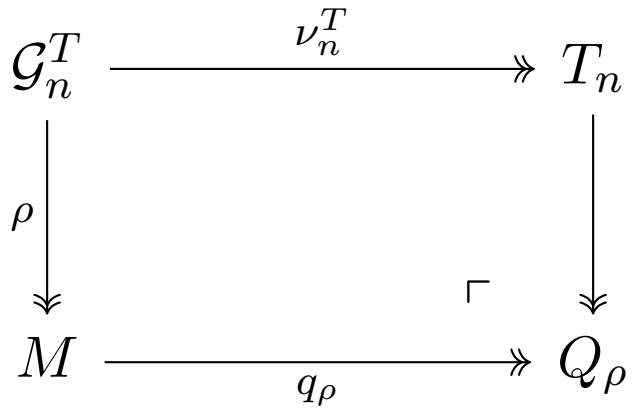
\begin{figure}[tbp]
\centering
\begin{tikzcd}[column sep=28mm,row sep=13mm]
 \mathcal G_n^T \arrow[r,two heads,"\nu_n^T"]
                 \arrow[d,two heads,"\rho"'] & T_n\arrow[d,two heads] \\
 M \arrow[r,two heads,"q_\rho"'] & Q_\rho
 \arrow[ul,phantom,"\ulcorner",very near start]
\end{tikzcd}
\caption{The \emph{ordinary} pushout of Definition~\ref{gt:def-section}. The bottom arrow must be a quasi-isomorphism. The top arrow need only be surjective.}
\label{gt:fig-pushout}
\end{figure}

Let $K_n^T=\ker\nu_n^T$ and $J_\rho=\rho(K_n^T)$. Since $\rho$
is a surjective algebra map, the image of the differential ideal
$K_n^T$ is a differential ideal of $M$. There is a canonical
identification
\begin{equation}\label{gt:pushout-ideal}
 Q_\rho\cong M/J_\rho,\qquad \m^{n+1}\subseteq J_\rho.
\end{equation}
For the first statement, the universal property of the pushout
identifies maps out of it with maps out of $M$ killing the image of
$K_n^T$; for the second, $\nu_n^Tj_n^T=q_n$ and
$\rho j_n^T=\id_M$. The ordinary pushout thus recovers a specific
image ideal, a feature lost on deriving the pushout. The acyclicity
test concerns the image in the \emph{minimal} algebra. The kernel
$K_n^T$ itself can have cohomology, as the example of $S^3_\Q$ in
Section~\ref{gt:ganea-root} illustrates.

\section{Recognition of homology nilpotency}\label{gt:recognition-section}

\begin{theorem}[The Ganea--Tate characterization]\label{gt:recognition}
\index{homology nilpotency@homology nilpotency!Ganea--Tate characterization}
Fix $n\ge0$ and the marking \eqref{gt:stabilized}. There is a
well-defined map to classes of sections over $X$,
\[
 \{I\triangleleft_d M:H(I)=0,\ \m^{n+1}\subseteq I\}
 \longrightarrow \pi_0\operatorname{Sect}(p_n),\quad I\longmapsto[\sigma_I],
\]
whose image consists precisely of the coordinated section classes.
Every ideal $I$ in the domain occurs as $\rho(K_n^T)$ for a retraction
representing $[\sigma_I]$ on this fixed stabilization. In particular,
$\Hnil(X)\le n$ if and only if $p_n$ admits a coordinated Tate section.
\end{theorem}
\begin{proof}
Suppose first that $\rho$ satisfies Definition~\ref{gt:def-section}.
The short exact sequence of complexes
\[
 0\longrightarrow J_\rho\longrightarrow M
       \longrightarrow Q_\rho\longrightarrow0
\]
and \eqref{gt:criterion} give $H^*(J_\rho)=0$. By
\eqref{gt:pushout-ideal}, this is an acyclic differential ideal in
$M$ containing $\m^{n+1}$. The definition of $\Hnil$ gives the bound.

Conversely, fix an acyclic ideal $I$ containing $\m^{n+1}$ and
write $B=M/I$. There is a unique quotient map $r_I:T_n\to B$ such
that $r_Iq_n=q_I$, with $q_I:M\to B$ the quotient. Because
$q_I$ is a surjective quasi\hyp{}isomorphism, it is a trivial
fibration in the ambient cdga category. The square in
Figure~\ref{gt:fig-lift} has a lift $\rho_0$ by the relative Sullivan
cofibration property of $j_n$. In particular
\[
 \rho_0j_n=\id_M,\qquad q_I\rho_0=r_I\nu_n.
\]
Thus $\rho_0(\ker\nu_n)\subseteq I$. An ideal contained in an acyclic
ideal can still have cohomology, so we seek equality.

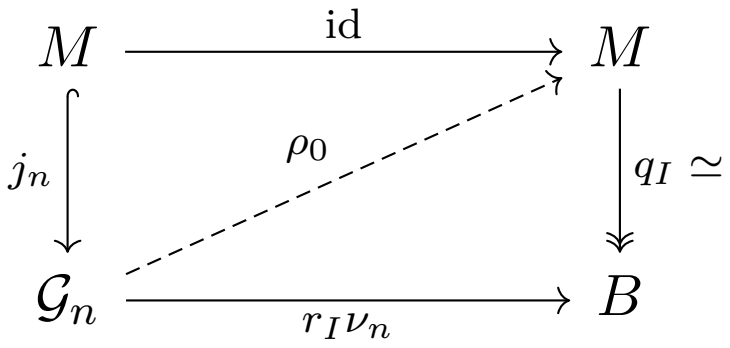
\begin{figure}[tbp]
\centering
\begin{tikzcd}[column sep=29mm,row sep=11mm]
 M \arrow[r,"\id"] \arrow[d,hook,"j_n"'] & M\arrow[d,two heads,"q_I\;\simeq"] \\
 \mathcal G_n \arrow[r,"r_I\nu_n"'] \arrow[ur,dashed,"\rho_0"] & B
\end{tikzcd}
\caption{Lifting against the prescribed strict quotient. The dashed retraction is chosen before assigning values to the Tate disks.}
\label{gt:fig-lift}
\end{figure}

Choose a degree-preserving linear projection $\operatorname{pr}_I:\m\to I$.
Extend the retraction across the fixed disks by
\begin{equation}\label{gt:disk-values}
 \rho(e_a)=\operatorname{pr}_I(a),\qquad \rho(u_a)=d\operatorname{pr}_I(a).
\end{equation}
These formulas respect the differential and the free graded
commutative products. Since both values belong to $I$, the identity
$q_I\rho=r_I\nu_n^T$ holds on the whole extension. It gives
$J_\rho\subseteq I$. Conversely each $e_a$ lies in $K_n^T$, and the
values $\operatorname{pr}_I(a)$ span $I$. Hence $J_\rho=I$, and the bottom arrow of
Figure~\ref{gt:fig-pushout} is precisely the quotient by $I$ up to
canonical isomorphism. It is a quasi\hyp{}isomorphism, as required.

For the assertion on classes, the map induced by $q_I$ on
relative mapping spaces out of $\mathcal G_n$ is a trivial
fibration since $j_n$ is a cofibration. In particular it induces
a bijection of components. All choices lifting $r_I\nu_n$ therefore
determine the same class $[\sigma_I]$ over $X$, and the disk
extension represents that class. Conversely every coordinated
retraction has an image ideal $I$ and its restriction represents
this class. The ideal-image existence argument is formal for any
relative Sullivan extension with a map to $T_n$. Its Ganea-specific
content is the resulting family of classes of sections of the
classical Ganea map and their marked geometric comparison.
\end{proof}

\begin{remark}[The map from strict quotients to section classes]
\label{gt:injectivity-question}
Can two distinct ideals for the same marking determine the same
class $[\sigma_I]$? Theorem~\ref{gt:recognition} describes the
image and leaves this injectivity question open.
\end{remark}

The strict quotient still has source $M$. The contractible pairs
ensure equality of image ideals after retraction. The lifting argument
takes as input an acyclic ideal already chosen in $M$.
If $V$ is finite-dimensional, $M$ is a
finite module over the polynomial algebra on its even generators
and hence noetherian. Finitely many disks then suffice, with first
images generating $I$ as an ideal.

\section{Which sections can be coordinated?}\label{gt:fixed-section}
\index{Ganea fibration!fixed section}

\label{edit:N42}Knowing that a coordinated section exists still leaves
a question about any particular section. For $(S^2\vee S^4)_{\Q}$,
Proposition~\ref{gt:non-coordinated} constructs a section outside
the image of Theorem~\ref{gt:recognition} at level one. To test
membership in this image, start with a homotopy section represented
by a retraction $\sigma:\mathcal G_n\to M$ under $M$. Homotopies under
$M$ are Sullivan homotopies constant on the displayed copy of $M$.
The relative Sullivan model is cofibrant under $M$, so these
homotopies compute the homotopy classes of sections over $X$.

\begin{proposition}[Criterion for a fixed section]\label{gt:fixed}
The class of $\sigma$ admits a coordinated Tate representative if
and only if there is an acyclic differential ideal $I\subset M$
containing $\m^{n+1}$ such that, in $M/I$,
\begin{equation}\label{gt:fixed-homotopy}
       q_I\sigma\simeq_M r_I\nu_n .
\end{equation}
\end{proposition}
\begin{proof}
A coordinated representative has $I=J_\rho$ and satisfies the
strict comparison after quotienting. Restriction from the
stabilized source is a retraction in the class of $\sigma$;
composing its homotopy with $q_I$ proves necessity.

Conversely, lift the homotopy \eqref{gt:fixed-homotopy} along the
trivial fibration $q_I$, starting at $\sigma$ and keeping the copy
of $M$ fixed. More explicitly, the restriction map
\[
 M\otimes\Omega_1\longrightarrow
 (B\otimes\Omega_1)\times_B M
\]
uses $q_I\otimes\id$ and evaluation at $0$. It is a surjection;
its kernel is $I\otimes\ker(\Omega_1\to\Q)$, hence acyclic.
It is a trivial fibration. Apply the lifting property to $j_n$,
with the constant homotopy on $M$. Evaluation at $1$ yields
$\sigma'$ homotopic to $\sigma$ under $M$ and satisfying
$q_I\sigma'=r_I\nu_n$. Extend using \eqref{gt:disk-values}.
The image ideal is $I$ by the proof of Theorem~\ref{gt:recognition}.
\end{proof}

\begin{remark}[Dependence on the marking]\label{gt:marking}
The criterion for existence is independent of the chosen relative
Sullivan factorization. The more refined assertion about a section
class uses the comparison $\nu_n$. It is preserved by comparisons
of marked models: if $f:\mathcal G_n\to\mathcal G'_n$ is a
quasi\hyp{}isomorphism under $M$ and over $T_n$, precomposition
identifies the relative homotopy classes and carries
\eqref{gt:fixed-homotopy} to its counterpart. Both sources are
cofibrant under $M$. Mapping into either fibrant target, $M$ or
$M/I$, therefore sends the weak equivalence to a bijection on
homotopy classes. Homotopy-commutative comparisons under $M$ give the same
conclusion with the indicated homotopy of markings. The conclusion
for section classes requires this compatibility with the maps to $T_n$.
\end{remark}

\section{Complete coordinated Tate towers}\label{gt:tate-towers}
\index{Tate tower!complete and coordinated}

The distinction between complete retractive towers and Tate towers
is developed in the author's memoir
\cite[arXiv v1, Definitions~8.2--8.4, pp.~68--69; Proposition~9.3,
Definition~9.4 and Theorem~9.5, p.~75;
Definition~10.1 and Proposition~10.2, p.~81]{Parent2026}.
We describe the successor construction because each stage requires
a new target. A sequence of disk extensions over a fixed resolution
of $T_n$ would keep that target unchanged.

\subsection{The stage and its successor}

Fix $n\ge1$. For an augmented cdga $A$, write
$\operatorname{Aug}_n(A)=A/(A^+)^{n+1}$. A stage starts with an
augmented quasi\hyp{}isomorphism $\alpha_k:M\to M(k)$ and uses
$T(k)=\operatorname{Aug}_n(M(k))$, with quotient $q_k$. Choose a
relative Sullivan factorization
\begin{equation}\label{gt:stage}
 M\xrightarrow{i_k}E(k)\xrightarrow[\simeq]{\pi_k}T(k),
 \qquad \rho_k:E(k)\to M,
\end{equation}
where $\pi_k$ is surjective, $\pi_ki_k=q_k\alpha_k$ and
$\rho_ki_k=\id_M$. Start at $M(0)=M$, $\alpha_0=\id_M$.
Thus the initial stage already requires the retraction in the
Sullivan criterion for $\catz(X)\le n$. The next steps impose
successively stronger conditions.

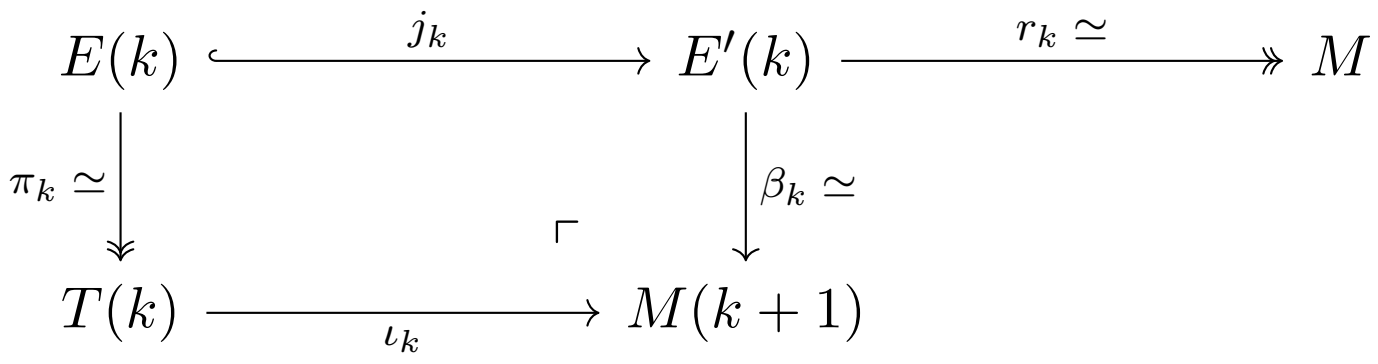
\begin{figure}[tbp]
\centering
\begin{tikzcd}[column sep=26mm,row sep=10mm]
 E(k) \arrow[r,hook,"j_k"]\arrow[d,two heads,"\pi_k\;\simeq"'] &
 E'(k)\arrow[r,two heads,"r_k\;\simeq"]\arrow[d,"\beta_k\;\simeq"] & M\\
 T(k) \arrow[r,"\iota_k"'] & M(k+1)
 \arrow[ul,phantom,"\ulcorner",very near start] & {}
\end{tikzcd}
\caption{The successor of a retractive stage. Unlike the square for the actual Ganea map, this pushout is along a relative Sullivan inclusion, and the map on the left is a quasi-isomorphism.}
\label{gt:fig-successor}
\end{figure}

To construct a successor, factor the retraction as
\[
 E(k)\xrightarrow{j_k}E'(k)
                 \xrightarrow[\simeq]{r_k}M,
 \qquad r_kj_k=\rho_k,
\]
with $j_k$ a relative Sullivan inclusion and $r_k$ a surjective
quasi\hyp{}isomorphism. Take the pushout in
Figure~\ref{gt:fig-successor} and put
\begin{equation}\label{gt:successor}
 M(k+1)=T(k)\otimes_{E(k)}E'(k),\qquad
 \alpha_{k+1}=\beta_kj_ki_k,\qquad t_k=\iota_kq_k.
\end{equation}
The map $\beta_k$ is a quasi\hyp{}isomorphism by Sullivan base
change. In fact the filtration by successive free generators of
$E'(k)$ compares $E'(k)$ with $T(k)\otimes_{E(k)}E'(k)$ starting from
$\pi_k$, and adjoining each generator preserves the comparison.
Filtered colimits are exact at limit steps. Consequently
$\alpha_{k+1}$ is a quasi\hyp{}isomorphism and
$\alpha_{k+1}=t_k\alpha_k$. The map $t_k$ kills products of $n+1$
elements in $M(k)^+$.

\label{ed:colim}For a complete tower the colimit
$M(\infty)=\varinjlim M(k)$ is $n$-short, since each product of
$n+1$ factors occurs in a finite stage and dies at the next.
Compatibility of the quasi-isomorphisms $\alpha_k$ and exactness
of filtered colimits give $M\simeq M(\infty)$, so $\nilh(X)\le n$.
Asymptotic Tate adds the acyclicity of the union of the image
ideals in $M$, which gives $\Hnil(X)\le n$. This is the three-step
hierarchy for one complete retractive construction.

\subsection{Strict coordination and the defect}

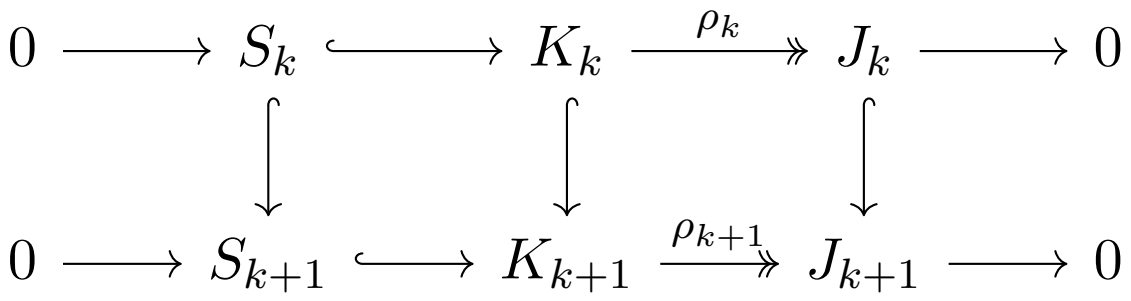
\begin{figure}[tbp]
\centering
\begin{tikzcd}[column sep=8mm,row sep=8mm]
0\arrow[r]&S_k\arrow[r,hook]\arrow[d,hook]&K_k\arrow[r,two heads,"\rho_k"]\arrow[d,hook]&J_k\arrow[r]\arrow[d,hook]&0\\
0\arrow[r]&S_{k+1}\arrow[r,hook]&K_{k+1}\arrow[r,two heads,"\rho_{k+1}"]&J_{k+1}\arrow[r]&0
\end{tikzcd}
\caption{Strict coordination produces nested image ideals in the same minimal algebra. Acyclicity of the middle terms identifies the cohomology of the image with the shifted double-kernel cohomology.}
\label{gt:fig-ideal-tower}
\end{figure}

A \emph{complete} retractive tower consists of one infinite branch
of such successors. It is \emph{strictly coordinated} when the next
stage is obtained by factoring the full map
$q_{k+1}\beta_k:E'(k)\to T(k+1)$ through a relative Sullivan
inclusion $\lambda_k:E'(k)\hookrightarrow E(k+1)$, with
$\pi_{k+1}$ a surjective quasi\hyp{}isomorphism, and the following
identities hold:
\begin{equation}\label{gt:strict-coordination}
 \begin{gathered}
 \pi_{k+1}\lambda_k=q_{k+1}\beta_k,\qquad
 i_{k+1}=\lambda_kj_ki_k,\\
 \rho_{k+1}\lambda_k=r_k.
 \end{gathered}
\end{equation}
These identities hold on the entire previous source, including
its copy of $M$. Define the ideals and the double kernel by
\[
 K_k=\ker\pi_k,\qquad S_k=K_k\cap\ker\rho_k,\qquad
 J_k=\rho_k(K_k)\subseteq M.
\]
The short exact sequence $0\to S_k\to K_k\to J_k\to0$, with
$K_k$ acyclic, gives a natural isomorphism
$H^q(J_k)\cong H^{q+1}(S_k)$. The strict inclusions send $K_k$ into
$K_{k+1}$ and $S_k$ into $S_{k+1}$, and they give $J_k\subseteq
J_{k+1}$. To see these inclusions, observe that
$\pi_{k+1}\lambda_kj_k$ factors as
$q_{k+1}\iota_k\pi_k$, while
$\rho_{k+1}\lambda_kj_k=\rho_k$. The same stage equation gives
$\m^{n+1}\subseteq J_k$: its image under $i_k$ is killed by $\pi_k$.
Figure~\ref{gt:fig-ideal-tower} records the natural connecting maps.

\GPReserve{18\baselineskip}
\begin{definition}[Tate and asymptotically Tate]\label{gt:def-tate}
\label{edit:N43}\index{Tate tower!asymptotically Tate}
Fix $n$ throughout a complete strictly coordinated level-$n$
retractive tower. For a class $u\in H^*(J_k)$ the two conditions
specify when its image must vanish.
\begin{center}\small
\begin{tabularx}{\linewidth}{@{}lX@{}}
\toprule
Condition & Stage at which the image vanishes\\
\midrule
Tate & $k+1$ for every $k$ and every $u$.\\
Asymptotically Tate & Some finite $j>k$ which can depend on $u$.\\
\bottomrule
\end{tabularx}
\end{center}
The natural connecting isomorphisms give the same tests on the
double kernels $H^{*+1}(S_k)$. At level zero the formulas apply
with $\operatorname{Aug}_0(A)=\Q$ and existence is equivalent to $M=\Q$.
\end{definition}
Put $J_\infty=\bigcup_kJ_k$. Exactness of the filtered colimit gives
\begin{equation}\label{gt:finite-death}
 H^*(J_\infty)=\varinjlim_k H^*(J_k).
\end{equation}
Thus the asymptotically Tate condition is precisely acyclicity of
$J_\infty$. The element bounding a given cycle in the union already
belongs to a finite stage.

\subsection{Relation to a marked Ganea section}

\begin{theorem}[The tower and section comparison]\label{gt:tower-bridge}
For $n\ge1$, the following are equivalent:
\begin{enumerate}
\item $\Hnil(X)\le n$;
\item a complete strictly coordinated level-$n$ retractive tower exists
with all $J_k$ acyclic;
\item a complete level-$n$ Tate tower exists;
\item a complete level-$n$ asymptotically Tate tower exists;
\item a coordinated Tate section of the marked Ganea map exists.
\end{enumerate}
If a coordinated retraction has image ideal $I$, a tower in (ii)
can be chosen with $J_k=I$ at every stage and with the prescribed
retraction extended at the initial stage. The same existence
statements hold at level zero with the convention of
Definition~\ref{gt:def-tate}.
\end{theorem}
\begin{proof}
The implication (iv) to (i), also Proposition~10.2 of
\cite[arXiv v1, p.~81]{Parent2026}, follows directly from
\eqref{gt:finite-death} and $\m^{n+1}\subseteq J_\infty$.
The implications (ii) to (iii) to (iv) follow from the definitions.
Theorem~\ref{gt:recognition} identifies (i) and (v).

Suppose a coordinated retraction of $\mathcal G_n^T$ with image
ideal $I$ has been chosen; in particular $q_I\rho=r_I\nu_n^T$.
Write $B=M/I$ and $q=q_I$. For any map $s:C\to B$ the strict
pullback $F=M\times_B C$ has a surjective quasi\hyp{}isomorphism
$v:F\to C$ because its kernel is the acyclic ideal $I$. If
$\eta:E\twoheadrightarrow F$ is a surjective
quasi\hyp{}isomorphism, set $\rho_E=\operatorname{pr}_M\eta$ and
$\pi_E=v\eta$. Then
\begin{equation}\label{gt:pullback-image}
 \rho_E(\ker\pi_E)=I.
\end{equation}
The map $\eta$ sends $\ker\pi_E$ to pairs $(i,0)$ with $i\in I$,
and surjectivity of $\eta$ supplies a preimage of every such pair. This simple
pullback observation will give equality at each stage.

Initially $M(0)=M$, $T(0)=T_n$, $s_0=r_I$. Factor the map
$(\rho,\nu_n^T):\mathcal G_n^T\to F(0)=M\times_B T(0)$
by a relative Sullivan inclusion followed by a surjective
quasi\hyp{}isomorphism $\eta_0:E(0)\to F(0)$. Define $i_0$ by
composition from $M$, and set $\rho_0=\operatorname{pr}_M\eta_0$,
$\pi_0=v\eta_0$. This extends the chosen section retraction on the
marked Ganea source. It is a retractive stage, and
\eqref{gt:pullback-image} gives $J_0=I$.

For the induction assume given $\theta_k:M(k)\to B$ with
$\theta_k\alpha_k=q$, a quasi\hyp{}isomorphism. It factors as
$\theta_k=s_kq_k$, since $B$ is $n$-short. Maintain a surjective
quasi\hyp{}isomorphism $\eta_k:E(k)\to F(k)=M\times_B T(k)$ with
$\rho_k,\pi_k$ the two projections. Form the successor
\eqref{gt:successor}. The identity $q\rho_k=s_k\pi_k$ makes the
maps $qr_k:E'(k)\to B$ and $s_k:T(k)\to B$ agree on $E(k)$.
They therefore induce $\theta_{k+1}:M(k+1)\to B$ with
$\theta_{k+1}\beta_k=qr_k$. This is a quasi\hyp{}isomorphism
by two-out-of-three, and $\theta_{k+1}\alpha_{k+1}=q$.
Write $\theta_{k+1}=s_{k+1}q_{k+1}$.

The full map to the next pullback is now
\[
 E'(k)\longrightarrow F(k+1),\qquad
 e\longmapsto(r_k(e),q_{k+1}\beta_k(e)).
\]
It is well-defined by the identity just established.
Factor it through the relative Sullivan inclusion $\lambda_k$ and
surjective quasi\hyp{}isomorphism $\eta_{k+1}$; take the two
projections to define $\rho_{k+1}$ and $\pi_{k+1}$. The equalities
\eqref{gt:strict-coordination} hold on the nose. By
\eqref{gt:pullback-image} the new image ideal is again $I$.
Figure~\ref{gt:fig-full-map} displays the comparison used in this
step.

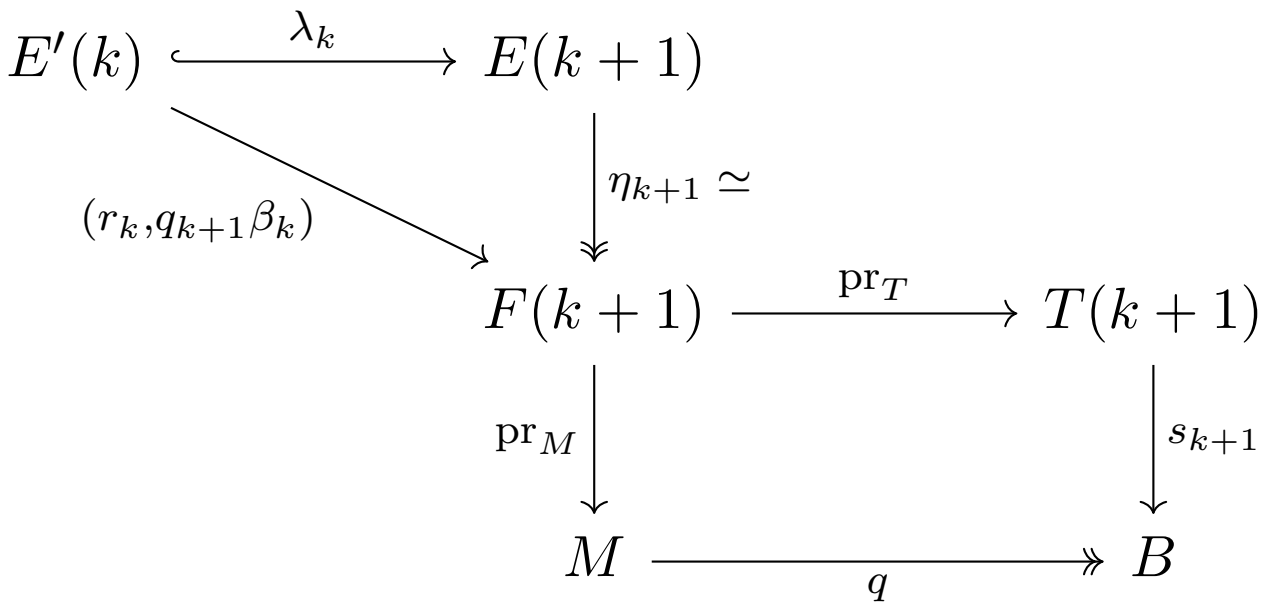
\begin{figure}[tbp]
\centering
\begin{tikzcd}[column sep=19mm,row sep=10mm]
 E'(k)\arrow[r,hook,"\lambda_k"]\arrow[dr,"{(r_k,q_{k+1}\beta_k)}"']&
 E(k+1)\arrow[d,two heads,"\eta_{k+1}\;\simeq"]\\
 &F(k+1)\arrow[r,"\operatorname{pr}_{T}"]\arrow[d,"\operatorname{pr}_M"']&
 T(k+1)\arrow[d,"s_{k+1}"]\\
 &M\arrow[r,two heads,"q"']&B
\end{tikzcd}
\caption{The full map to the next pullback is factored before defining the next retraction. The lower square is an ordinary pullback with a trivial fibration on its lower edge.}
\label{gt:fig-full-map}
\end{figure}

For completeness the needed connected factorizations may be taken
without degree-one generators. At the initial step $T(0)^1=F(0)^1=0$
and the inclusion of $M$ in $\mathcal G_n^T$ is injective on $H^2$
and an isomorphism there: the fiber of $p_n$ is at least
2-connected for $n\ge1$, as follows from the join of connected loop
spaces. Also $H^2(F(0))\cong H^2(T_n)\cong H^2(M)$. The initial
map is therefore an isomorphism on $H^2$. In the induction
$\operatorname{Aug}_n(M(k))$ has unchanged cochain components
through degree three when $M(k)^1=0$ and $M(k)^0=\Q$; consequently
$H^2(q_k)$ is an isomorphism. Equations \eqref{gt:stage} and
\eqref{gt:successor} show successively that $i_k$, $\rho_k$,
and the full map to $F(k+1)$ induce isomorphisms on $H^2$.
Lemma~\ref{gt:factorization} thus applies at each step, and the pushout along a relative extension keeps the first
cochain degree zero. This gives a complete strictly coordinated
branch of strictly 1-connected cdgas. When $n=0$, an acyclic
augmentation ideal of a minimal algebra forces $M=\Q$; the constant
unit tower then supplies the required existence. The converse
follows from \eqref{gt:finite-death} also at level zero.
\end{proof}

Compare the two ways of using the disks. Those in \eqref{gt:stabilized}
may first be enumerated and adjoined successively over a resolution
$E_{n,0}\twoheadrightarrow T_n$ of the fixed truncation. A chosen
retraction extends by \eqref{gt:disk-values}, and the images of the
kernels grow inside $I$ to fill $I$. This is a convenient
fixed-target correction process. In a complete tower the quotient
$T(k)$ is instead the truncation of the new $M(k)$. Theorem~\ref{gt:tower-bridge}
constructs those actual successors with compatible retractions.
The construction chooses the branch along with the retractions.

\section{Two geometric readings of the defect}\label{gt:geometry}

For an image ideal $J\subset M$, whether it comes from the Ganea
square or a retractive stage, put $Z_J=\mathbb R(M/J)$, where
$\mathbb R$ means derived rational realization. If $a_J:Z_J\to X$
is the map induced by the quotient, its rational homotopy cofiber
$F_J$ is modeled by
\begin{equation}\label{gt:cofibre}
 \Q\oplus J=M\times_{M/J}\Q.
\end{equation}
The quotient is surjective, so the displayed pullback computes the
homotopy pullback; the algebra comparison follows from
Chapter~\ref{ch:foundations}. The spatial cofiber is taken in the
rational homotopy category. Thus
$\widetilde H^*(F_J;\Q)\cong H^*(J)$. When $J=J_\rho$ the
coordination says precisely that $a_J$ is a rational equivalence,
or that this rational cofiber is contractible.

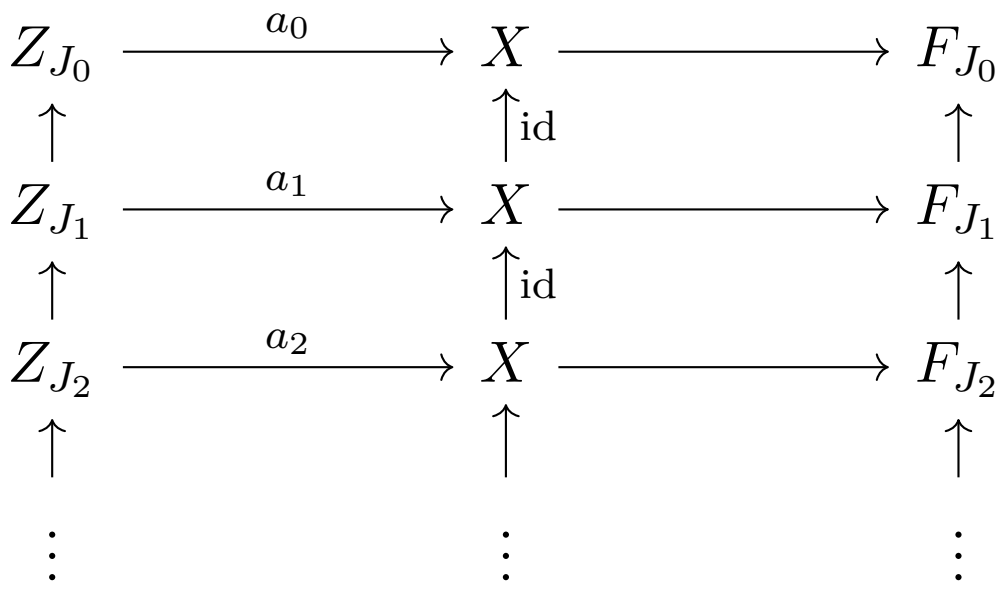
\begin{figure}[!htb]
\centering
\begin{tikzcd}[column sep=22mm,row sep=4mm]
 Z_{J_0}\arrow[r,"a_0"]&X\arrow[r]&F_{J_0}\\
 Z_{J_1}\arrow[u]\arrow[r,"a_1"]&X\arrow[u,"\id"']\arrow[r]&F_{J_1}\arrow[u]\\
 Z_{J_2}\arrow[u]\arrow[r,"a_2"]&X\arrow[u,"\id"']\arrow[r]&F_{J_2}\arrow[u]\\
 \vdots\arrow[u]&\vdots\arrow[u]&\vdots\arrow[u]
\end{tikzcd}
\caption{The inverse tower of quotient realizations and cofibers. The reduced cohomology of the right column is the directed system of defects; asymptotic Tate is exactly its classwise finite death.}
\label{gt:fig-defects}
\end{figure}

For a strictly coordinated tower the inclusion $J_k\subseteq J_{k+1}$
induces a map $Z_{J_{k+1}}\to Z_{J_k}$ over $X$ and a corresponding
map of cofibers. The tower of cofibers in
Figure~\ref{gt:fig-defects} is inverse, whereas the maps in
cohomology are direct. Asymptotic Tate asks for finite death of each reduced cohomology
class along this inverse tower of spaces. This condition is weaker
than nullhomotopy of the individual transition maps.

\begin{figure}[!htb]
\centering
\begin{tikzcd}[column sep=25mm,row sep=7mm]
 E\arrow[r,two heads,"\pi\;\simeq"]\arrow[d,two heads,"\rho_E"'] &T_n\arrow[d]\\
 M\arrow[r,"q_{\rho_E}"']&M/\rho_E(\ker\pi)
\end{tikzcd}
\caption{For the truncation resolution the ordinary square computes the homotopy pushout exactly when the image ideal is acyclic. This interpretation requires the top arrow to be a quasi-isomorphism.}
\label{gt:fig-truncation-pushout}
\end{figure}
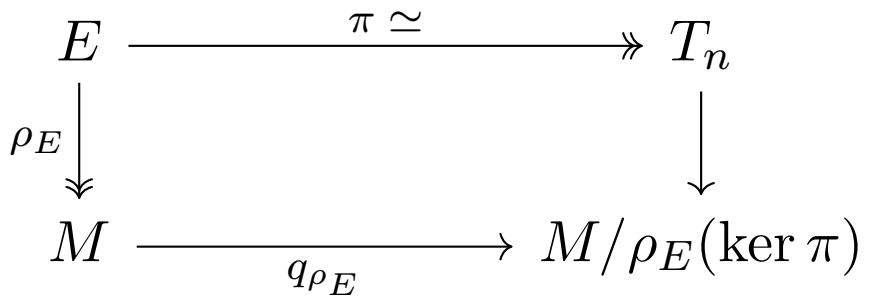

The square in Figure~\ref{gt:fig-truncation-pushout} concerns a
resolution of the truncation. Compare its top arrow with the one
in Figure~\ref{gt:fig-pushout}. Factor
$M\to T_n$ as $M\hookrightarrow E\xrightarrow[\simeq]{\pi}T_n$,
with $\pi$ surjective. For a retraction $\rho_E:E\to M$, the
ordinary pushout $M\otimes_E T_n$ is $M/\rho_E(\ker\pi)$. Since
$\pi$ is now a quasi\hyp{}isomorphism, the derived pushout of the
same diagram is equivalent to $M$. The comparison from derived
pushout to ordinary pushout is a quasi\hyp{}isomorphism if and
only if $\rho_E(\ker\pi)$ is acyclic.

When a coordinated Ganea section with image ideal $I$ is given,
the initial-stage construction in Theorem~\ref{gt:tower-bridge}
produces exactly such a resolution extending the section.\par
\GPReserve{7\baselineskip}
\label{rev:F04}Conversely, suppose the resolution has a coordinated
retraction $\rho_E$. Lift $\nu_n:\mathcal G_n\to T_n$ under $M$
along the trivial fibration $\pi:E\to T_n$. Composing the lift with
$\rho_E$ and applying the disk construction gives a coordinated
section of the actual Ganea map. The comparison over the fixed
truncation gives the common defect a geometric interpretation
even when the total spaces differ.

\section{Tests and examples}\label{gt:examples}

\subsection{The projective-space witness}

\label{gt:cp-disk}\label{edit:N44}
For $X=\mathbb{CP}^3_{\Q}$ let $M=(\Lambda(x_2,y_7),d)$ with
$dy=x^4$. The ideal $I=(y,x^4)$ is acyclic, since the quotient
is $\Q[x]/(x^4)$ and the projection is a
quasi\hyp{}isomorphism. It contains $\m^4$ and $[x^3]\ne0$ gives
the lower bound three. The initial lift in Theorem~\ref{gt:recognition}
has kernel image contained in $I$. One disk suffices to generate
the entire image ideal. Take $y$ as a basis element and set
\[
          \rho(e_y)=y,\qquad \rho(u_y)=x^4=d\rho(e_y).
\]
Both disk generators belong to $K_3^T$. We may send all other
disk generators to zero. The image ideal is contained in $I$
and now contains both of its generators, so $J_\rho=I$.
The tower of Theorem~\ref{gt:tower-bridge} then has
$J_k=(y,x^4)$ at every stage. The four affine charts in
Section~\ref{open:CP3} give the geometric presentation, and
Proposition~\ref{gt:local-poly} allows us to prescribe the section
on each of the four principal members.

\subsection{A section outside the image}

\begin{proposition}\label{gt:non-coordinated}
For $X=(S^2\vee S^4)_{\Q}$, $\Hnil(X)=1$ and $p_1$ admits a
section outside the coordinated classes for the fixed marking.
\end{proposition}
\begin{proof}
The wedge is formal and has cup-length one; hence
$\Hnil(X)=1$ by Example~\ref{q:ex:formal}. Its minimal algebra has
one generator $x$ of degree two and one generator $z$ of degree
four. To verify the latter assertion, construct the initial model:
$dx=0$, adjoin $y_3$ with $dy=x^2$, then $z_4$ closed to represent
the independent degree-four class. In degree five the only
possible monomial in this initial algebra is $xy$.
\label{rev:T16}Since $d(xy)=x^3\ne0$, there is no degree-five cycle
to kill at this stage. Thus $z$ is the only generator of degree four.

At level one a quotient of the minimal algebra has square-zero
positive ideal, so its differential is zero. To model this space, the quotient must have one-dimensional cohomology in each of degrees two and four and zero cohomology in every other positive degree. The one-dimensional degree-two and
degree-four components of the indecomposables imply that there is
exactly one possible kernel $I$: the kernel of the projection
killing all decomposables and all other generators. Thus every
coordinated retraction for the fixed $\nu_1$ induces the same map
$r_I\nu_1$ to $M/I$. Since $q_I$ is a trivial fibration, their
restrictions to $\mathcal G_1$ are homotopic under $M$.

On the other hand $G_1(X)$ is homotopy equivalent to the rational
suspension of $\Omega X$ (the first fiberwise join is a homotopy
pushout of two contractible path spaces along their homotopy
pullback). For $S^2\vee S^4=\Sigma(S^1\vee S^3)$ the
Bott--Samelson calculation gives
$H_*(\Omega X;\Q)=T(a_1,b_3)$; see the proof of
Lemma~\ref{open:frame}. In degree three the words $a^3$ and $b$
are independent. Therefore $H_4(G_1(X);\Q)$ has dimension two.
By the spherical-frame lemma the suspension is rationally a
wedge of spheres, and its degree-four homotopy group has rank
at least two. The base has $\pi_4(X)$ of rank one by the minimal
model calculation above. Choose a nonzero class in the kernel
of $\pi_4(p_1)$. Start with the coordinated section $\sigma_I$
provided by Theorem~\ref{gt:recognition}.

Modify its restriction to the four-sphere by this nonzero class,
leaving the two-sphere restriction unchanged. The wedge property
and rationalization give a map $X\to G_1(X)$ whose composite with
$p_1$ is still the identity up to homotopy. Fibration replacement
makes it a section. Its underlying homotopy class differs from
that of the original section on the four-sphere. In fact this
modification yields distinct classes indexed by multiples of the
kernel element. Only the original class is coordinated for this
fixed comparison.
\end{proof}

\label{edit:N45}For the modified class, every representative fails the
quasi-isomorphism test $M\to Q_\rho$.
By Theorem~\ref{gt:recognition}, passing that test would put the
representative in the unique coordinated class $[\sigma_I]$. A different difficulty occurs when a
particular lift over $M/I$ yields too small an ideal. There the disk
construction enlarges the image to $I$ while preserving the section class.

So far we have started with a marked map and asked which sections
recover a strict quotient. We now start with attaching maps. Which
choices of representatives and which relations among their faces
must we retain in order to recover a quotient at the same level?
\chapterfinish
\chapter{Coordinated Cofibrations}\label{ch:12}\label{ch:cofibrations}

Begin with the rational projective plane. Its four-cell is attached to its two-sphere by a Hopf map. The two-sphere provides a primary direction, while the second cell has to remember a bracket and a coefficient. Subdividing a parameter disk must preserve both. We will see this small example in coordinates before treating the general attachment problem.

\chaptergoal{Pass from a bounded Lie presentation to actual attachments, preserving the primary classes through the last stage.}{At each level $n\ge2$, the existence of a coordinated cofibration presentation is equivalent to the strict quotient bound $\Hnil(X)\le n$ (Theorem~\ref{geo:main}).}

\section{What the construction has to remember}
Read a presentation from the inside out. Over a wedge of rational spheres
sit families of characteristic disks. Their restrictions to common faces
must agree as maps. A collar compares a prescribed boundary with a
representative of controlled size. At the end the primary directions must
still be independent in the homology of the full Lie model. This last
test sees combinations coming from different layers.

Which orientations fix the signs? Which faces are prescribed before a disk
is filled? Which classes are still independent after all disks have been attached?
Example~\ref{geo:early-cp2} illustrates the distinction between
Lie degree, parameter dimension, sphere index and layer weight.
For a first reading, Definitions~\ref{geo:marked-operation-data},
\ref{geo:prefix-definition}, and~\ref{geo:def:admissible-presentation}
describe the resulting object, and Theorem~\ref{geo:main} gives its
criterion. The intervening lemmas construct the data required by
those definitions and prove their coefficient bounds.

The construction proceeds through normalization in each filtered subcomplex, realization of a calibrated attaching disk, and terminal
capture. A closed terminal representative gives a sphere with
constant collar. The general relative collar theorem treats a
prescribed boundary.

The Lie algebras here are positively graded, so their classifying
spaces are simply connected. Lie generators of degree one,
corresponding to rational two-spheres, are allowed.
We retain the grading conventions of Section~\ref{found:grading-conventions}:
$s$ shifts algebraic degree, whereas $\Sigma$ denotes suspension of
spaces. Parameter dimension, sphere index, coefficient degree, and layer weight are additional
data of a coordinated presentation, defined in this chapter.
The broader cdga category of Chapter~\ref{ch:foundations} admits
degree-one generators. Here we use the simply connected case of
geometric recognition.

\section{The cellular criterion before calibration}
\label{geo:light}
The following criterion records the cellular Lie data before any
choice of parameterized maps. It gives the existence result in its
shortest form. The subsequent sections retain the actual families
and their prescribed restrictions.

\begin{proposition}[Cellular criterion without calibration]
\label{geo:light-criterion}
Let $X$ be a simply connected rational space of finite type and $n\ge2$.
Then $\Hnil(X)\le n$ if and only if $X$ has a positive finite-type
free dg Lie model $\LL(E_1\oplus\cdots\oplus E_n)$ with the following data.
Put $P=E_1$ and $L=\LL(E_1\oplus\cdots\oplus E_{n-1})$.
\begin{enumerate}
\item On $L$, $\partial=\plin+\pquad$, $\partial P=0$, and
$\ker(\pquad|_{E_1\oplus\cdots\oplus E_{n-1}})=P$. For $1<i<n$,
\[
 \plin(E_i)\subseteq\bigoplus_{j<i}E_j,\qquad
 \pquad(E_i)\subseteq\sum_{a+b\le i}[E_a,E_b].
\]
\item For each homogeneous terminal generator $t\in E_n$ there are
$a_t,\rho_t,h_t\in L$ such that
\[
 \partial t=a_t+\rho_t+\partial h_t,\qquad
 \partial a_t=0,\quad \rho_t\in\LL(P),
\]
where $a_t$ lies in the degree-$|t|-1$ part of
\[
 \sum_{2\le i<n}E_i+
 \sum_{\substack{i+j\le n\\i,j\ge1,\ \max(i,j)\ge2}}[E_i,E_j].
\]
\item The inclusion of $P$ induces an injection into the homology
of the full model, including its terminal generators.
\end{enumerate}
The named layers give a rational cellular presentation by at most
$n$ cone attachments, with empty layers allowed.
\end{proposition}
\begin{proof}
Given a strict quotient, Theorem~\ref{q:thm:lie} gives the filtered
linear--quadratic model. Choose graded complements to its filtration.
For a terminal generator, split its differential into the summands
involving a nonprimary letter and the purely primary part. The latter
is closed, so the former is closed as well; take $h_t=0$.
Conversely replace $t$ by $t-h_t$. This is an invertible triangular
change of generators fixing $L$. Its differential is $a_t+\rho_t$.
Apply Proposition~\ref{lie:terminal-capture}, with
$F_i=\bigoplus_{j\le i}E_j$ for $i<n$ and $F_n=F_{n-1}$.
All its hypotheses are exactly the three conditions above.
The cellular interpretation follows from the free Lie attachment
rule \eqref{q:eq:cell-model}, since each differential lies in earlier
layers. In degree one an attaching circle is null in the simply
connected prefix, so a closed terminal generator gives a two-sphere.
\end{proof}

\paragraph{A first stopping point.}\label{edit:N46}
For a question of existence in Lie theory,
Proposition~\ref{geo:light-criterion} already gives the answer.
Return, however, to the four-cell of the projective plane.
The bracket tells us its attaching class. To use the cell in
another attachment we still need a parameterized disk, its
specified faces and a comparison that preserves the coefficient.
Definition~\ref{geo:def:admissible-presentation} will bring these
three pieces together.

At level two the prefix is the primary wedge and all attaching
cycles are primary. The cancellation in Corollary~\ref{q:cor:two-cones}
allows a primary wedge whose generators survive independently.

\paragraph{Definition at levels zero and one.}\label{geo:initial-cofibrations}
A level-zero presentation is an equivalence from the point to $X$.
A level-one presentation is an equivalence from a rational wedge
of named spheres of dimensions at least two to $X$, with finitely
many spheres per dimension. The wedge may be empty.

\begin{example}[A four-cell and its two parameters]
\label{geo:early-cp2}
For $\mathbb{CP}^2$, take $\LL(a,b)$ with $|a|=1$, $|b|=3$,
$\partial a=0$, $\partial b=\tfrac12[a,a]$. The primary sphere has
spatial degree two; the four-cell is attached by the rational Hopf
class with the orientation fixed by \eqref{found:eq:whitehead-sign}.
Give $a$ weight one and $b$ weight two. Use parameter dimension
$\delta(a)=0$, $\delta(b)=2$; both sphere indices are one. The boundary
of the characteristic has parameter degree one and coefficient Lie
degree two. The bracket starts with sphere index two and parameter
dimension zero. One \emph{promotion} lowers that index to one and
adds one parameter, keeping Lie degree two
(Definition~\ref{geo:promotion-definition}).\label{edit:N47}
The new parameter carries the normalized constant one-form.
Write $\beta=\tfrac12[a,a]$ and use barycentric coordinates on
$\Delta^2$. An explicit closed polynomial family, with Lie coefficients
on the left, is
\[
 \beta\otimes(t_1\,dt_2-t_2\,dt_1)
     -b\otimes 2\,dt_1\,dt_2 .
\]
To check closure, use $\partial\beta=0$, $|\beta|=2$ and
$\partial b=\beta$. Differentiating the first form gives
$2\,dt_1\,dt_2$, so the two terms in the total differential cancel. The restrictions to faces one and two
are zero; on face zero the one-form is $dt_2$. Its integral is one,
while the top integral is $-b$. The signs of
\eqref{geo:integration-signs} are $+1$ on this edge and $-1$ on
this triangle. The normalized readings are therefore $\beta$ and $b$.
The two coefficients have degrees two and three and weight two.
Lemma~\ref{geo:calibrated-disk} realizes the disk relative to its
whole boundary, and Proposition~\ref{geo:cellular-normalization}
provides the general construction. At level two, $S_2=0$ and the
last attaching map is purely primary.

\phantomsection\label{edit:N48}
For the disk of $b$, the Lie degree is $3$ and two parameters
vary, so the sphere index is $3-2=1$. The cost $b(m)$ of a
monomial $m$ is the sum of the Lie degrees of its letters, counted
with multiplicity. The weight $w(m)$ sums their layer weights
instead. For the single letter $b$ the cost is therefore $3$
and the weight is $2$. On the boundary, $[a,a]$ has cost
$1+1=2$ and weight $1+1=2$. Thus the cost drops by one while
the weight stays fixed. Table~\ref{tab:geometric-parameters}
defines all five parameters. Example~\ref{geo:CP2-parameters}
compares the disk with its attaching sphere.
\end{example}

The general proof follows the calculation above. We normalize
the signs within bounded coefficient complexes, realize the
cellular source and reduce the terminal attaching cycles to the
closed short condition. We use the relative collar theorem when the
prescribed body has nonzero differential.

\section{A library of calibrated rational operations}
\label{geo:library}

In the example above, $\tfrac12[a,a]$ specifies the attaching
class. To attach a disk we need an actual map, its parameters and
its restrictions to all faces. Working with formal generators lets
us construct these families and compare their boundaries before
we choose the space to which the disks will be attached.

Ordered rational spheres first give a surjective comparison with
constant-form Lie expressions. A pullback then couples each geometric
operation to its prescribed polynomial calibration. All this takes
place on the formal generators. Simplex forms and their restrictions
are those of Section~\ref{apl:forms}.

\paragraph{Three lifting problems.}\label{geo:three-lifts}
The same elementary property of a trivial fibration will serve
three times. If the bottom simplex and a compatible lift of its
boundary are given, we can fill the upper simplex.
\begin{enumerate}
\item On the ordered spheres the bottom simplex is a constant-form
expression. We lift it to a word in a free simplicial group
(Proposition~\ref{geo:universal-fibration}).
\item For a characteristic disk we prescribe the integrals on all
faces. The Whitney map and Dupont's contraction let us lift these
chain data to polynomial forms inside the allowed coefficient
subcomplex (Lemma~\ref{geo:PL-lifting}).
\item We then need actual operations with those calibrations.
Rezk's change of theory gives the weak equivalence on a cofibrant
source. Surjectivity makes the unit a fibration, so we can keep
every previously chosen face (Lemma~\ref{geo:unit}).
\end{enumerate}
For a first reading, use these three lifting statements to follow
one disk through Proposition~\ref{geo:realization}.

\subsection{Ordered rational spheres and constant forms}

The order of the sphere factors fixes the product signs once and for
all. Rational coordinates on their simplices allow a coefficient to
be inserted into a map before taking homotopy groups.

Let $B\Q$ be the nerve of the additive group $\Q$, with its usual
basepoint, and put
\[
 K_p=(B\Q)^{\wedge p}\qquad(p\geq1).
\]
The factors are ordered.  Concatenation identifies
$K_p\wedge K_q$ with $K_{p+q}$.  The reduced integral homology of
$K_p$ is $\Q$ in degree $p$\index{rational sphere@rational sphere!ordered model} and zero otherwise.
For $p=1$ this follows by writing $\Q$ as a filtered union of
infinite cyclic groups. The integral K\"unneth theorem gives the
smash powers since $\Q$ is flat over $\Z$.  For $p\geq2$
the space is simply connected and has the rational homotopy type of a
sphere; $K_1=B\Q$ is the rational circle.  Only its suspension is
used as a primary space; all classifying spaces below are simply
connected.  Write $F$ for the reduced
free simplicial group functor\index{free simplicial group}. Its standard comparison
$F(W)\simeq\Omega\Sigma W$ will be used throughout
\cite[Theorem~V.6.15 and Corollary~V.6.17, pp.~294--295]{GoerssJardine}.

For a simplex $(q_1,\ldots,q_s)$ of $B\Q$, set
$c_0=0$ and $c_j=q_1+\cdots+q_j$, and define
\[
 \omega=\sum_{j=0}^s c_j\,dt_j.
\]
These closed forms are compatible with all faces and degeneracies.
For the face $d_0$, which deletes $q_1$, subtract $c_1$ from each coefficient. The form stays the same because $\sum dt_j=0$.  Its integral on the
edge $(1)$ is one.  Taking products gives forms $\omega_p$ on $K_p$
such that
\begin{equation}\label{geo:ordered-forms}
 \omega_p^2=0,\qquad \omega_p\omega_q=\omega_{p+q}.
\end{equation}
The product in the second identity of \eqref{geo:ordered-forms} means
the product of the pullbacks
from the two factors of $K_p\wedge K_q$; the forms vanish on the
wedge and therefore descend to the smash product.
The first identity also holds when $p$ is even: each individual
degree-one factor is repeated in the square.

We use homological grading on Lie algebras and the totalization
convention
\[
 d_{\mathrm{tot}}(x\otimes\alpha)=\partial x\otimes\alpha+
                 (-1)^{|x|}x\otimes d\alpha,
 \qquad
 [x\otimes\alpha,y\otimes\beta]
   =(-1)^{|\alpha||y|}[x,y]\otimes\alpha\beta.
\]
Thus a form of degree $j$ lowers total degree by $j$.
Here $\Omega_\bullet=\APL(\Delta^\bullet)$ is the
simplicial cdga of \eqref{apl:barycentric}; its families and simplicial
operators were fixed in Section~\ref{apl:forms}.
Thus $\Omega_s=\APL(\Delta^s)$, and parameterized
families on $S$ use $\APL(\Delta^s\times S)$.
For a positive differential graded Lie algebra $L$, its simplicial
exponential group is
\[
 \exp_\bullet(L)=\exp Z_0(L\otimes\Omega_\bullet).
\]
The Baker--Campbell--Hausdorff series is finite on each simplex because
the form degree is bounded.  The natural identification of homotopy
groups with $H_*(L)$ respects Samelson products
\cite[Theorem~6.2, and Corollary~7.2]{BerglundExp}.

The constant forms isolate the part of the polynomial model that is
read directly as a Lie coefficient. Their normalization has only one
nonzero degree. This small model will provide the first exact
comparison used throughout the construction.

Let $V_s$ denote the vector space of constant one-forms\index{constant form} on
$\Delta^s$, with basis $dt_1,\ldots,dt_s$, and set
$C_s^j=\Lambda^jV_s$.  For a positively graded Lie algebra $A$ with
zero differential, define
\[
 \Gamma_c(A)_s=
 \exp\left(\bigoplus_{j=1}^s A_j\otimes C_s^j\right).
\]
This is a simplicial group.  Constant forms are closed, so there is a
natural inclusion $\Gamma_c(A)\to\exp_\bullet(A)$.

\begin{lemma}\label{geo:constant-normalization}
The normalized chain complex\index{normalization@normalization!constant forms} of the simplicial vector space
$C_\bullet^j$ is $\Q$ in degree $j$ and zero in all other degrees.
The inclusion $\Gamma_c(A)\to\exp_\bullet(A)$ is a weak equivalence.
\end{lemma}
\begin{proof}
Use the normalization $\mathrm N_s=\bigcap_{i=1}^s\ker d_i$.
For $i>0$, the face $d_i$ sets $dt_i$ equal to zero.  An exterior
monomial in every kernel must therefore contain all of
$dt_1,\ldots,dt_s$.  It can occur in exterior degree $j$ precisely
when $s=j$.  The remaining face is zero by dimension.
Consequently $\mathrm N C^j=\Q[j]$, with generator
$\vartheta_j=j!\,dt_1\cdots dt_j$ of integral one.

The logarithm identifies the underlying simplicial sets of
$\Gamma_c(A)$ with the corresponding simplicial vector spaces.
It follows that $\pi_j\Gamma_c(A)=A_j$.  Integration identifies
the same generator with its image in
$\pi_j\exp_\bullet(A)=A_j$; hence the inclusion induces all
homotopy isomorphisms.
\end{proof}

We next compare free simplicial groups on rational spheres with free
graded Lie algebras. Both parts of the
following proposition will matter: the weak equivalence identifies
homotopy, while surjectivity allows extension relative to already
chosen faces.

Put $\epsilon_p=(-1)^{p(p-1)/2}$.  Given a finite list of positive
integers $\boldsymbol p=(p_1,\ldots,p_r)$, define the wedge and Lie algebra
\[
 W_{\boldsymbol p}=\bigvee_iK_{p_i},\qquad
 A_{\boldsymbol p}=\LL(x_1,\ldots,x_r),\quad |x_i|=p_i.
\]
The maps $K_{p_i}\to\Gamma_c(A_{\boldsymbol p})$ defined by
$\exp(\epsilon_{p_i}x_i\omega_{p_i})$ extend uniquely to
\begin{equation}\label{geo:theta}\index{calibration@calibration!free-sphere comparison}
 \Theta_{\boldsymbol p}:F(W_{\boldsymbol p})
          \longrightarrow\Gamma_c(A_{\boldsymbol p}).
\end{equation}

\begin{proposition}\label{geo:universal-fibration}
The map \eqref{geo:theta} is a trivial fibration of simplicial groups\index{trivial fibration@trivial fibration!sphere comparison}.
It is natural for inclusions of generators and projections that
delete generators.
\end{proposition}
\begin{proof}
Fix simplicial degree $s$.  The cumulative sums
$(c_1,\ldots,c_s)$ of a simplex of $B\Q$ range over all of $\Q^s$.
Thus the generating maps realize $\exp(\epsilon_p x\eta)$ for every
decomposable constant $p$-form $\eta$.

Let $w$ be a bracket word of degree $k$, and let
$\eta=\alpha_1\cdots\alpha_k$ be a decomposable constant $k$-form.
Distribute these one-forms among the occurrences of the letters of
$w$, according to their degrees.  Form a group commutator with the
same bracket tree.  Every term beyond its leading Lie bracket repeats
the decomposable form assigned to one of its branches and is zero.
The result is exactly $\exp(\pm w\eta)$.  Orientations give the
required sign, and a rational scalar can be put in one $B\Q$ factor.
Repeated occurrences of a letter are supplied with separate blocks
of forms.

Every element of the target Lie algebra is a finite sum of such
terms.  First realize its component of lowest form degree.  The
error caused by multiplying exponentials has strictly higher form
degree.  Correct that degree and continue.  The procedure stops at
degree $s$, proving degreewise surjectivity.

The space $\Sigma W_{\boldsymbol p}$ is simply connected and has
rational reduced integral homology.  It is therefore already
rational: its rationalization is an integral homology equivalence
between simply connected spaces.  Its loop homotopy Lie algebra is
the free graded Lie algebra on the named generators, by the rational
suspension calculation (equivalently, the zero-differential free Lie
model of a rational wedge of spheres; see \cite[Part~II,
Corollary~6.2, p.~260]{Quillen1969}).  The composite
of \eqref{geo:theta} with
$\Gamma_c(A_{\boldsymbol p})\to\exp_\bullet(A_{\boldsymbol p})$
identifies those generators up to fixed orientation signs and hence
induces an isomorphism on every Lie word.  It is a weak
equivalence.  Lemma~\ref{geo:constant-normalization} and two-out-of-three
show that \eqref{geo:theta} is a weak equivalence.  Finally, a
degreewise surjective map of simplicial groups is a Kan fibration.
The asserted naturality holds on generators and therefore holds
strictly on the free groups.
\end{proof}

An immediate consequence is that prescribed compatible faces can be
extended whenever their images extend in the constant-form target.
In particular, equalities between primary Lie expressions can be
realized by homotopies whose target image is stationary.
The same applies to homotopies between these homotopies and to every
finite diagram of higher faces. These lifts are chosen as part of
the calibrated library.

\subsection{Operations with parameters and promotions}

A characteristic map is a family with boundary. Promotions let us
vary the number of parameters while preserving the coefficient being
read. They link the cellular construction to its filtration by
parameter dimension. More precisely, a characteristic is a
chosen cell simplex together with its evaluated parameter disk and
attaching face; its Lie chain is obtained by signed
integration. Definition~\ref{geo:marked-operation-data} collects these
conventions with the marked operation data.

\begin{definition}[Polynomial and calibrated operations]
\label{geo:operations-definition}
For positive integer sphere indices, the polynomial operations\index{algebraic theory@algebraic theory!polynomial operations} from a list
$\boldsymbol p$ to the sphere index $N$ form the simplicial vector space
\begin{equation}\label{geo:E-theory}
 \mathscr E(\boldsymbol p;N)_q
   =\bigoplus_{j\geq0}(A_{\boldsymbol p})_{N+j}\otimes C_q^j.
\end{equation}
All sums representing individual operations are finite.  An element
is a Lie expression of total degree $N$.  Substitution of Lie
expressions and multiplication of forms define composition, with the
totalization signs above.  Associativity, units, and compatibility
with simplicial operators follow from the corresponding identities
for substitution and exterior multiplication.

Concretely, an $\mathscr E$-algebra is a family of simplicial rational
vector spaces $(Y_N)_{N>0}$ with evaluation maps
\[
 \mathscr E(\boldsymbol p;N)\times
       Y_{p_1}\times\cdots\times Y_{p_r}\longrightarrow Y_N
\]
for the operations \eqref{geo:E-theory}, compatible with units,
substitution, and simplicial operators.
The linear and bracket operations, and the parameter-dependent
promotions below, are part of this structure.

The algebraic operation space is only half of the construction. We
require a geometric operation to come with a calibration in that space.
A pullback expresses this requirement without assuming injectivity
of the calibration map.

For $\alpha\in\mathscr E(\boldsymbol p;N)_q$, the formula
\[
 \log\kappa(\alpha)=\epsilon_N\alpha\omega_N
\]
defines a parameterized map from $K_N$ into
$\Gamma_c(A_{\boldsymbol p})$. The following pullback defines
the calibrated operations:\index{algebraic theory@algebraic theory!geometric operations}
\begin{equation}\label{geo:T-theory}
 \mathscr T(\boldsymbol p;N)=
 \operatorname{Map}_*(K_N,F(W_{\boldsymbol p}))
 \mathop{\times}_{\operatorname{Map}_*(K_N,\Gamma_c(A_{\boldsymbol p}))}
 \mathscr E(\boldsymbol p;N).
\end{equation}
An element $(f,\alpha)$ of this pullback is a \emph{calibrated
operation}\index{calibrated operation}\index{geometric operation}: it consists of a geometric map with its
polynomial calibration and the displayed equality of their comparisons.
The collection of these operation spaces, with their parameter
faces and substitutions\index{parameter@parameter!faces}, is the \emph{calibrated operation library}.
Its theory structure is verified next.

A $\mathscr T$-algebra uses the same substitution rule as an
$\mathscr E$-algebra, \label{ed:sort}with a simplicial group in each sort $N>0$. Write
$\varphi:\mathscr T\to\mathscr E$ for the projection and
$\mathsf F_{\mathscr E}$, $\mathsf F_{\mathscr T}$ for the free
algebra functors on pointed families of simplicial sets. Change of
theory gives the adjunction
$\varphi_!:\mathscr T\text{-alg}\rightleftarrows
\mathscr E\text{-alg}:\varphi^*$, where $\varphi^*$ restricts
the operations.
\end{definition}

\begin{proposition}\label{geo:theory-comparison}\index{change of theory@change of theory}
The pullbacks \eqref{geo:T-theory} form a simplicial algebraic theory.
Their projections define an operationwise trivial fibration
$\varphi:\mathscr T\to\mathscr E$. Each component has strict group
operations.  For every simplicial group $G$, the family
$\operatorname{Map}_*(K_N,G)$ is naturally a $\mathscr T$-algebra.
\end{proposition}
\begin{proof}
The projection is a trivial fibration because it is the pullback of
$\operatorname{Map}_*(K_N,\Theta_{\boldsymbol p})$.
Composition of geometric operations is free extension followed by
substitution. Here is the compatibility that makes the pullback
closed under this composition. Suppose $(f,\alpha)$ has input sphere indices
$p_1,\ldots,p_r$ and output sphere index $N$, and $(g_i,\beta_i)$ has output
sphere index $p_i$. Pull all parameter forms back along the common parameter
diagonal. Substitution into the constant-form Lie algebra then sends
each named generator as follows:
\[
 \exp(\epsilon_{p_i}x_i\omega_{p_i})
 \longmapsto
 \exp(\epsilon_{p_i}\beta_i\omega_{p_i})
 =\kappa(\beta_i).
\]
The same identity holds after free group extension, because it holds
on the generators. Consequently, if $\boldsymbol r$ is the combined
list of inputs, then
\begin{equation}\label{geo:substitution-calibration}
 \Theta_{\boldsymbol r}\,f(g_1,\ldots,g_r)
       =\kappa\bigl(\alpha[\beta_1,\ldots,\beta_r]\bigr).
\end{equation}
The Koszul signs in this formula are those of multiplication
in the totalized Lie algebra. The factor $\epsilon_{p_i}$ is already
present on both sides at each input and cancels in the comparison.
This proves closure under composition. Identity
operations, repeated inputs, and deletion of an input are the
corresponding free-group substitutions, so their identities and all
simplicial faces are preserved as well.

Multiplication, inverse, and unit of maps $K_N\to G$ correspond to
addition, negation, and zero in the target. All logarithms carry
the factor $\omega_N$, so $\omega_N^2=0$ kills every bracket term.
Their group identities hold strictly as identities of maps.  Evaluation
and precomposition then give the stated action on mapping spaces.
\end{proof}

\begin{definition}[Promotions and coefficient degree]
\label{geo:promotion-definition}
The promotion\index{promotion} $x\vartheta_j$, with $|x|=N+j$, promotes an input
of sphere index $N+j$ to an output of sphere index $N$.  It is a $j$-simplex of
operations with zero faces. For $j>0$ the parameter simplex is
essential to this description. Its geometric lifts and all their prescribed
faces are included in the calibrated operation library.

\label{ed:operation}An \emph{operation expression}\index{operation expression} is a finite
expression in named cells formed by the library's operations and
substitution. Its calibration is the evaluated polynomial family.
The marked operation data of Definition~\ref{geo:marked-operation-data}
retain the domains, evaluations and prescribed faces of such expressions.
Write $b(m)$ for the sum of the Lie degrees of the occurrences
in a monomial $m$. An expression has \emph{coefficient degree}
\index{coefficient degree} at most $R$ if $b(m)\le R$ for each
monomial in it.
Promotions change the sphere index and the number of parameters but preserve
this coefficient degree. For a simplicial parameter domain $Q$, substitution of
closed families in $L\otimes\APL(Q)$ gives a differential graded Lie morphism
on the free Lie algebra. An operation expression of coefficient degree at most
$R$ therefore evaluates to coefficients of Lie degree at most $R$,
on all faces at once.
\end{definition}

\section{Normalization with coefficient bounds}
\label{geo:normalization-section}

Normalization translates characteristics into chains. We construct
a comparison that is surjective on chains and a quasi\hyp{}isomorphism
within every bounded part of the coefficient filtration. At the top degree of a filtered piece,
this will turn a closed short expression into a sphere. For a
relative cycle it will instead place the boundary in the primary
source, where a collar can be chosen under the lower degree bound for the boundary.

\subsection{Parameter dimension, sphere index, and coefficient degree}

The Lie degree determines the spatial cell dimension. The parameter dimension counts
its simplex parameters; its sphere index is the Lie degree minus
the parameter dimension.
The degree bounds the Lie coefficients. The weight records the layer. These
quantities will be kept distinct.

\begin{definition}[Parameter dimension, sphere index, weight, and the coefficient filtration]
\label{geo:grading-data}
Let $L=(\LL(W),\partial)$ be a positive triangular free differential graded
Lie algebra, with a specified homogeneous basis of named generators.
Here triangular means that the differential of each generator uses only
earlier generators. In the present positive grading it is enough to
order generators by degree, since every generator occurring in $\partial e$
has degree strictly less than $|e|$. Let $P\subseteq W$ be the
subspace spanned by a chosen subset of the closed generators; these
are the primary generators.

A set of named generators is \emph{closed under dependencies} if it
contains every generator occurring in the differential of any of
its members. The free dg Lie subalgebra on such a set will be called
an \emph{initial subalgebra}\index{initial subalgebra}.
Thus the initial subalgebras depend only on the differential and
the named generators. Every finite set has finite dependency closure
because each differential has finite support and every
dependency strictly lowers the positive Lie degree. The primary
subalgebra and every layer prefix used below are initial in this
sense.

The free Lie algebra has its canonical multigrading by the number of
occurrences of each named generator. We impose bounds on these
multihomogeneous components, independently of any choice of a Hall
basis or of a written bracket expansion. Give the named generators
nonnegative parameter dimensions $\delta(e)$\index{parameter dimension}, extended additively to this
multigrading, such that
\begin{equation}\label{geo:depth}
 \delta(e)\leq |e|-1,\qquad
 \delta(\gamma)\leq\delta(e)-1
       \quad\text{whenever $(\partial e)_\gamma\ne0$}.
\end{equation}
Here $(\partial e)_\gamma$ is the component of multidegree $\gamma$.
The sphere index\index{sphere index} of $e$ is $N_e=|e|-\delta(e)>0$.  Primary closed generators
have parameter dimension zero. Positivity suffices for existence.
We may assign parameter dimension zero to primary generators and dimension
$|e|-1$ to the other generators. We call this the canonical parameter dimension
choice relative to $P$. Positivity and $|\partial e|=|e|-1$ give
\eqref{geo:depth}. More economical choices are allowed, but a parameter dimension
choice is fixed once and restricted unchanged to each initial
subalgebra.

For each positive sphere index $N$, define a chain complex
\begin{equation}\label{geo:Rees}
 \mathcal R_N(L)_q
 =\bigoplus_{\delta(\gamma)\leq q}(L_{N+q})_\gamma
       \quad(q\geq0),
 \qquad d:\mathcal R_N(L)_q\to\mathcal R_N(L)_{q-1}.
\end{equation}
The inequality \eqref{geo:depth} restricts $\partial$ to this complex;
its chain degree is the Lie degree minus $N$. We call it the Rees complex\index{Rees complex}
because it records the parameter dimension by the formal promotion variable below.  We write $b(m)=|m|$
for coefficient degree and $w(m)$ for an optional additive positive
weight\index{weight}. Thus the filtered piece $b\le R$\index{coefficient filtration@coefficient filtration} of \eqref{geo:Rees} is exactly the brutal
truncation in chain degrees $q\leq R-N$:
\[
 \mathcal R_N(L)_{b\leq R,q}=
 \begin{cases}\mathcal R_N(L)_q,&N+q\leq R,\\0,&N+q>R.\end{cases}
\]
It is a subcomplex because $\partial$ lowers Lie degree.
\end{definition}

Formally a
monomial can be written $m\varepsilon^j$, where
\mbox{$j=\sum N_{e_i}-N\geq0$}.  The promotion symbol has bidegree
$(\text{sphere index},\text{chain degree})=(-1,1)$ and total degree zero.
We therefore use polynomial powers of this symbol.
On generators the differential is, in this notation,
\[
 d_{{\mathrm R}}e
  =\sum_\gamma
       \varepsilon^{\delta(e)-1-\delta(\gamma)}(\partial e)_\gamma.
\]
In any term of $d_{{\mathrm R}}^2e$ the total exponent is
$\delta(e)-2-\delta(m')$, independent of the intermediate word.
Thus $d_{{\mathrm R}}^2=0$ follows from $\partial^2=0$.

We record the signs needed to compare these complexes with forms.
For a closed total form of sphere index $N$, let $I_q$ be integration of its
top parameter component.  Stokes' formula gives
$\partial I_q=(-1)^{N+q}I_{q-1}d_0$.  Hence the chain map is
\begin{equation}\label{geo:integration-signs}\index{integration@integration!sign convention}
 \mu_{N,q}=(-1)^{Nq+q(q+1)/2}I_q.
\end{equation}
For $x$ of sphere index $N$ and chain degree $p$, and $y$ of sphere index $M$ and
chain degree $q$, use the normalized bracket\index{shuffle bracket}
$\{x,y\}=(-1)^{Nq}[x,y]_{\mathrm{shuffle}}$.
It has the total-degree Leibniz sign, and its image under $\mu$ is
$[\mu x,\mu y]$.  If a raw promotion of order $j$ is placed to the
right of an input of sphere index $K$, multiply it by
$(-1)^{Kj+j(j-1)/2}$.  This is the ratio of the two signs in
\eqref{geo:integration-signs}; the resulting promotion preserves
the coefficient read by $\mu$ and commutes with the differential.

\subsection{Free normalization and relative polynomial lifting}

The free normalization comparison preserves every multidegree and
hence both coefficient degree and weight. The polynomial lifting comparison
extends a disk relative to its complete prescribed boundary.
Multiplicativity is supplied by the shuffle calculation.

We make the source of the free comparison precise. For a family of
chain complexes $V_N$, a homogeneous $v\in(V_N)_p$ has sphere index $N$,
chain degree $p$, and total Lie degree $N+p$. Form the free Lie
algebra with the Koszul signs of total Lie degree. For a bracket word
of input sphere indices $N_1,\ldots,N_r$, allow a formal promotion of order
$j\geq0$ precisely when $N_1+\cdots+N_r-j>0$. It has output sphere index
$N_1+\cdots+N_r-j$ and chain degree equal to the sum of the input
chain degrees plus $j$. Promotions are identified with a single
promotion applied after the bracket and preserve the word's
multidegree. The differential is induced from the $V_N$, with the
total-degree Leibniz rule; normalized promotions use the signs in
\eqref{geo:integration-signs}. This is the free bigraded Lie algebra
with positive-index promotions used below.

\begin{lemma}\label{geo:free-normalization}\index{normalization@normalization!free Lie algebra}
For a pointed family of simplicial sets $J=(J_N)_{N>0}$, put
$V_N=\mathrm N\widetilde\Q[J_N]$.  The shuffle map is a natural
quasi\hyp{}isomorphism from the free bigraded Lie algebra on the $V_N$,
with the allowed positive-index promotions, to
$\mathrm N\mathsf F_{\mathscr E}(J)$.  Here normalization is taken sort by sort, and a promotion of order
$j$ lowers the sphere index by $j$, raises chain degree by $j$, and is allowed
only when its output sphere index remains positive.  The map preserves every
multidegree of the generators, and hence every bound on coefficient degree or on an
additional positive weight.
\end{lemma}
\begin{proof}
In simplicial degree $q$ and sphere index $M$, the free algebra is
\[
 \mathsf F_{\mathscr E}(J)_{M,q}
 =\bigoplus_{j\geq0}
   \LL\bigl(\widetilde\Q[J_N]_q\bigr)_{M+j}\otimes C_q^j.
\]
The length-$r$ part of the free Lie algebra is the Schur functor
$\operatorname{Lie}(r)\otimes_{\Q[\Sigma_r]}V^{\otimes r}$,
with the internal grading signs.  The iterated shuffle is an
equivariant quasi\hyp{}isomorphism on tensor powers.  Over $\Q$,
coinvariants under $\Sigma_r$ are exact, so it remains a
quasi\hyp{}isomorphism on each Lie length and each multidegree.
Apply the Eilenberg--Zilber theorem once more to $C^j$, whose normalized complex
is $\Q[j]$ by Lemma~\ref{geo:constant-normalization}.

All sums involved are direct sums, and direct sums are exact. The argument
therefore applies to arbitrary sets of generators.
To reach sphere index $M>0$, form the bracket word first and apply its
promotion last.  Every intermediate sphere index is positive.
\end{proof}

\begin{lemma}\label{geo:PL-lifting}\index{relative lifting}
Let $C$ be a nonnegatively graded rational chain complex.  Signed integration
on all faces defines a trivial fibration of simplicial vector spaces
\[
 Z_0(C\otimes\Omega_\bullet)\longrightarrow\operatorname{DK}(C),
 \qquad
 \operatorname{DK}(C)_q
   =\operatorname{Hom}_{\mathrm{Ch}}(\mathrm N\Q[\Delta^q],C).
\]
It preserves every coefficient subcomplex. A disk in the
Dold--Kan target\index{Dold--Kan correspondence} therefore lifts relative to an already specified
PL boundary, with its top integrated coefficient unchanged.
\end{lemma}
\begin{proof}
The Whitney map\index{Whitney map}, with the totalization signs, is a natural chain
section of integration.  Tensoring with $C$ proves degreewise
surjectivity.  The polynomial contraction shows that integration induces
$\pi_q=H_q(C)$ on both sides; see
\cite[Theorem~3.8 and Remark~3.9]{LunardonDupont}.  A surjective weak equivalence
of simplicial vector spaces is a trivial fibration.
Whitney's map and this contraction act only on the form factor.
They therefore preserve any coefficient subcomplex of $C$, proving
the final statement by relative lifting.

The Whitney map is a linear chain section. Compatibility of signed
integration with the normalized shuffle bracket is proved separately: triangulate a product of two
simplices into shuffle simplices and apply Fubini to their top
forms.  More explicitly, for inputs of sphere indices $N,M$ and chain degrees
$p,q$, the raw integral satisfies
\[
 I_{p+q}[x,y]_{\mathrm{shuffle}}
   =(-1)^{p(M+q)}[I_p x,I_q y].
\]
Put $a(N,p)=Np+p(p+1)/2$. The exponent in the sign comparison is even:
\[
 Nq+a(N+M,p+q)+p(M+q)-a(N,p)-a(M,q).
\]
Consequently, signed integration preserves the normalized bracket:
\[
 \mu\{x,y\}=[\mu x,\mu y].
\]
\end{proof}

\subsection{The cellular comparison on each filtered piece}

We now attach characteristics inductively. First correct the
attaching chain inside the kernel of the existing comparison; then
lift the polynomial disk with its top coefficient fixed. Performing
these steps in this order gives a simplicial comparison
extending the preceding one on every boundary face.

The comparison target is the following explicitly filtered family.
For every positive sphere index $N$, put
\begin{equation}\label{geo:closed-families}\index{closed family}\index{calibration@calibration!coefficient bounds}
 \mathcal Z(L)_{N,s}=
 \left\{\alpha=\sum_{j=0}^{s}\alpha_j\,:\,
   \alpha_j\in\mathcal R_N(L)_j\otimes\Omega_s^j,\quad d_{\mathrm{tot}}\alpha=0
 \right\}.
\end{equation}
Here $d_{\mathrm{tot}}$ is the total differential fixed in
Section~\ref{geo:library}.
Thus the Lie coefficient of a $j$-form has degree $N+j$ and parameter dimension
at most $j$.  The change $\alpha_j\mapsto(-1)^{Nj}\alpha_j$
identifies this simplicial vector space with
$Z_0(\mathcal R_N(L)\otimes\Omega_\bullet)$ in the chain-complex
convention of Lemma~\ref{geo:PL-lifting}.  Faces and degeneracies act on forms.  Substitution of
closed families and multiplication by constant parameter forms give
$\mathcal Z(L)$ its $\mathscr E$-algebra structure: degrees and parameter dimensions
add under brackets, and a promotion only increases the available
form degree.  The differential is a derivation, so these operations
preserve closedness.

The filtered piece $b\leq R$ consists of the families whose Lie coefficients
all have degree at most $R$.  An optional bound $w\leq n$ imposes the
same weight bound on those coefficients.  These are simplicial vector
subspaces, preserved by faces; operations add the bounds on filtered pieces.  They arise from coefficient subcomplexes of
$\mathcal R_N(L)$, so Lemma~\ref{geo:PL-lifting} applies to them and
to their relative quotients.  Integration with the signs in
\eqref{geo:integration-signs} gives
$\mathrm N\mathcal Z(L)_N\to\mathcal R_N(L)$.  Its compatibility with
shuffle brackets is also the integration calculation in
\cite[Theorem~7.1]{BerglundExp};
the preceding lemma records the signs
and the additional coefficient restrictions used here.

Table~\ref{tab:geometric-parameters} gives the general rule behind
the five numbers in Example~\ref{geo:early-cp2}. In a degree bound,
$b(m)$ means the sum of the Lie degrees in a monomial $m$. A bare
$b$ in $\LL(a,b)$ names the four-cell generator.

\begin{table}[htbp]
\caption{The five parameters of a named characteristic.}
\label{tab:geometric-parameters}
\centering
\begin{tabular}{@{}ll@{}}
\toprule
Parameter & Meaning for a named cell $e$\\
\midrule
$|e|$ & Lie degree; spatial cell dimension $|e|+1$\\
$\delta(e)$ & Number of simplex parameters\\
$N_e=|e|-\delta(e)>0$ & Sphere index of the rational sphere $K_{N_e}$\\
$b(m)$ & Sum of Lie degrees in the monomial $m$\\
$w(m)$ & Sum of layer weights in $m$\\
\bottomrule
\end{tabular}
\end{table}

\begin{example}[The five parameters of the projective-plane cell]\label{geo:CP2-parameters}
In Example~\ref{geo:early-cp2} both characteristics have sphere
index~one. Only the disk of $b$ uses two parameters. It has coefficient degree
three, whereas its attaching sphere reads $\tfrac12[a,a]$, of
coefficient degree $1+1=2$. Both have weight two, since $w(b)=2$ and
$w([a,a])=1+1$. Thus on the boundary the coefficient degree drops by one while
the weight stays fixed. The parameter dimension belongs to the
chosen parameterization. We will reuse this pair as the prefix
in Example~\ref{geo:CP3}.
\end{example}

\begin{definition}[Cellular source with bounded coefficients]
\label{geo:cellular-source-definition}
A \emph{cellular $\mathscr E$-algebra} in this chapter is built from
the zero algebra by free attachments in a specified sphere index. For a
cell of parameter dimension $m>0$, use the pointed pair
\[
 \partial\Delta^m/\Lambda^0[m]\subset
 \Delta^m/\Lambda^0[m].
\]
Its normalized reduced chains have a top generator $v_m$ with
$dv_m=v_{m-1}$; all positive faces of the top simplex are zero.
A normalized $(m-1)$-cycle in the preceding algebra supplies the
attaching map of the left-hand sphere. In dimension zero one adjoins
a free pointed zero-simplex. Each cell is assigned the coefficient degree $|e|$
and, when present, its layer weight. A filtered piece consists of sums of
expressions whose multidegrees obey the stated additive bounds.
The attaching faces must have smaller coefficient degree and no larger weight.
This definition fixes both the cellular source and its filtration
before the following comparison is made.
\end{definition}

\begin{proposition}\label{geo:cellular-normalization}\index{cellular normalization}
There is a cellular $\mathscr E$-algebra $\mathcal A(L)$ with a cell
of sphere index $N_e$ and simplicial dimension $\delta(e)$ for every named
generator $e$.  It has a morphism of $\mathscr E$-algebras
$\psi_L:\mathcal A(L)\to\mathcal Z(L)$, compatible with degree and weight bounds.  Composing its normalization with signed integration
gives
\[
 \mu_N:\mathrm N\mathcal A(L)_N\longrightarrow\mathcal R_N(L)
\]
whose restriction to every filtered piece $\{b\leq R\}$ is a surjective
quasi\hyp{}isomorphism.  The top characteristic chain of $e$ reads $e$. The choices can be made simultaneously on all initial
subalgebras of this named presentation, and the same statements
hold for their quotients as complexes. If positive weights are specified
and $\partial$ does not increase weight, the assertions hold in each joint filtered piece $\{b\leq R,w\leq n\}$.
\end{proposition}
\begin{proof}
Induct on positive Lie degree, constructing the cells of a fixed
degree independently. The induction hypothesis includes the comparison
on every dependency-closed subset of the generators already treated.
For a generator $e$, let $J_e$ be the dependency closure of the
generators occurring in $\partial e$; it uses only lower degrees. Make the
attaching choices in the already constructed source
$\mathcal A(\LL(J_e))$.
A closed generator with parameter dimension zero gives a free zero-dimensional cell.
Otherwise $d_{{\mathrm R}}e$ is a cycle of sphere index $N_e$, chain degree
$\delta(e)-1$, and coefficient degree $|e|-1$. By the induction hypothesis
choose $x$ in that source with $\mu x=d_{{\mathrm R}}e$.
If weights are present, choose it in the joint filtered piece
$\{b\leq |e|-1,w\leq w(e)\}$. The chain $dx$ belongs to the
kernel of the comparison in the same subalgebra and the same filtered piece.
Its acyclicity supplies $y\in\ker\mu$ there with $dy=dx$.
Thus $z=x-y$ is a cycle reading $d_{{\mathrm R}}e$,
without introducing a generator outside $J_e$ or increasing weight.
In a simplicial vector space a normalized
cycle gives a genuine simplicial sphere.  Attach the free cell
along this sphere.  If $\delta(e)=1$, this is an edge with one
endpoint equal to the indicated zero-chain and the other at zero.

The target disk whose top chain is $e$ and whose boundary is the
already specified image is a well-defined Dold--Kan disk in
$\operatorname{DK}(\mathcal R_{N_e}(L))$.
Lemma~\ref{geo:PL-lifting} extends the comparison relative to the
entire boundary, with exactly this top coefficient. Perform this
lift in the coefficient subcomplex generated by $J_e\cup\{e\}$,
imposing $w\leq w(e)$ when weights are present. Its
coefficients stay in the filtered piece $b\leq |e|$ and satisfy the parameter dimension condition
in \eqref{geo:closed-families}.  Extend over the free cell by the
$\mathscr E$-operations; this defines $\psi_L$ on the new algebra.
Relative lifting makes this a simplicial morphism extending
$\psi_L$, with top reading $e$.

\emph{Identification of the joint filtered pieces.}
Fix a dependency-closed set $J$, a positive sphere index $N$, normalized
chain degree $q$, and bounds $R,w_0$. For a multidegree
$\gamma=(m_e)_{e\in J}$ put
\[
 D_\gamma=\sum_e m_e|e|,\quad
 \delta_\gamma=\sum_e m_e\delta(e),\quad
 w_\gamma=\sum_e m_e w(e).
\]
In \eqref{geo:Rees} a homogeneous component contributes to this
joint filtered piece precisely under the conditions
\[
 \begin{gathered}
 D_\gamma=N+q,\qquad \delta_\gamma\le q,\\
 D_\gamma\le R,\qquad w_\gamma\le w_0 .
 \end{gathered}
\]
The required promotion order is
$j=\sum_e m_eN_e-N=q-\delta_\gamma\ge0$.
The bracket can be formed before the promotion because each input
sphere index and the final sphere index are positive. Conversely a promoted bracket
with output sphere index $N$ and degree $q$ has these multidegrees and
satisfies the same inequalities. Graded antisymmetry and Jacobi are
homogeneous in $\gamma$. Hence the target filtered piece is spanned by these
promoted bracket readings, without selecting a Hall basis.

The cellular source in Definition~\ref{geo:cellular-source-definition}
counts occurrences directly in the source before applying
$\mu_N$. The normalized characteristic for $e$ has coefficient degree
$|e|$ and weight $w(e)$ by construction. Simplicial operators
preserve those upper bounds: a boundary face of an attaching cell
has smaller coefficient degree and no larger weight. The shuffle bracket consists
of brackets of degeneracies, with additive bounds. A promotion
uses the constant-form factor $C^j$ and preserves the occurrences
of named letters. Consequently the chain constructed by shuffling the
characteristics of the letters of $\gamma$ and promoting $j$ times
lies in the actual joint filtered piece of the source on $J$.
Lemma~\ref{geo:free-normalization} and the signed integration formula
\eqref{geo:integration-signs} show that its image is the corresponding
bracket, with the sign of the normalized operations. Linearity now
proves chain surjectivity onto the whole target filtered piece.

\emph{Quasi-isomorphism, separately from surjectivity.}
Filter by the integer coefficient degree. The new nonboundary simplices are freely
adjoined at each degree; attaching faces have smaller coefficient degree. In the
associated graded, the boundary of each characteristic is therefore
collapsed. More explicitly the associated graded source at fixed $\gamma$
is the free Lie expression in the simplicial sphere factors
$\widetilde\Q[\Delta^{\delta(e)}/\partial\Delta^{\delta(e)}]$,
with the constant-form factor $C^j$ for the promotion, subject to
the Lie relations in that multidegree. Its normalized complex is
compared by the equivariant iterated shuffle of
Lemma~\ref{geo:free-normalization} with the same Lie component on
the top chains, tensored with $\Q[j]$. Its homology is in degree
$\delta_\gamma+j=D_\gamma-N$. The associated graded of the Rees complex has zero
differential, because $\partial$ lowers coefficient degree by one. Its component is
exactly the same Lie component by the preceding identification of
admissible multidegrees. Integration on the top characteristics and
the normalized shuffle and promotion signs identify these classes.
The weight condition selects direct sums of multidegrees in this
associated graded. Exactness of normalized chains, direct sums and
rational symmetric-group coinvariants therefore proves the graded
quasi-isomorphism within the joint weight bound. The finite filtration by coefficient degree, with successive short exact sequences of complexes,
proves the quasi-isomorphism under both bounds.
This gives the filtered induction hypothesis used to choose $x$ and $y$.

For any dependency-closed set $J$, the attaching map
of each of its generators was chosen in $\mathcal A(\LL(J_e))$
with $J_e\subseteq J$. Its cells therefore form a simplicial
subalgebra $\mathcal A(\LL(J))$, and their calibrations are
restrictions of the one just constructed. The associated-graded
argument and chain surjectivity apply to this subalgebra as well.
This closes the simultaneous induction and gives compatible choices
for every initial subalgebra of this presentation.

Take the filtered union over finite dependency-closed sets when
there are infinitely many generators. Direct sums, normalization,
and homology commute with these filtered unions over $\Q$.
Finally, in each stated filtered piece, the inclusions for $J'\subseteq J$
closed under dependencies give a diagram
\[
\begin{tikzcd}[column sep=small]
0\arrow[r]&N\mathcal A_{J'}\arrow[r]\arrow[d,"\mu"]&
 N\mathcal A_J\arrow[r]\arrow[d,"\mu"]&N\mathcal A_J/N\mathcal A_{J'}\arrow[r]\arrow[d,"\bar\mu"]&0\\
0\arrow[r]&\mathcal R_{J'}\arrow[r]&\mathcal R_J\arrow[r]&
 \mathcal R_J/\mathcal R_{J'}\arrow[r]&0
\end{tikzcd}
\]
where $N$ in the upper row denotes normalization and all entries
are taken at the same sphere index and with the same degree and weight bounds. The left
and middle arrows are surjective quasi-isomorphisms by the proof;
the right one is surjective by lifting a representative, and a
quasi-isomorphism by the long exact sequences. This proves the
relative assertion.
\end{proof}

\section{Realizing the calibrated cellular model}

\label{edit:N49}
Proposition~\ref{geo:cellular-normalization} gives a cellular
$\mathscr E$-algebra whose top chains read the named generators.
Signed integration is a surjective quasi-isomorphism separately
within each joint bound on coefficient degree and weight, also for the relative
quotients. We now need maps on disks. The change-of-theory unit
supplies relative lifts, and the free group pushouts supply
the spatial cells.

\begin{lemma}\label{geo:unit}
For every $\mathscr T$-algebra $R$, the unit
$\eta_R\index{change of theory@change of theory!unit}:R\to\varphi^*\varphi_!R$ is surjective in each sort and
each simplicial degree.  For a cofibrant $R$, it is a trivial
fibration, sort by sort.
\end{lemma}
\begin{proof}
An element of $\varphi_!R$ is represented by finitely many target
operations applied to finitely many elements of $R$.  Substitution
combines this expression into a single target operation.  That
operation lifts under the degreewise surjection $\varphi$, and
its evaluation in $R$ lifts the element in question. Passing to
the quotient by the relations preserves this surjectivity for
every $R$.

The unit is a degreewise surjective morphism of simplicial groups
in each sort and is therefore a Kan fibration. When $R$ is
cofibrant, the change-of-theory
theorem makes it a weak equivalence.  Its hypothesis is satisfied:
$\mathscr T$ and $\mathscr E$ have the same sorts, indexed by $N>0$,
and $\varphi$ is a weak equivalence on every operation space by
Proposition~\ref{geo:theory-comparison}.  This is a weak equivalence
of simplicial theories by the criterion of
\cite[Corollary~8.6 and its proof]{RezkTheories}.  Here the target algebra is
already fibrant, \label{ed:components}since each of its components is a simplicial vector space.
Thus the ordinary unit is the required derived unit.
\end{proof}

\subsection{The parameter disk and its attaching sphere}

A normalized simplex has every face $d_i$, $i>0$, at the identity. Its
geometric disk\index{characteristic@characteristic!parameter disk} is thus a quotient by a horn\index{horn quotient}, with the corresponding
quotient of the boundary as attaching sphere. Stating this pair
explicitly fixes the dimension shift on taking classifying spaces.

For parameter domains we use $\Delta^m_+\wedge K_N$, where $+$
adds a disjoint basepoint.  A normalized characteristic is the identity
on the horn $\Lambda^0[m]$, and therefore factors through the pointed
pair
\begin{equation}\label{geo:parameter-pair}
 \mathbb D_m=\Delta^m/\Lambda^0[m],\qquad
 S_{m-1}=\partial\Delta^m/\Lambda^0[m]\subset \mathbb D_m
       \quad(m>0).
\end{equation}
Here $\mathbb D_m$ is contractible and $S_{m-1}$ is an $(m-1)$-sphere.
For $m=0$ we attach a free copy of $K_N$, using $\Delta^0_+$.
Thus a positive-dimensional group cell has attaching domain
$S_{m-1}\wedge K_N$, of rational sphere degree $N+m-1$.
Collapsing the horn in the parameter boundary is essential here.
Passing to classifying spaces raises the cell dimension from
$N+m$ to $N+m+1$.

\subsection{Exact evaluation and the comparison map}

For a closed family in \eqref{geo:closed-families}, the calibration is\index{calibration@calibration!evaluation}
\begin{equation}\label{geo:calibrated-family}
 \kappa_{L,N}:\mathcal Z(L)_N\longrightarrow
          \Map_*(K_N,\exp_\bullet L),\qquad
 \alpha\longmapsto\exp(\epsilon_N\alpha\omega_N).
\end{equation}
Parameter and sphere forms are pulled back to their product before
multiplication by the natural external-product map of forms.
Only its image in the forms on the product is needed.
The calibration is a morphism of $\mathscr T$-algebras after
restricting the source along $\varphi$. The defining pullback
\eqref{geo:T-theory} and the substitution calculation in
Proposition~\ref{geo:theory-comparison} ensure compatibility with
each operation.

\begin{lemma}[Reading an ordered product]\label{geo:reading}
Let $\alpha\in\mathrm N_M\mathcal Z(L)_N$ be a cycle, with $N>0$,
and put $D=N+M$. The adjoint of $\kappa_{L,N}(\alpha)$ is a map
$S^M\wedge K_N\to\exp_\bullet L$. With the ordinary product
orientation it represents
\[
 (-1)^N[\mu_{N,M}\alpha]\quad\hbox{in }H_D(L)
           \cong\pi_D(\exp_\bullet L).
\]
We orient a characteristic of sphere index $N$ by $(-1)^N$ times that
product orientation. With this convention the reading is exactly
$[\mu_{N,M}\alpha]$. The same convention on a parameter disk and
its boundary reads its top chain and its boundary chain by $\mu$.
\end{lemma}
\begin{proof}
In the $L$-first tensor convention fixed above, signed integration
on the normalized simplicial Lie algebra is
\[
 \nu_j=(-1)^{j(j+1)/2}\int_{\Delta^j}:
       \mathrm N_jZ_0(L\otimes\Omega_\bullet)\longrightarrow L_j.
\]
The component of the closedness equation in $L_{j-1}\otimes\Omega^j$
gives the integration identity
\[
 \partial\int z_j=(-1)^j\int_{\partial\Delta^j}z_{j-1}.
\]
It follows that $\partial\nu_j=\nu_{j-1}d_0$ on normalized chains. The shuffle
formula in Lemma~\ref{geo:PL-lifting}, with both sphere indices zero,
shows that $\nu$ preserves Lie brackets. It is a natural
quasi\hyp{}isomorphism by polynomial integration. This is the
$L$-first form of the comparison in
\cite[Theorem~7.1]{BerglundExp}.

Represent the fundamental class of each $B\Q$ factor by its edge
$(1)$. The resulting ordered cube $I^N$ represents the fundamental
class of $K_N$, and the pullback of $\omega_N$ is
$ds_1\cdots ds_N$. Consequently $\int_{I^N}\omega_N=1$.
Triangulate $\Delta^M\times I^N$ by the usual ordered shuffles.
The signed sum of its top simplices is its product fundamental
chain. The logarithm of the calibrated map has top form
$\epsilon_N\alpha_M\omega_N$. Every lower component of $\alpha$
gives total form degree less than $D$. Summing over the
triangulation and using Fubini therefore gives
\[
 \int_{\Delta^M\times I^N}\log\kappa(\alpha)
        =\epsilon_N\int_{\Delta^M}\alpha_M.
\]
Here logarithm is a natural isomorphism of the underlying
simplicial sets, so this calculation computes the homotopy class
under $\nu$. The exponent comparing its sign with
\eqref{geo:integration-signs} is
\[
 \frac{D(D+1)}2+\frac{N(N-1)}2
      -NM-\frac{M(M+1)}2=N^2.
\]
This proves the factor $(-1)^N$ and the asserted exact reading
after the characteristic orientation is fixed.

For a disk, give $\Delta^M\times I^N$ the same corrected
orientation. Its cube boundary maps to the basepoint; its remaining
boundary is the parameter boundary with that same factor
$(-1)^N$. Stokes and the chain identity for $\mu$ then give the
boundary reading $\partial\mu\alpha=\mu d_0\alpha$. This fixes
the attaching sphere's sign as well. The convention includes
$M=0$, and is retained after the usual suspension--loop adjunction.
\end{proof}

\begin{lemma}[The natural realization comparison]
\label{geo:natural-realization}
On positive differential graded Lie algebras, $L\mapsto
\mathrm B\exp_\bullet L$ represents the derived rational
realization inverse to Quillen's Lie functor. In particular this
comparison is natural in diagrams and carries a Lie homotopy
pushout to the corresponding rational spatial homotopy pushout.
\end{lemma}
\begin{proof}
For a positive Lie algebra, the gauge-group construction gives a
natural zigzag of weak equivalences between
$\mathrm B\exp_\bullet L$ and $\operatorname{MC}_\bullet(L)$.
The total gauge group is contractible and its stabilizer at zero
is $\exp_\bullet L$. This is the universal principal bundle in
\cite[Theorem~5.2(2)]{BerglundExp}.
Naturality here follows from the construction: a Lie morphism
induces the gauge-group morphism and commutes with the orbit map
and its distinguished zero element. Positivity leaves only the
zero vertex in the Maurer--Cartan space, so its component of zero
is the whole space.
The classifying-space comparison for this principal bundle is
therefore a functorial zigzag.
Furthermore, applying Quillen's topological Lie functor to
$|\operatorname{MC}_\bullet(L)|$ gives a natural zigzag of Lie
quasi\hyp{}isomorphisms to $L$
\cite[Theorem~8.1 and its proof]{BerglundExp}.
Its final comparison is normalized polynomial integration, the
map just expressed as $\nu$ in our tensor convention.

These zigzags are natural in the Lie algebra, and Quillen's
functors give an equivalence of the rational model categories
\cite[Part~II, Corollary~6.2, p.~260]{Quillen1969}.
This identifies the inverse derived equivalence on diagrams.
Apply the zigzags to the span \emph{together with its cocone}.
After cofibrant replacement of the span, the induced map to the
realized vertex of the cocone is the homotopy pushout comparison.
This identifies the map as well as the rational homotopy type.
\end{proof}

\begin{lemma}[Weak equivalence of one-cell comparisons]
\label{geo:cell-pushout-homology}
Let a map of pairs between simply connected rational CW types
compare two rational attachments of a cell of dimension $d\ge2$.
If it is a rational homology equivalence on the prefixes and sends
the relative degree-$d$ generator to the relative generator, it is
a weak equivalence on the rational total spaces.
\end{lemma}
\begin{proof}
The relative homology of each attachment is $\Q$ in degree $d$
and zero in the other degrees, by excision for the cell attachment.
The indicated relative map is therefore an isomorphism. The long
exact homology sequences of the two pairs and the five lemma give
an absolute homology isomorphism in every degree. Rational Whitehead
then gives the weak equivalence.
\end{proof}

\begin{lemma}[A calibrated attaching disk]\label{geo:calibrated-disk}
Let $L_0=(\LL(W),\partial)$ be a positive triangular Lie algebra with
a parameter dimension function as in Definition~\ref{geo:grading-data}, and let
\mbox{$c_0:G_0\to\exp_\bullet L_0$} be a weak equivalence from a
cofibrant simplicial group. Fix $D=N+M$ with $N,M>0$, a cycle
$\beta\in(L_0)_{D-1}$, and the extension
$L=L_0*\LL(e)$ with $|e|=D$, $\partial e=\beta$, and $\delta(e)=M$,
satisfying \eqref{geo:depth}. Suppose a normalized boundary family
$z$ of sphere index $N$ and parameter dimension $M-1$ reads $\beta$.
Let $f:S_{M-1}\wedge K_N\to G_0$ be an attaching map satisfying
$c_0f=\kappa_{L_0,N}(z)$. A polynomial disk in $\mathcal Z(L)_N$
extending this whole boundary and reading $e$ defines a comparison
\[
 G_0*_{F(S_{M-1}\wedge K_N)}F(\mathbb D_M\wedge K_N)
             \longrightarrow\exp_\bullet L.
\]
This specified comparison is homotopic under the prefix to the
derived pushout comparison. In particular it is a weak equivalence.
Passing to classifying spaces gives the rational cell attachment. All maps
use the characteristic and boundary orientations of
Lemma~\ref{geo:reading}.
\end{lemma}
\begin{proof}
\label{rev:calibratedproof}The Lie span that attaches this cell is
\[
 L_0\longleftarrow\LL(u)\longrightarrow
       (\LL(u,e),\ \partial u=0,\ \partial e=u),
 \qquad |u|=D-1,\quad u\longmapsto\beta.
\]
Give the formal generators parameter dimensions $\delta(u)=M-1$ and
$\delta(e)=M$, so both have sphere index $N$ and $\partial e=u$ satisfies
\eqref{geo:depth}. Their images lie in the corresponding Rees
complex because the prescribed boundary reads $\beta$ there.
The right-hand inclusion is a free cofibration, and its target
is acyclic: every positive Lie-length summand of the free Lie
algebra on the acyclic pair $(e,u)$ is acyclic over $\Q$.
The pushout is $L$, and the span computes a homotopy pushout
\cite[Part~II, Proposition~5.5, p.~256]{Quillen1969}.
Lemma~\ref{geo:natural-realization} identifies its realization with
the rational attachment of the boundary sphere.

We must identify the specified comparison under $G_0$.
First lift the normalized sphere reading $u$ in $\LL(u)$.
Then lift the disk reading $e$ in $\LL(u,e)$ relative to that
sphere, using Lemma~\ref{geo:PL-lifting} twice. Write
$T=S_{M-1}\wedge K_N$ and $U=\mathbb D_M\wedge K_N$.
After calibration the formal boundary gives a weak equivalence
\[
 F(T)\longrightarrow\exp_\bullet\LL(u).
\]
To check this equivalence, recall that $T$ is
a rational homology sphere of
degree $D-1$. Its suspension is simply connected and rational,
and its loop homotopy Lie algebra is free on that sphere class,
as in Proposition~\ref{geo:universal-fibration}. The boundary
map sends this generator to $u$ by Lemma~\ref{geo:reading};
naturality of Samelson products identifies every Lie word.
The parameter disk and the realization of $\LL(u,e)$ are both
contractible. Thus the calibrated formal disk gives an
objectwise weak equivalence of the formal cell pairs.

Apply the Lie map
\[
 (\LL(u,e),\partial e=u)\longrightarrow L,
       \qquad u\longmapsto\beta,\quad e\longmapsto e.
\]
Its image disk has top reading $e$. Its boundary and the
prescribed boundary have the same normalized integration $\beta$.
In $L_0$, Lemma~\ref{geo:PL-lifting} in coefficient degrees at
most $D-1$ joins these boundaries by a polynomial homotopy
over the stationary Dold--Kan boundary, fixing all faces. After
calibration we obtain a pointed homotopy
$H:T\times\Delta^1\to\exp_\bullet L_0$ from the image of the
formal boundary to $c_0 f$.

Before calibration prescribe the image of the formal disk on
$\Delta^M\times\{0\}$ and the polynomial homotopy on
$\partial\Delta^M\times\Delta^1$, constant on the horn. In the
Dold--Kan target pull the common normalized disk back along the
projection to $\Delta^M$. \label{ed:coef}Take $\mathcal B=\mathcal R_N(L)_{b\le D}$,
imposing a common weight bound when one is specified. Put $A=(\Delta^M\times\{0\})\cup(\partial\Delta^M\times\Delta^1)$.
We seek a lift in the square
\[
\begin{tikzcd}[column sep=large,row sep=7mm]
 A\arrow[r]\arrow[d,hook]&Z_0(\mathcal B\otimes\Omega_\bullet)\arrow[d,two heads,"\sim"]\\
 \Delta^M\times\Delta^1\arrow[r]\arrow[ur,dashed]&\operatorname{DK}(\mathcal B).
\end{tikzcd}
\]
The left arrow is a simplicial cofibration and the right arrow is
Lemma~\ref{geo:PL-lifting} on the coefficient subcomplex. Its filler
produces the upper disk with the specified boundary and top reading $e$.

\label{r3:cof}To compare the spans strictly, put $I=\Delta^1$ and
form the mapping cylinder in simplicial groups
\[
 C_f=G_0*_{F(T)} F(T\wedge I_+),
\]
identifying the end $s=1$ with $G_0$ by $f$. The end $s=0$ faces
the disk. We have a map of spans
\[
\begin{tikzcd}[column sep=large,row sep=small]
 C_f\arrow[d] & F(T)\arrow[l]\arrow[r]\arrow[d] & F(U)\arrow[d]\\
 \exp_\bullet L_0 & \exp_\bullet\LL(u)\arrow[l]\arrow[r] &
 \exp_\bullet\LL(u,e).
\end{tikzcd}
\]
The left map uses $c_0$ and $H$. The other two come from the
formal cell pair, so both squares commute. Each vertical map is a
weak equivalence, since $C_f$ deformation retracts onto $G_0$.
The upper span is cofibrant under $G_0$.
In fact $G_0*F(T)\to C_f$ is a free attachment along the two
ends of the cylinder, and $F(T)\to F(U)$ is a free cofibration.

\label{avis:reedy}Use the direct Reedy structure on spans under
$G_0\leftarrow 1\to 1$, with $1$ the trivial group. This base
span is cofibrant since $G_0$ is. Hence cofibrant replacements
under it compute ordinary homotopy pushouts as well. Replace the
lower span in this category by a cofibrant span mapping to it by
a trivial fibration. The upper span lifts, and the lift is an
objectwise weak equivalence by two out of three. Pushout is left
Quillen here. Its right adjoint takes a group under $G_0$ to
the constant span and preserves fibrations and trivial fibrations.
Thus pushout carries the lift to a weak equivalence under $G_0$.

The lower cocone to $\exp_\bullet L$ induces the derived comparison
of Lemma~\ref{geo:natural-realization}. To see that this is an
ordinary weak equivalence, recall that the derived classifying
space equivalence preserves homotopy pushouts
\cite[Chapter~V, \S6]{GoerssJardine}. The spatial homotopy pushout
here is already rational. It is simply connected by van Kampen
and its reduced integral homology is uniquely divisible by
Mayer--Vietoris, as all three classifying spaces are rational.
Thus on $C_f*_{F(T)}F(U)$ the composite with the lower cocone
is a representative of the derived comparison under $G_0$.

We can now locate the upper face of the prism. Keep $c_0$ fixed
on $G_0$ and use the calibrated prism on $U$ at time $t$.
On the cylinder generators take the composite
\[
        (b,s,t)\longmapsto H(b,\max(s,t))\in
        \exp_\bullet L_0\subseteq\exp_\bullet L.
\]
The maximum is simplicial
because it is order preserving. At $s=0$ this is the boundary
$H(b,t)$ of the moving disk. At $s=1$ it is $c_0 f(b)$.
These formulas therefore give a homotopy of group maps by freeness.
At $t=0$ we recover the composite just constructed. At $t=1$
the map factors through the collapse
\[
 C_f*_{F(T)}F(U)\longrightarrow G_0*_{F(T)}F(U)
\]
and uses the upper disk. This collapse is a weak equivalence by
gluing the weak equivalence $C_f\to G_0$ between cofibrant objects
along the cofibration $C_f\to C_f*_{F(T)}F(U)$. Both pushouts
are cofibrant under $G_0$, and all simplicial groups are fibrant,
so the collapse has a homotopy inverse under $G_0$.

\label{rev:calibratedend}Compare the upper disk with the disk in the statement. Their
entire boundaries agree. Gluing one to the negative of the other
gives an absolute sphere of loop degree $D$. By
Lemma~\ref{geo:reading}, its homology class is the difference of
the top readings, $[e-e]=0$. To produce the homotopy relative to this boundary, recall that
a Dold--Kan simplex is determined by its boundary and its value
on the top chain. Both disks thus lift
the same simplex through the trivial fibration above. Relative lifting
over the full prism boundary
\[
 (\Delta^M\times\partial\Delta^1)
 \cup(\partial\Delta^M\times\Delta^1)
       \subset\Delta^M\times\Delta^1
\]
gives a homotopy with the two disks as ends and their common
boundary fixed. The specified comparison is consequently
homotopic under the prefix to the derived pushout comparison,
and is a weak equivalence.

The top reading removes the possible absolute correction.
The prism identifies the disk with its entire boundary fixed.
\end{proof}

\begin{proposition}\label{geo:realization}\index{realization@realization!geometric}
The cellular algebra of Proposition~\ref{geo:cellular-normalization}
can be constructed simultaneously with a cofibrant geometric
$\mathscr T$-algebra $R(L)$, a simplicial group $G(L)$ obtained by
the free attachments\index{cofibration@cofibration!free attachment} \eqref{geo:parameter-pair}, and an evaluation
\[
 \operatorname{ev}_N:R(L)_N\longrightarrow\Map_*(K_N,G(L)),
 \qquad \varphi_!R(L)=\mathcal A(L).
\]
There is a comparison $c_L:G(L)\to\exp_\bullet L$ which is a weak
equivalence and, with the calibration \eqref{geo:calibrated-family},
satisfies in every sort the strict identity
\begin{equation}\label{geo:strict-factorization}\index{calibration@calibration!exact factorization}
 \Map_*(K_N,c_L)\operatorname{ev}_N
   =\kappa_{L,N}\,\varphi^*(\psi_L)_N\,\eta_{R(L),N}.
\end{equation}
Every named characteristic has its prescribed top coefficient.
Fix degree and weight bounds in $\mathcal A(L)$. Every element
of the inverse image of this filtered piece under $\eta_{R(L)}$
evaluates to a closed family in $\mathcal Z(L)$ satisfying the same
bounds, on the whole parameter domain and every face.
More generally, this realization construction applies to any chosen
cellular source and calibration satisfying the properties in
Proposition~\ref{geo:cellular-normalization}, with compatible initial
subalgebras retained.
\end{proposition}
\begin{proof}
Suppose the preceding cells are constructed. The attaching sphere
is the normalized sphere in the polynomial cellular source. For the simultaneous construction of
Proposition~\ref{geo:cellular-normalization}, it lies in
$\mathcal A(\LL(J_e))$. Lift it through the unit for
$R(\LL(J_e))$, with its basepoint and all faces prescribed to be the
identity where required.  The trivial fibration of Lemma~\ref{geo:unit} gives
such a lift. More generally, use the cellular subalgebra on a
dependency-closed set containing the attaching diagram. This preserves
the subobjects for
all layer prefixes. If $m=\delta(e)>0$, evaluation gives an actual map
$S_{m-1}\wedge K_{N_e}\to G_{<e}$.  Form the pushout
\[
 \begin{tikzcd}[column sep=large]
 F(S_{m-1}\wedge K_{N_e}) \arrow[r] \arrow[d] & G_{<e}\arrow[d]\\
 F(\mathbb D_m\wedge K_{N_e}) \arrow[r] & G_{\leq e}.
 \end{tikzcd}
\]
Equivalently, use the simplex pair with its horn mapped to the
identity.  This is a free simplicial group attachment, hence a
homotopy pushout.  At the same time adjoin the free
$\mathscr T$-cell with that boundary.  Left adjointness gives exactly
the chosen $\mathscr E$-cell after applying $\varphi_!$.  The new
group characteristic evaluates the new algebra cell and agrees with
the old evaluation on the entire boundary.

Define $c_L$ on this disk by the calibrated PL extension
$\kappa_{L,N_e}\psi_L$ supplied by the chosen source. Its boundary agrees
with the old comparison, its top integrated coefficient is $e$, and
all positive faces are the identity.  The pushout therefore defines
an actual group map extending $c_{<e}$.  The identity
\eqref{geo:strict-factorization} holds on the new cell and on the
prefix.  It holds on every expression by freeness and compatibility
with $\mathscr T$-substitution.  In particular, this proves the
factorization of maps through the polynomial calibration:
\[
 R(L)\xrightarrow{\eta_{R(L)}}\varphi^*\mathcal A(L)
       \xrightarrow{\varphi^*\psi_L}\varphi^*\mathcal Z(L).
\]

For a positive parameter dimension, Lemma~\ref{geo:reading}
identifies the attaching sphere with $\partial e$ and the oriented disk
with its prescribed chain $e$. By induction the comparison on the
prefix is a weak equivalence. Lemma~\ref{geo:calibrated-disk}
therefore proves that this particular extension $c_{\leq e}$ is
a weak equivalence, with the stronger under-prefix identification
proved in that lemma. In parameter dimension zero the
generator is closed; the same conclusion follows from the free
rational-sphere comparison of
Proposition~\ref{geo:universal-fibration} and the free-attachment
comparison of Lemma~\ref{geo:natural-realization}.

For infinitely many generators, use the filtered system of finite
sets of cells closed under their
attaching dependencies. Every differential and operation expression has finite
support, and dependencies strictly lower the positive Lie degree.
Thus each finite set has a finite dependency closure.
Homotopy groups of simplicial groups commute with
these colimits: a representative sphere and a homotopy use finitely
many simplices.  Thus the stagewise weak equivalences induce a weak
equivalence on the colimit.
The exponential target also commutes with these filtered colimits
because each simplex of closed forms uses only finitely many Lie
coefficients. Thus the argument applies without a finite-type hypothesis.

Finally, the construction of $\psi_L$ preserves the filtration by coefficient degree.
Pulling the trivial fibration $\eta_{R(L)}$ back over a filtered piece of
$\mathcal A(L)$ therefore gives a trivial fibration whose comparison
is contained in the corresponding filtered piece of $\mathcal Z(L)$.
Equation~\eqref{geo:strict-factorization} proves the degree bound
on every face.  Extra words in a geometric lift are permitted only
with the exact cancellation imposed by this equality of closed
families.
\end{proof}

\label{rev:N49end}We can now evaluate an operation on the cellular source $R(L)$.
Proposition~\ref{geo:realization} identifies its comparison with
the calibrated family as maps, face by face. For a body
of coefficient degree $D$ we still have to control a prescribed boundary. Can
we compare it with a primary family using coefficients only
through degree $D-1$?
\section{Disks and boundary homotopies with bounded coefficients}

A top-degree argument turns a closed short expression into a sphere,
and a relative short cycle into a body whose boundary lies in the
primary part. The first statement is the one needed for terminal
attachments. We prove the relative extension as well so that the
role of the boundary homotopy and its degree bound are explicit.

\subsection{The top degree of a filtered piece}

\begin{lemma}\label{geo:top-band}
The cellular algebra satisfies the following degree bound:\index{coefficient filtration@coefficient filtration!top degree}
\[
 \mathrm N_q\bigl(\mathcal A(L)_{N,\,b\leq R}\bigr)=0
                  \qquad(q>R-N).
\]
The same bound holds after quotienting by an initial subalgebra.
Accordingly, a quasi\hyp{}isomorphism from such a quotient to the
corresponding Rees quotient is injective on cycles in degree $R-N$.
\end{lemma}
\begin{proof}
If normalized simplicial vector spaces are concentrated in degrees
at most $a$ and $b$, their degreewise tensor product has normalized
chains only through degree $a+b$.  To see this directly, use the
Dold--Kan decomposition into degeneracies.  In a dimension
$q>a+b$, the two surjections indexing a pair of degeneracies
must have a common repeated adjacent pair.  Their tensor is
therefore degenerate.  Iterate this argument for tensor powers.

In associated graded degree $b$, a monomial in the cells $e_i$
has factors of normalized dimensions $\delta(e_i)$ and a factor
$C^j$, where $j=\sum_iN_{e_i}-N$.  Its normalization vanishes
above
\[
 \sum_i\delta(e_i)+j=\sum_i|e_i|-N=b-N.
\]
Lie subspaces, rational coinvariants, and direct sums preserve
this bound.  Exactness of normalization and the finite filtration by coefficient degree give the asserted vanishing, also for the relative
quotient.  In degree $R-N$ there are no incoming boundaries
from the next degree.  Thus a cycle whose image is zero under
a quasi\hyp{}isomorphism must itself be zero.
\end{proof}

For example, in the projective-plane model with $N=1$ and
$R=2$, the boundary is a normalized degree-one chain; no chain
of degree two is allowed in this filtered piece. A cycle in the relative
filtered piece with zero reading is therefore literally zero. The homological argument requires a cycle. In lower degrees even a cycle with zero reading may be a nonzero boundary. The collar construction thus needs the degree bound in the relative filtered piece.

\subsection{A normal body and its prescribed boundary}

Before filling any boundary we build the body itself. Differentiating
a bracket replaces a characteristic by its attaching chain and lowers
coefficient degree. The normal form records this estimate on all faces.

\begin{definition}[Short expressions and normal bodies]
\label{geo:body-definition}
Let $L_P=\LL(P)$ be the primary initial subalgebra, with $\partial L_P=0$.
Suppose the remaining named generators are grouped into positive
weight spaces $E_2,\ldots,E_{n-1}$, and put $E_1=P$. Define
\begin{equation}\label{geo:short-space}
 S_n=\sum_{2\leq i<n}E_i+
 \sum_{\substack{i,j\geq1,\ i+j\leq n\\\max(i,j)\geq2}}
                  [E_i,E_j].
\end{equation}
A \emph{short expression}\index{short expression} is an element of this specified subspace,
with its linear combination of named characteristics and binary
brackets retained. Thus pure primary expressions are excluded from
$S_n$. In the linear--quadratic prefixes used below, the joint quadratic
kernel is $P$. A nonprimary generator therefore has nonzero
quadratic differential and positive parameter dimension by \eqref{geo:depth}. Its Lie degree is at least three. Every term of
a short expression contains such a generator. A nonzero homogeneous
short expression consequently has Lie degree $D\ge3$; promoting its
terms to the common sphere index $N=1$ gives $M=D-1>0$.
For $n=2$ the subspace $S_2$ is zero.

A \emph{normal body}\index{body@body}\index{body@body!normal form} for $a$ is the evaluation of a normalized
source simplex formed from this displayed linear--binary expression
by shuffle brackets and promotions, with integrated reading $a$.
Its lift uses the parameter disk $\mathbb D_M\wedge K_N$, with all
positive faces at the identity. The simplex, its complete face
diagram, and its polynomial comparison are retained as data.
The next lemma proves existence with the required coefficient bounds.
\end{definition}

\begin{lemma}\label{geo:normal-body}
Let $a$ be a homogeneous short expression of Lie degree $D$ and
weight at most $n$.  Homogenize its terms to a common positive
sphere index $N$, and put $M=D-N>0$.  There is a normalized source chain
$x\in\mathrm N_M\mathcal A(L)_N$ such that
\[
 \mu x=a,\qquad b(x)\leq D,\qquad b(dx)\leq D-1.
\]
It lifts to a genuine parameterized body
$\chi_a:\mathbb D_M\wedge K_N\to G(L)$ whose faces other than
face zero are the identity, whose top coefficient is $a$, and
whose zero face reads $\partial a$ in the filtered piece $b\leq D-1$.
\end{lemma}
\begin{proof}
Use shuffle brackets of the characteristic chains for each
monomial, followed by its normalized promotion.  This gives
the asserted exact reading of $x$.  The differential replaces
one characteristic by its attaching chain, lowering coefficient degree by
at least one.  The shuffle and promotion commute with the
differential, proving the bound on $dx$.
Lift the simplex $x$ through $\eta_R$, prescribing its horn
$\Lambda^0[M]$ to be the identity, so that it factors through
$\mathbb D_M$ as in \eqref{geo:parameter-pair}.  This is possible because
$\eta_R$ is a trivial fibration.  Evaluation gives $\chi_a$.
The simplicial identities imply that its zero face has all
faces equal to the identity and is therefore an actual sphere.
Exact factorization of the comparison through $\eta_R$ gives
all stated readings and bounds.
\end{proof}

\begin{lemma}[Closed short bodies are spheres]\label{geo:closed-body}
If $a\in S_n$ is nonzero and closed, the body in
Lemma~\ref{geo:normal-body} can be chosen with its whole boundary
equal to the identity. Its adjoint sphere represents $[a]\in H_D(L)$.
In particular its boundary collar can be constant at the identity.
In every degree the zero element is represented by the constant body.
\end{lemma}
\begin{proof}
For $a=0$ take the constant map, with no parameters required.
Otherwise use the positive
parameter dimension established above.
The chain $dx$ lies in degree $M-1$ of the filtered piece $b\leq D-1$,
whose highest possible normalized degree is $(D-1)-N=M-1$.
It is a cycle and $\mu(dx)=\partial a=0$. The filtered
quasi\hyp{}isomorphism and Lemma~\ref{geo:top-band} imply $dx=0$
in the absolute cellular algebra. Thus $x$ has all faces zero.
Lift it through $\eta_R$ with its entire boundary prescribed
to be the identity, and evaluate. The result factors through
$S^M\wedge K_N$. Lemma~\ref{geo:reading} identifies its class
with $[a]$ in the fixed characteristic orientation.
\end{proof}

\paragraph{Two uses of a body.}
\label{edit:N50}
For a closed short body we now have the sphere needed in the terminal attachment.
Its collar can be constant. This is the case used in
Definition~\ref{geo:def:admissible-presentation}.
The next question arises when a boundary has already
been prescribed. We must then compare that boundary with a primary family while
keeping the coefficients within the smaller filtered piece.
Theorem~\ref{geo:collar} gives this comparison for the relative
data of Definition~\ref{geo:Cn-definition}.
\subsection{The controlled collar}

\begin{definition}[Calibrated boundary collar]
\label{geo:collar-definition}
For the relative extension, a \emph{boundary collar}\index{boundary collar@boundary collar}\index{collar@collar!controlled boundary} is a specified homotopy
from the boundary of a body to a map in $G(L_P)$, with every face and
the basepoint retained. Its source family in $R(L)$ and its
calibration are part of the data. Its \emph{coefficient degree} is the largest
Lie degree occurring in its comparison under
\eqref{geo:strict-factorization}, on the whole parameter cylinder.
It is at most $R$ when that comparison factors through the
filtered piece $b\leq R$ of $\mathcal Z(L)$. It has weight at most
$n$ when the comparison factors through the joint filtered piece
$\{b\leq R,w\leq n\}$.
\end{definition}

\begin{theorem}[A collar with no coefficient in degree $D$]
\label{geo:collar}
If $a$ is as in Lemma~\ref{geo:normal-body} and $\partial a\in L_P$, its
body admits an actual collar from its boundary to a map into the
primary group $G(L_P)$.  The collar has coefficient degree at most
$D-1$ and weight at most $n$.  Its initial boundary is the
specified boundary of the body, and its target comparison is
stationary in the primary cellular subalgebra.
\end{theorem}
\begin{proof}
The image of $dx$ in the quotient by the primary cellular subalgebra
is a cycle in degree
\mbox{$M-1=(D-1)-N$}.  Its Rees reading is zero, since $\partial a\in L_P$.
The relative comparison in the filtered piece $b\leq D-1$ is a
quasi\hyp{}isomorphism by Proposition~\ref{geo:cellular-normalization}.
Lemma~\ref{geo:top-band} therefore implies that this quotient
cycle is literally zero.  Thus $dx$ itself lies in the primary
simplicial algebra before passage to homology.

Lift that primary sphere through the primary unit to a sphere
$f_B$ in $G(L_P)$.  The actual boundary $f$ of $\chi_a$ and $f_B$
are two lifts of the same sphere $dx$.  Relative lifting of
the cylinder through $\eta_R$ gives a homotopy from $f$ to
$f_B$, with its two ends and basepoint prescribed, above the
stationary sphere $dx$.  Its evaluation is the required collar.
Its comparison satisfies the degree bound $D-1$ and the prescribed
weight bound by the factorization in
Proposition~\ref{geo:realization}. The lift uses only the stationary
boundary and the two prescribed ends.

This argument includes $M=1$ and $M=2$: relative lifting applies
to points and loops without a higher-connectivity assumption.
The zero-parameter case is outside the hypothesis of
Lemma~\ref{geo:normal-body}. A closed spherical piece with zero
parameters already has empty boundary. In the cellular prefixes used
below, pieces with parameter dimension zero are primary.  Every expression uses finitely
many library operations and a finite
parameter diagram.  The collar is therefore specified by a finite
operation expression even for an infinite rational domain $K_N$.
\end{proof}

\section{Coordinated cofibration data}
\label{geo:admissible-section}

We now specify the complete data retained in a presentation. The
prefix carries its linear--quadratic Lie chains and all comparison maps.
The final maps are absolute attaching classes. Their short parts
are represented by the closed spheres of
Lemma~\ref{geo:closed-body}; a general relative filling will only
be an equivalent way of expressing this terminal condition.

\subsection{The prefix and its joint quadratic kernel}

\begin{definition}[Marked operation data and characteristics]
\label{geo:marked-operation-data}
Fix the ordered spaces $K_N$, the comparison operations
\eqref{geo:T-theory}, and the signs and promotions above. The
\emph{marked operation data}\index{marked operation data} of a finite
operation expression consist of a tuple $(J,\delta,N,w,\mathcal D,u,v)$.
Here $J$ is a finite dependency-closed set of named cells, $\delta,N,w$
are their parameter dimensions, sphere indices and weights, and $\mathcal D$
is the pointed simplicial parameter set obtained by the free
cell attachments of Definition~\ref{geo:cellular-source-definition}.
The map $u$ is a morphism into the corresponding free
$\mathscr T$-source, and $v$ is its calibrated morphism into
$\mathcal Z(\LL(J))$ through the operation comparison. In particular
$u(\theta^*\sigma)=\theta^*u(\sigma)$ and
$v(\theta^*\sigma)=\theta^*v(\sigma)$ for every simplicial operator
$\theta$. Named top simplices and their restrictions, including
fixed relative boundaries, are part of the tuple; on a named
boundary the specified maps agree literally. The coefficient and
weight bounds are imposed on $v$ in the complexes of
Definition~\ref{geo:grading-data}.  Coefficients are rational.
Lifts supplied by the library's trivial fibrations are chosen with
their prescribed faces, and the library is closed under substitution
and composition.  It is chosen on formal named generators before
the tested space is selected. Equality of faces means equality
of the specified maps, including their parameter dependence.

For an infinite presentation of finite type, each named cell has
finite marked operation data. The finiteness condition is per cell.  Restrictions along the standard rational equivalences
$S^N\to K_N$, obtained from the edge $(1)$ in each $B\Q$ factor,
give finite sphere and disk domains whenever these are preferred.
A \emph{characteristic}\index{characteristic@characteristic} is the specified cell simplex and its
evaluation on $\mathbb D_m\wedge K_N$, including the attaching face.
Its \emph{Lie chain}\index{Lie chain!of a characteristic} is obtained by signed integration of
its chosen polynomial comparison. The definitions below require
both that chain and the complete family from which it is read.
\end{definition}

\begin{definition}[Cellular prefix and its Lie chains]\label{geo:prefix-definition}\index{quadratic kernel@quadratic kernel!joint}
Fix $n\ge2$. A \emph{linear--quadratic cellular prefix of level $n$}\index{cellular prefix}
consists of the following data.
\begin{enumerate}
\item A positive graded primary space $P$ and positive graded spaces
$E_2,\ldots,E_{n-1}$, with finitely many named basis elements in each
homological degree. Write $E_1=P$ and assign weight $i$ to $E_i$.
\item A differential $\partial=\plin+\pquad$ on $\LL(V)$, where
$V=P\oplus E_2\oplus\cdots\oplus E_{n-1}$. It satisfies
$\partial^2=0$ and the weight conditions
\begin{equation}\label{geo:weight-rules}
 \partial P=0,\qquad
 \plin(E_i)\subseteq\bigoplus_{j<i}E_j,\qquad
 \pquad(E_i)\subseteq\sum_{a+b\le i}[E_a,E_b].
\end{equation}
Thus the attaching chain of each generator in the prefix has bracket length at most two.
The parameter dimension function $\delta$ is also specified: it vanishes on $P$
and satisfies \eqref{geo:depth} on every named generator and every
multihomogeneous differential component. Its values determine the
positive sphere index $N_e=|e|-\delta(e)$ and the parameter dimension
$\delta(e)$ of each characteristic.
\item The quadratic part $\pquad$, viewed as one map on all of $V$,
has kernel
\[
 \ker\bigl(\pquad:V\longrightarrow\LL^2(V)\bigr)=P.
\]
In other words, $\pquad$ vanishes on $P$ and is injective modulo $P$.
This is a condition on the combined map, including linear combinations
from different layers.
\item A cellular $\mathscr E$-algebra $\mathcal A(L)$ and a map
$\psi_L:\mathcal A(L)\to\mathcal Z(L)$ as in
Proposition~\ref{geo:cellular-normalization}, where
$L=(\LL(V),\partial)$. These include every attaching simplex and its
faces, the degree and weight filtrations, and the filtered
surjective quasi\hyp{}isomorphisms $\mu=I^{\mathrm{sgn}}\circ\mathrm N\psi_L$.
If $v_e$ is the top characteristic chain and $z_e=dv_e$ its
attaching chain, their required readings are
\[
 \mu(v_e)=e,\qquad \mu(z_e)=\partial e,
 \qquad b(z_e)\leq |e|-1,
\]
where $I^{\mathrm{sgn}}$ denotes the signed integration of
\eqref{geo:integration-signs}. The equalities hold in the specified
sphere index and Rees degree before passage to homology.
\item A cofibrant cellular $\mathscr T$-algebra $R(L)$, its
specified isomorphism $\varphi_!R(L)=\mathcal A(L)$, the free
cellular groups $G(L_i)$, the evaluations, and the comparisons
$c_{L_i}:G(L_i)\to\exp_\bullet L_i$ of
Proposition~\ref{geo:realization}, for every prefix
$L_i=(\LL(\bigoplus_{j\leq i}E_j),\partial)$. They are compatible with
prefix inclusions and satisfy \eqref{geo:strict-factorization}.
The sets of generators of $L_P=\LL(P)$ and of the $L_i$ are closed
under dependencies. The sources and their lifts restrict to these
sets, as in the simultaneous constructions of
Propositions~\ref{geo:cellular-normalization} and~\ref{geo:realization},
independently of the degree ordering.
Every geometric characteristic has the prescribed faces, the
orientation of Lemma~\ref{geo:reading}, and its finite operation expression.
\end{enumerate}
These groups are those produced by the cellular pushouts. Taking
classifying spaces gives the rational sequence
\[
 B_P=Z_1\longrightarrow Z_2\longrightarrow\cdots
 \longrightarrow Z_{n-1}=Z.
\]
More explicitly, if $L_i=(\LL(\bigoplus_{j\le i}E_j),\partial)$, then
$Z_i\simeq\mathrm B G(L_i)$, and
$B_P\simeq\mathrm B G(\LL(P),0)$ is the wedge of the named rational
spheres of dimensions $|p|+1$. Here $\mathrm B$ is the classifying-space
functor, whereas $B_P$ denotes this primary wedge.
Each spatial step is the rational homotopy pushout of its prescribed
sphere attachments; equivalently, form the homotopy pushout and then
rationalize. Replace the maps by mapping-cylinder inclusions when a
literal pair $(Z,B_P)$ is needed. For $n=2$, the prefix is just $Z=B_P$.
\end{definition}

The linear--quadratic Lie chains are part of this enriched geometric
structure. They are read directly from the chosen calibrated
operation expressions, independently of any Sullivan quotient.

\subsection{The relative extension of the short-body condition}

Adding a pure primary expression to a terminal attaching map leaves
its relative class unchanged. The following data record the short
part of the attachment and the geometric evidence that its boundary
belongs to the primary part.

\begin{definition}\label{geo:Cn-definition}\label{r3:small}
Let $(Z,B_P)$ be a cellular prefix as in
Definition~\ref{geo:prefix-definition}. In relative dimension $D+1$,
$\mathcal C_n(Z,B_P)$ consists of the classes admitting the
following representatives.\index{relative homotopy@relative homotopy!permitted attachment}
The zero class always admits the constant body and constant collar,
with no parameter disk required. For a nonzero body take a
rational linear combination of named characteristics in
$E_i$, $2\leq i<n$, and binary products of characteristics in
$E_i,E_j$, where $i+j\leq n$ and at least one input is nonprimary.
Products with a named primary sphere are included.  Form their
prescribed normal simplicial body using the library's shuffle,
product, promotion, and horn-lifting operations.  Put its terms on
a common pointed domain $\mathbb D_M\wedge K_N$ with $N,M>0$, where
$\mathbb D_M=\Delta^M/\Lambda^0[M]$, retaining the complete boundary
diagram.  Finally supply an actual collar of
this boundary to a map in $G(L_P)$, where $L_P=(\LL(P),0)$, with every face specified and
with coefficient degree at most $D-1$, where $D=N+M$ is the Lie degree
of the body. Adjunction gives the corresponding relative
homotopy class of $(Z,B_P)$.
\end{definition}

The collar, its faces and its degree bound witness the relative-cycle
equation. Every term of \eqref{geo:short-space} uses a nonprimary
generator of Lie degree at least three. Thus for $D=0,1,2$ only the
zero class is admitted. The constant convention avoids having to
write $0$ or $1$ as a sum of two positive indices.

\subsection{The complete presentation and final independence}

The last attachment may kill a primary class. We must therefore
test independence in the final space. First consider the circle.

\label{r3:pinch}For $|t|=1$, every attaching map $B\Q\to Z$ is null.
Use the two-dimensional model of $B\Q$ in Section~\ref{c05:division}.

Since $Z$ is simply connected, the only obstruction lies in
$H^2(B\Q;\pi_2 Z)$. This group vanishes by universal coefficients
since $H_2(B\Q;\Z)=0$ and $\pi_2 Z$ is divisible.

For existence, take the attaching map, the short and primary
maps and the comparison homotopy constant. This gives a free
rational two-sphere.

We may place this sphere in the primary wedge from the start,
adjoining $t$ to each prefix as a closed letter of
weight one and parameter dimension zero. All earlier expressions
use the old letters. The quadratic kernel gains exactly the new
line $\Q t$, and projection onto the free sphere detects its class
independently of the old ones. This is the normalization
of Lemma~\ref{open:normalization}. It makes no assertion about
preserving a previously prescribed family of nullhomotopies.

There is a reason to do this before adding sphere maps. A pinch
$B\Q\to B\Q\vee B\Q$ with both projections homotopic to the identity
would send $1$ on fundamental groups to a word in $\Q*\Q$ with
roots of every order. Outside the conjugates of the factors,
cyclically reduced syllable length is positive and multiplies
under powers. Such a word must therefore be conjugate into one
factor, making the other projection zero. We use a pinch only
in dimensions at least two.

\begin{definition}[Coordinated cofibration presentation]\label{geo:def:admissible-presentation}
For $n\ge2$ a \emph{coordinated cofibration presentation of $X$ of level $n$}\index{level@level!cofibration presentation}\index{coordinated cofibration presentation@coordinated cofibration presentation}
consists of a cellular prefix $(Z,B_P)$ as in
Definition~\ref{geo:prefix-definition}, a positive graded space $E_n$
of terminal cells, chosen terminal attaching maps, and a specified
rational homotopy equivalence from the resulting space to $X$:
\[
 B_P=Z_1\longrightarrow\cdots\longrightarrow Z_{n-1}=Z
 \longrightarrow Z_n\simeq X.
\]
The last step attaches a cell of dimension $|t|+1$ for each named
$t\in E_n$ by a map $g_t$ into $Z$, using the rational homotopy
pushout. A degree-one terminal letter, if retained, uses the
constant convention above. We impose two conditions.
\begin{enumerate}
\item The named primary classes are linearly independent in the
rational homotopy of the final space~$X$. This is the condition of
\emph{final primary independence}\index{primary class@primary class!final independence}.
\item For each $t$ with $|t|\ge2$ there are a closed short element
$a_t\in(S_n)_{|t|-1}$ and a primary element
$\rho_t\in (L_P)_{|t|-1}$ such that its absolute class is
\[
 [g_t]=[a_t+\rho_t]\quad\hbox{in}\quad
 \pi_{|t|}(Z)\otimes\Q\cong H_{|t|-1}(L).
\]
The comparison is the one specified in the prefix. The data
include a sphere $\sigma_t:S^{|t|}_{\Q}\to Z$ supplied by
Lemma~\ref{geo:closed-body}, a primary sphere
$\varpi_t:S^{|t|}_{\Q}\to B_P\to Z$ obtained from a calibrated
primary operation expression reading $\rho_t$, and a based homotopy
\[
                         g_t\simeq\sigma_t+\varpi_t.
\]
\label{avis:pinch}Take $D=|t|-1\ge1$ and pinch the rational sphere
$\Sigma K_D$. For $M+N=D$, write $S^M=(S^1)^{\wedge M}$ after
realization. The edges of Definition~\ref{geo:marked-operation-data} give a map
$S^M\wedge K_N\to K_D$, the identity for $M=0$. Since $N>0$,
Künneth gives an integral homology isomorphism.
Invert one $B\Q$ factor if needed for the sign of Lemma~\ref{geo:reading}.

After suspension this map is a homotopy equivalence by simple
connectivity and respects the pinch. Precompose each evaluation
with a based homotopy inverse, keeping its faces in the source.

The short sphere has weight at
most $n$ and coefficient degree at most $|t|-1$. The primary operation
expression may have arbitrary bracket length. The comparison homotopy
is unrestricted in coefficient degree. It respects all prescribed
faces. In an existence statement the internal faces of the calibrated
expressions are fixed, and any free comparison faces are chosen with
the homotopy.
\end{enumerate}
Every generating space has finite dimension in each degree. Every
prefix characteristic has finite marked operation data; for each terminal cell,
the short and primary operation expressions and the comparison homotopy are
specified by finite parameter diagrams. A \emph{finite presentation} has
finitely many named rational cells in total. The terminal maps may
contain primary Lie words of arbitrary length.
\end{definition}

Adding a primary term to an attaching class leaves its relative
image unchanged. Final independence constrains this freedom.
\label{avis:degree2}For $|t|=2$, we have $(S_n)_1=0$ and $(L_P)_1=P_1$,
the degree-one part of $P$. The attachment kills the image
of $\rho_t$ in final homotopy, so condition~\textup{(i)} forces
$\rho_t=0$. Proposition~\ref{lie:terminal-capture} uses final
independence to handle primary corrections in general.
For the simplest cases, Example~\ref{open:product-spheres-example}
uses $S_2=0$, and Section~\ref{open:CP3} uses
\mbox{$S_3=E_2+[P,E_2]$} for the projective-space attachment.

\section{Recognition and the absolute terminal condition}

We first identify the relative classes allowed by
Definition~\ref{geo:Cn-definition}, including the body, collar,
and their faces. We then restrict to absolute attaching classes.
The latter step explains why the closed terminal condition is
equivalent to the general relative formulation.

The prefix model and its primary subalgebra are
\[
 L=\bigl(\LL(P\oplus E_2\oplus\cdots\oplus E_{n-1}),\partial\bigr),
 \qquad L_P=(\LL(P),0).
\]
We use the short subspace $S_n$ of \eqref{geo:short-space}.
Here and below, $L/L_P$ denotes a quotient of chain
complexes.  We use $L_P$ only as a subcomplex in forming this quotient.

\begin{proposition}[The relative comparison]\label{geo:relative-comparison}
For $D\geq1$, the comparisons belonging to the cellular prefix
induce a natural identification
\[
 H_D(L/L_P)\cong\pi_{D+1}(Z,B_P)\otimes\Q.
\]
Its boundary homomorphism sends $[\bar a]$ to $[\partial a]\in H_{D-1}(L_P)$.
\end{proposition}
\begin{proof}
The compatible maps $c_{L_P},c_L$ give a weak equivalence of group
pairs with $(\exp_\bullet L,\exp_\bullet L_P)$. Logarithm is a
natural isomorphism of underlying simplicial sets from this pair
to
\[
 \bigl(Z_0(L\otimes\Omega_\bullet),
            Z_0(L_P\otimes\Omega_\bullet)\bigr).
\]
The latter is a pair of simplicial vector spaces. Its relative
homotopy is computed by the quotient of their normalized complexes,
or equivalently by the mapping cone of their inclusion. The
natural chain maps $\nu$ in Lemma~\ref{geo:reading} induce a
quasi\hyp{}isomorphism from this quotient to $L/L_P$: both absolute
maps are quasi\hyp{}isomorphisms, so the short exact sequences and
their homology long exact sequences give the relative assertion.
This gives a relative map induced by the quotient of chain complexes.

Delooping the connected simplicial group pair shifts the relative
degree by one, giving the stated comparison for $(Z,B_P)$.
The suspension--loop convention is the one fixed in
Lemma~\ref{geo:reading}. Thus the comparison fits into
\[
\begin{tikzcd}[column sep=small]
H_D(L_P) \arrow[r]\arrow[d,"\cong"] &
H_D(L) \arrow[r]\arrow[d,"\cong"] &
H_D(L/L_P) \arrow[r]\arrow[d,"\cong"] &
H_{D-1}(L_P) \arrow[d,"\cong"] \\
\pi_{D+1}(B_P)_{\Q} \arrow[r] &
\pi_{D+1}(Z)_{\Q} \arrow[r] &
\pi_{D+1}(Z,B_P)_{\Q} \arrow[r] &
\pi_D(B_P)_{\Q},
\end{tikzcd}
\]
where a subscript $\Q$ means tensoring with $\Q$.
For a representative $a$ with $\partial a\in L_P$, the connecting chain is
$\partial a$, which proves the boundary formula. In degree zero both
$H_0(L/L_P)$ and $\pi_1(Z,B_P)$ vanish by positivity and simple
connectivity.
\end{proof}

\begin{theorem}[Geometric recognition]\label{geo:recognition}\index{recognition@recognition!relative geometric}
Under the rational identification of relative homotopy with
$H(L/L_P)$, one has
\[
 \mathcal C_n(Z,B_P)
   =\{[\bar a]\in H(L/L_P):a\in S_n,\ \partial a\in L_P\}.
\]
\end{theorem}
\begin{proof}
The constant representative reads zero. For a nonzero body take
the prescribed geometric data. The short body has
top coefficient $a\in S_n$.  Its collar has coefficient degree at most $D-1$.
Every coefficient of the closed-form comparison on the collar
therefore has Lie degree strictly below $D$. In particular the
body's degree-$D$ reading is preserved.
\label{rev:T17}The other end of the collar lies in the primary group. Applying Stokes' formula to the body
and collar, with their common face occurring with opposite signs,
identifies $\partial a$ with the reading of that primary end; hence $\partial a\in L_P$.
The relative class is $[\bar a]$.  This proves one inclusion.

Conversely, the zero element has its constant representative. If
$a\in S_n$ is nonzero, its coefficients specify the short
operation expression.  Lemma~\ref{geo:normal-body} gives its actual normalized
body.  Since $\partial a\in L_P$, Theorem~\ref{geo:collar} supplies the
required actual collar of coefficient degree at most $D-1$.  It preserves the
specified boundary and the terminal reading. This
satisfies Definition~\ref{geo:Cn-definition}, and its
relative class is $[\bar a]$ by Proposition~\ref{geo:relative-comparison}
and Lemma~\ref{geo:reading}.
\end{proof}

\begin{proposition}[The closed terminal criterion]\label{geo:terminal-closed}
Let $g\in L_D$ be a cycle representing an absolute attaching class.
Its image in $H_D(L/L_P)$ belongs to $\mathcal C_n(Z,B_P)$
precisely when it admits the following decomposition:
\begin{equation}\label{geo:absolute-terminal}
 g=a+\rho+\partial h,\qquad
 a\in(S_n)_D,\quad \partial a=0,\quad
 \rho\in (L_P)_D,\quad h\in L_{D+1}.
\end{equation}
\label{avis:criterion}Thus the relative condition using $\mathcal C_n(Z,B_P)$
is equivalent to the existence of the terminal comparison in
Definition~\ref{geo:def:admissible-presentation} with free external
faces. The short body may be spherical with constant collar.
\end{proposition}
\begin{proof}
If the relative class belongs to $\mathcal C_n(Z,B_P)$,
Theorem~\ref{geo:recognition} supplies $a\in S_n$ with
$\partial a\in L_P$ and $g-a=\partial h+\rho$, for $h\in L$ and $\rho\in L_P$.
Taking the differential gives $\partial a=0$, since $\partial g=0$ and $\partial L_P=0$.
This is \eqref{geo:absolute-terminal}. Conversely that equality
gives $[\bar g]=[\bar a]$, and the closed-body construction of
Lemma~\ref{geo:closed-body} supplies its prescribed short sphere.
The primary term has zero relative image. In positive degree
the equality of absolute classes gives a based homotopy to the
sum of the two spheres. Its restrictions supply the free faces.
Extending a comparison already prescribed on additional faces
would require a relative lift.
\end{proof}

For $n=2$ the prefix is $Z=B_P$ and $S_2=0$. Every absolute
attaching class is then primary, so the short terminal condition
is automatic; final primary independence
remains an essential requirement. The constant body handles the
zero class, including the case of Lie degree zero.

Empty layers are permitted. Inserting one immediately before the
terminal layer increases the displayed level without changing the
presentation's rational type; Lemma~\ref{geo:padding} proves this
and explains the corresponding open-cover count.
Layer counting starts with the primary generators of weight one,
so level $n$ corresponds to reduced coalgebra
length at most $n$, with the convention of
Chapter~\ref{ch:coalgebras}. The next theorem proves that
dictionary in both directions.

\section{The cofibration characterization}

The forward implication realizes a bounded linear--quadratic model
with its exact coefficients. The reverse implication first reads
the closed short part of each terminal attachment and then applies
terminal capture. This
last step supplies the complete faithful primitive kernel required
by the algebraic criterion.

\GPReserve*{11\baselineskip}
\begin{theorem}[Coordinated cofibration presentations]
\label{geo:main}\index{homology nilpotency@homology nilpotency!cofibration characterization}
Let $X$ be a simply connected rational space of finite type and
let $n\ge2$. Then $\Hnil(X)\le n$ if and only if $X$ admits
a coordinated cofibration presentation of level $n$ in the
sense of Definition~\ref{geo:def:admissible-presentation}.
If $H^*(X;\Q)$ is finite-dimensional, the named generating spaces
$P,E_2,\ldots,E_n$ can all be chosen finite-dimensional.
\end{theorem}
\begin{proof}
Suppose $\Hnil(X)\leq n$.  The filtered Lie criterion of Theorem~\ref{q:thm:lie}
provides a positive free Lie model with a named generating
filtration of length at most $n$, linear--quadratic differential,
primitive space equal to the joint quadratic kernel, and primitive
classes faithful in final homology.  Choose complements to the
filtration and denote them by $P,E_2,\ldots,E_n$.
The differential of a generator of $E_i$ has the form
\eqref{geo:weight-rules} and uses only earlier layers.
Use the canonical parameter dimension choice $\delta(p)=0$ on $P$ and
$\delta(e)=|e|-1$ on the other generators. For each cell choose
the kernel corrections inside the subalgebra on its dependencies
under the bound $w\leq w(e)$. Every $L_i$ is closed under
these dependencies, so the simultaneous construction gives
compatible subobjects $\mathcal A(L_i)$, $R(L_i)$, and $G(L_i)$.
Propositions~\ref{geo:cellular-normalization} and
\ref{geo:realization} realize the prefix and its entire coherent
cellular structure, with exact characteristic readings.

Each named generator $t\in E_n$ has nonzero quadratic differential
by the joint kernel condition of the full filtered model. Thus
$|t|\ge3$.
Split
$\partial t=a_t+\rho_t$, where $a_t\in S_n$ and
$\rho_t\in P+[P,P]$.  Since $\partial\rho_t=0$, one has $\partial a_t=0$.
Lemma~\ref{geo:closed-body} gives the prescribed spherical short
body, and the calibrated primary term represents $\rho_t$.
Their sum has the required terminal class. Thus the closed
terminal condition of Definition~\ref{geo:def:admissible-presentation}
holds directly, with a constant boundary collar.
Choose the terminal attaching map to be this sum, with its
constant comparison homotopy. By
Lemma~\ref{geo:natural-realization}, the final rational homotopy
pushout $Z_n$ is modeled by
$L*\LL(E_n)$ with these differentials, where $L=L_{n-1}$. This is the Lie
model supplied by Theorem~\ref{q:thm:lie}. Composing the
realization comparison with its given model identification
specifies $Z_n\simeq X$; choose a representative map between
the rational CW models. Naturality identifies every primary
generator with its original class. Final primary independence
is therefore the assumed injectivity $P\to H(L*\LL(E_n))$.
All construction
steps preserve finite type.  The finite-witness statement in
Theorem~\ref{q:thm:lie} gives the last assertion.

Conversely, take the prefix Lie model specified by a coordinated
cofibration presentation. By Definition~\ref{geo:prefix-definition}, its differential
is linear--quadratic and has joint quadratic kernel $P$.
Use the degree-zero cycle $g_t=0$ for any retained terminal
letter of degree one, and represent the remaining attaching
classes by cycles $g_t\in L$.
The natural derived comparison of
Lemma~\ref{geo:natural-realization} identifies the final space with
the model obtained by adjoining $t$ with $\partial t=g_t$; for a
degree-one closed generator this is simply a new rational
two-sphere summand, with $a_t=\rho_t=h_t=0$. For the other
letters the terminal condition, equivalently
Proposition~\ref{geo:terminal-closed}, supplies closed
$a_t\in S_n$ and
\[
 g_t-a_t=\partial h_t+\rho_t,
       \qquad h_t\in L,\quad\rho_t\in L_P.
\]
Replace the terminal generator $t$ by $t-h_t$.  Its differential
becomes $a_t+\rho_t$.  This is a triangular change because
$h_t$ lies in the prefix.  The pure term $\rho_t$ may have
arbitrary bracket length; the freedom to introduce it occurs
only at this terminal stage.

The model comparison identifies final primary independence with
the injectivity of $P\to H(L*\LL(E_n))$. The presentation is of
finite type, its differential squares to zero, and its prefix
satisfies the joint quadratic-kernel condition and the stated weight
rules. Proposition~\ref{lie:terminal-capture} therefore applies and
gives $\Hnil(X)\leq n$.
\end{proof}

The theorem characterizes the \emph{existence} of the full
coordinated data. Its return to $\Hnil$ uses the primary
faithfulness of the final space together with the short terminal
cycles. Both are additional requirements on an ordinary sequence
of cofibrations. The next chapter realizes the same data by an
ordered open cover and reconstructs the cofibration presentation
from that cover.
\chapterfinish
\chapter{Open Covers, Descent, and Local Sections}\label{ch:13}\label{ch:sheaves}\label{ch:opens}

\label{edit:N51}
Return to the two hemispheres in Figure~\ref{fig:sphere-cover}.
We shall ask three questions about an open cover.
How does the diagram of intersections recover the type
(Sections~\ref{sheaf:language}--\ref{sheaf:three-visions})?
Which additional data recognize the level
(Sections~\ref{open:attachment-section}--\ref{open:characterization-section})?
How freely may we prescribe local sections
(Sections~\ref{gt:open-sections}--\ref{gt:polynomial})?

\chaptergoal{Construct coordinated covers from attachments and recover the attachments from the cover.}{Spatial descent recovers the rational cochains from the full overlap diagram. For $n\ge2$, the existence of a coordinated cover with $n+1$ principal members characterizes $\Hnil\le n$ (Theorems~\ref{sheaf:descent} and~\ref{open:main}).}

This spatial descent theorem serves the geometric branch.
Appendix~\ref{app:descent}, independent of the main equivalence,
treats descent of marked quotients over coefficient rings.

\begin{example}[Two open hemispheres]
The circle in the overlap contributes a degree-two class to
the homotopy pullback of $\Q\to(\Lambda z_1,0)\leftarrow\Q$.
The ordinary pullback gives only $\Q$. For a larger cover we must
retain both maps from each overlap and their higher comparisons.
The \v{C}ech diagram suffices for the applications below.
\end{example}

\section{Local sections and systems on simplices}
\label{sheaf:language}

\subsection{The category of open sets}

\begin{definition}[Presheaves and sheaves]\label{sheaf:def:presheaf}
Let $Y$ be a topological space. Its category $\operatorname{Open}(Y)$\index{open set@open set!category of}
has the open subsets of $Y$ as objects and one morphism $V\to U$
when $V\subseteq U$.  A \emph{presheaf}\index{presheaf} with values in a category
$\mathcal D$ is a functor
\[
 \mathcal F:\operatorname{Open}(Y)^{\mathrm{op}}
       \longrightarrow\mathcal D.
\]
Thus an inclusion $V\subseteq U$ gives a restriction map\index{restriction map}
$\mathcal F(U)\to\mathcal F(V)$, and restrictions compose
strictly.  We shall use sets, vector spaces, complexes, and cdgas
as values.

For a set-valued presheaf, the sheaf condition says that compatible
local sections glue to a unique section over $U$. More precisely, for
every cover $U=\bigcup_i U_i$, the diagram\index{sheaf@sheaf!equalizer condition}
\begin{equation}\label{sheaf:ordinary-equalizer}
 \mathcal F(U)\longrightarrow\prod_i\mathcal F(U_i)
 \rightrightarrows\prod_{i,j}\mathcal F(U_i\cap U_j)
\end{equation}
must be an equalizer.  The two arrows restrict a section from its
first and second open sets, respectively.  Injectivity of the
first arrow is the \emph{separation} condition\index{separated presheaf}; the remaining
condition is the existence of gluings\index{gluing@gluing!ordinary sections}.  A sheaf of cdgas has this
property in every cohomological degree, with the multiplication
and differential compatible with the restrictions.

\end{definition}

For example, continuous real-valued functions form a sheaf,
as do smooth differential forms on a smooth manifold.  The sheaf condition requires an equalizer before passage to
cohomology or the homotopy category.

The choice of covers is part of the structure.  A category
together with a specified covering theory is called a
\emph{site}.\index{site}  On $\operatorname{Open}(Y)$ we use ordinary open
covers.  Appendix~\ref{app:descent} uses a different site, whose objects are
affine schemes over $\Q$ and whose coverings are fpqc coverings
(Definition~\ref{sheaf:def:affine-site}).
An assertion that a construction is a sheaf always refers to one
of these covering theories.

\subsection{The spatial \v{C}ech diagram}

\begin{definition}[Spatial \v{C}ech diagram]\label{sheaf:def:cech}
\index{Cech diagram@\v{C}ech diagram!spatial}
Given a cover $\mathcal U=(U_i)_{i\in I}$ of $Y$, its spatial
\v{C}ech diagram is the augmented simplicial space
\begin{equation}\label{sheaf:cech-space}
 U_p=\coprod_{(i_0,\ldots,i_p)\in I^{p+1}}
               U_{i_0}\cap\cdots\cap U_{i_p},
 \qquad U_\bullet\longrightarrow Y.
\end{equation}
Deleting an index gives a face map\index{face map}; repeating an index gives a
degeneracy\index{degeneracy map}.  The maps on each summand are the corresponding
inclusions or identities. Repeated indices are included, so all
the simplicial identities hold.
\end{definition}

This diagram contains more information than the abstract nerve
of the cover.\index{nerve of a cover@nerve of a cover!abstract versus spatial}  The latter records which finite intersections are
nonempty.  The spatial diagram retains the spaces that occur as
intersections and all their maps.  To see the difference, cover
$S^2$\index{sphere@sphere!two-open cover} by the complements of two distinct points.  Each member is
contractible, and their intersection has the homotopy type of
$S^1$.  The abstract nerve is an interval.  The spatial diagram
still contains the circle in its intersection term and recovers
the sphere by a homotopy pushout.  The algebraic model for that
pushout is discussed in Chapter~\ref{ch:foundations}.

If every nonempty finite intersection is contractible, replacing
the intersections by points preserves the weak homotopy type,
by the nerve theorem (or by Theorem~\ref{sheaf:descent} applied to
the spatial diagram). Contractibility of the members alone is
insufficient, as the sphere example shows.

\subsection{Systems indexed by simplices}

\begin{definition}[A system on simplices]\label{sheaf:def:simplex-system}
\index{simplex category}\index{system on simplices}\index{compatible family}
There is also a category attached to a simplicial set $K$.
The objects of its simplex category $\Delta/K$ are simplices
$\sigma:\Delta^p\to K$.  A morphism from $\sigma$ to
$\tau:\Delta^q\to K$ is an order-preserving map
$\theta:[p]\to[q]$ such that $\sigma=\tau\theta$.
A contravariant system of algebras on the simplices of $K$
assigns an algebra to each simplex and restriction maps in the
opposite direction.  Its sections are compatible families over
all simplices.
\end{definition}

The algebras $\Omega_q=\APL(\Delta^q)$ of
Section~\ref{apl:forms} form such a system:
the restriction associated to $\theta$ is $\theta^*$.
Its compatible families over $K$ give $\APL(K)$, as in
\eqref{apl:compatible-family}. This is an ordinary limit of the
polynomial form system on a simplicial set. It is distinct from a
presheaf on the topological open subsets of $|K|$.

Terminology in the literature requires some care.  A
\emph{local system}\index{local system@local system!terminology} can mean a simplex-indexed system with face
and degeneracy maps, without requiring each map to be an
isomorphism.  In that terminology, \emph{locally constant}\index{locally constant system} is an
additional condition.  Requiring the induced cohomology system
to be locally constant is another condition.  For the terminology of systems indexed by simplices, see G\'omez-Tato, Halperin, and
Tanr\'e
\cite[Definitions~1.1 and~1.4, pp.~1496--1497, and Definition~3.4, p.~1507]{GomezTatoHalperinTanre2000}.
An arbitrary diagram of intersections of open sets need not
satisfy either constancy condition.

\subsection{Enrichment and higher comparisons}

\begin{definition}[Polynomial mapping space]\label{sheaf:def:enrichment}\index{enrichment@enrichment!simplicial}
For a Sullivan algebra $M$ and a cdga $B$, polynomial
parameters give the simplicial mapping space\index{mapping space@mapping space!polynomial} $\Map(M,B)$ of
\eqref{found:mapping-space}; Sullivan algebras are cofibrant.
Its vertices are cdga maps; its edges are polynomial homotopies\index{homotopy@homotopy!polynomial};
its higher simplices give compatible higher comparisons.  Faces
and degeneracies act through the maps on $\Omega_q$.
\end{definition}
The model
category and mapping-space properties needed here were established
in Chapter~\ref{ch:foundations}; see also
\cite[Proposition~5.3, pp.~26--27; Corollary~5.5,
p.~28]{BousfieldGugenheim1976}.

An equality of homotopy classes guarantees the existence of a
homotopy. An enriched system records a choice of that homotopy.
These choices can themselves have boundaries requiring higher
fillings.\index{higher coherence} A homotopy coherent diagram\index{homotopy coherent diagram}
includes the choices and all their compatibility conditions.

The simplex category indexes the forms themselves; the parameter
simplex category indexes homotopies of maps. The spatial open-set
category indexes their restrictions.

\section{The spatial presheaf of Sullivan forms}
\label{sheaf:spatial}

For a space $Y$, define the spatial presheaf of Sullivan forms\index{Sullivan forms@Sullivan forms!spatial presheaf}
\begin{equation}\label{sheaf:presheaf}
 \mathscr A_Y(U)=\APL(\Sing U),
 \qquad U\in\operatorname{Open}(Y).
\end{equation}
An inclusion of open sets induces an inclusion of singular
simplicial sets\index{singular simplicial set}, and hence a restriction of forms.  This gives a
presheaf of nonnegatively graded rational cdgas. We work
unaugmented so that arbitrary open subsets are allowed, independently
of basepoints. We use augmentations on the assembled global
models\index{augmentation@augmentation!local forms} that define $\Hnil$.

Keep the two indexing sets in Chapter~\ref{ch:foundations}
distinct. The algebra $\Omega_q$ is indexed by the standard
simplex $\Delta^q$, whereas $\APL(\Sing|\Delta^q|)$ uses all
singular simplices of the realization.

\subsection{Failure of ordinary separation}

\begin{proposition}\label{sheaf:nonseparated}\index{Sullivan forms@Sullivan forms!failure of separation}
For $Y=[0,1]$, the presheaf
$U\mapsto\APL^1(\Sing U)$ on $\operatorname{Open}(Y)$
is not separated for the ordinary open-cover topology.
\end{proposition}

\begin{proof}
Let $Y=[0,1]$ and use the relatively open cover
\[
 U=[0,3/4),\qquad V=(1/4,1].
\]
Write $\sigma:|\Delta^1|\to[0,1]$ for the identity singular
edge.  Let $c$ be the normalized singular one-cochain that has
value $1$ on $\sigma$ and value $0$ on every other
nondegenerate singular edge.  It also vanishes on degenerate
edges.

For a singular $p$-simplex $\tau$, set
\[
 (Wc)_\tau=
 \sum_{0\le i<j\le p}
 c(\tau|_{[i,j]})(t_i\,dt_j-t_j\,dt_i).
\]
This is the degree-one Whitney formula\index{Whitney form}
\cite[\S7, concluding geometric remark~(i), p.~300]{Sullivan1977}.  Restriction to a face retains
exactly its edges.  Under a degeneracy, the barycentric
coordinates with the same image are added; regrouping the
displayed sum gives the pullback formula.  Terms from collapsed
edges vanish because $c$ is normalized.  The family therefore
defines an element of $\APL^1(\Sing Y)$.

Every singular simplex whose image lies in $U$ or in $V$ has
all its edge images in that set.  None of those edges can be
$\sigma$, so every coefficient in its Whitney form is zero.
Both restrictions of $Wc$ vanish.  On $\sigma$ itself, however,
the relations $t_0=1-t_1$ and $dt_0=-dt_1$ give
\[
 (Wc)_\sigma=t_0\,dt_1-t_1\,dt_0=dt_1\ne0.
\]
Thus the restriction map has nonzero kernel. Separation concerns
the graded sections themselves, so the example works independently
of whether $Wc$ is closed.
\end{proof}

Compatible local forms do have global extensions by
Proposition~\ref{sheaf:small}; the failure above concerns uniqueness.
The proof uses only linearity and compatibility of the Whitney map
on cochains. The obstruction to separation comes from singular
simplices crossing several members of the cover. Their assigned
forms can vary while all the forms on individual members stay fixed.

\subsection{Small singular simplices}

For an open cover $\mathcal U=(U_i)$ of $Y$, put
\[
 K_{\mathcal U}=\bigcup_i\Sing U_i
       \subseteq\Sing Y.
\]
These are the singular simplices whose images lie in a single
member of the cover.\index{small simplices}  They form a simplicial subset, since
faces and degeneracies preserve this property.

\begin{proposition}[Small simplices]\label{sheaf:small}
Restriction is a surjective quasi\hyp{}isomorphism
\begin{equation}\label{sheaf:small-comparison}
 \mathscr A_Y(Y)\longrightarrow\APL(K_{\mathcal U}),
\end{equation}
and there is a natural isomorphism of cdgas
\begin{equation}\label{sheaf:equalizer}
 \APL(K_{\mathcal U})\cong\operatorname{Eq}\Bigl(
 \prod_i\mathscr A_Y(U_i)\rightrightarrows
 \prod_{i,j}\mathscr A_Y(U_i\cap U_j)\Bigr).
\end{equation}
\end{proposition}

\begin{proof}
The intersection of $\Sing U_i$ and
$\Sing U_j$ inside $\Sing Y$ is
$\Sing(U_i\cap U_j)$.  A compatible family of
forms on their union is therefore exactly a family on the
individual singular simplicial sets that agrees on these
intersections.  This proves \eqref{sheaf:equalizer}, including
its products and differential.

For surjectivity, recall the extension property for polynomial
forms\index{extension of polynomial forms}: restriction from a simplex to its boundary is
surjective in every form degree.  Given a form on a simplicial
subset, extend over the nondegenerate simplices of the ambient
simplicial set in order of dimension.  At each step the already
specified boundary is a compatible form, so the extension
property applies.  Degenerate simplices then have their forced
values.  This is the extension argument for restriction along
an arbitrary simplicial inclusion
\cite[Lemma~2.7, p.~11]{BousfieldGugenheim1976}.  Applied to
$K_{\mathcal U}\subseteq\Sing Y$, it proves
degreewise surjectivity in \eqref{sheaf:small-comparison}.

We give the homology argument as well.  Every singular chain
is a finite linear combination of simplices.  Pulling the
cover back to the compact domains of these simplices and applying
barycentric subdivision\index{barycentric subdivision} sufficiently often makes every simplex in the resulting chain small.  The
subdivision operator is chain homotopic to the identity, with
a homotopy whose simplices remain in the image of the original
simplex.  Hence every homology class has a small representative.
If a small cycle bounds an arbitrary chain, subdivide that
chain until it is small.  The homotopy between the original
small cycle and its subdivision is itself small.  Adding it
to the subdivided bounding chain gives a small bounding chain.
Thus the inclusion of small singular chains is a homology
equivalence.  A stronger small-simplex comparison is given in
\cite[Corollary~3.5]{DuggerIsaksen2004}.

Over $\Q$, dualizing a chain homology equivalence gives a
cochain quasi\hyp{}isomorphism.  The natural simplicial de~Rham
comparison\index{de Rham comparison@de~Rham comparison!simplicial} identifies the cohomology of $\APL$ with singular
cohomology
\cite[Theorem~2.2, p.~8]{BousfieldGugenheim1976}.
It follows that \eqref{sheaf:small-comparison} is a
quasi\hyp{}isomorphism.  Since the restriction map is already a
cdga morphism, this is a multiplicative comparison even though
the integration map used to compute cohomology is a map of
complexes.
\end{proof}

The kernel of \eqref{sheaf:small-comparison} is acyclic, by its
surjectivity and the long exact cohomology sequence. Yet
Proposition~\ref{sheaf:nonseparated} gives an
explicit nonzero element for a two-set cover.  Thus strict
gluing on small simplices and homotopical recovery of global
forms coexist without making the raw spatial presheaf a sheaf.

On the site of simplicial subsets of a fixed simplicial set,
with unions as covers, the compatible-family construction
does satisfy the strict sheaf axiom: every simplex in a union
belongs to one of its covering simplicial subsets.  Changing
from that site to the open subsets of a topological realization
changes the gluing problem.

\section{Open hypercovers and homotopy descent}
\label{sheaf:homotopy-descent}

\label{edit:N52}
For a first reading, take the \v{C}ech diagram of an ordinary open
cover in Theorem~\ref{sheaf:descent}. This case suffices throughout
the geometric applications. The more general matching conditions
for hypercovers can be deferred. The failure of separation in
Proposition~\ref{sheaf:nonseparated} explains why even for two open
sets the comparison is a quasi-isomorphism.
\subsection{From \v{C}ech descent to hyperdescent}

A homotopy limit\index{homotopy limit} retains compatible data together with their
homotopies. For the diagram $B\to D\leftarrow C$, the points
of its homotopy limit are pairs in $B$ and $C$ together with a
path comparing their images in $D$.  For a cosimplicial diagram,
the same idea continues through every dimension. Compatibilities
between pairs of comparisons satisfy coherences among triples,
and each subsequent coherence has its own boundary conditions.

\begin{definition}[Open hypercover]\label{sheaf:def:hypercover}
\index{hypercover@hypercover!open}\index{matching object}\index{hyperdescent}
For an augmented simplicial space $U_\bullet\to Y$, its $n$th
\emph{matching space over $Y$} is
\[
 M_n^YU=(\operatorname{cosk}_{n-1}^Y U)_n\quad(n\ge1),
 \qquad M_0^YU=Y.
\]
Concretely, $M_n^YU$ is the limit, in spaces over $Y$, of the
proper faces of an $n$-simplex with their compatibility maps. A point
is a compatible boundary assembled from the preceding degrees.
Thus $M_1^YU=U_0\times_YU_0$.

An \emph{open covering map} is a map isomorphic to
$\coprod_aV_a\to Z$ for an open cover $(V_a)$ of $Z$.
The augmentation $U_\bullet\to Y$ is an \emph{open hypercover}
if $U_n\to M_n^YU$ is an open covering map for every $n\ge0$.
This is \cite[Definition~4.1]{DuggerIsaksen2004}.
\end{definition}

The degree-zero condition covers $Y$. In degree one the cover refines
pairs over $Y$; in higher degrees it refines the compatible boundaries
already specified. The spatial \v{C}ech diagram is the case in which
the positive-degree matching maps are isomorphisms. A hypercover
therefore allows further refinements while keeping the spaces and
all comparison maps as part of the diagram.

\begin{theorem}[Spatial descent]\label{sheaf:descent}\index{descent@descent!homotopy}
Let $U_\bullet\to Y$ be an open hypercover. The canonical map
$\operatorname*{hocolim}_{[p]\in\Delta^{\mathrm{op}}}U_p\to Y$
is a weak homotopy equivalence. The induced cochain comparison is
an isomorphism in the homotopy category of rational cdgas
\begin{equation}\label{sheaf:hyperdescent}
 \mathscr A_Y(Y)\xrightarrow{\sim}
 \operatorname*{holim}_{[p]\in\Delta}
        \APL(\Sing U_p).
\end{equation}
In particular this holds for the full spatial \v{C}ech diagram
of any open cover.
\end{theorem}

\begin{proof}
The hypercover theorem
\cite[Theorem~4.3]{DuggerIsaksen2004} gives a weak equivalence
\[
 \operatorname*{hocolim}_{[p]\in\Delta^{\mathrm{op}}}U_p
       \longrightarrow Y.
\]
The derived singular-realization equivalence identifies the
homotopy theories of spaces and simplicial sets.  Equivalences
of homotopy theories preserve homotopy colimits, so it gives
\[
 \operatorname*{hocolim}_{[p]\in\Delta^{\mathrm{op}}}
       \Sing U_p
       \simeq\Sing Y.
\]

Use the ambient model category\index{cdga@cdga!ambient category for descent} of nonnegatively graded, unaugmented
rational cdgas from Chapter~\ref{ch:foundations}.  Its weak
equivalences are quasi\hyp{}isomorphisms and its fibrations are
surjective in every degree, including degree zero
\cite[Definition~4.2 and Theorem~4.3, p.~19]{BousfieldGugenheim1976}.
Extension of forms sends simplicial inclusions to such
surjections; the de~Rham comparison sends weak equivalences
of simplicial sets to quasi\hyp{}isomorphisms.  The Sullivan
adjunction, viewed as an adjunction with the opposite category
of cdgas, is therefore a Quillen adjunction
\cite[\S8.1 and Lemma~8.2, pp.~43--44]{BousfieldGugenheim1976}.

Its left derived functor preserves homotopy colimits in that
opposite category.  Equivalently, the contravariant derived
functor $\APL$ sends the displayed homotopy colimit to a
homotopy limit of cdgas.  This proves
\eqref{sheaf:hyperdescent} with the multiplicative structure
retained.
\end{proof}

For a \v{C}ech diagram, the cosimplicial algebra in the theorem
can be written
\[
 B^p=\prod_{i_0,\ldots,i_p}
       \mathscr A_Y(U_{i_0}\cap\cdots\cap U_{i_p}).
\]
This is the algebra of the disjoint union in
\eqref{sheaf:cech-space}. Intersections with arbitrary fundamental
group are allowed.\index{simple connectivity@simple connectivity!of intersections}
For example, the two-open cover of $S^2$ has a circular overlap
and a simply connected global type.

\label{rev:T18}Spatial descent recovers the global algebra up to
quasi\hyp{}isomorphism. The count used to bound $\Hnil$ comes from
the specified family of principal open sets and may change under
refinement.

\section{What descent contributes to the presentations}
\label{sheaf:three-visions}

The constructions use the spatial theorem in a specific way.\index{coordination@coordination!role of descent} A cover
and the diagrams of its intersections and partial unions supply
algebras of forms with restriction maps. Theorem~\ref{sheaf:descent}
recovers the assembled rational cochain algebra, and polynomial
mapping spaces record chosen homotopies between its comparisons.
In Section~\ref{open:reconstruction-section} we reconstruct
the attachments from comparisons with the partial unions.
Section~\ref{gt:polynomial} uses polynomial forms to prescribe
sections on the individual open sets.

The coalgebra criterion in Chapter~\ref{ch:coalgebras}\index{primitive faithfulness@primitive faithfulness!global condition} asks a further
question about that global type: whether its minimal Sullivan model
has a short strict quotient. The coordinated geometric data record
the primary spheres, attaching operation expressions, and final independence needed
for that recognition. The cofibration and open-cover definitions
impose these extra conditions separately. Refinement can enlarge the
indexing diagram without preserving the required number of principal
open sets.\index{principal open set@principal open set!count}

A fixed length bound can fail upon restriction to an open subset.\index{witness@witness!restriction to an open subset}
For example, $\mathbb R^3$ has a strict witness of length zero in
Definition~\ref{sheaf:def:strict-witness}, whereas its open subspace
$\mathbb R^3\setminus\{0\}\simeq S^2$ requires length one. This
rules out presheaf restriction of such witnesses with unchanged
bound. The spatial presheaf of forms is functorial, and we check the
strict witness condition on the reconstructed global model.

Appendix~\ref{app:descent} concerns a different base category. There,
the minimal algebra is fixed and ordinary coefficient rings vary.
It proves effective descent of compatible embedded acyclic ideals,
with their prescribed powers unchanged. The compatibility is part
of the input, even for a field extension. Existence after extension
and descent of an arbitrary witness over the larger field are
separate questions. The geometric equivalence uses spatial descent
and primitive recognition independently of
Theorem~\ref{sheaf:witness-sheaf}.

\section{From an attachment to a cover}
\label{open:attachment-section}
A cofibration adds a cone to an attaching domain. A union of two open sets
has the same homotopy-pushout shape: one open set can represent the
old stage, the other the cone, and their overlap the attaching domain.
We make this correspondence precise and transport the entire coordination,
including the characteristic maps and all their parameter faces.

Throughout this chapter, \emph{contractible}\index{open set@open set!intrinsic contractibility} means contractible in
the open set itself. A cover may live on a representative $Y$ with
$Y_{\Q}\simeq X$. A single such representative suffices. All spaces
in the comparison diagrams are assumed to have CW type. The open-cover
comparison in Theorem~\ref{sheaf:descent} applies even to
nonnumerable covers.
The open sets are ordinary spaces, whereas the rational operation expressions are
evaluated in $\mathrm B G(L_i)$ and compared with the rationalized
partial unions.

The construction has three parts. Open cone collars turn a sequence
of attachments into an ordered cover. Two-open presentations of
overlaps provide spherical frames. The overlap maps,
with their coordinated operation expressions, then reconstruct the cofibration
presentation. Theorem~\ref{open:main} states the target: for a simply
connected rational space of finite type and $n\geq2$, the inequality
$\Hnil(X)\leq n$ holds if and only if some $Y$ with
$Y_{\Q}\simeq X$ has a coordinated open cover with exactly $n+1$
indexed principal contractible members, repetitions allowed.
Appendix~\ref{app:parameters} gives the independent polynomial
formulation.

\section{Open collars in a mapping cone}

We need an extension operation on actual open sets that preserves
both contractibility and intersections. The height coordinate of an
unreduced mapping cone supplies it. Using this explicit cone also
makes clear which structural homotopy compares a characteristic
with its thickened counterpart.

For a map $f:A\to Z$, use the unreduced mapping cone
\[
 M_f=\bigl(Z\amalg A\times[0,1]\bigr)/
 \bigl((a,0)\sim f(a),\ A\times\{1\}\sim v\bigr).
\]
Collapsing the segment over a basepoint identifies its pointed
homotopy type with the usual pointed homotopy cofiber. With this
unreduced model the following open subsets can be written explicitly.

\begin{lemma}[Open collars]\label{open:collars}
For an open subset $O\subseteq Z$, put
\[
 E_f(O)=O\cup_f\bigl(f^{-1}(O)\times[0,2/3)\bigr),\qquad
 C_f=\bigl(A\times(1/3,1]\bigr)/(A\times\{1\}).
\]
The set $E_f(O)$ is open\index{mapping cone@mapping cone!open collars} in $M_f$ and deformation retracts onto $O$.
The set $C_f$ is open and contractible.  Moreover, $E_f$ preserves
unions and intersections, and
\[
 M_f=E_f(Z)\cup C_f,\qquad
 E_f(Z)\cap C_f\cong A\times(1/3,2/3).
\]
\end{lemma}
\begin{proof}
The displayed subsets have open saturated inverse images in
$Z\amalg A\times[0,1]$.  On $E_f(O)$, decreasing the height by
$(a,t)\mapsto(a,(1-s)t)$ gives the required deformation retraction.
Increasing the height to one contracts $C_f$ to its apex.  The
remaining assertions follow from the corresponding identities for
inverse images under $f$ and the indicated height intervals.
\end{proof}

\begin{figure}[htbp]
\centering
\begin{tikzpicture}[x=1cm,y=1cm,font=\small,>=Latex]
\fill[gray!15] (-1.8,0)--(-.6,2)--(.6,2)--(1.8,0)--cycle;
\fill[gray!25] (-1.2,1)--(0,3)--(1.2,1)--cycle;
\fill[gray!40] (-1.2,1)--(-.6,2)--(.6,2)--(1.2,1)--cycle;
\draw (-1.8,0)--(0,3)--(1.8,0);
\draw[thick] (-2,0)--(2,0);
\draw[dashed] (-1.2,1)--(1.2,1);
\draw[dashed] (-.6,2)--(.6,2);
\draw[|-|,thick] (-2.3,0)--(-2.3,2);
\draw[|-|,thick] (2.3,1)--(2.3,3);
\node[anchor=east,align=right] at (-2.5,1)
     {$E_f(Z)$\\$0\leq t<2/3$};
\node[anchor=west,align=left] at (2.5,2)
     {$C_f$\\$1/3<t\leq1$};
\node[align=center,font=\scriptsize] at (0,1.48)
     {overlap\\$1/3<t<2/3$};
\node[above] at (0,3) {cone apex $v$};
\node[below] at (0,0) {$Z\supset f(A)$};
\end{tikzpicture}
\caption{The height ranges of the two open sets. The lower set
$E_f(Z)$ extends up to $t<2/3$ and retracts to $Z$; the upper set
$C_f$ starts at $t>1/3$ and contracts to the apex. The darker band
is their overlap $A\times(1/3,2/3)$. The drawing illustrates the height coordinate on the cone.}
\label{fig:cone-collar}
\end{figure}
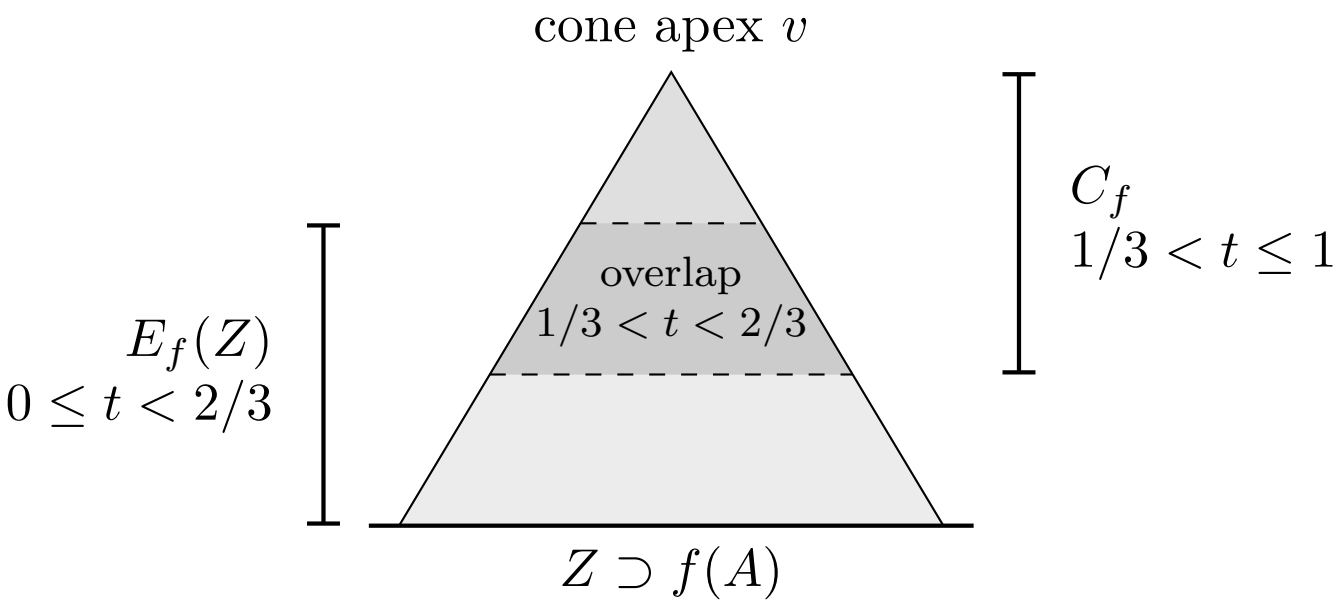

Figure~\ref{fig:cone-collar} shows both height intervals, including
the part of $E_f(Z)$ above the lower dashed level.

\subsection{Transporting the filtration and the characteristics}

The construction can be iterated because extension commutes with
unions and intersections. Overlaps computed in the final space will
therefore continue to describe the original attaching domains.

Apply this construction successively to a tower
$R_i=R_{i-1}\cup_{f_i}CT_i$. Start with two overlapping open cone
neighborhoods of a suspension model of the primary wedge $R_1$.  At each later
stage extend the existing open sets by $E_{f_i}$ and add $C_{f_i}$.
The final space has an ordered cover $U_0,\ldots,U_n$ by
contractible open sets.  Its partial unions
\[
 W_i=\bigcup_{j=0}^{i}U_j
\]
are thickenings of $R_i$. The inclusions $R_i\hookrightarrow W_i$
give an objectwise homotopy equivalence of the two filtrations,
and their squares commute strictly. Only the inclusions need
this strict naturality.

The attachment spans require a specified homotopy.  The midpoint
map \mbox{$a\mapsto(a,1/2)$} identifies the old attaching domain with a
slice of the new overlap.  The path \mbox{$s\mapsto(a,s/2)$} compares its
new inclusion to the old attaching map.  On the source $CA$ of the
characteristic cone map, this comparison extends by
\begin{equation}\label{open:radial}\index{characteristic@characteristic!cone homotopy}
 H_s(a,t)=\bigl(a,s/2+(1-s/2)t\bigr).
\end{equation}
This is a homotopy of characteristic cone maps and of their boundary
pairs, defined on the source $CA$.
It fixes the apex and is natural in $a$.  Taking its product with
the identity on each parameter domain preserves all faces of a
family simultaneously.  Thus the attachment spans are compared
homotopy coherently, with their characteristics included.

For clarity, the comparison of attachment spans at this stage is
\[
\begin{tikzcd}[column sep=small,row sep=large]
 Z\arrow[d]& A\arrow[l,"f"']\arrow[r]\arrow[d,"{a\mapsto(a,1/2)}"]&CA\arrow[d,"H_1"]\\
 E_f(Z)&A\times(1/3,2/3)\arrow[l]\arrow[r]&C_f.
\end{tikzcd}
\]
The left vertical map is the inclusion of $Z$; the left square
commutes up to the specified height path. The right square
commutes, and $H_s$ compares its characteristic with the original
one. Subsequent extensions $E_f$ preserve this diagram's unions
and intersections. Thus each stage, each attaching map, and each
characteristic has a specified comparison.

The operation expressions, bodies, and boundary collars remain in their original
calibrated sources.  Only their evaluation maps are postcomposed
with these structural comparisons.  Consequently their weights
and coefficient degrees remain unchanged. In particular,
\eqref{open:radial} acts solely on the evaluation.

\section{Spherical frames from two-open diagrams}

An overlap presentation must supply the spherical classes used by
the operation expressions. The two-open diagram gives a natural map into loop
homology. Its Eulerian projection supplies the primitive generators
from which we extract a spherical frame.

Suppose $T=V_0\cup V_1$, where both open sets are contractible and
$K=V_0\cap V_1$ is path-connected.  The open-cover homotopy-pushout
comparison gives a natural zigzag
\begin{equation}\label{open:suspension}\index{suspension@suspension!two-open presentation}
 T\simeq\operatorname*{hocolim}(V_0\leftarrow K\to V_1)
     \simeq\Sigma K.
\end{equation}
This is the two-open case of Theorem~\ref{sheaf:descent},
using \cite[Theorem~3.1 and Proposition~3.2]{DuggerIsaksen2004}.
For the suspension--loop adjunction, choose basepoints and based CW
replacements. Collapsing the basepoint meridian identifies the
unreduced suspension above with the reduced suspension in the
homotopy category. We now specify a spherical frame without
selecting a minimal model of $T$.

We use this construction with $\widetilde H_*(K;\Q)$ of finite
type, as required for the symbol spaces below.  In the connected
cocommutative Hopf algebra $H_*(\Omega T;\Q)$, let
\[
 e_T=\log^{\star}(\id)
   =\sum_{r\ge1}\frac{(-1)^{r+1}}{r}
          (\id-\eta\epsilon)^{\star r}
\]
\label{ed:euler}be the first Eulerian idempotent\index{Eulerian idempotent}, with the graded Koszul signs in
the convolution product.  The sum is finite on each homogeneous element. The formula and triangular change of generators are in the
published appendix of \cite[equation~(60), p.~1775, and
Proposition~22, pp.~1776--1777]{AguiarBergeronThiem2013}.
The following proof gives the graded version. In the convolution algebra
of maps to $H\otimes H$, write $F(x)=x\otimes1$ and $G(x)=1\otimes x$.
Then $F\star G=\Delta=G\star F$ by graded cocommutativity and the
Koszul rule. Since $\Delta$ is multiplicative, $\Delta e_T$
is $\log^\star(F\star G)=\log^\star F+\log^\star G$, the two
logarithms being $e_T(x)\otimes1$ and $1\otimes e_T(x)$.
All series are finite degreewise. Thus $e_T(x)$ is primitive, and
on primitive elements the logarithm is the identity. This is the
projection compatible with the graded enveloping algebra of
\cite[Theorems~5.15--5.16, p.~243, and Appendix, p.~263]{MilnorMoore1965}.
Let
$\lambda:K\to\Omega T$ be adjoint to the suspension comparison
\eqref{open:suspension}. The rational Hurewicz and Milnor--Moore
theorems identify primitive loop homology with rational homotopy
\cite[Appendix, unnumbered theorem, p.~263]{MilnorMoore1965}.
Write $h_T$ for this Hurewicz isomorphism from rational loop
homotopy to primitive loop homology. Thus
\begin{equation}\label{open:frame-map}
 h_T^{-1}e_T\lambda_*:
 \widetilde H_q(K;\Q)\longrightarrow\pi_{q+1}(T)\otimes\Q
\end{equation}
is defined.

\begin{definition}[Spherical frame]\label{open:frame-definition}
The \emph{spherical frame}\index{spherical frame} associated with the chosen two-open
diagram is the image $\mathcal F(V_0,V_1)$ of
\eqref{open:frame-map}, graded by homotopy degree. A chosen
homogeneous basis names its spherical classes.
\end{definition}

\begin{lemma}[Spherical frame]\label{open:frame}
The map \eqref{open:frame-map} is injective.  The desuspension of
$\mathcal F(V_0,V_1)$ freely generates\index{primitive@primitive!loop homology} the rational homotopy Lie
algebra of $T$.  A homogeneous basis therefore specifies a rational
homotopy equivalence from a wedge of rational spheres to $T_{\Q}$.
For a map $T\to Y$ of simply connected spaces, the image of this
frame in $\pi_*(Y)\otimes\Q$ is obtained by the same formula with
$e_Y$ and the composite $K\to\Omega Y$.
\end{lemma}
\begin{proof}
The Bott--Samelson calculation identifies
$H_*(\Omega\Sigma K;\Q)$, as an algebra, with
$T(\widetilde H_*(K;\Q))$
\cite[Theorems~III.1.A and~III.1.C, pp.~334--336]{BottSamelson1953}. See also \cite[Theorem~4.9]{HessParentScott2007} for the comparison with the tensor algebra.
The adjunction unit $\lambda_\Sigma:K\to\Omega\Sigma K$ is a
map of spaces, so its homology map preserves the coproduct by
naturality of the diagonal. Bott--Samelson identifies its reduced
homology image with the tensor generators. The coproduct on the
whole tensor algebra is the multiplicative extension of that
on these generators, with the graded tensor signs.
For each tensor generator $x$ of positive degree, the element $e_T(x)$ equals $x$ modulo
products of at least two positive-degree generators.  These
corrections have factors of smaller degree, so $x\mapsto e_T(x)$
is an invertible triangular change of algebra generators.
The new generators are primitive.  The resulting Hopf algebra is
therefore the tensor Hopf algebra on these primitive generators,
whose primitive Lie algebra is free on them.  The Milnor--Moore theorem proves
the assertions about rational homotopy.  Finally, the Eulerian
idempotent and rational Hurewicz commute with Hopf algebra maps,
which proves naturality under $T\to Y$.
\end{proof}

At chain level, the choice of diagonal matters. The reduced
Alexander--Whitney coproduct on $C_*(E K_\bullet)$, where $E$ is
the simplicial suspension, vanishes. The suspension cobar diagonal
retains the diagonal of $K$ through the higher Eilenberg--Zilber terms
\cite[Lemma~3.1, p.~217; Remark~4.1, p.~219; and
Proposition~4.6, pp.~221--222]{HessParentScott2007}.
Consequently, the initial tensor generators can have a nonzero
reduced coproduct. The Eulerian projection supplies the primitive
generators required by the frame.

The frame depends on the chosen two-open diagram for $T$.  Homogeneous bases
are chosen only to write operation expressions.  In a suspension model of a wedge
of spheres, the frame gives the usual named spherical generators.

\section{The definition of a coordinated open cover}

The definition below uses open sets, their actual overlap maps,
and calibrated operation expressions. The comparison maps will
be constructed from these expressions. Proving that they are
equivalences will recover the cofibration presentation.

Let $Y=U_0\cup\cdots\cup U_n$ be an ordered cover\index{principal open set@principal open set} by contractible
open sets.  Put $W_i=\bigcup_{j\le i}U_j$ and require
\begin{equation}\label{open:overlaps}\index{overlap@overlap!auxiliary cover}
\begin{gathered}
 A_1=U_0\cap U_1\text{ path-connected},\qquad
 A_i=W_{i-1}\cap U_i\quad(2\le i\le n),\\
 A_i=V_{i0}\cup V_{i1},\qquad
 V_{i0},V_{i1}\text{ contractible}\quad(2\leq i\leq n),\\
 V_{i0}\cap V_{i1}\text{ path-connected}\quad(2\leq i\leq n).
\end{gathered}
\end{equation}

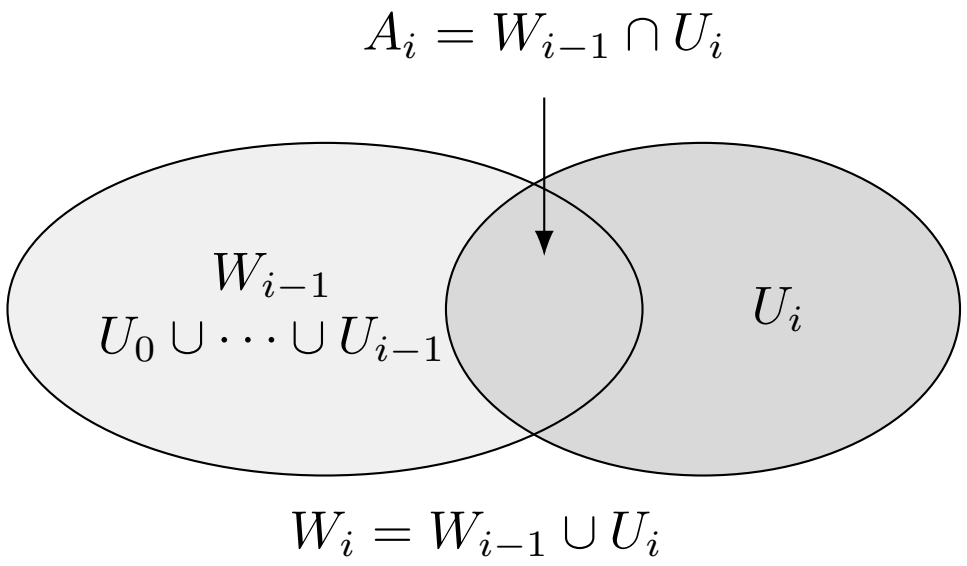
\begin{figure}[H]
\centering
\begin{tikzpicture}[font=\small,>=Latex]
\fill[gray!12] (0,0) ellipse (2.1 and 1.1);
\fill[gray!30] (2.5,0) ellipse (1.7 and 1.1);
\draw (0,0) ellipse (2.1 and 1.1);
\draw (2.5,0) ellipse (1.7 and 1.1);
\node[align=center] at (-.35,0) {$W_{i-1}$\\$U_0\cup\cdots\cup U_{i-1}$};
\node at (3,0) {$U_i$};
\node[above] at (1.45,1.5) {$A_i=W_{i-1}\cap U_i$};
\draw[->] (1.45,1.4)--(1.45,.35);
\node at (1,-1.5) {$W_i=W_{i-1}\cup U_i$};
\end{tikzpicture}
\caption{One step of the ordered cover. The overlap $A_i$ is
supplied with its own two-open presentation and spherical frame.
The drawing specifies only the inclusions and intersections of the sets.}
\label{fig:ordered-cover}
\end{figure}

Figure~\ref{fig:ordered-cover} records the partial union and its overlap.

The auxiliary open sets\index{auxiliary open set} $V_{i0},V_{i1}$ are open in $A_i$, hence
in $Y$. They are chosen independently of the intersections
$A_i\cap U_j$. The Seifert--van Kampen theorem makes $W_1$ and every $A_i$
with $i\ge2$ simply connected. Applied successively to
$W_i=W_{i-1}\cup U_i$, it then makes every $W_i$, including $Y$,
simply connected. For $i\geq2$, the rationalizations of the $A_i$
are wedges of spheres by Lemma~\ref{open:frame}. For $A_1$
we require only path connectedness.

The spaces of named symbols are
\begin{equation}\label{open:symbols}\index{primary class@primary class!degree convention}
 P=s^{-1}\mathcal F(U_0,U_1),\qquad
 E_i=\mathcal F(V_{i0},V_{i1})\quad(2\le i\le n).
\end{equation}
The shift occurs only for $P$: an element of $P$ of degree $d$
represents a primary sphere of dimension $d+1$, whereas an element
of $E_i$ of degree $d$ represents an attaching sphere of dimension
$d$ and a characteristic of dimension $d+1$.

The characteristic classes are also specified by the open diagram.
Since $U_i$ is contractible, the boundary isomorphism gives, for
$d\ge2$,
\begin{equation}\label{open:characteristics}\index{relative homotopy@relative homotopy!open characteristic}
 (E_i)_d\longrightarrow\pi_d(A_i)_{\Q}
 \xrightarrow{\partial^{-1}}\pi_{d+1}(U_i,A_i)_{\Q}
 \longrightarrow\pi_{d+1}(W_i,W_{i-1})_{\Q}.
\end{equation}
This class is independent of the contraction of $U_i$.
Representatives, including compatible homotopies, form part of the
coordination below.

For the based comparisons, choose basepoints in the overlap and
partial-union models. To account for the two choices of
basepoint, choose a path in the partial union joining its
basepoint to the image of the overlap basepoint, and use the
corresponding based representative on well-pointed CW models.
Retain the path and its homotopy to the literal inclusion in the
comparison data. Equations between based maps below use these
representatives. The open-set squares themselves retain their
literal, unbased inclusions. This convention also fixes the
augmentations used for their polynomial comparisons.

\paragraph{Three levels of data.}
The open sets and their inclusions are the unmarked spatial data.
The two-open decompositions and chosen bases add sphere maps.
Full coordination adds Lie chains with bounded weights, a specified
cellular source with parameter faces, comparisons of the attaching
spans, and the final independence test. The operation library is
constructed on formal generators independently of any quotient of
$M_X$. Frames name the attaching spheres. Calibrated comparisons
identify a Lie expression with the actual attachment. Final
independence tests injectivity on the primitive kernel.
Theorem~\ref{open:main} allows both the representative and these
choices to vary.

\paragraph{The product of two spheres, clause by clause.}
\label{open:product-first}\label{edit:N53}
Apply Lemma~\ref{open:collars} to the wedge $S^2\vee S^2$ with a
four-cell attached by the Whitehead product. Two principal open
sets present the wedge. A third presents the cone. Its overlap
with the union of the first two has type $S^3$ and is itself
covered by two auxiliary open sets. Thus only three of the five
open sets count towards the level. The four clauses below have
the following meaning in this example.
\begin{enumerate}[label=\textup{(O\arabic*)},widest=O4]
\item The \emph{prefix} is the free Lie algebra on $a,b$ of degree one.
\item The \emph{comparisons} reduce to the wedge equivalence.
\item The \emph{terminal attachment} reads $[a,b]$, entirely primary.
Its relative body is constant.
\item \emph{Final independence} holds because adding $c$ of degree
three with $\partial c=[a,b]$ leaves $a,b$ independent in degree one.
\end{enumerate}
Example~\ref{open:product-spheres-example} will determine the exact level.

\begin{definition}[Coordinated open cover]\label{open:def}
\label{edit:N54}
At level zero take one contractible open member covering $Y$
and a rational equivalence $Y_{\Q}\simeq X$. At level one take
two contractible members covering $Y$, with path-connected
intersection, a chosen spherical frame and an equivalence
$Y_{\Q}\simeq X$. These cases match the initial presentations
of Section~\ref{geo:initial-cofibrations}.

For $n\ge2$, a \emph{coordinated open cover of $X$ of level $n$}\index{level@level!open cover}\index{open cover@open cover!coordinated}
consists of the open data \eqref{open:overlaps}, an equivalence
$Y_{\Q}\simeq X$, and the following structure.
\begin{enumerate}[label=\textup{(O\arabic*)},widest=O4]
\item \textbf{Prefix.} The spaces \eqref{open:symbols} are of finite type and have
chosen homogeneous bases.  Put $E_1=P$ and assign weight $i$ to
$E_i$.  For $2\le i<n$, specify finite calibrated operation expressions for the
boundaries of their characteristics, retaining their parameter
domains and every face.  Their readings $\partial=\plin+\pquad$ are
linear--quadratic and satisfy $\partial^2=0$,
\[
 \partial P=0,\qquad
 \plin(E_i)\subseteq\bigoplus_{j<i}E_j,\qquad
 \pquad(E_i)\subseteq\sum_{a+b\le i}[E_a,E_b],
\]
together with the joint-kernel condition
\[
 \ker\bigl(\pquad:P\oplus E_2\oplus\cdots\oplus E_{n-1}
          \longrightarrow\LL^2(P\oplus E_2\oplus\cdots\oplus E_{n-1})\bigr)=P.
\]
Each operation expression has the coefficient bounds of
Definition~\ref{geo:prefix-definition}.
The full source data of that definition are retained: the parameter dimension
function, the cellular $\mathscr E$-algebra, its polynomial
calibration, and its chosen cellular $\mathscr T$-lifts, evaluations,
and comparison maps. These data are constructed on the named
generators before comparison with the partial unions. In particular
the source referred to in (O3) is specified in (O1).
\item \textbf{Comparisons.} Construct and compare the prefix inductively for
$2\leq i<n$. Let $R_1$ be the rational sphere wedge named by $P$,
with its source equivalence $\xi_1:R_1\to\mathrm B G(L_1)$ and
its frame equivalence $\varepsilon_1:R_1\to(W_1)_{\Q}$.
At the $i$th step, let $T_i$ be the sphere wedge named by $E_i$
and let $\sigma_i:T_i\to(A_i)_{\Q}$ be its frame map.
Evaluation of the operation expression in (O1) gives a map
$\beta_i:T_i\to\mathrm B G(L_{i-1})$ and its characteristic in
$\mathrm B G(L_i)$. Retain a lift to the strict cone tower:
an attaching map $f_i:T_i\to R_{i-1}$ and a based homotopy
\[
                         \xi_{i-1}f_i\simeq\beta_i.
\]
The characteristic and this homotopy induce a comparison
$\xi_i:R_i\to\mathrm B G(L_i)$, where
$R_i=R_{i-1}\cup_{f_i}CT_i$ is a strict mapping cone on the
chosen CW models. Retain its comparison on the whole
characteristic pair, including the parameter faces.
Specify also a based homotopy
\[
 \varepsilon_{i-1}f_i\simeq(a_i)_{\Q}\sigma_i,
       \qquad a_i:A_i\hookrightarrow W_{i-1},
\]
and the nullhomotopy in $(U_i)_{\Q}$ from a chosen contraction.
Their comparison of attaching spans defines
$\varepsilon_i:R_i\to(W_i)_{\Q}$, with its characteristic
comparison to \eqref{open:characteristics}. All these homotopies
are part of the data.

Retain the tuple $(T_i,\sigma_i,f_i,\xi_i,\varepsilon_i,
H_i^\xi,H_i^\varepsilon,C_i)$. The two homotopies
$H_i^\xi,H_i^\varepsilon$ are maps $T_i\times\Delta^1$ with the
endpoints displayed above, and $C_i:T_i\times\Delta^1\to(U_i)_\Q$
is the contraction of the overlap map to the basepoint. On every
parameter face the restrictions are the named comparison maps.
The maps on cones are induced by the two attaching homotopies
and the characteristic, using mapping cylinders on the boundary.
They restrict to $\xi_{i-1}$ and $\varepsilon_{i-1}$ on the prefix.
\item \textbf{Terminal attachment.}\label{r3:Othree}
Since $A_n$ is simply connected, its frame in \eqref{open:symbols}
starts in degree two. The overlap conditions thus exclude the
attaching circle of Definition~\ref{geo:def:admissible-presentation}.
For a terminal symbol $t\in(E_n)_{D+1}$, specify a closed
short cycle $a_t\in S_n\cap Z_D(L)$ in the labeled prefix of
(O1). Give its calibrated spherical operation expression in that cellular
source, with its full boundary and parameter faces. Its coefficient degree is
at most $D$, and its weight is at most $n$. Choose a homotopy lift
$\widehat\sigma_t:S^{D+1}_{\Q}\to R_{n-1}$ of the evaluated
sphere through $\xi_{n-1}$, and keep its comparison homotopy and
all parameter faces. The composite $\varepsilon_{n-1}\widehat\sigma_t$
must have the same relative class as the attaching map
\[
 S^{D+1}_{\Q}\longrightarrow(A_n)_{\Q}
     \longrightarrow(W_{n-1})_{\Q}
\]
in the pair $((W_{n-1})_{\Q},(W_1)_{\Q})$.
The comparison is part of the data, relative to its prescribed
faces.

More precisely, write $g_t$ for the displayed attaching map and
$s_t=\varepsilon_{n-1}\widehat\sigma_t$. Retain a based map
$r_t:S^{D+1}_{\Q}\to(W_1)_{\Q}$ and a homotopy
\[
 H_t:S^{D+1}_{\Q}\times\Delta^1\longrightarrow(W_{n-1})_{\Q}
\]
\label{ed:bracket}with $H_t(-,0)=g_t$ and $H_t(-,1)=\langle s_t,\iota r_t\rangle\,p$,
where $\iota:(W_1)_{\Q}\to(W_{n-1})_{\Q}$ and $p$ is the chosen
pinch on the suspension model $\Sigma K_D$ of $S^{D+1}_{\Q}$.
The angle brackets denote the copairing from
the wedge to $(W_{n-1})_{\Q}$. Retain $(a_t,\widehat\sigma_t,H_t^\xi,r_t,H_t)$, the calibrated
sphere and its parameter diagram. Here $H_t^\xi$ compares the lift
with that sphere under $\xi_{n-1}$. All restrictions agree with
the specified faces as maps and homotopies.
At the level of attaching classes, Proposition~\ref{geo:terminal-closed}
gives the equivalent disk and collar criterion with coefficient degree
at most $D-1$ on the collar. The closed body permits the constant
primary collar. The comparison homotopies are additional choices.
\item \textbf{Final independence.} The primary classes remain
independent in $Y$. Equivalently, the map
$P\to\pi_{*+1}(Y)\otimes\Q$ is injective.
\end{enumerate}
\end{definition}

Mapping-cylinder replacements turn the homotopies in (O2) into
strict maps of diagrams when needed. The maps $\varepsilon_i$ are
constructed as the prefix is built; Proposition~\ref{open:reconstruction}
proves that they are equivalences. Condition (O3) treats the
terminal layer separately: its pure primary correction can have
arbitrary bracket length. Its short cycle and spherical operation expression are
specified in the cellular source, so their bounds are checked
before evaluation in a partial union, independently of any
Sullivan quotient of $Y$.

\begin{lemma}[Normalization of attaching domains]\label{open:normalization}
A coordinated cofibration presentation can be replaced, without
changing its level or final rational type, by one in which every
later attaching sphere has dimension at least two. The primary
wedge may enlarge by free two-sphere summands. The joint
quadratic-kernel condition, final primary independence, and
finiteness of the named rational data are preserved. Empty layers
are allowed and are represented by contractible attaching domains.
\end{lemma}
\begin{proof}
For a nonprimary prefix generator $e$, the joint-kernel condition
makes $\pquad(e)\ne0$. Positivity gives $|e|-1\ge2$, so $|e|\ge3$.
\label{rev:T19}Among the nonprimary generators, only a terminal
generator can have degree one. By the convention in
Definition~\ref{geo:def:admissible-presentation}, its attaching map
and comparison are constant. Its free $S^2_{\Q}$ summand can
therefore be placed in the primary wedge. Earlier operation
expressions use only the old letters.
The new class is independent of the old primary classes. The extended quadratic
map has kernel exactly the old kernel plus this new primary
space. More explicitly, for every such $t$ replace each prefix
$L_i$ by $L_i*\LL(t)$ with $\partial t=0$ and make $t$ a parameter-dimension-zero,
weight-one primary generator. The case $m=0$ of
Proposition~\ref{geo:realization} extends the cellular source,
geometric source, evaluation, and comparison by this same free
sphere at every stage. Earlier operation expressions retain their values and
faces. Repeating the operation normalizes all terminal
degree-one generators. An empty layer has a contractible
attaching domain, so adjoining its cone preserves the homotopy type.
All changes use the existing named summands, so preserve finiteness.
\end{proof}

\section{From cofibrations to a coordinated open cover}

The definition can now be realized by the cone collars. The
auxiliary open sets present the attaching wedges within the existing
layers. The proof separates the structural cone homotopy from the
coefficient bound on a terminal collar.

\begin{proposition}[Transport to a coordinated open cover]
\label{open:transport}\index{open cover@open cover!transport from cofibrations}
Let $X$ have a coordinated cofibration presentation of level $n\ge2$.
There is a representative $Y$ with $Y_{\Q}\simeq X$ carrying
a coordinated open cover of the same level. The construction uses
$n+1$ indexed principal contractible open sets and exactly
$2(n-1)$ indexed auxiliary open sets, possibly coinciding.
After the normalization of Lemma~\ref{open:normalization}, it
preserves the named operation expressions, their coefficient bounds, and final
primary independence. A finite set of named rational cells
gives a finite set of named characteristics for the coordinated open cover.
\end{proposition}
\begin{proof}
Apply Lemma~\ref{open:normalization}. Use the CW realizations of
the operation expression sphere domains as suspension models $T_i$ for the
rational attaching wedges, and choose a suspension model $R_1$
for the primary wedge. All desuspensions are path-connected. An
empty layer uses a contractible suspension. The primary sphere
maps give an equivalence
$\xi_1:R_1\to\mathrm B G(L_1)$ by the zero-parameter case of
Proposition~\ref{geo:realization}.

Construct the strict tower of (O2) before applying the open collars.
Suppose \mbox{$\xi_{i-1}:R_{i-1}\to\mathrm B G(L_{i-1})$} is constructed.
Evaluation gives $\beta_i:T_i\to\mathrm B G(L_{i-1})$ and its
characteristic nullhomotopy in $\mathrm B G(L_i)$. Choose a based
map $f_i:T_i\to R_{i-1}$ and a homotopy
$\xi_{i-1}f_i\simeq\beta_i$ by replacing $\xi_{i-1}$ by a trivial
fibration between CW or simplicial models. Since $T_i$ uses the
operation expression domains, relative lifting applies to their parameter
diagrams with the earlier faces fixed. It supplies the comparison
on the whole characteristic. Define the next strict cone by
\[
 R_i=R_{i-1}\cup_{f_i}CT_i.
\]
Concatenating the comparison homotopy with the characteristic
nullhomotopy gives $\xi_i:R_i\to\mathrm B G(L_i)$ and a map of
characteristic pairs. Proposition~\ref{geo:realization}, followed
by delooping, identifies $\mathrm B G(L_i)$ with the rational
homotopy pushout of
$\mathrm B G(L_{i-1})\leftarrow T_i\to CT_i$, with the cone
map supplied by that characteristic; this is also part of
Definition~\ref{geo:prefix-definition}. The homotopy gluing lemma
therefore makes $\xi_i$ an equivalence. These are the maps and
homotopies required in (O2).

\label{avis:forward}For the last step let $j:R_1\to R_{n-1}$ be the inclusion.
Choose based homotopy lifts $\widehat\sigma_t$ of the short
sphere through $\xi_{n-1}$ and $\widehat\varpi_t$ of the primary
sphere through $\xi_1$. On each terminal sphere $S_t$ the chosen
pinch gives
\[
               f_n|_{S_t}=\widehat\sigma_t+j\widehat\varpi_t .
\]
The lift homotopies followed by the reverse of the
comparison in Definition~\ref{geo:def:admissible-presentation}
compare $\xi_{n-1}f_n$ with the original attaching map. Gluing
gives $\xi_n:R_n\simeq Z_n\simeq X$.

These strict cone models can be chosen rational. The primary
suspension and the $T_i$ have rational reduced integral homology;
the cone homology sequence gives the same property for every
simply connected $R_i$. Its rationalization is therefore an
integral homology equivalence and a homotopy equivalence.
In particular the strict cone tower and its specified rational
comparisons fit the source data used in (O2).

Now apply Lemma~\ref{open:collars} to this strict tower and let
$Y=R_n$. The two initial cone neighborhoods and one new cone
open set per later stage give the $n+1$ principal members.
For each $2\leq i\leq n$, two overlapping cone neighborhoods
of the suspension $T_i$, multiplied by $(1/3,2/3)$, give its
indexed auxiliary pair. Subsequent collar extensions preserve
unions, intersections, and contractibility, so
\eqref{open:overlaps} holds in $Y$.

Retain the original calibrated sources, operation expressions, and closed
terminal bodies. Their comparisons with the strict tower are
the lifts and homotopies just chosen. Compose these with the
stage inclusions and the radial homotopies
\eqref{open:radial}, which act identically on parameter domains.
These maps of characteristic pairs retain the source faces.
In (O3) take the first lift homotopy for $H_t^\xi$ and put
$r_t=\varepsilon_1\widehat\varpi_t$. The reversed height path
goes from the overlap attachment to
$\varepsilon_{n-1}f_n|_{S_t}$. Since $\varepsilon_{n-1}j=\iota\varepsilon_1$,
this gives $H_t$. Its restrictions supply the free faces.
The weights, coefficient degrees and quadratic Lie chains of
the calibrated sources remain unchanged. The Eulerian frames
of the suspensions recover the named spherical generators.
The final equivalence identifies their primary classes in $X$,
so (O4) holds. This proves (O1)--(O4) with the original finite
operation expressions for all named characteristics.
\end{proof}

\section{Reconstruction from the overlap diagrams}
\label{open:reconstruction-section}
The \emph{prefix} (O1) fixes the source and the spherical frames
identify the attaching domains. The \emph{comparisons} (O2)
identify the attaching maps, so homotopy-pushout invariance
identifies the next stage. For the \emph{terminal attachment}
(O3) the body and collar already live in the calibrated source.
\emph{Final independence} (O4) passes across the last equivalence.

\begin{proposition}[Reconstruction of the cofibration presentation]
\label{open:reconstruction}\index{reconstruction@reconstruction!from overlaps}
A coordinated open cover of level $n\ge2$ gives a coordinated
cofibration presentation of level $n$. The prefix comparison
$R_i\to(W_i)_{\Q}$ is an equivalence at each stage. The construction
retains the calibrated short expressions with their internal faces,
the prescribed terminal relative classes and the named primary classes
in final rational homotopy. The terminal comparison homotopies in the
new presentation may be chosen anew.
\end{proposition}
\begin{proof}
Use the strict cone sources and chosen comparisons $\xi_i$ of
(O2). The homotopy gluing argument of
Proposition~\ref{open:transport}, applied to their attaching spans,
identifies each $R_i$ with the realization of its labeled prefix;
Proposition~\ref{geo:realization} supplies the calibrated source.
The frame lemma gives an equivalence $R_1\simeq(W_1)_{\Q}$ and
rational equivalences from the named attaching wedges to
$(A_i)_{\Q}$.  For every $2\le i\le n$, the square
\[
\begin{tikzcd}[column sep=large,row sep=small]
 A_i\arrow[r]\arrow[d]&U_i\arrow[d]\\
 W_{i-1}\arrow[r]&W_i
\end{tikzcd}
\]
is a homotopy-pushout square by Theorem~\ref{sheaf:descent},
and $U_i$ is contractible.
For $2\le i<n$, the homotopies in (O2) compare its
rationalized span with the operation expression span.  If $R_{i-1}\to(W_{i-1})_{\Q}$ is an equivalence,
the comparison is an equivalence on each object of the two spans.
Their rational homotopy pushouts are therefore equivalent, giving
$R_i\simeq(W_i)_{\Q}$.  Induction proves this for the whole prefix.

\label{r3:transport}Write $\varepsilon=\varepsilon_{n-1}$,
$\xi=\xi_{n-1}$, $Z=\mathrm B G(L_{n-1})$ and $B_P=\mathrm B G(L_1)$.
Let $j:R_1\to R_{n-1}$ and $k:B_P\to Z$ be the prefix maps.
Choose based homotopy inverses $v$ of $\varepsilon$ and $v_1$ of
$\varepsilon_1$. Since $\varepsilon j=\iota\varepsilon_1$ and
$\xi j=k\xi_1$, the inverse homotopies give
\[
 v\iota\simeq v\iota\varepsilon_1v_1
         =v\varepsilon jv_1\simeq jv_1 .
\]
For each terminal sphere of dimension $D+1$ take $vg_t$ as the attaching map into
$R_{n-1}$. In $Z$ the comparison starts with the actual homotopy
$\xi vH_t$ of (O3). Using the same pinch throughout gives
\[
 \xi vg_t\simeq \xi v\varepsilon\widehat\sigma_t+\xi v\iota r_t
       \simeq \xi\widehat\sigma_t+k\xi_1v_1r_t
       \simeq \sigma_t+k\xi_1v_1r_t .
\]
The last step uses $H_t^\xi$ to recover the original calibrated short
sphere $\sigma_t$. In particular the relative class is still represented
by $a_t$.

Read $\xi_1v_1r_t$ in $H_D(L_P)=(L_P)_D$ as $\rho_t$.
The calibrated primary operations express this finite Lie
polynomial by a sphere $\varpi_t$. The two maps represent the
same class in $B_P$, so choose a based homotopy between them.

Postcompose it with $k$ and add the stationary $\sigma_t$.
Concatenating with the displayed homotopies gives
the comparison of Definition~\ref{geo:def:admissible-presentation}
with precisely the decomposition of
Proposition~\ref{geo:terminal-closed}.

The attaching faces of the prefix, the boundaries of the short
bodies and all their restrictions in the calibrated source remain
fixed. We choose the free external faces of the new comparison
by restricting the homotopy just constructed. The concatenation uses
a finite subdivision of the interval, or horn fillers to compose
paths in a Kan model of the based mapping space. Finally,
$\varepsilon vg_t\simeq g_t$ compares the last attaching spans.
\label{avis:pushout}Attach along the $vg_t$ in $R_{n-1}$ and along the
$\xi vg_t$ in $Z$. The identity on the attaching wedge and $\xi$
on the prefix compare these spans. Their rational homotopy
pushouts give $Z_n\simeq R_n\simeq Y_{\Q}$ compatibly with the
primary maps. Hence (O4) gives final primary independence.
\end{proof}

Prescribing further comparison faces would be a relative problem.
Two paths with the same endpoints can differ by a nontrivial loop.
For instance $\pi_1\Map_*(S^2,S^3_{\Q})\cong\Q$ at the constant map.
For transfer on a fixed marked cover,
Theorem~\ref{apl:fixed-cover} requires a relative cellular parameter
diagram $D_0\subset D$ and a compatible lift on the prescribed faces
$D_0$, including any prescribed change of primary representative.
Lemma~\ref{apl:relative-mapping} extends such a lift. Equality of
attaching classes alone does not supply it.

\section{The local diagram and its retained coordination}

The two propositions give an equivalence of existence between
coordinated cofibration presentations and coordinated open covers.
They also distinguish the information carried by an open cover.
The actual intersections and inclusions reconstruct its topology;
the calibrated operation expressions and coefficient bounds select a particular
presentation of that topology.

For a partial union, the reconstruction can be written in either
direction:
\[
 W_i\simeq\operatorname{hocolim}
       (W_{i-1}\leftarrow A_i\to U_i),\qquad
 \APL(W_i)\simeq
 \APL(W_{i-1})\mathop{\times}^{h}_{\APL(A_i)}\Q.
\]
The second formula uses the contractibility of $U_i$ and the
contravariance of Sullivan forms. Theorem~\ref{sheaf:descent} gives the same comparison for the
full \v{C}ech diagram. Thus the presheaf of Sullivan forms
reconstructs the rational type from the spatial diagram; the
calibrated operation expressions specify the additional witness of its level. These algebras of forms on spatial open sets
are used without augmentations; augmentations belong to the based
global models and calibrated operation expressions.

We impose the spherical overlap conditions of
\eqref{open:overlaps} on successive overlaps only. Arbitrary
finite intersections of principal opens may have nontrivial
fundamental group. Rational primitive recognition applies to
the assembled global model.

By the spatial descent of Theorem~\ref{sheaf:descent} we may
refine the diagram without changing its underlying homotopy
type. To retain the level, the principal family must remain
specified and conditions (O1)--(O4) must still be checked.

\section{The open-cover characterization}
\label{open:characterization-section}

The constructions of this chapter compare the existence of the
two geometric presentations. We now combine them with the $\Hnil$
characterization.

\begin{theorem}[Coordinated contractible open sets]\label{open:main}\index{homology nilpotency@homology nilpotency!open-cover characterization}
Let $X$ be a simply connected rational space of finite type, and
let $n\ge2$. The following conditions are equivalent:
\begin{enumerate}[label=\textup{(\roman*)}]
\item $\Hnil(X)\le n$;
\item $X$ has a coordinated cofibration presentation of level $n$;
\item some $Y$ with $Y_{\Q}\simeq X$ has a coordinated open cover
of level $n$ as in Definition~\ref{open:def}.
\end{enumerate}
Such a cover has $n+1$ indexed principal open sets and exactly
$2(n-1)$ indexed auxiliary open sets in its overlap presentations,
with repetitions allowed in both families.
If $H^*(X;\Q)$ is finite-dimensional, finitely many named
characteristics and finite operation expressions suffice.
\end{theorem}
\begin{proof}
The equivalence of (i) and (ii) is Theorem~\ref{geo:main}.
Proposition~\ref{open:transport} sends a presentation in (ii) to a
cover in (iii), retaining its normalized operation expressions, their bounds, and the final
primary classes. Conversely, Proposition~\ref{open:reconstruction}
constructs the prefix freely from (O1) and compares it with the
partial unions using (O2). \label{r3:retained}From (O3) we retain
the calibrated short expressions with their internal faces and
the prescribed terminal relative classes. We choose the remaining
free comparison faces together with the terminal homotopy.
The named primary classes agree in final rational homotopy, so (O4)
gives their independence. Thus (iii) implies (ii).

The counts come from the cone collars: two principal open sets for
the primary suspension, one for each subsequent cone, and two
auxiliary open sets for each later attaching domain. The finite-witness
assertion follows from Theorem~\ref{geo:main}, since the transport
retains each finite named operation expression. It concerns rational
characteristics even when the ordinary CW representative is infinite.
\end{proof}

\begin{example}[A three-open presentation of $S^2\times S^2$]
\label{open:product-spheres-example}
\label{edit:N84}
The three principal open sets described before
Definition~\ref{open:def} give level at most two. To see that the
level is exact, let $u,v$ be the pullbacks of the fundamental
cohomology classes from the first and second $S^2$. The cup
product of the two degree-two classes satisfies
\[
 \langle u\smile v,[S^2\times S^2]\rangle=1.
\]
A quotient of length one would annihilate that product. Thus
$\Hnil((S^2\times S^2)_{\Q})=2$.

For $\mathbb{CP}^3$, the analogous construction has one additional
stage. Section~\ref{open:CP3} shows that its standard four affine
charts support the required frames and prefix comparison, including
the Hopf attachment at the projective-plane stage.
\end{example}

\label{edit:N55}
We can now return to the last question of Chapter~\ref{ch:11}.
Having produced a coordinated class globally, how much freedom
do we have to choose its local representatives? In both constructions
we shall prescribe the local sections at the vertices.
Choosing the comparisons on double intersections will already be part of the
problem. On triple intersections we shall have to compare those choices in turn.
Propositions~\ref{gt:local-simp} and~\ref{gt:local-poly} construct
these higher comparisons along with the extensions. We keep $M$,
$p_n$ and the fixed stabilization of Chapter~\ref{ch:11}.
\section{Sections on coordinated open covers}\label{gt:open-sections}
\index{open cover@open cover!Ganea sections}

Let $\mathcal U=\{U_0,\ldots,U_n\}$ be a coordinated cover of a
representative $Y$, together with a rational equivalence to $X$
(or a chosen map $f:Y\to X$ modeling that equivalence). The
\label{edit:N85}reconstruction in Section~\ref{open:reconstruction-section}
and primitive recognition
produce a strict quotient $M\twoheadrightarrow B$ of length at
most $n$. Its kernel $I$ is acyclic. Apply
Theorem~\ref{gt:recognition} to obtain a marked Ganea section
$s^T$ with image ideal $I$. This proves one direction of the
existence comparison with covers. Conversely a coordinated section
produces a primitive-faithful coalgebra by dualizing $M/J_\rho$.
Theorems~\ref{q:thm:coalgebra}, \ref{geo:main} and
\ref{open:main} give a coordinated cover at the same level
(with Proposition~\ref{geo:low-levels} for the first levels).
Both implications concern existence. For a specified section
class the test is still Theorem~\ref{gt:recognition}.

We can strengthen the first direction by preserving the sections
locally prescribed on the principal open members. Fix a contraction
of each $U_i$ and a path from its image point to the basepoint of
$X$. These choices give local sections of $PX\to X$ above $f$ and
hence of $p_n$, by including that path in the $i$th join factor.
Let $s_i$ denote these sections. We use a fibrant simplicial
representative $p_n$ over a Kan model of $X$.

\begin{proposition}[Prescribed local sections, simplicial form]\label{gt:local-simp}
A coordinated cover gives a section on the homotopy colimit of its
full \v{C}ech diagram whose restriction to every degree-zero
component is $s_i$ and whose global class corresponds, under the
augmentation to $X$, to the coordinated section $s^T$ just
constructed. The higher coherences are allowed to be chosen.
\end{proposition}
\begin{proof}
Write $\check C_q=\coprod_{i_0,\ldots,i_q}\Sing(U_{i_0}\cap
\cdots\cap U_{i_q})$. Use the simplicial realization (or a
homotopy colimit model) $D_{\mathcal U}$ of this simplicial diagram.
The degree-zero inclusion $D_0=\coprod_i\Sing U_i\hookrightarrow
D_{\mathcal U}$ is a monomorphism: the degeneracies insert repeated
indices and are split inclusions of summands. The augmentation of
$D_{\mathcal U}$ to $\Sing Y$ is a weak equivalence by
Theorem~\ref{sheaf:descent}.
The fiber of the Ganea map is path-connected because $X$ is simply
connected, including when $n=0$. Over a contractible $U_i$ the
space of sections, up to homotopy over the base, therefore has one
path component: the fibration pulled back to that contractible
simplicial set has the fiber homotopy type of the constant fibration
with its connected fiber. Equivalently, restriction of its derived
space of sections to a vertex is a weak equivalence by the lifting
property. Thus $s^T|_{\Sing U_i}$ is homotopic over $X$ to $s_i$.

Restriction
\[
 \Map_{/X}(D_{\mathcal U},G_n(X))\longrightarrow
 \Map_{/X}(D_0,G_n(X))
\]
is a Kan fibration, since $D_0\hookrightarrow D_{\mathcal U}$ is a
cofibration and the target map is a fibration. Lift the simultaneous
local homotopies beginning at the pullback of $s^T$. At the other
endpoint the section has the required degree-zero restrictions and
is still in the same global homotopy class. Its restriction to the
successive simplex parameters of the realization gives coherent
maps on the intersections. This completes the proof.
\end{proof}

\section{Polynomial descent of the sections}\label{gt:polynomial}
\index{Ganea fibration!polynomial descent}

We now express the construction of Section~\ref{gt:open-sections}
in the polynomial language of Theorem~\ref{sheaf:descent} and
Appendix~\ref{app:descent}.
Put $A^q=\APL(\check C_q)$ and
$\mathcal A=\operatorname{TW}(A^\bullet)$, with the order of tensor
factors $\Omega_q\otimes A^q$ as in \eqref{sheaf:TW}. By spatial
descent and Proposition~\ref{sheaf:TW-holim}, the coaugmentation
from $\APL(\Sing Y)$ to $\mathcal A$ is a
quasi\hyp{}isomorphism. Choose a comparison $\mu_Y:M\to\mathcal A$
by composing a Sullivan model map $M\to\APL(\Sing Y)$ with this
coaugmentation. Throughout this section the maps on the fixed
copy of $M$ are the indicated restrictions of $\mu_Y$.

\begin{figure}[tbp]
\centering
\begin{tikzpicture}[scale=.85,font=\small]
\coordinate (a) at (0,3.2);\coordinate (b) at (-3.50,0);\coordinate (c) at (3.50,0);
\fill[black!4] (a)--(b)--(c)--cycle;
\draw[thick] (a)--(b)--(c)--cycle;
\foreach \p in {a,b,c}{\fill (\p) circle (1.6pt);}
\node[above] at (a) {$\omega_{i_0}$};
\node[below left] at (b) {$\omega_{i_1}$};
\node[below right] at (c) {$\omega_{i_2}$};
\node[rotate=42.4,above] at ($(a)!.5!(b)$) {$t_2=0$};
\node[rotate=-42.4,above] at ($(a)!.5!(c)$) {$t_1=0$};
\node[below] at ($(b)!.5!(c)$) {$t_0=0$};
\node[align=center] at (0,.92) {$\displaystyle\sum_{j=0}^{2}t_j\otimes\omega_{i_j}|_{U_{i_0i_1i_2}}$};
\end{tikzpicture}
\caption{The barycentric extension on a triple intersection. Each edge is exactly the extension on the corresponding double intersection; repeated vertices combine their barycentric coordinates.}
\label{gt:fig-barycentric}
\end{figure}
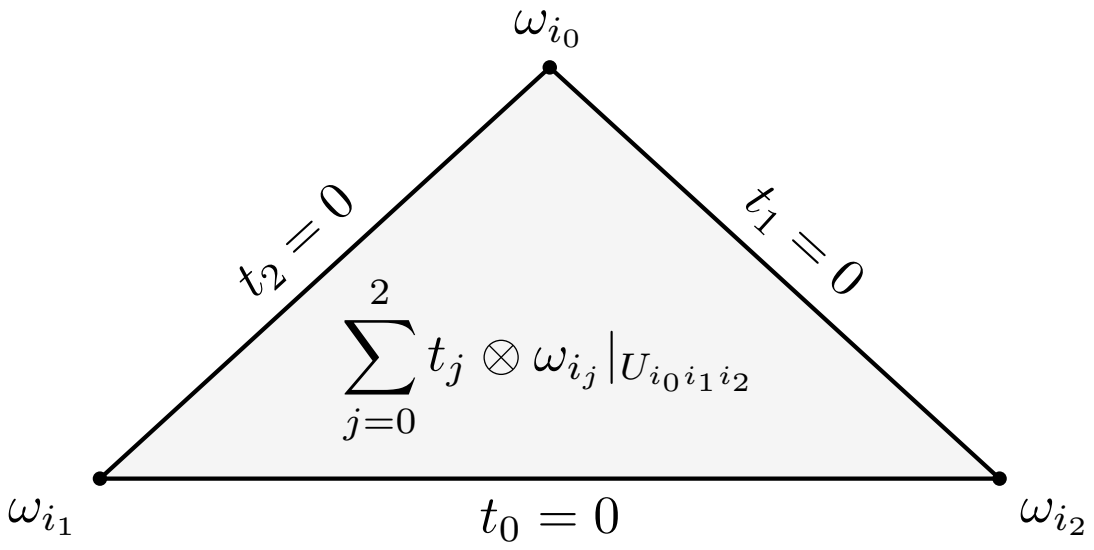

\begin{lemma}[Evaluation at the principal members]\label{gt:eval}
The degree-zero evaluation $e:\mathcal A\to A^0$ is a surjection of
cdgas, where zero denotes the \v{C}ech degree and the cochain
degree is arbitrary.
\end{lemma}
\begin{proof}
A family $\omega=(\omega_i)_i$ in $A^0$ has a linear graded lift
with component at $(i_0,\ldots,i_q)$ equal to
\begin{equation}\label{gt:barycentric}
 \widetilde\omega_{i_0,\ldots,i_q}
       =\sum_{j=0}^q t_j\otimes
         \omega_{i_j}|_{U_{i_0}\cap\cdots\cap U_{i_q}}.
\end{equation}
\label{edit:N88}
Figure~\ref{gt:fig-barycentric} shows what happens on a triple intersection. Along
the edge opposite the last vertex, the last summand disappears and the other two
give the formula on the corresponding face.
Deleting an index restricts to a face and sets its barycentric
coordinate to zero. Repeating an index corresponds to summing the
two barycentric coordinates of that index. These identities give
all the relations in the end defining $\mathcal A$. In degree zero
of the \v{C}ech diagram the formula returns $\omega_i$. This
graded linear splitting suffices for surjectivity of the cdga
map $e$, independently of multiplicativity or compatibility with
the differentials.
\end{proof}

\begin{proposition}[Prescribed local sections, polynomial form]\label{gt:local-poly}
\index{Ganea fibration!prescribed local sections}
Let $\rho:\mathcal G_n^T\to M$ represent the coordinated section
obtained from the cover. Suppose cdga maps
$\theta_i:\mathcal G_n^T\to\APL(\Sing U_i)$ under $M$ are
prescribed. There is a map $\theta:\mathcal G_n^T\to\mathcal A$
under $M$ with $e\theta=(\theta_i)_i$ and
$\theta\simeq_M\mu_Y\rho$. In particular the underlying global
section class retains its coordination.
\end{proposition}
\begin{proof}
Choose the local homotopies before specifying any higher intersections.
Evaluation at a vertex of the contractible $\Sing U_i$ is a surjective
quasi\hyp{}isomorphism $\APL(\Sing U_i)\to\Q$. Over $\Q$ the two
endpoints agree by strict connectedness of the marked Ganea model
for $n\ge1$, and by positivity in the relative model for $n=0$.
Since the source is relatively Sullivan, evaluation induces a
trivial Kan fibration of mapping spaces under $M$. Lift the
constant path in the target with the two endpoints prescribed.
This gives a homotopy under $M$ from the restriction of $\mu_Y\rho$
to $\theta_i$. Together these give
$h:\mathcal G_n^T\to A^0\otimes\Omega_1$.

Use evaluation at $0$ to form the map of cdgas
\begin{equation}\label{gt:poly-fib}
 \mathcal A\otimes\Omega_1\longrightarrow
      (A^0\otimes\Omega_1)\times_{A^0}\mathcal A.
\end{equation}
It is surjective. To see this degreewise, split $e$ linearly by
Lemma~\ref{gt:eval}, lift the first component, and correct its
endpoint by a constant element of $\ker e$. The kernel of the map
is exactly $\ker e\otimes\ker(\Omega_1\to\Q)$, since tensoring
vector spaces over $\Q$ preserves intersections of these two
kernels. It is acyclic by the K\"unneth theorem, as evaluation
at a vertex on $\Omega_1$ is a quasi\hyp{}isomorphism. Thus
\eqref{gt:poly-fib} is a trivial fibration in the ambient category.

\begin{figure}[tbp]
\centering
\begin{tikzcd}[column sep=8mm,row sep=10mm]
 M\arrow[d,hook,"j_n^T"']\arrow[r,"\text{constant }\mu_Y"] &
 \mathcal A\otimes\Omega_1\arrow[d,two heads,"\simeq"]\\
 \mathcal G_n^T\arrow[r,"{(h,\mu_Y\rho)}"']\arrow[ur,dashed,"\widetilde h"]&
 (A^0\otimes\Omega_1)\times_{A^0}\mathcal A
\end{tikzcd}
\caption{Relative polynomial homotopy extension. The lift starts at the given global section and realizes the local homotopies.}
\label{gt:fig-poly-lift}
\end{figure}
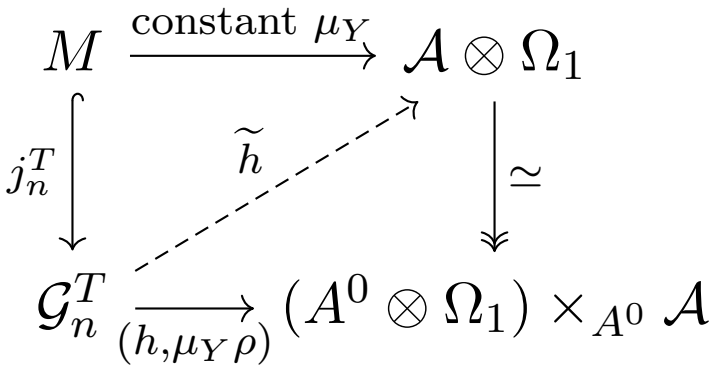

Lift the pair $(h,\mu_Y\rho)$ through this trivial fibration with
the constant homotopy $\mu_Y$ on $M$, as in
Figure~\ref{gt:fig-poly-lift}. Set $\theta=\operatorname{ev}_1
\widetilde h$. Then $e\theta=(\theta_i)_i$, and $\widetilde h$ is
the required homotopy from $\mu_Y\rho$ to $\theta$. Unpacking the
end gives a compatible family of cdga maps to
$\Omega_q\otimes\APL(\Sing U_{i_0\ldots i_q})$ for every ordered
tuple of indices. Their structure is precisely the compatibility
with faces and degeneracies in the full \v{C}ech diagram.
Because $\mu_Y$ is a quasi\hyp{}isomorphism, these maps represent
the same global class under $M$ as the marked coordinated
retraction. We compute the strict image ideal on that global
retraction before passing to the local form algebras.
\end{proof}

We prescribed the degree-zero maps and chose the higher homotopies.
Extending fixed higher comparisons or testing a given partition of
unity requires further work. Conditions (O1)--(O4) first supply the
strict witness. Without that witness or the compatibility of
Proposition~\ref{gt:fixed}, a section alone detects ordinary category.

Chapter~\ref{ch:equivalence} compares the five presentations in both
parameter languages. We then return to the four affine charts of
$\mathbb{CP}^3$ to see how all five descriptions give the same minimum.
\chapterfinish
\chapter{A Dictionary of Presentations}\label{ch:14}\label{ch:equivalence}

A calculation can start with a cellular model, an open cover or a
map from the minimal algebra. For a first reading of
Chapters~\ref{ch:09} and~\ref{ch:11}--\ref{ch:13}, follow the
arrows in Figure~\ref{gt:fig-visions}. On returning to the proofs,
use Table~\ref{tab:three-descriptions} to see what to construct
and Table~\ref{tab:five-quantifiers} to distinguish the fixed
data from the choices. We end by returning to simplicial subsets.

\chaptergoal{Determine what is fixed and what is allowed to vary when a length bound is tested.}{Theorem~\ref{geo:three-visions} compares the five rational presentations with the strict quotient criterion at a common level. Rational comparison gives the full-stage criterion for the rationalized space. The coding theorem then gives an equivalent test on one ordinary simplicial subset.}

\begin{theorem}[The five descriptions of homology nilpotency]
\label{geo:three-visions}\index{homology nilpotency@homology nilpotency!five descriptions}
Let $X$ be a simply connected rational space of finite type, and let
$n\ge0$. The following six conditions are equivalent.
Line \textup{(i)} fixes the bound. Lines \textup{(ii)}--\textup{(vi)}
give five ways of witnessing it.\label{edit:N56}
\begin{enumerate}[label=\textup{(\roman*)}]
\item $\Hnil(X)\le n$.
\item There is a primitive-faithful coalgebra model of $X$
(Definition~\ref{q:def:primitive-faithful}) of reduced coproduct
length at most $n$.
\item $X$ admits a coordinated cofibration presentation of level $n$.
\item Some representative $Y$ with $Y_{\Q}\simeq X$ admits a
coordinated open cover with exactly $n+1$ indexed principal members,
each contractible in itself; repetitions are allowed.
\item $M_X$ admits a complete strictly coordinated level-$n$ retractive
tower that is asymptotically Tate (Definition~\ref{gt:def-tate}).
\item The rational Ganea map $p_n$ admits a coordinated Tate section
for the fixed marking of Definition~\ref{gt:def-section}.
\end{enumerate}
For $n\ge2$, the coordination in \textup{(iii)} and \textup{(iv)}
may be given by marked simplicial data or by the independent
$\APL(\Delta^q)$ data of Definitions~\ref{apl:definition}
and~\ref{apl:open-definition} (with cellular comparison parameters
or their coherent replacements). At level zero the presentation is a
point and the cover has one contractible member. At level one the
presentation is a rational wedge of spheres, and the cover has two
contractible members with path-connected intersection and a chosen
spherical frame; the empty wedge is allowed.

The existence of the tower and of the coordinated section is
independent of the modeling choices. For a particular section the
fixed marking remains part of the test.

If $H^*(X;\Q)$ is finite-dimensional, the rational cells and their
marked operation data can be chosen finite in number.

\end{theorem}
\begin{proof}
The algebraic branch uses Theorem~\ref{q:thm:coalgebra} for
(i)--(ii), and Theorems~\ref{gt:recognition} and~\ref{gt:tower-bridge}
for (i), (v), (vi). These proofs are independent of the geometric
normalization. In the geometric branch, for $n\ge2$,
Theorem~\ref{geo:main} identifies (i) and (iii), and
Theorem~\ref{open:main} identifies (iii) and (iv).
Corollary~\ref{apl:equivalence}, proved in Appendix~\ref{app:parameters},
gives the same existence criterion in both parameter languages.
For transfer on a fixed marked cover, use Theorem~\ref{apl:fixed-cover}
with its compatibility hypotheses.
Proposition~\ref{geo:low-levels} proves the cases $n=0,1$ for
(i)--(iv). The algebraic branch also applies at level zero.
The finite-witness assertion follows from the coalgebra and
cofibration theorems; their constructions preserve the finite set
of named rational cells and operation expressions. Lemma~\ref{geo:padding}
explains why a smaller level can be padded to $n$.
\end{proof}

The representative and coordination may vary at fixed level.
The simplicial criterion on the rationalization will be added in
Section~\ref{gp:sixth}. Local descent has a different role. It
allows us to prescribe the restrictions of a coordinated section.

\label{rev:T20}On the coalgebra side, terminal primitive capture may
enlarge the named primary space. Faithfulness must be checked on the
entire final primitive kernel, as in Proposition~\ref{lie:terminal-capture}.

Table~\ref{tab:three-descriptions} separates the numerical bound
from the structure needed to return to the strict quotient criterion.

\begin{table}[H]
\caption{The common bound and the information retained in each description.}
\label{tab:three-descriptions}
\centering\small
\begin{tabularx}{\textwidth}{@{}L{.21\textwidth}>{\raggedright\arraybackslash}X>{\raggedright\arraybackslash}X@{}}
\toprule
Description&Numerical datum&Structure imposing the strict return\\
\midrule
Coalgebra&Reduced length $\ell(C)\le n$&Closed primitives; injectivity of $s^{-1}\Prim(C)\to H_*(\Lc C)$.\\[4pt]
Cofibrations&Named layers of weights $1,\ldots,n$&Calibrated operation expressions, the joint quadratic kernel, closed short terminal bodies, and final primary independence.\\[4pt]
Open cover&Exactly $n+1$ principal contractible members&Spherical frames, the inductive span comparisons, and conditions (O1)--(O4).\\[4pt]
Tate tower&Fixed truncation level $n$&Compatible retractions, image ideals in $M_X$, and finite death of their cohomology classes.\\[4pt]
Ganea section&The $n$th Ganea map&Fixed truncation comparison and a cohomology-preserving ordinary pushout along the retraction.\\
\bottomrule
\end{tabularx}
\end{table}

\section{The levels zero and one}

\begin{proposition}[The two initial levels]\label{geo:low-levels}
For a simply connected rational space $X$ of finite type:
\begin{enumerate}
\item $\Hnil(X)=0$ if and only if $X$ is contractible. This is
also equivalent to the existence of a representative with one
intrinsically contractible open set covering it.
\item $\Hnil(X)\le1$ if and only if $X$ is a rational wedge of
spheres of dimensions at least two, with the empty wedge allowed.
This is also equivalent to the existence of a representative
covered by two intrinsically contractible open sets with
path-connected intersection. A spherical frame identifies its
primary wedge.
\end{enumerate}
The level-zero and level-one polynomial data consist, respectively,
of the unit algebra and of the primary zero-differential free Lie
model with its polynomial frame. These are all the data in these cases.
\end{proposition}
\begin{proof}
If $\Hnil(X)=0$, the acyclic ideal contains $M_X^+$, so the
augmentation $M_X\to\Q$ is a quasi\hyp{}isomorphism. Hence $X$ is
rationally contractible, and $X$ itself is contractible because it
is rational. Conversely, the model $\Q$ gives a length-zero
witness. A contractible representative has the single open member
consisting of the whole space; the converse follows by rationalizing.

If $\Hnil(X)\le1$, Theorem~\ref{q:thm:coalgebra} supplies a
primitive-faithful coalgebra of length at most one. Every element
of its coaugmentation coideal is primitive. Closedness makes the
differential zero, and the reduced coproduct vanishes. The Lie
model is therefore $(\LL(P),0)$, whose realization
is the rational wedge on the spheres named by $P$. Conversely,
$\Q\oplus sP$, with zero differential and zero reduced coproduct,
is a length-one primitive-faithful coalgebra model of that wedge.

Realize a wedge of spheres of dimensions at least two as the
suspension of a path-connected wedge of spheres. The two enlarged
cone neighborhoods cover it by contractible open sets with
path-connected intersection. Conversely, a two-open cover with
these properties has a simply connected union. The suspension
comparison and Lemma~\ref{open:frame} identify its rationalization
with a wedge of spheres and supply the frame. The same argument
includes the point, using two coincident contractible members.
The named primary spheres determine the entire polynomial frame.
\end{proof}

\begin{lemma}[Padding the level]\label{geo:padding}
A coordinated cofibration presentation of level at most $n$ can be regarded,
after inserting empty layers, as one of level $n$. Its open-cover
realization then has exactly $n+1$ indexed principal members.
\end{lemma}
\begin{proof}
For a presentation of level $r\ge2$, insert an empty layer
immediately before the terminal one. The old prefix and its
weights are unchanged, and the old terminal layer now has weight
$r+1$. Its short space embeds in the enlarged short space and its
primary correction remains terminal. Thus the linear--quadratic
prefix retains its form even for a long terminal expression.
Repeat this procedure. A level-one wedge first receives an empty
terminal layer; a point uses an empty primary wedge as well.
A contractible attaching domain represents each empty layer.
The cone-collar construction adds the required contractible open
member at each step. All families, including polynomial families,
are extended by the unit data for the empty layer.
\end{proof}

\setlength{\parskip}{0pt plus 4pt}
\section{The geometric criteria at levels two and three}

\begin{corollary}[Level two]\label{geo:level-two}
For a simply connected rational finite-type space, the conditions
$\Hnil(X)\le2$, $\Cl_0(X)\le2$, and $\catz(X)\le2$ are equivalent.
\label{r3:frames}Equivalently, some $Y$ with $Y_{\Q}\simeq X$
has an ordered cover by three contractible principal opens as in
\eqref{open:overlaps} with both spherical frames of finite type.
This cover admits a coordination precisely when its primary
frame survives independently in final homotopy.
\end{corollary}
\begin{proof}
The first assertions follow from Corollary~\ref{q:cor:two-cones}.
Theorem~\ref{open:main} gives a cover with frames of finite type
by (O1) whenever $\Hnil(X)\le2$. Conversely, for a cover as in
the statement, Lemma~\ref{open:frame} identifies $(W_1)_{\Q}$
and $(A_2)_{\Q}$ with rational wedges. The homotopy pushout
attaches the cone on the second wedge to the first, giving a
two-cone. \label{rev:leveltwoend}For this particular cover the
prefix is just the primary wedge and $S_2=0$. In (O3) take the
constant short sphere and $r_t=g_t$, since $W_{n-1}=W_1$.
The homotopy $g_t\simeq 0+g_t$ supplies the comparison.
Thus (O4) is the remaining test for the chosen frames.
\end{proof}

\begin{lemma}[Reading the relative Whitehead product]
\label{geo:relative-whitehead}
Let $B_P\subset Z$ be the primary wedge and second stage of a
cellular prefix, modeled by $L_P=\LL(P)\subset L$.
For $p\in P$ and a second-layer generator $u$, let
$\iota_p$ be the named primary sphere and $\chi_u$ the
characteristic relative class. Under
Proposition~\ref{geo:relative-comparison},
\[
 [\iota_p,\chi_u]_{\mathrm{rel}}
       \longleftrightarrow [\overline{[p,u]}]
                 \quad\text{in }H_{|p|+|u|}(L/L_P).
\]
Here $L/L_P$ is the quotient of chain complexes. The boundary reads
\[
                        \partial[p,u]=(-1)^{|p|}[p,\partial u].
\]
\end{lemma}
\begin{proof}
Represent $\iota_p$ by a based loop sphere and $\chi_u$ by its
calibrated relative loop disk. On their ordered product take the
loop commutator. When the disk parameter lies on its boundary,
both inputs lie in the primary loop group, so the commutator
lands there. The wedge part of the product maps to the identity.
Collapsing that wedge gives a map of pairs; its adjoint is the
relative Whitehead product with this ordered-commutator sign\index{relative Whitehead product}
convention.

The operation comparison sends the commutator to the shuffle
bracket. Normalize on the product triangulation and integrate as
in Lemma~\ref{geo:reading}. The two exact top readings are $p$
and $u$, so the top reading of their bracket is $[p,u]$; the
orientation of the characteristic is the one fixed by that lemma.
Its boundary belongs to $L_P$, because $\partial p=0$ and $\partial u\in L_P$.
Thus it is a cycle in the quotient complex, and the relative
comparison sends the map of pairs to its displayed class.
The derivation rule gives the boundary formula. Changing the
relative characteristic by a homotopy changes the reading by a
boundary modulo $L_P$, so the result is independent of that choice.
\end{proof}

The subscript $\mathrm{rel}$ records the ordered commutator with
the characteristic orientations of Lemma~\ref{geo:reading}.
We spell out the change to the Whitehead convention of
Section~\ref{found:whitehead-convention}. For absolute classes the
rule comes from the formulas following (24.2) in
\cite[\S24(b), p.~325]{FHT2001}. For pairs we fix the convention
as follows. Write $D$ for inverse connecting from loops to the
space, using the same orientation for a relative disk and its
boundary. For an absolute loop class $\alpha$ of degree $i$ and a
relative loop class $\beta$ of degree $j$, put
\[
 [D\alpha,D\beta]_{W,\mathrm{rel}}
    =(-1)^{i+1}D[\alpha,\beta]_{\mathrm{comm}} .
\]
Here the absolute input lies in the primary subgroup. The ordered
commutator therefore still takes the boundary of the disk into
that subgroup, and the same holds during homotopies of pairs.
This defines a relative operation with the stated absolute sign.

Use $\tau$ for the comparison obtained by applying $(-1)^{k+1}D$
to the loop reading in degree $k$. Set
$\iota_p^{\mathrm{FHT}}=\tau(s[p])$ and
$\chi_u^{\mathrm{FHT}}=\tau(s[\bar u])$. The lemma gives
\[
 \tau\bigl(s[\overline{[p,u]}]\bigr)
   =(-1)^{|p|}
       [\iota_p^{\mathrm{FHT}},\chi_u^{\mathrm{FHT}}]_{W,\mathrm{rel}} .
\]
To check the sign, set $i=|p|$ and $j=|u|$. The coefficient of the inverse
connecting of the commutator on the right is
$(-1)^{i+(i+1)+(j+1)+(i+1)}=(-1)^{i+j+1}$, as on the left.
The calibrated classes $\iota_p$ and $\chi_u$ retain their original
orientations. \label{rev:relativeSigns}These changes of sign preserve the rational span in
the following criterion.

\begin{corollary}[Level three]\label{geo:level-three}
The inequality $\Hnil(X)\le3$ is equivalent to the existence of
the data of Definition~\ref{geo:def:admissible-presentation} at level
three, with primary wedge $B_P$ and second-layer characteristics
named by $E_2$, and with condition~(ii) replaced by the requirement
that the terminal relative attaching classes are rational linear
combinations of
\[
             [\chi_u],\qquad [\iota_p,\chi_u]_{\mathrm{rel}}
                         \quad(p\in P,\ u\in E_2).
\]
The second-layer Lie chains are linear--quadratic. Their quadratic
map is injective modulo $P$, and the named primary classes remain
independent in final rational homotopy. The source operation expressions and
relative representatives are those of
Definition~\ref{geo:def:admissible-presentation}.
\end{corollary}
\begin{proof}
The short space is $S_3=E_2+[P,E_2]$. The characteristic and
Lemma~\ref{geo:relative-whitehead} identify these two summands
with the displayed relative classes. The joint-kernel condition
is $\ker(\pquad|_{P\oplus E_2})=P$. Apply
Theorem~\ref{geo:recognition} and Theorem~\ref{geo:main}.
For an actual terminal attaching cycle the permitted combination
has a closed short representative by
Proposition~\ref{geo:terminal-closed}.
\end{proof}

\begin{example}[The terminal class of $\mathbb{CP}^{3}$]
\label{apl:cp3-example}
In the model of the projective plane we have \mbox{$\partial b=\tfrac12[a,a]$} and $\partial a=0$.
The graded Jacobi identity gives \mbox{$[a,[a,a]]=0$} for the odd element
$a$, so $\partial[a,b]=0$. The six-cell has a terminal attaching class
proportional to this closed short cycle, with the coefficient
fixed by the complex orientation in Example~\ref{geo:CP3}.
Thus the level-three polynomial coordination data can use its calibrated
spherical family and constant primary collar. The affine-chart
comparisons in Section~\ref{open:CP3} give the same data in the
open description. The nonzero cube of the degree-two cohomology
class gives the matching lower bound three.
\end{example}

The weight pattern continues uniformly. At level six the short
subspace is
\[
\begin{split}
 S_6={}&E_2+E_3+E_4+E_5
       +[P,E_2]+[P,E_3]+[P,E_4]+[P,E_5]\\
       &+\LL^2E_2+[E_2,E_3]+[E_2,E_4]+\LL^2E_3.
\end{split}
\]
These twelve summands list all permitted linear nonprimary terms
and binary brackets of total weight at most six with a nonprimary
factor. We take the sum of these subspaces subject to graded
antisymmetry and the Lie identities. Their source faces and
intersections are prescribed by the cellular construction.
The extension result for general relative bodies remains useful
when those faces have nonconstant primary boundary; terminal
cycles use its closed special case.

\section{Least level and finiteness}
\label{min:section}

\begin{corollary}[Minimum coordinated open cover]\label{open:count}

Allow the representative $Y$ and the coordinated data to vary.
The minimum number of indexed principal members\index{principal open set@principal open set!minimum number} in a coordinated
open cover is $\Hnil(X)+1$, with the convention $\infty+1=\infty$.
\end{corollary}
\begin{proof}
Theorem~\ref{geo:three-visions}, including the explicit initial
levels, equates the existence of a coordinated open cover with $n+1$
members and the inequality $\Hnil(X)\le n$. Take the minimum.
\end{proof}

Repeated members are permitted in an ordered principal family.
For $n\geq2$, the definition also has exactly $2(n-1)$ indexed
auxiliary open sets, possibly coinciding. Each overlap $A_i$,
$2\leq i\leq n$, contributes two of them. The minimum counts
principal members alone.

\begin{remark}[Four ordinary members and five coordinated members]
\label{open:four-versus-five}
For the separator $X$ of Theorem~\ref{q:thm:gap-exact},
\[
             \catz(X)=\nilh(X)=3,\qquad \Hnil(X)=4.
\]
Among representatives $Y$ of the homotopy type of a simply connected
CW complex with $Y_{\Q}\simeq X$, the minimum size of an intrinsically
contractible open cover is four, whereas the minimum size of
a coordinated open cover is five.

The two representative classes must be compared explicitly.
Rational strong category minimizes geometric category over the
smaller class $Y\simeq X_{\Q}$, as in
Definition~\ref{found:def:category}. Cornea's comparisons give
$\operatorname{Cat}_0(X)=\Cl_0(X)=\nilh(X)=3$
\cite[Theorem~1.5, p.~98]{Cornea1994Topology}
\cite[Corollary~2, p.~837]{Cornea1994One}.
A representative in this smaller class therefore supplies four
intrinsically contractible members and is also allowed in the
class $Y_{\Q}\simeq X$. Conversely, every simply connected
representative in the latter class satisfies
\[
 \operatorname{gcat}(Y)\geq\operatorname{cat}(Y)
       \geq\operatorname{cat}(Y_{\Q})=\catz(X)=3.
\]
The first inequality follows because an open set contractible
in itself is categorical in $Y$; the second is the rationalization
inequality for category
\cite{Hess1991} and \cite[Proposition~28.1(i) and Lemma~28.2(ii)]{FHT2001}.
Thus four is the ordinary minimum
even in the larger representative class. Corollary~\ref{open:count}
gives five for the coordinated minimum. The comparison of
representative classes here is specific to this separator.
\end{remark}

\label{edit:N91}
A finite level bounds the number of layers. Finite-dimensional
cohomology additionally permits finitely many named rational cells
and finite operation expressions. These assertions concern rational
presentations, as the infinite-wedge example in
Section~\ref{q:ex:infinite-wedge} illustrates. Searching through all presentations and finding a finite ordinary CW representative are separate problems.

\begin{remark}[Retaining the presentation]
\label{geo:retain-realization}
The minimal model determines\index{minimal model@minimal model!presentation data} the rational homotopy type and hence
$\Hnil$. It can nevertheless hide the weights of a convenient
short presentation. In Example~\ref{q:ex:minimization}, a
length-two primitive-faithful model minimizes to a free Lie model
with a cubic differential, and a named primary direction becomes
a bracket. Keeping this presentation makes the short witness visible.
A~coordinated spatial diagram likewise records the witness while
homotopy descent reconstructs the underlying type.
\end{remark}

\GPReserve{19\baselineskip}
\label{edit:N57}\label{rev:T21}Suppose we are given a particular section of $p_n$. Which choices
remain available when we ask whether its class is coordinated?
\begin{table}[H]
\centering\small
\caption{Quantifiers in the five recognition problems.}\label{tab:five-quantifiers}
\begin{tabularx}{\linewidth}{@{}l>{\raggedright\arraybackslash}X>{\raggedright\arraybackslash}X@{}}
\toprule
Description & Fixed data & Variable data and test\\
\midrule
Coalgebra & Rational type, $n$ & Model $C$; joint primitive defect\\
Cofibrations & Type, $n$ & Cells, Lie chains, comparisons; final independence\\
Open cover & Type, $n$ & Representative, opens, marking; final independence\\
Tate tower & Minimal $M$, $n$ & Branch and retractions; $H(J_\infty)=0$\\
Ganea & Marked map, $M$, $n$ & Section; $M\to Q_\rho$ a quasi-isomorphism\\
\bottomrule
\end{tabularx}
\end{table}

The last row of Table~\ref{tab:five-quantifiers} fixes the marking.
For the given class one must find a representative retraction
passing the pushout test within that class, as in
Theorem~\ref{gt:recognition}.

\section{The separating example}

\label{edit:N58}
For the separator $X$ of Remark~\ref{open:four-versus-five},
ordinary sections already exist at level three.
Table~\ref{gt:tab-separator} extends the cover comparison to
all five presentations.

\begin{table}[htbp]
\centering\small
\caption{The separating example at its two relevant levels.}
\label{gt:tab-separator}
\begin{tabularx}{\textwidth}{@{}Xcc@{}}
\toprule
Existence of data at level $n$&$n=3$&$n=4$\\
\midrule
Ordinary Ganea section&Yes&Yes\\
Cover by $n+1$ contractible members&Yes&Yes\\
Primitive-faithful short coalgebra&No&Yes\\
Coordinated cofibration presentation&No&Yes\\
Coordinated open cover&No&Yes\\
Complete asymptotically Tate tower&No&Yes\\
Coordinated Tate section&No&Yes\\
\bottomrule
\end{tabularx}
\end{table}

For the affirmative statements at level four, any strict quotient
witness supplied by the proof of Theorem~\ref{q:thm:gap-exact}
gives the same kernel at every Tate stage and in the Ganea
pushout. At level three every contractible enlargement still
fails the strict image-ideal test.

\section{The five descriptions together}\label{gt:synthesis}

\begin{figure}[!htbp]
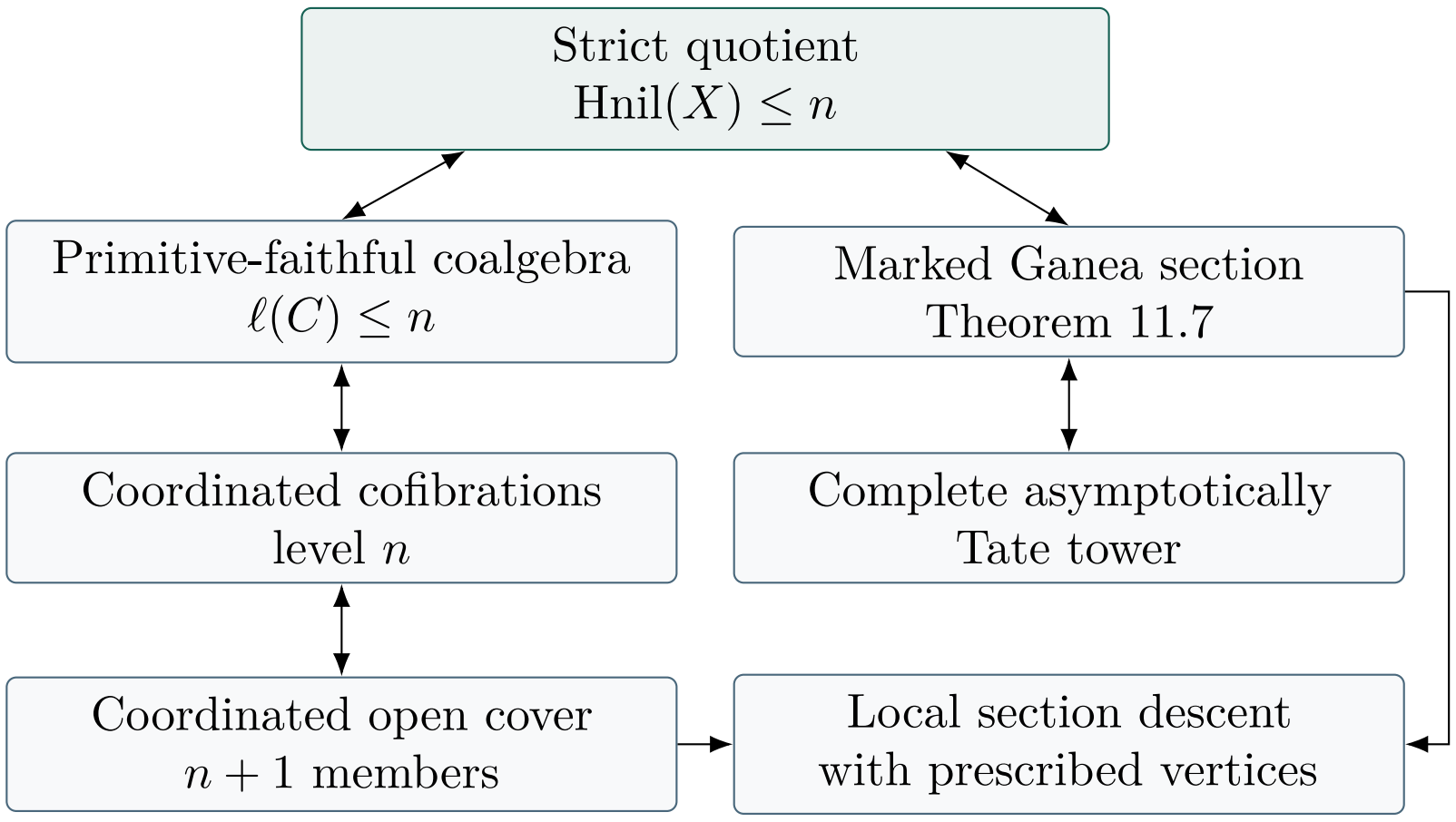

\centering
\gpDependencies
\caption{The five descriptions of homology nilpotency. Double arrows
compare existence at the same level. Single arrows lead to compatible
local sections with prescribed vertices.}
\label{gt:fig-visions}\label{edit:N89}
\end{figure}

Theorem~\ref{geo:three-visions} now gives five equivalent
ways of specifying data at level $n$, with the polynomial comparison
proved in Corollary~\ref{apl:equivalence}. Figure~\ref{gt:fig-visions}
organizes the passages in two columns. The left column passes
from the strict quotient through primitive recognition to coordinated
cofibrations and open covers. The right column contains the marked
Ganea section and the complete asymptotically Tate tower. Both
branches start at the strict quotient. \label{rev:localSections}The arrows to local section
descent refer to Propositions~\ref{gt:local-simp} and~\ref{gt:local-poly}.
Theorem~\ref{apl:fixed-cover} separately compares the two parameter
languages of a fixed marked open cover.
The equivalences concern existence at the fixed level $n$.

The fixed marking distinguishes $\Hnil$ from $\catz$: an ordinary
Ganea section detects the latter, whereas a coordinated section must
return to a strict quotient. The local prescription theorem first
chooses a coordinated global class and then extends its given vertices.
A direct construction of that class from geometric attachments, or
the extension of arbitrary prescribed higher coherences, remains a
separate problem. The examples in Chapter~\ref{ch:examples} test both
the existence and the obstruction to existence of coordinated data.

\section{Projective three-space and its coordinated presentations}
\label{q:sec:projective-three-space}
\index{complex projective space@complex projective space!coordinated presentations}

For $\mathbb{CP}^3$ we now give a complete geometric calculation.
We first describe the characteristic maps of the cell
presentation, including the terminal collar. We then exhibit the
open charts and verify how their overlaps recover those attachments.
The lower bound comes from the cube of the degree-two class, so the
calculation separates the verification of a presentation from the
proof of its optimality.

\begin{example}[The three stages of $\mathbb{CP}^{3}_{\Q}$]
\label{geo:CP3}\index{boundary collar@boundary collar!projective example}\index{Hopf attaching map}
The coalgebra dual to $\Q[x]/(x^4)$, $|x|=2$, gives, after fixing
the signs of its generators, the Quillen model
\[
 L=(\LL(a_1,b_3,c_5),\partial),\qquad
 \partial a=0,\quad \partial b=\tfrac12[a,a],\quad \partial c=[a,b].
\]
Take $P=\Q a$, $E_2=\Q b$, and $E_3=\Q c$.
The primary space is $B_P=S^2_{\Q}$; the second step attaches the
rational four-cell by the Hopf class $\tfrac12[a,a]$ and gives
$Z\simeq\mathbb{CP}^{2}_{\Q}$. Its characteristic is
$[\chi_b]\in\pi_4(Z,B_P)\otimes\Q$.
The prefix has joint quadratic kernel $\Q a$.

The terminal attaching cycle is $[a,b]$, of Lie degree four and
weight three. The model of $\mathbb{CP}^2$ and the representative
$[a,b]$ of its Hopf map $S^5\to\mathbb{CP}^2$ agree with
Lemaire--Sigrist's calculation
\cite[Proposition~(4.2), p.~118]{LemaireSigrist1981}.
Its prescribed short body is the product of the
primary loop sphere and the $b$-characteristic. With parameter dimensions
$\delta(a)=0$, $\delta(b)=2$, it has sphere index two and two parameters:
its domain is $\mathbb D_2\wedge K_2$, and its boundary domain is
$(\partial\Delta^2/\Lambda^0[2])\wedge K_2$.
The coefficient degree is four on the disk and at most three on its boundary.
Moreover,
\[
 \partial[a,b]=-\tfrac12[a,[a,a]]=0
\]
by the graded Jacobi identity. Lemma~\ref{geo:closed-body} lets us
choose the body with its entire boundary equal to the identity.
Its boundary collar may therefore be constant, satisfying the
required coefficient degree bound of three.
The resulting relative class is
$[\iota_a,\chi_b]_{\mathrm{rel}}\in\pi_5(Z,B_P)\otimes\Q$.
Thus the six-cell is attached with the required body, collar, and
relative class, and the final space is $\mathbb{CP}^{3}_{\Q}$.
The class of $a$ survives, as it generates $\pi_2$ of the final space.

This is a coordinated cofibration presentation of level three. It is optimal:
$x^3\ne0$ gives cup length three, while the formal model
$\Q[x]/(x^4)$ is the strict quotient of
$(\Lambda(x_2,y_7),dy=x^4)$ by the acyclic ideal $(y,x^4)$.
Consequently $\Hnil(\mathbb{CP}^{3}_{\Q})=3$.
The geometry here displays the relative product and its controlled
collar; the numerical lower bound is the usual cup-length bound.
\end{example}

\subsection{Affine charts and the full coordination}
\label{open:CP3}\index{affine open cover}

\begin{figure}[H]
\centering
\begin{tikzpicture}[scale=.95]
 \draw[fill=black!2] (-.7,.45) ellipse (1.65 and 1.1);
 \draw (-.7,-.45) ellipse (1.65 and 1.1);
 \draw (.7,.45) ellipse (1.65 and 1.1);
 \draw (.7,-.45) ellipse (1.65 and 1.1);
 \node at (-1.35,1.1) {$U_0$};
 \node at (-1.35,-1.1) {$U_1$};
 \node at (1.35,1.1) {$U_2$};
 \node at (1.35,-1.1) {$U_3$};
 \node[fill=white,inner sep=2pt] at (0,0) {$\bigcap_{i=0}^3U_i\ne\varnothing$};
\end{tikzpicture}
\caption{Schematic overlaps of the four affine charts
$U_i\cong\mathbb C^3$. Every subfamily has nonempty intersection,
whose type is given by \eqref{q:eq:cp3-intersections}.}
\label{fig:cp3-charts}
\end{figure}
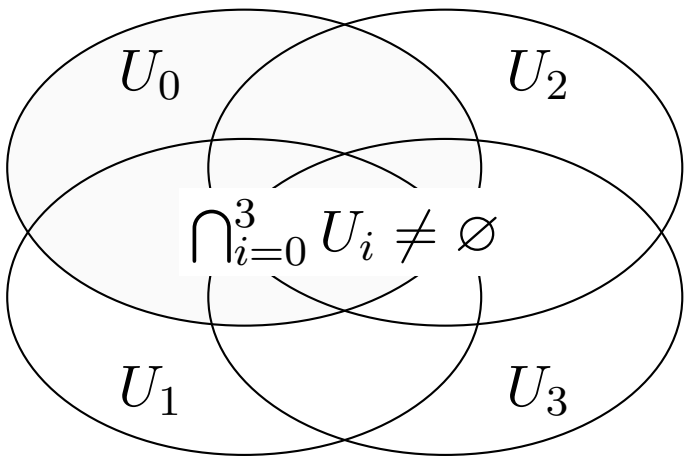

To recover the attachments of Example~\ref{geo:CP3} from an open
cover of $\mathbb{CP}^3$, take the four standard affine charts
\[
 U_i=\{[z_0:z_1:z_2:z_3]:z_i\ne0\},\qquad 0\le i\le3.
\]
Each chart is a copy of $\mathbb C^3$ and hence contractible.
Which part of the cover recovers the Hopf map that attaches the four-cell?
Consider $U_2$. Its intersection with $U_0$ has the homotopy type of
a circle. Where is the three-sphere we need? The key is to require that
\emph{at least one} of the first two coordinates be nonzero. This gives
\[
 (U_0\cap U_2)\cup(U_1\cap U_2)=(U_0\cup U_1)\cap U_2.
\]
Figure~\ref{fig:cp3-charts} shows the four charts. We shall compute both
kinds of overlap and identify the map from this union to the preceding stage.

\GPReserve*{18\baselineskip}
\phantomsection\label{edit:N59}
For a subset $I\subseteq\{0,1,2,3\}$ of cardinality $r\ge1$,
choose one nonzero coordinate as the affine denominator. The
other $r-1$ required coordinates are nonzero, while the remaining
$4-r$ coordinates are arbitrary. Thus
\begin{equation}\label{q:eq:cp3-intersections}
 \bigcap_{i\in I}U_i\cong
 (\mathbb C^\times)^{r-1}\times\mathbb C^{4-r}.
\end{equation}
These intersections have the homotopy type of $(S^1)^{r-1}$.

\noindent
Now form the \emph{successive} overlaps. Write $W_i=U_0\cup\cdots\cup U_i$.
For a point $[v:w]\in W_i$, the vector $v=(z_0,\ldots,z_i)$
is nonzero. The formula
\[
 [v:w]\longmapsto [v:(1-t)w],\qquad 0\le t\le1,
\]
therefore defines a deformation retraction of $W_i$ onto the copy
of $\mathbb{CP}^i$ given by $w=0$. To pass from $W_{i-1}$ to $W_i$
we add the chart $U_i$. The part already present in $W_{i-1}$ is
easy to describe. In the coordinates $z_i=1$, at least one of
$z_0,\ldots,z_{i-1}$ must be nonzero. For $1\le i\le3$ this gives
\[
 A_i=W_{i-1}\cap U_i
       \cong(\mathbb C^i\setminus\{0\})\times\mathbb C^{3-i}
       \simeq S^{2i-1}.
\]
For example, $U_0\cap U_2\simeq S^1$ requires $z_0\ne0$,
whereas $A_2=(U_0\cup U_1)\cap U_2\simeq S^3$ requires only
$(z_0,z_1)\ne(0,0)$. Projection to the first $i$ coordinates
followed by radial normalization gives the indicated equivalence.
Under these identifications the inclusions $A_i\hookrightarrow W_{i-1}$
give the three maps
\[
 S^1\longrightarrow\mathbb{CP}^0,\qquad
 S^3\longrightarrow\mathbb{CP}^1,\qquad
 S^5\longrightarrow\mathbb{CP}^2.
\]
The first map lands in a point. Thus $A_1\simeq S^1$ supplies the primary two-sphere.  For $i=2,3$,
pull back the complements of the north and south poles in
$S^{2i-1}$ along radial projection. The two auxiliary open
sets\index{auxiliary open set} cover $A_i$ and have connected
intersection. Each is contractible, since the radial coordinate and the
extra affine factor are contractible. In all we use four principal
and four auxiliary open sets.

The second overlap gives the required three-sphere. To read off the
attaching map, we still need to identify its inclusion into $W_1$ after
retracting $W_1$ onto $\mathbb{CP}^1$.

\GPReserve*{18\baselineskip}
\paragraph{The four-cell.}
We verify (O2) for $i=2$. In the chart $z_2=1$, write a point of $A_2$ as
$[w_0:w_1:1:w_3]$, with $w=(w_0,w_1)\ne0$. Define the comparison maps
\[
 q_2(w,w_3)=\frac{w}{\lVert w\rVert}\in S^3,
 \qquad \sigma_2(u)=[u_0:u_1:1:0].
\]
These are homotopy inverse maps. For example, a homotopy from the
identity of $A_2$ to $\sigma_2q_2$, in its affine coordinates, is
\[
 (w,w_3)\longmapsto
 \bigl(((1-t)+t/\lVert w\rVert)w,(1-t)w_3\bigr).
\]
The retraction $r_1:W_1\to\mathbb{CP}^1$ and the Hopf map $h_2$
are
\[
 \begin{aligned}
 r_1[z_0:z_1:z_2:z_3]&=[z_0:z_1],\\
 h_2:S^3\longrightarrow\mathbb{CP}^1,\qquad
 h_2(u)&=[u_0:u_1].
 \end{aligned}
\]
If $j_2:A_2\hookrightarrow W_1$ is the inclusion, then
$r_1j_2=h_2q_2$. Choose the primary comparison
$\varepsilon_1:\mathbb{CP}^1\hookrightarrow W_1$ to be the
inclusion with last two coordinates zero. The homotopy
\[
 H_t(w,w_3)=[w_0:w_1:1-t:(1-t)w_3]
\]
lies in $W_1$ and joins $j_2$ to $\varepsilon_1r_1j_2$.
Its restriction to $\sigma_2(S^3)$, with the parameter reversed,
is the required comparison
$\varepsilon_1h_2\simeq j_2\sigma_2$.
In $U_2$, use the affine contraction
$(w,w_3)\mapsto(1-t)(w,w_3)$ to supply its nullhomotopy.

These formulas also compare the characteristics. With the standard
complex orientation on $D^4\subset\mathbb C^2$, use
\[
 \chi_b(v_0,v_1)=
 [v_0:v_1:\sqrt{1-\lVert v\rVert^2}:0].
\]
Its boundary is $\varepsilon_1h_2$. Splitting the disk at radius
$1/\sqrt2$ identifies the outer annulus with the displayed
comparison homotopy and the inner disk with the affine contraction,
after radial reparameterization. Thus the attaching map, characteristic,
and their common face have been compared, as required in (O2).

To fix the signs, take $x\in H^2(\mathbb{CP}^3;\Q)$ with
$\langle x,[\mathbb{CP}^1]\rangle=1$ and use the complex
orientations on the cells. Choose the sphere identifications so
that the characteristic orientation of Lemma~\ref{geo:reading}
agrees with these complex orientations. The classes dual to
$x,x^2,x^3$ have
reduced coproducts $0,c_1\otimes c_1$, and
$c_1\otimes c_2+c_2\otimes c_1$. The Quillen convention
\eqref{q:eq:quillen-quadratic} therefore fixes the Lie chains of the operation expressions
\[
 \partial a=0,\qquad \partial b=\tfrac12[a,a],\qquad \partial c=[a,b],
 \qquad |a|=1,\ |b|=3,\ |c|=5.
\]
In particular, the oriented Hopf map $h_2$ has Hopf invariant one
and represents $\tfrac12[a,a]$. For the translation to FHT's
Whitehead convention, see the comparison following
Lemma~\ref{geo:relative-whitehead}. Choose the comparison between the
evaluated second-stage operation expression and $h_2$ in that oriented homotopy
class; the preceding disk comparison fixes its characteristic.

\GPReserve*{20\baselineskip}
\paragraph{The six-cell.}
At the terminal overlap $A_3$ there is no extra affine
factor. The comparison maps are
\[
 q_3(w)=\frac{w}{\lVert w\rVert},\qquad
 \sigma_3(u)=[u_0:u_1:u_2:1],\qquad u\in S^5.
\]
The inclusion of $\sigma_3(S^5)$ in $W_2$ gives the Hopf map
$h_3(u)=[u_0:u_1:u_2:0]$ up to the explicit homotopy
\[
 K_t(u)=[u_0:u_1:u_2:1-t],\qquad 0\le t\le1.
\]
The first three coordinates never vanish simultaneously, so this
homotopy stays in $W_2$. For the basepoint $u=(1,0,0)$ its path
lies in $W_1$, as required for the relative class after basepoint
transport. The complex-oriented characteristic
\[
 \chi_c(v)=[v_0:v_1:v_2:\sqrt{1-\lVert v\rVert^2}]
\]
has boundary $h_3$. To see precisely where the comparison occurs,
write $v=ru$ with $\lVert u\rVert=1$. Normalize the last coordinate on the inner disk and the first
three coordinates as a vector on the outer annulus. This gives
\[
 \chi_c(ru)=
 \begin{cases}
 \bigl[(r/\sqrt{1-r^2})u:1\bigr],&0\le r\le 1/\sqrt2,\\[3pt]
 \bigl[u:\sqrt{1-r^2}/r\bigr],&1/\sqrt2\le r\le1.
 \end{cases}
\]
At the common radius both expressions give $\sigma_3(u)$. Moving
inwards from that sphere contracts the image in the affine chart
$U_3$. Moving outwards traces $K_t(u)$ with
\mbox{$t=1-\sqrt{1-r^2}/r$}. This is the same decomposition into a disk
and an annulus that we used for $\chi_b$.

Normalize the basis $c$ of $E_3$ by this orientation.
Then the preceding coproduct calculation and
Example~\ref{geo:CP3} identify its boundary with $[a,b]$ and its
class in $\pi_5(W_2,W_1)\otimes\Q$ with
$[\iota_a,\chi_b]_{\mathrm{rel}}$. The short body is the product of
the $a$-sphere and the $b$-characteristic. Its boundary collar has
coefficient degree at most three.

\label{avis:CP3}To verify (O3), lift the calibrated short sphere through
$\xi_2$ up to based homotopy. After comparison by $\varepsilon_2$
the relative equality gives equality of absolute rational classes.
Indeed, the kernel is the image of
$\pi_5(W_1)\otimes\Q=\pi_5(S^2)\otimes\Q=0$.
Take $r_c$ constant. A based homotopy realizing this equality,
followed by the pinch unit homotopy, gives $H_c$ and its free faces.
The primary class $a$ survives in
$\pi_2(\mathbb{CP}^3)\otimes\Q$, verifying (O4).

\paragraph{The five presentations at level three.}
The coalgebra $(\Q[x]/(x^4))^\#$ with $|x|=2$ has length
three and a faithful primitive. The cofibration stages are
$S^2_{\Q}$, $\mathbb{CP}^2_{\Q}$ and $\mathbb{CP}^3_{\Q}$.
\label{avis:E13}Corollary~\ref{apl:equivalence} gives existence in polynomial
parameters at the same level. For this marked cover,
Theorem~\ref{apl:fixed-cover} transfers the comparisons once
compatible initial lifts have been specified.

\phantomsection\label{edit:N60}
The ideal $(y,x^4)$ from Section~\ref{gt:cp-disk} supplies the marked section and
the tower at level three. The four affine charts give the open presentation at
that level. The class of $x^3$ shows why none of the five presentations can occur
one level earlier. Thus $\Hnil(\mathbb{CP}^3_{\Q})=3$.

\GPReserve*{25\baselineskip}
\section{The additional geometric description}
\label{gp:sixth}
Can we recover this same minimum inside a single minimal Kan complex
of $\mathbb{CP}^3_{\Q}$ without choosing charts, cellular coordinates
or a marking? We first work on the whole length stage. Only the
last step will require the coding theorem.

Let $X$ be simply connected, of CW type and of finite rational
type. Fix a minimal Kan complex $R$ of $X_0$ and put $W=L_nR$.
At level $n$, each of the five presentations of $X_0$ in
Theorem~\ref{geo:three-visions} is equivalent to the following
geometric condition on $W$.

\begin{quote}
There are strict subcoalgebras $A\subseteq C(W)$ and
$S\subseteq A\otimes\Q$ passing \textup{(I)}, \textup{(Q)}, \textup{(P)}, together with a
homotopy section $\sigma:|R|\to |W|$ of the inclusion satisfying
$\sigma_*=\lambda_{A,W}$ over $\Z$.
\end{quote}

Each presentation gives $\Hnil(X_0)=\hr(X)\le n$. By the rational
comparison theorem (Theorem~\ref{c10:comparison}), this is equivalent
to $\hg(X_0)\le n$. Definition~\ref{c04:def} and
Proposition~\ref{c04:monotone} give the stated condition on $W$,
even if the minimum occurs at a smaller level. Conversely, such a pair and section give $\hg(X_0)\le n$.
Rational comparison recovers the strict quotient bound, and
Theorem~\ref{geo:three-visions} supplies all five presentations.

\label{rev:coding14}The coding theorem (Theorem~\ref{c06:reading}) gives a further
equivalent formulation. One ordinary pointed simplicial subset
$Y\subseteq W$ suffices. The disks read from $Y$ must form strict
subcoalgebras as in \eqref{c04:strict} and pass \textup{(I)}, \textup{(Q)}, \textup{(P)}, and a homotopy section
of $|Y|\to |R|$ must induce their exact integral lift
$\lambda_{A(Y),Y}$. This last reformulation uses the reading
rules of Chapter~\ref{ch:06}. Both the rational comparison in
Theorem~\ref{c10:comparison} and the five presentations in
Theorem~\ref{geo:three-visions} are independent of those rules.

\label{rev:choices14}The subset $Y$ lies in the fixed $R$. The representative
supporting an open cover may vary. A coordinated section is
tested against the comparison fixed in Chapter~\ref{ch:11}.
All the descriptions give the same least attainable level.
Transferring a particular section or a prescribed set of
comparisons between presentations is a separate question.
\chapterfinish
\gpPart{Calculations and Further Questions}{A complete calculation needs both an obstruction and a construction. We follow these two arguments for one space, change the space by a single sphere, and examine which arguments survive further attachments and fibrations.\par\medskip\normalsize\textit{Prerequisites.} We use the comparison theorem, the presentations in Part IV and elementary graded commutative algebra.}
\chapter{The First Strict Gap and the Effect of Adding a Sphere}\label{ch:15}\label{ch:examples}

We saw in Chapter~\ref{ch:05} how an integral projection can obstruct a section. A different phenomenon occurs in rational homotopy. Even a very short algebra with the correct cohomology and rational type may require a longer quotient of the minimal model. We will exclude all quotients at a proposed length, construct one at the next length, and then alter the space by adjoining one sphere.

\chaptergoal{Locate the first possible strict gap between nil-length and homology nilpotency and calculate what happens to that gap under a wedge.}{The separating type has $\nilh=3$ and $\Hnil=4$ (Theorem~\ref{q:thm:gap-exact}). Wedging it with a rational $17$-sphere lowers $\Hnil$ to three (Theorem~\ref{q:thm:wedge-stabilization}).}

\label{edit:N61}Let $X$ denote the separating type of Theorem~\ref{q:thm:gap-exact}.
Compare its row in Table~\ref{tab:example-values} with the next row.
Only the strict minimum changes when we wedge $X$ with a rational
$17$-sphere. The last row anticipates Chapter~\ref{ch:16}.

\begin{table}[htbp]
\caption{Exact values. For a formal type $Y$ put $c=\nil H^+(Y;\Q)$. The family $X_j$ comes from
Theorem~\ref{q:thm:iterated-cells}.}
\label{tab:example-values}
\centering
\small
\begin{tabularx}{\linewidth}{@{}lccX@{}}
\toprule
Rational type & $\nilh$ & $\Hnil$ & Main point\\
\midrule
Any formal type $Y$ & $c$ & $c$ & Cup-length gives the optimal value.\\
Nonempty wedge of spheres & $1$ & $1$ & The primary classes remain independent.\\
$\mathbb{CP}^3_{\Q}$ & $3$ & $3$ & Four affine charts carry three stages.\\
Separating model $X$ & $3$ & $4$ & Strict surjectivity raises the minimum.\\
$X\vee S^{17}_{\Q}$ & $3$ & $3$ & A sphere removes the strict gap.\\
Spaces $X_j$ & $2$ & $2$ & A cup square persists through the attachments.\\
\bottomrule
\end{tabularx}
\end{table}

We use the rational homotopy conventions of
Chapter~\ref{ch:foundations}. ``Finite'' refers to the number of rational
cells or to vector-space dimension; finite type allows infinitely many degrees.

\section{A short presentation hidden by minimization}

\begin{example}[A length-two witness with a cubic minimal differential]
\label{q:ex:minimization}\index{minimal free Lie model@minimal free Lie model!terms after cancellation}
\label{rev:T22}Let $Z$ be the rational type represented by the following
positive free Lie model $L$.
\[
 L=\LL(a_2,b_2,v_4,u_5,c_7),\qquad
 \partial a=\partial b=\partial v=0,\quad
 \partial u=v+[a,b],\quad \partial c=[a,v].
\]
The subscripts are homological degrees and $\partial^2=0$.
The type $Z$ is the iterated Whitehead attachment in
\cite[\S24(f), Example~4, p.~333]{FHT2001}.

\GPReserve{6\baselineskip}
With $W_1=\langle a,b,v\rangle$ and $W_2=W$, the quadratic
kernel is $W_1$, the linear differential lowers this
filtration, and the quadratic differential takes values in
$[W_1,W_1]$. The boundary space in degree two is zero. In degree
four, the boundaries come only from $L_5=\Q u$ and form
$\Q(v+[a,b])$, whose intersection with $\Q v$ is zero.
\label{rev:T22bound}Thus $W_1\cap\partial L=0$, and Theorem~\ref{q:thm:lie} gives
$\Hnil(Z)\le2$.

Set $v'=v+[a,b]$ and $c'=c-[a,u]$. Then
\[
 \partial u=v',\qquad \partial c'=-[a,[a,b]].
\]
The model splits as the free product of
\[
 L_{\min}=\bigl(\LL(a_2,b_2,c'_7),\ \partial c'=-[a,[a,b]]\bigr)
\]
and the contractible free Lie algebra on $u,v'$, with $\partial u=v'$.
Removing this contractible pair is a quasi\hyp{}isomorphism. Explicitly,
the map $\Phi:L\to L_{\min}$ is
\[
 \Phi(a)=a,\quad \Phi(b)=b,\quad
 \Phi(v)=-[a,b],\quad \Phi(u)=0,\quad \Phi(c)=c'.
\]
Thus a primitive direction of the witness survives as a bracket in
the minimal model. The cubic term contains three letters. Assigning positive
integral weights to the minimal generators gives this term weight
at least three. Hence imposing the direct analogue of the
sum-of-weights condition in \eqref{q:eq:lie-quadratic-filtration}
on the minimal generators would miss our length-two witness.

\label{rev:T22eq}In fact $\Hnil(Z)=2$. By Example~\ref{q:ex:formal}, a rational
type with $\Hnil\le1$ is a wedge of spheres. The minimal free Lie
model of a wedge of spheres has zero differential, whereas the displayed minimal
model has a nonzero cubic differential. Uniqueness and rational
invariance of minimal free Lie models
\cite[Proposition~5.6(c), p.~448; Proposition~8.1(e), p.~455;
and the example following Proposition~8.8, p.~456]{Neisendorfer1978} exclude this possibility. Equivalently, this
example is the attachment of an eight-cell to $S^3_\Q\vee S^3_\Q$
along a nonzero iterated Whitehead product,\label{r3:whitehead}\index{Whitehead product@Whitehead product!iterated} so
\label{rev:twocones15}Corollary~\ref{q:cor:two-cones} gives the upper bound two directly.
Theorem~\ref{q:thm:high-cell} also applies.
\end{example}

The minimal model determines the rational type and hence the
value of $\Hnil$. To display the generating space and weight-two
witness used above, retain also the map $\Phi$ from the larger
free model. This is the fixed-target twisting description of
Corollary~\ref{q:cor:minimal-target}.

\section{Separating nil-length from homology nilpotency}
\label{q:app:strict-gap}

Corollary~\ref{q:cor:two-cones} gives equality of the two
minima through nil-length two. Thus the first possible separation
occurs at nil-length three. Here we construct one. We give the low-degree calculation, the
obstruction to a strict three-short quotient, and its primitive
interpretation. The separating algebra and the ideal-completion
construction are due to the author
\cite[arXiv v1, Definition~11.3 and Proposition~11.4, p.~94;
Theorem~B.2, pp.~149--150]{Parent2026}; all arguments needed for
the exact values are included below.

\GPReserve{9\baselineskip}
Let
\[
 F=\Lambda(s_3,x_5,y_3,a_7,t_{12},r_{16}),\qquad
 B=F/(F^+)^4,
\]
and give $B$ the differential induced by
\begin{equation}\label{q:eq:gap-short-model}
 ds=dx=dy=0,\qquad da=xy,\qquad dt=ays,\qquad dr=xt.
\end{equation}
On $F$ the square of the proposed derivation sends $r$ to $-xays$. Truncation makes this zero,
so $B$ is a cdga. Its dimension is $1+6+17+32=56$, by word length.

\label{edit:N62}We need to single out $xt$ as the unique preimage under $d$
of a specific element of degree eighteen in a minimal model.
An acyclic ideal containing that element will have to contain $xt$,
hence also the cocycle $axt$. Its class will give the obstruction.
For the comparison with \eqref{q:eq:gap-short-model}, let
$M_{\le12}$ denote the free algebra on the generators through
degree twelve. This bound applies to the generators only.
\[
 M_{\le12}=(\Lambda(s_3,x_5,y_3,a_7,t_{12}),d),\qquad
 da=xy,\quad dt=ays.
\]
The map $M_{\le12}\to B$ is an isomorphism through degree fifteen.
In degree sixteen, $M_{\le12}^{16}=0$ and $B^{16}=\Q r$, with $dr=xt\ne0$.
In degree seventeen both spaces have basis $xt$. In the free
algebra $M_{\le12}$ we have $d_{M_{\le12}}(xt)=-sxya\ne0$. In $B$ the same
monomial is the boundary $dr$.
The degree-eighteen comparison is
\[
 M_{\le12}^{18}=\Q\{syt,sxya\},\qquad B^{18}=\Q\{syt\},
 \qquad sxya=-d_{M_{\le12}}(xt).
\]
Thus the map induces an isomorphism in cohomology through degree
eighteen. Finally, $M_{\le12}^{19}=\Q\{at\}$, with $d(at)=xyt\ne0$, whereas
\[
 B^{19}=\Q\{at,sr,yr\},\qquad
 d(at)=d(yr)=xyt,\qquad d(sr)=-sxt.
\]
Hence $H^{19}(M_{\le12})=0$ and $H^{19}(B)=\Q[at-yr]$; the induced map
is injective on $H^{19}$. The relative minimal-model construction therefore
extends $M_{\le12}\to B$ to
\[
 \varphi:M=M_{\le12}\otimes\Lambda W\qis B,
 \qquad W^{\le18}=0.
\]
In particular,
\begin{equation}\label{q:eq:gap-rigid-window}
 M^{16}=0,\qquad M^{17}=\Q\{xt\},\qquad
 d(xt)=-xays\ne0.
\end{equation}
The element $axt$ is closed, and
\[
 B^{23}=\Q\{ar\},\qquad
 B^{24}=\Q\{t^2,axt,xyr,sxr\},\qquad B^{25}=0,
 \qquad d(ar)=xyr-axt.
\]
Thus $[axt]\ne0$ in $H^{24}(B)$ and hence in $H^{24}(M)$.

\begin{proposition}[The lower bounds and the unrestricted value]
\label{q:prop:gap-lower-bounds}
For the rational homotopy type $X$ represented by $B$,
\[
 \begin{gathered}
 \nil H^+(X;\Q)=2,\qquad
 \Hnil(X)\ge4,\\
 e_0(X)=\catz(X)=\nilh(X)=3.
 \end{gathered}
\]
\end{proposition}
\begin{proof}
The class $[axt]\ne0$ has a representative of word length three
in $M$. Its image under $M\to M/(M^+)^3$ is zero, so this
projection has a nontrivial cohomology kernel and $e_0(X)\ge3$.
The three-short model $B$, together with
\eqref{q:eq:comparisons}, gives
\[
 3\le e_0(X)\le\catz(X)\le\nilh(X)\le3.
\]
The same argument excludes every two-short algebra, since
a morphism from $M$ to such an algebra kills $[axt]$.

\GPReserve{8\baselineskip}
\label{edit:N63}Suppose an acyclic differential ideal $J\lhd M$ contains $(M^+)^4$.
Then
\[
 -xays=d(xt)\in J
 \quad\Longrightarrow\quad xt\in J
 \quad\Longrightarrow\quad axt\in J .
\]
For the first implication use acyclicity in $J$ and
\eqref{q:eq:gap-rigid-window}. The only preimage in degree seventeen is~$xt$. The second implication uses the ideal
condition. Now $[axt]\ne0$ in $H(M)$ contradicts acyclicity of
$J$. This proves $\Hnil(X)\ge4$.

For the cup-length, the product $[s][x]=[sx]$ is nonzero:
the boundaries in degree eight are spanned by $xy$. Every positive
cocycle of $B$ has linear part in $\langle s,x,y\rangle$.
The quadratic terms $xy$ and $xt$ force its coefficients
on $a$ and $r$ to vanish. The term $ays$ then forces its
coefficient on $t$ to vanish, since the differential of a
quadratic monomial can only have cubic terms divisible by $xy$
or $xt$. A product of three positive cocycles depends only on
their linear parts, because $(B^+)^4=0$. It is therefore a
multiple of $sxy=-d(sa)$, so all triple cup products vanish.
The cup-length is two.
\end{proof}

The remaining task is to construct a strict four-short quotient.
The following completion argument controls the top-degree class while
making the kernel acyclic.

\subsection{Completing the ideal without losing the top-degree class}
\index{acyclic ideal@acyclic ideal!degreewise completion}

\begin{lemma}[Acyclic completion below a single top-degree class]
\label{q:lem:top-completion}
Let $A$ be a strictly $1$-connected cdga and let $k\ge1$. Suppose
\[
 H^{k+1}(A)=\Q[\Omega],\qquad H^{>k+1}(A)=0.
\]
Let $I\subseteq A^+$ be a differential ideal with
$H^j(I)=0$ for $j\le k$. If $H^{k+1}(I)\to H^{k+1}(A)$ vanishes, then $I$ is contained in an
acyclic differential ideal of $A$.
\end{lemma}
\begin{proof}
Write $Z^j=Z^j(A)$. Choose a complement $L$ of
$I^k\cap Z^k=d(I^{k-1})$ in $I^k$. Since $L\cap Z^k=0$,
extend it to a complement $U$ of $Z^k$ in $A^k$:
\[
 A^k=Z^k\oplus U,\qquad L\subseteq U.
\]
The differential maps $U$ isomorphically onto the boundaries in
degree $k+1$. By the hypothesis on the top-degree class,
$I^{k+1}\cap Z^{k+1}\subseteq dU$. Choose a complement to
this intersection in $I^{k+1}$ and extend it to a complement $C$
of $Z^{k+1}$ in $A^{k+1}$. Thus
\[
 A^{k+1}=\Q\Omega\oplus dU\oplus C,
 \qquad I^{k+1}\subseteq dU\oplus C.
\]
Define
\[
 J^j=\begin{cases}
 I^j,&j<k,\\
 (I^k\cap Z^k)\oplus U,&j=k,\\
 dU\oplus C,&j=k+1,\\
 A^j,&j>k+1.
 \end{cases}
\]
This contains $I$ and is a subcomplex. Since $A^1=0$, multiplying
any newly added vector of degree $k$ or $k+1$ by a positive
element lands above $k+1$. Products of old vectors are already
in $I$, so $J$ is an ideal.

Below degree $k$, acyclicity is inherited from $I$. In degree $k$
the cycles are $d(I^{k-1})$, and in degree $k+1$ they are $dU$;
these are boundaries in $J$. A cycle in degree $k+2$ has an
ambient cobounding element in $A^{k+1}$, because $H^{k+2}(A)=0$.
Subtract its $\Omega$ component to put that element in
$dU\oplus C$. In higher degrees every ambient cobounding element already
belongs to $J$. Thus $H(J)=0$.
\end{proof}

\begin{lemma}[High-degree cycles in the short model]
\label{q:lem:gap-high-cycles}
For the algebra $B$ in \eqref{q:eq:gap-short-model},
\[
 Z^j(B)\subseteq(B^+)^3\qquad(j\ge29).
\]
In particular these cycles annihilate $B^+$.
\end{lemma}
\begin{proof}
Decompose $B$ by word length. Linear monomials have degree
at most $16$. The only quadratic monomial of degree at least $29$
is $r^2$, in degree $32$; the next largest is $tr$, of degree
$28$. But $d(r^2)=2xtr\ne0$. Every cubic monomial is closed,
because its differential has length at least four and vanishes in
$B$. Therefore the quadratic component of a cycle in this degree
range must be zero. Multiplication by any positive element then
lands in $(B^+)^4=0$.
\end{proof}

\begin{theorem}[The separating model, due to the author {\cite[arXiv v1, Theorem~B.2, pp.~149--150]{Parent2026}}]
\label{q:thm:gap-exact}\index{homology nilpotency@homology nilpotency!separation from nil-length}
Let $X$ be the simply connected rational homotopy type represented by
\[
 \begin{gathered}
 B=\Lambda(s_3,x_5,y_3,a_7,t_{12},r_{16})/(s,x,y,a,t,r)^4,
 \\
 da=xy,\qquad dt=ays,\qquad dr=xt,
 \end{gathered}
\]
where $s,x,y$ are closed. A minimal Sullivan model $M$ of $X$
contains an acyclic differential ideal $J$ with
$(M^+)^5\subseteq J$. Its invariants satisfy
\begin{equation}\label{q:eq:gap-values}
 \begin{gathered}
 \nil H^+(X;\Q)=2,\qquad e_0(X)=\catz(X)=3,\\
 \nilh(X)=3<4=\Hnil(X).
 \end{gathered}
\end{equation}
\end{theorem}
\begin{proof}
Choose the minimal model $M=M_{\le12}\otimes\Lambda W$ constructed above,
with $W^{\le18}=0$, and put $\m=M^+$.
Proposition~\ref{q:prop:gap-lower-bounds} gives all the asserted
values except the upper bound $\Hnil(X)\le4$.
Put $I_{29}=\m^5$. In the prefix $s,x,y,a,t$, the four odd
letters square to zero. A nonzero length-five word therefore has
degree at least $3+3+5+7+12=30$. Any such word involving $W$
has still larger degree, since $W^{\le18}=0$.
Thus $I_{29}^{\le29}=0$. Moreover $\varphi(I_{29})=0$, since
the target $B$ is three-short.

For $30\le q\le47$, construct differential ideals
$I_q\supseteq I_{q-1}$ satisfying
\begin{equation}\label{q:eq:gap-ideal-induction}
 H^j(I_q)=0\quad(j\le q),\qquad
 \varphi(I_q^j)=0\quad(j\ge q+1).
\end{equation}
The corresponding assertions hold for $I_{29}$. Assuming them
for $I_{q-1}$, choose cycles $z_1,\ldots,z_m\in I_{q-1}^q$
representing a basis of its degree-$q$ cohomology. Their images
under $\varphi$ vanish. Injectivity of $H(\varphi)$ supplies
$e_i\in M^{q-1}$ with $de_i=z_i$. The elements $\varphi(e_i)$
are cycles, and $q-1\ge29$, so
Lemma~\ref{q:lem:gap-high-cycles} places them in $(B^+)^3$.
Set $I_q=I_{q-1}+(e_1,\ldots,e_m)$.

Since $M^1=M^2=0$, products $e_i\m$ start in degree $q+2$.
Through degree $q$, the quotient complex $I_q/I_{q-1}$ is
therefore concentrated in degree $q-1$, with basis the residue
classes of the $e_i$. They are independent: differentiating a
relation modulo $I_{q-1}$ would give a relation among the chosen
classes $[z_i]$. The connecting morphism of the exact sequence
$0\to I_{q-1}\to I_q\to I_q/I_{q-1}\to0$ sends $[e_i]$
to $[z_i]$. The exact sequence now shows that passing to $I_q$ kills the degree-$q$ cohomology and preserves cohomology in lower degrees. This proves the first part of
\eqref{q:eq:gap-ideal-induction}.

In degrees at least $q+1$, every new term is a positive multiple
of an $e_i$. Its image under $\varphi$ is zero because
$\varphi(e_i)B^+\subseteq(B^+)^4=0$. The old terms already
have zero image, proving the second part. This completes the
induction.

At its end, $H^{\le47}(I_{47})=0$ and
$\varphi(I_{47}^{48})=0$. The finite monomial basis of $B$ gives
\[
 B^{47}=0,\qquad B^{48}=\Q r^3,\qquad B^{>48}=0.
\]
The element $r^3$ is closed, since its differential has length
four, and the boundary space in degree $48$ is zero.
Thus $H^{48}(B)=\Q[r^3]$ and higher cohomology vanishes.
Under $H(\varphi)$ this corresponds to a unique top-degree class
$[\Omega]$ of $M$. Since $\varphi(I_{47}^{48})=0$, the inclusion of $I_{47}$ induces
the zero map in degree-$48$ cohomology. Lemma~\ref{q:lem:top-completion},
with $k=47$, now embeds $I_{47}$ in an acyclic differential
ideal $J$. It contains $\m^5$, proving $\Hnil(M)\le4$ and
therefore the asserted equalities.
\end{proof}

\subsection{The primitive obstruction in the optimal short model}
\index{primitive obstruction@primitive obstruction!optimal unrestricted model}

\label{edit:N64}Proposition~\ref{q:prop:gap-lower-bounds} ruled out every strict quotient at
length three. We now return to the particular short algebra $B$. The following
calculation identifies the primitive in its dual that prevents $B$ itself from
being such a quotient.
Here $xt$ is a preimage under $d$ of $-xays$ in the minimal
algebra $M$. In $B$ the same expression equals $dr$. We will
follow the corresponding primitive element $r^\#$ of the
coalgebra $C=B^\#$, where $\ell(C)=3$.

Use the canonical monomial order
$s<x<y<a<t<r$, and write
\[
 u_m=s^{-1}(m^\#)
\]
for the cobar generator dual to a nonconstant canonical monomial $m$.
The primitive elements of $C$ are the duals of the six algebra
generators, and all are cycles.  Set
\begin{align*}
 \Theta={}&[u_a,u_{sxy}]-[u_y,u_{sxa}]
             +[u_x,u_{sya}]-[u_s,u_{xya}]\\
           &-[u_{ya},u_{sx}]+[u_{xa},u_{sy}]
             -[u_{xy},u_{sa}].
\end{align*}
Every term of $\Theta$ has Lie degree $16$.  The conventions
\eqref{q:eq:quillen-linear}--\nobreak\eqref{q:eq:quillen-quadratic} give
\[
 \partial u_{xt}=-u_r-[u_x,u_t],\qquad
 \partial\Theta=[u_x,u_t].
\]
For a short verification of the second identity, perform the same
calculation in $\Lc(M_{\le12}^\#)$, where the monomial $sxya$ is present.
The quadratic part of $\partial u_{sxya}$ is $-\Theta$,
and its linear part is $-u_{xt}$. For the linear term, use
$d_{M_{\le12}}(xt)=-sxya$ and the graded dual differential
$d_{(M_{\le12})^\#}(sxya)^\#=(xt)^\#$.
In that cobar algebra $\partial u_{xt}=-[u_x,u_t]$, so
$\partial^2u_{sxya}=0$ proves the identity.  All generators occurring
in $\Theta$, and their differentials, agree with those in $\Lc C$.
It follows that
\begin{equation}\label{q:eq:gap-lie-boundary}
 \partial(-u_{xt}-\Theta)=u_r.
\end{equation}
Thus the desuspension $u_r$ of the nonzero primitive element $r^\#\in C_{16}$
is a boundary in $\Lc C$, and $N_{16}(C)=\Q r^\#$.
This also agrees with $M^{16}=0$ and the canonical comparison of
Lemma~\ref{q:lem:minimal-primitives}.
The optimal short model $B^\#$ fails primitive faithfulness, and the sharp
values in \eqref{q:eq:gap-values} force every primitive-faithful witness
to have coradical length at least $4$.

\section{Wedging with a rational 17-sphere}\label{edit:N65}
\label{q:sec:wedge-stabilization}

The separating example also distinguishes homology nilpotency from
invariants that are monotone under homotopy retractions. The
effect of wedging with this $17$-sphere was established by the author
\cite[arXiv v1, Proposition~15.13 and Theorem~15.14, pp.~135--137]{Parent2026}.
The proof below gives the short algebra explicitly and uses
primitive recognition to verify its strictness.

\begin{theorem}[Wedging with a rational $17$-sphere]
\label{q:thm:wedge-stabilization}
For the rational space $X$ in Theorem~\ref{q:thm:gap-exact},
\[
 \catz(X\vee S^{17}_{\Q})
 =\nilh(X\vee S^{17}_{\Q})
 =\Hnil(X\vee S^{17}_{\Q})=3<4=\Hnil(X).
\]
The canonical inclusion and the map collapsing the added sphere exhibit $X$ as a homotopy retract of $X\vee S^{17}_{\Q}$. This disproves monotonicity of $\Hnil$ under homotopy retractions.\index{homology nilpotency@homology nilpotency!failure of retract monotonicity}
\end{theorem}
\begin{proof}
Let $B^\circ$ be the span of all canonical monomials of $B$ except the
single linear monomial $r$:\index{sphere@sphere!wedging with a rational 17-sphere}
\[
 B=B^\circ\oplus\Q r,
 \qquad
 B^\circ=\Q1\oplus\langle s,x,y,a,t\rangle
      \oplus B^{\langle2\rangle}\oplus B^{\langle3\rangle}.
\]
Here $B^{\langle j\rangle}$ denotes the subspace of original word length
$j$. Products of positive elements and differentials have zero linear $r$
term, so $B^\circ$ is a $55$-dimensional sub-cdga with $((B^\circ)^+)^4=0$.
In particular, it contains every nonlinear monomial involving $r$.

To identify its rational type, define the surjective cdga map
\[
 \pi:B\longrightarrow D=\Q\oplus\Q\rho_{16},
 \qquad r\longmapsto\rho,
 \qquad s,x,y,a,t\longmapsto0,
\]
where $\rho^2=0$ and $d_D=0$. Then $B^\circ=B\times_D\Q$.
The algebra $D$ models $S^{16}_{\Q}$, and this strict pullback
computes the homotopy pullback because $\pi$ is a fibration.
It models the homotopy cofiber of the corresponding map
$S^{16}_{\Q}\to X$. For the minimal model
$\varphi:M_X\to B$ of \eqref{q:eq:gap-rigid-window}, one has
$M_X^{16}=0$. Hence $\pi\varphi$ is the augmentation followed
by $\Q\to D$, so the sphere map is rationally null. Its cofiber
is $X\vee S^{17}_{\Q}$.

It remains to show that $B^\circ$ is a strict quotient of its minimal
model. We apply Theorem~\ref{q:thm:recognition}\textup{(iv)}:
it is enough to construct a surjection onto $B^\circ$ from some simply
connected minimal Sullivan algebra of finite type. A monomial
inspection gives
\[
 Q(B^\circ)=\langle s,x,y,a,t,sr,yr,xr,ar,tr,r^2,r^3\rangle.
\]
The quadratic monomials involving $r$ become indecomposable
when the linear $r$ is removed. Every cubic monomial with a factor
other than $r$ remains decomposable. For instance, $sr^2$ factors
as $s\cdot r^2$ inside $B^\circ$. To split $r^3$ into two positive
monomials one would need the missing factor $r$. Thus $r^3$ survives
in the indecomposables. The list contains twelve elements. Two more
generators will provide closed lifts of the products $xt$ and $t^2$
that enter the differentials.

Define a free graded commutative algebra $N$ on the fourteen
generators in Table~\ref{q:tab:punctured-model}. The differential
and the map $f:N\to B^\circ$ are given by that table. A tilde distinguishes
its first five generators from their images in $B$. For example,
$u$ maps to $sr$ and its differential maps to $-sxt$, which is
$d(sr)$ by the Leibniz rule and the odd degree of $s$.

\begin{table}[H]
\caption{A minimal Sullivan algebra surjecting onto the sub-cdga $B^\circ$. The generators $\eta$ and $\theta$ are closed lifts of $xt$ and $t^2$.}
\label{q:tab:punctured-model}
\centering\small
\begin{tabular}{@{}lcll@{}}
\toprule
Generator & Degree & Image under $f$ & Differential in $N$\\
\midrule
$\widetilde s,\widetilde y$ & $3$ & $s,y$ & $0$\\
$\widetilde x$ & $5$ & $x$ & $0$\\
$\widetilde a$ & $7$ & $a$ & $\widetilde x\widetilde y$\\
$\widetilde t$ & $12$ & $t$ & $\widetilde a\widetilde y\widetilde s$\\
$\eta$ & $17$ & $xt$ & $0$\\
$u,v$ & $19$ & $sr,yr$ & $-\widetilde s\eta,-\widetilde y\eta$\\
$\xi$ & $21$ & $xr$ & $0$\\
$w$ & $23$ & $ar$ & $\xi\widetilde y-\widetilde a\widetilde x\widetilde t$\\
$\theta$ & $24$ & $t^2$ & $0$\\
$\tau$ & $28$ & $tr$ & $\widetilde x\theta$\\
$R$ & $32$ & $r^2$ & $2\widetilde x\tau$\\
$\omega$ & $48$ & $r^3$ & $0$\\
\bottomrule
\end{tabular}
\end{table}

Every differential is decomposable and uses lower-degree
generators. Its square is zero: for $\widetilde t$ the remaining
term contains $\widetilde y^2$; for $w$ the two possible terms
in $d(\widetilde a\widetilde x\widetilde t)$ contain
$\widetilde x^2$ or $\widetilde a^2$; and
$d^2R=-2\widetilde x^2\theta=0$. The other verifications use
closed factors. Thus $N$ is a simply connected minimal Sullivan
algebra of finite type.

The same table defines a cdga morphism. In $B^\circ$,
\[
 \begin{gathered}
 d(sr)=-sxt,\qquad d(yr)=-yxt,\qquad d(ar)=xyr-axt,\\
 d(tr)=xt^2,\qquad d(r^2)=2xtr,
 \end{gathered}
\]
and $xt,xr,t^2,r^3$ are cycles. For example, the omitted term
$aysr$ in $d(tr)$ has original word length four and is zero.
The images of the generators span $Q(B^\circ)$, so
Lemma~\ref{q:lem:surjectivity} makes $f$ surjective.

\label{rev:T23}We apply Theorem~\ref{q:thm:recognition}\textup{(iv)}
to the surjection $f:N\to B^\circ$ from a simply connected minimal
Sullivan algebra of finite type. By \textup{(ii)} we obtain a
surjective quasi\hyp{}isomorphism $M_{B^\circ}\to B^\circ$ from the
minimal model of $B^\circ$. The two sources may differ.
Since $((B^\circ)^+)^4=0$, this proves
$\Hnil(X\vee S^{17}_{\Q})\le3$.

The inclusion of $X$ and collapse of the sphere exhibit $X$ as a
homotopy retract of the wedge. Rational category is monotone for
such retractions, so Proposition~\ref{q:prop:gap-lower-bounds}
and \eqref{q:eq:comparisons} give
\[
 3=\catz(X)\le\catz(X\vee S^{17}_{\Q})
   \le\nilh(X\vee S^{17}_{\Q})
   \le\Hnil(X\vee S^{17}_{\Q})\le3.
\]
The strict comparison with $\Hnil(X)=4$ proves the final assertion.
\end{proof}

\label{rev:T24}Removing the linear term $r$ leaves $r^2$ in
$B^\circ$. In $B$ the ordinary ideal $(r)$ contains $r^2$ but
omits $dr=xt$. The differential ideal generated by $r$ would
kill $xt$, the cycle representing the new sphere class in $B^\circ$.
To see this class arise, take the exact sequence of complexes
$0\to B^\circ\to B\to\Q r_{16}\to0$. The connecting map sends
$r_{16}$ to $[xt]$. Since $H^{16}(B)=H^{17}(B)=0$, it identifies
$\Q r_{16}$ with $H^{17}(B^\circ)=\Q[xt]$. In every other degree
inclusion induces an isomorphism with $H(B)$.

\begin{corollary}[Nearby sphere dimensions]
\label{q:cor:wedge-dimensions}
For the same $X$, one has
\[
 \Hnil(X\vee S^m_{\Q})=4
 \qquad\text{if }m=16\text{ or }m\ge18.
\]
The cases $2\le m\le15$ remain open in this calculation.
\end{corollary}
\begin{proof}
The upper bound follows from Proposition~\ref{q:prop:wedge-upper-bound}.
For the lower bound, use the pullback model
$A_m=B\times_{\Q}H^*(S^m;\Q)$ of the wedge. Send the prefix
$M_{\le12}=\Lambda(s_3,x_5,y_3,a_7,t_{12})$ used in the construction
of \eqref{q:eq:gap-rigid-window} into the $B$ factor and a
closed generator $z_m$ to the sphere class. The resulting map
\mbox{$M_{\le12}\otimes\Lambda(z_m)\to A_m$} is an isomorphism in
cohomology through degree $18$: $M_{\le12}\to B$ already is one in
this range; mixed products have degree at least $m+3\ge19$;
and $z_m^2$ has degree at least $32$. Thus we can continue the minimal-model construction from this prefix using only generators of degree greater than $17$. In a resulting minimal model $M_m$,
\[
 M_m^{17}=\Q\{xt\},\qquad
 d(xt)=-xays\ne0,\qquad [axt]\ne0.
\]
When $m=16$, products of the degree-$16$ generator with positive elements start in degree nineteen. The last cohomology
class maps to the nonzero class $([axt],0)$ of $A_m$.

An acyclic differential ideal containing $(M_m^+)^4$ would
contain $d(xt)$, hence its unique degree-$17$ preimage $xt$,
and then the nonzero ambient class represented by $axt$.
This is the same contradiction as in
Proposition~\ref{q:prop:gap-lower-bounds}, and proves the lower bound.
\end{proof}

Thus $17$ is the only dimension at least $16$ in which a single
sphere lowers this example to level three. The smaller dimensions remain to be examined.
This suggests a broader question for Chapter~\ref{ch:16}.
When we apply an operation to spaces, what happens to an optimal
witness, and how can we tell whether the resulting bound is sharp?
\chapterfinish
\chapter{Products, Attachments, and a Question about Fibrations}\label{ch:16}\label{ch:perspectives}

A construction applied to two witnesses gives an upper bound for a new space. Its optimality is a different question. We begin with operations for which one can see the witness, then build a sequence of attachments whose minimal Lie differentials acquire increasingly long brackets. The chapter closes with the Varadarajan question and the geometric realization of the rational retraction index.

\chaptergoal{Understand which parts of a presentation can be transported through a geometric operation.}{Tensoring strict quotients bounds the nilpotency of a product by the sum. Successive nonzero attachments can preserve the exact value two even among nonformal hyperbolic types (Theorem~\ref{q:thm:iterated-cells}).}

\section{Formal spaces, wedges, and products}
\label{q:sec:elementary-examples}

These examples separate the strict invariant from ordinary Lie
nilpotency and locate the information lost by retaining only binary
homotopy brackets.

\begin{example}[Formal spaces and wedges]\label{q:ex:formal}\index{formal space}\index{wedge of spheres@wedge of spheres!homology nilpotency}
For a formal space,
\[
 \nilh(X)=\Hnil(X)=\nil H^+(X;\Q),
\]
including infinity. By formality, there is a minimal
quasi\hyp{}isomorphism
$M_X\to(H^*(X;\Q),0)$. Every target element is the unique
representative of its class, so surjectivity on cohomology supplies
a preimage. The reverse inequality is the cup-length bound in
\eqref{q:eq:comparisons}. The exhibited quotient proves the upper bound without
any choice of a cell presentation. The equality for $\nilh$ then
follows from the comparison chain in \eqref{q:eq:comparisons}.
In particular, every nonempty rational wedge of spheres has $\Hnil=1$.
Conversely, a $1$-short model has a square-zero augmentation ideal; choosing
cycle representatives gives a multiplicative quasi\hyp{}isomorphism from
its cohomology, the model of a wedge. Hence $\Hnil\le1$ characterizes
rational wedges, including the empty wedge. For
$S^3_{\Q}\vee S^3_{\Q}$ the homotopy Lie algebra is
$\LL(a_2,b_2)$, whose lower central series has infinitely many nonzero terms.
\end{example}

\begin{example}[Pure models with a regular sequence]\label{q:ex:pure}\index{pure Sullivan model}\index{regular sequence}\index{Koszul complex}
For a pure algebra
\[
 M=(\Lambda(x_1,\ldots,x_s,y_1,\ldots,y_s),d),
 \qquad dy_i=f_i(x),
\]
assume that the $x_i$ have even degree, the $y_i$ have odd degree,
the $x_i$ are closed, and the $f_i$ form a regular sequence
in $\Q[x_1,\ldots,x_s]$, homogeneous in cohomological degree,
with zero linear part. The Koszul
projection to $\Q[x_1,\ldots,x_s]/(f_1,\ldots,f_s)$ is a surjective
quasi\hyp{}isomorphism: the Koszul complex of a regular sequence has homology
only in exterior degree zero. One may apply the one-element Koszul
resolution successively; regularity makes each multiplication injective
on the preceding quotient; see also
\cite[Proposition~32.3, p.~437]{FHT2001}. If each $f_i$ is also homogeneous in ordinary
polynomial (word-length) degree $r_i+1$, the Hilbert series of
$\Q[x_1,\ldots,x_s]/(f_1,\ldots,f_s)$ for this grading is
$\prod_i(1+t+\cdots+t^{r_i})$. The projection also proves formality,
so Example~\ref{q:ex:formal} gives $\Hnil(M)=\sum_i r_i$.
\end{example}

\begin{proposition}[The product upper bound]
\label{q:prop:product-upper-bound}\index{product of spaces@product of spaces!upper bound}
For simply connected rational spaces of finite type,
\[
 \Hnil(X\times Y)\le\Hnil(X)+\Hnil(Y).
\]
If both spaces are formal, equality holds.
\end{proposition}
\begin{proof}
When the two values are finite, choose strict minimal-model quotients
\[
 M_X\twoheadrightarrow A,\qquad M_Y\twoheadrightarrow B,
 \qquad (A^+)^{m+1}=0,\quad(B^+)^{n+1}=0,
\]
where $m=\Hnil(X)$ and $n=\Hnil(Y)$. Their tensor product is a
surjective quasi\hyp{}isomorphism over $\Q$, and $M_X\otimes M_Y$ is a
minimal Sullivan model of $X\times Y$. The augmentation ideal of
$A\otimes B$ is
\[
 I=A^+\otimes B+A\otimes B^+.
\]
In a product of $m+n+1$ elements of $I$, each term has at least
$m+1$ positive factors from $A$ or at least $n+1$ from $B$.
Thus $I^{m+n+1}=0$, proving the upper bound. If either value is
infinite, the inequality is automatic.

A product of formal spaces is formal. Over $\Q$, the cup-length
of a tensor product of connected graded algebras is the sum of
their cup-lengths: the same ideal calculation gives the upper
bound, and tensoring two nonzero maximal products gives the lower
bound. Arbitrarily long nonzero products handle infinite values.
Example~\ref{q:ex:formal} proves the equality asserted here.
\end{proof}

\begin{proposition}[The wedge upper bound]
\label{q:prop:wedge-upper-bound}\index{wedge of spaces@wedge of spaces!upper bound}
For simply connected rational spaces of finite type,
\[
 \Hnil(X\vee Y)\le\max\{\Hnil(X),\Hnil(Y)\}.
\]
\label{rev:T25}Theorem~\ref{q:thm:wedge-stabilization} gives an example
of strict inequality.
\end{proposition}
\begin{proof}
Only finite values require proof. Choose strict quotients
$f:M_X\twoheadrightarrow A$ and $g:M_Y\twoheadrightarrow B$ of
lengths $\Hnil(X)$ and $\Hnil(Y)$. The pullback $A\times_{\Q}B$
models the wedge, and the formula
\[
 m\otimes m'\longmapsto
 \bigl(f(m)\varepsilon(m'),\varepsilon(m)g(m')\bigr)
\]
defines a surjection $M_X\otimes M_Y\twoheadrightarrow A\times_{\Q}B$.
Its source is a simply connected minimal Sullivan algebra of finite
type. Theorem~\ref{q:thm:recognition}\textup{(iv)} therefore makes the
dual of the pullback primitive-faithful, and condition~\textup{(iii)}
makes it a strict quotient of its own minimal model. Mixed products
between $A^+$ and $B^+$ vanish, so its nilpotency is the maximum of
the two factor lengths. This proves the inequality.
\end{proof}

\begin{example}[Equal loop homology and different homology nilpotency]
\label{q:ex:equal-hopf}\index{loop homology@loop homology!insufficiency}\index{higher brackets@higher brackets!detecting Hnil}
For $r\ge2$, take $X=\mathbb{CP}^r$ and
$Z=K(\Q,2)\times S^{2r+1}_{\Q}$. Their minimal algebras have the same
generators $x_2,y_{2r+1}$, with $dy=x^{r+1}$ and $dy=0$, respectively.
Both homotopy Lie algebras are abelian.
\label{rev:T26}The Milnor--Moore theorem
\cite[Appendix, unnumbered theorem, p.~263]{MilnorMoore1965}
gives isomorphisms of Hopf algebras
\[
 H_*(\Omega X;\Q)\cong H_*(\Omega Z;\Q)\cong\Lambda(a_1,b_{2r}),
\]
where $a$ and $b$ are primitive.

By formality and Example~\ref{q:ex:formal}, $\Hnil(X)=r$ and
$\Hnil(Z)=\infty$. In $H^*(X;\Q)$ the highest nonzero power of
$[x]$ is $[x]^r$, while in $H^*(Z;\Q)$ every power survives.
Both spaces have finite type;
$Z$ has infinite-dimensional cohomology. The higher operation
of arity $r+1$ in the minimal $L_\infty$ structure distinguishes them.
\end{example}

\subsection{A finite level with infinitely many cells}
\label{q:ex:infinite-wedge}
\index{finite type@finite type!versus finite presentation}\index{wedge of spheres@wedge of spheres!infinite}

The finiteness conclusion in Theorem~\ref{geo:main} concerns the total
number of rational cells. A finite value of $\Hnil$ alone
bounds the number of layers. For example,
\[
 X=\left(\bigvee_{j\ge2}S^j\right)_{\Q}
\]
has finite type and $\Hnil(X)=1$, but infinite-dimensional total
rational cohomology. Any presentation therefore requires infinitely many cells. By the long exact
homology sequence, finitely many rational cell attachments give
finite-dimensional total rational homology.

\section{Cell attachments}
\label{q:sec:attachments}

We now construct short witnesses under cell attachment. A preliminary
example shows that a cell can decrease $\Hnil$. Primitive capture then
proves an upper bound for the high attachments described below, and
Section~\ref{q:app:iterated-cells} iterates this construction to produce nonformal hyperbolic
spaces with constant invariant.
The construction changes the coalgebra witness while preserving
primitive faithfulness. This is complementary to criteria formulated
using Sullivan decompositions and retractions
\cite[arXiv v1, Theorem~5.2, p.~40, Theorem~5.4, pp.~41--42, and
Theorem~5.5, pp.~42--43]{Parent2026}, and to dimension--connectivity
arguments inside a fixed minimal algebra
\cite[arXiv v1, Theorem~4.4, pp.~7--8, and Theorem~5.1, p.~8]{ParentDimension2026}.
The upper bounds below will be proved directly by the coalgebra
construction.

\phantomsection\label{q:app:decrease}

A cell can trivially decrease an invariant by making a space contractible.
The following example starts from explicit elliptic
Poincar\'e-duality spaces and gives a decrease by one after
a single cell attachment. The killed homotopy class also explains
the role of the injectivity hypothesis in the mapping theorem.

\begin{example}[A one-cell decrease from elliptic Poincar\'e-duality spaces]
\label{q:prop:decrease}\index{cell attachment@cell attachment!decrease of homology nilpotency}\index{Poincare duality@Poincar\'e duality!elliptic example}
Let $r\ge2$ be even, let $|x_i|=q_i\ge3$ be odd, put $q=\sum_iq_i$,
and take
\[
 M_X=(\Lambda(x_1,\ldots,x_r,y_{q-1}),d),
 \qquad dx_i=0,\quad dy=\xi =x_1\cdots x_r.
\]
The only nonzero monomial differential is $dy=\xi $. Thus $[\xi y]\ne0$
and $(M_X^+)^{r+2}=0$ give $e_0(X)=\Hnil(X)=r+1$.
The complementary pairs $[x_I],[x_{I^c}y]$, for
$\varnothing\ne I\subsetneq\{1,\ldots,r\}$, and $1,[\xi y]$ give
Poincar\'e duality in degree $2q-1$. Finite-dimensionality of $M_X$
makes $X$ elliptic.

For the attachment dual to $y$, use the surjection
$M_X\to(\Lambda(\tau_{q-1}),0)$, $y\mapsto\tau$, $x_i\mapsto0$.
A cofiber model is
\[
 B=\Lambda(x_1,\ldots,x_r)\oplus\Lambda^+(x_1,\ldots,x_r)y,
 \qquad d_B=0,
\]
as given in \cite[\S2, ``Examples of Sullivan models,'' Example~4]{FHSurvey2017}.
Since $\xi \ne0$ and every positive monomial contains some $x_i$,
$\nil B^+=r$; hence $\Hnil(X\cup e^q)=r$.
The inclusion kills the class dual to $y$, violating the injectivity
hypothesis of \cite[Theorem~I, p.~1]{FH1982} and \cite[Theorem~28.6]{FHT2001}. The inequalities $e_0(X)\le\catz(X)\le\Hnil(X)$ give
$\catz(X)=r+1$. The attached space is formal because its model $B$
has zero differential; its cup length gives $\catz(X\cup e^q)=r$
\cite[Corollary~4.10, p.~16]{FH1982}.
The primitive dual to $y$ has degree equal to the attaching-sphere
dimension. Theorem~\ref{q:thm:high-cell} requires all primitives to have strictly smaller degree.
\end{example}

\section{High attachments and products of wedges}
\label{q:app:cells}

In Quillen's category one can write down the model of an attachment. If $\alpha\in\pi_k(X)\otimes\Q$ is represented by
$\zeta\in Z_{k-1}(L_X)$, then
\[
 (L_X*\LL(w_k),\partial w=\zeta)
\]
models $X\cup_\alpha e^{k+1}$, by the pushout calculation
in~\eqref{q:eq:cell-model}.
The attaching cycle may involve brackets of any length. The following construction
replaces its proper subbrackets by primitive representatives while
preserving the coradical bound $\max\{\ell(C),2\}$.

The needed operation is primitive capture,
Lemma~\ref{q:lem:capture}. It adds a closed primitive representing a
quadratic class and one higher vector that compares it with the old
bracket. Its proof verifies both the quasi\hyp{}isomorphism and the full
primitive kernel. We now use it finitely many times on the proper
subtrees of the attaching expression.

\begin{theorem}\label{q:thm:high-cell}\index{high cell attachment}\index{primitive image@primitive image!attaching classes}
Let $C$ be a primitive-faithful coalgebra model of $X$ of finite type,
with $\ell(C)\le n$, $n\ge1$. Suppose
\[
 \Prim_j(C)=0\quad(j\ge k),\qquad
 \alpha\in\operatorname{Lie}(E_C)\cap H_{k-1}(\Lc C),\qquad k\ge2.
\]
Then $\Hnil(X\cup_\alpha e^{k+1})\le\max\{n,2\}$.
\end{theorem}
\begin{proof}
If $\alpha=0$, adjoin a closed primitive $z_{k+1}$. The cobar is
$\Lc C*\LL(w_k)$ with $\partial w=0$. Retraction onto the old model
preserves its primitive classes, and projection onto $\LL(w)$ shows
that the new one survives. The length is at most $\max\{n,1\}$.
Assume now $\alpha\ne0$.

\emph{Step 1: order the subbrackets.}
Express $\alpha$ as a finite linear combination of homogeneous
bracketed words in $E_C$, of total degree $k-1$. The hypothesis $\Prim_k(C)=0$ excludes linear terms in that degree. Choose primitive representatives for the leaves.
List all internal proper subtree occurrences,
across the words, in nondecreasing Lie degree, with arbitrary order
among ties. Positivity puts each child before its parent and makes
every proper subtree have degree less than $k-1$.

\emph{Step 2: capture their classes.}
Process this list in order. The bracket of its two primitive child
representatives is a quadratic cycle $\beta$. Use zero if $[\beta]=0$,
reuse a primitive if $[\beta]$ lies in the current $E_C$, and otherwise
apply Lemma~\ref{q:lem:capture}. Bracket classes are preserved by the
Leibniz rule: for cycles $x,y$,
$[\partial\eta,y]=\partial[\eta,y]$ and
$[x,\partial\xi]=(-1)^{|x|}\partial[x,\xi]$.
The resulting primitive-faithful coalgebra $C_0$ satisfies
\[
 C\qis C_0,\qquad \ell(C_0)\le\max\{n,2\},\qquad
 \Prim_j(C_0)=0\quad(j\ge k).
\]
A captured subtree of degree $t<k-1$ adds a primitive only in degree
$t+1<k$. Only finitely many pairs are added, preserving finite type
and, when applicable, finite total dimension.

\emph{Step 3: attach the cell.}
The roots now give a quadratic cycle $\beta_\alpha$ on the primitives
of $C_0$ representing $\alpha$. With its associated tensor
$\theta_\alpha$, set
\[
 C_\alpha=C_0\oplus\Q z_{k+1},\qquad d_{C_\alpha}z=0,\qquad
 \dbar z=\theta_\alpha.
\]
Closed primitive factors ensure the coalgebra identities and the
length bound \mbox{$\ell(C_\alpha)\le\max\{n,2\}$}. Its cobar construction adjoins $w_k$ with
$\partial w=\beta_\alpha$, so \eqref{q:eq:cell-model} gives the desired
attachment. Homologous attaching cycles yield isomorphic free
extensions by the change \mbox{$w\mapsto w+\eta$} when their difference is
$\partial\eta$.

\emph{Step 4: check primitive faithfulness.}
A new primitive would have the form $z-c$ with
$c\in(C_0)_{k+1}$ and $\dbar c=\theta_\alpha$. The coderivation
identity makes $d_{C_0}c$ a primitive of degree $k$, hence zero. Then
$\partial(s^{-1}c)=\beta_\alpha$, contradicting $\alpha\ne0$.
Therefore $\Prim(C_\alpha)=\Prim(C_0)$. Adjoining a Lie generator in degree $k$ preserves homology and the boundary maps below degree $k-1$, where every old primitive desuspension lies. Their classes
remain independent. Thus $C_\alpha$ is primitive-faithful, and
Theorem~\ref{q:thm:coalgebra} proves the bound.
\end{proof}

\begin{corollary}\label{q:cor:products}\index{product of wedges@product of wedges!high attachments}
Let
\[
 X=\prod_{i=1}^{n}\left(\bigvee_{j=1}^{r_i}S^{d_{ij}}_{\Q}\right),
 \qquad r_i\geq1,\quad d_{ij}\geq2,
 \qquad d_{\max}=\max_{i,j}d_{ij},
\]
where every wedge is finite. If $n\geq2$, then for every
$k>d_{\max}$ and every $\alpha\in\pi_k(X)\otimes\Q$,
\[
 \Hnil(X\cup_\alpha e^{k+1})=\Hnil(X)=n.
\]
\end{corollary}
\begin{proof}
All factors are formal and each has square-zero positive cohomology. The algebra $A=H^*(X;\Q)$ is their $n$-fold tensor product.
There is a nonzero product of $n$ positive classes, one from each
factor, and every product of $n+1$ positive elements vanishes.
Example~\ref{q:ex:formal} gives $\Hnil(X)=n$.

Take $C=A^\#$. The formal minimal-model quasi\hyp{}isomorphism onto
$A$ is surjective, as proved in Example~\ref{q:ex:formal}.
Theorem~\ref{q:thm:recognition}(iv) therefore makes $C$
primitive-faithful. Its primitives are the duals of the spherical
cohomology generators, and all have degree at most $d_{\max}$.
The homotopy Lie algebra of $X$ is the direct sum of the free
Lie algebras of its factors, hence is generated by $E_C$.
Theorem~\ref{q:thm:high-cell} gives the upper bound $n$.

For the reverse inequality, choose one nonzero spherical cohomology
class from each factor. Its degree is less than $k$, so the
relative cohomology sequence for the new cell shows that it lifts
to $X\cup_\alpha e^{k+1}$. The product of the lifts restricts
to the nonzero product on $X$, and is therefore nonzero. The
cup-length bound completes the proof.
\end{proof}

\begin{example}[The projective attaching cell]\label{q:ex:projective-cell}\index{complex projective space@complex projective space!attaching cell}
The coalgebra $H^*(\mathbb{CP}^r;\Q)^\#$ has basis $c_i$, $|c_i|=2i$,
and $\overline\Delta c_i=\sum_{j=1}^{i-1}c_j\otimes c_{i-j}$.
Its cobar has letters $a_i=s^{-1}c_i$ and
$\partial a_i=\tfrac12\sum_{j=1}^{i-1}[a_j,a_{i-j}]$.
The cell extending $\mathbb{CP}^r$ to $\mathbb{CP}^{r+1}$ therefore
has a quadratic attaching cycle.
\label{edit:N66}At $r=2$ this is precisely the terminal six-cell
of Section~\ref{open:CP3}. Its cycle is $[a_1,a_2]$.
The formula uses \emph{all} cobar letters, while the hypothesis
of Theorem~\ref{q:thm:high-cell} concerns the Lie subalgebra
generated in homology by the primitive images.
For $r\ge2$ the attaching cycle contains the nonzero term
$[a_1,a_r]$. A boundary of bracket length two would have to come
from a letter of degree $2r+1$, and $a_{r+1}$ is absent. Thus the
attaching class is nonzero in degree $2r$. On the other hand,
$E_C=\Q\cdot[a_1]$ and $[a_1,a_1]=2\partial a_2$ is zero in homology.
The generated subalgebra is concentrated in degree one, so the
attaching class lies outside it. This attachment raises
$\Hnil$ from $r$ to $r+1$. Quadraticity in all cobar letters is
therefore distinct from the hypothesis of Theorem~\ref{q:thm:high-cell}.
\end{example}

\index{inert cell attachment}
For comparison, the algebraic definition of inertness is given in
\cite[Definition~3.1, p.~48]{HalperinLemaire1987}.
For a cell attachment it is equivalent to surjectivity of the map
\[
 \pi_*(X)\otimes\Q\longrightarrow
 \pi_*(X\cup_\alpha e^{k+1})\otimes\Q
\]
\cite[Theorem~1.1, pp.~42--43, and Proposition~3.4(i)--(ii), p.~49]{HalperinLemaire1987}.
Halperin and Lemaire's Proposition~3.4 excludes a rational-equivalence attaching map; in
that case the cofiber is rationally contractible and both conditions
hold directly.
The membership condition in Theorem~\ref{q:thm:high-cell} instead concerns
the primitive image of a chosen witness. Null attachments already
illustrate the difference: they satisfy that condition and add a
sphere whose homotopy class lies outside the image of the old space.

\section{Successive attachments at level two}
\label{q:app:iterated-cells}

The connected sums used by F\'elix and Parent in their density theorem
provide a starting point for iterating the preceding construction.
Their argument selects high homotopy classes outside the radical and
retains an infinite-dimensional ideal after further attachments
\cite{FelixParent2003}.
Here a presentation of the subalgebra generated by the original
spherical classes supplies the attaching classes required by
Theorem~\ref{q:thm:high-cell} at every stage.

\GPReserve*{9\baselineskip}
\begin{corollary}\label{q:cor:connected-sums}\index{connected sum@connected sum!complex projective planes}
For $r\ge2$, put
\[
 B_r=\left(\mathop{\#}_{i=1}^{r}\mathbb{CP}^{2}\right)_{\Q}.
\]
For every $k>2$ and every $\alpha\in\pi_k(B_r)\otimes\Q$,
\[
 \Hnil(B_r\cup_\alpha e^{k+1})=\Hnil(B_r)=2.
\]
\end{corollary}
\begin{proof}
The standard cell decomposition gives the coalgebra model
\[
 C_0=\Q1\oplus\bigoplus_{i=1}^{r}\Q c_i\oplus\Q z,
 \qquad |c_i|=2,\quad |z|=4,\quad
 d=0,\quad \dbar z=\sum_{i=1}^{r}c_i\otimes c_i.
\]
It has length two, and its primitive space is spanned by the $c_i$.
Their desuspensions have degree one and survive because every boundary is decomposable. Thus
$C_0$ is primitive-faithful. Its cobar is
\begin{equation}\label{q:eq:connected-sum-lie}
 \begin{gathered}
 (\LL(a_1,\ldots,a_r,b),\partial),\qquad |a_i|=1,\quad |b|=3,\\
 \partial a_i=0,\qquad
 \partial b=\rho=\frac12\sum_{i=1}^{r}[a_i,a_i].
 \end{gathered}
\end{equation}
The top cell is inert for $r\ge2$, because the cohomology algebra
of this rational Poincar\'e-duality space needs at least two generators \cite[Theorem~5.1, p.~60]{HalperinLemaire1987}.
Thus the classes of the $a_i$ generate its whole homotopy Lie algebra.
For $r\ge3$, this is the connected-sum example used in
\cite{FelixParent2003}.
Theorem~\ref{q:thm:high-cell} therefore gives the upper bound for every
$k>2$. The degree-two class dual to $c_1$ lifts over the attachment, and its
square restricts to the nonzero orientation class of $B_r$. The cup-length
bound gives equality.
\end{proof}

Write $\mathfrak g_X=\pi_*(\Omega X)\otimes\Q$ for the homotopy
Lie algebra, with its Samelson bracket; this is the binary bracket
$b_2$ of Section~\ref{q:sec:minimal-linfinity}. Let
$\operatorname{Rad}(\mathfrak g_X)$ denote the sum of its solvable graded ideals.
For finite rational category this sum is finite-dimensional
\cite{FHJLT1988} (see also \cite[Corollary to Theorem~35.10 and Theorem~36.5]{FHT2001}); it is then solvable.
At each stage we follow the subalgebra generated by the original
degree-one classes. Its quotient presentation records the added
relations, and the Hilbert-series criterion below keeps it
infinite-dimensional. Primitive capture then turns chosen classes
in this subalgebra into attachments with strict witnesses of length two.
Each new cell is attached to the space produced at the preceding stage.

\label{edit:N67}The spaces constructed below are two-cones. Once we have the
attaching expressions, Corollary~\ref{q:cor:two-cones} already gives
the upper bound two. The point of the induction is to retain
\emph{compatible witnesses} at successive stages. In particular,
we will follow the same degree-one classes in each new model.

\begin{theorem}\label{q:thm:iterated-cells}\index{successive cell attachments}\index{homotopy Lie radical}\index{hyperbolic rational space}
For every $r\ge3$ there is a sequence of finite rational spaces
\[
 X_0=B_r\ \subset\ X_1\ \subset\ X_2\ \subset\cdots,
 \qquad X_j=X_{j-1}\cup_{\alpha_j}e^{d_j+2},
\]
where $4\le d_1<d_2<\cdots$ are even and
$0\ne\alpha_j\in\pi_{d_j+1}(X_{j-1})\otimes\Q$.
At each stage $d_j$ may be chosen above any prescribed bound, with
\[
 \operatorname{Rad}(\mathfrak g_{X_{j-1}})_{\ge d_j}=0.
\]
Every $X_j$ is hyperbolic and satisfies $\Hnil(X_j)=2$.
The spaces are pairwise distinct rational homotopy types, with
\[
 \sum_q\dim H^q(X_j;\Q)=r+2+j.
\]
\end{theorem}
\begin{proof}
The letters $a_1,\ldots,a_r$ of
\eqref{q:eq:connected-sum-lie} are fixed throughout the construction. After $j$
attachments the minimal free Lie model will have the form
\begin{equation}\label{q:eq:iterated-lie-model}
 \begin{gathered}
 L_j=(\LL(a_1,\ldots,a_r,b,w_1,\ldots,w_j),\partial),\\
 \partial b=\rho,\qquad \partial w_i=p_i(a_1,\ldots,a_r),
 \end{gathered}
\end{equation}
where $|p_i|=d_i$ and $|w_i|=d_i+1$.

We also construct a finite-dimensional primitive-faithful coalgebra
model $C_j$ of length at most two, whose primitive image contains
the classes of all the $a_i$. More precisely, the quasi\hyp{}isomorphisms
used for primitive capture and for changing a homologous attaching
cycle give compatible identifications
\[
 \varphi_j:H(L_j)\xrightarrow{\cong}H(\Lc C_j),
 \qquad \varphi_j([a_i])\in E_{C_j}.
\]
At $j=0$ the models agree. At each later step the old classes are
carried along by these same comparisons; the induction below records
this identification as part of its data.

First identify the subalgebra of available classes. Put
$F=\LL(a_1,\ldots,a_r)$. Then
\begin{equation}\label{q:eq:visible-quotient}
 G_j:=\im\bigl(F\longrightarrow H(L_j)\bigr)
       \cong F/(\rho,p_1,\ldots,p_j).
\end{equation}
The auxiliary weight used in this argument is separate from the
coradical filtration and from the layer weights of a coordinated
cofibration presentation.

The denominator is the graded Lie ideal generated by the
displayed elements. To check that these are all the relations, give
each $a_i$ auxiliary weight zero and each $b,w_i$ weight one.
The differential lowers weight by one. Thus a boundary in $F$
comes from weight one. Jacobi expresses every word of weight one
as a sum of iterated adjoints by elements of $F$ applied to one of
$b,w_i$; its differential lies in the displayed ideal. Conversely,
each generator of that ideal is a boundary, and bracketing with
$F$ preserves boundaries. This proves \eqref{q:eq:visible-quotient}.

\emph{Growth of the visible quotient.}

This quotient remains infinite-dimensional. Its enveloping algebra
has $r$ generators of degree one, one relation of degree two, and
one of degree $d_i$ for each $i\le j$. Put
\[
 P_j(t)=1-rt+t^2+\sum_{i=1}^j t^{d_i},\qquad
 H_j(t)=\sum_{q\ge0}\dim U(G_j)_q\,t^q.
\]
For this homogeneous presentation, the Golod--Shafarevich
inequality\index{Golod--Shafarevich inequality}\index{Hilbert-series criterion}
asserts that $P_j(t)H_j(t)\ge1$ coefficient by coefficient.
Here is the short proof needed for this presentation. Write
$U=T(V)/(R)$, where $R$ denotes the graded vector space with one
basis element for each displayed relation. There is an exact sequence
\[
 U\otimes R\longrightarrow U\otimes V\longrightarrow U
       \longrightarrow\Q\longrightarrow0 .
\]
The first arrow separates the last letter of every monomial of a
relation and projects its prefix to $U$. The second multiplies.
To check exactness at $U\otimes V$, lift a kernel element to the
tensor algebra and multiply. The result is a sum of words $arb$
with $r$ a relation. Splitting off the last letter again, each term
with nonempty $b$ vanishes because its prefix already contains $r$.
The other terms belong to the first image. Taking dimensions in each
degree gives the claimed inequality, since the first arrow may have
a kernel.
If $H_j(1/2)$ were finite, evaluating would give
$P_j(1/2)H_j(1/2)\ge1$. But strictly increasing even degrees
$d_i\ge4$ obey $d_i\ge2i+2$, and hence
\begin{equation}\label{q:eq:gs-budget}
 \begin{split}
 P_j(1/2)
 &=1-\frac r2+\frac14+\sum_{i=1}^{j}2^{-d_i}\\
 &\le 1-\frac32+\frac14+\sum_{q=2}^{\infty}4^{-q}
 =-\frac16<0.
 \end{split}
\end{equation}
Therefore $H_j(t)$ diverges at $t=1/2$.
If $G_j$ were finite-dimensional, the graded PBW theorem would
express this series as a finite product of factors
$(1-t^n)^{-1}$ for even-degree basis elements and $1+t^n$ for
odd-degree basis elements, convergent at $1/2$. Thus $G_j$ is
infinite-dimensional. Since it is generated in degree one, Jacobi
also gives
\[
 (G_j)_n=[(G_j)_1,(G_j)_{n-1}]\qquad(n\ge2),
\]
with the right side denoting the linear span of brackets. Vanishing
in one degree would force vanishing in every higher degree.
Consequently $(G_j)_n\ne0$ for every $n\ge1$.

\emph{Choice of new relations.}

Start with $C_0$ above. Suppose $X_j$ and $C_j$ have been constructed.
The radical of $\mathfrak g_{X_j}$ is finite-dimensional, since $X_j$ has
finite rational category \cite{FHJLT1988} (see also \cite[Corollary to Theorem~35.10 and Theorem~36.5]{FHT2001}).
Choose an even $d_{j+1}\ge4$, larger than all previous $d_i$,
the degrees supporting this radical, the degrees of the primitives
of $C_j$, and any further prescribed bound.
Choose a nonzero class in $(G_j)_{d_{j+1}}$, represented by
$p_{j+1}\in F$, and use it as the attaching class.
By construction
\[
 \varphi_j(G_j)\subseteq\operatorname{Lie}(E_{C_j}),
\]
so Theorem~\ref{q:thm:high-cell} applies. Its proof, using
Lemma~\ref{q:lem:capture}, produces a finite-dimensional
primitive-faithful $C_{j+1}$ of length at most two and preserves
the original primitive classes. It also gives the free extension
\eqref{q:eq:iterated-lie-model} at stage $j+1$.
This completes the induction. Formula~\eqref{q:eq:gs-budget} makes
$G_j$ infinite-dimensional, so $\mathfrak g_{X_j}$ is infinite-dimensional.
Each $X_j$ is the rational homotopy type of a finite complex; the
elliptic--hyperbolic dichotomy therefore makes every stage hyperbolic,
including $j=0$ \cite[\S33, introduction, p.~452, and Theorem~33.2, p.~453]{FHT2001}.

All new cells have even dimension at least six. Hence the original
nonzero degree-two cup square persists, giving the lower bound
$\Hnil(X_j)\ge2$. The coalgebras $C_j$ give the reverse inequality
by Theorem~\ref{q:thm:coalgebra}. The cell decomposition is concentrated
in even degrees and each stage adds one cell, proving the Betti-number
formula and distinguishing the rational homotopy types.
\end{proof}

The same induction allows any prescribed nonzero first attaching
class of even Lie degree $d_1\ge4$. Only the requirement that $d_1$
exceed the degrees of the initial radical need then be omitted; all later degrees can be chosen above
the radical and primitive cutoffs. In particular, a prescribed
nonradical first attachment can be followed by such a sequence.

The radical condition records the connection with the density
construction of F\'elix and Parent: their argument uses nonradical
classes to retain infinite-dimensional ideals after attachments
\cite{FelixParent2003}.
It is an additional property that can be imposed on the sequence; the bound
on $\Hnil$ itself comes from the primitive-image condition.
Finiteness of the radical makes nonzero classes in sufficiently large
degrees nonradical.
The presentation \eqref{q:eq:visible-quotient} and
\eqref{q:eq:gs-budget} ensure that such classes remain available in
$\operatorname{Lie}(E_{C_j})$, which is the hypothesis that
preserves the bound on $\Hnil$. The result concerns the finite stages of this sequence of nested cell attachments.

\subsection{Cohomology and nonformality}
\begin{proposition}\label{q:prop:nonformal-tower}\index{nonformality@nonformality!primitive nonspherical class}\index{Hurewicz map}
Every $X_j$ in Theorem~\ref{q:thm:iterated-cells} with $j\ge1$ is
nonformal. Its cohomology is concentrated in even degrees and has
a basis
\[
 1,\quad x_1,\ldots,x_r,\quad u,\quad v_1,\ldots,v_j,
 \qquad |x_i|=2,\quad |u|=4,\quad |v_i|=d_i+2,
\]
with $x_i x_h=\delta_{ih}u$ and all other products of positive-degree
basis elements zero.
\end{proposition}
\begin{proof}
In a minimal free Lie model, the generators are the desuspension
of reduced rational homology, and the quadratic differential encodes
its reduced coproduct
\cite[description following Proposition~8.4, p.~456]{Neisendorfer1978}.
The Hurewicz map is projection of Lie cycles to their linear parts
\cite[\S24(b), equation~(24.3) and Proposition~24.4, p.~326]{FHT2001}. In
\eqref{q:eq:iterated-lie-model}, each $p_i$ has bracket length
$d_i\ge4$, since all $a_h$ have degree one. Thus the quadratic
part is just $\pquad b=\rho$, which gives the asserted
cohomology algebra. In particular, the homology class dual to
the new top-degree class $v_j$ is primitive.

To prove that it lies outside the Hurewicz image, recall that the Hurewicz map is induced by
projection of Lie cycles to their linear parts. A cycle of
degree $d_j+1$ with nonzero $w_j$ coefficient would be
$\lambda w_j+\eta$, where $0\ne\lambda\in\Q$ and
$\eta\in L_{j-1}$. Its differential would give
$\lambda p_j+\partial\eta=0$, contrary to the choice of
$p_j$ as a nonzero class in $H(L_{j-1})$.
Strict increase of the cell dimensions makes $w_j$ the only
generator dual to top-degree homology, so the Hurewicz map in
that degree is zero.

For a formal space, every primitive rational homology class is
spherical: the zero-differential coalgebra $H_*(X;\Q)$ is a model,
and the desuspension of each primitive is a cycle in its Quillen
cobar, with that primitive as Hurewicz image. The primitive
nonspherical top-degree class therefore obstructs formality of $X_j$.
\end{proof}

Since the cohomology in Proposition~\ref{q:prop:nonformal-tower} is
concentrated in even degrees, every defined triple Massey product of
positive even-degree classes vanishes. The same parity argument
applies to every defined odd-arity Massey product of such classes. To detect nonformality by an ordinary Massey product, we therefore
look for a product of even arity. The following choice of first
attachment provides one.

\GPReserve{17\baselineskip}
\subsection{A fourfold Massey product that persists}\label{edit:N90}
\begin{proposition}[A persistent fourfold Massey product]
\label{q:prop:persistent-massey}\index{Massey product@Massey product!fourfold}\index{Massey product@Massey product!persistence}
For $r\ge3$, take
\[
 p=[[a_1,a_2],[a_1,a_3]]\in(\mathfrak g_{B_r})_4,
 \qquad Y=B_r\cup_{\widehat p}e^6.
\]
Here $\widehat p\in\pi_5(B_r)\otimes\Q$ corresponds to
$p\in\pi_4(\Omega B_r)\otimes\Q$ under the canonical loop-space
identification. This class is nonzero and lies outside the radical. The construction of
Theorem~\ref{q:thm:iterated-cells} can be continued from $X_1=Y$ so that,
for every $j\ge1$, $X_j$ is hyperbolic, $\Hnil(X_j)=2$, and
\begin{equation}\label{q:eq:persistent-massey}
 \langle x_1,x_2,x_1,x_3\rangle=\{-v_1\}\ne\{0\},
 \qquad 0\ne v_1\in H^6(X_j;\Q).
\end{equation}
Here the sign uses $\varepsilon(a)=(-1)^{|a|}a$ and the
defining-system convention specified below.
\end{proposition}
\begin{proof}
Put $h=[a_1,a_2]$. In
\[
 U(\mathfrak g_{B_r})=\Q\langle a_1,\ldots,a_r\rangle/
                     \left(\sum_i a_i^2\right),
\]
the associative expansion of $(\ad_h)^m p$ has coefficient one on
the word $(a_1a_2)^{m+1}a_1a_3$, for every $m\ge0$.
In the iterated commutator expansion only $h^m p$ can
contribute a word ending in $a_3$, and its required final four
letters come from the term $a_1a_2a_1a_3$ of $p$.
Every monomial in an element of the ideal $(\sum_i a_i^2)$ has
adjacent repeated letters. The displayed word has none, so all
these iterated brackets survive. The ideal generated by $p$ is
therefore infinite-dimensional. Since the radical is finite-dimensional,
$p$ is nonradical. The proof of Theorem~\ref{q:thm:iterated-cells}
allows this prescribed first relation of degree four, followed by
relations of strictly increasing even degrees above all required cutoffs.

A finite cdga model makes the Massey calculation explicit. Let
\[
 \begin{split}
 A^0&=\Q,\qquad A^2=\langle x_1,\ldots,x_r\rangle,
       \qquad A^3=\langle u,v\rangle,\\
 A^4&=\langle\omega,e_{12},e_{13}\rangle,\qquad A^6=\Q z,
       \qquad du=e_{12},\quad dv=e_{13}.
 \end{split}
\]
All other positive-degree components are zero. Apart from the unit
and graded commutativity, the only nonzero products are
\begin{equation}\label{q:eq:massey-cdga}
 x_i^2=\omega\quad(1\le i\le r),\qquad
 x_1x_2=e_{12},\qquad x_1x_3=e_{13},\qquad uv=z.
\end{equation}
All other differentials are zero. Every product of three positive
elements vanishes, so the multiplication is associative; since
$e_{12}$ and $e_{13}$ annihilate $A^+$, the differential is a derivation.
Its cohomology has basis $1,[x_1],\ldots,[x_r],[\omega],[z]$.
Under this model we identify $v_1=[z]$.

To identify its rational type, put $h_{12}=[a_1,a_2]$ and
$h_{13}=[a_1,a_3]$. In the Quillen Lie cobar of $A^\#$ choose
\begin{gather*}
 a_i=s^{-1}x_i^\#,\quad b=s^{-1}\omega^\#,\quad
 U=-s^{-1}u^\#,\quad V=-s^{-1}v^\#,\\
 S=-s^{-1}e_{12}^\#,\quad T=-s^{-1}e_{13}^\#,\quad w=s^{-1}z^\#.
\end{gather*}
These signs use the graded duality of
Section~\ref{found:dual-conventions}. Their degrees are
$1,3,2,2,3,3,5$, respectively, and the differential is
\[
 \partial b=\rho,\qquad
 \partial S=U-h_{12},\qquad
 \partial T=V-h_{13},\qquad
 \partial w=[U,V],
\]
with $a_i,U,V$ closed. Set
\[
 U'=U-h_{12},\qquad V'=V-h_{13},\qquad
 w'=w-[S,V]-[h_{12},T].
\]
Then $\partial w'=p$, $\partial S=U'$ and $\partial T=V'$.
The ideal generated by $S,U',T,V'$ is acyclic: the derivation $\kappa$
of degree one with $\kappa(U')=S$, $\kappa(V')=T$ and zero on the other
generators $a_i,b,S,T,w'$ satisfies
$\partial\kappa+\kappa\partial=\mathcal E$, where $\mathcal E$ counts these four
letters. Dividing $\kappa$ by this positive weight contracts the ideal.
The quotient is therefore the model
$(\LL(a_1,\ldots,a_r,b,w'),\partial b=\rho,\partial w'=p)$
of $Y$.

One can also check primitive faithfulness directly. The
indecomposables of $A$ are $x_1,\ldots,x_r,u,v$. With the signed
primitive representatives $a_1,\ldots,a_r,U,V$ chosen above, their
classes in Lie homology are $[a_1],\ldots,[a_r],[h_{12}],[h_{13}]$.
These classes are independent: the only degree-two relation is
$\rho$, and the new relation has degree four. Thus $A^\#$ is
primitive-faithful. Together with $(A^+)^3=0$ and the nonzero cup
square, Theorem~\ref{q:thm:coalgebra} gives $\Hnil(Y)=2$ directly.

We use a sign variant of May's defining systems
\cite[Notations~1.1(c), p.~537, and Definition~1.2, p.~538]{May1969}.
For entries $a_{ij}$, $1\le i<j\le5$, with $(i,j)\ne(1,5)$, set
\[
 da_{ij}=\sum_{i<k<j}\varepsilon(a_{ik})a_{kj},\qquad
 \text{representative }\sum_{1<k<5}\varepsilon(a_{1k})a_{k5},
 \qquad\varepsilon(a)=(-1)^{|a|}a.
\]
To obtain May's bar convention $\overline a=(-1)^{|a|+1}a$, set
$A^{\mathrm{May}}_{i-1,j-1}=(-1)^{j-i-1}a_{ij}$.
The $n$\nobreakdash-fold representatives then differ by $(-1)^{n-1}$;
in particular, May's convention gives $\{v_1\}$ in
\eqref{q:eq:persistent-massey}.
For $\langle[x_1],[x_2],[x_1],[x_3]\rangle$ the entries adjacent
to the diagonal are $a_{12}=x_1$, $a_{23}=x_2$, $a_{34}=x_1$,
$a_{45}=x_3$. Take the defining-system entries $a_{13}=a_{24}=u$ and
$a_{35}=v$. The triple defining expressions are
$x_1u-ux_1=0$ and $x_2v-ux_3=0$, so take $a_{14}=a_{25}=0$.
The degrees and choices in the defining system are summarized below.
\begin{center}\small
\begin{tabularx}{\linewidth}{@{}lclX@{}}
\toprule
Entries & Degree & Choice & Condition\\
\midrule
$a_{i,i+1}$ & 2 & $x_1,x_2,x_1,x_3$ & Closed\\
$a_{13},a_{24}$ & 3 & $u,u$ & $du=e_{12}$\\
$a_{35}$ & 3 & $v$ & $dv=e_{13}$\\
$a_{14},a_{25}$ & 4 & $0,0$ & Triple expressions vanish\\
Value & 6 & $-z$ & Closed\\
\bottomrule
\end{tabularx}
\end{center}
The fourfold representative is
$x_1a_{25}-a_{13}a_{35}+a_{14}x_3=-uv=-z$.
To check the indeterminacy, observe that $A^1=0$ fixes the
degree-two representatives and $Z^3(A)=0$ fixes the entries
$a_{13},a_{24},a_{35}$. Any changes in the triple entries lie in
$A^4$, which $x_1$ and $x_3$ annihilate. Hence the indeterminacy
vanishes. This proves
\eqref{q:eq:persistent-massey} for $Y$.

All subsequent cells have dimension at least eight. The restriction map
\[
 H^q(X_j;\Q)\longrightarrow H^q(Y;\Q)
\]
is therefore an isomorphism for $q\le6$.
The fourfold product remains defined: its adjacent products vanish
and the triple obstructions lie in $H^5(X_j;\Q)=0$.
Naturality \cite[Theorem~1.5, p.~540]{May1969} sends its nonempty
set of values into $\{-[z]\}$.
The isomorphism in degree six makes the product a nonzero singleton
at every stage, as asserted.
\end{proof}

This family illustrates the use of the coalgebra characterization of
Theorem~\ref{q:thm:coalgebra}. The minimal free Lie differential
acquires terms of arbitrarily large bracket length, while
primitive capture provides coalgebra models of length two.
Primitive faithfulness is what makes these models witnesses for
strict quotients of minimal Sullivan models and hence for
$\Hnil=2$. The homotopy Lie algebra supplies and controls the
attaching classes; the full differential graded Lie model and
its primitive-faithful witnesses verify the value of the
invariant, including at all the nonformal stages. The equivalent
filtered free Lie criterion is Theorem~\ref{q:thm:lie}.

\GPReserve{11\baselineskip}
\section{When is a short model already strict?}\label{edit:N68}

\noindent\textit{From constructions to questions.}
The preceding section completed the sequence of attachments.
For the rest of the chapter we shall begin with a result already
available, identify the step at which its proof loses information
and state the question that step leaves open.

For formal spaces, Example~\ref{q:ex:formal} proves
\[
             \nilh(X)=\Hnil(X)=\nil H^+(X;\Q).
\]
Equality for formal spaces is settled, as is the entire range
$\catz(X)\le2$ (equivalently $\nilh(X)\le2$), by
Corollary~\ref{q:cor:two-cones}. Equality fails at nil-length three
by Theorem~\ref{q:thm:gap-exact}; the separator is therefore at the
first possible level. A useful next problem
is to identify further classes of nonformal spaces for which an
optimal short algebra can be replaced by a primitive-faithful
one without increasing its length.

The primitive defect tests a chosen short model: its vanishing
is exactly the condition of primitive recognition. To rule out a
shorter strict quotient one must exclude all witnesses of that
length, as in the separating example. How does the defect change under length-preserving replacements?
Terminal capture gives one controlled replacement procedure.
Understanding its extension to intermediate stages would require
new control on the weights of the later attachments.

For finite values, the difference
$\Hnil(X)-\nilh(X)$ records the gap between a minimal-model
quotient and an arbitrary short model. Determining this difference
for a given type requires both a construction and a matching
obstruction. The recognition theorem gives a language in which
to formulate each part of that calculation.

\section{Products, wedges, and cell attachments}

Proposition~\ref{q:prop:product-upper-bound} proves
\[
            \Hnil(X\times Y)\le\Hnil(X)+\Hnil(Y).
\]
It also identifies a source of sharpness for formal factors:
nonzero products in cohomology supply the matching lower bound.

\begin{remark}[An announced sphere-product example]
\label{perspectives:announced-product}
\label{edit:N69}The following result is reported in an arXiv preprint.
All proofs in this book are independent of it. The author
announces a simply connected,
closed smooth, rationally elliptic $53$-manifold $M$ with the
following invariant values
\cite[arXiv v1, Theorem~1.1 and equation~(1.6), p.~2; Theorem~8.4 and
proof of Theorem~1.1, p.~20]{ParentSphereProduct2026}:
\[
 \catz(M)=10,\qquad
 \Hnil(M)=\Hnil(M\times S^2)=\catz(M\times S^2)=11.
\]
The upper bound $\catz(M)\le10$ already follows from
$\Hnil(M\times S^2)=11$: combine $\catz\le\Hnil$ with Hess's
sphere-product formula
\cite{Hess1991} (see also \cite[Theorem~2.19]{Hess2007}). The announced equality
$\catz(M\times S^2)=11$ then forces $\catz(M)=10$.
The announced homology nilpotency values also give strict
subadditivity:\index{product of spaces@product of spaces!strict subadditivity}
\[
 \Hnil(M\times S^2)=11<12=\Hnil(M)+\Hnil(S^2).
\]
They also separate $\catz$ from $\Hnil$ among closed elliptic
manifolds and force $M$ to be nonformal by Example~\ref{q:ex:formal}.
\end{remark}

For other classes, the useful question is which primitive and
cohomological conditions force equality, and which permit a
shorter strict quotient of the tensor-product model.
One can study the defect of this inequality while retaining the
two factor markings. Such markings distinguish a quotient built
separately on the factors from one using relations between them.

For wedges, Proposition~\ref{q:prop:wedge-upper-bound} proves the
general inequality
\[
 \Hnil(X\vee Y)\le\max\{\Hnil(X),\Hnil(Y)\}.
\]
The equality case requires more. Theorem~\ref{q:thm:wedge-stabilization}
gives a complete proof that the separator $X$ satisfies
\[
 \catz(X\vee S^{17}_{\Q})=\nilh(X\vee S^{17}_{\Q})
 =\Hnil(X\vee S^{17}_{\Q})=3<4=\Hnil(X).
\]
Since $X$ is a homotopy retract of the wedge, this also proves
failure of retract monotonicity for $\Hnil$. The sphere contributes
a closed degree-$17$ direction that removes the obstruction to a
three-short strict quotient. Corollary~\ref{q:cor:wedge-dimensions}
shows that a sphere of dimension $16$, or of dimension at least
$18$, leaves $\Hnil$ equal to four. Only dimensions $2$ through
$15$ remain unexamined here when asking for the smallest single
sphere that lowers this particular example.

\label{edit:N92}The cell-attachment results of Sections~\ref{q:app:cells} and~\ref{q:app:iterated-cells} give
upper bounds under explicit hypotheses on the attaching classes.
An equality requires an additional lower bound, supplied there
by cup products. The persistent Massey product serves a different purpose. It proves nonformality. A further question is when attaching
a cell lowers $\Hnil$ and when primitive capture changes only the
presentation at the same level. This asks for an optimality criterion
for the witnesses produced by a known construction.

\section{Category and relative invariants}
\label{perspectives:category}

Definition~\ref{found:def:module-category} introduces the module
retraction invariant, and Hess's theorem identifies
$\operatorname{Mcat}_0(X)=\catz(X)$ under the finite-type hypotheses
\cite{Hess1991} (see also \cite[Theorem~2.18]{Hess2007}). For the separator of
Theorem~\ref{q:thm:gap-exact}, its value is therefore three while
$\Hnil$ is four. A relative theory must describe the extra strict
quotient data responsible for this difference.

The coordinated descriptions keep more information than the usual
contractible-cover and cone-length conditions: the primary
classes must survive and the attaching operation expressions must obey their
bounds. This suggests a relative version for a map
$f:X\to Y$, in which a marked algebraic model of $f$ replaces the
augmentation of a single minimal model. The rational sectional
category constructions recalled in Chapter~\ref{ch:foundations}
provide the comparison setting.

Definition~\ref{found:def:hnil} already gives the ideal invariant,
and \eqref{found:sectional-category-bound} recalls its rational
sectional-category bound. Carrasquel's survey recalls these
algebraic constructions and their comparison with sectional
category \cite[\S5, definition of $\Hnil(I)$]{Carrasquel2018}. Can a relative form of coordination retain
the marked source and the relevant ideal throughout this construction?

A relative recognition theorem needs a precise choice of source
and ideal. One must then prove
invariance under isomorphism of the appropriate minimal models,
identify the corresponding primitive comparison, and formulate a
relative final-independence condition. Each assertion requires an argument tracking the marked data across the factorizations used to construct comparison maps. A useful relative theory would
state which marked data survive those factorizations and prove a
recognition theorem analogous to Theorem~\ref{q:thm:recognition}.

\section{Finite verification and effective calculation}\label{perspectives:finite}

The finite-witness and finite-window theorems answer a practical
question: once a finite coalgebra witness has been chosen,
primitive faithfulness can be tested by finite linear algebra in
a bounded range of degrees. Proposition~\ref{q:prop:rank-test}
writes that test in tensor coordinates, where the differential
and the primitive columns give explicit matrices.

When $H^*(X;\Q)$ is finite-dimensional, put
$h=\max\{j:H^j(X;\Q)\ne0\}$. Proposition~\ref{q:prop:finite-witness}
already supplies a strict witness supported through degree $h$,
without increasing its nilpotency. For a fixed minimal model,
its total dimension is at most $\sum_{j\le h}\dim M_X^j$.
Thus degree and dimension bounds for a witness are available.

\paragraph{Verifying a candidate and finding one.}
The search for an ideal involves the rational subspaces of the
truncated source. A finite-dimensional vector space over $\Q$ can
have infinitely many such subspaces. The rank test settles the
question for each proposed ideal individually. Can we decide
whether \emph{some} ideal works at a smaller level, or give an
obstruction that excludes all such ideals? The separator of
Section~\ref{q:app:strict-gap} illustrates the second approach.

The local language supplies a complementary way to organize the
data. Spatial hypercovers allow one to refine overlap diagrams
without changing the reconstructed type. Marked coefficient
descent, developed in Appendix~\ref{app:descent}, controls strict
quotients over changing coefficient rings. To turn either theory
into a computational method one must carry the witness and
its bounds through the refinement. The distinction between
reconstructing a type and reconstructing its bounded witness is
a common problem for the five descriptions.
For Ganea sections the analogous question is whether one can carry
the fixed comparison and preserve the strict pushout condition under
geometric operations, or recognize the required section class directly
from prescribed attaching data. This transport problem goes beyond the existence theorem of Chapter~\ref{ch:ganea-tate}.

\section{The Varadarajan question}
\label{gp:relative-end}\label{edit:N70}
\index{Varadarajan question}%
For a fibration $F\to E\to B$ with path-connected base, Varadarajan
\cite[corollary to Theorem~2.1, p.~273]{Varadarajan1965} proved that
\[
              \cat(E)+1\le(\cat(F)+1)(\cat(B)+1).
\]
Does the same bound hold for rational homology nilpotency?
Suppose $F$, $E$ and $B$ are simply connected and of finite rational type,
with $f=\hr(F)$ and $b=\hr(B)$ finite. The question is whether
\[
                 \hr(E)+1\ \overset{?}{\le}\ (f+1)(b+1).
\]
For a product the stronger additive bound holds. For a rational odd
sphere as fiber the proposed bound is $2b+1$. What prevents us from
treating this case as a product?

In the relative Sullivan model write $Dz=e$ for the new odd generator,
where $e$ is a cocycle in $M_B$. A short quotient $q:M_B\to A$ induces
a quasi-isomorphism to $(A\otimes\Lambda z,Dz=q(e))$. Indeed, filter
both algebras by the terms without $z$ and then by the entire algebra.
The two graded maps are $q$ and its degree shift. If $e$ has a linear
term, the relative model may contain a cancellable pair. Passing to
the minimal source can destroy surjectivity, as in the two-sphere
calculation of Example~\ref{found:example:surjective-trick}.

\begin{proposition}[An odd sphere with minimal total algebra]
\label{perspectives:odd-minimal}
If the full relative Sullivan algebra
$(M_B\otimes\Lambda z,D)$ for the rational odd sphere fibration
above is itself minimal, then $\hr(E)\le b+1$.
\end{proposition}
\begin{proof}
Choose an acyclic differential ideal $I$ of $M_B$ containing
$\m_B^{b+1}$. Its extension to the total algebra has $I$ as a
subcomplex and the shifted copy $Iz$ as quotient. Both are acyclic,
so the extension is acyclic. Since the total source is minimal,
the projection is a strict quotient. Expand a product of $b+2$
positive elements in the target. At most one factor in each
nonzero term can contribute $z$ because $z^2=0$. This leaves at
least $b+1$ positive factors from the base, whose product vanishes.
Thus the quotient is $(b+1)$-short.
\end{proof}

\section{The geometric realization of the retraction index}
\label{rev:earlierGanea}
A section of a Ganea map selects a lift of each point of the base.
How far up the tower can we prescribe that lift? Let $Y$ be a pointed
connected CW complex with $0<n=\cat(Y)<\infty$. Write
$p_j:G_j(Y)\to Y$ for the Ganea maps and $i_{m,n}$ for the inclusion
of join stages. Cuvilliez, F\'elix, Jessup and Parent (CFJP)
\cite[Open Problem~1, p.~132]{CFJP2002} define $r(Y)$ as the largest
$1\le r\le n$ for which some homotopy section $\sigma$ of $p_n$ satisfies
\[
                 \sigma p_{r-1}\simeq i_{r-1,n}.
\]
\index{retraction index}\index{Ganea fibration!retraction index}%
Agreement at one stage implies agreement at every earlier stage by
precomposition. Since $G_0(Y)$ is contractible, $r=1$ always works.
Set $r(Y)=0$ when $\cat(Y)=0$.

\paragraph{The algebraic index.}
Let $M=(\Lambda V,d)$ be the minimal Sullivan model of a simply
connected CW complex $X$ of finite type. Put $\m=M^+$,
$T_j=M/\m^{j+1}$ and write $q_j:M\to T_j$ for the projection.
Take $n=\catz(X)<\infty$. Choose a semifree model of $q_n$ in
differential $M$-modules
\[
 M\lhook\joinrel\longrightarrow B=M\oplus(M\otimes U)
        \xrightarrow[\simeq]{\zeta_B} T_n,\qquad \zeta_B(U)=0.
\]
The rational retraction index $r_0(X)$ of CFJP
\cite[p.~118]{CFJP2002} is the largest $0\le r\le n$ for which
there is an $M$-linear cochain retraction $\eta:B\to M$ with
$\eta(U)\subseteq\m^r$. Equivalently, $\eta(\ker\zeta_B)\subseteq\m^r$,
since $\ker\zeta_B=\m^{n+1}\oplus(M\otimes U)$. This formulation
explains why the choice of model is immaterial. A comparison under
$M$ and over $T_n$ exists in either direction by semifreeness and
the lifting property of surjective quasi-isomorphisms. It carries
one kernel into the other.

In the author's doctoral thesis (Universit\'e catholique de Louvain,
2001, \S4.2, Question~2, pp.~46--48), the first open problem of CFJP is answered in the affirmative.
The following statement uses the indexing of the published article.

\begin{theorem}[Geometric realization of the rational retraction index]
\label{idx:theorem}
For $X$ as above, $r_0(X)=r(X_{\Q})$. More precisely, for each
$0\le m<n=\catz(X)$,
\[
 r_0(X)\ge m+1
 \quad\Longleftrightarrow\quad
 \begin{gathered}
 \text{there is a homotopy section $\sigma$ of $p_n$ on $X_{\Q}$}\\
 \text{such that $\sigma p_m\simeq i_{m,n}$.}
 \end{gathered}
\]
\end{theorem}

\begin{proof}
For $n=0$ both indices vanish. Suppose $n>0$ and fix $m<n$.
We follow the proof in the thesis, spelling out how the transition
maps behave and why passing from modules to algebras preserves the
word-length bound.

\medskip
\noindent\textit{Step 1. The map between two Ganea stages.}
Work over $X_{\Q}$ and abbreviate $G_j(X_{\Q})$ to $G_j$.
Write $W_j$ for the derived realization of $T_j$, denoted by $\widehat G_j(X)$
in Chapter~\ref{ch:ganea-tate}. Write $w_j:W_j\to X_{\Q}$
and $w_{m,n}:W_m\to W_n$ for the maps represented by $q_j$ and
the further quotient $t_{n,m}:T_n\to T_m$. The rational
decomposition of F\'elix and Halperin
\cite[Theorems~3.1--3.2, pp.~10--11]{FH1982} gives
$G_j\simeq W_j\vee S_j$, where $S_j$ is a wedge of rational spheres.
For $j=0$ take both summands to be points. With $a_j$ the inclusion
of $W_j$ and $b_j$ the projection onto it, the identities we need are
\begin{equation}\label{idx:transition}
 b_ja_j\simeq\id,\qquad p_j\simeq w_jb_j,\qquad
 i_{m,n}\simeq a_nw_{m,n}b_m .
\end{equation}

The last identity requires a comparison of the two decompositions. In the
fat-wedge description of Figure~\ref{gt:fig-fat-wedge}, repeat the last
coordinate $n-m$ times. On the homotopy pullbacks this gives the
inclusion of join stages. Indeed, on the face where the coordinates in
a nonempty set $I$ are at the basepoint, the pullback consists, up to
homotopy, of $|I|$ based paths with common endpoint. The remaining
paths have free starting point and contract to that endpoint.
Repeating the last coordinate and its path leaves the paths indexed
by $I$ unchanged. Taking the homotopy colimit over these faces
therefore includes the old join factors into the new join.

For $j>0$ use the pullback model $\Gamma_j$ of
\cite[(2.3)--(2.6) and Proposition~2.7, pp.~9--10]{FH1982}.
It has $j+1$ copies of $M$ modulo $\m^{\otimes(j+1)}$, with
path generators between adjacent copies. Repetition multiplies
the factors numbered $m,\ldots,n$ into the last factor of $\Gamma_m$
(numbering from zero) and collapses the added path models by their
augmentations over $M$. It preserves the filtration by the number of
$V$-letters in the copies of $M$, counting path generators with weight
zero. In the construction of the decomposition
\cite[pp.~12--14]{FH1982}, the quasi-isomorphisms are
\[
 \Gamma_j\longleftarrow A_j\longrightarrow A_j/J_j
                   \longleftarrow T_j\oplus L_j .
\]
Here $A_j$ consists of the scalars and the ideal generated by the
positive part of the last copy of $M$. The ideal $J_j$ contains all
weights above $j$ and lies in weights at least $j$. The extra
summand $L_j$ is represented in weight $j$, while $T_j$ comes
from the last copy of $M$. Thus $A_n$ maps into $A_m$, and
both $J_n$ and the representatives of $L_n$ disappear modulo
$J_m$ since $n>m$. On $T_n$ the induced map is $t_{n,m}$.
This is why no compatible choices of complements are needed. The
last copy of $M$ represents the projection to the base, so the map
to $X_{\Q}$ is null on the sphere summand. This proves
\eqref{idx:transition} for $m>0$, and the case $m=0$ is immediate.

The resulting diagram commutes in the homotopy category.
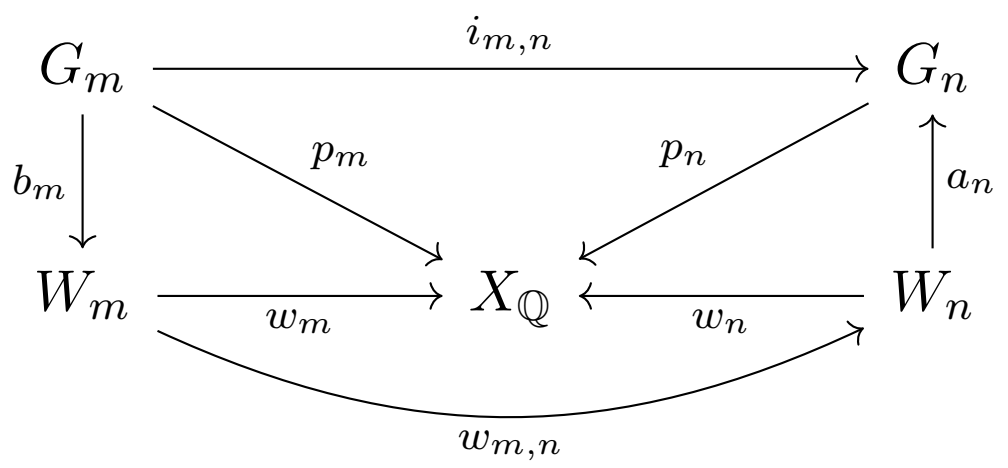
\[
\begin{tikzcd}[column sep=19mm,row sep=9mm]
G_m \arrow[rr,"i_{m,n}"] \arrow[d,"b_m"'] \arrow[dr,"p_m"] &&
G_n \arrow[dl,"p_n"']\\
W_m \arrow[r,"w_m"'] \arrow[rr,bend right=25,"w_{m,n}"'] &
X_{\Q} & W_n \arrow[l,"w_n"] \arrow[u,"a_n"']
\end{tikzcd}
\]
If $\sigma$ is the required section, $s=b_n\sigma$ satisfies
$w_ns\simeq\id$ and
$s w_m\simeq b_n\sigma p_ma_m\simeq b_ni_{m,n}a_m\simeq w_{m,n}$.
Conversely, given such an $s$, the section $\sigma=a_ns$ satisfies
$\sigma p_m\simeq a_ns w_mb_m\simeq i_{m,n}$.

\medskip
\noindent\textit{Step 2. Making the comparison strict.}
Choose a relative Sullivan model of $q_n$
\[
 M\xrightarrow{\ell} E=(M\otimes\Lambda Z,D)
      \xrightarrow[\simeq]{\zeta}T_n,\qquad \zeta(Z)=0.
\]
By contravariance, the two conditions on $s$ amount to a cdga map
$f:E\to M$ with $f\ell\simeq\id_M$ and $q_m f\simeq t_{n,m}\zeta$.
We claim that both conditions can be imposed as equalities in the diagram below.
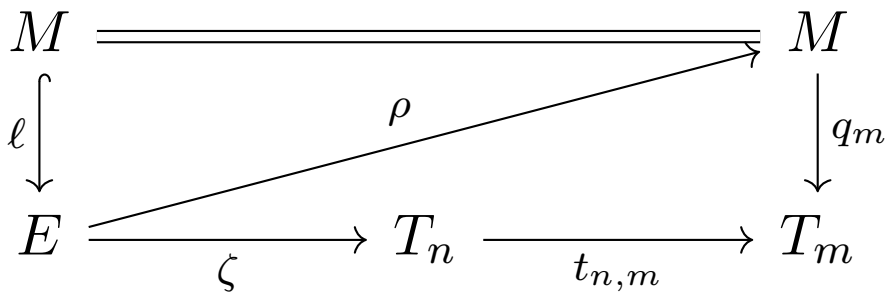
\[
\begin{tikzcd}[column sep=18mm,row sep=8mm]
 M \arrow[rr,equal] \arrow[d,hook,"\ell"'] && M \arrow[d,"q_m"]\\
 E \arrow[urr,"\rho"] \arrow[r,"\zeta"'] & T_n \arrow[r,"t_{n,m}"'] & T_m
\end{tikzcd}
\]
To see this, use the homotopy lifting argument of the author's
thesis (Lemma~1.2, p.~6). For a surjection $q:A\to C$ write
$A^I=A\otimes\Q[t,dt]$ and similarly for $C^I$. The map
\[
   A^I\longrightarrow A\times_C C^I,\qquad
   H\longmapsto (H(0),qH)
\]
is surjective by lifting the nonconstant part of a path.
Its kernel is $\ker q\otimes\ker(\mathrm{ev}_0:\Q[t,dt]\to\Q)$,
which is contractible by integration from zero. Thus a homotopy
starting at $qf$ lifts from the Sullivan algebra $E$ with initial
value $f$. Apply this to $q_m$. Its lifted endpoint $f'$ satisfies
$q_m f'=t_{n,m}\zeta$ and $f'\simeq f$.

The homotopy need not have been fixed on $M$. But
$u=f'\ell\simeq\id_M$ is an automorphism by minimality, and
$q_m u=t_{n,m}q_n=q_m$. Hence $\rho=u^{-1}f'$ makes the
diagram commute. Since $\zeta(Z)=0$, we have proved the equivalence
with existence of a cdga retraction satisfying
\begin{equation}\label{idx:threshold}
              \rho(Z)\subseteq\ker q_m
                 =\Lambda^{>m}V=\m^{m+1}.
\end{equation}
Conversely, this containment gives $q_m\rho=t_{n,m}\zeta$ on the
generators, hence on all of $E$. This is the source of the shift by one.

\medskip
\noindent\textit{Step 3. Keeping the threshold in the module comparison.}
Put $r=m+1$. We need the construction in the proof of Hess's theorem
\cite{Hess1991}, since the numerical equality
$\operatorname{Mcat}_0(X)=\catz(X)$ alone does not track $r$.
By \cite[Proposition~29.10(i),(iii), p.~394]{FHT2001} we may choose
$E$ with $Z=\bigoplus_{p\ge0}Z_p$ so that
$B=M\oplus(M\otimes Z_0)$ is a subcomplex quasi-isomorphic to $E$
and, for $p\ge1$,
\[
 DZ_p\subseteq
 \sum_{i+j=p-1} Z_iZ_j+\m Z_p+\m^n Z_{<p}+\m^{n+1}.
\]
Here $Z_{<p}=\bigoplus_{i<p}Z_i$. Taking $U=Z_0$ gives exactly the
semifree module model used in the definition of $r_0$. Restricting a retraction satisfying
\eqref{idx:threshold} to $B$ proves $r_0(X)\ge r$.

Conversely, let $\eta:B\to M$ be a module retraction with
$\eta(K)\subseteq\m^r$, where $K=\ker\zeta_B$ is acyclic.
Use the product from the proof of
\cite[Theorem~29.9, pp.~394--395]{FHT2001},
\[
             x*y=\eta(x)y+x\eta(y)-\eta(x)\eta(y).
\]
This makes $B=M\oplus\ker\eta$ a square-zero extension of $M$ and
$\eta$ multiplicative. Put $\Psi_p=\id_B+p\eta$ on $B$, identifying $M$
with its image in $B$. This cochain automorphism multiplies $M$ by
$p+1$ and fixes $\ker\eta$. Thus $K_p=\Psi_p^{-1}K$ is acyclic and
\[
             (p+1)\eta(K_p)=\eta(K)\subseteq\m^r .
\]
We construct a cdga map $\Phi:E\to(B,*)$ restricting to the identity
on $B$ as a module and satisfying $\Phi(Z_p)\subseteq K_p$.
This holds on $Z_0$ since $K_0=K$ and the new product agrees with the
$M$-action. Proceed by increasing $p$, then
by degree within $Z_p$. A term in $\m Z_p$ uses an earlier generator since $M^1=0$. Its image belongs to $K_p$ by $M$-linearity.
For the quadratic terms take $x\in K_i$, $y\in K_j$ and $p=i+j+1$. Then
\[
       \Psi_p(x*y)=\eta(x)\Psi_j(y)+\Psi_i(x)\eta(y)\in K.
\]
Moreover $\m^n K_j\subseteq K_p$, because
$(\Psi_p-\Psi_j)(a x)=(p-j)a\eta(x)\in\m^{n+r}\subseteq K$
for $a\in\m^n$ and $x\in K_j$. Finally $\m^{n+1}\subseteq K_p$.
Thus for $z\in Z_p$ the element $\Phi(Dz)$ is a cycle in $K_p$.
Indeed, the preceding inclusions place it in $K_p$, and
$d\Phi(Dz)=\Phi(D^2z)=0$. Choose a primitive in $K_p$ as $\Phi(z)$
and extend multiplicatively.
The decisive point is that division by $p+1$ leaves the ideal
$\m^r$ unchanged. Thus the composite $\rho=\eta\Phi$ satisfies \eqref{idx:threshold}.
This proves the equivalence for every $m<n$, and taking the largest
$r=m+1$ proves the theorem.
\end{proof}

\begin{example}[Agreement at the first stage]\label{idx:example}
For $X=S^3\times S^5$ the cup product of the two generators and
the product inequality give $\catz(X)=2$. In $M=(\Lambda(x_3,y_5),0)$
we have $\m^3=0$, so $q_2$ is the identity and $r_0(X)=2$.
Thus $p_2$ on $X_{\Q}$ has a section $\sigma$ with
$\sigma p_1\simeq i_{1,2}$. The extra condition at $G_1$ is
what the index detects.
\end{example}

\paragraph{Relative category of higher order.}\label{r3:ganea}
Return to a pointed connected CW complex $Y$ with $0<n=\cat(Y)<\infty$.
Doeraene's relative category of order $m$ gives another
way to read the same condition. For the basepoint inclusion,
$\operatorname{relcat}_m(*\to Y)$ is the least $k\ge m$ for which
$p_k$ admits a homotopy section $\tau$ with $\tau p_m\simeq i_{m,k}$
\cite[author's version, Definition~5 and Remark~6, p.~4]{Doeraene2016}.
\index{category!relative, of order m@relative, of order $m$}%
Every such $k$ is at least $n$, so
\[
 r(Y)=1+\max\{0\le m<n\mid\operatorname{relcat}_m(*\to Y)=n\}.
\]

\paragraph{A question about the integral projector.}
Can agreement at $G_m(Y)$ help us realize the integral
projector of Definition~\ref{c04:def} on the whole stage $L_nK$ of a minimal Kan model $K$ of $Y$?
A comparison would have to relate the two kinds of stages and
identify the homology lifts determined by the disks.
Theorem~\ref{c06:reading} separately tells us when a single subset
$Y'\subseteq L_nK$ suffices. In the Ganea problem, composing with
$p_n$ would make both maps homotopic to $p_m$. As with the two
loops in the prologue, we must compare the lifts before projecting.
\chapterfinish
\appendix\bookmarksetup{startatroot}
\chapter{Face Profiles and Integral Corrections}\label{app:read}

The proof in Chapter~\ref{ch:06} needs room in two senses.
There must be many maximal simplices, distinguishable by their
faces, and many integral primitive boundaries on the part of
the stage left available for the disks. We give both constructions
here. In the first we work on lists of vertices of a single
simplex. In the second we work degree by degree in free abelian
groups.

\chaptergoal{Prove the two existence statements used in the
nonaspherical case of the single-subset theorem.}{Prescribed
centers and side faces can be realized at the original length,
with simplices of different sizes incomparable under face inclusion. The
rank of the available primitive boundaries permits the integral
injection of Proposition~\ref{c06:move}.}

\label{edit:N71}For the construction of $Y$, use Proposition~\ref{ar:realization}
to realize the centers and their prescribed side faces, then return
to Section~\ref{c06:finish}. For the displacement of integral disks,
use Lemma~\ref{ar:rank} to obtain enough primitive boundaries in
each higher degree, then return to Section~\ref{c06:displacement}.

\section{Cocycles on two lists}\label{ar:profiles}
\index{profile of faces}
Keep $K,W,n,d,M$ as in Sections~\ref{c06:cycles} and
\ref{c06:relative}. Thus $n\ge1$, $d\ge2$ is the first index
of a nonzero higher homotopy group, and $M=\pi_dK$. Fix
$0\ne b\in M$. The construction works also when $2b=0$.
The constant $b$ in this appendix denotes a group element.
For a power of two $s\ge s_0\ge12d+40$ set
\[
                       a=4d+12,\qquad h=128s.
\]
The numerical constants will leave enough unused positions for
taking faces. Table~\ref{c06:conventions} gives their roles. We use only the
inequalities and congruences there.

On two ordered lists $U<V$ of $h$ vertices each, number the
positions separately from $1$ to $h$. We think of a position
of $U$ as a row and of $V$ as a column. Define
\[
  \alpha_i=i\bmod 2,\qquad v_i=\lfloor i/2\rfloor\bmod 2,\qquad
  F(i,j)=(\alpha_i\alpha_j+v_i+v_j)b .
\]
The periodic array $F$ distinguishes neighbors. We add a second
array to distinguish sizes. Omit margins of $14s$ positions at
each end in each list. Divide the remaining $100s$ positions
into one~hundred successive intervals of size $s$. In each
diagonal square of size $s$ put ones in positions $(k,k)$ and
$(k,k+1)$, with local indices modulo $s$. Put zero elsewhere.
Permutations of the rows within the first two squares are allowed,
independently. The resulting integral matrix $D$ is the bipartite
incidence matrix of \label{rev:F05}one~hundred disjoint cycles, each with $2s$
vertices, together with isolated vertices. Finally put
\[
                              T=F+bD+E ,
\]
where $E$ has arbitrary entries of $M$ in at most one position
of each of the first two squares and is zero elsewhere.

For increasing lists $I$ of rows and $J$ of columns of size $d-1$,
define a normalized $(d-1)$-cochain $f$ by the following values,
with zero on the remaining faces,
\[
            f(i,J)=T(i,\max J),\qquad
            f(I,j)=F(\max I,j)\quad\text{if }d>2.
\]
When $d=2$ only the first formula applies. The \emph{full profile}
is the cocycle $\delta f$. The \emph{interior profile} is its
restriction after deleting $a$ positions at either end of each
list. Since $4$ divides $a$, the residues used in $F$ are unchanged
upon renumbering the interior lists. These are exactly the choices
of profiles permitted in the definition of $B$ in
Section~\ref{c06:reserve}.

\begin{example}\label{ar:two}
For $d=2$ the entries of $T$ are the values of a cochain on
mixed edges. Its coboundary on the triangle $(i,j,j')$, $j<j'$,
is $T(i,j)-T(i,j')$. On $(i,i',j)$, $i<i'$, the value is
$T(i',j)-T(i,j)$. The first set of comparisons cancels any additive constant on a row. In a margin,
comparing columns of residues $2$ and $0$ gives $b$ on every
row. Comparing columns of opposite parity distinguishes two
successive rows even when $b$ has order two.
\end{example}

\begin{lemma}\label{ar:tests}
The full and interior profiles satisfy the three tests in
Section~\ref{c06:reserve}.
\end{lemma}
\begin{proof}
Write $H=h$ or $h-2a$, as appropriate. All indices below
are local to the lists of size $H$. In either case the margin of
width at least $14s-a$ contains more than $d+8$ positions at
each end. When a test uses only columns in a margin, the entries
$D,E$ vanish for every row, and likewise with the roles reversed.

\smallskip
\noindent\emph{The two evaluation formulas.}
For $j_1<\cdots<j_d$ the face obtained by dropping the row is
pure and contributes zero. Omitting any one of the first $d-1$
columns leaves $j_d$ as the largest index. Thus
\[
\begin{aligned}
 \delta f(i,j_1,\ldots,j_d)
 &=\left(\sum_{\ell=1}^{d-1}(-1)^\ell\right)T(i,j_d)
                         +(-1)^d T(i,j_{d-1})\\
 &=\begin{cases}
      -T(i,j_{d-1}) & d\ \text{odd},\\
      T(i,j_{d-1})-T(i,j_d)& d\ \text{even}.
   \end{cases}
\end{aligned}
\]
Put $D'=F$ for $d>2$ and $D'=T$ for $d=2$. In the other
direction the first omitted row has sign $+1$, so
\[
 \delta f(i_1,\ldots,i_d,j)
 =\begin{cases}
      D'(i_{d-1},j)& d\ \text{odd},\\
      D'(i_d,j)-D'(i_{d-1},j)& d\ \text{even}.
   \end{cases}
\]

\smallskip
\noindent\emph{Single vertices and neighbors.}
At columns of residues $0$ and $2$ modulo four,
$F(i,j)$ takes the values $v_i b$ and $(v_i+1)b$.
Their difference is nonzero. For successive rows the difference
of their entries in column $j$ is
\[
  F(i+1,j)-F(i,j)
     =\bigl((\alpha_{i+1}-\alpha_i)\alpha_j+v_{i+1}-v_i\bigr)b .
\]
Changing column parity changes this difference by $\pm b$.
For odd $d$ at least one of each pair of values is nonzero.
Place its column penultimate, with $d-2$ earlier columns and one
later column in the margin. For even $d$ use the two columns as
the final pair, again with $d-2$ predecessors. The evaluation
formulas give both required tests. Symmetry of $F$ in the margins
gives the column tests, also when $d=2$.

\smallskip
\noindent\emph{Facing endpoints.}
Take column $1$ and $d$ rows ending in $H-2,H$. The entries
there are $b,0$ because $4$ divides $H$. The second formula
gives $b$ or $-b$ on a face containing both facing endpoints.

\smallskip
\noindent\emph{Mixed difference.}
Vary $i$ between $1,2$ and $j'$ between $H-1,H$. For $d=2$
use $(i,j,j')$ with $j$ fixed before $H-1$. For $d>2$ use
$(i,k,J)$ with $k>2$ fixed and $J$ a list of $d-1$ columns
ending in $j'$, the others fixed before $H-1$. Only the term
dropping $k$ can involve both variables. For $d=3$ the terms
dropping a column use the larger row $k$, and for $d>3$ they
are zero. Up to sign the mixed difference is therefore
\[
   (\alpha_2-\alpha_1)(\alpha_H-\alpha_{H-1})b=\pm b\ne0 .
\]
The argument uses only the nonvanishing of $b$.
\end{proof}

\section{Putting a center in a simplex}\label{ar:insert}

We record a lifting observation. Let $p':D'\to D$ be a Kan
fibration with simply connected nonempty fibers, and prescribe
the image of a simplex in $D$. On a union of faces having the
homotopy type of a graph, prescribe a compatible lift of this
image. It extends to a lift on the entire simplex. Write $T$ for the union and $\beta:T\to D$ for its base
map. The contraction of the domain simplex to its first vertex,
given by the natural transformation from the constant order
map to the identity, gives an edge from a constant map to $\beta$
in $D^T$. Pull the Kan fibration $(D')^T\to D^T$ back over that
edge. The two endpoint fibers are weakly equivalent, since the
inclusions of both endpoints in $\Delta[1]$ are weak equivalences
and pullback along a Kan fibration preserves them \cite{GoerssJardine}.
The fiber at the constant map is the mapping space from $T$
into one simply connected fiber of $p'$. It is connected since
$T$ has graph type. Thus the space of lifts of $\beta$ is
connected. One lift on the whole simplex exists by lifting
from a vertex. Restriction on spaces of lifts to the union is
a Kan fibration by the mapping space lifting property. Lift a
path of restrictions to obtain the prescribed lift exactly.
In applications the union consists of full faces with
full or empty pairwise intersections and no triple intersection.
Such a union has graph type, by replacing each common face by
a point in the homotopy pushout of the inclusions. The same
argument allows a disconnected union.

\begin{lemma}\label{ar:sides}
If $\pi_1K=1$, the two side positions of Section~\ref{c06:simple}
admit the same choices of side simplex with the required profile
and constant individual lists. At sufficiently large size they
admit any prescribed finite number of distinct choices, and at
least $|\pi_eK|$ choices for any fixed $e\ge d$.
\end{lemma}
\begin{proof}
Identify each square with $s$ rows and $s$ columns in
their given orders. The two starting offsets $14s,15s$ are
multiples of four. The background $F$ agrees in local coordinates,
and permutations and exceptional entries in the two squares are
independent. Thus every cochain of a permitted square is
available at either position. We first count distinguishable
prescriptions and then lift them to actual simplices.

\smallskip
\noindent\emph{Arbitrarily many finite choices.}
In one fixed row put the two ones of $D$ at $k,k+1$ by a row
permutation, for $d+1\le k\le s-2$, and take $E=0$. For $k<k'$
the two prescriptions differ by $b$ at column $k$. When $d$
is odd use the $d$ columns $1,\ldots,d-2,k,s$. When $d$ is
even use $1,\ldots,d-1,k$. The common entries in any earlier
columns cancel in the comparison, so Lemma~\ref{ar:tests}
distinguishes the two profiles. This gives $s-d-2$ choices.
To obtain $|\pi_dK|$ choices, fix the permutation and vary one
entry of $E$ at column $k$ in the same row. Its coefficient
in the same evaluation is $\pm1$, giving an injection of $M$.

\smallskip
\noindent\emph{A higher homotopy group.}
For $e>d$ fix an unpermuted square and take $E=0$. Within
it use row $4$ and columns $8,12,\ldots,4(e+1)$, enlarging $s$
if necessary. Every mixed cochain value there is zero, since the
indices are multiples of four and columns $4,5$ are absent.
The restricted cocycle on that $e$-face is zero. Choose a simplex
with constant boundary representing any prescribed element of
$\pi_eK$. All its $d$-faces are in that boundary, so the chosen
simplex lies over the prescribed cocycle. Distinct elements
remain distinct on the $e$-face.

\smallskip
\noindent\emph{Simultaneous lifting.}
Prescribe each list as a constant simplex, and in the last case
also prescribe the $e$-face just chosen. The two lists are
disjoint, and the extra face meets each in a constant full face.
The union has graph type. Apply the lifting observation to
Lemma~\ref{c06:fib} on the whole square, using the given
profile as target. The base word is constant because $\pi_1K=1$.
Fix a lift once per prescription. The same lift can now be
placed at either side, retaining all of its faces. A difference
of profiles or a difference on the designated $e$-face forces
distinct lifts.
\end{proof}

\begin{proposition}\label{ar:realization}
Let $\sigma$ be a nondegenerate positive simplex of $B$ of
dimension $m<s$ with a partition into $n+1$ constant blocks,
allowing empty terminal blocks. There exists a simplex of
dimension $2nh+m$ with this center, having all of the following
properties.
\begin{enumerate}
\item It is nondegenerate of length $n$ with unique partition
into $n+1$ nonempty constant blocks. It has the full profiles
on the lists recovered at the separations and on the outer
pair if $n>1$.
\item With $\pi_1K=1$ the two side simplices from
Lemma~\ref{ar:sides} can be prescribed independently. Alternatively
the value of the face in Section~\ref{c06:occurrence} can be
prescribed for $e\ge d$ with the stated size bounds.
\item An auxiliary simplex of dimension $2nh$ with one central
vertex and any prescribed jumps exists with the same length,
partition and profile properties and with the indicated face
value if requested.
\end{enumerate}
Any two simplices constructed by this procedure at different
sizes are incomparable under taking faces.
\end{proposition}

\begin{proof}[Construction and local verification]
Write $A_0,\ldots,A_n$ for the blocks of $\sigma$. At separation
$i$ insert lists $U_i,V_i$ of size $h$, attaching $U_i$ to the
left block and $V_i$ to the right one. Start with the simplex
$\tau_0=\rho^*\sigma$ where $\rho$ repeats the nearest endpoint
in each original block and repeats the final vertex in the
extra terminal blocks. In the auxiliary case put the sole central
vertex in the first block and start with a simplex on the given
$n$ jumps, extended from their spine, repeating its $n+1$
vertices on the enlarged blocks.

Prescribe the word of edges of $\tau_0$ in the new simplex
$\tau$. Lift $\tau_0$ to $\widetilde K$ at the identity. For
each consecutive pair of lists and, when $n>1$, for the pair
$(U_1,V_n)$ take a cochain $f$ as above. Transport it from the
coordinates at its first row to those of the first vertex of the
whole simplex and extend by zero on all other $(d-1)$-faces.
Call the transported cochains $f_\nu$. Prescribe
\begin{equation}\label{ar:add}
          z(\widetilde\tau)=z(\widetilde\tau_0)+
                                      \delta\sum_\nu f_\nu .
\end{equation}
On each tested pair the starting simplex is a degeneracy of
one edge. No other mixed cochain contributes on that pair.
Comparison to this edge in the local coordinates of the first
row thus gives precisely the full profile. The center and each
enlarged block retain their initial values.

If prescribing two side simplices, choose the two square
parameters that gave them in Lemma~\ref{ar:sides}. If prescribing
a value with $e=d$ use row $14s+1$ and the stated $d$ columns.
The formula in Lemma~\ref{ar:tests} allows the value to be set
arbitrarily using just one exceptional entry. The boundary is
already forced by the edges in dimensions below $d$. For $e>d$
the designated row and columns are multiples of four in the
margin. The profile vanishes on the designated face. Prescribe
there a filling of the boundary of the reference degeneracy
differing by the required element of $\pi_eK$. All its $d$-faces
still agree with the prescription. In both cases the first row
of the face is connected to the start of its list by a constant
edge, so the group acts trivially along this part of the path.

Apply Lemma~\ref{c06:fib} to \eqref{ar:add} and the given
lifted edge word. Keep the center and the enlarged blocks
exactly as prescribed. Where appropriate also keep the two
side faces or the higher face of prescribed value. The lifts
agree on intersections, which are full faces or empty, and
there are no triple intersections. The lifting observation
at the start of the section gives a lift on the whole simplex.
Projecting it gives $\tau$ in $K$ itself.

Every consecutive pair forces a separation between its lists,
by Lemma~\ref{ar:tests}. The lists meet at consecutive positions.
There are already $n$ such separations, giving the length and
uniqueness of the partition. To exclude degeneracies check each
pair of neighbors. Two old neighbors within a block are
distinguished by the nondegenerate center. Two neighbors within
a list are distinguished by a common test on the opposite list.
The second test distinguishes the last row and the first column. At a junction of an old vertex and an inserted
list the two vertices project to the same old vertex. Take
$d-1$ positions in the opposite list so that $f$ is nonzero
on them and the inserted neighbor. This is possible by the
formula for $F$ in a margin. On the $d$-face given by these
positions and the two neighbors, the starting cocycle is zero
by repetition and the only new contribution is, up to sign
and transport, that nonzero value. This also works for the
single central vertex in an auxiliary simplex. If an old block
is empty between $V_i$ and $U_{i+1}$, use $d-1$ positions of
$U_i$ in the same argument. No other mixed cochain contributes.
Thus each pair of neighbors is distinguished. The dimension and the recovery
of the center follow by counting the inserted positions.
\end{proof}

\subsection{Incomparability under face inclusion}\label{ar:antichain}
\begin{proof}[Proof of incomparability in Proposition~\ref{ar:realization}]
Suppose that a simplex constructed at size $s$ is a face of
another constructed at size $t$. Use the ordered injection of
vertex sets to call the first lists \emph{extracted} and those
of the second simplex \emph{original}. The original partition
restricts to a partition into at most $n+1$ nonempty blocks.
Since the extracted length is $n$, no block disappears. Uniqueness
of the extracted partition aligns all $n$ separations in order. For every tested pair, including
the outer pair, the extracted rows lie in one original block
and the extracted columns in another. The two joining edges
agree and all changes of initial row within the block have
trivial transport. Thus comparisons below are in the same $M$.

Fix a tested pair. The original row list occupies the very
end of its block, so the extracted rows lying in that list form
a suffix. The original column list begins its block, giving a
prefix on the column side. The only mixed cochain of \eqref{ar:add} that
can affect this pair is its original counterpart, since no
other tested pair connects these two blocks.

\smallskip
\noindent\emph{Step 1. Two overlapping positions on each side force
large overlap.}
Suppose for one pair both suffix and prefix have at least two
positions. Assume more than $d$ extracted columns lie beyond the
prefix. Evaluate the last two extracted rows in turn against
$d$ of the final $d+1$ extracted columns. In the original simplex
these rows project to the same endpoint of the starting simplex.
The original mixed cochain contributes zero on the chosen face
because its columns miss the original list. Thus the difference
of the two evaluations vanishes for each choice.

All $d+1$ columns lie in the margin of the extracted profile.
Put $D_j=F(h,j)-F(h-1,j)$. For consecutive columns
$D_{j+1}-D_j=\pm b$. If $d$ is even, a consecutive window
of $d$ columns gives the nonzero difference $D_{j-1}-D_j$
at its last column $j$. If $d$ is odd, the two windows obtained
by dropping the first or last column give the negatives of two
successive $D_j$. Both cannot vanish. This proves the bound of
$d$ on columns outside the prefix. Apply the second formula of
Lemma~\ref{ar:tests} to the first two columns and the first
$d+1$ rows. The identical parity argument bounds the number of
rows outside the suffix by $d$.

\smallskip
\noindent\emph{Step 2. Recovering the square arrays.}
The central $100s$ rows and columns and substantial margins
on either side therefore all lie inside the original lists.
The starting simplex contributes zero to the relative profile
there. For odd $d$, recover each entry of $T$ in the central
rectangle by putting its column in penultimate position and
using the margins for the remaining positions. For even $d$,
compare each entry with a fixed earlier column, using $d-2$
additional positions before this column. All these positions can
be chosen in the overlap, since at most $d$ were lost at either
end and each margin has width $14s$. Write $\iota(i),\eta(j)$ for the
injections of the central rows and columns into the original
lists. For the two arrays we have proved
\[
             T_s(i,j)-T_t(\iota(i),\eta(j))=r_i .
\]
For odd $d$ the constant is zero. For even $d$ it is the
difference at the fixed earlier column. No order preservation of
the \emph{residues} of the indices is needed.

\smallskip
\noindent\emph{Step 3. One unaltered cycle forces equality of sizes.}

Remove the rows and columns meeting exceptional entries of
either array, at most four of each. The remaining row constants
are multiples of $b$ by comparison in any one remaining column.
If $b$ has infinite order identify its cyclic subgroup with
$\Z$ and pass to $\Q$. Otherwise map its cyclic subgroup to
$\F_p$ by sending $b$ to $1$, where $p$ is a prime divisor of
its order. This operation is needed only on that subgroup.
In the resulting field each periodic array has rank at most
three. Its three outer products have entries
$\alpha_i\alpha_j$, $v_i\cdot 1$ and $1\cdot v_j$, restricted
to the retained rows and columns. The same bound applies after
the two index injections. Row constants have rank at most one.
Subtracting the periodic terms gives
\[
    \operatorname{rank}\bigl(D_s-D_t|_{\rm selected}\bigr)
         \le 3+3+1=7
\]
on the retained rectangle.

There are at most four nonzero entries in each row and each
column of this difference. A basis of rows is therefore supported
on at most $28$ columns. Every other row is a combination of these basis rows
and vanishes off those columns. Applying the argument to the
transpose bounds the number of affected rows by $28$. Hence
at most $2(28+4)=64$ rows and columns together were deleted or
meet a difference. Since each belongs to just one extracted
cycle, fewer than one~hundred cycles can be affected.
An entire extracted cycle remains on which every edge occurs
in the original matrix, since $0$ and $1$ remain distinct
in the field. A simple cycle in a disjoint union of cycles
must be one whole component. Hence $2s=2t$.

\smallskip
\noindent\emph{Step 4. Small overlaps give a forbidden configuration.}
If $s\ne t$, we have proved that on each tested pair the suffix
or the prefix has at most one position. Trimming both ends of each
extracted list by $a$ removes that overlap. On each of the
trimmed pairs at least one list now misses its original
counterpart entirely. Every mixed cochain in \eqref{ar:add}
therefore restricts to zero there. The starting simplex alone
supplies all the interior profiles, simultaneously, including
the outer profile when $n>1$. In the auxiliary
case this is impossible since its restriction is a degeneracy
of an edge. In the ordinary case project onto the original
center by $\rho$. The projection is
monotone. Identifying any two positions within a list would
identify neighbors, violating the first test. Identifying
facing endpoints would kill the evaluation of the second test.
Across successive pairs at most one common endpoint can remain.
The projected lists are constant, being restrictions of old
blocks or repetitions of the terminal vertex. Their local
comparisons agree by the basepoint calculation in
Section~\ref{c06:cocycle}. This gives a forbidden configuration
at size $s$ in the center,
contrary to its membership in $B$. This proves incomparability.
At a fixed size and center dimension any face inclusion between
the constructed simplices is the identity on their ordered
positions.
\end{proof}

\section{How many primitive boundaries are available?}\label{ar:amount}

We return to the notation $C(r)$, $P_B$, $A'$, $E$ of
Proposition~\ref{c06:move}. In particular $E=A\cap C(n-1)$.
The profiles enter the rank argument only through
one bound on the sizes of blocks. For a fixed positive integer $L$, the threshold $s_0$
can be increased so that $B$ contains every simplex admitting
a partition into $n+1$ constant blocks with at most $L$ vertices
in the last one. We allow empty blocks here. A partition with
a missing block belongs to $L_{n-1}K$ anyway. This observation
will keep all our corrections inside $B$.

\begin{lemma}[Rank of integral corrections]\label{ar:rank}
In the cases of Proposition~\ref{c06:move} where $A'$ is used,
there are $m_0$ and $L$ depending on $K,n$ such that whenever
$B$ contains the simplices just described, for $m>m_0$,
\[
  \operatorname{rank}\im\bigl(\partial(P_B)_{m+1}
          \longrightarrow C(n)_m/C(n-1)_m\bigr)
          \ \ge\ \operatorname{rank}(A'_m/E_m).
\]
We can increase $s_0$ further so $B$ contains the $m_0$-skeleton
of $W$ as well.
\end{lemma}

\label{edit:N72}Our target in every sufficiently high degree is the rank on the
right of this inequality. After the upper bound in
Section~\ref{ar:infinite}, there are three cases to consult.
If some homotopy group is infinite, use Section~\ref{ar:edges}
when the fundamental group attains the largest cardinality through
degree $m$, and Section~\ref{ar:higher} when the maximum is attained
higher up. If every homotopy group is finite, go to
Section~\ref{ar:finite} for the degreewise count of cells. This last
hypothesis is stronger than finite generation in every degree.

\subsection{The upper bound in the infinite case}\label{ar:infinite}
Write $G_j=\pi_jK$, including $G_1=G$. If some $G_j$ is
infinite, then for all sufficiently large $m$ the cardinal
\[
                      \kappa=\max_{1\le j\le m}|G_j|
\]
is infinite. The number of $m$-simplices is at most $\kappa$.
This follows inductively by first choosing the finitely many
faces and then a filling of their boundary, with at most
$|G_m|$ choices in dimension $m\ge2$. Thus the required rank
is at most $\kappa$, even for $A'=A$. We need $\kappa$ boundaries that are independent
\emph{after projection modulo} $C(n-1)_m$. The constructions
below use the same method. Two $(m+1)$-simplices with the same
first and last facets agree on all proper intervals. Their
difference has zero reduced diagonal, even if one simplex is
degenerate. We then exhibit a length-$n$ facet which occurs
once, with coefficient $1$ or $-1$, in the boundary of that
difference. In each new boundary this facet is absent from all
the earlier ones. Taking the last term in a finite relation
will therefore prove the required independence.

For a uniform choice take $L=2d+4$, and take $m$ so large that
some infinite group occurs by degree $m$ and
$m+2\ge(n+1)(2d+4)+1$. This leaves room for either of the
following constructions. The maximum may switch between them as
$m$ increases.

\subsection{When the first group realizes the maximum}\label{ar:edges}
Suppose $|G|=\kappa$. On $m+2$ vertices take a first block
$F=(x_0,\ldots,x_l)$, then $n-1$ singletons, then a block
$V$ of $d$ vertices. Take $m$ large enough that $l\ge2$.
Fix $h_0\ne1$ in $G$. For any $g$ with $g\ne1$ and
$gh_0^{n-1}\ne1$ choose an $n$-simplex on the spine of jumps
$(g,h_0,\ldots,h_0)$ and repeat its vertices on these blocks.

All $d$-faces $I_i=\{x_i\}\cup V$ start with the same degenerate
value, which we call $0$. Choose a different filling $1$ of
this boundary, possible since $G_d\ne0$. This filling is
nondegenerate. The edge from $x_i$ to the first vertex of
$V$ is nonconstant. A repetition would have to be inside $V$.
Deleting one repeated vertex and putting it back would give the
original degeneracy $0$ by equality of the boundaries.

These faces can be set independently to $0$ or $1$, fixing
the blocks and retaining the edges at the end. To see this,
put $J_i=I_i\setminus\{\min V\}$. The two fillings agree on
the horn omitting $J_i$. The restriction fibration to the horn
is trivial. In its contractible fiber there is a homotopy
between the fillings fixed on that horn, inducing a loop on
$J_i$ relative to its boundary. The homotopies on the different
$I_i$ agree on $V$. Keep the blocks and all other edges fixed
and extend to the full simplex by Kan homotopy extension. If
$d=2$, $J_i$ is itself an edge and returns to its original value.

Choose a simplex $\omega$ with sequence of values
$0,0,1,0,1,\ldots$ and obtain $\omega'$ from it by changing only
the first $0$ to $1$. In this last homotopy we can fix both
extreme facets of the whole simplex. The face $J_0$ contains both
extreme vertices and the homotopy on $I_0$ is fixed on its
intersections with these facets. Consequently
\[
                        [\omega]-[\omega']\in (P_B)_{m+1}.
\]
Both simplices have short last block and they agree on every
proper interval, proving this assertion even if a simplex
normalizes to zero.

The facet of $\omega$ omitting $x_1$ has alternating sequence
$0,1,0,\ldots$. It is nondegenerate. Neighbors in $F$ are
distinguished by that sequence, neighbors in $V$ occur in a
nondegenerate face of value $1$, and all the jumps are active.
Its length is exactly $n$. The two extreme deletions cancel in
the boundary of the difference. Every other internal deletion
in $F$ from $\omega$ retains the two initial zeros, and every
internal deletion there from $\omega'$ retains the initial one.
For a deletion outside $F$ the full first block survives.
At the position of the first jump of the indicated facet there
is still an identity edge, whereas the facet has the nonidentity
edge $g$. Hence the indicated facet occurs with coefficient $-1$. All internal facets have extreme edge
$gh_0^{n-1}$. Varying $g$ gives disjoint supports for $\kappa$
boundaries, each nonzero modulo $C(n-1)$.

\subsection{When a higher group realizes the maximum}\label{ar:higher}
Now let $|G_e|=\kappa$ with $2\le e\le m$. Work in the fiber
$K^0$ of $p:K\to BG$. It consists of simplices with all edges
constant. It is simply connected and minimal, with the same
higher homotopy groups as $K$. The homotopy sequence
gives the groups, and a homotopy relative to the boundary in
the fiber is one in $K$. Length and linear independence of
its cells are unchanged in $K$.

We first explain a variation of faces in $K^0$. Start with
a simplex constant on specified blocks. For every mixed
$(e-1)$-face $J$, meaning one meeting at least two blocks,
choose a loop on its map relative to its boundary, representing
$t_J\in G_e$. Keep the blocks and the $(e-2)$-skeleton fixed.
These loops agree on intersections and extend as a homotopy of
the whole simplex. At the end all $(e-1)$-faces are unchanged.
On each $e$-face $I$ the displacement of the filling relative
to the old filling is, up to a common choice of orientation,
\begin{equation}\label{ar:variation}
                 \sum_{\substack{J\subset I\\J\ \mathrm{mixed}\\
                                  |J|=e}} [I:J]\,t_J ,
\end{equation}
where the incidence numbers are $1$ or $-1$.

Here is a verification of the formula. Restriction to the boundary
of a face is a mapping space fibration. Contract the entire
starting simplex to its first vertex, using the same contraction
on the images of all the faces. Transport in these fibrations
reduces the calculation to the constant map. The fiber for
an $(e-1)$-face then has the homotopy type of
$\Omega^{e-1}|K^0|$, whose fundamental group is $G_e$.
A loop is represented by an edge in the Kan fiber. The
boundary of $I$ pinches onto the wedge of its facets modulo
their boundaries. After suspension the component degrees of
this pinch are the incidence numbers. Applying the facet
loops and gluing in the two fillings gives \eqref{ar:variation}
by addition of sphere classes. Simple connectivity removes
the dependence on paths used to identify the groups. This proof
also allows extra facets to be fixed if none contains a face
whose loop is being changed.

Choose $n+1$ blocks of at least $2d+4$ positions on the $m+2$
vertices, the last block of size exactly $2d+4$. Across each
separation take the last vertex of the left block and the first
$d$ vertices of the right block. These $n$ consecutive intervals
are pairwise disjoint and miss both extreme vertices. Reserve
the second position of the first block, with index $i$, which
is in none of the intervals.
Start with a simplex constant on the blocks and active on each
of these intervals. For instance choose one mixed facet of
each interval, assign a nonzero $(d-1)$-cochain value on it
and zero elsewhere, and lift the coboundary via the cocycle map
of Lemma~\ref{c06:fib} restricted to the fiber over the constant
word. To prescribe the constant blocks connect them by edges in
a tree, obtaining a contractible prescribed union. All edges are
constant since we are working in $K^0$.

Vary the mixed $(e-1)$-faces independently by
\eqref{ar:variation} to obtain $\omega$. From it obtain
$\omega'$ by adding a fixed nonzero element to one parameter
$t_{J_*}$ where $J_*$ contains both extreme vertices and omits
$i$. Such a face exists since $2\le e\le m$. Keep the two
extreme facets fixed in this last variation, as neither contains
$J_*$. The two resulting simplices lie in $B$ and their chain
difference is primitive.

We make these choices $\kappa$ times, indexed by the initial
ordinal of $\kappa$. At each step require the following for
the mixed $e$-faces of the two versions.
\begin{itemize}
\item They are nondegenerate and different from all mixed
$e$-faces of earlier steps.
\item Distinct index sets give different faces, even in
comparisons between versions.
\end{itemize}
To justify the simultaneous requirements, each such $e$-face
has at least two mixed facets. In a mixed set of $e+1\ge3$
vertices at most one deletion can leave all remaining vertices
in a single block. Two distinct facets recover the whole set
by their union. Consequently the supports of the sums in
\eqref{ar:variation} are different for distinct index sets.
At a fixed boundary only finitely many degeneracies can occur,
since a repetition must equal some $s_jd_j$ of that face.
For any one face fewer than $\kappa$ values are ruled out by
degeneracy and all previous steps. Comparisons of fillings
are needed only for equal boundaries.

Order the finitely many parameters. Choose a positive integer
$t$ greater than the number of comparisons between distinct
index sets in both versions. For each parameter in order form
a list of $t$ distinct values. Whenever it is the last parameter
of a sum, avoid the forbidden individual values of the sum for
every combination of earlier lists. Its coefficient is $\pm1$,
so fewer than $\kappa$ values have been excluded. At each step the exclusions are a finite union of
sets of cardinality less than $\kappa$. This remains true even
when $\kappa$ is singular. In the resulting finite product of
lists, each unwanted equality between two different supports
holds on at most the fraction $1/t$ of the product. Fixing all other variables leaves one parameter
in only one support, with coefficient $\pm1$. There is therefore
a choice satisfying every comparison. No division in $G_e$
is involved, and at each ordinal below $\kappa$ the number of
previous steps is strictly smaller than $\kappa$.

For $e>d$ the original active intervals still have the same
$d$-faces, while for $e=d$ their activity follows from the
nondegeneracy requirement. Every internal facet of both
versions is nondegenerate. Each pair of its neighbors lies in
a mixed $e$-face, since both extreme vertices remain and there
are enough positions to complete the pair. Two different
internal deletions are distinguished by an $e$-face on the
two extremes and a position at which the resulting lists differ,
completed to $e+1$ vertices. For the deletion of $i$ in
both versions, choose one vertex outside $J_*\cup\{i\}$.
There is such a vertex since $|J_*|=e\le m$ among $m+2$
positions. Adjoining it to $J_*$ gives an $e$-face on which
the choices differ by the fixed nonzero increment with sign
$\pm1$, by \eqref{ar:variation}. Hence $d_i\omega$
occurs with coefficient $\pm1$ in the boundary of the difference.
Its length is $n$ since it retains all the active intervals.
Its restriction to any $e$-face containing both extremes distinguishes it from every term of the preceding boundaries. Extreme deletions cancel.
Taking the last term in any finite relation proves independence
modulo $C(n-1)$. This finishes both infinite cases of
Lemma~\ref{ar:rank}.

\section{Finite homotopy groups}\label{ar:finite}
We assume now that every $G_j$ is finite and $n\ge2$. The
finite case at $n=1$ was settled separately in
Proposition~\ref{c06:move}. Here both ranks in Lemma~\ref{ar:rank} are finite.
We shall get an upper bound from the partitions with $n$ blocks
and a larger lower bound by splitting one block in two. The
essential step is to pass from this supply of cells to actual
boundaries of integral primitive chains. We keep track of the
ranks lost first to the differential and diagonal, then to
primitive homology and finally to the preceding length stage.

\subsection{Counting by horn attachments}\label{ar:count}
For a fixed partition of the $m+1$ vertices into $u$ nonempty
constant blocks of sizes $k_1,\ldots,k_u$, the number of possible
simplices, including degenerate ones, is
\begin{equation}\label{ar:countformula}
       |G|^{u-1}\prod_{j=2}^m |G_j|^{
                \binom mj-\sum_{\ell=1}^u\binom{k_\ell-1}j}.
\end{equation}
In fact a horn of dimension $j\ge2$ has exactly $|G_j|$
fillings. Two fillings are homotopic relative to the horn
since restriction is a trivial fibration. Their missing facets
are homotopic relative to the boundary and coincide by minimality.
At the resulting fixed fillable boundary, fillings are a torsor
under $G_j$ as in Section~\ref{c06:comparison}.

Start with the blocks joined by an edge at each separation,
giving $|G|^{u-1}$ choices. We explain how to merge two
successive simplices of vertices $F,H$ joined by an edge $xy$,
$x\in F$, $y\in H$, by horn attachments. First adjoin the
cone from $x$ on $H$ by pairing
\[
          \{x\}\cup J\quad\text{with}\quad \{x,y\}\cup J,
                  \qquad \varnothing\ne J\subseteq H\setminus\{y\}.
\]
Then pair each face meeting both $F,H$ but missing $x$ with
its extension by $x$. In each list proceed by increasing size
of the smaller face. The other facets of the larger face have
already been included, so each pair constitutes a horn attachment.
Repeat the merging until the whole simplex is obtained.
If $u_j$ is the number of attachments in dimension $j$, then
for $j\ge2$ the number of new $j$-faces is
\[
           u_j+u_{j+1}=\binom{m+1}{j+1}-
                                 \sum_\ell\binom{k_\ell}{j+1}.
\]
Pascal's identity and descending induction give the exponents
in \eqref{ar:countformula}. The count is therefore independent of the action of $G$ on the higher groups.

Let $N_r(m)$ be the maximum of the product in
\eqref{ar:countformula}, omitting the leading $|G|^{u-1}$, for
at most $r$ blocks. We may include empty blocks with binomial
contribution zero. Each exponent is maximized at the same
partition, with the $r$ sizes as equal as possible, by discrete
convexity of the binomial coefficients. The increment of the
maximal exponent for $j$ from $m$ to $m+1$ is
\[
             \binom m{j-1}-
                \binom{\lfloor(m+1)/r\rfloor-1}{j-1}.
\]
An insufficient upper index gives zero. The increment is
nonnegative and nondecreasing. When the floor increases, the
second term grows by at most $\binom m{j-2}$, the increase of
the first term. When the floor stays fixed only the first term
can grow. If $b_j(m)$ denotes this maximal exponent, summing
$i$ increments starting at $m$ instead of zero gives
$b_j(m+i)-b_j(m)\ge b_j(i)$, since $b_j(0)=0$. We have proved
\begin{equation}\label{ar:super}
            N_r(i)N_r(j)\le N_r(i+j),\qquad
            N_r(i)\le N_r(i+1).
\end{equation}
The product is also nondecreasing when we transfer one unit of the smaller argument to the larger one.

Write $Q(m)$ for a positive polynomial bound which can change
from line to line. The number of partitions into a bounded
number of blocks is polynomially bounded in $m$, and the
factor $|G|^{u-1}$ is bounded for $u\le n+1$. In particular
\begin{equation}\label{ar:prev}
                    \operatorname{rank} C(n-1)_m\le Q(m)N_n(m).
\end{equation}

\subsection{Bounding the number of homology generators}\label{ar:homology}
For the rest of $A'_m$ we use the splitting of integral homology
into $H_m(W;\Z)$. By Lemma~\ref{appl:projection} and
Section~\ref{appl:blocks} we may use the filtration of
$\mathcal E_n(W)$ by the number of colors. For $0\le q\le n$,
Corollary~\ref{appl:loops} identifies the realization of the
diagonal $Z_q(W)$ with $(\Omega |K|)^q$ up to weak equivalence,
including all components. In particular, with $q=1$, the
simplicial path fiber $F(K)$ used there has $F(K)_i\subseteq K_{i+1}$
with $d_0$ constant, so its simplices lie in $L_1K$.

Over a field $k$, this filtration gives
\begin{equation}\label{ar:colorbound}
 \dim_k H_m(W;k)\le
 \sum_{q=0}^n\binom{n+1}{q+1}
 \sum_{i_1+\cdots+i_q=m-q}
             \prod_{\ell=1}^q\dim_k H_{i_\ell}(\Omega|K|;k).
\end{equation}
The relative homology at the attachment of $q+1$ colors
is shifted by $q$ from that of the corresponding diagonal.
Sum the resulting bounds from the long exact sequences and use
the field K\"unneth formula. The empty product contributes only
at $m=0$.

The fiber description and \eqref{ar:countformula}, applied
to the first vertex and the remaining block of $i+1$ vertices, give
\[
              \dim_k H_i(\Omega|K|;k)\le Q(i+1)N_2(i+1).
\]
For each summand of \eqref{ar:colorbound}, the sum of the
arguments $i_\ell+1$ is $m$. Since $2\le n$ and $q\le n$,
\eqref{ar:super} bounds the product by $Q(m)N_n(m)$. There are
at most polynomially many terms. The estimate is independent
of the field. For $h_m$ the least number of generators of
$H_m(K;\Z)$, the structure theorem for finitely generated
abelian groups, the splitting into $H_m(W;\Z)$, and universal
coefficients give
\[
             h_m\le\max_p\dim_{\F_p} H_m(W;\F_p)
                       \le Q(m)N_n(m).
\]
For the first inequality, the least number of generators of
a finitely generated abelian group $D$ is
$\max_p\dim_{\F_p}(D\otimes\F_p)$, as one sees by taking a prime
dividing the first nontrivial invariant factor of its torsion
part, or any prime in the torsion-free case. The splitting
remains split after tensoring, and the universal coefficient
map into homology with field coefficients is injective.
Together with \eqref{ar:prev} and the bound on $A'$ in
Proposition~\ref{c06:move}, this yields
\begin{equation}\label{ar:source}
                    \operatorname{rank} A'_m\le Q(m)N_n(m).
\end{equation}

We also need one vanishing consequence. Every component of
$\Omega|K|$ is rationally acyclic in positive degrees. The
identity component is modeled by the loops on the simply
connected cover of $|K|$. The cover is rationally acyclic
by the argument of Proposition~\ref{c06:move}, and its path
fibration has contractible total space and simply connected
base. The rational homology spectral sequence has only the
column of degree zero on the base, proving the claim. Loop
multiplication gives equivalences with the other components.
Thus \eqref{ar:colorbound} and Lemma~\ref{c06:weak} give
\begin{equation}\label{ar:vanish}
                         H_m(B;\Q)=0\qquad(m>n).
\end{equation}

\subsection{Producing actual boundaries}\label{ar:finish}
Let $R_L(m)$ be the maximum of the product in
\eqref{ar:countformula} for $n+1$ blocks with the last size
at most a fixed $L\ge d$, allowing empty blocks. For large
$m$ the maximum occurs with last size $L$ and the other
$n$ sizes balanced, by the same convexity argument. Two
estimates will be useful. For some $c>0$ and sufficiently
large $m$,
\begin{equation}\label{ar:growth}
      \frac{R_L(m-1)}{R_L(m)}\le 2^{-cm},\qquad
      \frac{R_L(m)}{N_n(m)}\ge
              2^{\binom{L-1}{d-1}(k-L)},\quad
              k\ge\lfloor(m+1)/n\rfloor ,
\end{equation}
where $k$ is a largest block of an optimal partition for
$N_n(m)$. For the first estimate the exponent of $|G_d|$
increases by
\[
        \binom{m-1}{d-1}-
             \binom{\lfloor(m-L)/n\rfloor-1}{d-1}.
\]
This is at least $cm$ for large $m$ since $d\ge2$ and
$n\ge2$. All other exponents are nondecreasing and $|G_d|\ge2$.
For the second estimate take the block of size $k$ last and
split it into $k-L,L$. In the expansion of $\binom{k-1}d$
with $k-1=(L-1)+(k-L)$, the term
$\binom{L-1}{d-1}(k-L)$ remains after subtracting
$\binom{L-1}d+\binom{k-L-1}d$. Again the other exponents are nondecreasing.

Denote by $D_m$ the subgroup of normalized chains generated
by $m$-simplices admitting one of these partitions with last
size at most $L$. Faces preserve the
property when empty blocks are allowed. Thus $D$ is a subcomplex of $C(B)$. Its rank in degree $m$ is
at least
\[
                        R_L(m)-Q(m)R_L(m-1).
\]
In fact any degenerate simplex counted is a degeneracy of a
face still having that property, and there are at most $m$
choices of the degeneracy index. The target of the boundary
on this subcomplex has rank at most $Q(m)R_L(m-1)$. The
target needed for its reduced diagonal has rank at most
$Q(m)N_n(m)$. Both factors of a nonzero reduced cut lie in
$C(n-1)$, and \eqref{ar:prev} and \eqref{ar:super} apply to
their dimensions summing to $m$. Apply rank-nullity to
$(\partial,\bar\Delta)$ restricted to $D_m$. Its simultaneous
kernel $U_m$ consists of primitive cycles in $D_m$, with
\[
 \operatorname{rank}U_m
       \ \ge\ R_L(m)-Q(m)\bigl(R_L(m-1)+N_n(m)\bigr).
\]
Here and below the polynomial $Q$ can absorb a fixed number of
additional terms. In particular, different partitions that
happen to give the same simplex cause no overcount in the lower
bound. That bound used one maximizing partition only.

A primitive cycle bounding in $B$ might require a nonprimitive
filling. We must subtract the possible homology of the primitive
complex itself. On reduced chains use the short exact sequence
\[
        0\longrightarrow P_B\longrightarrow\overline{C(B)}
             \xrightarrow{\bar\Delta}\im\bar\Delta
             \longrightarrow 0 .
\]
By \eqref{ar:vanish}, for $m>n$ we have
\[
 \dim_\Q H_m(P_B\otimes\Q)
    \le\operatorname{rank}\im(\bar\Delta|_{C(B)_{m+1}})
    \le Q(m)N_n(m).
\]
For the last inequality the two factors now have dimensions
$i$ and $m+1-i$, where $1\le i\le m$. Discrete convexity gives
$N_n(i)N_n(m+1-i)\le N_n(1)N_n(m)$, including the cuts at a
single edge. This accounts for all bidegrees.

To see exactly which boundaries this gives, put
$J_m=U_m\cap\partial(P_B)_{m+1}$. The quotient $U_m/J_m$
injects into $H_m(P_B)$. The kernel of projection of
$J_m$ to the length quotient is contained in $C(n-1)_m$.
Thus
\[
\begin{aligned}
 &\operatorname{rank}\im\bigl(\partial(P_B)_{m+1}
                         \to C(n)_m/C(n-1)_m\bigr)\\
 &\qquad\ge \operatorname{rank}U_m-\dim_\Q H_m(P_B\otimes\Q)
                           -\operatorname{rank}C(n-1)_m .
\end{aligned}
\]
Combining the estimates bounds this image rank below by
\[
             R_L(m)-Q(m)\bigl(R_L(m-1)+N_n(m)\bigr).
\]
Each ratio in \eqref{ar:growth} implies that the corresponding
error divided by $R_L(m)$ tends to zero even after multiplication
by a polynomial. The displayed lower bound therefore exceeds
\eqref{ar:source} for all $m$ above a fixed threshold. The subgroup $J_m$ consists of actual integral
boundaries of primitives. Tensoring with $\Q$ was used only to
calculate ranks of subgroups.

This proves Lemma~\ref{ar:rank}. The bound on $m_0$ depends on
the fixed block sizes and the groups of $K$. After making these
choices we can increase $s_0$ to retain the entire prescribed
skeleton and all simplices with the specified short last block.
The integral corrections of \eqref{c06:phi} are then available
in all degrees.
\chapterfinish
\chapter{Length Layers and Primitive Chains}\label{app:layerchapter}

The first length stage consists entirely of primitive chains in positive
degrees. Higher stages can contain new primitives, since a difference
of simplices can cancel every cut. Can these new chains kill an old
primitive class or create an additional one? We calculate the relative
chains of successive stages by recording constant blocks. Two different
trees on the blocks are useful. A star describes the boundary, whereas
a path describes the Alexander--Whitney diagonal. Comparing the two
trees will allow us to pass from a calculation in relative homology
to a filling statement for actual primitives.

\chaptergoal{Determine the effect of the geometric length filtration
on primitive chains and on the bar--cobar comparison.}{The iterated
diagonal identifies the homology of the $r$th layer with the homology
of the $r$-fold tensor power of the first reduced stage. This gives
quasi-isomorphisms on primitives at every stage and on the corresponding
bar truncations.}

\section{The three comparison maps}\label{appl:statement}

For the comparison theorem let $K$ be a $1$-reduced Kan complex.
Two constructions have wider scope. Section~\ref{appl:resolution}
treats the resolution of a reduced simplicial set, including
subsets which need not be Kan. Section~\ref{appl:concat} treats
integral chains on any reduced Kan complex. These two sections
also supply the tools used in Chapters~\ref{ch:07} and~\ref{ch:06}.
Write
\[
 C=C_*^{\mathrm{AW}}(K;\Q),\qquad
 C_r=C_*(L_rK;\Q),\qquad P=\Prim(C),\qquad P_r=P\cap C_r .
\]
An index $r$ on $C_r$ or $P_r$ records length. We write $(C_r)_m$
for a chain group of homological degree $m$. Here $C_r$ is
$C(r)\otimes\Q$ in the integral notation of Chapter~\ref{ch:04}.
Unless indicated otherwise tensor products are over $\Q$. The notation $\bar C$ means the reduced chains, and
$P=\ker(\bar\Delta\colon\bar C\to\bar C\otimes\bar C)$. Thus
$C_0=\Q 1$, $P_0=0$ and $P_1=\bar C_1$. An exponent on the reduced
diagonal counts output factors, with $\bar\Delta^{(1)}=\id_{\bar C}$.
We follow Chapter~\ref{ch:04} in writing $\bar\Delta^{(k)}$ for
the map also denoted by $\bar\Delta^{[k]}$ in Chapter~\ref{ch:10}.

Recall the estimate for consecutive intervals from
\eqref{c04:budget}. We will use it in the form
\begin{equation}\label{appl:weight}
 \bar\Delta^{(k)}\bar C_r\ \subseteq\
 \sum_{\substack{a_i\ge1\\ \sum a_i\le r}}
       \bar C_{a_1}\otimes\cdots\otimes\bar C_{a_k}.
\end{equation}
An active subdivision of any one interval can be combined with
active subdivisions of the others. This is the reason for the
\emph{sum} in the estimate. In particular $\bar\Delta^{(r)}$
on positive chains of $C_r$ lands in $P_1^{\otimes r}$ and vanishes
on the preceding stage. Write $s$ for suspension and set $A=\Omega C$,
the associative cobar algebra. Its augmentation ideal is $\bar A$.

\begin{theorem}[Length layers and primitive chains]\label{app:layers}
\index{primitive chains!comparison at each length}
\index{length@length!successive layers}
For every $r\ge1$ the following maps are quasi-isomorphisms.
\begin{equation}\label{appl:maps}
\begin{aligned}
 D_r\colon C_r/C_{r-1}&\longrightarrow P_1^{\otimes r},
    & [c]&\longmapsto\bar\Delta^{(r)}c,\\
 s^{-1}P_r&\longrightarrow\bar A,
    &s^{-1}p&\longmapsto s^{-1}p,\\
 \eta_r\colon C_r&\longrightarrow B_{\le r}A,
    &c&\longmapsto\eta_C(c).
\end{aligned}
\end{equation}
Here $\eta_C$ is the bar--cobar unit and $B_{\le r}$ uses the
number of bar factors. In particular
\[
 H_*(P_r/P_1)=0,\qquad
 \kappa_r(K):=\ker\bigl(H_*(s^{-1}P_r)\to H_*(\bar A)\bigr)=0.
\]
A primitive
cycle of $C_r$ whose desuspension bounds in $\Omega C$ already
bounds in $P_r$. Neither minimality of $K$ nor a finiteness
assumption is required.
\end{theorem}

\label{edit:N73}Read the three rows of \eqref{appl:maps} in order. Comparing the
layers by $D_r$ gives the homology calculation on primitives in
Section~\ref{appl:primitive}. The inclusion $s^{-1}P_r\to\bar A$
then lets us fill a primitive error and adjust the filling in the
same stage, as required by Proposition~\ref{c10:rectification}.
Finally $\eta_r$ identifies the homology map with values in the
short stage itself in \eqref{c10:eg}. Section~\ref{c10:chains}
explains why the last two maps must both be available.

The second map sends a primitive to a single cobar generator. The
quadratic part of its differential is zero. For the third map, the
component of $\eta_C(c)$ with $k$ bar factors is obtained from
$\bar\Delta^{(k)}c$ by placing each desuspended factor in a separate
bar position. Estimate~\eqref{appl:weight} shows directly that
$\eta_r$ has the stated target. We give the signs below.

The proof has three steps. First we compute $D_r$, including its
action on homology. We next decompose the graded coalgebra $C$ by
concatenating simplices. This will let us recover the homology of
$P_r$ from that of the length layers. Finally we analyze the two
algebraic maps by filtrations on words.

\section{A resolution by ordered blocks}\label{appl:resolution}\label{rev:P3}

Let $T$ be any reduced simplicial set. A coloring of
$x\in T_m$ is a weakly increasing function $c\colon[m]\to[r]$.
We call it admissible if $x$ is constant on every nonempty fiber.
Colors may be absent. Put
\[
 \mathcal E_r(T)_m=\{(x,c)\mid x\in T_m,\ c\text{ admissible}\}.
\]
The operators act on both coordinates by restriction. The image
of the projection forgetting $c$ is $L_rT$ by
Proposition~\ref{c04:blocks}. In particular, if $T\subseteq L_rK$
that image is all of $T$. The blocks of a coloring are disjoint.
Intervals in an Alexander--Whitney cut share endpoints. We will
need the precise relation between these conventions.

\begin{lemma}[Simplex criterion]\label{app:simplexcriterion}
If a simplicial map $f\colon T\to U$ has weakly contractible pullback
over every simplex $\Delta[m]\to U$, it is a weak equivalence.
\end{lemma}
\begin{proof}
We show that $T\times_U V\to V$ is a weak equivalence for every
$V\to U$. Compute coproducts and pushouts over $U$ degree by
degree, separately over each element of $U_m$. Pullback selects
the corresponding fibers, so it preserves these constructions.
It also preserves inclusions.

Build $V$ by its simplicial skeleta. The square attaching a coproduct
of standard simplices along their boundaries is a pushout in simplicial
sets by the nondegenerate decomposition, Theorem~\ref{c01:ez}.
The assertion holds for a coproduct of simplices by hypothesis. For
the boundaries and the preceding skeleton use induction on dimension,
starting with the empty set. The comparison of pushouts is a weak
equivalence by the gluing lemma, since the boundary inclusions
and their pullbacks realize as subcomplex inclusions. At the union
of the skeleta the assertion follows by compactness of spheres,
disks and homotopies in CW complexes. More explicitly, a compact
subset lies in a finite subcomplex, hence in a finite stage of the
union, also for the pullback filtration. Set $V=U$.
\end{proof}

\begin{lemma}\label{appl:projection}
The natural projection $\omega_r\colon\mathcal E_r(T)\to L_rT$
is a weak equivalence. In particular it resolves every nonempty
simplicial subset $T\subseteq L_rK$ of a reduced simplicial set.
\end{lemma}
\begin{proof}
Fix a simplex $x\in (L_rT)_m$ and choose one admissible coloring
$c_0$ of it. In the pullback over $x$ a simplex is a pair
$(\theta,c)$, where $\theta\colon[p]\to[m]$ and $c$ is an
admissible coloring of $\theta^*x$. Both $c$ and $c_0\theta$
are bounded above by their pointwise maximum $b$, which is itself
admissible. On each interval of constancy of $b$, a coloring attaining
the maximum at the first position retains that value throughout.

For either of the two smaller colorings $a$, replace $a$ by $b$
on a final segment of $[p]$ specified by a map $[p]\to[1]$. The
result is weakly increasing. A block crossing the change lies in a
single block of $a$, since $a$ is increasing and $a\le b$. This
rule commutes with restriction, so it gives a simplicial homotopy.
The identity and the map $(\theta,c)\mapsto(\theta,c_0\theta)$
are therefore homotopic after realization, by
Corollary~\ref{c01:cylinder}. The latter factors through $\Delta[m]$.
Lemma~\ref{app:simplexcriterion} applies.
\end{proof}

\subsection{Filtration by occupied colors}\label{appl:blocks}

For $q+1$ blocks in their given order form the multisimplicial set
\[
 \mathcal Z_q(T)_{p_0,\ldots,p_q}
   =\{x\in T_{q+\sum p_i}\mid x|_{B_i}=*
                       \text{ for }0\le i\le q\},\qquad
 Z_q(T)=\operatorname{diag}\mathcal Z_q(T).
\]
Here $B_i$ is the $i$th block of $p_i+1$ consecutive vertices.
The operators act in their respective blocks. In particular
$Z_0(T)=*$. Write $U_q(T)$ for the subspace of
$|\mathcal E_r(T)|$ in which at most $q+1$ colors occur, with
$U_{-1}(T)=\varnothing$. This is a finite filtration ending at $q=r$.

For each list $I\subseteq[r]$ of $q+1$ colors attach to $U_{q-1}(T)$
one copy of
\[
 \partial\Delta^q_{\rm top}\times |Z_q(T)|
       \ \lhook\joinrel\longrightarrow\
 \Delta^q_{\rm top}\times |Z_q(T)|.
\]
We identify $|Z_q(T)|$ with the iterated realization by
Theorem~\ref{c03:diagonal}. To see the attaching map, let $t_i$
be the total mass of block $i$ and $v_{ij}$ the barycentric
coordinates within it. Give vertex $j$ of this block mass $t_iv_{ij}$.
When $t_i=0$ delete the whole block and its color. Deleting several
blocks in either order gives the same point. These formulas give
a pushout since they respect every identification within a block
and account for the loss of every empty block. More explicitly,
on a simplex the products of standard simplices in these coordinates
map onto it, with inverse on positive masses given by division
by $t_i$. This is a quotient map by compactness and Hausdorffness.
The final topology of realization therefore gives the pushout
topology as well.

The displayed inclusion is a cofibration. The gluing lemma
consequently gives a weak equivalence on the spaces of pairs
whenever a map induces a weak equivalence on each $Z_q$,
$0\le q\le r$. For homology, excision and the orientation of
$\Delta^q_{\rm top}$ give, naturally and for any coefficient
group $M$,
\begin{equation}\label{appl:attachments}
 H_m(U_q(T),U_{q-1}(T);M)
 \cong \bigoplus_{\substack{I\subseteq[r]\\ |I|=q+1}}
             H_{m-q}(Z_q(T);M).
\end{equation}
In particular the comparison uses the relative groups and the
maps between them, with no splitting of the filtration assumed.

\subsection{Restrictions to pairs of blocks}

Now let $K$ be a reduced Kan complex. For $0\le q\le r$,
$\mathcal Z_q(L_rK)=\mathcal Z_q(K)$ since the blocks themselves
witness the length bound. Abbreviate $Z_q=Z_q(K)$ and $Z=Z_1$.

\begin{lemma}[Tree restrictions]\label{appl:tree}
For a tree $\tau$ on the $q+1$ colors, $q\ge1$, restriction to the
pairs indexed by its edges is a trivial Kan fibration
\[
            \rho_\tau\colon Z_q\longrightarrow
               \prod_{\{i,j\}\in\tau,\ i<j} Z .
\]
\end{lemma}
\begin{proof}
Consider the lifting problem for
$\partial\Delta[m]\hookrightarrow\Delta[m]$. Label the vertices of
the simplex of dimension $(q+1)(m+1)-1$ by pairs $(i,k)$ in
lexicographic order. Write $\Delta[S]$ for its full face on a
subset $S$ of the vertices. The specified edges of $\tau$ prescribe
a map on
\[
                     B=\bigcup_{\{i,j\}\in\tau}
                                      \Delta[B_i\cup B_j].
\]
These maps agree on the common blocks, which are constant. The
specified boundary prescribes the faces $A_k$ obtained by removing
position $k$ in every block. The simplicial identities and the
commutative lifting square say exactly that the prescriptions agree
on all intersections.

The space $|B|$ is contractible. Add the edges of the tree starting
at one vertex and attaching each new edge along its old endpoint.
The corresponding simplex is attached along one whole block.
Every nonempty intersection of the $A_k$ is a simplex, and its
intersection with $B$ is the same tree construction on shorter
nonempty blocks. For $m>0$, the intersection of all the $A_k$ is
empty. Thus the nerve of the finite cover by $B$ and the $A_k$ is
a cone over $\partial\Delta[m]$. The nerve lemma for subcomplexes
gives contractibility. For $m=0$ only $B$ occurs. The inclusion
of the prescribed union in the large simplex is consequently a
trivial cofibration. The Kan property of $K$ gives an extension.
It has constant blocks since every block already belongs to $B$.
This proves the boundary lifting property in all dimensions.
\end{proof}

\begin{corollary}[All components of the loop space]\label{appl:loops}
For a reduced Kan complex $K$ and $0\le q\le r$ there is a natural
weak equivalence, given by a zigzag,
\[
                 |Z_q(L_rK)|\simeq(\Omega|K|)^q .
\]
\end{corollary}
\begin{proof}
For $q=0$ both sides are points. For $q>0$ the path of consecutive
colors in Lemma~\ref{appl:tree} reduces the question to $Z$.
Use the simplicial path object with $j$-simplices $K_{j+1}$,
faces $d_{i+1}$ and degeneracies $s_{i+1}$. It contracts by the
extra degeneracy $s_0$. Projection $d_0$ to $K$ is a Kan fibration
since a lifting problem for a horn prescribes $d_0$ and all but
one of the remaining faces. The fiber
$F(K)_j=\{x\in K_{j+1}\mid d_0x=*\}$ thus models the whole based
loop space \cite{GoerssJardine}. Its simplices, viewed in $K$,
lie in $L_1K$.

Regard $F(K)$ as constant in a first simplicial direction.
Repeating the initial vertex to form a first block gives a
bisimplicial map into $\mathcal Z_1(K)$. For a fixed first block
$U$, choose one vertex $v$ of it. Restriction to $v$ and the
second block is a left inverse in the second variable, and is
a trivial fibration. To check the lifting property for a boundary
with second block $V$, consider the prescribed subcomplex
\[
       (\Delta[U]*\partial\Delta[V])\ \cup\ (\{v\}*\Delta[V]),
\]
where $*$ here denotes the join. The pieces and their intersection
are contractible, including for one vertex in $V$, when the first
piece is just $\Delta[U]$. The inclusion into the whole simplex
is a trivial cofibration, so the prescribed map extends into $K$.
Repetition is therefore a weak equivalence for each fixed first
degree. Theorem~\ref{c03:diagonal} applied to this natural map
gives the weak equivalence $F(K)\to Z$. No choice of $v$ enters
the map on diagonals.
\end{proof}

\subsection{Two relative complexes}

Return to the $1$-reduced Kan complex $K$ of
Theorem~\ref{app:layers}. Write $\mathcal E_j=\mathcal E_j(K)$.
Include $\mathcal E_{r-1}$ into $\mathcal E_r$ using the first $r$ colors, omitting
the last color $r$. For $r\ge1$, the long exact sequences of pairs
give a quasi-isomorphism
\begin{equation}\label{appl:relative}
             M_r=C_*(\mathcal E_r,\mathcal E_{r-1};\Q)
          \xrightarrow{\ \omega\ } Q_r=C_r/C_{r-1}.
\end{equation}
Now let $J_r$ be the quotient of $C_*(\mathcal E_r;\Q)$ by the chains
carried by pairs omitting \emph{any} color. Set $J_0=C_*(\mathcal E_0;\Q)$.
The projection factors as
\[
                        M_r\xrightarrow{p_r}J_r
                              \xrightarrow{a_r}Q_r .
\]
In fact forgetting the colors of a pair with at most $r$ occupied
colors gives a simplex of $L_{r-1}K$. For $r=1$ we can identify
$Q_1$ with $P_1$ by removing the coaugmentation. The two quotients
have different uses. The complex $M_r$ computes the geometric layer.
The complex $J_r$ makes all $r$ successive cuts visible.

Put $H=H_*(Z;\Q)$. Since $K_1=*$, the simplicial set $Z$
has one vertex and $H=\Q1\oplus\bar H$ with $\bar H$ in positive
degrees. We will use the star with center the last color and the
path of consecutive colors. On the star, deleting an earlier
color deletes an edge. On the path, two consecutive edges meet
in the block in which one must choose a cutting vertex.

\GPReserve{14\baselineskip}\section{The image of the last column}\label{appl:lastcolumn}

\label{edit:N74}For a first reading, keep the three colors in
Example~\ref{appl:three} in view. Write $ij$ for the edge joining
colors $i$ and $j$. The star has edges $02,12$. Removing $0$ or
$1$ deletes one edge. On the path with edges $01,12$ the common
block is $1$, where the cut in Section~\ref{appl:path} occurs.
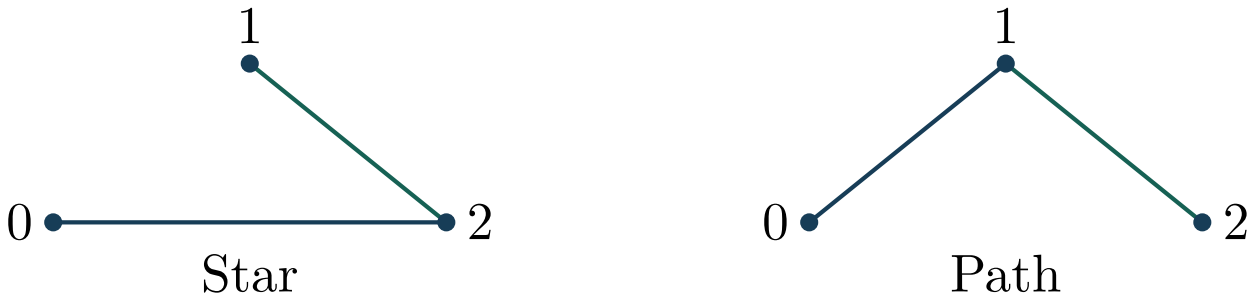
\begin{center}
\begin{tikzpicture}[x=1cm,y=1cm]
\foreach \u/\name in {0/Star,5/Path} {
 \begin{scope}[shift={(\u,0)}]
 \coordinate (x) at (0,0);
 \coordinate (y) at (1.3,1.05);
 \coordinate (z) at (2.6,0);
 \draw[thick,gpgreen] (y)--(z);
 \ifnum\u=0\relax\draw[thick,gpblue] (x)--(z);\else\draw[thick,gpblue] (x)--(y);\fi
 \foreach \p/\lab/\pos in {x/0/left,y/1/above,z/2/right}{
 \fill[gpblue] (\p) circle (1.7pt) node[\pos,black] {\small $\lab$};}
 \node[below] at (1.3,-.08) {\small\name};
 \end{scope}
}
\end{tikzpicture}
\end{center}

\subsection{How the signs enter}

Filter $M_r$ by the number of occupied colors, with column $q$
containing $q+1$ colors. Taking a face can either preserve this
number or decrease it by one. A list of occupied colors is a subset
$I\subseteq[r]$ containing $r$, since all pairs missing $r$ have
already been divided out. For each list of cardinality $q+1$ we
obtain in the associated graded complex a copy of $J_q$, by
relabeling the occupied colors in order.

Let $N_q$ be the total normalized chain complex of $\mathcal Z_q(K)$.
First normalize in each of the $q+1$ directions. In multidegree
$(p_0,\ldots,p_q)$ take the sum of the boundaries in the individual
directions, giving the $i$th boundary the extra sign
$(-1)^{\sum_{j<i}p_j}$. A pair $(x,c)$ is degenerate exactly when
a repetition in $x$ occurs inside one of the blocks of $c$. A
repetition across a change of color can disappear on forgetting
$c$, yet the pair may survive normalization. Thus the bases of
$J_q$ and $N_q$ correspond, with a difference of $q$ in degree.

We take $\partial(s^q x)=(-1)^q s^q\partial x$. The basis
correspondence gives a chain isomorphism
\begin{equation}\label{appl:sign}
        J_q\longrightarrow s^q N_q,\qquad
        (x,c)\longmapsto
        (-1)^{\sum_{i=0}^q(i-q)p_i}s^q x .
\end{equation}
To check the sign, note that the first vertex of block $i$ in $x$ has index
$i+\sum_{j<i}p_j$. Decreasing $p_i$ by one changes the sign
of the identification by $(-1)^{i-q}$, as required by the
suspension.

We use the Eilenberg--Zilber theorem in its multisimplicial form.
The homology of the total normalized complex is naturally the
homology of the diagonal. To see the comparison geometrically,
realize one direction at a time. A simplex which is nondegenerate
in each direction contributes a product of simplices. The interiors
of these products give the cells by the unique degeneracy
decomposition in each direction. Operators in distinct directions
commute, and a degeneracy in one direction has a left inverse
commuting with the others. Thus the test in each direction is invariant under the removal of repetitions in another. The product orientation
gives exactly the total boundary above. Iteration of
Theorem~\ref{c03:diagonal} identifies this realization with that
of the diagonal. In particular a product comparison on total
chains is given by Alexander--Whitney in the separate variables
and the graded permutation of the resulting factors. In each
variable the inverse on homology comes from the shuffle subdivision
of a product of simplices. These comparisons may be applied one
variable at a time, since they are natural in the remaining
variables and all the complexes are in nonnegative degrees.

\subsection{Losing one color}

Take homology first for the differential preserving the columns.
By \eqref{appl:sign}, Lemma~\ref{appl:tree} for the star, and
the K\"unneth theorem, the column $q$ of the first page of the
filtration spectral sequence has a summand
\begin{equation}\label{appl:star}
           s^qH_*(Z_q;\Q)\ \cong\
           s^q\bigotimes_{i\in I\setminus\{r\}} H
\end{equation}
for each list $I$ of size $q+1$ containing $r$. The order of
the factors is the order of the colors. These are the \emph{star
coordinates}.

The differential going to column $q-1$ deletes one singleton
block. Deleting the last one gives zero in $M_r$. To delete
the block in position $i<q$, numbered from zero, regard the
target of the block restriction as constant in direction $i$.
In normalized chains this map gives zero for $p_i>0$ and forgets
the block for $p_i=0$. The change in the exponent in
\eqref{appl:sign} is $\sum_{j<i}p_j$ modulo two. Combining this
with the index of the deleted vertex leaves precisely $(-1)^i$.
In the star all the pairs involving the terminal color and a
retained color remain unchanged. Consequently the homology map
applies the augmentation $H\to\Q$ in the deleted position,
with the sign just found.

\GPReserve{17\baselineskip}
\begin{example}[Three available colors]\label{appl:three}
For $r=2$ write the groups in order of decreasing column,
suppressing the suspensions. The horizontal complex in star
coordinates is
\[
   H\otimes H\ \xrightarrow{\ d_1\ }\
         H_{\{1,2\}}\oplus H_{\{0,2\}}
         \ \xrightarrow{\ d_1\ }\ \Q_{\{2\}},
\]
where the subscripts indicate the retained colors. With
$\epsilon\colon H\to\Q$ the augmentation, its formulas are
\[
 x\otimes y\longmapsto
    \big(\epsilon(x)y,-x\epsilon(y)\big),\qquad
 (u,v)\longmapsto\epsilon(u)+\epsilon(v).
\]
The tensor $1\otimes1$ maps to $(1,-1)$, generating the kernel of
the sum on the two copies of $\Q$. For $z\in\bar H$, the two tensors
$1\otimes z$ and $z\otimes1$ account for the two copies of
$\bar H$ in the middle. The classes remaining are precisely
$\bar H\otimes\bar H$ in the left column. The sign in front of
$x\epsilon(y)$ is essential even in this smallest case with
more than one cut factor.
\end{example}

\begin{lemma}\label{appl:edge}
In star coordinates the map
\[
       H_*(p_r)\colon H_*(M_r)\longrightarrow
           H_*(J_r)\cong s^r H^{\otimes r}
\]
is injective with image $s^r\bar H^{\otimes r}$.
\end{lemma}
\begin{proof}
Expand each factor as $\Q1\oplus\bar H$. Hold fixed the subset
$J\subseteq\{0,\ldots,r-1\}$ of colors with factor $\bar H$.
The possible lists are exactly the sets $I\supseteq J\cup\{r\}$.
The differential deletes, with alternating signs, any occupied
color outside $J\cup\{r\}$.

If $J$ misses a nonterminal color $i_0$, define $h$ by inserting
$i_0$ with factor $1$ when it is absent and by zero when it is
present. Use the sign $(-1)^b$, where $b$ is the number of
elements of $I$ smaller than $i_0$. The composite insertion and
deletion of $i_0$ gives the identity in $d_1h$ or $hd_1$.
Each other deletion occurs twice with opposite signs, because
the position of the later color changes by one. This gives
$d_1h+hd_1=\id$.

The only surviving summand has $J=\{0,\ldots,r-1\}$. It is in
column $r$ and the second page is concentrated there. The
filtration is finite. The subspace of homology represented in
smaller columns is therefore zero, and the edge map to the last
column is injective. No differential ever enters this column,
so its surviving summand is a subspace of its first page. This
edge map is the homology map of the projection $p_r$ and gives
the indicated image.
\end{proof}

For $r=1$, use \eqref{appl:relative} and $a_1p_1=\omega$. The map
$H_*(a_1)\colon sH\to H_*(P_1)$ restricts to an isomorphism on
$s\bar H$. The class $s1$ goes to zero since $K$ is $1$-reduced
and $(P_1)_1=0$. Hence $H_*(a_1)$ consists of projection onto
the reduced part followed by an isomorphism.

\section{The action of the cut map}\label{appl:path}

We know which classes survive in $J_r$. We must still determine
what $D_r a_r$ does to them. The path of consecutive colors is
the right tree for this purpose.

\subsection{A commuting square on chains}

\begin{lemma}\label{appl:square}
There is a commutative diagram of chain maps
\[
\begin{tikzcd}[column sep=large]
    J_r\arrow[r,"b_r"]\arrow[d,"a_r"']&
    J_1^{\otimes r}\arrow[d,"a_1^{\otimes r}"]\\
    Q_r\arrow[r,"D_r"']&P_1^{\otimes r}
\end{tikzcd}
\]
in which $b_r$ is a quasi-isomorphism inducing path restriction
on homology, with the suspension identifications.
\end{lemma}
\begin{proof}
Use the path with edges $(j-1,j)$ for $1\le j\le r$.
For each edge regard the target pair of blocks as constant
in the other directions. Restrict to the product of these
pairs. Apply Alexander--Whitney in each direction and regroup
the factors by edges in their given order. Transfer the resulting
map $N_r\to N_1^{\otimes r}$ to the displayed map by
\eqref{appl:sign} and the tensor suspension isomorphisms.
The diagonal of the restriction is precisely the map of
Lemma~\ref{appl:tree} for the path. The natural Eilenberg--Zilber
comparison and K\"unneth therefore prove the assertion about
$b_r$ on homology.

Let us write the formula on simplices. Blocks $0$ and $r$ are
taken whole. In block $i$ with $1\le i<r$ choose a position
$u_i$ between $0$ and $p_i$, inclusive. Put $v_i=p_i-u_i$.
The edge ending at $i$ takes the front $u_i$-face of the block.
The edge starting there takes its back $v_i$-face. The two faces
share the chosen vertex. All other factors are constant in this
direction and contribute only in degree zero. Sum over all the
choices.

To see why each coefficient is $+1$, observe that the pieces of positive
degree in the unsuspended total are already in the order of the
edges. Write $t_j$ for the total unsuspended degree of edge $j$
and $l_j$ for the degree of its left block. The exponent of the
sign is
\[
       \sum_{i=0}^r(i-r)p_i+
       \sum_{j=1}^r(r-j)t_j+
       \sum_{j=1}^r l_j .
\]
The first term is from \eqref{appl:sign}. The second moves the
suspensions of later factors past earlier factors, and the last
returns to the complexes $J_1$. The coefficients of $p_0$ and $p_r$
are $-r+(r-1)+1$ and $0$. Those of $u_i$ and $v_i$ are respectively
$(i-r)+(r-i)$ and $(i-r)+(r-i-1)+1$. All vanish.

After forgetting the colors, a term in the reduced diagonal with
$r$ nonconstant factors must cross a change of color in each
factor. There are exactly $r$ changes, each crossed by precisely
one interval. Hence the cutting vertices are exactly the choices
above. A degenerate factor dies on both sides on passage to
normalized chains. This also handles a degenerate underlying
simplex, as every cut then puts a repeated edge in some factor.
The equality follows on chains.
\end{proof}

\subsection{Changing the tree after reduction}

Each tree gives an isomorphism before the projections to the
reduced parts. We must check the composite of the inclusion from
Lemma~\ref{appl:edge}, the change of tree, and the reduced projections. A map interchanging a reduced
summand with one having a unit could be invertible before
projection and zero on the summand in question afterwards.

For three blocks write $\rho_{ij}$ for restriction to blocks
$i,j$. Use K\"unneth to set
\[
     g=H_*(\rho_{01})\,H_*(\rho_{02},\rho_{12})^{-1}
             \colon H\otimes H\longrightarrow H .
\]
\begin{lemma}\label{appl:unit}
For every $x\in H$ we have $g(x\otimes1)=x$.
\end{lemma}
\begin{proof}
Take the fiber $V$ of $\rho_{12}$ over the constant simplex
of $Z$. The map $\rho_{02}|_V\colon V\to Z$ is a trivial
fibration by pulling back the star restriction along
$Z\times\{*\}\hookrightarrow Z\times Z$. In a simplex of $V$
the union of blocks $1$ and $2$ is constant. To interpolate
between $\rho_{01}$ and $\rho_{02}$, take
$t\colon[m]\to[1]$. Keep the entire zeroth block and choose
as second block the vertices
\[
                 (1+t(k),k),\qquad 0\le k\le m .
\]
The selected sequence is ordered, lies in a constant face,
and commutes with simultaneous change of positions in the
blocks. This gives a simplicial homotopy on $V$. A class in
$H_*(V)$ over $x$ thus maps to $x$ also by $\rho_{01}$,
and its star coordinates in $Z_2$ are $x\otimes1$.
\end{proof}

Denote by $T$ the change from star coordinates to path coordinates
on $H^{\otimes r}$, suppressing the suspensions. For $r=1$ it is
the identity. For $r\ge2$ use the homology diagonal of $Z$,
written $\Delta_H x=\sum x'\otimes x''$, and put
$y_0=x_0$, $y_i=x_i''$ for $1\le i<r$. We claim
\begin{equation}\label{appl:change}
 T(x_0\otimes\cdots\otimes x_{r-1})=
   \sum\left(\bigotimes_{i=1}^{r-1}g(y_{i-1}\otimes x'_i)\right)
           \otimes y_{r-1}.
\end{equation}
To compute the composite, restrict the $r+1$ blocks to the product of the triples
$(i-1,i,r)$ for $1\le i<r$ and the final pair $(r-1,r)$.
In the product of their star coordinates the first edge occurs
once and each following edge occurs twice consecutively. This
duplicates each $x_i$ for $i\ge1$ by the homology diagonal. On
each triple pass to its edge $(i-1,i)$ using $g$ and retain the
final pair. Naturality of K\"unneth gives the formula in that same order.

Let $\operatorname{pr}\colon H\to\bar H$ kill the unit. We show
that
\[
   \bar H^{\otimes r}\ \hookrightarrow\ H^{\otimes r}
      \xrightarrow{\ T\ } H^{\otimes r}
      \xrightarrow{\ \operatorname{pr}^{\otimes r}\ }
                    \bar H^{\otimes r}
\]
is invertible. For positive homogeneous $x_i$ select $1\otimes x_i$
in each diagonal. The resulting term is the identity by
Lemma~\ref{appl:unit}. In every other nonzero term some positive
degree moves one position to the left. More precisely, the integer
\[
                   \sum_{i=0}^{r-1} i\,|x_i|
\]
decreases by $\sum_{i=1}^{r-1}|x'_i|>0$. This uses connectedness
of $Z$, which gives exactly $1\otimes x_i$ as the component
with left degree zero. Projection preserves the identity term
and can only discard some of the other terms. In total degree
$d$ the integer lies between $0$ and $(r-1)d$. Thus the composite
is $\id+N$ with $N^{(r-1)d+1}=0$ there. The finite sum of powers
of $-N$ gives the inverse even for infinite-dimensional groups.

\begin{proof}[Proof of the assertion about $D_r$]
In homology the composite $D_r\omega$ first includes the summand
of Lemma~\ref{appl:edge}, then changes trees by
Lemma~\ref{appl:square}, and finally applies $H_*(a_1)$ in
each factor. We computed the last map as the reduced projection
followed by an isomorphism. Distributing the suspensions gives
the canonical graded isomorphism on the target and preserves
the summands indexed by the positions of units. The calculation
above proves that $H_*(D_r\omega)$ is invertible. Equation
\eqref{appl:relative} now proves the assertion for $D_r$.
\end{proof}

\section{Concatenation and the graded coalgebra}\label{appl:concat}

In this section $K$ is any reduced Kan complex, possibly with
nonconstant edges. We work over $\Z$ and set
\[
 C=C_*^{\rm AW}(K;\Z),\qquad C(r)=C_*(L_rK;\Z),\qquad
 P=\Prim C,\qquad P_r=P\cap C(r).
\]
All chains are normalized. The estimate \eqref{appl:weight}
holds integrally by \eqref{c04:budget}. The proof will only
use the Kan hypothesis to make the following choices.

In a word of simplices
$w=(\sigma_1,\ldots,\sigma_k)$, where $\sigma_i$ has dimension
$m_i$, give the letters the intervals
\[
             [b_{i-1},b_i],\qquad
             b_i=m_1+\cdots+m_i,\quad b_0=0.
\]
They meet at a common endpoint. Omit letters of dimension zero,
and write $m=b_k$. Restricting the word to an interval $I$
means taking the restrictions of its letters to their intersections
with $I$, again omitting empty and one-vertex pieces.

\begin{lemma}[Compatible choices of simplices]\label{appl:choice}
There are choices of a simplex $\gamma(w)\in K_m$ for every word
such that a single letter is unchanged, the empty word gives the
vertex, and
\[
       \gamma(w)|_I=\gamma(w|_I),\qquad
       \ell_\Delta(\gamma(w))=\sum_i\ell_\Delta(\sigma_i).
\]
Repeating a position of a letter repeats the corresponding
position in the output.

One may impose extra data on the output under the following
conditions. The data agree with the specified outputs on words
of at most one letter and respect interval restriction and
repetition. For each word of at least two nondegenerate letters,
any compatible first and last facets carrying the prescribed
data must extend with the prescribed data on the whole simplex.
In particular this last condition holds for a prescribed image
under a Kan fibration.
\end{lemma}

\begin{proof}
We proceed by total dimension. For the empty word and for one
letter use the specified values. Suppose a positive-dimensional
letter is degenerate. For each letter take its unique surjection
onto the positions of its nondegenerate ancestor, using the
identity for a nondegenerate letter. These surjections glue at
the joints to an order-preserving surjection
$\rho\colon[m]\twoheadrightarrow[M]$ with $M<m$. Let $w^0$ be
the word of ancestors after removal of the vertices. Define
\[
                         \gamma(w)=\rho^*\gamma(w^0).
\]
When $M=0$ this is the constant simplex.

We verify the compatibility at a joint. A further repetition at
a position of the word amounts to precomposing $\rho$ with the
surjection repeating that position. At a joint one can assign
the repetition to either letter, or insert a constant edge.
All three assignments have the same word of positive-dimensional
ancestors. The glued surjection has the same fibers in all
three cases. If the adjacent fibers have sizes $a$ and $b$,
the joint contributes $a+b-1$ positions, with one vertex shared.
The repetition adds one to this number. Thus the output is independent
of that assignment. Iterating gives the assertion for any
expansion by repetitions, including insertion of constant
letters.

For a proper interval $I$, its image $\rho(I)$ is an interval.
The word $w|_I$ is obtained by expanding $w^0|_{\rho(I)}$.
A restricted ancestor may itself be degenerate. In that case
its own surjection composes with the restricted one, by uniqueness
in Theorem~\ref{c01:ez}. The assertion about expansions in
dimension $\dim I<m$, and the interval assertion in dimension
$M<m$, now give
\[
 \gamma(w|_I)
    =(\rho|_I)^*\gamma(w^0|_{\rho(I)})
    =(\rho|_I)^*\bigl(\gamma(w^0)|_{\rho(I)}\bigr).
\]
For a one-vertex image both sides are constant.

It remains to handle words of at least two nondegenerate letters.
Prescribe the faces on $[0,m-1]$ and $[1,m]$ by the outputs
for those restricted words. They agree on the common face by
induction. Their union is contractible, being two simplices
meeting along a nonempty face. The inclusion of the union in
$\Delta[m]$ is a trivial cofibration, and $K$ is Kan. Choose
one extension for each such word. Every proper interval belongs
to a prescribed face, so all its restrictions have the required
values. With extra data only this extension step requires a choice.
For a Kan fibration the two facets give the top of a lifting
square and the prescribed image gives its bottom. The same
argument works after lifting the facets to a cover if the lifts
agree on the intersection and have the prescribed image there
and on both facets. Project the chosen filler back to $K$.

A restriction of the output to an interval is constant if and
only if all the corresponding letter pieces are constant. One
implication follows by restriction to each letter, the other
by the rule for a word of constant letters. For each active
piece in a subdivision of the output, select a letter on
which the piece has nonconstant restriction. Within any one
letter the selected intervals have disjoint interiors and
can be extended to a subdivision by distributing the gaps.
An interval containing a nonconstant restriction is itself
nonconstant. The number of pieces assigned to that letter is
therefore at most its length. Conversely, juxtapose maximal
active subdivisions of the nonconstant letters, absorbing any
constant letters into neighboring pieces. This gives the
opposite inequality, including the case of length zero by
the constant-word rule.
\end{proof}

These choices prescribe only interval faces and degeneracies. A general interior face remains unrestricted. We therefore use $\gamma$ at this point solely as a map of graded objects.

\subsection{Two filtrations on a tensor coalgebra}

Write
\[
    T^c(P)=\Z1\oplus\bigoplus_{l\ge1}P^{\otimes l}
\]
with deconcatenation coproduct. A cut separates an initial string
of letters from the final string, allowing either to be empty.
The word filtration counts the number $l$ of letters. The
\emph{weight filtration}\index{weight filtration} is
\[
    W_n=\Z1\oplus
         \sum_{\substack{l\ge1,\ a_i\ge1\\ \sum a_i\le n}}
               P_{a_1}\otimes\cdots\otimes P_{a_l}.
\]
It uses the geometric length of each letter. A primitive has
one letter but may require a larger geometric length.

\begin{proposition}[The graded tensor coalgebra]\label{app:cofree}
\index{tensor coalgebra!weighted decomposition}
Linearization of Lemma~\ref{appl:choice} gives an isomorphism
of graded coalgebras over $\Z$,
\[
              \gamma\colon T^c(P)\longrightarrow C,\qquad
                        \gamma(W_n)=C(n).
\]
The word filtration corresponds to the coradical filtration
\[
        F_lC=\Z1\oplus
        \ker(\bar\Delta^{(l+1)}\colon\bar C\to\bar C^{\otimes(l+1)}).
\]
The one-letter component of the inverse is a graded retraction
$\pi\colon\bar C\to P$ sending $\overline{C(n)}$ into $P_n$.
It is given recursively by
\begin{equation}\label{appl:projectionformula}
 \pi(x)=x-\sum_{t\ge2}
       \gamma\bigl(\pi^{\otimes t}\bar\Delta^{(t)}x\bigr).
\end{equation}
\end{proposition}

\begin{proof}
First extend concatenation multilinearly to positive chains.
It passes to normalized chains since a degenerate letter gives
a degenerate output. A cut strictly inside one letter restricts
that letter to the intervals on either side and concatenates
with the neighboring letters. Summing such cuts applies
$\bar\Delta$ to that letter before the two concatenations, so
the sum vanishes on a primitive letter. Cuts at the joints give
exactly the deconcatenation coproduct, including the unit terms
at the ends. This proves the coalgebra identity on $T^c(P)$.
Tensor powers of $P$ embed in the corresponding tensor powers of
$\bar C$ since both groups are free. Applying $\bar\Delta^{(l)}$
to the image of an $l$-letter word recovers the input tensor,
and kills all shorter positive words. Taking the longest words
in any finite sum proves injectivity and detects the filtration
$F_lC$ on the image.

To prove surjectivity construct $\pi$ by
\eqref{appl:projectionformula} in increasing degree. The sum is
finite since the factors have strictly positive degrees, each
smaller than that of $x$. In degree one $\pi$ is the identity.
Suppose the values in smaller degrees are primitive. The reduced
diagonal of the sum subtracted from $x$ comes only from joints.
For a joint with $i$ letters before it and $j$ after it, the
contribution by coassociativity is
\[
 \bigl((\gamma\pi^{\otimes i}\bar\Delta^{(i)})
       \otimes(\gamma\pi^{\otimes j}\bar\Delta^{(j)})\bigr)
          \bar\Delta x .
\]
Summing over $i,j\ge1$ gives $\bar\Delta x$, since on each
factor the sum starting at one is the identity by the recursion
in lower degrees. Thus $\pi(x)$ is primitive. It fixes all
primitives, and the recursion expresses $x$ as the image under
$\gamma$ of a sum of words with first component $\pi(x)$.

By \eqref{c04:budget} the factors of an iterated cut of a chain
in $\overline{C(n)}$ have total weight at most $n$. Induction on
degree in \eqref{appl:projectionformula} and length additivity in
Lemma~\ref{appl:choice} put every concatenation in $C(n)$, so
$\pi(\overline{C(n)})\subseteq P_n$. The inverse on positive
chains consequently takes this stage into $W_n$. The reverse
inclusion follows by additivity again. Include the unit to finish.
\end{proof}

Transport the boundary of $C$ by $\gamma$. The resulting map
is a coderivation preserving $W_n$ and the word filtration.
On $F_lC$, the map $\bar\Delta^{(l)}$ extracts the $l$-letter
component and commutes with the boundary. Thus the induced
differential on the associated graded for the word filtration
is the tensor differential on $P^{\otimes l}$. Terms lowering the number of letters are allowed.
In particular the graded retraction $\pi$ need not commute
with the boundary.

\subsection{Splitting the sequence of cuts}\label{appl:cuts}

Put $D=\bar\Delta$. For $1\le k\le r$ set
\[
 T_k(r)=\sum_{\substack{a_i\ge1\\\sum a_i\le r}}
          \overline{C(a_1)}\otimes\cdots\otimes\overline{C(a_k)}
            \ \subseteq\ \bar C^{\otimes k}.
\]
Give this group the tensor differential. Write $\delta_k$ for
the alternating sum of the maps inserting $D$ in one of the $k$
positions, starting with sign $+$. The maps preserve weight
by \eqref{c04:budget}, commute with the boundary since $D$ is
a chain map of degree zero, and satisfy
$\delta_{k+1}\delta_k=0$ by coassociativity.

\begin{corollary}[Integral cuts]\label{appl:split}
For $r\ge1$ the sequence of complexes
\begin{equation}\label{c07:cuts}
 0\longrightarrow P_r\longrightarrow T_1(r)
 \xrightarrow{\delta_1}T_2(r)\longrightarrow\cdots
 \longrightarrow T_r(r)\longrightarrow0
\end{equation}
is split exact in each chain degree. In particular $w\in T_2(r)$
equals $Dz$ for some $z\in\overline{C(r)}$ whenever
$(D\otimes1)w=(1\otimes D)w$, with $T_k(r)=0$ for $k>r$.
\end{corollary}
\begin{proof}
Use the word coordinates of Proposition~\ref{app:cofree}. On
two nonempty words define $h(u,v)=uv$ if $v$ has one letter,
and zero otherwise. Juxtaposition here joins strings of
primitive letters. It is a graded operation preserving total
weight. For a positive word $y$ only its last cut can contribute
to $hDy$, so $hD(y)=y-\pi(y)$. Also
\[
        Dh(u,v)=u\otimes\pi(v)+(1\otimes h)(Du\otimes v).
\]
When $v$ has one letter the last cut gives $u\otimes v$
and the preceding cuts occur in $u$. For longer $v$ both sides
vanish. Combining the two formulas gives
\[
        Dh-(1\otimes h)(D\otimes1)+(1\otimes h)(1\otimes D)=\id .
\]
For $k\ge2$ apply $(-1)^{k-2}h$ to the last two factors of
$T_k(r)$ to obtain $h_k$. In
$\delta_{k-1}h_k+h_{k+1}\delta_k$ the first $k-2$ positions
cancel in pairs. The displayed identity gives the identity on
the last two. At $k=1$ use $hD=1-\pi$ and the retraction onto
$P_r$. For $r=1$ we simply have $P_1=T_1(1)$. This splitting
in graded groups survives any change of coefficients.
\end{proof}

\section{Primitive homology at a fixed length}\label{appl:primitive}

Return to the $1$-reduced Kan complex and the rational
coefficients of Section~\ref{appl:statement}. Tensoring
Proposition~\ref{app:cofree} with $\Q$ gives the same description
of $C$ with $\gamma(W_n)=C_n$ since flatness preserves the
kernels defining $P$ and $P_n$.

Put $A_i=P_i/P_{i-1}$ for $i\ge1$. Thus $A_1=P_1$. These
quotients of primitives are separate from the cobar algebra
$A=\Omega C$. The question whether each $A_i$, $i>1$, is acyclic
now has a useful answer in terms of $D_i$.

\begin{proposition}\label{appl:primitivehomology}
Each $P_1\hookrightarrow P_r\hookrightarrow P$, for $r\ge1$,
is a quasi-isomorphism. In particular $H_*(P_r/P_1)=0$.
\end{proposition}

\begin{proof}
At fixed geometric length $r$ identify $Q_r=C_r/C_{r-1}$ with
$W_r/W_{r-1}$ by Proposition~\ref{app:cofree}, using the transported
differential. Filter this quotient by the number $l$ of letters.
Its $l$th associated graded complex is
\begin{equation}\label{appl:wordgraded}
       \bigoplus_{\substack{a_i\ge1\\ a_1+\cdots+a_l=r}}
           A_{a_1}\otimes\cdots\otimes A_{a_l}.
\end{equation}
For the underlying vector spaces choose a basis of $P$ adapted
to the $P_i$. A word survives at weight exactly $r$ when the
first weights of its basis elements sum to $r$. On the indicated
graded piece its boundary is the tensor boundary by the preceding
calculation. This description by quotients is independent of
the adapted basis.

The projection onto the top piece $l=r$ is $D_r$. On a word
of length $r$ this follows by cutting at every joint. All
shorter words go to zero. Thus $D_r$ is surjective on chains
as well, and the first assertion of Theorem~\ref{app:layers},
already proved, makes its kernel acyclic.

For $r=2$ this kernel is $A_2$. When $r=3$ it is filtered with
bottom piece $A_3$ and quotient
$(A_2\otimes A_1)\oplus(A_1\otimes A_2)$. Since the quotient
is acyclic, so is $A_3$. In general assume that $A_i$ is acyclic
for $2\le i<r$. In \eqref{appl:wordgraded} with $2\le l<r$ at
least one index exceeds one, and all indices are less than $r$.
Each summand is acyclic by K\"unneth. Reading the long exact
sequences of the finite filtration downwards, we obtain
acyclicity of the bottom piece $A_r$. This proves the induction.

The short exact sequences for successive $P_i$ now prove the
claim at finite stages. Finally $P=\bigcup_r P_r$. Every
cycle and every chain bounding a cycle belongs to a finite
stage, so homology commutes with this union.
\end{proof}

\section{Separators in the cobar construction}\label{appl:cobar}

For a coaugmented differential graded coalgebra $D$ with
$\bar D$ concentrated in degrees at least two, write
$\Omega D=T(s^{-1}\bar D)$, with differential determined by
\begin{equation}\label{appl:cobard}
 d_\Omega(s^{-1}x)=-s^{-1}\partial x+
            \sum(-1)^{|x'|}(s^{-1}x')(s^{-1}x''),
 \qquad \bar\Delta x=\sum x'\otimes x'' .
\end{equation}
Extend it to products by the graded Leibniz rule. The two parts
anticommute because $\partial$ is a coderivation, and the square
of the quadratic part is zero by coassociativity. For example,
for an iterated cut $a\otimes b\otimes c$, first splitting
off $c$ gives sign $(-1)^{|a|+|b|+|a|}$ and first splitting
off $a$ gives $(-1)^{|a|+|a|-1+|b|}$. Thus the two contributions
cancel.

\subsection{A finite complex of choices}

In the next calculation the letters in a word are fixed and
we are free to separate them into groups. For three letters
the four possibilities, with parentheses delimiting groups,
are
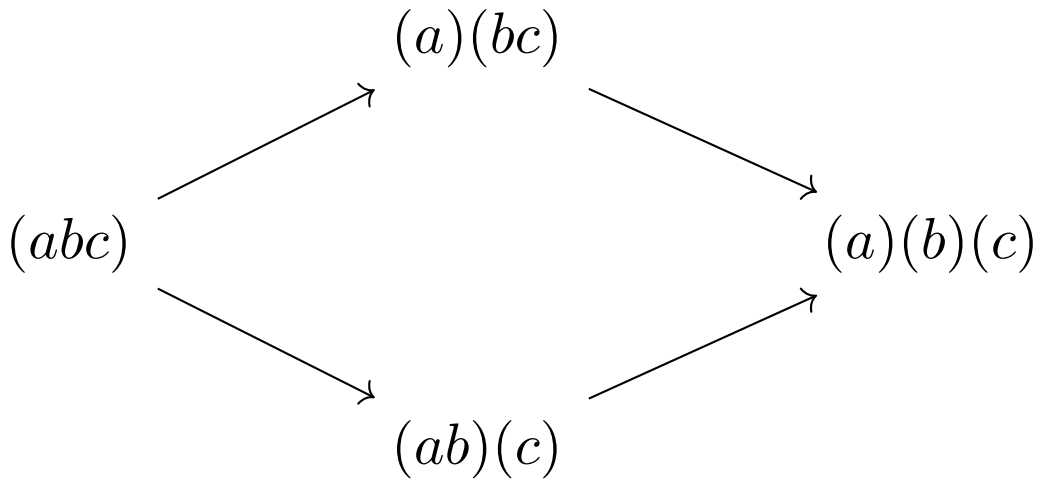
\[
\begin{tikzcd}[column sep=large]
  & (a)(bc)\arrow[dr] &\\
 (abc)\arrow[ur]\arrow[dr] && (a)(b)(c)\\
  & (ab)(c)\arrow[ur] &
\end{tikzcd}
\]
Each arrow inserts one separator. When the parentheses mean a
desuspension, each insertion has degree $-1$. The calculation
above gives opposite signs around the two routes in this square.

\begin{lemma}[The separator complex]\label{appl:cube}
For $k\ge2$, put one copy of a graded vector space, with the
appropriate shifts, at each subset of $\{1,\ldots,k-1\}$.
Suppose the differential is a sum of maps inserting one new
element, each an isomorphism between the corresponding shifted
copies, and all squares anticommute. The complex is contractible.
The same holds with every arrow reversed and the differential
deleting one element.
\end{lemma}
\begin{proof}
Fix a position $i$. On a component containing $i$ let $h$ be
the inverse to the map inserting $i$. On all other components
set $h=0$. Composing with insertion at $i$ contributes the
identity in one of $dh$ and $hd$. Terms using any other
insertion cancel by the anticommuting square involving that
position and $i$, after inverting its two $i$-arrows.
Thus $dh+hd=\id$. Complementing the subsets proves the
deletion version.
\end{proof}

\subsection{Counting the letters inside each generator}

\begin{proof}[Proof of the primitive assertion of Theorem~\ref{app:layers}]
Use $\gamma$ to express a cobar generator of $A=\Omega C$ as
a desuspended nonempty word of primitive letters. A product of
generators therefore has two lengths. The number of generators
is the number of groups in parentheses. We first filter $\bar A$
increasingly by the \emph{total} number $k$ of primitive letters
inside all the parentheses.
The linear part of \eqref{appl:cobard} preserves or decreases $k$,
by Proposition~\ref{app:cofree} and the transported boundary.
The quadratic part splits one group by deconcatenation, preserving
$k$.

In the associated graded at $k$, the part of the differential
preserving the grouping is the tensor differential of the
primitive letters, with the corresponding desuspensions. The
other part inserts a separator. Filter this complex decreasingly
by requiring at least $j$ separators. The first page after
taking the internal homology has, for every subset $S$ of the
$k-1$ slots, a copy of
\[
                      s^{-1-|S|}H_*(P)^{\otimes k}.
\]
This is K\"unneth for each grouping. On a tensor of homogeneous
classes each insertion is the identical tensor with the sign
from \eqref{appl:cobard}, the Leibniz rule and the suspension
identifications. Hence the insertion maps are invertible and
their squares anticommute. Lemma~\ref{appl:cube} gives zero
on the next page for $k\ge2$. The separator filtration is finite,
so the whole graded complex at such $k$ is acyclic.

At $k=1$ we obtain the actual subcomplex $s^{-1}P$. Each primitive
letter has degree at least two and there are at most $k$
desuspensions. Thus a word at $k$ has degree at least $k$.
The filtration is exhaustive and finite in each degree. Since all
successive quotients after the first are acyclic, the inclusion
$s^{-1}P\to\bar A$ is a quasi-isomorphism. Composing with the desuspension of
Proposition~\ref{appl:primitivehomology} proves the assertion
for every $P_r$.
\end{proof}

\section{The bar comparison at each stage}\label{appl:bar}

Let $R$ be a connected augmented differential graded algebra,
so $\bar R$ is concentrated in degrees at least one. Its reduced
bar construction with coaugmentation is
\[
              BR=T^c(s\bar R),\qquad
              [a_1|\cdots|a_j]=sa_1\otimes\cdots\otimes sa_j .
\]
The differential is the coderivation with components to one
bar position
\begin{equation}\label{appl:bard}
       [a]\longmapsto-[d_Ra],\qquad
       [a|b]\longmapsto(-1)^{|a|+1}[ab].
\end{equation}
More explicitly, apply either rule to one letter or to two
adjacent letters and multiply by $(-1)^e$, where $e$ is the
sum of the suspended degrees preceding those letters. The
Leibniz rule and associativity in $R$ give square zero.
The subcomplex $B_{\le r}R$ keeps the empty bar word and
words having at most $r$ positions.

For $D$ as in \eqref{appl:cobard}, the unit $\eta_D$ takes the
coaugmentation to the empty bar word. For $x\in\bar D$ it is
\begin{equation}\label{appl:eta}
 \eta_D(x)=\sum_{j\ge1}\ \sum_{(x)}
           [s^{-1}x_1|\cdots|s^{-1}x_j],
 \qquad \bar\Delta^{(j)}x=\sum_{(x)}x_1\otimes\cdots\otimes x_j.
\end{equation}
The sum is finite in each degree. Coassociativity identifies
each cut between bar positions with the corresponding split of
the iterated coproduct, which proves the coalgebra identity.

To verify the differential, project the defect
$d_B\eta_D-\eta_D\partial$ to one bar position. The internal
differential acting on $[s^{-1}x]$ gives $[s^{-1}\partial x]$
and the terms
\[
             -\sum(-1)^{|x'|}[(s^{-1}x')(s^{-1}x'')].
\]
The two-position component of \eqref{appl:eta} contributes
the opposite terms by \eqref{appl:bard}. Thus the projection
of the defect is zero. By the coalgebra identity and the
coderivation rule, projection of the defect to $j$ positions
is a sum with this same one-position defect in one slot and
the one-position component of $\eta_D$ in all the other slots,
applied after the iterated cut. Hence it is zero as well.

\begin{proof}[Completion of the proof of Theorem~\ref{app:layers}]
Estimate~\eqref{appl:weight} restricts $\eta_C$ to $\eta_r$.
We compare the short exact sequences for two successive
filtration stages. The map of quotients is
\[
\begin{tikzcd}[column sep=large]
 C_r/C_{r-1}\arrow[r,"D_r"]\arrow[dr,swap,"\overline{\eta}_r"]&
 P_1^{\otimes r}\arrow[d,"(sI_1)^{\otimes r}"]\\
 & (s\bar A)^{\otimes r}.
\end{tikzcd}
\]
Here $I_1\colon s^{-1}P_1\hookrightarrow\bar A$ is the primitive
map and we identify $P_1$ with $s(s^{-1}P_1)$. The lower object
is $B_{\le r}A/B_{\le r-1}A$, where only the internal differential
remains. The triangle commutes by the $j=r$ term of
\eqref{appl:eta}. Its horizontal and vertical arrows are
quasi-isomorphisms by the two preceding parts of the proof and
K\"unneth. At length zero $\eta_0$ is the identity on $\Q$.
The long exact sequences now give the assertion by induction.

Finally let $p\in P_r$ be a cycle with $s^{-1}p$ a boundary in
$\Omega C$. Its image class in $H_*(\bar A)$ vanishes because
the augmentation splitting is a chain splitting. Injectivity
of the primitive map on homology gives $[p]=0$ in $H_*(P_r)$.
Thus there exists $h\in P_r$ with $\partial h=p$. This proves
the filling assertion at the specified length.
\end{proof}

In particular, for a graded vector space of such boundary
conditions one can choose the fillings linearly. In each degree
choose a section of the boundary onto its image inside $P_r$.
For conditions nested with respect to $r$, choose a basis of
the union of the boundary spaces adapted to their filtration.
Choose the filling of each basis vector at its first stage
and extend linearly. Every chosen filling is primitive, so
subtracting it from a chain changes none of the reduced cuts.

\subsection{Comparison without a geometric filtration}

For use when changing algebraic models we record the unfiltered
comparison in both directions. The proof also identifies the extra control required for a particular $\eta_r$.

\begin{proposition}[Bar and cobar comparisons]\label{app:barcobar}
\index{bar construction!unit and counit}
Over $\Q$, let $D$ be a coaugmented differential graded coalgebra
with $\bar D$ concentrated in degrees at least two, and $R$ an
augmented differential graded algebra with $\bar R$ concentrated
in degrees at least one. Then
\[
       \eta_D\colon D\longrightarrow B\Omega D,\qquad
       \epsilon_R\colon\Omega BR\longrightarrow R
\]
are natural quasi-isomorphisms. The counit $\epsilon_R$ is the
algebra map taking $s^{-1}[a]$ to $a$ and generators with two or
more bar positions to zero. In these ranges $B$ and $\Omega$
preserve quasi-isomorphisms.
\end{proposition}

\begin{proof}
On $s^{-1}[a]$ the differential commutes with $\epsilon_R$ by
the two shifts of sign. On $s^{-1}[a|b]$ the terms that can
survive after applying $\epsilon_R$ are
$-(-1)^{|a|+1}ab$ from bar multiplication and
$(-1)^{|a|+1}ab$ from cobar splitting. On a generator with
more positions every term still has a factor mapped to zero.
This proves the chain identity. Naturality of the two maps
follows from their formulas.

For the unit, filter the reduced part of $B\Omega D$ decreasingly
by requiring at least $k$ letters of $\bar D$ in all the cobar
words together. The internal differential preserves this number,
bar multiplication preserves it, and a cobar splitting increases
it by one. In the associated graded for exactly $k$ such letters
we therefore have internal boundaries and the operation merging
two successive cobar words. The latter deletes the separator
between them. Filter increasingly by the number of separators
and take internal homology first. For each grouping we obtain
a shifted copy of $H_*(\bar D)^{\otimes k}$. Each deletion is a
signed identity on homogeneous tensors since the product in
the tensor algebra is concatenation. The squares anticommute
by the differential identity. By Lemma~\ref{appl:cube} every
graded piece for $k\ge2$ is acyclic. For $k=1$ the reduced
complex is $\bar D$ with its two opposite shifts. Filter $\bar D$
at $k=1$ alone. The map of associated graded complexes induced
by \eqref{appl:eta} at $k=1$ is $x\mapsto[s^{-1}x]$, an isomorphism.
Each original letter has degree at least two and contributes
just one desuspension. In a fixed degree only finitely many
$k$ occur, so the filtered comparison proves the result.

For the counit filter $\overline{\Omega BR}$ increasingly by
at most $k$ letters from $\bar R$ across all its bar words.
Bar multiplication decreases $k$, whereas deconcatenation in
the cobar differential preserves it. On the associated graded
at $k$, taking internal homology first with the decreasing
separator filtration gives the insertion complex on the shifted
copies of $H_*(\bar R)^{\otimes k}$. By the same lemma only $k=1$
survives. With the target $\bar R$ concentrated at filtration
one the surviving map is $s^{-1}[a]\mapsto a$. Each letter
has degree at least one before its suspension, and the number
of desuspensions is at most $k$. Thus this comparison is also
finite in each degree. Both comparisons on the units are the
identity.

Finally filter $BR$ increasingly by bar length and $\Omega D$
decreasingly by cobar word length. On each associated graded
piece only the internal differential remains. Tensor powers
of quasi-isomorphisms over $\Q$ are quasi-isomorphisms by
K\"unneth, and both filtrations are finite in each degree.
This proves preservation of quasi-isomorphisms.
\end{proof}

\GPReserve{21\baselineskip}
\phantomsection\label{rev:F06}For clarity, the adjunction used in Chapter~\ref{ch:10} can
be recovered directly from these formulas. A coalgebra map
$p\colon D\to BR$ gives the algebra map
$f=\epsilon_R\,\Omega p\colon\Omega D\to R$. On the generator
$s^{-1}x$ it reads the one-position component of $p(x)$
and removes its suspension. Conversely an algebra map $f$
gives $p=(Bf)\eta_D$. These two rules preserve the differential
and are inverse. In the direction starting with $f$, the
one-position term in \eqref{appl:eta} recovers $f(s^{-1}x)$
on each generator. Starting with $p$, one recovers its
one-position component. Deconcatenation determines the
$j$-position component by applying the one-position component
in each slot after $\bar\Delta^{(j)}$.

The proof for general $D$ discards every total number of letters
above one by an operation that can change the bar length.
To retain a prescribed bound on that length for simplicial
chains, the essential extra information was the computation
of $D_r$ on the actual geometric layer.
\chapterfinish
\chapter{A Section with a Prescribed Homology Map}\label{app:coherentchapter}

Suppose that two sections of $|L_nK|\to |K|$ give different answers
on a homology class. The difference lies in the kernel of the map to
$H_*(K)$. Composing either answer with the inclusion has therefore
lost precisely the information we need. We shall compute the map to
the short stage itself. Sullivan forms will give us a map of spaces,
while ordered evaluations of cochains will keep track of where it
lands in the bar construction. To compare the two calculations we
shall let a path run through consecutive blocks of a subdivided
simplex.

\chaptergoal{Choose a homotopy section and a cobar map together at a
fixed level.}{Proposition~\ref{app:coherent} computes the entire
homology map of the section by a truncated bar formula. The geometric
step is Lemma~\ref{app:minimum}, where the bound on the number of
nonconstant intervals holds throughout a homotopy.}

\section{The comparison to be proved}\label{app:coherentsetup}

All coefficients in this appendix are rational. Write $H$ for
homology or cohomology according to the grading. Let $K$ be a
simply connected rational minimal Kan complex of finite rational
type, $n\geq 1$, and put
\[
 L=L_nK,\qquad i_n:L\hookrightarrow K,\qquad
 C=C_*(K;\Q),\qquad C_n=C_*(L;\Q).
\]
The chain coalgebras carry the Alexander--Whitney diagonal.
The letter $L$ in this appendix denotes a simplicial set.
Write $\#$ for the degreewise linear dual. On the dual of a chain
coalgebra we use the ordinary simplicial cochain convention
\[
 (d x)(c)=x(\partial c),\qquad
 (xy)(c)=\sum x(c')y(c'')\quad
 \text{if }\Delta c=\sum c'\otimes c'' .
\]
The signs of the diagonal are already included in the sum.
This convention is naturally isomorphic to that of
Section~\ref{found:dual-conventions} by \eqref{c10:signs}. Multiply a functional
of degree $k$ by $\epsilon_k=(-1)^{k(k+1)/2}$. The identity
$\epsilon_{k+1}=(-1)^{k+1}\epsilon_k$ accounts for the dual
differential, and
$\epsilon_{k+l}=(-1)^{kl}\epsilon_k\epsilon_l$ accounts for
evaluation on a tensor. All transposes of degree-zero maps
commute with this conversion.

Let $S$ be a $1$-reduced coaugmented differential graded coalgebra,
graded cocommutative and finite dimensional in each degree. Suppose
that the iterated reduced diagonal of $S$ with $n+1$ outputs
vanishes. We assume an equivalence of augmented associative
differential graded algebras between the following two objects.
\[
 A_0=C^*(K;\Q)=C^\#,\qquad R=S^\#.
\]
Thus $R$ is graded commutative with $(R^+)^{n+1}=0$.
These hypotheses hold, in particular, for a strict core
$S\subseteq C_n$ whose composite inclusion into $C$ is a
quasi-isomorphism. The diagonal condition then follows
from the consecutive cuts of a short simplex, and the transpose
of the inclusion gives the associative comparison. We use the
abstract $S$ in this proof to specify exactly where the choice of
a map enters.

Write $\eta$ for the unit of the associative cobar--bar adjunction.
There are maps
\[
 \eta_{C,n}:C_n\longrightarrow B_{\leq n}\Omega C,\qquad
 \eta_{S,n}:S\longrightarrow B_{\leq n}\Omega S
\]
obtained by restricting $\eta_C$ and factoring $\eta_S$,
respectively. The first is a quasi-isomorphism by
Theorem~\ref{app:layers}. We use the second in the displayed direction. For an augmented algebra quasi-isomorphism
$g:\Omega S\to\Omega C$ recall the maps of
\eqref{c10:eg},
\begin{equation}\label{app:eg}
 \begin{aligned}
 e_g&=H(\eta_{C,n})^{-1}H\big((B_{\leq n}g)\eta_{S,n}\big)
                  :H(S)\longrightarrow H(C_n),\\
 u_g&=H(i_n)e_g:H(S)\longrightarrow H(C).
 \end{aligned}
\end{equation}
Passing to the full bars gives
$H(\eta_C)u_g=H(Bg)H(\eta_S)$. Both units are
quasi-isomorphisms in these degrees and the bar preserves the
quasi-isomorphism $g$. Thus $u_g$ is invertible.

\begin{proposition}\label{app:coherent}
Under the hypotheses above there exist a homotopy section
$\sigma:|K|\to |L|$ of $|i_n|$ and an augmented differential
graded algebra quasi-isomorphism $g:\Omega S\to\Omega C$ such that
\[
                      \sigma_{*,\Q}= e_g u_g^{-1}.
\]
\end{proposition}

The equality concerns maps with values in $H_*(L;\Q)$. We are
free to choose $g$. Fixing $g$ in advance would ask for a
different assertion.

\label{edit:N75}To see where this proposition enters the comparison theorem, return to the proof
of Theorem~\ref{c10:agreement} in Section~\ref{c10:stage-map}, where we choose the
pair $(g,\sigma)$. The map $g$ will be rectified there. Here we must choose it so
that the truncated bar construction already records the homology map of $\sigma$.

For a short route from Proposition~\ref{app:coherent} to its proof,
read Lemma~\ref{app:minimum}, then Section~\ref{app:realize}.
The minimum in Section~\ref{app:prism} takes the earlier of
two parameters along a path. It gives a homotopy that descends to
the quotient. The cohomology calculation in the last section uses
this homotopy to determine the effect of the section in $L$,
before applying the inclusion into $K$.

\section{Several bars in a row}\label{app:multibar}
\index{bar construction!multibar}

Think of a path with $n+1$ distinguished times $0,1,\ldots,n$.
We may also inspect it at a variable number of ordered times
between any two successive integers. When two such times meet,
two adjacent cochains should be multiplied. When the path is
required to take the base point at one of the distinguished
times, the cochain at that time should be evaluated at the base
point. The following complex implements both operations.

For an augmented cochain algebra $A$ with ideal $I=\ker(A\to\Q)$
and a subset $J\subseteq [n]$, let $M_J(A)$ have in multidegree
$\mathbf r=(r_1,\ldots,r_n)$ the vector space
\[
 A_0'\otimes A^{\otimes r_1}\otimes A_1'\otimes\cdots
       \otimes A^{\otimes r_n}\otimes A_n',
 \qquad
 A_i'=\begin{cases}
 \Q&i\in J,\\
 A&i\notin J .
 \end{cases}
\]
Call the distinguished positions $A_i'$ the vertices and the
interior positions on each edge the bars. Write $M_I(A)$ for
the subcomplex of $M_\varnothing(A)$ with $I$ at every vertex.
Here the subscript $I$ denotes an ideal, separately from the
index sets $J$.

Take the direct sum total complex, initially retaining bars
labeled by the unit. If $p$ is the internal cochain degree
and $a=\sum_i r_i$, the total degree is $p-a$. The differential is
\begin{equation}\label{app:total}
 (-1)^a d_{\mathrm{int}}+
 \sum_{i:r_i>0}(-1)^{\sum_{j<i}r_j}
                   \sum_{q=0}^{r_i}(-1)^q\partial^i_q .
\end{equation}
On the edge $i$, number the positions from $0$ to $r_i+1$,
including its two vertices. The face $\partial_q^i$
multiplies positions $q,q+1$, using the augmentation action on
$\Q$ when necessary. Associativity makes the alternating face
sum on each edge square to zero. Faces on different edges
commute, even when the two edges act on the same vertex, by
the bimodule identity. The outer signs make these differentials
anticommute with each other and with the internal differential.

Set
\[
 Q_n(A)=M_\varnothing(A)/M_I(A).
\]
It is useful to recognize $Q_n(A)$ as the limit of the complexes
$M_J(A)$ over all nonempty $J$, with maps given by augmenting
additional vertices. In each multidegree split every vertex
factor $A=\Q\oplus I$. The summand with $I$ at precisely the
vertices in $D$ survives in $M_J$ just when $J\cap D=\varnothing$.
If $D\ne [n]$, all these maps to the term for $J=[n]\setminus D$
identify the surviving copies. If $D=[n]$, every copy vanishes. This verifies the claimed isomorphism on graded spaces.
The comparison maps are chain maps, so the isomorphism holds
for complexes as well.

\begin{example}[The first stage]\label{app:oneedge}
At $n=1$ we have two vertex factors. In bar length zero the
quotient is
\[
 (A\otimes A)/(I\otimes I)
   \cong \Q\oplus(I\otimes 1)\oplus(1\otimes I).
\]
In length one write $x[b]y$ for $x\otimes b\otimes y$. The
face part of its differential is $xb\otimes y-x\otimes by$.
In particular if $b\in I$ is a cocycle, then
\[
 d\big(1[b]1\big)=b\otimes1-1\otimes b .
\]
The two endpoints give cohomologous evaluations. There is more
information in this calculation. For cocycles $x,b\in I$ we have
$d(x[b]1)=xb\otimes 1$, since $x\otimes b$ is zero in the
quotient. Thus the same complex records a primitive for the
product at the first vertex. This is the first instance of
the power of the augmentation ideal that will appear below.
\label{r3:twoedge}For two bars the three faces give
\[
 d_{\rm faces}(1[b|c]1)=b[c]1-1[bc]1+1[b]c .
\]
The middle face merges the two bars and carries the minus sign.
\end{example}

\begin{lemma}\label{app:invariance}
The functors $M_J$, $M_I$ and $Q_n$ preserve augmented
quasi-isomorphisms.
\end{lemma}
\begin{proof}
Filter increasingly by $a$, the total number of bars. On the
associated graded complexes only the internal differential
remains. An augmented quasi-isomorphism is a quasi-isomorphism
on augmentation ideals, and tensor products over $\Q$ preserve
quasi-isomorphisms. This gives the result for both kinds of
$M$ by induction on finite filtration stages and passage to
their union. The quotient sequence gives it for $Q_n$.
The argument works even when the total complexes have negative
degrees.
\end{proof}

\section{Ordered evaluation}\label{app:ordered}
\index{polynomial forms!integration along a simplex}

Let $I_n$ be the union of the consecutive edges $[i-1,i]$ in
$\Delta[n]$. For a pointed simplicial set $K$ put
\[
 E=K^{I_n},\qquad e_i:E\longrightarrow K,\quad e_i(\lambda)=\lambda(i),
 \qquad E_J=\bigcap_{i\in J} e_i^{-1}(*).
\]
Thus $E_\varnothing=E$. We use the simplicial subset
$P=\bigcup_{i=0}^n E_{\{i\}}$. In this section $P$ denotes
this space of paths. A simplex of $P$ is a family of paths
with at least one common distinguished time at which the
whole family is at the base point.

Let $A$ be either $A_{\mathrm{PL}}(K)$ or $C^*(K;\Q)$.
We construct a map from $M_J(A)$ to the corresponding forms
or cochains on $E_J$. On edge $i$ use the $r_i$ components of
the simplicial map
\[
 \Delta[r_i]\longrightarrow\Delta[1]^{r_i},\qquad
               k\longmapsto(0^{r_i-k},1^k)
\]
as the times in increasing order. Orient $\Delta[r_i]$ by its
vertices in \emph{reverse} order. Its $q$th face in this list
identifies times $q$ and $q+1$, counting the two endpoint
times. For example, when $r_i=1$ the oriented boundary is
$[0]-[1]$, giving left multiplication minus right multiplication
as in Example~\ref{app:oneedge}. Give
$D_{\mathbf r}=\prod_i\Delta[r_i]$ the product orientation in
the order of the edges.

On $D_{\mathbf r}\times E_J$, pull back each tensor factor by
evaluation at its prescribed time, using scalars at the fixed
vertices. Form the product $\omega$ in the given order. The
evaluation of the tensor is
\begin{equation}\label{app:integral}
               (-1)^{a(a-1)/2}\int_{D_{\mathbf r}}\omega .
\end{equation}
For cochains we define the integral on a base chain $x$ by
\[
 \left(\int_{D_{\mathbf r}}\omega\right)(x)
    =\omega\big(\operatorname{sh}([D_{\mathbf r}]\otimes x)\big).
\]
Here $\operatorname{sh}$ is the simplicial shuffle map and
$[D_{\mathbf r}]$ is the shuffle of the oriented simplex
chains of the factors. For polynomial forms we integrate
with the parameter differentials first.

We spell out why the latter operation again gives polynomial
forms on the base. Over a base simplex $\Delta[m]$, use increasing
coordinates given by cumulative sums of barycentric coordinates.
The product triangulation orders the integration times relative
to the base coordinates and to one another. On each piece the
bounds in successive integrations are affine, so integration
of a polynomial gives a polynomial with rational coefficients.
Along a face the intervals of zero length disappear and the
forms agree on the common boundary. A degeneracy forgets
cumulative sums, and integration over the adjacent pieces adds
to the integral with those cuts omitted. The forms obtained are
therefore compatible. Stokes' formula on the pieces cancels
the interior facets in oppositely oriented pairs.

For either integral, if $D$ has dimension $a$, we obtain
\[
 d\int_D\omega=(-1)^a
         \left(\int_D d\omega-\int_{\partial D}\omega\right).
\]
For cochains this is the chain map identity for the shuffle
applied to $[D]\otimes x$. On a parameter face two neighboring
evaluations coincide, so that the boundary terms are exactly
the multiplications of \eqref{app:total}. The identity
\[
 (-1)^{a(a-1)/2+a+1}=(-1)^{(a-1)(a-2)/2}
\]
gives the indicated face signs. Thus \eqref{app:integral}
defines a map of complexes. Restriction to an additional
fixed vertex augments the factor at that vertex. In particular
$M_I(A)$ evaluates to zero on each $E_{\{i\}}$. Since every
simplex of $P$ belongs to one of these subsets, we obtain maps
\[
 \begin{aligned}
 \Theta_C &: Q_n(C^*(K))\longrightarrow C^*(P),\\
 \Theta_{\mathrm{PL}} &: Q_n(A_{\mathrm{PL}}(K))
                         \longrightarrow A_{\mathrm{PL}}(P).
 \end{aligned}
\]
Let $\iota_i$ insert an element at vertex $i$, with all other
vertices labeled by the unit and no bars. The parameter domain
is then a point, so both evaluations composed with $\iota_i$
are exactly $e_i^*$ on $P$.

\subsection{The shuffle product for forms}\label{app:shuffle}

For a graded commutative $A$, multiplication and unit insertion
are algebra maps in every simplicial direction. The shuffle
therefore makes $Q_n(A)$ a commutative differential graded
algebra. We specify the sign, as it is needed for the geometric
calculation. For a second tensor with multidegree $\mathbf s$,
write $b=\sum_i s_i$. Interleave the two ordered lists of bars
separately on each edge, and multiply corresponding vertex
factors. Include the signatures of all these shuffles, the
Koszul signs of permutations of the factors, and
\begin{equation}\label{app:shufflesign}
                     (-1)^{pb+\sum_{j>i} r_j s_i}.
\end{equation}
The first term moves the second simplicial degree ahead of the
first internal degree. The second term groups the simplicial
degrees edge by edge. Associativity follows by listing the
interleavings of three lists, each obtained once in either
parenthesization. Interchanging two lists gives graded
commutativity in the total degree. In the differential,
faces between bars of different lists cancel in pairs by
the adjacent interchange. The remaining faces and endpoint
actions give the two terms of the Leibniz rule. These are the
usual shuffle identities with the sign for reordering the
degrees in \eqref{app:total}. A factor in $I$ at each vertex
stays in $I$ at each vertex, so the product passes to the quotient.

To check multiplicativity of $\Theta_{\mathrm{PL}}$, integrate
on $D_{\mathbf r}\times D_{\mathbf s}$ before interleaving the
times. The $b$ differentials of the second parameter space
move past the horizontal degree $p-a$ of the first integrand,
giving $(-1)^{b(p-a)}$. Combining the three signs from
\eqref{app:integral} contributes $(-1)^{ab}$. Regrouping
the parameters edge by edge now gives exactly
\eqref{app:shufflesign}. On each edge the relative order of the
two lists divides the product into shuffle simplices.
In increasing time coordinates the chosen orientation on
$\Delta[r]$ is $(-1)^r$ times the coordinate orientation.
From the all-ones vertex the successive edge vectors
turn the coordinates off in order. The factor $(-1)^r$ is
multiplicative in the length, leaving the shuffle signature
on each piece. Reordering forms contributes precisely the
Koszul signs. Summing the integrals proves the assertion.
In particular the maps $\iota_i$ in the commutative case are
algebra maps.

\section{Comparing the evaluation maps}\label{app:formscochains}

Integration is a cochain map. In general it fails to preserve
products of forms as cup products of cochains. A diagram of
complexes after evaluation will suffice, provided that all
comparisons \emph{before} evaluation are algebra maps.

\begin{lemma}\label{app:mixed}
For a pointed simplicial set $U$ there are natural augmented
associative algebra quasi-isomorphisms
\[
 A_{\mathrm{PL}}(U)\xrightarrow{k_{\mathrm{PL}}}\mathcal R(U)
                         \xleftarrow{k_C} C^*(U).
\]
A natural cochain map $J_U:\mathcal R(U)\to C^*(U)$ satisfies
$J_U k_C=\id$ and $J_U k_{\mathrm{PL}}=\mathcal I_U$,
where $\mathcal I_U$ denotes integration.
\end{lemma}
\begin{proof}
We recall the comparison of F\'elix, Halperin, and Thomas
\cite[Theorem~10.9]{FHT2001} for the present normalization.
Take compatible families on the simplices of $U$ with values
in the simplicial algebra
\[
 \mathcal R_m=A_{\mathrm{PL}}(\Delta[m])\otimes C^*(\Delta[m]).
\]
The two maps insert the unit in the other factor. On a simplex
they are quasi-isomorphisms by the polynomial Poincar\'e lemma
and the K\"unneth formula.

Here is the extension argument which allows one to pass to
an arbitrary simplicial set. Suppose a family in $\mathcal R$
is given on the boundary of $\Delta[m]$. For each nonempty
face $\theta$ of the simplex, consider the coefficient form
of its dual cochain in the second factor. Its restrictions are
prescribed on the facets containing $\theta$. Eliminate the
barycentric coordinate and differential of one vertex of
$\theta$. Each prescribed restriction now kills one pair
$x_i,dx_i$. Extend the given forms independently of that
pair. On common intersections the same operation kills several
pairs, and the projections commute. The alternating sum of
the extensions from single facets, pairs of facets, and so on
has the prescribed restrictions by inclusion and exclusion.
Choose zero when there is no prescription. Summing over
$\theta$ gives the extension.

Thus restriction to the boundary is surjective for $\mathcal R$,
as it is for cochains and polynomial forms. The three functors
send unions to compatible families. By induction on the
skeleton, the exact sequences of pairs, with the products
of the relative complexes over the new cells, give the
quasi-isomorphisms on every skeleton. For passage to all
skeleta at once, the inverse limit of the tower of complexes
is the kernel of $1-\mathrm{shift}$ on their product. Here
the shift takes the next coordinate and restricts it. The
difference map is degreewise onto by successive lifting
along the surjective restrictions. Products are exact over
a field, so the assertion follows from the resulting short
exact sequences.

On each simplex define
\[
 J_m(\alpha\otimes b)=\mathcal I_{\Delta[m]}(\alpha)\smile b,
 \qquad
 \mathcal I_{\Delta[m]}(\alpha)(\tau)
       =\int_{\Delta[k]}\tau^*\alpha\quad (|\alpha|=k).
\]
Stokes' formula and the Leibniz rule give a cochain map.
It is natural for simplicial operators since the integral
of a $k$-form on a degenerate $k$-simplex vanishes. This
defines $J_U$ with the stated restrictions. In particular
$J_U$ and $\mathcal I_U$ are quasi-isomorphisms.
\end{proof}

\begin{lemma}\label{app:evaluations}
There is a commutative diagram of complexes with horizontal
quasi-isomorphisms
\[
 \begin{tikzcd}[column sep=large]
 Q_n(A_{\mathrm{PL}}(K)) \arrow[r,"Q_n(k_{\mathrm{PL}})"]
               \arrow[d,"\Theta_{\mathrm{PL}}"']
 & Q_n(\mathcal R(K)) \arrow[d,"\Theta_{\mathcal R}"]
 & Q_n(C^*(K)) \arrow[l,"Q_n(k_C)"'] \arrow[d,"\Theta_C"]\\
 A_{\mathrm{PL}}(P) \arrow[r,"\mathcal I_P"']
 & C^*(P)
 & C^*(P) \arrow[l,"\id"]
 \end{tikzcd}
\]
which persists upon pulling back the bottom row and the
evaluations along any simplicial map $u:U\to P$. In particular
$u^*\Theta_{\mathrm{PL}}$ is a quasi-isomorphism if and only
if $u^*\Theta_C$ is.
\end{lemma}
\begin{proof}
For the middle arrow, form the ordered product of evaluations
in $\mathcal R(D_{\mathbf r}\times E_J)$, apply
$J_{D_{\mathbf r}\times E_J}$, then use the cochain integral
of \eqref{app:integral}. When two times meet the neighboring
factors multiply in $\mathcal R$ \emph{before} $J$ is applied.
Naturality of $J$ and its compatibility with the differential
now give the same Stokes calculation as before. Restricting
to a fixed vertex augments that factor, so this formula also
passes to $Q_n$.

On the cochain side we recover $\Theta_C$ literally. On the
form side the remaining identity, evaluated on a simplex
$x:\Delta[m]\to E_J$, is
\[
 \mathcal I_{E_J}\left(\int_{D_{\mathbf r}}\omega\right)(x)
   =\mathcal I_{D_{\mathbf r}\times E_J}(\omega)
                    \big(\operatorname{sh}([D_{\mathbf r}]\otimes x)\big).
\]
The left side is the integral of the pullback to
$D_{\mathbf r}\times\Delta[m]$ with parameters first,
by Fubini's formula. The right side is the sum of the same
integrals on the oriented simplices of the product
triangulation. This proves commutation. The horizontal
comparisons follow from Lemmas~\ref{app:invariance}
and~\ref{app:mixed}. All integrations in this proof commute
with pullback in the base variable, which gives the last
assertion.
\end{proof}

\section{A path through the blocks}\label{app:subdiv}
\index{edgewise subdivision}

We now construct the map $u$ needed in the preceding lemma.
For a simplicial set $T$, its $(n+1)$-fold edgewise subdivision
is the simplicial set with
\[
 (\operatorname{sd}_{n+1}T)_m=T_{(n+1)(m+1)-1}.
\]
Write the vertices of the long ordinal as pairs
$(i,j)\in [n]\times[m]$ in lexicographic order, with $i$ the
block index. A simplicial operator acts on $j$ in all the
blocks simultaneously. Put
\[
 Z=\operatorname{sd}_{n+1}L,\qquad a_i:Z\longrightarrow L
\]
where $a_i$ restricts to the $i$th block.

\begin{lemma}\label{app:blockmaps}
The maps $|a_i|$ are homotopy equivalences, homotopic to one
another.
\end{lemma}
\begin{proof}
The canonical homeomorphism
$|\operatorname{sd}_{n+1}T|\to |T|$ distributes the weight
$t_j$ equally over the vertices $(i,j)$, giving each the
weight $t_j/(n+1)$. To see this for $T=\Delta[p]$, represent
the target barycentric coordinates by the lengths of successive
intervals of $[0,1]$ labeled $0,\ldots,p$. Cut $[0,1]$ into
$n+1$ equal parts. Rescale each part to $[0,1]$ and take the
common refinement of the resulting partitions. Its positive
lengths are the $t_j$. The labels in each part give a row of
the required weakly increasing map from the long ordinal to
$[p]$. Deleting a zero length or merging two consecutive
columns of identical labels is exactly a realization
identification. This is an inverse on points. The forward
map is a continuous bijection of compact polyhedra, since
there are only finitely many possible columns and a
nondegenerate column sequence consists of distinct columns.
The general case follows by colimits over the simplices of
$T$. Interpolate linearly between the equal distribution and
the distribution that puts all of $t_j$ on $(i,j)$. This
commutes with all realization identifications and gives the
homotopy to $|a_i|$.
\end{proof}

There is a simplicial map
\[
 \gamma:Z\times I_n\longrightarrow K .
\]
Given a long simplex $\rho$ and a monotone map
$u:[m]\to[n]$ taking values in one edge, restrict $\rho$
to the list $(u(j),j)$, $0\leq j\leq m$. These lists are
natural under simultaneous restriction in each block.
At time $i$ we get $\gamma(-,i)=i_n a_i$. Among the $n+1$
disjoint blocks at least one is constant on $\rho$. Otherwise
they would furnish $n+1$ nonconstant intervals of a simplex
of $L_nK$. The constant is the unique vertex of $K$. By
adjunction we therefore obtain
\[
                          c:Z\longrightarrow P .
\]
The argument below will use $c$ only through the induced
evaluation on $Z$.

\section{The minimum homotopy}\label{app:prism}
\index{Alexander--Whitney diagonal!ordered evaluations}

Define
\[
          \mu_n:Q_n(A_0)\longrightarrow C^*(L)
\]
by multiplying in order and restricting to $L$ when all bar
lengths are zero, and by zero on all other summands.
With one interior bar the two ways of multiplying give
the same product with opposite signs. Thus the prescription
commutes with the differential. A product of $n+1$ reduced
cochains restricts to zero on $L$, so it descends to $Q_n$.

\begin{lemma}\label{app:minimum}
The maps of complexes
\[
 c^*\Theta_C,\quad a_0^*\mu_n:
                 Q_n(A_0)\longrightarrow C^*(Z)
\]
are homotopic. The homotopy is defined before passing to the
quotient and vanishes on $M_I(A_0)$, where $I=A_0^+$.
\end{lemma}
\begin{proof}
On $Z\times I_n\times I_n$ put
\[
                   H(z,s,t)=\gamma(z,\min(s,t)).
\]
The minimum is simplicial. On two different edges it chooses
the coordinate on the earlier edge, and on a product of an
edge with itself it is order preserving. We vary $s$ while
$t$ parametrizes a path. At $s=0$ the path is constant at the
initial evaluation, and at $s=n$ the whole path is traversed.
At intermediate values the adjoint family takes values in
$E$. Only at the endpoints do we need values in $P$.

Evaluate $M_\varnothing(A_0)$ on the prism $Z\times I_n$
using this family. We claim that the resulting cochain map
$F$ vanishes on $M_I(A_0)$ at every multidegree. On edge
$i$, the $j$th interior evaluation reads on the vertex
$v\in[r_i]$ the time
\[
         i-1+\mathbf 1_{\{v\geq r_i+1-j\}},
                    \qquad 1\leq j\leq r_i .
\]
Thus the time functions on a parameter simplex are individually
weakly increasing. At each vertex they are also ordered
from one tensor factor to the next, including the distinguished
times $0,\ldots,n$.

Take an $m$-simplex $(\rho,u)$ of $Z\times I_n$ and one term
of the shuffle with the simplex chains of $D_{\mathbf r}$.
On the shuffle ordinal write $\beta$ for the projection to
$[m]$ and $\theta$ for the time of one factor as read on the
parameter projection. The Alexander--Whitney product assigns
that factor a segment of the shuffle ordinal. Its evaluation
on the segment is the restriction of $\rho$ to the list
\begin{equation}\label{app:orderedlist}
       \big(\min(u(\beta(l)),\theta(l)),\,\beta(l)\big)
\end{equation}
as $l$ runs through the segment. Both coordinates are weakly
increasing. At a junction the same $l$ is used by two adjacent
factors, and the next time is at least the preceding one.
Consequently the entire list, including the jumps between
factors, is weakly increasing in the long ordinal.

Suppose the contribution were nonzero. A reduced normalized
cochain on our reduced simplicial set vanishes on every
constant simplex. Hence each of the $n+1$ distinguished factors
in $I$ would have to evaluate on a nonconstant restriction.
The interval from its first to its last vertex in
\eqref{app:orderedlist} is then itself nonconstant, since
every further restriction of a constant simplex is constant.
These $n+1$ intervals are in order with disjoint interiors.
Filling the gaps by the intervening intervals and adding any
initial and final gaps gives a consecutive cut with at least
$n+1$ active pieces. This contradicts $\rho\in L_nK$. The
vanishing holds separately for each shuffle term.

The cochain map $F$ thus descends to $Q_n(A_0)$. Its value
at $s=n$ is $c^*\Theta_C$. At $s=0$ all evaluations factor
through the first block, independently of the parameters.
If any bars are present, the projection of a shuffle to
$[m]$ has a repetition. The normalized product vanishes
on the resulting degenerate simplex. In bar length zero
we obtain exactly $a_0^*\mu_n$.

For an explicit cochain homotopy put $e=\sum_{i=1}^n[i-1,i]$
and set
\[
 h(x)(z)=(-1)^{|z|}F(x)\big(\operatorname{sh}(z\otimes e)\big)
\]
for a homogeneous chain $z$ of $Z$. In $dh+hd$ the two terms
with $\partial z$ have opposite signs. The remaining term
uses $\partial e=[n]-[0]$ and gives
$dh+hd=c^*\Theta_C-a_0^*\mu_n$.
\end{proof}

To pass the homotopy from $M_\varnothing$ to a quotient we need the vanishing condition throughout the prism. Vanishing at the two ends
only allows us to define the two endpoint maps on that
quotient. Formula~\eqref{app:orderedlist} supplies the missing
condition in every dimension.

\section{Choosing the associative comparison}\label{app:choose}
\index{commutative differential graded algebra!associative comparison}

Return to the assumptions of Proposition~\ref{app:coherent}.
By Lemma~\ref{app:mixed}, $R$ and $A_{\mathrm{PL}}(K)$ are
equivalent as augmented associative algebras. Apply the
theorem of Campos, Petersen, Robert-Nicoud, and Wierstra
\cite[Theorem~A]{CPRW} to their augmentation ideals as
nonunital algebras over $\Q$. The two commutative ideals are
equivalent as commutative differential graded algebras.
Adjoining the unit gives an augmented commutative equivalence.

Choose a diagram of augmented commutative algebras
\begin{equation}\label{app:roof}
              A_{\mathrm{PL}}(K)\xleftarrow{\ v\ }V
                                \xrightarrow{\ w\ }R
\end{equation}
of quasi-isomorphisms. Here $V$ is free graded commutative
on generators of degrees at least two with a triangular
differential. To obtain it take a Sullivan resolution of
the $1$-reduced $R$ and represent the equivalence with
$A_{\mathrm{PL}}(K)$ by a map out of this cofibrant source.
Positivity of the generators ensures compatibility with the
augmentations. For this choice one may work with
$\Z$-graded algebras over $\Q$ and the usual model structures
\cite{Hin,FHT2001}.

Use the inclusions of Lemma~\ref{app:mixed} to specify in the
homotopy category of augmented associative algebras the map
\begin{equation}\label{app:xi}
      \xi=k_C^{-1} k_{\mathrm{PL}}\,v\,w^{-1}:R\longrightarrow A_0 .
\end{equation}
Even when an inclusion $S\hookrightarrow C$ is available,
the theorem about commutative equivalence only provides the
existence of a comparison. Identifying $\xi$ with the inverse of the restriction $A_0\to R$ would require a separate argument.
We use \emph{this} $\xi$ in choosing a cobar map.
The functor $H Q_n$ factors through the homotopy category
by Lemma~\ref{app:invariance}, so $H(Q_n\xi)$ is unambiguous.

\GPReserve*{12\baselineskip}
\subsection{A free algebra calculation}\label{app:augmentation}

For an augmented algebra $F$ with ideal $J$ there is a cochain
map
\[
             q_F:Q_n(F)\longrightarrow F/J^{n+1}
\]
given by the ordered product at zero bar lengths and zero on
the remaining summands. As for $\mu_n$, the two faces of a
single bar cancel after multiplication. The product on the
subcomplex with $J$ at every vertex belongs to $J^{n+1}$.
For a commutative $F$, the shuffle in positive total bar length
still has positive bar length, so $q_F$ is multiplicative.
For $F=R$ write $\beta_R:Q_n(R)\to R$, using
$(R^+)^{n+1}=0$. For $F=A_0$, composing $q_{A_0}$ with the
induced restriction to $L$ gives $\mu_n$.

\begin{lemma}\label{app:free}
Let $F=(B\Omega S)^\#$, with augmentation ideal $J$.
Then $F$ is cofibrant as an augmented associative algebra,
\[
             F/J^{n+1}=(B_{\leq n}\Omega S)^\#,
\]
and $q_F$ is a quasi-isomorphism.
\end{lemma}
\begin{proof}
Since $S$ is $1$-reduced of finite type, $\Omega S$ has
finite type and its reduced part begins in degree one.
The same finiteness holds for $B\Omega S$. Dualizing
deconcatenation therefore gives the tensor algebra
\[
                         F=T\big((s\overline{\Omega S})^\#\big)
\]
with generators of degrees at least two. In each degree only finitely many tensor lengths occur, so the ordinary tensor algebra suffices. The quotient by $J^{n+1}$ retains
exactly the dual of the indicated bar truncation.

Order the generators first by the number of letters of
$s^{-1}\bar S$ in the word of $\Omega S$ that they dualize.
The linear differential coming from the boundary of $S$
preserves that number. The transpose of splitting by the
diagonal decreases it. The quadratic part dual to multiplication
in $\Omega S$ uses two words, both strictly shorter. At a
fixed number of letters, for the first linear differential
choose a homogeneous basis of cycles followed by a basis of a
complement. The differential of each generator now involves
only earlier generators. This is a semi-free filtration,
hence $F$ is cofibrant. The same order on the first letter
of a nonempty tensor word of $F$ shows that $J$ is semi-free
as a right $F$-module. Ordering by the last letter gives
the left module assertion.

Recall why a semi-free left module $N$ allows us to contract
the two-sided bar
\[
  \bigoplus_{r\geq 0} M\otimes F^{\otimes r}\otimes N
                             \longrightarrow M\otimes_F N
\]
by augmentation up to quasi-isomorphism, for any right
module $M$. For $N=F$ insert a unit on the free end,
sending the last factor into the list of bars. With
$(-1)^{r+1}$ times this insertion at length $r$, the earlier
faces cancel against the insertion after a face, and the
last face is the identity. In augmented length $-1$ the
insertion is $m\mapsto m\otimes1$. The sign $(-1)^r$ on
the internal differential makes it anticommute with the
insertion. The assertion passes to sums of shifts of $F$.
For the filtration of $N$ by its semi-free stages, the
sequences are split on underlying graded modules. Thus tensoring
over $F$ preserves those exact sequences. Comparison on
successive quotients and passage to their union proves the
claim.

In our tensor algebra multiplication also gives isomorphisms
\[
             J^a\otimes_F J\xrightarrow{\ \cong\ }J^{a+1},
                          \qquad a\geq 1.
\]
On graded words the inverse separates the last letter.
Moving any preceding letters across $\otimes_F$ proves
that it is an inverse on both sides. Since multiplication
commutes with the differential, this graded isomorphism is
one of complexes.

Contract the edges of the multibar successively from left
to right. The first two vertex modules are $F,F$ in the
unrestricted case and $J^a,J$ after $a-1$ contractions
in the ideal case. At each step filter by the sum $b$ of
the remaining bar lengths. On its associated graded the
contraction just proved is tensored over $\Q$ with the
remaining factors. For the total signs, multiply the
summand of current length $r$ by $(-1)^{br}$. This changes
the current face signs by $(-1)^b$ and leaves the internal
sign $(-1)^{r+b}$ in place, which is the usual total
differential with the common factor $(-1)^b$. The
augmentation at $r=0$ is unchanged. Induction on the
finite filtration stages and union justify each contraction.
Consequently the maps from $M_\varnothing(F)$ to $F$ and
from the subcomplex with $J$ at all vertices to $J^{n+1}$
are quasi-isomorphisms. Passing to their quotients gives
the assertion about $q_F$.
\end{proof}

\subsection{Two strict identities}\label{app:strictidentities}

We now use the resolution on the finite type side. It is
essential here that the algebra map obtained by choosing a
representative of a homotopy class has source $F$. The
\label{r3:ambient}ambient complex $C$ need not be degreewise finite
dimensional. Its group in homological degree one vanishes by
$1$-reduction.

\begin{lemma}\label{app:dual}
The map $\mu_n$ is a quasi-isomorphism. More precisely, there
exists an augmented algebra quasi-isomorphism
$f:\Omega C\to\Omega S$ such that, writing
\[
 \begin{aligned}
 h&=\eta_S^\#:F\longrightarrow R,\\
 m&=\big((Bf)\eta_C\big)^\#:F\longrightarrow A_0,\\
 l&=\big((B_{\leq n}f)\eta_{C,n}\big)^\#:
                     F/J^{n+1}\longrightarrow C^*(L),
 \end{aligned}
\]
we have $[m]=\xi[h]$ and the following strict equalities of
cochain maps,
\begin{equation}\label{app:strict}
   \mu_n Q_n(m)=l q_F,\qquad
   \beta_R Q_n(h)=\eta_{S,n}^\# q_F .
\end{equation}
\end{lemma}
\begin{proof}
The unit $\eta_S$ is a quasi-isomorphism for a $1$-reduced
coalgebra, by the connected bar--cobar comparison
\cite{LV}. Thus $h$ is a quasi-isomorphism. By
Lemma~\ref{app:free} the source $F$ is cofibrant.
Represent $\xi[h]$ by a strict augmented algebra map
$m:F\to A_0$. Equivalently one can lift along the arrows
pointing backwards in \eqref{app:xi} successively, using
the lifting in Lemma~\ref{c10:lifting}. The induced cohomology
map shows that $m$ is a quasi-isomorphism.

Apply Lemma~\ref{c10:transposition}. To recall its key point,
transpose $m$ by defining
\[
 p:C\longrightarrow F^\#=B\Omega S,\qquad
             p(x)(y)=m(y)(x).
\]
The finiteness used in the equality on the right is that
of $B\Omega S$. Evaluating the product of two functionals
shows that $p$ respects the diagonal. The identity $p^\#=m$
makes $p$ a quasi-isomorphism by exactness and faithfulness
of vector space duality. Only the evaluation of elements
of $C$ was used. Its cobar adjoint
$f=\varepsilon_{\Omega S}\Omega p$ is a quasi-isomorphism
by $1$-reduction and the bar--cobar counit. Adjointness gives
$p=(Bf)\eta_C$.

On $C_n$ the last identity factors strictly through the
truncated bar. Thus the composite of $m$ with restriction
to $L$ factors through $F/J^{n+1}$ by $l$. Likewise $h$
factors through this quotient by $\eta_{S,n}^\#$.
At zero bar lengths these are exactly \eqref{app:strict}
by multiplicativity. With any positive bar length both
sides of each equality are zero.

The finite length filtration of the truncated bar shows
that $B_{\leq n}f$ is a quasi-isomorphism. On the graded
pieces it acts by the tensor powers of the suspended map on
augmentation ideals. By Theorem~\ref{app:layers},
$\eta_{C,n}$ is also a quasi-isomorphism. Hence $l$ is one.
Now $Q_n(m)$ and $q_F$ are quasi-isomorphisms by
Lemmas~\ref{app:invariance} and~\ref{app:free}. The first
identity of \eqref{app:strict} gives the assertion about $\mu_n$.
\end{proof}

\section{Realizing the section and computing its effect}\label{app:realize}
\index{homotopy section!prescribed homology map}

\begin{proof}[Proof of Proposition~\ref{app:coherent}]
We first produce the map of spaces. We then compute it in
cohomology before returning to the coalgebra $S$.

\smallskip
\noindent\emph{A commutative model of the section.}
By Lemma~\ref{app:minimum} we have
$H(c^*\Theta_C)=H(a_0^*)H(\mu_n)$. Both factors are isomorphisms
by Lemmas~\ref{app:blockmaps} and~\ref{app:dual}.
Lemma~\ref{app:evaluations} applied to $c$ therefore gives a
commutative algebra quasi-isomorphism
\[
 c^*\Theta_{\mathrm{PL}}:Q_n(A_{\mathrm{PL}}(K))
                                   \longrightarrow A_{\mathrm{PL}}(Z).
\]
We have used only the indicated cochain comparisons involving $c$. Use the diagram \eqref{app:roof} to form
\[
 \begin{aligned}
 \alpha&=c^*\Theta_{\mathrm{PL}} Q_n(v):
                  Q_n(V)\longrightarrow A_{\mathrm{PL}}(Z),\\
 \beta&=\beta_R Q_n(w): Q_n(V)\longrightarrow R .
 \end{aligned}
\]
The map $\alpha$ is a quasi-isomorphism. By evaluating at the
first distinguished vertex we have strict equalities
\begin{equation}\label{app:vertex}
      \alpha\iota_0=(i_n a_0)^* v,\qquad \beta\iota_0=w .
\end{equation}

The unnormalized multibar may have negative degrees.
Pass to $NQ_n(V)$, its quotient by the degeneracies in the
bar directions. A degenerate summand contains an interior
bar labeled by $1$. Such terms form an ideal for the shuffle,
since an interleaving keeps each interior bar. Normalization
in the $n$ simplicial directions in turn gives a
quasi-isomorphism. More explicitly, the usual contracting
homotopy of degenerate simplicial chains in one direction
is natural in all the other directions and commutes with
the internal differential. Putting the simplicial degree
being contracted first by the signed permutation of degrees
in the total complex makes its homotopy anticommute with
the remaining terms of the differential. This proves the
claim for the direct sum total complex at each step.

In $NQ_n(V)$ each interior bar has internal degree at least
two. Subtracting one for its simplicial degree still leaves
a positive contribution. Thus the quotient is nonnegatively
graded. The map $\beta$ kills the degeneracies by construction.
For $\alpha$, the evaluation form of a tensor with a unit bar
is pulled back by the map forgetting the corresponding time.
Its parameter degree is therefore too small for the integral
in \eqref{app:integral}. Hence $\alpha,\beta$ and the identities
\eqref{app:vertex} pass to this quotient. We retain the same
notation for the descended maps.

By Lemmas~\ref{c10:stage-rational} and~\ref{app:blockmaps},
$|L|$ and $|Z|$ are simply connected rational spaces of finite
rational type. \label{r3:ft}The degreewise finite dimensionality of $H^*(L)$
also follows from the quasi-isomorphism $l$ of Lemma~\ref{app:dual}.
The total dimension can be infinite. For $K$ minimal for $S^2_{\Q}$,
take $n=1$ and $S=\Q\oplus\Q c_2$ with $c_2$ primitive and zero
differential. Then $B_{\le1}\Omega S=\Q\oplus sT^+(s^{-1}c_2)$
has zero differential, giving $H^k(L_1K;\Q)\cong\Q$ for every
$k\ge2$.
The normalized algebra has $H^0=\Q$ and $H^1=0$ by $\alpha$.
The simply connected finite type realization theorem
\cite{BousfieldGugenheim1976,FHT2001} applies to the diagram.
In the homotopy category of commutative algebras take
\[
  v\,w^{-1}\,\beta\,\alpha^{-1}:
           A_{\mathrm{PL}}(Z)\longrightarrow A_{\mathrm{PL}}(K).
\]
It gives a map $\sigma_Z:|K|\to |Z|$ by contravariance.
Composing the algebra map with $(i_n a_0)^*$ and using
\eqref{app:vertex} gives
\[
 v\,w^{-1}\,\beta\,\alpha^{-1}(i_na_0)^*
       =v\,w^{-1}\,\beta\,\iota_0 v^{-1}
       =\id .
\]
The spaces are already rational, so
$|i_n a_0|\sigma_Z\simeq\id$ is an ordinary homotopy.
Take $\sigma=|a_0|\sigma_Z$.

\smallskip
\noindent\emph{The map on cohomology.}
The comparison on $K$ and the comparison of evaluations
pulled back to $Z$ give, respectively,
\begin{align}
 H(\mathcal I_K)H(v)
      &=H(\xi)H(w),\label{app:mixedfirst}\\
 H(\mathcal I_Z)H(\alpha)
      &=H(a_0^*)H(\mu_n)H(Q_n\xi)H(Q_nw).
                                                  \label{app:mixedsecond}
\end{align}
For \eqref{app:mixedfirst}, compose the two inclusions of
Lemma~\ref{app:mixed} with $J_K$ and use \eqref{app:xi}.
For \eqref{app:mixedsecond} first apply $Q_n$ to the
\emph{algebra inclusions}, then use the mixed evaluation
of Lemma~\ref{app:evaluations} and the minimum homotopy.
Only after taking ordered products have we integrated forms.
This order of operations lets us apply $Q_n$ exclusively to multiplicative maps. Both calculations can be made with the unnormalized
complexes since the normalization projection induces an
isomorphism in cohomology.

To see the cancellations, the induced map from $H^*(L)$ to
$H^*(K)$ is
\[
 \sigma^*=H(\mathcal I_K)H(v)H(w)^{-1}
        H(\beta)H(\alpha)^{-1}H(\mathcal I_Z)^{-1} H(a_0^*).
\]
Substitute \eqref{app:mixedfirst} and \eqref{app:mixedsecond}
and write $H(\beta)=H(\beta_R)H(Q_nw)$. Using $[m]=\xi[h]$
in the next line, we obtain
\begin{equation}\label{app:sectioncalc}
 \begin{aligned}
 \sigma^*
 &=H(\xi)H(\beta_R)H(Q_n\xi)^{-1}H(\mu_n)^{-1}\\
 &=H(m)H(h)^{-1}H(\beta_R)H(Q_nh)
                       \big(H(\mu_n)H(Q_nm)\big)^{-1}\\
 &=H(m)H(h)^{-1}H(\eta_{S,n}^\#)H(l)^{-1}.
 \end{aligned}
\end{equation}
In the last step the two occurrences of $H(q_F)$ from
\eqref{app:strict} cancel. This is why the same comparison
$\xi$ was kept in the two constructions.

\smallskip
\GPReserve{9\baselineskip}
\noindent\emph{Back to chains.}\label{rev:F07}
Order the cobar generators by increasing homological degree.
The linear differential lowers degree by one, and $1$-reduction
makes every letter in a decomposable differential positive in
degree. Each letter therefore occurs earlier in the order.
Both cobar algebras are semi-free. Choose an augmented
homotopy inverse $g:\Omega S\to\Omega C$ to $f$, represented
by a strict map between these cofibrant and fibrant algebras.
The finite bar filtration implies that
$H(B_{\leq n}g)=H(B_{\leq n}f)^{-1}$, since the truncated
bar preserves augmented quasi-isomorphisms and hence induces
a functor after localization. The full bar has the same
property by passage to the union.

Transpose \eqref{app:sectioncalc} on homology. All the
homology groups involved are of finite type, using the
comparison with $S$ and the quasi-isomorphism $l$ for the stage.
In the conventions of \eqref{app:eg} this gives
\[
 \begin{aligned}
 \sigma_{*,\Q}
   &= H\big((B_{\leq n}f)\eta_{C,n}\big)^{-1}
                H(\eta_{S,n})H(\eta_S)^{-1}H\big((Bf)\eta_C\big)\\
   &=\underbrace{H(\eta_{C,n})^{-1}
                       H\big((B_{\leq n}g)\eta_{S,n}\big)}_{e_g}
       \ \underbrace{H(\eta_S)^{-1}H\big((Bf)\eta_C\big)}_{u_g^{-1}} .
 \end{aligned}
\]
For the second factor use $H(\eta_C)u_g=H(Bg)H(\eta_S)$
from the full bar. The first factor still takes values in
$H_*(L_nK;\Q)$. This is the asserted equality at level $n$.
\end{proof}
\chapterfinish
\chapter[Further Descent of Marked Quotients]{Further Descent\\of Marked Quotients}
\label{app:descent}

\label{edit:N93}Chapter~\ref{ch:11} gives the global section class.
Sections~\ref{gt:open-sections} and~\ref{gt:polynomial} explain how to represent
it locally with prescribed values at the vertices. Here we supply the totalization
argument and then consider what happens when the coefficient ring varies.
\chaptergoal{Determine which data of a quotient can be recovered from compatible local data.}{Polynomial totalization preserves the indicated nilpotency identities. Bounded marked quotients form a sheaf for faithfully flat descent (Theorem~\ref{sheaf:witness-sheaf}).}
\label{edit:N76}Readers coming from Section~\ref{gt:polynomial} can turn directly
to Proposition~\ref{sheaf:TW-holim}, \emph{Polynomial totalization and the
homotopy limit}. For ordinary global sections, the key point is the
surjectivity test in Proposition~\ref{sheaf:sections}. The coefficient
question begins in Section~\ref{sheaf:marked}, \emph{Marked ideals over
coefficient rings}. Here the marking records the embedded kernel, and
a finite projective profile fixes the ranks of the graded quotient
and controls nonflat changes of scalars. This study of coefficient
descent is independent of the proof of Theorem~\ref{geo:three-visions}.

We assume familiarity with projective modules, flat base change and
hypercohomology spectral sequences. We recall Reedy model structures,
simplicial frames, fpqc sites, torsors and mapping spaces in localized
$\infty$-categories as they enter the argument.

\section{Polynomial totalization}\label{app:totalization}

Let $B^\bullet$ be a cosimplicial nonnegatively graded cdga. Its
Thom--Whitney totalization\index{Thom--Whitney totalization} is the end\index{end@end!multiplicative totalization}
\begin{equation}\label{sheaf:TW}
\begin{aligned}
 \operatorname{TW}(B^\bullet)
 ={}&\bigl\{(\omega_p)\in\prod_{p\ge0}\Omega_p\otimes B^p:
 \\[-1pt]
 & (\theta^*\otimes\id)\omega_q
       =(\id\otimes B(\theta))\omega_p
 \\[-1pt]
 & \hspace{22mm}\text{for every }\theta:[p]\to[q]\bigr\}.
\end{aligned}
\end{equation}
The equality for $\theta$ lies in $\Omega_p\otimes B^q$.
The product is the componentwise graded tensor product, and
the differential is the total differential.\index{total differential}  Consequently
this end carries a cdga structure.

\begin{definition}[A polynomial simplicial frame]
\label{sheaf:def:frame}
\index{simplicial frame@simplicial frame!polynomial}
A simplicial frame on a cdga $B$ is a simplicial cdga $\widehat B_\bullet$
with surjective boundary matching maps and a map from the constant
simplicial cdga $B$ that is a quasi\hyp{}isomorphism in each degree
and an isomorphism $B\cong\widehat B_0$ in degree zero. The
polynomial frame is $B\otimes\Omega_\bullet$: its constant
inclusions are quasi\hyp{}isomorphisms, and its boundary maps are
surjective by extension of forms. Tensoring over $\Q$ preserves
the finite limits that describe one simplex boundary.
\end{definition}

The end construction is also used in
\cite[\S3.1.2]{Hinich1997}. We separate its comparison with
normalized cochains from its multiplicative homotopy-limit property.
Proposition~\ref{sheaf:TW-holim} establishes both comparisons.

\begin{proposition}[Polynomial totalization and the homotopy limit]
\label{sheaf:TW-holim}
Let $B^\bullet$ be a cosimplicial nonnegatively graded rational cdga.
The integration map
\begin{equation}\label{sheaf:TW-normalized}
 U\operatorname{TW}(B^\bullet)\longrightarrow
        \operatorname{Tot}N(UB^\bullet)
\end{equation}
is a natural chain homotopy equivalence. Here $U$ forgets multiplication
and $N$ denotes cosimplicial normalization. In the Bousfield--Gugenheim model category of
nonnegatively graded rational cdgas,
$\operatorname{TW}(B^\bullet)$ represents
$\operatorname{holim}_{\Delta}B^\bullet$.
\end{proposition}
\begin{proof}
Let $C^*(\Delta^p;\Q)$ be normalized simplicial cochains. Integration,
the Whitney map, and a polynomial contraction give a natural
contraction of complexes
\[
 \begin{gathered}
 \Omega_p\ \underset{W_p}{\overset{I_p}{\rightleftarrows}}
 C^*(\Delta^p;\Q),\qquad I_pW_p=\id,\\
 \qquad W_pI_p-\id=d \eta_p+\eta_pd.
 \end{gathered}
\]
The maps and homotopies commute with all simplicial operators;
an explicit proof is
\cite[Theorem~4.3 and its proof]{LunardonDupont}.
Tensor with $B^p$ and impose the compatibility relations of
\eqref{sheaf:TW}. Naturality ensures that the maps and homotopies
restrict to these ends, so they still give a contraction.

The cochain end is $\operatorname{Tot}N(UB^\bullet)$. To see the
identification, evaluate its $p$th component on the top simplex
$[0,\ldots,p]$. The result lies in
$N^p(UB^\bullet)=\bigcap_i\ker(s^i:UB^p\to UB^{p-1})$,
because a degenerate top simplex has zero normalized chain.
Conversely, a normalized element $b_p$ determines the coefficient
on a face $\theta:[p]\hookrightarrow[q]$ by $B(\theta)b_p$.
These formulas are inverse and intertwine the total differentials.
In total degree $m$ only $p\le m$ contributes, by nonnegativity.
This proves \eqref{sheaf:TW-normalized}. Integration is used here
only as a map of complexes.

For the homotopy-limit assertion we verify the framing hypotheses.
The matching map $f_p:B^p\to M^pB$ is surjective degreewise.
To lift compatible codegeneracy values $x_i$, start with $x=0$
and correct it successively by
$x\mapsto x+d^{i+1}(x_i-s^ix)$, for $i=0,\ldots,p-1$.
The cosimplicial identities make the $i$th value correct and leave
the earlier ones unchanged. Here the superscript in $d^i$ indicates a coface. The kernel of $f_p$ is the normalized summand.
Thus $B^\bullet$ is Reedy fibrant.\index{Reedy fibrant diagram}

Moreover, $B^p\otimes\Omega_\bullet$ is a Reedy simplicial frame
on the whole diagram. Here $\APL(\Delta^q,\partial\Delta^q)$ denotes the kernel of
restriction $\Omega_q\to\APL(\partial\Delta^q)$. For a
parameter boundary, the relative matching map is
\[
 \begin{aligned}
 B^p\otimes\Omega_q&\longrightarrow T_{p,q},\\
 T_{p,q}&=(M^pB\otimes\Omega_q)
 \mathbin{\times_{M^pB\otimes\APL(\partial\Delta^q)}}
 (B^p\otimes\APL(\partial\Delta^q)).
 \end{aligned}
\]
Both $f_p$ and restriction of forms are surjective. Splitting these
maps as graded vector-space maps proves surjectivity of the displayed
map; its kernel is
$\ker f_p\otimes\APL(\Delta^q,\partial\Delta^q)$.
Finite matching limits commute with tensoring over $\Q$.
The constant inclusions into the frames are quasi\hyp{}isomorphisms,
as in Definition~\ref{sheaf:def:frame}.

The framed total-object theorem now applies. Its end against the
cosimplicial standard simplex is precisely \eqref{sheaf:TW}, and its
comparison with the homotopy limit is a weak equivalence
\cite[Definition~19.8.1(2), p.~426, and Theorem~19.8.7(2), p.~427]{Hirschhorn2003}.
Here the diagram category is equipped with its Reedy framing.
The matching-map verification above ensures that the framed hypothesis holds.
This comparison takes place in cdgas, so it retains multiplication.
\end{proof}

Here a \emph{strict marking} means that the embedded ideals or maps
from a fixed source are part of the data, and that they commute
strictly with the cosimplicial structure maps. The next proposition applies
to identities on these marked ideals or source maps.

For a cosimplicial differential ideal\index{marked ideal@marked ideal!in totalization} $I^\bullet\subset
B^\bullet$, define $\operatorname{TW}(I^\bullet)$ to be the
intersection of \eqref{sheaf:TW} with
$\prod_p\Omega_p\otimes I^p$.  It is a differential ideal
of $\operatorname{TW}(B^\bullet)$.

\begin{proposition}[Nilpotency identities survive totalization]
\label{sheaf:marked-identity}\index{nilpotency@nilpotency!totalized marked ideal}
Let $N\ge1$ and suppose that $(I^p)^N=0$ for every $p$. Then
\[
 \operatorname{TW}(I^\bullet)^N=0.
\]
If $M$ is an augmented cdga with $\m=M^+$ and a compatible family
of cdga maps
$q_p:M\to\Omega_p\otimes B^p$ annihilates $\m^N$ for
every $p$, its induced map
$q:M\to\operatorname{TW}(B^\bullet)$ also annihilates
$\m^N$.
\end{proposition}

\begin{proof}
Take $N$ elements of $\operatorname{TW}(I^\bullet)$.
Their product has $p$th component in
$\Omega_p\otimes(I^p)^N$, which is zero.  A family all of
whose components vanish is zero in the end.  For the second
assertion, the $p$th component of $q(z)$ is $q_p(z)$.
It vanishes for every $p$ when $z\in\m^N$.
\end{proof}

The hypothesis is an identity on entire polynomial families.
Beyond the vertices we must also check the terms of positive
differential degree. The conclusion concerns precisely the marked
ideal $\operatorname{TW}(I^\bullet)$, which can be smaller than the
whole augmentation ideal, or the indicated power $\m^N$ of the source.

\section{Ordinary sections and strict quotients}
\label{sheaf:coordination}

\subsection{The kernel of a nonsurjective comparison}

A quasi\hyp{}isomorphism from a minimal algebra\index{minimal model@minimal model!strict quotient versus comparison} to a reconstructed
cdga can miss elements of the target.\index{quasi\hyp{}isomorphism@quasi\hyp{}isomorphism!nonsurjective}
Even when it kills a prescribed power of the augmentation ideal,
its kernel can carry nonzero cohomology. Recall the example
that showed us why surjectivity matters.

\begin{example}[A reminder about the source]\label{sheaf:nonsurjective}\index{acyclic ideal@acyclic ideal!comparison kernel failure}
In Example~\ref{found:example:surjective-trick}, the map
$M=(\Lambda(x_2,y_3),dy=x^2)\to A$ is a quasi\hyp{}isomorphism that
annihilates $\m^2$, yet its kernel contains the nonzero class
$[x^2]\in H^4(\m^2)$. The missing surjectivity is what prevents
using the short exact sequence of a quotient. The complete added-pair
calculation is kept in that example.
\end{example}

\subsection{A sufficient criterion for ordinary global sections}

Now let $\mathcal A$ be a sheaf of cdgas on $Y$,
and let $\mathcal J$ be a differential ideal.  Exactness of
$\mathcal J$ as a complex of sheaves\index{exact complex of sheaves} means that its cohomology
sheaves vanish; this can be checked at every stalk.\index{stalk}  The global section complex, however, can have nonzero cohomology.  Global sections form a left exact functor\index{global sections@global sections!ordinary and derived}, and
its higher derived functors measure this discrepancy.

\begin{proposition}\label{sheaf:sections}\index{global sections@global sections!acyclicity criterion}
Suppose that $\mathcal J$ is exact, bounded below, and
termwise acyclic for global sections:
\[
 H^p(Y,\mathcal J^q)=0
 \qquad(p>0,\text{ every }q).
\]
Then $\Gamma(Y,\mathcal J)$ is acyclic, and
\[
 \Gamma(Y,\mathcal A)\longrightarrow
            \Gamma(Y,\mathcal A/\mathcal J)
\]
is a surjective quasi\hyp{}isomorphism.  If $\mathcal I$ is a
sheaf of ideals and $\mathcal J\supseteq\mathcal I^N$,
then
\[
 \Gamma(Y,\mathcal J)\supseteq\Gamma(Y,\mathcal I)^N.
\]
\end{proposition}

\begin{proof}
There are two bounded-below hypercohomology spectral sequences.\index{hypercohomology@hypercohomology!spectral sequences}
To see both, take an injective Cartan--Eilenberg resolution of the
bounded-below complex $\mathcal J$. Resolve boundaries and cohomology first, and form
resolutions of cycles and terms by the injective horseshoe construction.
In each vertical resolution degree the resulting short exact sequences
split because their left terms are injective.
The horizontal differential is the composite through the next boundary.
Applying sections therefore preserves horizontal cohomology in each
resolution degree. Filtering the resulting double complex in the two
orders gives $H^p(Y,\mathcal H^q\mathcal J)$ and
$H^p(Y,\mathcal J^q)$ on the second and first pages respectively.
Each total degree has a finite filtration, so both converge.
The first has zero terms, since $\mathcal J$ is exact.
The second is concentrated in sheaf-cohomological degree
zero by the displayed acyclicity hypothesis, and therefore
computes the cohomology of $\Gamma(Y,\mathcal J)$.
Both compute the same hypercohomology, so this section
complex is acyclic.  Boundedness below ensures the
convergence used here.

For each $q$, the short exact sequence of sheaves
\[
 0\longrightarrow\mathcal J^q\longrightarrow
 \mathcal A^q\longrightarrow
 (\mathcal A/\mathcal J)^q\longrightarrow0
\]
has a long exact sequence of global-section cohomology.
The term $H^1(Y,\mathcal J^q)$ vanishes.  Consequently
the induced map of section complexes is surjective in
degree $q$, and its kernel is $\Gamma(Y,\mathcal J)$.
The acyclicity just proved gives the quasi\hyp{}isomorphism.
Finally, a product of $N$ sections of $\mathcal I$ is
a section of $\mathcal I^N\subseteq\mathcal J$.
\end{proof}

A contraction of $\mathcal J$ compatible with restrictions
contracts its section complex directly. Lifting quotient sections
requires a separate argument. Here the vanishing of $H^1$ supplies
that argument. Both properties concern the ideal itself and need
to be checked even if one has resolved the ambient algebra.

Even when this proposition produces a strict quotient of
global sections, applying the definition of $\Hnil$ still
requires comparison with the specified minimal algebra.
Primitive recognition in Chapter~\ref{ch:coalgebras}
provides a way to recognize the necessary surjectivity.

\section{Marked ideals over coefficient rings}
\label{sheaf:marked}

\subsection{A second site}

We now fix a minimal Sullivan algebra $M=(\Lambda V,d)$
over $\Q$.  In this section it is simply connected and of
finite type, as in the standing hypotheses for $\Hnil$.
Write $\m=M^+$. The coefficients vary over ordinary commutative\index{coefficient ring@coefficient ring!ordinary}
$\Q$-algebras $S$, placed in degree zero with zero differential.  Set
\[
 M_S=M\otimes_{\Q}S,
 \qquad \m_S=\m\otimes_{\Q}S.
\]
A ring map $S\to S'$ acts by extension of coefficients.\index{base change@base change}
Equivalently, this is pullback along
$\operatorname{Spec}S'\to\operatorname{Spec}S$.

\begin{definition}[The affine coefficient site]\label{sheaf:def:affine-site}\index{affine scheme@affine scheme!coefficient site}
\index{fpqc topology}
The coefficient site is the category of affine $\Q$-schemes with
the topology generated by the standard fpqc covers
\[
 \{\operatorname{Spec}S_i\longrightarrow\operatorname{Spec}R\}_{i=1}^m,
 \qquad R\longrightarrow\prod_{i=1}^mS_i
             \text{ faithfully flat}.
\]
Thus every covering in this basis is a finite family of affine flat
maps that is jointly surjective. We use the topology generated by
these families on affines. In the usual description using flat covers,
the quasi-compactness requirement over the affine target provides a
quasi-compact open part of the disjoint union mapping onto that target.
A finite affine open cover of this part gives exactly such a refinement.
\end{definition}

In particular, a faithfully flat ring map\index{faithfully flat descent} $R\to S$ gives a
one-member covering. The two
maps $S\rightrightarrows S\otimes_R S$ express the two
pullbacks to the overlap.  A section over $S$ descends
only if its two pullbacks agree, or are equipped with\index{descent datum}
the specified comparison satisfying its cocycle.

\begin{definition}[Marked quotient]\label{sheaf:def:marked-quotient}\index{marked quotient}
The adjective \emph{marked} means that a quotient is
kept under its specified source.\index{source marking}  Instead of retaining
only the isomorphism class of $B$, we retain the map
$q:M_S\twoheadrightarrow B$, or equivalently its
embedded kernel in $M_S$.  This makes compatibility on
overlaps a precise equality of submodules in one fixed
ambient algebra.
\end{definition}

A change of ordinary coefficient rings varies the scalars of
a fixed algebra. Polynomial simplex parameters in $\Omega_p$
also carry a differential and encode homotopies. The sheaf theorem
below concerns ordinary coefficient rings.

\subsection{Descent of one embedded ideal}

\begin{proposition}[Faithfully flat descent of a marked ideal]
\label{sheaf:flat}\index{acyclic ideal@acyclic ideal!faithfully flat descent}
Let $R\to S$ be faithfully flat, let $A$ be an augmented
cdga over $R$, and let $T\subseteq A^+$ be a differential
ideal.  Suppose that a differential ideal
$J_S\subseteq(A\otimes_R S)^+$ satisfies the following
conditions: it is acyclic; it contains $T\otimes_R S$;
and its two pullbacks agree as submodules of
$A\otimes_R S\otimes_R S$.

There is a unique differential ideal $J\subseteq A^+$
whose extension of coefficients is $J_S$. This ideal is acyclic
and contains $T$.
The assertion holds even when $(A\otimes_R S)/J_S$ fails to be flat.
\end{proposition}

\begin{proof}
We first descend the underlying graded submodule.\index{embedded ideal@embedded ideal!descent}  In
each degree, the ambient module $A^k\otimes_R S$ has
its canonical descent datum.  The assumed equality of
the two pullbacks of $J_S^k$ is exactly the condition
that this datum restricts to that submodule.  On a triple
overlap its cocycle is the restriction of the ambient
cocycle. Here is a direct construction. Put
\[
 J^k=\ker\bigl(A^k\longrightarrow (A^k\otimes_R S)/J_S^k\bigr).
\]
After flat base change to a new copy $S_0$ of $S$, this kernel consists
of $x\in A^k\otimes_R S_0$ whose image in
$A^k\otimes_R S_0\otimes_R S$ belongs to the extension of $J_S^k$
from the last factor. By the overlap equality we can instead test
membership in the extension from $S_0$. This is precisely membership
in $J_{S_0}^k$, since multiplication $S_0\otimes_R S\to S_0$
retracts that extension. Thus $J^k\otimes_R S=J_S^k$. Any other
candidate lies in this kernel and its quotient there vanishes by
faithful flatness. This proves uniqueness as an embedded submodule.

The composite $J^k\xrightarrow{d}A^{k+1}\to
A^{k+1}/J^{k+1}$ becomes zero after tensoring with $S$.
Faithful flatness detects zero maps, so it was already
zero.  The same argument for the multiplication maps
\[
 A^i\otimes_R J^j\longrightarrow A^{i+j}/J^{i+j}
\]
shows that $J$ is an ideal.  The augmentation vanishes
on it because its restriction vanishes after base
change.  Thus the descended graded submodule is an
augmented differential ideal.

Since $S$ is flat, $-\otimes_R S$ commutes with kernels and images
in a complex, and hence with cohomology. For every $k$,
\[
 H^k(J)\otimes_R S
 \cong H^k(J\otimes_R S)=H^k(J_S)=0.
\]
Faithfulness gives $H^k(J)=0$.  Finally the map
$T\to A/J$ becomes zero over $S$, so it too is zero
over $R$.  This proves $T\subseteq J$.  Every step
concerns the unique descended inclusion; it also proves
uniqueness of the resulting differential ideal.
\end{proof}

Taking $T$ to be a prescribed power of an augmentation
ideal shows that the exponent descends unchanged. Effective
descent uses the ideal over $S$ and equality of its two pullbacks
as input. Constructing such an ideal is a separate problem.

\section{The sheaf of bounded marked witnesses}
\label{sheaf:bounded-profile}

Flat base changes already preserve acyclicity without
a projectivity hypothesis.  To obtain a functor on
\emph{all} ordinary coefficient rings, including nonflat
changes, we impose a bounded finite projective profile\index{finite projective module}
on the quotient.

\begin{definition}[A bounded marked witness]\label{sheaf:def:bounded-witness}
Fix a differential ideal $T\subseteq\m$ and a sequence
of nonnegative integers $\mathbf r=(r_k)_{k\ge0}$ of finite
support, with $r_0=1$.  Let $\mathcal W_{T,\mathbf r}(S)$ be
the set of differential ideals $J\subseteq\m_S$ for
which
\begin{equation}\label{sheaf:witnesses}
 \begin{gathered}
 T\otimes_{\Q}S\subseteq J,\qquad
 q:M_S\twoheadrightarrow B=M_S/J
       \text{ is a quasi\hyp{}isomorphism},\\
 B^k\text{ is finite projective over }S
       \text{ of constant rank }r_k.
 \end{gathered}
\end{equation}
The finite-support condition makes $B$ bounded\index{rank profile@rank profile!finite support} as a
cochain complex. The ranks in the profile are those of the terms $B^k$ before passing to cohomology.
\end{definition}

\begin{lemma}\label{sheaf:contractible-cone}\index{contractible complex@contractible complex!bounded projective}
A bounded acyclic complex of projective modules is
contractible.  Consequently a quasi\hyp{}isomorphism between
bounded complexes of projective modules is a chain
homotopy equivalence.
\end{lemma}

\begin{proof}
Let $P$ be a bounded acyclic cochain complex, and let
$r$ be its largest possibly nonzero degree.  Acyclicity
makes $d:P^{r-1}\to P^r$ surjective.  Since $P^r$
is projective, choose a section.  It splits off the
two-term complex consisting of this section's image
and $P^r$, on which the differential is an isomorphism.
The remaining kernel in degree $r-1$ is projective,
being a direct summand of $P^{r-1}$.  Repeating in
successively lower degrees splits $P$ into finitely
many contractible two-term complexes.  Their contractions
give a contraction of $P$.

The cone of a quasi\hyp{}isomorphism between bounded\index{mapping cone@mapping cone!contractibility}
projective complexes is again bounded, projective, and
acyclic.  Its contraction says that the original map
is invertible up to chain homotopy: projecting the
contraction to its two summands gives an inverse and
the two required chain homotopies.
\end{proof}

\begin{theorem}[The sheaf of marked witnesses]
\label{sheaf:witness-sheaf}\index{witness sheaf}
Base change defines $\mathcal W_{T,\mathbf r}$ on all ordinary
commutative $\Q$-algebras. Viewed contravariantly on the affine
coefficient site of Definition~\ref{sheaf:def:affine-site}, it is a
sheaf of sets. Every quotient in
\eqref{sheaf:witnesses} remains a surjective
quasi\hyp{}isomorphism after an arbitrary coefficient
change $S\to S'$.
\end{theorem}

\begin{proof}
We first establish stability under a possibly nonflat
base change.\index{base change@base change!nonflat}  Over the field $\Q$, choose representatives
for the cohomology of $M$ and complements to its cycles
and boundaries.  As a complex, this gives
\[
 M\cong H(M)\oplus D,
\]
where the first summand has zero differential and the
second is contractible.  There are maps $i:H(M)\to M$
and $p:M\to H(M)$ with $pi=\id$, together with a
chain homotopy between $ip$ and $\id_M$.  We use this splitting in the category of complexes.

Assume $S\ne0$ and that $q:M_S\twoheadrightarrow B$
is a witness.  Its cohomology is
$H(M)\otimes_{\Q}S\cong H(B)$.  Since $B$ is
bounded and $S$ is a nonzero $\Q$-vector space,
$H(M)$ must be bounded.  Finite type makes this a
finite-dimensional graded vector space.  The composite
\[
 u:H(M)\otimes_{\Q}S
       \xrightarrow{i\otimes1}M_S\xrightarrow{q}B
\]
is a quasi\hyp{}isomorphism between bounded complexes of
projective $S$-modules.  By
Lemma~\ref{sheaf:contractible-cone}, it is a chain
homotopy equivalence.  The map $q$ is chain homotopic
to $u(p\otimes1)$, because $ip$ is chain homotopic
to the identity.  Since $p\otimes1$ is also a chain
homotopy equivalence, so is $q$.  Tensoring its inverse
and its homotopies\index{chain homotopy equivalence@chain homotopy equivalence!base change} with any $S'$ preserves these
identities.  In particular $q\otimes_S S'$ is a
quasi\hyp{}isomorphism, without a flatness assumption.

For each degree $k$, projectivity of $B^k$ splits the
short exact sequence with kernel $J^k$.  Tensoring
these split sequences with $S'$ gives
\[
 \begin{split}
 0\longrightarrow J\otimes_S S'
   \longrightarrow M\otimes_{\Q}S'
   \longrightarrow B\otimes_S S'
   \longrightarrow0
 \end{split}
\]
degree by degree.  Thus $J\otimes_S S'$ is
the new embedded kernel, and it is acyclic by the
quasi\hyp{}isomorphism just established.  The ideal
condition, augmentation, containment of $T$, and
prescribed finite projective ranks are preserved by
base change.  This defines the functor on arbitrary
ring maps and proves its compatibility with their
composition. The unique complex over the zero ring is the zero complex, which also fits this description.

The functor also respects finite products of coefficient rings:
\[
 \mathcal W_{T,\mathbf r}(S_1\times S_2)
       =\mathcal W_{T,\mathbf r}(S_1)\times\mathcal W_{T,\mathbf r}(S_2).
\]
The two orthogonal idempotents split $M_{S_1\times S_2}$,
its embedded ideals, and their quotients componentwise. Acyclicity,
finite projectivity, and the prescribed rank are then componentwise
conditions. The value on the zero ring is a singleton.

Now let $R\to S$ be faithfully flat and suppose a
witness over $S$ has equal pullbacks over
$S\otimes_R S$.  Apply Proposition~\ref{sheaf:flat}
to $A=M_R$ and the fixed ideal $T\otimes_{\Q}R$.
It produces a unique acyclic differential ideal
$J\subseteq\m_R$ with the prescribed containment.
Its quotient $B=M_R/J$ extends to the given quotient
over $S$. For each $B^k$, collect the finitely many coefficients in
$B^k$ of any finite generating set after extension. These already
generate because the cokernel vanishes after faithfully flat extension.
Apply the same argument to the kernel of a finite free presentation map,
which becomes a summand of a finite free module over $S$. Thus $B^k$
is finitely presented. For the resulting surjection $F\to B^k$ consider
\[
 \Hom_R(B^k,F)\longrightarrow\Hom_R(B^k,B^k).
\]
These Hom modules commute with flat extension, as is seen by taking
kernels in the finite presentation. The class of the identity in the
cokernel dies over $S$, hence vanishes already over $R$. The resulting
splitting proves finite projectivity.
The rank is $r_k$ at every prime of $R$: choose a
prime of $S$ above it and compare the dimensions of
the corresponding fibers after the residue-field
extension.  Surjectivity of
$\operatorname{Spec}S\to\operatorname{Spec}R$
ensures this checks every prime.  Degrees with
$r_k=0$ descend to zero as well.  Hence $B$ has the
required bounded profile.

For a standard affine cover, combine its finite family of ring maps
into $R\to\prod_i S_i$. The product identity and the equalizer just
proved give the sheaf equalizer for that family. The same argument
applies after every affine base change. A presheaf satisfying the
sheaf axiom for this covering basis is a sheaf for the topology it
generates: glue on a basis refinement and use uniqueness on its
pullbacks to recover the original compatible family. This proves
the assertion on the site defined above.
\end{proof}

\subsection{What the marking and the profile retain}

The marking makes this a sheaf of sets.  An
automorphism $\phi$ of a quotient under $M_S$\index{automorphism@automorphism!of a marked quotient} satisfies
$\phi q=q$.  Surjectivity of $q$ implies $\phi=\id$.
As a groupoid this sheaf is discrete. Forgetting the source
marking changes the moduli problem\index{moduli problem@moduli problem!effect of marking},
as does introducing differential simplex parameters. The theorem
concerns marked kernels over ordinary coefficient rings.

The finite-support profile has a specific purpose.
It makes the cone argument bounded and projective,
so arbitrary coefficient changes preserve the
quasi\hyp{}isomorphism.  A witness over a nonzero ring
with such a profile can exist only if $H^*(M)$ is
finite-dimensional.  The faithfully flat descent of Proposition~\ref{sheaf:flat} applies even to unbounded quotients.

Now let $M=M_X$ for a simply connected finite-type space $X$\index{rational point@rational point!of the witness sheaf}, and
suppose $H^*(X;\Q)$ is finite-dimensional. Then
\begin{equation}\label{sheaf:hnil-rational-points}
 \Hnil(X)\le n\quad\Longleftrightarrow\quad
 \mathcal W_{\m^{n+1},\mathbf r}(\Q)\ne\varnothing
 \text{ for some finite-support }\mathbf r.
\end{equation}
The reverse implication is the definition of $\Hnil$. For the
forward implication choose a strict $n$-short quotient $M_X\to A$.
Apply the strict-quotient truncation in the proof of
Proposition~\ref{q:prop:finite-witness}.\index{primitive faithfulness@primitive faithfulness!marked quotient} It quotients $A$ by
$E^b\oplus A^{>b}$, where $H^{>b}(A)=0$ and
$A^b=Z^b(A)\oplus E^b$, without increasing its nilpotency.
The resulting finite-dimensional quotient has the profile $\mathbf r$
required here. That explicit construction preserves the given source $M_X$.

For a faithfully flat extension $\Q\to S$, the
sheaf theorem says that rational witnesses are the
equalizer
\[
 \mathcal W_{T,\mathbf r}(\Q)=\operatorname{Eq}\Bigl(
 \mathcal W_{T,\mathbf r}(S)\rightrightarrows
 \mathcal W_{T,\mathbf r}(S\otimes_{\Q}S)\Bigr).
\]
\label{edit:N77}Only a witness over $S$ whose two pullbacks agree gives
a rational witness by descent. The existence of such a compatible
witness is a separate question. Given a witness over $S$, one must still verify compatibility.

\section{Retaining only a derived factorization}
\label{sheaf:derived}

\label{edit:N78}We first forget part of the marking and compute what
the resulting triangle detects. Section~\ref{sheaf:normal-coherence}
then studies the linear problem of gluing corrections to a given ideal.
Section~\ref{sheaf:polynomial-coherences} constructs families of strict
quotients whose faces and degeneracies agree in every dimension.

Let $N\ge1$ and set\index{word-length quotient}
\[
 P_N=M/\m^N,
 \qquad \rho_N:M\longrightarrow P_N.
\]
A strict quotient witness whose kernel contains\index{strict quotient@strict quotient!derived relaxation}
$\m^N$ is a surjective quasi\hyp{}isomorphism
$q:M\twoheadrightarrow B$ factoring strictly
through $\rho_N$.  There is a precise calculation
of what remains if one keeps only the corresponding
factorization after quasi\hyp{}isomorphisms have been
inverted.

\begin{definition}[Derived factorization space]
\label{sheaf:def:derived-factorization}\index{derived factorization}
Let $\mathcal C$ be the $\infty$-category obtained from augmented
nonnegatively graded rational cdgas by inverting quasi\hyp{}isomorphisms. Its
mapping spaces are derived mapping spaces. Define
\[
 \mathcal F_{\rho_N}
  =\Map_{\mathcal C_{M/}}\bigl((P_N,\rho_N),(M,\id_M)\bigr).
\]
Thus a point is a map $s:P_N\to M$ together with a specified
homotopy $s\rho_N\simeq\id_M$, with all higher comparisons
included. Here $M=M_X$ and $\mathcal C_{M/}$ is the category of
objects under the fixed source $M$.
\end{definition}

There is also a precise version with variable target. Let
$\mathcal E_M$ be the maximal $\infty$-groupoid in $\mathcal C_{M/}$
whose objects are equivalences $q:M\simeq A$. Define its total
factorization space by
\begin{equation}\label{sheaf:variable-factorization}
 \mathcal D_{\rho_N}=
 \operatorname*{hocolim}_{q\in\mathcal E_M}
 \Map_{\mathcal C_{M/}}\bigl((P_N,\rho_N),(A,q)\bigr).
\end{equation}
The homotopy colimit includes the comparison equivalences between
targets and all their higher coherences. The proposition will identify
this space with the fixed-target definition.

\begin{proposition}[The derived relaxation]
\label{sheaf:relaxation}\index{homotopy fiber@homotopy fiber!space of retractions}
The variable-target and fixed-target spaces are naturally equivalent:
$\mathcal D_{\rho_N}\simeq\mathcal F_{\rho_N}$. Moreover,
\begin{equation}\label{sheaf:retraction-space}
 \begin{split}
 \mathcal F_{\rho_N}\simeq
 \operatorname{hofib}_{\id_M}\bigl(
 &\Map_{\mathcal C}(P_N,M)\\[-2pt]
 &\xrightarrow{\rho_N^*}\Map_{\mathcal C}(M,M)
 \bigr).
 \end{split}
\end{equation}
Consequently, $\mathcal F_{\rho_N}\ne\varnothing$ if and only if
\mbox{$\catz(X)\le N-1$}.
\end{proposition}

\begin{proof}
We compute the undercategory mapping space explicitly. Factor
$\rho_N$ in augmented cdgas as
\[
 M\xrightarrow{i}Q_N\xrightarrow{\sim}P_N,
\]
where $i$ is a cofibration and the second map is a trivial
fibration. Since $M$ is cofibrant, so is $Q_N$. The first map is
a cofibrant replacement of $(P_N,\rho_N)$ in the model category
under $M$; its target $(M,\id_M)$ is fibrant.

For the target use the augmented polynomial frame
\[
 M^{\Delta^q}_*=(M\otimes\Omega_q)\times_{\Omega_q}\Q
              =\Q\oplus(M^+\otimes\Omega_q).
\]
The last equality describes its underlying graded vector space.
Fixing its scalar part makes all simplicial operators augmented.
The constant inclusion $M\to M^{\Delta^q}_*$ makes this also a
frame under $M$; the augmented construction is described in
\cite[\S5.8 and Proposition~5.9, p.~29]{BousfieldGugenheim1976}.
For a cofibrant augmented cdga $A$, write
$\Map_*(A,M)_q=\Hom_{\mathrm{cdga}/\Q}(A,M^{\Delta^q}_*)$
for the augmented polynomial mapping space. The cofibration $i$
and the boundary lifting property of this frame make
\[
 \Map_*(Q_N,M)\xrightarrow{i^*}\Map_*(M,M)
\]
a Kan fibration. Its strict fiber over the constant identity consists
in simplicial degree $q$ of the maps $Q_N\to M^{\Delta^q}_*$ whose
restriction along $i$ is the constant inclusion of $M$.
It is therefore the mapping space under $M$. As the map is a
fibration, this strict fiber is its homotopy fiber. Replacing $Q_N$
by $P_N$ in derived mapping spaces proves
\eqref{sheaf:retraction-space}. This is the undercategory
mapping-space formula of
\cite[Lemma~5.5.5.12, pp.~489--490 in the electronic version]{Lurie2009}.

Finally, $\mathcal E_M$ is contractible: $(M,\id_M)$ is initial
in the undercategory, and every object of $\mathcal E_M$ is
equivalent to it there. All the transition maps in
\eqref{sheaf:variable-factorization} are equivalences of mapping
spaces. A diagram of spaces over a contractible groupoid, with
equivalences as transition maps, has homotopy colimit equivalent to
any one fiber. The fiber at $\id_M$ is $\mathcal F_{\rho_N}$.
This proves the variable-target interpretation as well.

Nonemptiness therefore means that $\rho_N$
has a left homotopy inverse.\index{homotopy retraction}  The Sullivan criterion for rational category\index{rational category@rational category!derived factorization} identifies
that condition with $\catz(X)\le N-1$
\cite[Theorem~4.7(iv), p.~16]{FH1982} and \cite[Theorem~2.15]{Hess2007}.
\end{proof}

This computation concerns the specified relaxation.
The marked witness sheaf records a surjection under $M$.
The \emph{derived triangle} consists of $\rho_N$, a map
$s:P_N\to M$, and a chosen homotopy $s\rho_N\simeq\id_M$;
it records a homotopy retraction of the word-length quotient.
Thus the triangle detects a category bound. Recovering a bound
for $\nilh$ or $\Hnil$ from that calculation would require a further
argument, possibly using richer markings.

\section{Gluing normal solutions}
\label{sheaf:normal-coherence}

Descent can also organize the equations needed to
alter a specified ideal.  The following linear
problem isolates the obstruction before any nonlinear deformation is attempted.
Let $\mathcal B$ be a sheaf of cdgas on
$Y$, let $\mathcal J$ be a differential ideal,
and let $\mathcal T\subseteq\mathcal J$ be a
differential subideal.  Put
$\mathcal Q=\mathcal B/\mathcal J$ and define
the strict normal complex\index{normal complex@normal complex!strict}
\begin{equation}\label{sheaf:normal-complex}
 \begin{aligned}
 \mathcal N_{\mathcal T}
   &={\underline{\operatorname{Hom}}}_{\mathcal Q}
       \bigl(\mathcal J/(\mathcal J^2+\mathcal T),
                   \mathcal Q\bigr),\\
 \delta \eta&=d_{\mathcal Q}\eta-(-1)^{|\eta|}\eta\,d.
 \end{aligned}
\end{equation}
The Hom consists of graded\index{conormal module} $\mathcal Q$-linear maps.
The action of $\mathcal Q$ on the source is well
defined because multiplication by $\mathcal J$
vanishes modulo $\mathcal J^2$.  Quotienting also
by $\mathcal T$ requires every correction to
vanish on the fixed subideal $\mathcal T$.\index{tail@tail!normal correction}

\label{rev:T27}Here the coefficient system $\mathcal B$ is a sheaf by
hypothesis. Proposition~\ref{sheaf:nonseparated} shows why this
matters. On the interval a Whitney form in the raw spatial presheaf
$\mathscr A_Y$ vanishes on both members of a cover yet reads $dt_1$
on the identity edge. Thus even uniqueness of gluing fails there.
In \eqref{sheaf:normal-complex} we take quotients and internal Hom
in sheaves. Write
$Z^k\mathcal N_{\mathcal T}$ for the sheaf
of degree-$k$ cycles in this complex.

\begin{proposition}[The obstruction to a global normal solution]
\label{sheaf:primitive-torsor}\index{obstruction@obstruction!first sheaf cohomology}
Let $v\in\Gamma(Y,Z^0\mathcal N_{\mathcal T})$.
Suppose that an open cover $(U_i)$ admits
$\eta_i\in\mathcal N_{\mathcal T}^{-1}(U_i)$
with $\delta \eta_i=v|_{U_i}$.  The sheaf of
solutions is a torsor under\index{torsor@torsor!of normal solutions}
$Z^{-1}\mathcal N_{\mathcal T}$.  Its class
\[
 [\eta_j-\eta_i]\in H^1(Y,Z^{-1}\mathcal N_{\mathcal T})
\]
vanishes if and only if $v$ has a global normal solution.
\end{proposition}

\begin{proof}
On an open set $U$, let $\mathcal P(U)$ be
the solutions of $\delta \eta=v|_U$ in degree
$-1$.  These sets form a sheaf, since the
equation is an equality of sections of a
sheaf complex.  The difference of two
solutions is a cycle, and adding any cycle
to a solution gives another solution.
Thus $Z^{-1}\mathcal N_{\mathcal T}$ acts
freely and transitively wherever a solution
exists.  Local existence on the given
cover says exactly that $\mathcal P$ is
a torsor under this abelian sheaf.

On $U_i\cap U_j$, put $c_{ij}=\eta_j-\eta_i$.
Then $\delta c_{ij}=0$, and on a triple
intersection
$c_{ij}+c_{jk}=c_{ik}$.  These differences
represent the class of the torsor\index{Cech cocycle@\v{C}ech cocycle} in
$H^1(Y,Z^{-1}\mathcal N_{\mathcal T})$.
A global solution $\eta$ makes
$c_{ij}=(\eta_j-\eta)-(\eta_i-\eta)$, a coboundary.
Conversely, a trivial torsor has a global
section; equivalently, local cycle
corrections make the $\eta_i$ agree, and
the sheaf axiom glues them.  Membership
in $\mathcal N_{\mathcal T}$ already
imposes vanishing on $\mathcal T$.
\end{proof}

One may instead choose elements $k_{ij}$ of degree $-2$ with $\delta k_{ij}=\eta_j-\eta_i$,
then higher elements correcting their
failure to agree on triple intersections,
and continue.  Such data belong to a
total \v{C}ech complex.\index{Cech total complex@\v{C}ech total complex}  A total solution
can have positive \v{C}ech-degree terms. An ordinary global
section of degree $-1$ is a stronger requirement.\index{cobounding element@cobounding element!ordinary versus derived}

The proposition solves a linear gluing problem around a fixed
ideal. Two questions require further work. Does the altered
submodule remain a differential ideal? Can a normal map on
$\mathcal J/(\mathcal J^2+\mathcal T)$ be lifted to a derivation
of the ambient algebra? The next construction starts with the
derivations themselves.

\section{Chosen polynomial coherences of strict quotients}
\label{sheaf:polynomial-coherences}

We finish the constructive part of
the appendix with an explicit family
that retains a strict ideal and its
tail in every parameter dimension.
It uses derivations of degree $-1$\index{derivation@derivation!degree minus one} of the ambient minimal algebra.

\GPReserve*{10\baselineskip}
\begin{proposition}[Chosen coherent families of strict quotients]
\label{sheaf:chosen-coherences}\index{coherent family@coherent family!of strict quotients}
Let $N\ge1$, let $M=(\Lambda V,d)$ be a
simply connected minimal Sullivan algebra
of finite type, and let $J\subseteq\m$
be an acyclic differential ideal containing
$\m^N$. Choose derivations $h_0,\ldots,h_r$ of $M$
of degree $-1$.  On
$M\otimes\Omega_r$ put
\begin{equation}\label{sheaf:barycentric-transport}
 \begin{aligned}
 H_{\boldsymbol h}&=\sum_{i=0}^r t_i h_i,
       &D&=d_M+d_{\Omega},\\
 G_{\boldsymbol h}&=\exp([D,H_{\boldsymbol h}]).
 \end{aligned}
\end{equation}
All extensions use the Koszul signs\index{Koszul signs@Koszul signs!parameter differential},
and $H_{\boldsymbol h}$ annihilates
$\Omega_r$.  The exponential is locally
finite and is a differential graded
automorphism.  Its transported ideal
\[
 J_{\boldsymbol h}=
 G_{\boldsymbol h}(J\otimes\Omega_r)
       \subset M\otimes\Omega_r
\]
is acyclic and contains
$\m^N\otimes\Omega_r$.  At vertex $i$
it specializes to $\exp([d,h_i])J$.
The families commute with every face
and degeneracy map.
\end{proposition}

\begin{proof}
Every generator of $M$ has degree at
least two.  A derivation $h_i$ of degree
$-1$ therefore sends generators into
$\m$, and consequently preserves every
power of $\m$.  Minimality says that
$d$ sends each generator to decomposable
elements.  Applying $d$ after $h_i$, or
$h_i$ after $d$, shows that $[d,h_i]$
sends each generator to a decomposable
element.  By the derivation rule it
raises word length on every nonzero
monomial term to which it is applied.

To prove local nilpotence, give a monomial
in $M$ the auxiliary nonnegative weight
\[
 w=\text{its cohomological degree}
           -\text{its word length}.
\]
Use only the $M$-factor in this weight;
polynomial parameters contribute zero.
The commutator $[d,h_i]$ preserves
$M$-degree and strictly raises word
length, so each of its terms strictly
lowers $w$.  The remaining terms of
$[D,H_{\boldsymbol h}]$ involve
$dt_i h_i$.  They lower $M$-degree by
one and preserve or increase its word length,
so they also strictly lower $w$.
Every element is a finite sum of monomials with nonnegative weights.  Thus the degree-zero
derivation $L=[D,H_{\boldsymbol h}]$
is locally nilpotent.
\index{local nilpotence@local nilpotence!degree minus word length}

The series $\exp(L)$\index{exponential@exponential!of a locally nilpotent derivation} is consequently
finite on each input.  The iterated
Leibniz formula for a degree-zero
derivation proves its multiplicativity;
$\exp(-L)$ is its inverse.  Also
$[D,L]=[D,[D,H_{\boldsymbol h}]]=0$,
as follows directly from $D^2=0$.
Hence $G_{\boldsymbol h}$ commutes
with $D$ and is a cdga automorphism.
It fixes the parameter algebra.

Both $L$ and $-L$ preserve
$\m^N\otimes\Omega_r$, so both
$G_{\boldsymbol h}$ and its inverse
preserve that ideal.  It follows that
the transported ideal contains the
same power $\m^N\otimes\Omega_r$.  Tensoring an acyclic
complex over $\Q$ with $\Omega_r$
preserves acyclicity.  Transport by a
cdga automorphism therefore makes
$J_{\boldsymbol h}$ an acyclic
differential ideal, and the associated
quotient is still a surjective
quasi\hyp{}isomorphism.

At vertex $i$ all differential
parameters vanish, $t_i=1$, and the
other barycentric coordinates are
zero.  The formula specializes to
$\exp([d,h_i])$.  More generally,
if $\theta:[s]\to[r]$, the
barycentric operator formula\index{barycentric transport}
\eqref{apl:operators} gives
\[
 (\id\otimes\theta^*)
 H_{h_0,\ldots,h_r}
   =H_{h_{\theta(0)},\ldots,h_{\theta(s)}}.
\]
The total differentials commute with
pullback.  Hence so do their
commutators and the locally finite
exponentials.  Since the automorphisms
fix the parameter algebra, base change
of their transported ideals is the
transported ideal for the pulled-back
tuple.  This proves all face and
degeneracy identities simultaneously.
\end{proof}

\GPReserve{19\baselineskip}
The differential parameter term is
essential.  With the graded operator
conventions, one has
\[
 [D,t h]=t[d,h]+dt\,h.
\]
Omitting $dt\,h$ from the exponent leaves the commutator
\begin{equation}\label{sheaf:parameter-commutator}
 \begin{aligned}
 [D,t[d,h]]&=dt\,[d,h],\\
 [D,\exp(t[d,h])]&=dt\,[d,h]\exp(t[d,h]).
 \end{aligned}
\end{equation}
The term $dt\,h$ supplies the missing compatibility. The power
$\m^N$ counts word length\index{word length@word length!source versus parameters}
in $M$, assigning weight zero to the parameters $t_i$.

Prescribed boundary homotopies require a separate relative filling
argument\index{relative filling@relative filling!prescribed boundary}.
\label{rev:T28}The bound on the coefficient degree of the collar
(Definition~\ref{geo:collar-definition}) is established in the
cellular source before evaluation. For the relative body of
Theorem~\ref{geo:collar} the Lie coefficients on the
entire collar have degree at most $D-1$, independently of the calculation with
powers $\m^N$ of the augmentation ideal.
\chapterfinish
\chapter[Polynomial Comparison of Marked Presentations]{Polynomial Comparison of Marked Presentations}
\label{app:parameters}
\label{edit:N79}The parameter clause in Theorem~\ref{geo:three-visions}, parts \textup{(iii)} and \textup{(iv)}, concerns coordinated
cofibrations and open covers at levels $n\geq 2$. For a given presentation we can
ask a more precise question. Which choices on the parameter faces can we retain
when we change the parameter language?
Chapters~\ref{ch:12} and~\ref{ch:13} give geometric recognition.
Our task here is to compare the two parameter languages.

\label{rev:T29goal}\chaptergoal{Compare the two parameter languages, retaining the prescribed faces whenever the initial lifts are compatible.}{Theorem~\ref{apl:fixed-cover} transfers coordinated data on the same marked cover at the same level $n\geq2$. Corollary~\ref{apl:equivalence} lets us choose the initial faces in the existence problem.}
\section{Independent polynomial coordination data}
\label{apl:section}\index{coordination@coordination!parameter language}

We now define a coordinated cofibration presentation with
$\APL$ parameters without assuming a geometric presentation. Its input consists of named
algebraic cells, their actual polynomial families, and an algebraic
model identification. The realization theorem then produces the
geometric presentation. This distinction gives mathematical content
to the change of parameter language.

\subsection{Closed families and their cellular source}

Let $L$ be a positive free differential graded Lie algebra with the triangular named
presentation, parameter dimensions, and positive sphere indices of
Section~\ref{geo:normalization-section}. Write
$\mathcal R_N(L)$ for its coefficient complex and
$\mathcal Z(L)_N$ for the simplicial vector space of closed families there.
A named simplex $\sigma$ of dimension $q$ is assigned a family
\begin{equation}\label{apl:closed-family}
 \alpha_\sigma=\sum_{j=0}^{q}\alpha_{\sigma,j},\qquad
 \alpha_{\sigma,j}\in\mathcal R_N(L)_j\otimes\Omega_q^j,
       \qquad d_{\mathrm{tot}}\alpha_\sigma=0,
       \quad\Omega_q=\APL(\Delta^q).
\end{equation}
The complex $\mathcal R_N(L)$ imposes the parameter dimension restrictions before integration. Compatibility means
\begin{equation}\label{apl:family-faces}
 \alpha_{\theta^*\sigma}=(\id\otimes\theta^*)\alpha_\sigma
             \quad\text{for every simplicial operator }\theta.
\end{equation}
The bound $b\le R$ limits the Lie degrees of the coefficients. A second filtration limits their layer weights. Pullback of parameter
forms preserves these filtered pieces. The variables $t_i,dt_i$ carry
parameter degree, independently of cellular weight.

The source is a cellular $\mathscr E$-algebra: the named
parameter disks are attached along specified simplicial boundary
maps, with every face and degeneracy. A morphism
$\psi:\mathcal A\to\mathcal Z(L)$ assigns the families above.
Its signed integral is denoted $\mu$. The normalization theorem
of Proposition~\ref{geo:cellular-normalization} supplies such
sources whose $\mu$ is a surjective quasi\hyp{}isomorphism under any fixed pair of
degree and weight bounds. The construction of these sources is entirely algebraic.

\begin{definition}[Polynomial coordination data]\label{apl:definition}

Fix $n\ge2$ and a minimal Sullivan model $M_X$. A
\emph{coordinated cofibration presentation of level $n$ with
$\APL$ parameters}\index{coordination@coordination!polynomial definition} consists of the following algebraic data.
\begin{enumerate}[label=\textup{(P\arabic*)},widest=P5]
\item Positive graded vector spaces $P,E_2,\ldots,E_n$ of finite type have
homogeneous bases, layer weights, parameter dimensions, and positive sphere indices.
The prefix
\[
 L_{<n}=\bigl(\LL(P\oplus E_2\oplus\cdots\oplus E_{n-1}),
                     \partial=\plin+\pquad\bigr)
\]
satisfies $\partial^2=0$, the triangular weight rules of
Definition~\ref{geo:prefix-definition}, $\partial P=0$, and
$\ker(\pquad|_{P\oplus E_2\oplus\cdots\oplus E_{n-1}})=P$.
Put $L_P=\LL(P)$.
\item A cellular $\mathscr E$-source $\mathcal A$ has precisely
one cell for each named prefix generator $e$, in sphere index
$N_e=|e|-\delta(e)$ and parameter dimension $\delta(e)$.
Its complete attaching simplices and a morphism
$\psi:\mathcal A\to\mathcal Z(L_{<n})$ are specified.
For the top characteristic $v_e$ and its boundary $z_e=dv_e$,
the exact readings are $\mu(v_e)=e$ and $\mu(z_e)=\partial e$.
The source has the monomial degree and weight filtrations of
Definition~\ref{geo:prefix-definition}; its attaching faces have
coefficient degree at most $|e|-1$ and weight at most $w(e)$. The map $\mu$
is a surjective quasi\hyp{}isomorphism on each filtered piece,
including those cut out by both bounds. The source and calibration
restrict compatibly to every dependency-closed initial
subalgebra, and the same assertions hold on these restrictions
and their relative quotient complexes. Equations~\eqref{apl:closed-family}
and~\eqref{apl:family-faces} hold before integration.
\item Each terminal generator $t$ has a specified attaching cycle
$g_t\in Z_{|t|-1}(L_{<n})$. In the same source specify a calibrated
spherical polynomial operation expression for a closed short cycle
$a_t\in S_n\cap Z_{|t|-1}(L_{<n})$, together with chains satisfying
\begin{equation}\label{apl:terminal-equation}
 g_t-a_t=\partial h_t+\rho_t,
       \qquad h_t\in L_{<n},\quad\rho_t\in L_P.
\end{equation}
The source operation expression has coefficient degree at most $|t|-1$ and weight at most
$n$ and includes all its faces.
\item Form the algebraic terminal extension
$L_{\rm tot}=L_{<n}*\LL(E_n)$ with $\partial t=g_t$.
Give a zigzag of quasi\hyp{}isomorphisms of augmented cdgas
\[
                    \Cc^*(L_{\rm tot})\simeq M_X,
\]
where $\Cc^*(L)=(\Cc_*(L))^\#$ is the
Chevalley--Eilenberg cochain model. For a cochain algebra that fails to be cofibrant we may use a cofibrant replacement in this zigzag.
\item The linear map $P\to H(L_{\rm tot})$ is injective.
The specified model identification names the corresponding
primary classes in the rational homotopy of $X$.
\end{enumerate}
\end{definition}

\label{avis:P3}For $|t|=1$, positivity gives $g_t=a_t=\rho_t=0$.
Use the constant expression, with no parameter disk or collar
bound. For $|t|=2$, $a_t=0$ and $\rho_t\in P_1$ maps to zero in
$H(L_{\rm tot})$, so (P5) forces $\rho_t=0$.

For $|t|\ge2$ one may equivalently express (P3) using the relative
body and collar of Definition~\ref{geo:Cn-definition}. Their
coefficient degrees are at most $|t|-1$ and $|t|-2$, respectively.
Proposition~\ref{geo:terminal-closed} supplies the equivalent closed
short representative and the identity \eqref{apl:terminal-equation}.

In (P2) the source and calibration are part of the data. These retain the boundary values lost by passing to the integrated homology class.
The normalization theorem proves existence of the required source
for each triangular prefix. More precisely, once (P1), the terminal
cycles, and the equality \eqref{apl:terminal-equation} with a closed
short $a_t$ are given, (P2) is supplied by
Proposition~\ref{geo:cellular-normalization}. The chain-level argument
of Lemma~\ref{geo:closed-body}, before its geometric lifting step,
makes the polynomial operation expression in (P3) spherical with the stated
bounds. Thus the algebraic conditions together with (P4) and (P5)
suffice for existence. For comparison of a particular presentation or
cover we retain the actual families and faces. Condition (P4) compares
algebraic models directly, independently of any geometric presentation
or strict quotient of $M_X$.

\subsection{Polynomial comparisons for an open cover}

The underlying spatial diagram includes more than intersections
of principal members. It contains the partial unions $W_i$, the
overlaps $A_i$, the principal members $U_i$, the auxiliary members
$V_{ij}$, and their inclusions. Named sphere wedges and the
characteristic pairs are added when specifying comparisons.
The full \v{C}ech diagram supplies spatial descent by
Theorem~\ref{sheaf:descent}; these extra objects specify how the
coordination is read from that cover. The presheaf assigns forms
and restriction maps to this spatial diagram. Its enrichment by
the simplicial polynomial frames records homotopies and their
higher faces.

\paragraph{The Sullivan comparison range.}\label{apl:sullivan-range}\index{Sullivan comparison range}
We use this term for simply connected targets of finite rational
type, that is, with finite-dimensional rational cohomology in each
degree. In the comparison with Sullivan realization we take rational
fibrant models of these targets, rationalizing first if necessary.
The source of a mapping space may be any simplicial set.

All $W_i$ for $i\ge1$ and all $A_i$ for $i\ge2$ are simply
connected by the argument following \eqref{open:overlaps}.
Their finite rational type follows from the frame hypothesis
and the Mayer--Vietoris sequences of the successive two-open unions.
This verifies the target hypotheses used in (O2). Other
\v{C}ech intersections may have different connectivity.

Use the basepoints, connecting paths, and based representatives
fixed before Definition~\ref{open:def}. The polynomial maps of
the based models represent those chosen maps and paths. The
literal spatial inclusions are still modeled in the unaugmented
diagram; they are compared with the based representatives by
the retained homotopies.

For a based map from a space $S$ to a space $T$, use a cofibrant
Sullivan model $M$ of $T$ and an augmented model $B$ of $S$.
The pointed polynomial frame is
\begin{equation}\label{apl:pointed-frame}
 \Map_{\rm PL,*}(M,B)_q
   =\Hom_{\rm aug}\bigl(M,\Q\oplus(B^+\otimes\Omega_q)\bigr).
\end{equation}
The direct summand $\Q$ is the common augmentation; it imposes the
based condition at every parameter value. A vertex is a based
model map, an edge is a homotopy, and higher simplices prescribe
their relative compatibilities. The mapping-space comparison is
Bousfield--Gugenheim's simplicial frame construction
\cite[\S5.1, p.~24; Corollary~5.5, p.~28; and
\S5.8 and Proposition~5.9, p.~29]{BousfieldGugenheim1976}.
Its comparison with spaces also uses the pointed de~Rham
adjunction and its rational equivalence theorem
\cite[\S\S8.9--8.10, pp.~46--47, and
Theorem~9.4(iii)--(iv), p.~52]{BousfieldGugenheim1976}.

\begin{lemma}[Cochains of a free Lie attachment]
\label{apl:lie-pullback}
Let $L_{i-1}$ be a positive cofibrant differential graded Lie algebra of finite
type, let $E_i$ be a graded space of finite type, and put
$L_i=L_{i-1}*\LL(E_i)$ with $\partial e=\beta_e$ a prescribed cycle
in $L_{i-1}$ for each named homogeneous basis element $e$.
Suppose $E_i$ is concentrated in degrees at least two. Let
$\mathfrak s_i=\LL(s^{-1}E_i)$, write $u_e=s^{-1}e$, set
$\partial u_e=0$, and map $u_e$ to $\beta_e$. Then
\[
 \Cc^*(L_i)\simeq
 \Cc^*(L_{i-1})
       \mathop{\times}^{h}_{\Cc^*(\mathfrak s_i)}\Q
\]
as augmented cdgas.
\end{lemma}
\begin{proof}
Form the free contractible Lie algebra
$\mathfrak d_i=\LL(u_e,e:e\in E_i)$ with $\partial e=u_e$.
The span $L_{i-1}\leftarrow\mathfrak s_i\rightarrow\mathfrak d_i$ has pushout
$L_i$ and computes its Lie homotopy pushout, since the right map
is a free cofibration. The algebraic coalgebra--Lie equivalence
sends this to the corresponding derived colimit of
Chevalley--Eilenberg coalgebras
\cite[Part~II, Theorem~5.3 and Proposition~5.5, p.~256;
Appendix~B, Theorem~7.5, pp.~293--294]{Quillen1969}.
Graded duality reverses that colimit in the connected
finite-type range and gives the homotopy pullback of cochain
models. Finally $\mathfrak d_i$ is acyclic, so
$\Cc^*(\mathfrak d_i)\simeq\Q$. All generators of $\mathfrak s_i$ have positive
degree, so the argument stays within positive Lie algebras and is entirely algebraic.
\end{proof}

Recall the four tasks in Definition~\ref{open:def}. After fixing the
cover in (Q1), look for the \emph{prefix} of (O1) in (Q2) and the
\emph{comparisons} of (O2) in (Q3). The \emph{terminal attachment}
of (O3) and \emph{final independence} of (O4) both appear in (Q4).

\begin{definition}[Polynomial open-cover data]\label{apl:open-definition}\index{open cover@open cover!polynomial parameters}
A \emph{coordinated open cover of level $n\ge2$ with $\APL$
parameters} consists
of the following data, specified independently of a geometric
cofibration presentation.
\begin{enumerate}[label=\textup{(Q\arabic*)},widest=Q4]
\item An ordered cover $Y=U_0\cup\cdots\cup U_n$, an equivalence
$Y_{\Q}\simeq X$, and the auxiliary two-open diagrams satisfying
\eqref{open:overlaps}. Choose their spherical frames and bases,
and models for the specified spatial diagram.
\item Polynomial coordination data (P1)--(P5) for $M_X$, with
$P=s^{-1}\mathcal F(U_0,U_1)$ and
$E_i=\mathcal F(V_{i0},V_{i1})$ as in \eqref{open:symbols}.
Its primary classes are identified with the classes from
$\mathcal F(U_0,U_1)$.
\item For each $2\le i<n$, retain the tuple
\[
 (f_i^*,\sigma_i^*,\varepsilon_{i-1}^*,H_i^{\rm att},
 C_i^*,H_i,\zeta_i,\varepsilon_i^*,\Phi_i).
\]
Its objects and defining conditions are as follows. Choose cochain
models $B_{i-1},B_i,B_{T_i}$ for $\Cc^*(L_{i-1}),\Cc^*(L_i)$,
and $\Cc^*(\mathfrak s_i)$, respectively, with the notation of
Lemma~\ref{apl:lie-pullback}. The specified morphisms, using
cofibrant source models when necessary, are
\[
 \begin{aligned}
 f_i^*&:B_{i-1}\longrightarrow B_{T_i},\\
 \sigma_i^*&:M_{A_i}\longrightarrow B_{T_i},\\
 \varepsilon_{i-1}^*&:M_{W_{i-1}}\longrightarrow B_{i-1}.
 \end{aligned}
\]
The first represents the Lie attachment $u_e\mapsto\beta_e$;
the second represents the chosen frame. Start with the primary
frame map $\varepsilon_1^*$. The attaching homotopy is a 1-simplex
of the pointed frame \eqref{apl:pointed-frame} with
\[
 \begin{aligned}
 H_i^{\rm att}:&\ M_{W_{i-1}}\longrightarrow
       \Q\oplus(B_{T_i}^+\otimes\Omega_1),\\
 \operatorname{ev}_0 H_i^{\rm att}&=f_i^*\varepsilon_{i-1}^*,\\
 \operatorname{ev}_1 H_i^{\rm att}&=\sigma_i^*a_i^*.
 \end{aligned}
\]
Here $a_i^*$ models the overlap inclusion. If $b_i^*:M_{U_i}\to M_{A_i}$
models the other inclusion, the contraction $C_i^*$ is a 1-simplex
from $\sigma_i^*b_i^*$ to the augmentation followed by the unit, in
$\Map_{\rm PL,*}(M_{U_i},B_{T_i})$.

Take a derived pullback model
\[
 H_i=\operatorname{hpb}(B_{i-1}\longrightarrow B_{T_i}
                                  \longleftarrow\Q),
\]
and retain the zigzag $\zeta_i:H_i\simeq B_i$ of
Lemma~\ref{apl:lie-pullback}. The comparison of attaching spans
specified by the maps and homotopies above gives a morphism in the
derived category
\[
 M_{W_i}\longrightarrow
 \operatorname{hpb}(M_{W_{i-1}}\to M_{A_i}\leftarrow M_{U_i})
 \longrightarrow H_i\simeq B_i.
\]
The chosen representative of this composite is $\varepsilon_i^*$;
its restriction agrees with $\varepsilon_{i-1}^*$ through the
specified span comparison. The datum $\Phi_i$ is a natural
transformation from the cellular parameter diagram for this stage
(Definition~\ref{apl:def-param-diagram}) to the pointed and relative
polynomial mapping frames. Its named vertices are the three maps,
$\varepsilon_i^*$ and the retained span replacements; its named
edges include $H_i^{\rm att}$, $C_i^*$ and the characteristic-pair
comparisons. The face and restriction equations are the naturality
identities for $\Phi_i$; all prescribed faces must agree with those
of the preceding stage. Retain the cofibrant source models, the
fibrant span replacements and their comparison maps as part of
$\Phi_i$. Thus a specified model comparison is retained at every
stage, including the entire characteristic restriction.
\item At the terminal stage use the notation of (O3). For each
terminal sphere $S_t=S^{|t|}_{\Q}$, set $T=(W_{n-1})_{\Q}$
and $T_0=(W_1)_{\Q}$. Use strict models of the pair with inclusion
$\iota:T_0\to T$. Choose based cochain representatives for the
attachment, the short sphere of (P3) after comparison with $T$,
and the primary correction representing $\rho_t$. In this order
the three representatives are
\[
 g_t^*,s_t^*:M_T\longrightarrow B_{S_t},\qquad
 r_t^*:M_{T_0}\longrightarrow B_{S_t}.
\]
\label{avis:Q4}Keep the polynomial counterpart of $H_t^\xi$ in (O3), identifying
$s_t^*$ with the short sphere through the prefix model, together
with its prescribed restrictions.
Retain an edge of $\Map_{\rm PL,*}(M_T,B_{S_t})$ from $g_t^*$
to a chosen representative of the composite
\[
 M_T\xrightarrow{(s_t^*,\,r_t^*\iota^*)}
 B_{S_t}\times_{\Q}B_{S_t}\xrightarrow{p^*}B_{S_t}.
\]
The pullback along the augmentations models the wedge. The last
arrow models the pinch of (O3), using a cofibrant replacement
of the wedge model if needed. Retain also
the comparison of the two attaching spans and the induced map of
their derived pullbacks, with its characteristic restriction.

For each relative mapping problem\label{rev:T29} use the homotopy
pullback in the proof of Lemma~\ref{apl:natural-frames}. Fixing
the spatial boundary map means taking the fiber described there.
The maps, paths and higher faces, including those of (Q3), form
a natural transformation on a cellular parameter diagram $D$
relative to $D_0$ as in Definition~\ref{apl:def-param-diagram}.
Lemma~\ref{apl:relative-mapping} supplies the common resolution
for the two descriptions. When both are prescribed on $D_0$,
require a lift there projecting to both. Any coherent replacement
must preserve these parameter faces. The induced primary map into
final rational homotopy is injective as in (P5) and (O4).
\end{enumerate}
\end{definition}

We build the algebraic prefix in (Q3) directly from (P1)--(P2). Its attachment model
comes from the algebraic free Lie pushout in
Lemma~\ref{apl:lie-pullback}. The maps in (Q3), their homotopies, and their augmentations
are actual data in the chosen models. Thus the definition
specifies what must be lifted in the comparison theorem.
Ordinary spatial algebras $\APL(\Sing U)$ remain unaugmented
until a basepoint of $U$ has been specified.

\section{Changing the parameter language}

\label{edit:N80}Theorem~\ref{apl:fixed-cover} transfers data on a fixed
marked cover under the stated comparison hypotheses. For instance,
if the initial face of the edge $H_i^{\rm att}$ in (Q3) has already
been prescribed, the edge must start at $f_i^*\varepsilon_{i-1}^*$.
This face belongs to the subdiagram $D_0$. The transfer preserves
its prescribed compatible lift. Corollary~\ref{apl:equivalence} asks
only for existence, so we can choose the parameter cells as we go.

Two comparisons are needed. The operation theories preserve the
calibrated operation expressions and their filtered pieces. Rational mapping-space
comparison realizes their maps to a chosen space or open diagram.
Only the first comparison is responsible for the coefficient degree.
Characteristic disk boundaries may include $S^1_{\Q}$.
The Bousfield--Gugenheim adjunction applies to every simplicial
source. The target models remain in the stated simply connected range.

\begin{definition}[Cellular diagrams of parameters]\label{apl:def-param-diagram}
For the chosen strict models of a spatial comparison diagram, let
$\mathcal I$ be the category of mapping problems: its objects are
the ordered source--target pairs and relative pairs used by (O2)--(O3)
and (Q3)--(Q4), and its arrows are their actual restrictions and
pre- and post-compositions by the fixed maps of those models.
Concretely, for fixed strict spatial models a mapping problem is
an ordered pair $(S,T)$, or a pair of inclusions $(S_0\subset S,
T_0\subset T)$ when a boundary comparison is required. An elementary
arrow is precomposition by a specified source map or postcomposition
by a specified target map; for relative problems it is a map of the
corresponding pairs. Take the category generated by these arrows,
identifying composites when the fixed maps defining the restrictions
agree. Thus restriction along an attaching sphere, inclusion of the
primary wedge, and passage to the next partial union are arrows in
this category. The free parameter cell at an object carries all
its images along these arrows. A parameter diagram is a functor $D:\mathcal I\to\sSet$, with a
specified subdiagram $D_0$ of already prescribed comparisons.
A comparison with a diagram of mapping spaces $\mathscr F$ is a
natural transformation $D\to\mathscr F$. We use cellular relative
parameter diagrams: $D$ is built from $D_0$ by successive pushouts
of
\[
 \mathcal I(i,-)\times\partial\Delta^q
 \hookrightarrow\mathcal I(i,-)\times\Delta^q .
\]
Here $i$ runs over the actual mapping problems, and the attaching
map records every previously fixed face and every restriction of
that face. This is a projective cofibration, since each displayed
cell has the left lifting property against objectwise trivial
fibrations by evaluation at $i$. Arbitrary diagrams can be
replaced by such diagrams (relative to already cellular data);
then comparisons mean coherent comparisons on the replacement.
Equalities on $D_0$ are kept. The lifting property will be used on this cellular diagram.
\end{definition}

\begin{lemma}[Natural comparison of the mapping frames]
\label{apl:natural-frames}
Use the fixed strict spatial diagram of Definition~\ref{apl:def-param-diagram},
with its based representatives. Take rational fibrant target models
in the Sullivan comparison range (p.~\pageref{apl:sullivan-range}), and choose the cochain models and
replacements functorially on the diagram. Models supplied by a
natural zigzag of quasi\hyp{}isomorphisms with these cochain diagrams
may also be used. Then the simplicial and pointed polynomial
mapping-frame diagrams on $\mathcal I$ are connected by a natural
zigzag of objectwise weak equivalences. The same holds for the
relative mapping problems, using derived pullbacks of the frames.
\end{lemma}
\begin{proof}
For a source $S$ use $B_S=\APL(S)$, with its chosen augmentation,
and for a target $T$ use a functorial cofibrant model $M_T$ of
$\APL(T)$. The external product \eqref{found:external-product}
induces in parameter degree $q$ a map
\[
 \Q\oplus(B_S^+\otimes\Omega_q)
 \longrightarrow
 \Q\oplus\ker\bigl(\APL(S\times\Delta^q)\to\Omega_q\bigr).
\]
The restriction on the right is along the basepoint of $S$. The
external product on the full algebras is a quasi\hyp{}isomorphism
and induces the identity on the split quotients $\Omega_q$.
Thus its restriction to the kernels is a quasi\hyp{}isomorphism,
and adjoining the unit preserves it. The corresponding unpointed
comparison is just \eqref{found:external-product}.
Extendability of forms gives the boundary restriction fibrations
for these frames (in the pointed case keep the basepoint constant).
Applying $\Hom_{\rm aug}(M_T,-)$ gives a weak equivalence of the
mapping spaces, by cofibrancy and the simplicial-frame comparison
of Section~\ref{apl:forms}. Equivalently one may use functorial
fibrant replacements of the frames before applying this comparison.
By adjunction the second mapping space is
$\Map_*(S,\langle M_T\rangle)$, where $\langle M_T\rangle$
is the Sullivan realization. The natural rational comparison
$T\to\langle M_T\rangle$ is a weak equivalence for the rational
fibrant targets under consideration. Hence it induces a weak
equivalence on mapping spaces from any simplicial source $S$.
The external product, the adjunction, and the realization
comparison commute with precomposition and postcomposition by the
fixed maps. Functorial cofibrant and fibrant replacements therefore
produce a zigzag natural on the entire diagram.

\GPReserve{10\baselineskip}
For the inclusions\label{rev:T30} $i:S_0\hookrightarrow S$ and $j:T_0\hookrightarrow T$
of Definition~\ref{apl:def-param-diagram}, take the homotopy pullback
\[
 \Map_*(S,T)\times^{h}_{\Map_*(S_0,T)}\Map_*(S_0,T_0).
\]
The two maps to $\Map_*(S_0,T)$ send $f$ to $f\circ i$ and $u$ to
$j\circ u$, respectively. In the path model a point consists of
$f$, $u$ and a based homotopy from $f\circ i$ to $j\circ u$.
In the polynomial frames
the first arrow acts by postcomposition with $B_S\to B_{S_0}$,
the second by precomposition with $M_T\to M_{T_0}$. Both land in
$\Map_{\rm PL,*}(M_T,B_{S_0})$. Applying a functorial homotopy
pullback to these spans transports the natural zigzag to relative
problems.

To prescribe the entire spatial boundary $u:S_0\to T_0$, take
the homotopy fiber of the projection to $\Map_*(S_0,T_0)$ over
$u$. Since $i$ is a cofibration and $T$ is fibrant, restriction
along $i$ is a Kan fibration. The ordinary pullback thus provides
a model in which this fiber consists of maps satisfying $f\circ i=j\circ u$
strictly. In the polynomial diagram one may first replace the
restriction by a fibration. Prescribing parameter faces is a
further step, encoded by $D_0\subset D$ in the next lemma.
Replacing a cochain
model by a naturally quasi\hyp{}isomorphic diagram preserves the
comparison by the same mapping-space invariance. All these maps
respect the common augmentation and the fixed restrictions.
\end{proof}

\begin{lemma}[Relative comparison of cellular parameter diagrams]
\label{apl:relative-mapping}
Let two objectwise Kan diagrams on $\mathcal I$ be linked by a
natural zigzag of objectwise weak equivalences. There is a common
resolution with objectwise trivial fibrations to both. For a cellular
pair $D_0\subset D$ as in Definition~\ref{apl:def-param-diagram}, a
comparison into either diagram admits a lift extending any compatible
lift on $D_0$. Projection transfers the comparison to the other
diagram, retaining all restrictions and prescribed faces in the
resolution. This also holds for locally finite cell families and
relative mapping diagrams formed by homotopy pullback.
\end{lemma}
\begin{proof}
Use the projective model structure on simplicial-set diagrams, whose
weak equivalences and fibrations are objectwise. Take a cofibrant
replacement of one of the fibrant diagrams. The natural zigzag
represents an isomorphism in the homotopy category, so a map from
this replacement to the other fibrant diagram represents it.
Factor the resulting map to the product of the two diagrams as a
trivial cofibration followed by a projective fibration. The two
projections from the new diagram $\mathscr Q$ are fibrations
since both targets are fibrant. They are weak equivalences by
two out of three.

\label{avis:lift}For either projection $q:\mathscr Q\to\mathscr P$, the map
\[
 \Map_{\mathcal I}(D,\mathscr Q)\longrightarrow
 \Map_{\mathcal I}(D,\mathscr P)
 \mathop{\times}_{\Map_{\mathcal I}(D_0,\mathscr P)}
 \Map_{\mathcal I}(D_0,\mathscr Q)
\]
is a trivial fibration. Here $\Map_{\mathcal I}$ denotes the
simplicial set of natural transformations. A vertex on the right
consists of a comparison and a compatible lift on $D_0$.

A boundary lifting problem is adjoint to lifting against the pushout product
of $D_0\hookrightarrow D$ with a simplex boundary. This is a
projective cofibration, as one sees on the representable cells
by the pushout product axiom for simplicial sets.

For a vertex, the lifting square at a cell based at $i$ is
\[
\begin{tikzcd}[column sep=large,row sep=large]
\partial\Delta^q\arrow[r]\arrow[d,hook]&\mathscr Q(i)\arrow[d,two heads,"\sim"]\\
\Delta^q\arrow[r]\arrow[ur,dashed]&\mathscr P(i).
\end{tikzcd}
\]
The filler determines the images of the whole representable cell
by functoriality. It agrees on the attaching diagram and on every
restriction, by the universal property of the pushout. Continue
through the chosen cellular order; at limit ordinals take unions.
The resulting lift is compatible with every arrow in the diagram. The opposite projection is handled in the
same way.
\end{proof}

The cellular restriction is essential. For example a contractible
Kan complex with two different vertices gives a diagram of two
parallel arrows from a point; its strict equalizer is empty even
though its diagram maps objectwise by trivial fibrations to the
constant point diagram. The lemma concerns relative cellular
parameters or coherent parameters on their replacements. Prescribing arbitrary strict equalizers lies outside its scope.

\begin{proposition}[Changing the parameters of a cellular presentation]
\label{apl:cell-parameters}
At a fixed level $n\ge2$, a specified simplicial coordinated
cofibration presentation transfers to polynomial coordination data
(P1)--(P5). Conversely, those polynomial data admit a simplicial
realization with the same named Lie generators, readings, bounds and
specified polynomial faces. The resulting final space has the given
rational type.
\end{proposition}
\begin{proof}
\emph{From geometric cells to (P1)--(P5).}
A coordinated cofibration presentation has a named labeled prefix.
Apply $\varphi:\mathscr T\to\mathscr E$ to its cellular source
and use the calibrated map of
Proposition~\ref{geo:cellular-normalization}. Its operation
identity, Proposition~\ref{geo:theory-comparison}, holds on the
entire parameter domain and hence on every face. Signed
integration reads the same named generators. This gives
(P1)--(P2) and their degree and weight bounds. The closed terminal
criterion gives \eqref{apl:terminal-equation}, hence (P3).
The natural realization comparison of
Lemma~\ref{geo:natural-realization} and the calibrated disk lemma
identify the terminal Lie extension with the given final space.
Their cochain models supply (P4), and primary independence is
(P5). This proves the first assertion.

\emph{From polynomial cells to geometry.}
Start with the polynomial coordination data. Lift each cell of $\mathcal A$
through the operationwise trivial fibration
$\varphi:\mathscr T\to\mathscr E$ and the cofibrant-unit
trivial fibration of Lemma~\ref{geo:unit}. At each attachment
its whole boundary has already been lifted. The relative lifting
therefore constructs a cellular geometric source and a comparison
whose extension of scalars is the prescribed $\mathscr E$-source.
The identity of full calibrated families is
\eqref{geo:strict-factorization}. It retains $\psi$ before taking its top integral. Restricting the target to a piece with fixed degree and weight bounds and taking the pullback of the trivial fibration
keeps that calibrated filtered piece. Formal words in a geometric lift may
cancel under calibration; the bound is the bound on the full
calibrated family specified in (P2).

Proposition~\ref{geo:realization} realizes this chosen source using
its attaching simplices, relative unit lifting and calibration $\psi$,
without substituting the choices of Proposition~\ref{geo:cellular-normalization}.
Lemma~\ref{geo:reading} identifies each attaching sphere with its
exact Lie chain and orientation; Lemma~\ref{geo:calibrated-disk}
identifies each characteristic with its named top chain. Thus the
prefix in (P2) has model $L_{<n}$. Realize the terminal cycles $g_t$
as rational attaching maps. Equation~\eqref{apl:terminal-equation}
and the short spherical operation expressions satisfy the closed terminal criterion.
The final Lie extension is $L_{\rm tot}$, of rational type $X$ by (P4)
and natural derived realization. Condition (P5) gives final primary
independence. This proves the converse.

\end{proof}

\begin{theorem}[Transfer on a fixed marked open cover]
\label{apl:fixed-cover}\index{coordination@coordination!simplicial comparison}
Fix an ordered cover satisfying (Q1), its auxiliary two-open
presentations, the chosen frames and primary classes, and a level
$n\ge2$. Fix also the named Lie data and a relative cellular
parameter diagram $D_0\subset D$ of
Definition~\ref{apl:def-param-diagram}. Use the compatible frame
models of Lemma~\ref{apl:natural-frames}; in particular, the two
mapping-frame diagrams must have its natural zigzag of weak
equivalences on $\mathcal I$, including the relative problems.
\begin{enumerate}
\item A simplicial coordination of these data induces a polynomial
coordination on the same cover, with (P1)--(P5) and (Q1)--(Q4).
\item A polynomial coordination of these data admits a simplicial
coordination on the same cover in the common resolution of
Lemma~\ref{apl:relative-mapping}.
\end{enumerate}
In either direction a prescribed compatible lift on $D_0$ is retained,
and the comparison extends to all the cells of $D$. Both assertions
preserve the calibrated polynomial families, their coefficient and
weight bounds, and the final primary classes. They concern coherent
comparison data in that resolution; simultaneous prescribed values
in both languages require a compatible lift on $D_0$ and the stated
relative cellular inclusion.
\end{theorem}
\begin{proof}
Start with a simplicial coordination; its open data give (Q1).
Proposition~\ref{open:reconstruction} reconstructs its cofibration
presentation, whose prefix and terminal models are identified by
Lemma~\ref{geo:natural-realization}. Proposition~\ref{apl:cell-parameters} gives (Q2). Comparing the chosen span and
characteristic homotopies in mapping spaces gives (Q3)--(Q4), using
Lemma~\ref{apl:lie-pullback} for the algebraic attachment comparison.
Lemma~\ref{apl:natural-frames} supplies the natural zigzag on the
whole diagram. \label{r3:Etransfer}For transfer on the fixed cover we use the
original comparison homotopies of (O2) and (O3). The new terminal
homotopy in Proposition~\ref{open:reconstruction} serves only to
identify the cellular presentation.
Lemma~\ref{apl:relative-mapping} extends the specified
lift on $D_0$. The full spatial diagram, including partial unions and
auxiliary opens, remains fixed.
Conversely, lift the calibrated operation expressions of (Q2) by Proposition~\ref{apl:cell-parameters}. Apply Lemma~\ref{apl:relative-mapping} to the cellular comparison
diagram in (Q3)--(Q4). Its index category includes the source and
target pairs of all partial unions, attaching spans and characteristic
restrictions. Use the fixed cellular order of $D$ relative to $D_0$; each restriction
of a cell is included by the representable factor.
When maps are originally specified only in the derived category,
use their coherent parameter replacement, relative to the fixed
faces. Lemma~\ref{apl:natural-frames} and Lemma~\ref{apl:relative-mapping}
apply simultaneously to all the cells and restrictions of this diagram. At the primary stage the frame comparison
identifies $\APL(\varepsilon_1)$ with the given
$\varepsilon_1^*$. Suppose this has been done at stage $i-1$.
The lifted attaching homotopy and contraction give the geometric
map $\varepsilon_i$ on the homotopy pushout. Naturality of
$\APL$, which sends that pushout to the homotopy pullback of
the forms diagram, identifies its model with the composite
$M_{W_i}\to H_i\simeq B_i$ chosen in (Q3).
The common-resolution lifting retains this identification and
the characteristic faces at the next stage. This induction
supplies (O2) and the terminal relative comparison in (O3),
while keeping the frame maps. The coefficient
bounds belong to the calibrated operation expressions, which were already lifted;
the comparison homotopies in the partial unions leave these bounds unchanged. The primary classes agree under the model comparison,
so (O4) follows. This gives the second assertion. At limit stages take the union
of the preceding lifts; each attaching cell is retained.

\end{proof}

\begin{corollary}[Existence in the two parameter languages]
\label{apl:equivalence}
For a simply connected rational type of finite type and $n\ge2$,
the existence of a coordinated cofibration presentation or a
coordinated open cover, in either of the two parameter languages,
is equivalent to $\Hnil(X)\le n$.
\end{corollary}
\begin{proof}
Theorem~\ref{geo:main} and Propositions~\ref{open:transport}
and~\ref{open:reconstruction} give the simplicial equivalences.
Proposition~\ref{apl:cell-parameters} gives the polynomial cellular
version. Theorem~\ref{apl:fixed-cover} compares the marked open data,
choosing free parameter cells when constructing the data from scratch.
Alternatively (Q2), (P4)--(P5) and terminal capture give the return
from polynomial open data directly. Both arguments allow the initial faces to be chosen as part of the construction.
\end{proof}
\chapterfinish
\backmatter\bookmarksetup{startatroot}
\renewcommand{\bibname}{Annotated Bibliography}

\chapterfinish
\chapter*{Declaration on AI assistance}\label{edit:N100}
\addcontentsline{toc}{chapter}{Declaration on AI assistance}
\markboth{Declaration on AI assistance}{Declaration on AI assistance}
OpenAI's ChatGPT assisted with mathematical discussion, drafting chapters and proofs, exposition,
language editing, bibliographic organization, cross-reference checks,
critical reading, and the preparation and checking of the \LaTeX\ source.
The revision also took account of reports prepared with Anthropic's
Claude. The author is responsible for the mathematical content, the verification
of proofs and references, and the final form of the book.

\makeatletter
\begingroup\let\@currentlabel\@empty\phantomsection\label{ed:scope}\endgroup
\makeatother
The formal checks concern selected results under
specified hypotheses. They do not certify the book as a whole.
\chapterfinish
\chapter*{Notation and terminology}
\addcontentsline{toc}{chapter}{Notation and terminology}
\markboth{Notation and terminology}{Notation and terminology}
\label{book:notation}

The algebraic symbols below follow the conventions of
F\'elix--Halperin--Thomas introduced in
Section~\ref{found:rational-spaces}. In particular, $\Lambda W$
denotes either the free graded commutative algebra or the cofree
cocommutative coalgebra with primitive cogenerators $W$; the
structure is specified in each use. Local notation is introduced
in the individual examples.

\begingroup\small
\renewcommand{\arraystretch}{1.07}
\begin{longtable}{@{}L{.23\textwidth}L{.71\textwidth}@{}}
\toprule
Symbol&Meaning\\\midrule\endfirsthead
\toprule Symbol&Meaning\\\midrule\endhead
\bottomrule\endfoot
$\Delta[m],\ \Lambda^i[m]$&The standard simplicial $m$-simplex and its $i$th horn.\\
$T^{(r)},\ |T|$&The $r$-skeleton and the geometric realization of a simplicial set.\\
$K,\ L_nK$&Minimal Kan model and its simplicial subset of length at most $n$.\\
$W,\ A,\ S$&In Definition~\ref{c04:def}, the whole stage $W=L_nK$, integral disks in $C(W)$ and their rational core in $A\otimes\Q$.\\
$C(r), C_r$&Integral chains on $L_rK$ and their rationalization, respectively. The index is a length.\\
$\lambda_{A,W},P_{A,W}$&Integral homology lift and disk projector, defined by \eqref{c04:lambda}.\\
$Y,\ j_Y$&An ordinary simplicial subset of $L_nK$ and its realized inclusion into $|K|$.\\
$A(Y), S(Y)$&Integral disk coalgebra and its rational core when the tests hold.\\
$\hg(X)$&Geometric homology nilpotency with exact realization of the integral projector.\\
$\hr(X)$&Homology nilpotency of the rational type of $X$.\\
$M_X=(\Lambda V,d)$&The minimal Sullivan model of $X$; $d$ raises degree.\\
$\m=M_X^+$&The augmentation ideal; $\m^{n+1}$ records product length.\\
$Q(A)=A^+/(A^+)^2$&Indecomposables of an augmented algebra.\\
$\Hnil(X)$&Least nilpotency of a strict quotient of $M_X$ by an acyclic differential ideal.\\
$\nilh(X)$&Nil-length: least nilpotency of an augmented cdga model of $X$.\\
$e_0(X),\catz(X)$&The rational Toomer invariant and rational Lusternik--Schnirelmann category.\\
$\Cl_0(X),\operatorname{Cat}_0(X)$&Rational cone length and rational strong category.\\
$\Lambda^rW,\Lambda^{\le n}W$&Words of length $r$, and words of length at most $n$; these superscripts count factors.\\
$s,s^{-1},\Sigma$&Algebraic suspension and desuspension; reduced suspension of spaces.\\
$A^\#,C^\#$&Graded duals with the signs of Section~\ref{found:dual-conventions}; finite type gives the stated dual identifications.\\
$\overline C,\dbar$&The coaugmentation coideal and reduced coproduct.\\
$C_r, F_rC, B_{\le r}\Omega C$&\label{edit:N37}Geometric support, coradical filtration and bar positions, respectively. Compare all three with tensor weight in Section~\ref{c10:chains}.\\
$\ell(C),F_rC$&Reduced coproduct length and coradical filtration.\\
$\Prim(C)$&Primitive elements of $C$: the kernel of the reduced coproduct on $\overline C$.\\
$\Lc C$&Quillen's free dg Lie model $\LL(s^{-1}\overline C)$.\\
$\Cc_*(L),\Cc^*(L)$&Chevalley--Eilenberg coalgebra and its dual cochain algebra.\\
$d_i,\partial_i$&In free algebras, components increasing word or bracket length by $i$; in the CE coalgebra, $d_i$ lowers length by $i$. Index zero denotes the linear part.\\
$\alpha_C,N(C)$&Primitive comparison map and primitive defect; see Definitions~\ref{q:def:primitive-faithful} and~\ref{q:def:primitive-defect}.\\
$M_{\le 12}$&The Sullivan algebra generated in degrees through twelve in Chapter~\ref{ch:15}.\\
$P,L_P,E_i$&\label{old:L4-primary}Primary generators, their free Lie subalgebra $L_P=\LL(P)$ and the generators of layer $i$.\\
$|e|,\delta(e),N_e$&\label{old:V1-parameter}Lie degree, parameter dimension, and sphere index; $N_e=|e|-\delta(e)>0$.\\
$b,w$&Total Lie degree of coefficients and layer weight in Chapter~\ref{ch:cofibrations}.\\
$K_N$&The ordered rational sphere $(B\Q)^{\wedge N}$ used in the operation library.\\
$\mathscr T,\mathscr E$&The simplicial theories of calibrated geometric and polynomial operations.\\
$\mathcal A(L),\psi_L,\mu$&A cellular polynomial source, its calibration, and signed normalized integration.\\
$S_n,\mathcal C_n(Z,B_P)$&The space of short expressions and the corresponding permitted relative classes.\\
$U_i,W_i,A_i$&Principal open sets, partial unions $W_i=\bigcup_{j\le i}U_j$, and overlaps $A_i=W_{i-1}\cap U_i$.\\
$V_{i0},V_{i1}$&The two auxiliary open sets presenting the overlap $A_i$.\\
$\mathcal F(V_0,V_1)$&The spherical frame of a chosen two-open diagram.\\
$\Sing U,\APL(K)$&Singular simplicial set of $U$ and Sullivan polynomial forms on $K$.\\
$\Omega_q=\APL(\Delta^q)$&Polynomial differential forms on the parameter simplex.\\
$\hocolim,\holim$&Homotopy colimit and homotopy limit, in the specified ambient category.\\
$p_n,G_n(X)$&The $n$th Ganea map and its total space, taken rationally in Chapter~\ref{ch:11}.\\
$r(X),r_0(X)$&The geometric and rational retraction indices of CFJP (p.~\pageref{rev:earlierGanea}).\\
$T_n,\mathcal G_n,\nu_n$&Word-length quotient of $M_X$, relative Ganea model, and its fixed comparison to $T_n$.\\
$\mathcal G_n^T,Q_\rho$&The marked model with Tate disks and the ordinary pushout along a retraction $\rho$.\\
$M(k),T(k),E(k)$&\label{old:L4-tower}Successive tower models, truncations and relative Sullivan sources. The starting terms are $M(0)=M$ and $T(0)=T_n$.\\
$F(k)$&The pullback $M\times_{M/I}T(k)$ in the tower construction.\\
$K_k,S_k,J_k$&Kernel, double kernel, and image ideal in the fixed minimal algebra. The stage index $k$ does not change the level $n$.\\
$\mathfrak g_X,b_k$&Rational loop homotopy and its minimal $L_\infty$ brackets; $b_2$ is the homotopy Lie bracket.\\
\end{longtable}
\endgroup

\par\GPReserve{31\baselineskip}
\section*{Letters with more than one use}\label{rev:letters}
The ambient category and the subscript usually tell us which meaning
is intended. In the table, references to a chapter or appendix give
the local convention.
\begingroup
\small
\renewcommand{\arraystretch}{1.32}
\begin{longtable}{@{}L{.09\textwidth}L{.84\textwidth}@{}}
\toprule
Letter&Objects distinguished by context\\\midrule\endhead
\bottomrule\endfoot
$A$&Integral disks in Chapter~\ref{ch:04}. In Appendix~\ref{app:layerchapter}
the cobar algebra $\Omega C$ and the primitive quotients
$A_i=P_i/P_{i-1}$ occur in different arguments.\\
$B$&The realization $|K|$ in Chapter~\ref{ch:05}, a simplicial subset in
Chapter~\ref{ch:06} and a short algebra in Chapter~\ref{ch:15}. Applied
to an algebra as in $B\Omega C$, it denotes the bar construction.\\
$P$&The projector $P_{A,U}$ acts on homology. In Appendix~\ref{app:layerchapter}
$P$ denotes primitive chains, in Appendix~\ref{app:coherentchapter} a
path object and in Chapter~\ref{ch:12} the primary generators.\\
$L$&In $L_nK$ the subscript bounds simplicial length. This stage is
abbreviated to $L$ in Appendix~\ref{app:coherentchapter}. A bracket or
an enveloping algebra usually indicates a Lie algebra.\\
$T$&The realization $|L_2K|$ in the four-cell calculation, a stage
$L_nR$ in Chapter~\ref{ch:07} or the change of coordinates in Appendix~\ref{app:layerchapter}.
The tree in that calculation is $\tau$. The truncation $T(k)$ belongs to the tower of Chapter~\ref{ch:11}.\\
$Z$&Cycles in a chain complex, the diagonal $Z_q$ of the
multisimplicial block construction $\mathcal Z_q$ in
Appendix~\ref{app:layerchapter}, or the subdivision used in
Appendix~\ref{app:coherentchapter}. In Chapter~\ref{ch:15} the initial
example has type $Z$ and the type in the main theorem is $X$.\\
\end{longtable}
\endgroup
For example, $P_1$ in Theorem~\ref{app:layers} lies in chains,
whereas $P_{A,W}$ in \eqref{c04:lambda} operates after taking
homology. A primitive chain can be tested for persistence before
we know whether it represents a nonzero homology class in $K$.

\vfill\clearpage\section*{Glossary of the presentation data}

\begin{description}[style=nextline,font=\normalfont\bfseries,
 leftmargin=0pt,labelindent=0pt,labelwidth=0pt,labelsep=0pt,itemsep=3pt plus 2pt minus 1pt]
\item[Strict quotient]
A surjective map from the true minimal Sullivan algebra whose
kernel is an acyclic differential ideal
(Definition~\ref{found:def:strict-quotient}). Its source is part of the condition.
\item[Primitive-faithful coalgebra]
A coalgebra whose primitives are closed and whose primitive
comparison into Lie homology is injective
(Definition~\ref{q:def:primitive-faithful}).
\item[Primary class]
A class represented by the distinguished space $P$. Its independence is
required in the homotopy of the final space, after all attachments
(Definition~\ref{geo:def:admissible-presentation}).
\item[Operation expression and marked operation data]
An expression uses the operations of the library on named cells.
The marked data retain the parameter domain, the expression and its
calibration, with all prescribed faces (Definitions~\ref{geo:promotion-definition}
and~\ref{geo:marked-operation-data}).
\item[Calibration]
The comparison that assigns to a geometric operation its closed
polynomial family and fixes its signed integral
(Definition~\ref{geo:operations-definition}).
\item[Parameter dimension and sphere index]
The parameter dimension counts simplex parameters. The sphere index is the remaining rational
sphere degree. It labels a sort; the component at that sort is a simplicial object.
Their sum is the Lie degree of a characteristic
(Definition~\ref{geo:grading-data}).
\item[Coefficient degree and filtration]
The coefficient degree is the sum of the Lie degrees of the coefficients
used in an expression. The filtration bounds that degree and, where
specified, its layer weight
(Definitions~\ref{geo:promotion-definition} and~\ref{geo:grading-data}).
\GPReserve*{4.5\baselineskip}
\item[Length and level]
Coalgebra length bounds the iterated reduced coproduct. Level
bounds the weights of a coordinated cofibration presentation, or is one
less than the number of indexed principal members of its coordinated
open cover (\eqref{q:eq:coradical};
Definitions~\ref{geo:def:admissible-presentation} and~\ref{open:def}).
\item[Joint quadratic kernel]
The kernel of the quadratic differential on the entire
generating space of the prefix. Requiring this kernel to equal
$P$ controls linear combinations across different layers
(Definition~\ref{geo:prefix-definition}).
\item[Prefix and terminal layer]
The prefix contains all layers preceding the last attachment.
Its differential is linear--quadratic and obeys the weight rules.
The terminal layer allows a pure primary correction of arbitrary
bracket length (Definition~\ref{geo:def:admissible-presentation}).
\item[Body and collar]
A body is a calibrated parameter disk with a prescribed short
reading. A collar compares its boundary with a primary family
with the coefficient bound lowered by one. For terminal cycles the short body is
closed and a constant collar suffices
(Definitions~\ref{geo:body-definition} and~\ref{geo:collar-definition}).
\item[Primitive capture]\label{ed:capture}
A quasi\hyp{}isomorphic extension that replaces a required bracket
class by a new closed generator while checking its survival
in final homology (Lemma~\ref{q:lem:capture}). Proposition~\ref{lie:terminal-capture}
treats terminal capture.
\item[Spherical frame]
A graded subspace of rational homotopy obtained from a chosen
two-open suspension diagram by the Eulerian projection in loop
homology (Definition~\ref{open:frame-definition}).
\item[Principal and auxiliary open sets]
Principal members form the ordered cover and determine its level.
Auxiliary members present later overlaps by two contractible open
sets. Only principal members count toward the level
(Definition~\ref{open:def}).
\item[Coordination]
The operation expressions, bounds, comparisons, and final primary independence
conditions of Definitions~\ref{geo:def:admissible-presentation}
and~\ref{open:def}. Polynomial
coordination consists of the independent algebraic data of
Definitions~\ref{apl:definition} and~\ref{apl:open-definition}.
\item[Coordinated Tate section]
A section of a marked Ganea model with cohomology-preserving ordinary
pushout along its retraction (Definition~\ref{gt:def-section}).
\item[Asymptotically Tate tower]
A complete strictly coordinated retractive tower with classwise finite
death in the directed cohomology system of its image ideals
(Definition~\ref{gt:def-tate}).
\item[Spatial descent]
Reconstruction from an open-cover or hypercover diagram. It is
used to compare unions with homotopy pushouts
(Theorem~\ref{sheaf:descent}).
\item[Marked coefficient descent]
Descent of strict quotient ideals of one fixed minimal algebra
under faithfully flat changes of ordinary coefficient rings
(Appendix~\ref{app:descent}).
\end{description}
\chapterfinish
\markboth{Index}{Index}
\IfFileExists{\jobname.ind}{\printindex}{%
\begin{theindex}

  \item abelian group
    \subitem geometric homology nilpotency, \hyperpage{60}
  \item acyclic extension
    \subitem coalgebras, \hyperpage{129}
  \item acyclic ideal, \hyperpage{101}
    \subitem comparison kernel failure, \hyperpage{353}
    \subitem degreewise completion, \hyperpage{272}
    \subitem faithfully flat descent, \hyperpage{355}
    \subitem subalgebra intersection, \hyperpage{125}
  \item affine open cover, \hyperpage{261}
  \item affine scheme
    \subitem coefficient site, \hyperpage{355}
  \item agreement on a rational space, \hyperpage{139}
  \item Alexander--Whitney diagonal, \hyperpage{49}
    \subitem geometric cut, \hyperpage{71}
    \subitem ordered evaluations, \hyperpage{342}
  \item algebraic theory
    \subitem geometric operations, \hyperpage{201}
    \subitem polynomial operations, \hyperpage{201}
  \item annihilator duality, \hyperpage{112}, \hyperpage{120}
  \item augmentation
    \subitem local forms, \hyperpage{231}
  \item augmentation ideal, \hyperpage{100}
  \item automorphism
    \subitem of a marked quotient, \hyperpage{358}
  \item auxiliary open set, \hyperpage{240}, \hyperpage{262}

  \indexspace

  \item bar construction
    \subitem multibar, \hyperpage{336}
    \subitem unit and counit, \hyperpage{332}
  \item barycentric subdivision, \hyperpage{233}
  \item barycentric transport, \hyperpage{363}
  \item base change, \hyperpage{355}
    \subitem nonflat, \hyperpage{357}
  \item bisimplicial set, \hyperpage{41}
  \item body, \hyperpage{218}
    \subitem normal form, \hyperpage{218}
  \item boundary collar, \hyperpage{219}
    \subitem projective example, \hyperpage{261}
  \item boundary complement, \hyperpage{124}
  \item bouquet of circles, \hyperpage{58}
  \item Bousfield--Gugenheim model category, \hyperpage{105}

  \indexspace

  \item calibrated operation, \hyperpage{201}
  \item calibration
    \subitem coefficient bounds, \hyperpage{206}
    \subitem evaluation, \hyperpage{210}
    \subitem exact factorization, \hyperpage{215}
    \subitem free-sphere comparison, \hyperpage{200}
  \item category
    \subitem relative, of order $m$, \hyperpage{298}
  \item cdga
    \subitem ambient category for descent, \hyperpage{235}
  \item \v{C}ech cocycle, \hyperpage{361}
  \item \v{C}ech diagram
    \subitem spatial, \hyperpage{230}
  \item \v{C}ech space, \hyperpage{37}
  \item \v{C}ech total complex, \hyperpage{362}
  \item cell attachment
    \subitem decrease of homology nilpotency, \hyperpage{282}
    \subitem Lie model, \hyperpage{116}
  \item cellular normalization, \hyperpage{207}
  \item cellular prefix, \hyperpage{221}
  \item chain homotopy equivalence
    \subitem base change, \hyperpage{357}
  \item change of theory, \hyperpage{202}
    \subitem unit, \hyperpage{210}
  \item characteristic, \hyperpage{220}
    \subitem cone homotopy, \hyperpage{238}
    \subitem parameter disk, \hyperpage{210}
  \item Chevalley--Eilenberg coalgebra, \hyperpage{115}, 
		\hyperpage{117}
  \item circle
    \subitem rationalization of, \hyperpage{58}
  \item circuit of faces, \hyperpage{165}
  \item classifying map
    \subitem of the fundamental group, \hyperpage{27}
  \item classifying space, \hyperpage{12}
    \subitem simplicial length, \hyperpage{58}
  \item closed family, \hyperpage{206}
  \item coalgebra
    \subitem primitive comparison, \hyperpage{116}
    \subitem reduced, \hyperpage{111}
  \item coalgebra homology
    \subitem comparison with Lie homology, \hyperpage{120}, 
		\hyperpage{124}
  \item coalgebra length, \hyperpage{112}
  \item coalgebra model, \hyperpage{116}
  \item cobar construction, \hyperpage{113}
    \subitem associative, \hyperpage{116}
  \item cobounding element
    \subitem ordinary versus derived, \hyperpage{362}
  \item coderivation
    \subitem total versus arity components, \hyperpage{135}
  \item coding theorem, \hyperpage{157}
    \subitem equivariance, \hyperpage{178}
  \item coefficient degree, \hyperpage{202}
  \item coefficient filtration, \hyperpage{204}
    \subitem top degree, \hyperpage{217}
  \item coefficient ring
    \subitem ordinary, \hyperpage{355}
  \item cofibrancy
    \subitem versus minimality, \hyperpage{108}
  \item cofibration
    \subitem free attachment, \hyperpage{215}
  \item coherent family
    \subitem of strict quotients, \hyperpage{362}
  \item cohomological dimension, \hyperpage{65}
  \item cohomological truncation, \hyperpage{122}
  \item collar
    \subitem controlled boundary, \hyperpage{219}
  \item commutative differential graded algebra, \hyperpage{99}
    \subitem associative comparison, \hyperpage{344}
  \item compatible family, \hyperpage{230}
  \item complex projective space
    \subitem attaching cell, \hyperpage{284}
    \subitem coordinated presentations, \hyperpage{260}
  \item cone length, \hyperpage{103}
  \item connected sum
    \subitem complex projective planes, \hyperpage{285}
  \item connectedness
    \subitem strict and cohomological, \hyperpage{99}
  \item conormal module, \hyperpage{361}
  \item constant form, \hyperpage{199}
  \item contractible complex
    \subitem bounded projective, \hyperpage{357}
  \item convolution Lie algebra, \hyperpage{136}
  \item coordinated cofibration presentation, \hyperpage{223}
  \item coordinated Tate section, \hyperpage{184}
  \item coordination
    \subitem parameter language, \hyperpage{365}
    \subitem polynomial definition, \hyperpage{366}
    \subitem role of descent, \hyperpage{235}
    \subitem simplicial comparison, \hyperpage{374}
  \item coradical filtration, \hyperpage{112}
  \item coradical weights, \hyperpage{126}

  \indexspace

  \item de~Rham comparison
    \subitem simplicial, \hyperpage{233}
  \item degeneracy map, \hyperpage{230}
  \item degeneracy operator, \hyperpage{5}
  \item degreewise duality, \hyperpage{98}
    \subitem monomial normalization, \hyperpage{99}
  \item derivation
    \subitem degree minus one, \hyperpage{362}
  \item derived factorization, \hyperpage{359}
  \item descent
    \subitem homotopy, \hyperpage{234}
  \item descent datum, \hyperpage{355}
  \item diagonal
    \subitem cocommutativity on chains, \hyperpage{63}
    \subitem of a bisimplicial set, \hyperpage{41}
  \item differential
    \subitem linear part, \hyperpage{99}
  \item disk of a cell, \hyperpage{48}
  \item disk projector, \hyperpage{54}
    \subitem obstruction to realization, \hyperpage{67}
    \subitem rational realization, \hyperpage{150}
  \item Dold--Kan correspondence, \hyperpage{205}
  \item double mapping cylinder, \hyperpage{33}

  \indexspace

  \item edgewise subdivision, \hyperpage{341}
  \item Eilenberg--Zilber lemma, \hyperpage{7}
  \item embedded ideal
    \subitem descent, \hyperpage{356}
  \item end
    \subitem multiplicative totalization, \hyperpage{351}
  \item enrichment
    \subitem simplicial, \hyperpage{231}
  \item Eulerian idempotent, \hyperpage{239}
  \item exact complex of sheaves, \hyperpage{354}
  \item exact realization, \hyperpage{54}
  \item exponential
    \subitem of a locally nilpotent derivation, \hyperpage{363}
  \item extension of polynomial forms, \hyperpage{233}

  \indexspace

  \item face map, \hyperpage{230}
  \item face operator, \hyperpage{5}
  \item faithfully flat descent, \hyperpage{355}
  \item fibrant replacement, \hyperpage{19}
  \item filtered Lie model, \hyperpage{127}
  \item finite projective module, \hyperpage{356}
  \item finite rational space, \hyperpage{97}
  \item finite type, \hyperpage{97}
    \subitem versus finite presentation, \hyperpage{281}
  \item finite verification
    \subitem scope, \hyperpage{122}
  \item finite witness, \hyperpage{122}
  \item finite-window recognition, \hyperpage{122}
  \item fixed Lie model, \hyperpage{134}
  \item fixed-dual characterization, \hyperpage{120}
  \item formal space, \hyperpage{279}
  \item fpqc topology, \hyperpage{355}
  \item free simplicial group, \hyperpage{198}
  \item function complex, \hyperpage{20}

  \indexspace

  \item Ganea fibration, \hyperpage{181}
    \subitem coordinated, \hyperpage{184}
    \subitem fixed section, \hyperpage{186}
    \subitem polynomial descent, \hyperpage{250}
    \subitem prescribed local sections, \hyperpage{250}
    \subitem retraction index, \hyperpage{295}
  \item geometric homology nilpotency, \hyperpage{55}
  \item geometric operation, \hyperpage{201}
  \item geometric realization, \hyperpage{8}
  \item global sections
    \subitem acyclicity criterion, \hyperpage{354}
    \subitem ordinary and derived, \hyperpage{354}
  \item gluing
    \subitem ordinary sections, \hyperpage{230}
  \item Golod--Shafarevich inequality, \hyperpage{287}

  \indexspace

  \item high cell attachment, \hyperpage{283}
  \item higher brackets, \hyperpage{134}
    \subitem detecting Hnil, \hyperpage{281}
  \item higher coherence, \hyperpage{231}
  \item Hilbert-series criterion, \hyperpage{287}
  \item $\Hnil$, \hyperindexformat{\see{homology nilpotency}}{101}
  \item homology nilpotency
    \subitem cofibration characterization, \hyperpage{226}
    \subitem definition, \hyperpage{101}
    \subitem failure of retract monotonicity, \hyperpage{275}
    \subitem five descriptions, \hyperpage{253}
    \subitem Ganea--Tate characterization, \hyperpage{185}
    \subitem open-cover characterization, \hyperpage{248}
    \subitem separation from nil-length, \hyperpage{273}
    \subitem strict inequality with category, \hyperpage{77}
  \item homotopy
    \subitem polynomial, \hyperpage{231}
    \subitem simplicial, \hyperpage{16}
  \item homotopy category, \hyperpage{16}
  \item homotopy coherence, \hyperpage{106}
  \item homotopy coherent diagram, \hyperpage{231}
  \item homotopy colimit, \hyperpage{39}
  \item homotopy fiber
    \subitem space of retractions, \hyperpage{360}
  \item homotopy groups
    \subitem of a Kan complex, \hyperpage{21}
  \item homotopy Lie radical, \hyperpage{286}
  \item homotopy limit, \hyperpage{234}
  \item homotopy pullback, \hyperpage{34}, \hyperpage{107}
  \item homotopy pushout, \hyperpage{33}, \hyperpage{107}
  \item homotopy retraction, \hyperpage{361}
  \item homotopy section
    \subitem prescribed homology map, \hyperpage{347}
  \item Hopf attaching map, \hyperpage{261}
  \item horn, \hyperpage{6}
  \item horn quotient, \hyperpage{210}
  \item Hurewicz map, \hyperpage{288}
  \item hyperbolic rational space, \hyperpage{286}
  \item hypercohomology
    \subitem spectral sequences, \hyperpage{354}
  \item hypercover
    \subitem open, \hyperpage{234}
  \item hyperdescent, \hyperpage{234}

  \indexspace

  \item indecomposables, \hyperpage{99}
    \subitem surjectivity criterion, \hyperpage{118}
  \item inert cell attachment, \hyperpage{284}
  \item initial subalgebra, \hyperpage{203}
  \item integration
    \subitem sign convention, \hyperpage{204}

  \indexspace

  \item Kan complex, \hyperpage{17}
  \item Kan fibration, \hyperpage{17}
  \item Koszul complex, \hyperpage{280}
  \item Koszul signs, \hyperpage{97}
    \subitem parameter differential, \hyperpage{362}

  \indexspace

  \item length
    \subitem coalgebra, $\ell(C)$, \hyperpage{112}
    \subitem successive layers, \hyperpage{316}
  \item length filtration, \hyperpage{50}
  \item level
    \subitem and parameter dimension, \hyperpage{106}
    \subitem cofibration presentation, \hyperpage{223}
    \subitem open cover, \hyperpage{242}
  \item Lie algebra
    \subitem differential graded, \hyperpage{113}
  \item Lie chain
    \subitem of a characteristic, \hyperpage{220}
  \item Lie homology
    \subitem primitive classes, \hyperpage{117}
  \item Lie model, \hyperpage{116}
  \item linear--quadratic differential, \hyperpage{125}
  \item local nilpotence
    \subitem degree minus word length, \hyperpage{362}
  \item local system
    \subitem terminology, \hyperpage{231}
  \item localization
    \subitem of a category, \hyperpage{16}
  \item locally constant system, \hyperpage{231}
  \item loop homology
    \subitem insufficiency, \hyperpage{281}
  \item Lusternik--Schnirelmann category, \hyperpage{55}

  \indexspace

  \item mapping cone
    \subitem contractibility, \hyperpage{357}
    \subitem open collars, \hyperpage{237}
  \item mapping space
    \subitem of cdgas, \hyperpage{107}
    \subitem polynomial, \hyperpage{231}
  \item marked ideal
    \subitem in totalization, \hyperpage{353}
  \item marked operation data, \hyperpage{220}
  \item marked quotient, \hyperpage{355}
  \item Massey product
    \subitem fourfold, \hyperpage{289}
    \subitem persistence, \hyperpage{289}
  \item matching object, \hyperpage{234}
  \item Maurer--Cartan equation, \hyperpage{136}
  \item maximal simplex, \hyperpage{165}
  \item Milnor--Moore theorem, \hyperpage{115}
  \item minimal free Lie model, \hyperpage{136}
    \subitem terms after cancellation, \hyperpage{269}
  \item minimal Kan complex, \hyperpage{23}
  \item minimal $L_\infty$ structure, \hyperpage{134}
  \item minimal model
    \subitem presentation data, \hyperpage{259}
    \subitem strict quotient versus comparison, \hyperpage{353}
    \subitem Sullivan, \hyperpage{99}
  \item minimal presentation
    \subitem independence, \hyperpage{135}
  \item minimality
    \subitem Lie and Sullivan models, \hyperpage{128}
  \item model category, \hyperpage{104}
  \item module category, \hyperpage{103}
  \item moduli problem
    \subitem effect of marking, \hyperpage{358}

  \indexspace

  \item nerve
    \subitem of a category, \hyperpage{12}
    \subitem of a group, \hyperpage{12}
  \item nerve of a cover
    \subitem abstract versus spatial, \hyperpage{230}
  \item nerve of a group
    \subitem missing incidences, \hyperpage{161}
  \item nil-length, \hyperpage{102}
  \item nilpotency
    \subitem totalized marked ideal, \hyperpage{353}
  \item nilpotent space, \hyperpage{105}
  \item nonformality
    \subitem primitive nonspherical class, \hyperpage{288}
  \item normal complex
    \subitem strict, \hyperpage{361}
  \item normalization
    \subitem constant forms, \hyperpage{199}
    \subitem free Lie algebra, \hyperpage{205}
  \item normalized chains, \hyperpage{47}

  \indexspace

  \item obstruction
    \subitem first sheaf cohomology, \hyperpage{361}
  \item one-reduced simplicial set, \hyperpage{27}
  \item open cover
    \subitem coordinated, \hyperpage{242}
    \subitem Ganea sections, \hyperpage{249}
    \subitem numerable, \hyperpage{37}
    \subitem polynomial parameters, \hyperpage{368}
    \subitem transport from cofibrations, \hyperpage{244}
  \item open set
    \subitem category of, \hyperpage{229}
    \subitem intrinsic contractibility, \hyperpage{236}
  \item operation expression, \hyperpage{202}
  \item overlap
    \subitem auxiliary cover, \hyperpage{240}

  \indexspace

  \item parameter
    \subitem faces, \hyperpage{201}
  \item parameter dimension, \hyperpage{203}
  \item persistence, \hyperpage{53}
  \item Poincar\'e duality
    \subitem elliptic example, \hyperpage{282}
  \item Poincar\'e--Birkhoff--Witt theorem, \hyperpage{125}
  \item polynomial form, \hyperpage{106}
  \item polynomial forms
    \subitem integration along a simplex, \hyperpage{338}
  \item Pontryagin product, \hyperpage{68}
  \item Postnikov tower, \hyperpage{84}
  \item presheaf, \hyperpage{229}
  \item primary class
    \subitem degree convention, \hyperpage{241}
    \subitem final independence, \hyperpage{223}
  \item primitive, \hyperpage{111}
    \subitem loop homology, \hyperpage{239}
  \item primitive capture, \hyperpage{129}
    \subitem terminal attachment, \hyperpage{130}
  \item primitive chain, \hyperpage{88}
    \subitem integral correction, \hyperpage{174}
  \item primitive chains
    \subitem comparison at each length, \hyperpage{316}
  \item primitive defect, \hyperpage{117}
    \subitem explicit calculation, \hyperpage{124}
    \subitem vanishing criterion, \hyperpage{119}
  \item primitive-faithful, 
		\hyperindexformat{\see{primitive faithfulness}}{116}
  \item primitive faithfulness, \hyperpage{116}
    \subitem global condition, \hyperpage{235}
    \subitem marked quotient, \hyperpage{359}
    \subitem optimality, \hyperpage{123}
  \item primitive--homotopy comparison, \hyperpage{117}
  \item primitive image, \hyperpage{117}
    \subitem attaching classes, \hyperpage{283}
  \item primitive obstruction
    \subitem optimal unrestricted model, \hyperpage{274}
  \item principal open set, \hyperpage{240}
    \subitem count, \hyperpage{235}
    \subitem minimum number, \hyperpage{258}
  \item product of spaces
    \subitem strict subadditivity, \hyperpage{292}
    \subitem upper bound, \hyperpage{280}
  \item product of wedges
    \subitem high attachments, \hyperpage{283}
  \item profile of faces, \hyperpage{299}
  \item promotion, \hyperpage{202}
  \item pure Sullivan model, \hyperpage{280}

  \indexspace

  \item quadratic kernel
    \subitem final kernel, \hyperpage{132}
    \subitem joint, \hyperpage{221}
    \subitem joint kernel, \hyperpage{126}
  \item quasi\hyp{}isomorphism, \hyperpage{99}
    \subitem nonsurjective, \hyperpage{353}
  \item Quillen model, \hyperpage{113}

  \indexspace

  \item rank profile
    \subitem finite support, \hyperpage{356}
  \item rank test
    \subitem primitive defect, \hyperpage{122}
  \item rational category, \hyperpage{103}
    \subitem derived factorization, \hyperpage{361}
    \subitem level two, \hyperpage{133}
  \item rational comparison theorem, \hyperpage{140}
  \item rational completion, \hyperpage{105}
  \item rational core, \hyperpage{53}
  \item rational point
    \subitem of the witness sheaf, \hyperpage{359}
  \item rational space, \hyperpage{97}
  \item rational sphere
    \subitem ordered model, \hyperpage{198}
  \item rationalization, \hyperpage{83}, \hyperpage{97}
    \subitem geometric inequality, \hyperpage{94}
  \item realization
    \subitem fat, \hyperpage{35}
    \subitem geometric, \hyperpage{215}
    \subitem of a simplicial space, \hyperpage{32}
    \subitem singular adjunction, \hyperpage{18}
  \item recognition
    \subitem relative geometric, \hyperpage{225}
  \item recognition theorem
    \subitem primitive criterion, \hyperpage{118}
  \item reconstruction
    \subitem coalgebra from Lie model, \hyperpage{125}
    \subitem from overlaps, \hyperpage{246}
  \item rectification
    \subitem of cobar maps, \hyperpage{147}
  \item reduced simplicial set, \hyperpage{27}
  \item Reedy fibrant diagram, \hyperpage{352}
  \item Rees complex, \hyperpage{204}
  \item regular sequence, \hyperpage{280}
  \item relative filling
    \subitem prescribed boundary, \hyperpage{363}
  \item relative homotopy
    \subitem open characteristic, \hyperpage{241}
    \subitem permitted attachment, \hyperpage{222}
  \item relative lifting, \hyperpage{205}
  \item relative Whitehead product, \hyperpage{256}
  \item restriction map, \hyperpage{229}
  \item retraction index, \hyperpage{295}

  \indexspace

  \item section
    \subitem of a length stage, \hyperpage{71}
    \subitem prescribed homology splitting, \hyperpage{65}
    \subitem up to homotopy, \hyperpage{28}
  \item semi-free algebra, \hyperpage{145}
  \item separated presheaf, \hyperpage{229}
  \item Serre spectral sequence, \hyperpage{84}
  \item sheaf
    \subitem equalizer condition, \hyperpage{229}
  \item short algebra, \hyperpage{101}
  \item short expression, \hyperpage{218}
  \item shuffle bracket, \hyperpage{204}
  \item simple connectivity
    \subitem of intersections, \hyperpage{235}
  \item simplex
    \subitem barycentric coordinates, \hyperpage{106}
    \subitem boundary, \hyperpage{6}
    \subitem degenerate, \hyperpage{7}
    \subitem standard simplicial, \hyperpage{6}
  \item simplex category, \hyperpage{4}, \hyperpage{230}
  \item simplicial frame
    \subitem polynomial, \hyperpage{351}
  \item simplicial length, \hyperpage{50}
  \item simplicial set, \hyperpage{5}
  \item simplicial space, \hyperpage{31}
    \subitem good, \hyperpage{36}
    \subitem proper, \hyperpage{36}
  \item single-subset theorem, \hyperpage{157}
  \item singular simplicial set, \hyperpage{18}, \hyperpage{106}, 
		\hyperpage{231}
  \item site, \hyperpage{230}
  \item skeleton
    \subitem simplicial, \hyperpage{9}
  \item small simplices, \hyperpage{232}
  \item source marking, \hyperpage{355}
  \item sphere
    \subitem homotopy pullback of forms, \hyperpage{108}
    \subitem minimal algebra, \hyperpage{100}
    \subitem nonoptimal strict quotients, \hyperpage{123}
    \subitem two-open cover, \hyperpage{230}
    \subitem wedging with a rational 17-sphere, \hyperpage{275}
  \item sphere index, \hyperpage{203}
  \item spherical frame, \hyperpage{239}
  \item stalk, \hyperpage{354}
  \item strict quotient
    \subitem definition, \hyperpage{101}
    \subitem derived relaxation, \hyperpage{359}
  \item strict subcoalgebra, \hyperpage{50}
  \item strict witness, \hyperpage{102}
  \item strong category, \hyperpage{103}
  \item successive cell attachments, \hyperpage{286}
  \item Sullivan algebra, \hyperpage{99}
  \item Sullivan comparison range, \hyperpage{367}
  \item Sullivan forms
    \subitem failure of separation, \hyperpage{232}
    \subitem spatial presheaf, \hyperpage{231}
  \item surface
    \subitem obstruction in degree two, \hyperpage{63}
  \item surjective trick, \hyperpage{108}
    \subitem explicit factorization, \hyperpage{125}
  \item suspension
    \subitem two-open presentation, \hyperpage{238}
  \item symmetric coalgebra, \hyperpage{115}, \hyperpage{134}
  \item system on simplices, \hyperpage{230}

  \indexspace

  \item tail
    \subitem normal correction, \hyperpage{361}
  \item Tate disk, \hyperpage{184}
  \item Tate tower
    \subitem asymptotically Tate, \hyperpage{189}
    \subitem complete and coordinated, \hyperpage{187}
  \item tensor coalgebra
    \subitem weighted decomposition, \hyperpage{326}
  \item Thom--Whitney totalization, \hyperpage{351}
  \item Toomer invariant, \hyperpage{102}
  \item torsor
    \subitem of normal solutions, \hyperpage{361}
  \item torus
    \subitem alternating chains, \hyperpage{60}
  \item total differential, \hyperpage{351}
  \item trivial fibration
    \subitem sphere comparison, \hyperpage{200}
  \item twisting cochain, \hyperpage{136}

  \indexspace

  \item unique divisibility, \hyperpage{83}

  \indexspace

  \item Varadarajan question, \hyperpage{294}

  \indexspace

  \item weak homotopy equivalence, \hyperpage{15}
  \item wedge of spaces
    \subitem upper bound, \hyperpage{280}
  \item wedge of spheres
    \subitem homology nilpotency, \hyperpage{279}
    \subitem infinite, \hyperpage{281}
  \item weight, \hyperpage{204}
  \item weight filtration, \hyperpage{117}, \hyperpage{326}
  \item Whitehead product, \hyperpage{114}
    \subitem iterated, \hyperpage{270}
  \item Whitney form, \hyperpage{232}
  \item Whitney map, \hyperpage{205}
  \item witness
    \subitem length bound, \hyperpage{102}
    \subitem restriction to an open subset, \hyperpage{235}
  \item witness sheaf, \hyperpage{357}
  \item word length, \hyperpage{100}
    \subitem source versus parameters, \hyperpage{363}
  \item word-length quotient, \hyperpage{359}

\end{theindex}
}

\begin{thebibliography}{99}
\addcontentsline{toc}{chapter}{Annotated Bibliography}
\markboth{Annotated Bibliography}{Annotated Bibliography}
\setlength{\itemsep}{4pt plus 6pt minus 2pt}
\setlength{\parsep}{0pt}
\setlength{\smallskipamount}{2pt plus 1pt minus 1pt}
\interlinepenalty=10000
\linespread{.97}\normalsize
\raggedright
\def\UrlBreaks{\do\/\do\.}
\def\UrlBigBreaks{\do\/}

\bibitem{AguiarBergeronThiem2013}\label{bib:AguiarBergeronThiem2013}
M.~Aguiar, N.~Bergeron, and N.~Thiem,
\emph{Hopf monoids from class functions on unitriangular matrices},
Algebra Number Theory \textbf{7} (2013), no.~7, 1743--1779,
\doi{10.2140/ant.2013.7.1743}.
\bibnote{The appendix describes a triangular change of generators using the Eulerian idempotent. We use this algebraic observation when passing from tensor generators to primitive ones in a Hopf algebra.}

\bibitem{BerglundExp}\label{bib:BerglundExp}
A.~Berglund, \emph{On exponential groups and Maurer--Cartan spaces},
Proc. Amer. Math. Soc. Ser. B \textbf{11} (2024), 358--370,
\doi{10.1090/bproc/210}.
\bibnote{The extension property for polynomial forms on simplices allows us to prescribe boundary data. It is the point needed when polynomial forms are used to construct frames and homotopies.}

\bibitem{BottSamelson1953}\label{bib:BottSamelson1953}
R.~Bott and H.~Samelson,
\emph{On the Pontryagin product in spaces of paths},
Comment. Math. Helv. \textbf{27} (1953), no.~1, 320--337,
\doi{10.1007/BF02564566}.
\bibnote{The Pontryagin algebra of the loops on a suspension is a tensor algebra under the hypotheses used here. Keeping the individual words in that algebra makes the obstruction in Chapter~\ref{ch:05} visible.}

\bibitem{BousfieldGugenheim1976}\label{bib:BousfieldGugenheim1976}
A.~K.~Bousfield and V.~K.~A.~M.~Gugenheim,
\emph{On PL de Rham theory and rational homotopy type},
Mem. Amer. Math. Soc. \textbf{8} (1976), no.~179, ix+94~pp.,
\doi{10.1090/memo/0179}.
\bibnote{This memoir supplies the comparison between polynomial forms and ordinary rational cochains. It also explains why compatible forms on simplices recover the rational homotopy type under the connectivity assumptions in Chapter~\ref{ch:08}.}

\bibitem{CPRW}\label{bib:CPRW}
R.~Campos, D.~Petersen, D.~Robert-Nicoud, and F.~Wierstra,
\emph{Lie, associative and commutative quasi-isomorphism},
Acta Math. \textbf{233} (2024), no.~2, 195--238,
\doi{10.4310/acta.2024.v233.n2.a1}.
\bibnote{\label{r3:acta}Theorem~A (\S3.2, p.~211) allows two commutative algebras over a field of characteristic zero to be compared through associative quasi-isomorphisms. We apply the non-unital convention of \S3.3 to augmentation ideals after constructing the associative comparison. Strict surjectivity requires a separate argument.}

\bibitem{Carrasquel2018}\label{bib:Carrasquel2018}
J.~Carrasquel,
\emph{Rational methods applied to sectional category and topological complexity},
in \emph{Topological complexity and related topics},
M.~Grant, G.~Lupton, and L.~Vandembroucq (eds.),
Contemp. Math., vol.~702, American Mathematical Society,
Providence, RI, 2018, pp.~17--40,
\doi{10.1090/conm/702/14108}.
\bibnote{This survey places powers of an ideal in the broader setting of sectional category. It helps distinguish the behavior of a single space from the behavior of a map in the final chapter.}

\bibitem{CV2015}\label{bib:CV2015}
J.~G.~Carrasquel-Vera, \emph{Computations in rational sectional category},
Bull. Belg. Math. Soc. Simon Stevin \textbf{22} (2015), no.~3, 455--469,
\doi{10.36045/bbms/1442364592}.
\bibnote{This is the source of homology nilpotency for a differential ideal. Applying the definition to the augmentation ideal of a minimal Sullivan algebra specifies the rational invariant studied here.}

\bibitem{CV2017}\label{bib:CV2017}
J.~G.~Carrasquel-Vera, \emph{The rational sectional category of certain maps}, Ann. Sc. Norm.
  Super. Pisa Cl. Sci. (5) \textbf{17} (2017), no.~2, 805--813,
  \doi{10.2422/2036-2145.201510_020}.
\bibnote{The quotient criterion for sectional category under the stated retraction hypothesis explains why the hypothesis on a map matters. We compare it with the stronger quotient required for homology nilpotency.}

\bibitem{Cornea1994Topology}\label{bib:Cornea1994Topology}
O.~Cornea, \emph{Cone-length and Lusternik--Schnirelmann category},
Topology \textbf{33} (1994), no.~1, 95--111,
\doi{10.1016/0040-9383(94)90037-X}.
\bibnote{Theorem~1.5 identifies the least algebraic length with rational cone length. Proposition~3.6 justifies the reduction to connected models of finite type used in Chapter~\ref{ch:08}.}

\bibitem{Cornea1994One}\label{bib:Cornea1994One}
O.~Cornea, \emph{There is just one rational cone-length},
Trans. Amer. Math. Soc. \textbf{344} (1994), no.~2, 835--848,
\doi{10.1090/S0002-9947-1994-1260200-X}.
\bibnote{Definition~2 names the nil-length. The examples on p.~836 compare the rational cone lengths. Theorem~1.1 and Corollary~2 on p.~837 supply the link with strong category. This is the geometric side of the comparison in Chapter~\ref{ch:08}.}

\bibitem{CLOT2003}\label{bib:CLOT2003}
O.~Cornea, G.~Lupton, J.~Oprea, and D.~Tanr\'e,
\emph{Lusternik--Schnirelmann category},
Mathematical Surveys and Monographs, vol.~103,
American Mathematical Society, Providence, RI, 2003,
\doi{10.1090/surv/103}.
\bibnote{This is our general reference for normalized category, the fat wedge and Ganea fibrations. The reader can follow the passage from an open cover to a homotopy section here before asking what happens when the section has a prescribed homology map.}

\bibitem{CFJP2002}\label{bib:CFJP2002}
M.~Cuvilliez, Y.~F{\'e}lix, B.~Jessup, and P.-E.~Parent,
\emph{Rational Lusternik--Schnirelmann category of fibrations},
J. Pure Appl. Algebra \textbf{174} (2002), no.~2, 117--133,
\doi{10.1016/S0022-4049(02)00039-7}.
\bibnote{The authors define the rational retraction index by word length in a semifree module model on p.~118. Their first open problem on p.~132 asks whether agreement with an earlier Ganea stage recovers this index rationally. Section~\ref{rev:earlierGanea} gives the proof from the author's doctoral thesis.}

\bibitem{Doeraene2016}\label{bib:Doeraene2016}
J.-P.~Doeraene, \emph{Sectional category of the Ganea fibrations and higher relative category},
Chinese J. Math. \textbf{2016} (2016), Art.~ID 8320742,
\doi{10.1155/2016/8320742}. Author's version,
\emph{About sectional category of the Ganea maps}, \arxiv{1507.07752v2}.
\bibnote{For the basepoint inclusion, relative category of order $m$ prescribes the section on $G_m$ up to homotopy. Chapter~\ref{ch:16} uses this language to express the retraction index in terms of the orders for which category stays unchanged.}

\bibitem{DoubekMarklZima2007}\label{bib:DoubekMarklZima2007}
M.~Doubek, M.~Markl, and P.~Zima, \emph{Deformation theory (lecture notes)},
  Arch. Math. (Brno) \textbf{43} (2007), no.~5, 333--371, arXiv version, \doi{10.48550/arXiv.0705.3719}.
\bibnote{These lectures describe higher brackets by a single coderivation. This description explains the suspension signs and the expansion by arity used in the coalgebra chapter. The DOI identifies the arXiv text.}

\bibitem{DuggerIsaksen2004}\label{bib:DuggerIsaksen2004}
D.~Dugger and D.~C.~Isaksen,
\emph{Topological hypercovers and $\mathbb A^1$-realizations},
Math. Z. \textbf{246} (2004), no.~4, 667--689,
\doi{10.1007/s00209-003-0607-y}.
\bibnote{The comparison for small simplices gives a useful stronger form of the subdivision argument for open covers. It clarifies why all intersections occur in the diagram that recovers the space.}

\bibitem{Dupont1999}\label{bib:Dupont1999}
N.~Dupont, \emph{A counterexample to the Lemaire--Sigrist conjecture},
Topology \textbf{38} (1999), no.~1, 189--196,
\doi{10.1016/S0040-9383(98)00010-X}.
\bibnote{The example separates rational category from rational cone length. It fixes the direction of a strict inequality that could otherwise be missed when comparing several notions of length.}

\bibitem{FH1982}\label{bib:FH1982}
Y.~F\'elix and S.~Halperin, \emph{Rational L.-S. category and its applications},
Trans. Amer. Math. Soc. \textbf{273} (1982), no.~1, 1--37,
\doi{10.1090/S0002-9947-1982-0664027-0}.
\bibnote{The Sullivan characterization of rational category translates a geometric section problem into a problem about truncations. The construction in \S3 also lets us compare the maps between successive Ganea stages.}

\bibitem{FHSurvey2017}\label{bib:FHSurvey2017}
Y.~F\'elix and S.~Halperin, \emph{Rational homotopy theory via {S}ullivan models: a survey}, ICCM
  Not. \textbf{5} (2017), no.~2, 14--36,
  \doi{10.4310/ICCM.2017.v5.n2.a3}.
\bibnote{This survey provides a second entry to minimal models and spatial realization. The discussion of finiteness helps locate the precise point where the algebraic part of the book restricts its class of spaces.}

\bibitem{FHJLT1988}\label{bib:FHJLT1988}
Y.~F\'elix, S.~Halperin, C.~Jacobsson, C.~L\"ofwall, and J.-C.~Thomas,
\emph{The radical of the homotopy Lie algebra},
Amer. J. Math. \textbf{110} (1988), no.~2, 301--322,
\doi{10.2307/2374504}.
\bibnote{The finite-dimensional radical theorem gives a way of detecting Lie classes that remain available for further attachments. It is used in the construction of the iterated examples.}

\bibitem{FHT2001}\label{bib:FHT2001}
Y.~F\'elix, S.~Halperin, and J.-C.~Thomas, \emph{Rational homotopy theory},
Graduate Texts in Mathematics, vol.~205, Springer-Verlag, New York, 2001,
\doi{10.1007/978-1-4613-0105-9}.
\bibnote{Our grading, suspension and rational homotopy conventions follow this book. It is also the reference for rationalization, Sullivan realization, the Lie comparison and the loop-space constructions used in the proofs.}

\bibitem{FelixParent2003}\label{bib:FelixParent2003}
Y.~F{\'e}lix and P.-E.~Parent, \emph{Density and unique decomposition
  theorems for the lattice of cellular classes}, Israel J. Math.
  \textbf{136} (2003), no.~1, 317--351,
  \doi{10.1007/BF02807204}.
\bibnote{The analysis of cellular classes supplies a precedent for selecting attaching classes outside the radical. We explain the persistence argument needed for the particular family considered in the last chapter.}

\bibitem{FelixThomas1986}\label{bib:FelixThomas1986}
Y.~F\'elix and J.-C.~Thomas, \emph{Sur la structure des espaces de L.S.
cat\'egorie deux}, Illinois J. Math. \textbf{30} (1986), no.~4, 574--593. \doi{10.1215/ijm/1256064232}.
\bibnote{Theorem~1 on p.~578 gives the classical two-cone case. The proof in \S2.3 on p.~579 already produces a quotient of the minimal algebra with zero triple products. Chapter~\ref{ch:09} gives a second argument using primitive capture.}

\bibitem{GoerssJardine}\label{bib:GoerssJardine}
P.~G.~Goerss and J.~F.~Jardine, \emph{Simplicial homotopy theory},
Progress in Mathematics, vol.~174, Birkh\"auser, Basel, 1999,
reprinted in Modern Birkh\"auser Classics, 2009,
\doi{10.1007/978-3-0346-0189-4}.
\bibnote{This book develops the Kan extension criterion, minimal complexes and the homotopy category. Chapter~V also gives the simplicial group models used in Lemma~\ref{geo:calibrated-disk}.}

\bibitem{GomezTatoHalperinTanre2000}\label{bib:GomezTatoHalperinTanre2000}
A.~G\'omez-Tato, S.~Halperin, and D.~Tanr\'e,
\emph{Rational homotopy theory for non-simply connected spaces},
Trans. Amer. Math. Soc. \textbf{352} (2000), no.~4, 1493--1525,
\doi{10.1090/S0002-9947-99-02463-0}.
\bibnote{An intersection in an open cover can have a nontrivial fundamental group. This paper explains which rational models are then available.}

\bibitem{HalperinLemaire1987}\label{bib:HalperinLemaire1987}
S.~Halperin and J.-M.~Lemaire, \emph{Suites inertes dans les alg{\`e}bres de
  {Lie} gradu{\'e}es (``Autopsie d'un meurtre {II}'')}, Math. Scand.
  \textbf{61} (1987), no.~1, 39--67,
  \doi{10.7146/math.scand.a-12190}.
\bibnote{Inertness separates the loss of a homotopy class under attachment from the creation of new ones. We use this test for the connected sums of Chapter~\ref{ch:16}.}

\bibitem{HalperinLemaire1988}\label{bib:HalperinLemaire1988}
S.~Halperin and J.-M.~Lemaire,
\emph{Notions of category in differential algebra},
in \emph{Algebraic topology---rational homotopy}, Y.~F\'elix (ed.),
Lecture Notes in Mathematics, vol.~1318, Springer-Verlag,
Berlin, 1988, pp.~138--154,
\doi{10.1007/BFb0077800}.
\bibnote{The authors compare algebraic versions of category. Their module retractions help isolate how much multiplication a section must preserve.}

\bibitem{Hess1991}\label{bib:Hess1991}
K.~P.~Hess, \emph{A proof of Ganea's conjecture for rational spaces},
Topology \textbf{30} (1991), no.~2, 205--214,
\doi{10.1016/0040-9383(91)90006-P}.
\bibnote{Hess identifies rational category with module category. Her proof preserves the word-length bound in Section~\ref{rev:earlierGanea}. Her product theorem supplies the comparison for our sphere example.}

\bibitem{Hess2007}\label{bib:Hess2007}
K.~Hess, \emph{Rational homotopy theory: a brief introduction},
in \emph{Interactions between homotopy theory and algebra},
L.~L.~Avramov, J.~D.~Christensen, W.~G.~Dwyer,
M.~A.~Mandell, and B.~E.~Shipley (eds.),
Contemp. Math., vol.~436, American Mathematical Society,
Providence, RI, 2007, pp.~175--202,
\doi{10.1090/conm/436/08409}.
\bibnote{This introduction relates minimal generators to dual rational homotopy groups. It prepares the reader for primitive recognition.}

\bibitem{HessParentScott2007}\label{bib:HessParentScott2007}
K.~Hess, P.-E.~Parent, and J.~Scott,
\emph{A chain coalgebra model for the James map},
Homology Homotopy Appl. \textbf{9} (2007), no.~2, 209--231,
\doi{10.4310/HHA.2007.v9.n2.a9}.
\bibnote{The explicit comparison for the James map keeps track of the section and the chain homotopy. These data enter the treatment of suspensions and the passage between a loop construction and a coalgebra model.}

\bibitem{Hinich1997}\label{bib:Hinich1997}
V.~Hinich, \emph{Descent of Deligne groupoids},
Internat. Math. Res. Notices 1997, no.~5,
223--239,
\doi{10.1155/S1073792897000160}.
\bibnote{The description of descent by a polynomial totalization provides the background for the end formula in the coefficient appendix. We check the particular multiplicative and nilpotency assertions needed here directly.}

\bibitem{Hin}\label{bib:Hin}
V.~Hinich, \emph{Homological algebra of homotopy algebras},
Comm. Algebra \textbf{25} (1997), no.~10, 3291--3323,
\doi{10.1080/00927879708826055}.
\bibnote{The homotopical algebra of operads gives the change of models used in comparing commutative algebras. The characteristic-zero hypothesis is important in this application.}

\bibitem{Hirschhorn2003}\label{bib:Hirschhorn2003}
P.~S.~Hirschhorn, \emph{Model categories and their localizations},
Mathematical Surveys and Monographs, vol.~99,
American Mathematical Society, Providence, RI, 2003,
\doi{10.1090/surv/099}.
\bibnote{The results on framings and homotopy limits justify the use of a total object for an entire diagram. The appendix verifies the matching-map and framing conditions in this application.}

\bibitem{c05James}\label{bib:c05James}
I.~M.~James, \emph{Reduced product spaces}, Ann. of Math. (2)
\textbf{62} (1955), 170--197. \doi{10.2307/2007107}.
\bibnote{The reduced product description identifies the generators in the loop space of a suspension. In Chapter~\ref{ch:05} we need this identification at the level of maps to follow a particular attaching class.}

\bibitem{JessupMurilloParent2012}\label{bib:JessupMurilloParent2012}
B.~Jessup, A.~Murillo, and P.-E.~Parent, \emph{Rational topological
  complexity}, Algebr. Geom. Topol. \textbf{12} (2012), no.~3, 1789--1801,
  \doi{10.2140/agt.2012.12.1789}.
\bibnote{The powers of the kernel of multiplication occur naturally in rational topological complexity. This example explains the use of homology nilpotency for ideals other than the augmentation ideal.}

\bibitem{LemaireSigrist1981}\label{bib:LemaireSigrist1981}
J.-M.~Lemaire and F.~Sigrist,
\emph{Sur les invariants d'homotopie rationnelle li\'es \`a la L.S. cat\'egorie},
Comment. Math. Helv. \textbf{56} (1981), no.~1, 103--122,
\doi{10.1007/BF02566201}.
\bibnote{This article supplies the original rational length question and the comparison with category. We recall its notation when reporting the subsequent counterexample.}

\bibitem{LV}\label{bib:LV}
J.-L.~Loday and B.~Vallette, \emph{Algebraic operads},
Grundlehren der mathematischen Wissenschaften, vol.~346, Springer, Berlin, 2012,
\doi{10.1007/978-3-642-30362-3}.
\bibnote{The bar and cobar conventions and the weight filtration are useful for comparing associative chain models. The appendix spells out the filtration argument for the connected coalgebras used here.}

\bibitem{LunardonDupont}\label{bib:LunardonDupont}
L.~Lunardon, \emph{Some remarks on Dupont contraction},
Rend. Mat. Appl. (7) \textbf{39} (2018), no.~1, 79--96. Preprint, \doi{10.48550/arXiv.1807.02517}.
\bibnote{The explicit contraction of polynomial forms to simplicial cochains explains how integration detects the required homotopy groups. The DOI gives access to the arXiv version of the contraction formulas.}

\bibitem{Lurie2009}\label{bib:Lurie2009}
J.~Lurie, \emph{Higher topos theory},
Annals of Mathematics Studies, vol.~170, Princeton University Press,
Princeton, NJ, 2009, \doi{10.1515/9781400830558}.
\bibnote{We use the mapping-space formula in an undercategory to describe the space of retractions. This is a refinement of the set of sections and occurs only in the supplementary descent discussion.}

\bibitem{Majewski2000}\label{bib:Majewski2000}
M.~Majewski, \emph{Rational homotopical models and uniqueness},
Mem. Amer. Math. Soc. \textbf{143} (2000), no.~682, xviii+149~pp.,
\doi{10.1090/memo/0682}.
\bibnote{This memoir compares rational homotopy models and addresses their uniqueness. It gives the context for comparing a Lie construction on a dual coalgebra with a model of a space.}

\bibitem{May1969}\label{bib:May1969}
J.~P.~May, \emph{Matric Massey products},
J. Algebra \textbf{12} (1969), no.~4, 533--568,
\doi{10.1016/0021-8693(69)90027-1}.
\bibnote{The defining systems for higher products fix the indexing of the Massey-product calculation. We indicate the sign convention chosen in the text so that the computation can be compared with the original one.}

\bibitem{MilnorMoore1965}\label{bib:MilnorMoore1965}
J.~W.~Milnor and J.~C.~Moore,
\emph{On the structure of Hopf algebras},
Ann. of Math. (2) \textbf{81} (1965), no.~2, 211--264,
\doi{10.2307/1970615}.
\bibnote{The graded enveloping-algebra and primitive-element results justify viewing a Lie algebra inside its enveloping algebra. We also use the distinction between Hopf primitives and the cogenerators of a tensor coalgebra.}

\bibitem{Neisendorfer1978}\label{bib:Neisendorfer1978}
J.~Neisendorfer, \emph{Lie algebras, coalgebras and rational homotopy theory
  for nilpotent spaces}, Pacific J. Math. \textbf{74} (1978), no.~2, 429--460,
  \doi{10.2140/pjm.1978.74.429}.
\bibnote{The passage among coalgebras, Lie algebras and rational spaces gives the existence and uniqueness facts for the Lie models used in Chapter~\ref{ch:09}. The relevant connectedness conventions are stated there.}

\bibitem{ParentSphereProduct2026}\label{bib:ParentSphereProduct2026}
P.-E.~Parent, \emph{A sphere-product counterexample to the additivity of
homology nilpotency}, preprint, \arxiv{2611.01567v1} [math.AT],
November~1, 2026, 23~pp., \doi{10.48550/arXiv.2611.01567}.
\bibnote{This preprint gives the strict sphere-product example discussed in Chapter~\ref{ch:16}. It is a test of additivity distinct from the wedge calculation proved in Chapter~\ref{ch:15}.}

\bibitem{Parent2026}\label{bib:Parent2026}\label{edit:N98}
P.-E.~Parent, \emph{Homology nilpotency in rational homotopy theory: cell
  attachments, retractive towers, divergence, and stabilization}, preprint,
  \arxiv{2609.02980v1} [math.AT], September~2, 2026. \doi{10.48550/arXiv.2609.02980}.
\bibnote{This preprint develops the rational invariant by cell attachments and retractive towers. Section~\ref{gt:tate-towers} compares the original tower condition with the finite death of individual cohomology classes in the image ideals. It gives the argument on the fixed minimal source.}

\bibitem{ParentDimension2026}\label{bib:ParentDimension2026}
P.-E.~Parent, \emph{Homotopical nilpotency and homology nilpotency: a
  dimension--connectivity bound}, preprint,
  \arxiv{2609.06518v1} [math.AT], September~6, 2026. \doi{10.48550/arXiv.2609.06518}.
\bibnote{The dimension and connectivity estimate provides a useful independent upper bound. We compare its range with the small-length computations and with the obstruction to a short quotient.}

\bibitem{ParentTanre2026}\label{bib:ParentTanre2026}
P.-E.~Parent and D.~Tanr\'e, \emph{Cone length and Lusternik--Schnirelmann
category in rational homotopy}, preprint,
\arxiv{2510.12671v2} [math.AT], May~14, 2026. \doi{10.48550/arXiv.2510.12671}.
\bibnote{These examples separate cone length and category in a family of rational spaces. They put the single low-dimensional separation in a broader range of category values.}

\bibitem{Quillen1969}\label{bib:Quillen1969}
D.~Quillen, \emph{Rational homotopy theory},
Ann. of Math. (2) \textbf{90} (1969), no.~2, 205--295,
\doi{10.2307/1970725}.
\bibnote{This is the foundational equivalence between rational homotopy theory and the connected Lie and coalgebra models. It explains why homology of the free differential Lie algebra records rational homotopy.}

\bibitem{RezkTheories}\label{bib:RezkTheories}
C.~Rezk, \emph{Every homotopy theory of simplicial algebras admits a
proper model}, Topology Appl. \textbf{119} (2002), no.~1, 65--94,
\doi{10.1016/S0166-8641(01)00057-8}.
\bibnote{The criterion for comparing simplicial algebraic theories is used in the passage from a theory of operations to its models. We check the comparison on the generating objects in the coordinated construction.}

\bibitem{ScheererTanre1997}\label{bib:ScheererTanre1997}
H.~Scheerer and D.~Tanr\'e, \emph{Fibrations \`a la Ganea},
Bull. Belg. Math. Soc. Simon Stevin \textbf{4} (1997), no.~3,
333--353, \doi{10.36045/bbms/1105733251}.
\bibnote{The truncation models of fibrations of Ganea type specify the map for which a section is sought. Fixing this map permits the later comparison of several choices of section.}

\bibitem{SegalReal}\label{bib:SegalReal}\label{edit:N99}
G.~Segal, \emph{Categories and cohomology theories}, Topology \textbf{13}
(1974), 293--312. \doi{10.1016/0040-9383(74)90022-6}.
\bibnote{Appendix A of Segal's paper gives the realization theorem for good simplicial
spaces. We use the condition on degeneracies in Chapter~\ref{ch:03} when we pass
from a levelwise equivalence to an equivalence of realizations.}

\bibitem{c05Steenrod}\label{bib:c05Steenrod}
N.~E.~Steenrod, \emph{Cohomology Operations}, written and revised by
D.~B.~A.~Epstein, Annals of Mathematics Studies 50, Princeton
University Press, Princeton, NJ, 1962. \doi{10.1515/9781400881673}.
\bibnote{The Cartan formula, stability and the first reduced power at the prime three are the cohomology operations needed in the integral obstruction calculation. The choice of prime is dictated by the attaching map.}

\bibitem{Sullivan1977}\label{bib:Sullivan1977}
D.~Sullivan, \emph{Infinitesimal computations in topology},
Publ. Math. Inst. Hautes \'Etudes Sci. \textbf{47} (1977), 269--331,
\doi{10.1007/BF02684341}.
\bibnote{This paper introduces the minimal algebra and the use of differential forms in topology. Chapter~\ref{ch:08} works through the construction for the connected spaces that enter the rational comparison.}

\bibitem{Tanre1983}\label{bib:Tanre1983}
D.~Tanr{\'e}, \emph{Homotopie rationnelle: mod{\`e}les de {Chen}, {Quillen},
  {Sullivan}}, Lecture Notes in Mathematics, vol.~1025, Springer-Verlag,
  Berlin, 1983,
  \doi{10.1007/BFb0071482}.
\bibnote{The explicit comparisons of the Chen, Quillen and Sullivan models provide a guide to the shifts in degree in the Lie chapter. They also explain the role of duality in changing models.}

\bibitem{c05Toda}\label{bib:c05Toda}
H.~Toda, \emph{Composition Methods in Homotopy Groups of Spheres},
Annals of Mathematics Studies 49, Princeton University Press,
Princeton, NJ, 1962. \doi{10.1515/9781400882625}.
\bibnote{The computations of $\pi_6(S^3)$ and $\pi_{13}(S^4)$ control the choices of attaching map and lift in Chapter~\ref{ch:05}. The torsion information is essential to that example.}

\bibitem{Toomer1974}\label{bib:Toomer1974}
G.~H.~Toomer, \emph{Lusternik--Schnirelmann category and the Moore spectral sequence},
Math. Z. \textbf{138} (1974), no.~2, 123--143,
\doi{10.1007/BF01214229}.
\bibnote{The Moore spectral sequence yields a lower bound for category by detecting the filtration of a class. Its rational formulation is one of the numerical tests used to rule out shorter presentations.}

\bibitem{Varadarajan1965}\label{bib:Varadarajan1965}
K.~Varadarajan, \emph{On fibrations and category},
Math. Z. \textbf{88} (1965), 267--273,
\doi{10.1007/BF01111685}.
\bibnote{Theorem~2.1 bounds the relative category of the inverse image of a subspace of the base. The corollary on p.~273 gives the bound for the total space that motivates the question about homology nilpotency in Section~\ref{gp:relative-end}.}

\bibitem{c05ObsTheory}\label{bib:c05ObsTheory}
G.~W.~Whitehead, \emph{Elements of Homotopy Theory},
Graduate Texts in Mathematics 61, Springer, New York, 1978.
\doi{10.1007/978-1-4612-6318-0}.
\bibnote{Cellular obstruction theory with local coefficients gives the lifting procedure for a section with prescribed homology. We recall the steps in Chapter~\ref{ch:05} to isolate the final obstruction explicitly.}

\end{thebibliography}
\end{document}